%% file: ASW_C50.tex
\documentclass[12pt]{amsart}
\input{preamble}

\newcommand{\ASWsubtitle}{Application to the Two-Phase Bernoulli Problem}
\title[Variational Linearization in Free Boundary Problems Revisited]{%
  Variational Linearization in\\
  Free Boundary Problems Revisited\\[5pt]
  {\normalfont\itshape\ASWsubtitle}}
\hypersetup{
  pdftitle={Variational Linearization in Free Boundary Problems Revisited},
  pdfsubject={\ASWsubtitle},
  pdfauthor={John Andersson, Henrik Shahgholian, Georg S. Weiss}
}
\author{John Andersson}
\author{Henrik Shahgholian}
\author{Georg S. Weiss}
\thanks{The research of H. Shahgholian was supported by the Swedish Research Council (grant no. 2025-03740)}
\date{}
\begin{document}
\begin{abstract}
We revisit a variational linearization technique for free boundary problems
developed in our 2017 manuscript on the two-phase Bernoulli problem,
which was withdrawn due to a gap in the quantitative analysis. The
local regularity of the free boundaries at two-phase points, one of
the principal results of that manuscript, has since been established
by De Philippis, Spolaor and Velichkov using viscosity methods.

Here we develop the variational approach in detail. A main ingredient
is a scale-invariant strip estimate, quadratic in the strip width,
which gives unweighted compactness from weighted gradient estimates.
At critical slopes the linearization leads to a thin obstacle
problem. We prove quantitative
$C^{1,\alpha}$-regularity of the boundaries of the two phases for each
$0<\alpha<1/2$, with a uniform regularity radius for bounded families
of minimizers with fixed positive weights. When the negative weight vanishes, we prove regularity of the positive
free boundary under a smallness assumption on the weighted gradient error.

We also study how the phase boundaries separate. Suppose the
normalized deviations from a critical two-plane solution are close,
up to a common tilt, to a homogeneous model of degree $3/2$, with
error small relative to its amplitude. Then the branch set is
locally a $C^{1,\alpha}$ graph of codimension two. We estimate
the common normal to the phase boundaries and the conormal to
the branch set. A related condition on the weighted difference
of a single subsequential limit of the normalized residuals
implies both this regularity and uniqueness of the limiting pair.
\end{abstract}
\maketitle
\tableofcontents
\input{sections/01_introduction}
\input{sections/02_main_results}
\input{sections/03_setup}
\input{sections/03_foundations}
\input{sections/03_tangents}
\input{sections/04_variational_estimates}
\input{sections/04_height_strip}

\input{sections/05_compactness}

\input{sections/06_linearized_problem}

\input{sections/07_flatness_and_sheets}

\input{sections/08_zero_lower_weight}
\input{sections/09_profiles_and_coordinates}

\input{sections/10_branch_manifold}

\input{sections/11_one_limit_and_examples}

\input{sections/appendix_independent_estimates}

\subsection*{Declaration on the use of artificial intelligence}

The main ideas underlying the variational linearization
technique developed in this paper, including the derivation
of the linearized thin obstacle system, date back to the
original manuscript completed in 2017, as described in
the historical background above.

Recent advances in artificial intelligence encouraged us
to return to this project after several years of inactivity.
In preparing the present substantially revised and expanded
version, we made extensive use of AI-assisted tools to
re-examine the original arguments, identify and address
gaps in the proofs, explore alternative mathematical
arguments, and improve the presentation of the manuscript.
In particular, AI assistance played an important role in
overcoming some of the technical difficulties that had
prevented us from completing the original work.

The authors take full responsibility for the mathematical arguments
and for the content of the manuscript.
\bibliographystyle{amsplain}
\bibliography{ASW_C50}
\clearpage
\input{sections/symbol_index}
\end{document}

%% file: preamble.tex
\usepackage{amsmath,amssymb,amsthm}
\usepackage{mathtools}
\usepackage{mathrsfs}
\usepackage{geometry}
\usepackage{hyperref}
\numberwithin{equation}{section}
\newtheorem{theorem}{Theorem}[section]
\newtheorem{proposition}[theorem]{Proposition}
\newtheorem{lemma}[theorem]{Lemma}
\newtheorem{corollary}[theorem]{Corollary}
\theoremstyle{definition}
\newtheorem{definition}[theorem]{Definition}
\theoremstyle{remark}
\newtheorem{remark}[theorem]{Remark}
\newcommand{\R}{\mathbb R}

\newcommand{\HH}{\mathcal H}

\newcommand{\TP}{\mathrm{TP}}
\DeclareMathOperator{\dist}{dist}

\theoremstyle{definition}
\newtheorem{example}[theorem]{Example}
\DeclareMathOperator{\Blo}{Blo}

\theoremstyle{plain}
\newtheorem{maintheorem}{Theorem}

\newtheorem*{branchsummary}{Theorem~\ref{thm:intro-branch}}
\newtheorem*{limitsummary}{Theorem~\ref{thm:intro-one-limit}}

\usepackage{xcolor,graphicx,wrapfig}
\usepackage{cancel}
\usepackage{longtable}
\usepackage{tikz}
\usetikzlibrary{positioning}
\hypersetup{colorlinks=true,linkcolor=blue,citecolor=blue,urlcolor=blue}

\hypersetup{bookmarksdepth=2,bookmarksopen=true,bookmarksopenlevel=1}

\newif\ifaswdraft
\aswdraftfalse
\ifaswdraft
  \usepackage{draftwatermark}
  \SetWatermarkText{Working DRAFT}
  \SetWatermarkScale{3}
  \SetWatermarkColor[gray]{0.9}
\fi

\input{figures/style}

%% file: figures/style.tex
\definecolor{aswBlue}{HTML}{205C86}
\definecolor{aswRed}{HTML}{9C4936}
\definecolor{aswInk}{HTML}{293640}
\definecolor{aswGray}{HTML}{879198}
\tikzset{
 asw/.style={font=\small,text=aswInk,line join=round,line cap=round,
              >=stealth,every node/.style={inner sep=2pt}},
 plusline/.style={draw=aswBlue,line width=1.15pt},
 minusline/.style={draw=aswRed,line width=1.15pt},
 joint/.style={draw=aswInk,line width=1.1pt},
 guide/.style={draw=aswGray,thin,densely dashed},
 axisline/.style={draw=aswGray,thin,->},
 leader/.style={draw=aswInk!75,thin,->},
 note/.style={font=\footnotesize},
}

%% file: sections/01_introduction.tex
\section{Introduction}\label{sec:introduction}

\subsection{The variational problem}

We study local minimizers of the two-phase energy
\begin{equation}\label{eq:energy}
 J_D(u)\coloneqq \int_D\left(\frac12|\nabla u|^2
       +\lambda_+^2\chi_{\{u>0\}}
       +\lambda_-^2\chi_{\{u<0\}}\right)\,dx .
\end{equation}
Here $D\subset\R^n$ is open and, unless otherwise stated,
$\lambda_+\ge\lambda_->0$ are fixed. The geometric results concern
$n\ge2$. On each open set $O\Subset D$ we compare $u$ with $u+\varphi$
for $\varphi\in W^{1,2}_0(O)$, as in Section~\ref{sec:setup}.
Write $u^\pm\coloneqq \max\{\pm u,0\}$ and
\[
 \Omega_u^\pm\coloneqq \{\pm u>0\},\qquad Z_u\coloneqq \{u=0\},\qquad
 \Gamma_u^\pm\coloneqq \partial\Omega_u^\pm .
\]
All boundaries and closures are relative to $D$. We denote the
two-phase, one-phase and branch sets, respectively, by
\[
 \Gamma_u''\coloneqq \Gamma_u^+\cap\Gamma_u^-,\qquad
 \Gamma_u'\coloneqq (\Gamma_u^+\cup\Gamma_u^-)\setminus\Gamma_u'',\qquad
 \Gamma_u^*\coloneqq \Gamma_u''\cap\overline{\Gamma_u'} .
\]
Thus a branch point is a two-phase point approached by one-phase points.
Figure~\ref{fig:phase-strata} shows the distinction. Along the common
interface, every neighborhood meets both phases. On either boundary of the
opening, away from the branch point, a small ball meets only one phase.

\input{figures/01_phase_geometry}

\subsection{Main results}

\begin{maintheorem}[Regularity at every two-phase point]
\label{thm:intro-sheets}
Let $\lambda_\pm>0$ be fixed and let $K<\infty$. There is
$\rho=\rho(n,\lambda_\pm ,K)>0$ with the following property.
If $u$ minimizes \eqref{eq:energy} on $B_1$,
$\|u\|_{L^2(B_1)}\le K$, and
$z\in\Gamma_u''\cap B_{1/2}$, then the boundaries of the two phases in
$B_\rho(z)$ are restrictions of two ordered graphs in a common
coordinate system. They are tangent wherever they meet and belong to $C^{1,\alpha}$ for every $0<\alpha<1/2$.
The same radius works for every minimizer in this family, every such
center, and every exponent in this range.
\end{maintheorem}

How do the boundaries of the two phases separate at a branch point, where
they have a common tangent plane? We compare $u$ with a {\em critical
two-plane solution}, which after rotation has the form
$\sqrt2\lambda_+ x_n^+-\sqrt2\lambda_- x_n^-$.

\begin{branchsummary}[Short version]
Fix $0<\alpha<1/2$. Suppose that the normalized deviations of $u$
from a critical two-plane solution on the two phases are close,
up to a common tilt, to the $3/2$-homogeneous thin obstacle model
in the sense of Subsection~\ref{subsec:branch-statement}, with error small
relative to the amplitude of the model. Then in a smaller ball
the branch set is a nonempty $C^{1,\alpha}$ graph of codimension two. In dimension two it consists of exactly one point.
\end{branchsummary}

The full statement in Subsection~\ref{subsec:branch-statement} also gives quantitative
estimates for the common normal to the phase boundaries
and the conormal to the branch set. The relative smallness
hypothesis is essential, as illustrated by the examples
in Section~\ref{sec:one-limit}.

Theorem~\ref{thm:intro-branch} tests the two residuals on a fixed
ball. For the next result we pass to a limit along a single
sequence of radii. It then suffices to test the weighted
difference of the limiting functions.
\begin{limitsummary}[Short version]
Suppose that along one sequence of radii tending to zero the rescalings
at $z$ converge to a critical two-plane solution and the normalized
residuals converge to a pair of functions. If their weighted
difference is sufficiently close to a $3/2$-homogeneous profile
relative to its amplitude, in the sense of Subsection~\ref{subsec:limit-statement}, then $z$ is a branch
point and the branch set near $z$ is a $C^{1,\alpha}$-graph of
codimension two for every $0<\alpha<1/2$. In the coordinates determined by the minimizing directions the limiting pair is unique and convergence holds
along all radii tending to zero.
\end{limitsummary}

When $\lambda_-=0$, the negative phase carries no volume penalty.
Section~\ref{sec:zero-lower-weight} treats minimizers that may
change sign and proves regularity of the positive free boundary
for small weighted gradient error. The slope on the negative side
of the approximating profile may vanish.

\subsection{The idea of the proof}

We approximate $\nabla u$ on the two phases by constant vectors $a_+e$
and $a_-e$ with a common unit direction $e$.
The variational estimates control the squared error with weight $|u|$.
Near the free boundary this weight is small, so the weighted integral
alone gives little control of the gradients there.
Proposition~\ref{ASWT18uniform} provides the missing estimate.
For positive slopes put $T(t)=a_+t^+-a_-t^-$. If the height $T^{-1}(u)$
differs from $e\cdot x$ by at most
$\varepsilon$, the integral of the squared gradient error without the weight on a
smaller ball is bounded by
a constant times $\varepsilon^2$, with the slope and scale factors
given in Subsection~\ref{subsec:proof-outline}.

The estimate allows us to pass to limits of the normalized differences
on the two phases. At critical slopes the limiting problem consists
of two harmonic functions whose traces, after division by the respective critical slopes, are ordered on the common plane. After reflection of the lower half-ball, a
weighted difference of these functions solves the thin obstacle
problem and the corresponding weighted sum extends harmonically
across the plane. We refer to this as the linearized thin obstacle
system. When the excess of the squared slopes above the critical ones is
large compared with the normalization, we obtain a transmission
problem. The estimates for the limiting problems imply an improvement
of flatness, which we iterate to prove Theorem~\ref{thm:intro-sheets}.

For the branch set we compare the weighted difference with the
$3/2$-homogeneous models of the thin obstacle problem. We then
transfer the estimates for the linearized functions to the boundaries of the two phases, taking account of the errors due to changing the center,
scale and direction. By comparing the approximate normals at consecutive scales we prove
their convergence. We then compare the limiting directions at different
branch points to obtain the regularity of the branch set. The same argument, starting from a
scale at which the relative approximation holds, gives the criterion
in Theorem~\ref{thm:intro-one-limit}.

\subsection{Background and historical context}

The variational theory of Bernoulli-type free boundary problems
has its foundations in the works of Alt--Caffarelli and
Alt--Caffarelli--Friedman \cite{AC,ACF}. Further developments
in the regularity theory include the flatness and comparison
methods of Caffarelli \cite{C1,C2,C3}. In the parabolic one-phase problem, Andersson and Weiss
\cite[Proposition~7.1 in the preprint]{crelle}
derived a homogeneous Neumann boundary condition for the
linearized problem by a blow-up argument. Subsequently,
De Silva \cite{DeSilva} developed a viscosity approach to
the elliptic one-phase problem, likewise obtaining a
homogeneous Neumann condition in the linearization.
Our treatment of the case of vanishing negative weight is also
related to the two-phase theory developed by De Silva,
Ferrari and Salsa \cite{DSFS}.

The starting point of the present work, around 2011, was to
develop a variational linearization technique for the two-phase
Bernoulli problem. The approach was motivated by ideas of rescaling,
variational comparison and linearization in the works of
Almgren, Simon and Evans \cite{Almgren,Simon,Evans},
and, in particular, by the work of Andersson and Weiss
on the parabolic Bernoulli problem \cite{crelle}. 

One of the main observations
was that the linearization at points where the two free
boundaries meet leads to a system with a constraint on the traces on the common
plane, thereby establishing a connection with the thin obstacle problem
and its regularity theory \cite{AtC,ACS,Signorini}.
After nearly six years of research, a first manuscript was
completed and submitted to the \emph{Bulletin of the American
Mathematical Society} in 2017. It was also made available on
ResearchGate in December 2018.\footnote{\raggedright\url{https://www.researchgate.net/publication/313737679_A_variational_linearization_technique_in_free_boundary_problems_applied_to_a_two-phase_Bernoulli_problem}}
The manuscript circulated among researchers in the field and
was cited in the 2018 preprint of Mazzoleni, Terracini and
Velichkov \cite[reference 3]{MTV2018}, and later in the survey
\cite[reference 8]{WeissSurvey}, where it is listed as a
2017 preprint.

During the refereeing process, an inconsistency in the
dependence of a constant in a key quantitative estimate was
identified, leaving a gap in part of the subsequent analysis.
We therefore withdrew the manuscript from both the journal
and ResearchGate. Some of its results and underlying ideas
were also presented in the C.I.M.E. lecture notes of one
of the authors \cite{Shahgh-Cime}. After approximately two
further years of work, we eventually set the project aside,
partly because of the remaining technical difficulties and
the considerable length of the manuscript, which by then
comprised approximately 130 pages.

In the meantime, De Philippis, Spolaor and Velichkov
\cite[Theorem~1.1]{DSV2021}, building on the viscosity techniques
of De Silva \cite{DeSilva}, proved local $C^{1,\eta}$ regularity
of each phase boundary at every two-phase point, for some $\eta>0$.
They also applied their regularity theory to multiphase spectral
optimization problems. In Section~1.3 of both the preprint and
the published article \cite{DSV2021}, they acknowledged our
earlier derivation of the limiting two-membrane problem.
Regularity at every two-phase point was one of the main questions
in our original manuscript. Theorem~\ref{thm:intro-sheets}
gives a variational proof and a single radius valid for a bounded
family of minimizers and every exponent $0<\alpha<1/2$.

In the plane, David, Engelstein, Smit Vega Garcia and Toro
\cite[Theorem~1.2]{DESGT} constructed a minimizer with an interior
branch point for equal positive weights. De Philippis, Spolaor
and Velichkov \cite[Theorems~1.6 and~1.8]{DSV2025} proved local
finiteness of the branch set under a generalized symmetry
assumption, described isolated branch points and constructed
examples with cusps of different orders. Ferreri, Spolaor and
Velichkov \cite[Theorem~1.1]{FSV2026} proved local finiteness for
arbitrary positive constant weights without a symmetry assumption.
They use a Weierstrass representation to obtain a problem for
capillary minimal surfaces, to which they apply their earlier
work on nonlinear thin two-membrane problems \cite{FSV2024}.

Our investigation of the branch set, which already formed part of the
original manuscript, takes a different direction. In arbitrary dimension,
we establish a quantitative criterion for the $C^{1,\alpha}$-regularity
of the branch set (Theorem~\ref{thm:intro-branch}) and prove the uniqueness
of the normalized residual pair under a relative approximation hypothesis
(Theorem~\ref{thm:intro-one-limit}).

S.~Terracini has privately communicated to us an independent result
\cite{TerraciniBranching}. Near points of frequency $3/2$ she obtains
a $C^{1,1/2}$ branch set of codimension two using a partial hodograph
transformation and estimates for derivatives tangential to the branch set.

We returned to this work primarily because we believe that the
variational linearization technique may apply to a broader class
of free boundary problems.
Recent advances in artificial intelligence provided an
opportunity to revisit the manuscript and, with AI
assistance, systematically re-examine the arguments and
address the gaps in the original proofs.

The present paper substantially revises and expands the original
manuscript. Much of its length comes from the quantitative estimates
needed to pass from the nonlinear problem to the limit and back.
We give the details in the hope that these arguments will also be
useful in other free boundary problems.

%% file: figures/01_phase_geometry.tex
\begin{figure}[htbp]
\centering
\begin{tikzpicture}[asw,x=1.45cm,y=1cm]
\def\aswCommonCurve{(-3.25,-.53) .. controls (-2.2,-.18) and (-1,0) .. (0,0)}
\def\aswUpperCurve{(0,0) .. controls (0,0) and (1.08,0) .. (3.25,.78)}
\def\aswLowerCurve{(0,0) .. controls (0,0) and (1.08,0) .. (3.25,-.78)}
\fill[aswGray!18] (-3.25,-1.45) rectangle (3.25,1.45);
\fill[aswBlue!9] \aswCommonCurve -- \aswUpperCurve -- (3.25,1.45) -- (-3.25,1.45) -- cycle;
\fill[aswRed!9] \aswCommonCurve -- \aswLowerCurve -- (3.25,-1.45) -- (-3.25,-1.45) -- cycle;
\draw[joint] \aswCommonCurve;
\draw[plusline] \aswUpperCurve;
\draw[minusline] \aswLowerCurve;
\draw[aswGray!60,thin] (-3.25,-1.45) rectangle (3.25,1.45);
\node at (-1.9,.95) {$\Omega_u^+$};
\node at (-1.9,-1.05) {$\Omega_u^-$};
\node at (-1.95,.09) {$\Gamma_u''$};
\node[text=aswBlue] at (2.12,.87) {$\Gamma_u^+$};
\node[text=aswRed] at (2.12,-.89) {$\Gamma_u^-$};
\node at (2.55,0) {$u=0$};
\fill[aswInk] (0,0) circle (1.9pt);
\node (p) at (-.58,-.78) {$p\in\Gamma_u^*$};
\draw[leader] (p.north east) -- (-.03,-.07);
\end{tikzpicture}
\caption{A section near a branch point $p$. On the left the two phases share an interface. On the right each phase borders the shaded opening, where $u=0$. The zero set $Z_u$ includes the opening, its boundary and the common interface. The phase boundaries have the same tangent at $p$.}
\label{fig:phase-strata}
\end{figure}
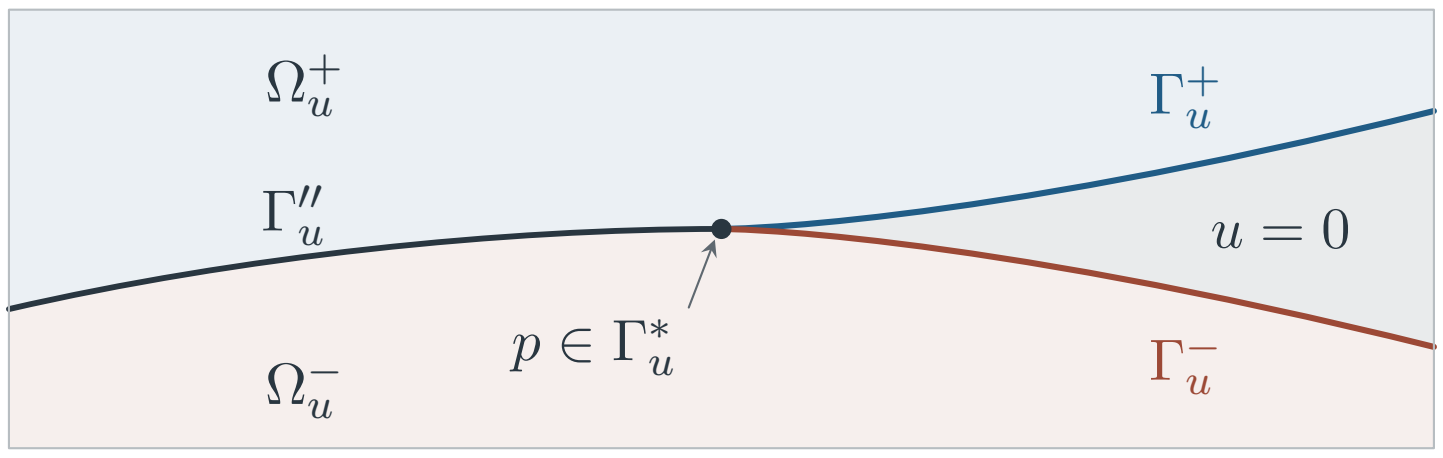

%% file: sections/02_main_results.tex
\section{Precise statements and outline of the argument}
\label{sec:main-results}

\subsection{Planar solutions and weighted approximation}
\label{subsec:planar-approximation}

The sign $\sigma\in\{+,-\}$ is a phase index.
We write $f^\pm$ for the pair $(f^+,f^-)$ and $f^\sigma$ for the component indexed by $\sigma$.
In a formula with paired signs, all upper signs are read together, and likewise all lower signs.

Write $x=(x',x_n)$, $B'_r\coloneqq B_r\cap\{x_n=0\}$ and
$B_r^\pm\coloneqq B_r\cap\{\pm x_n>0\}$. The critical slopes are
\begin{equation}\label{eq:critical-slopes}
 \beta_\pm\coloneqq \sqrt2\,\lambda_\pm.
\end{equation}
By Lemma~\ref{structureofTP}, the planar minimizers with both
phase boundaries through the origin are
\[
 T(x\cdot e)=a_+(x\cdot e)^+-a_-(x\cdot e)^-,\qquad
 a_\pm=\sqrt{\beta_\pm^2+S},\quad S\ge0,\quad |e|=1.
\]
At $S=0$ the two half-planes may also be separated if we drop
the requirement that both boundaries pass through the origin.
Including the single critical half-planes gives the set of slopes
\begin{equation}\label{eq:canonical-slope-set}
 \mathcal S_\lambda\coloneqq \{(\beta_+,0),(0,\beta_-)\}\cup
 \left\{\left(\sqrt{\beta_+^2+S},\sqrt{\beta_-^2+S}\right):S\ge0\right\}.
\end{equation}
We call the slopes in $\mathcal S_\lambda$ \emph{admissible}.
The corresponding gradients are $p_+=a_+e$ and $p_-=a_-e$ for
a common unit vector $e$. We call these \emph{admissible gradients}.
The zero vector on one side represents a missing phase of the
planar profile.

For arbitrary constant vectors $p_\pm$ define the weighted gradient
error $M\ge0$ on $B_r(z)$ by
\begin{equation}\label{eq:weighted-error}
 M(u,p_\pm,r,z)^2
 \coloneqq r^{-n-1}\sum_{\sigma=\pm}\int_{B_r(z)\cap\Omega_u^\sigma}
 |u|\,|\nabla u-p_\sigma|^2\,dx .
\end{equation}
We use the gradient of the signed function $u$ on both phases.
For $u_{r,z}(x)\coloneqq u(z+rx)/r$ the error is invariant under rescaling,
\[
 M(u_{r,z},p_\pm,1,0)=M(u,p_\pm,r,z).
\]
To study the branch set we keep the slopes critical and minimize
only over the common direction. We write
\begin{equation}\label{eq:critical-minimum}
 \delta_{r,z}\coloneqq \min_{|\nu|=1} M(u,\beta_\pm\nu,r,z).
\end{equation}
We use this minimum when the weighted integrals are finite
and divide by it only when it is positive.

\subsection{Quantitative regularity of the phase boundaries}
\label{subsec:quantitative-sheets}

Corollaries~\ref{FreeBoundaryRegularity} and~\ref{branch-point-regularity}
give tangency and the uniform radius in Theorem~\ref{thm:intro-sheets}, respectively. The
$C^{1,\alpha}$ seminorms may depend on $\alpha$. The example in
Section~\ref{sec:one-limit} shows that the radius must depend on the
weights even when their ratio is fixed and $\|u\|_{L^2(B_1)}=1$.

Let $u$ minimize on $B_1$ and let $p_\pm=a_\pm e_n$ be a
pair of admissible gradients after rotation. If $0\in\Gamma_u''$, $0<s\le1/32$
and $M(u,p_\pm,1,0)\le d\le d_s$,
Theorem~\ref{flatnessimprovementfortheminimizationproblem} gives a
pair of admissible gradients $q_\pm$ such that
\[
 M(u,q_\pm,s,0)\le C\sqrt{s}\,d,\qquad
 \max\{|q_+-p_+|,|q_--p_-|\}\le Cd .
\]
If $0\in\Gamma_u^\pm$ and $\Gamma_u''\cap B_1=\varnothing$, the analogous estimate on the phase whose boundary contains the origin has the stronger
factor $Cs$.
Here $C$ depends only on $n,\lambda_\pm$, while $d_s$ also depends
on $s$. For $0<\alpha<1/2$ we first choose $s$ so that
$C\sqrt{s}\le s^\alpha$ and then impose the corresponding smallness
condition on $d$.

Iteration gives the graph estimate of Corollary~\ref{FreeBoundaryRegularity}. If
$M(u,p_\pm,1,0)\le d\le d_\alpha$, each boundary meeting $B_{1/2}$ is
a graph in $B'_{1/2}\times(-5/8,5/8)$,
and
\[
 \|f^\pm-f^\pm(0)\|_{C^{1,\alpha}(B'_{1/2})}
       \le C_\alpha d.
\]
Here $d_\alpha,C_\alpha$ depend only on $n,\lambda_\pm,\alpha$,
and $p_\pm$ need not minimize the error. We subtract $f^\pm(0)$ since
a translated plane can have zero error and nonzero intercept.

For $U_2\coloneqq\|u\|_{L^2(B_1)}$ the bound $C_\alpha d$ still holds under
$M(u,p_\pm,1,0)\le d\sqrt{U_2}$ with $d$ sufficiently small
(Lemma~\ref{OptimalEstLem}). For large $U_2$, if either phase boundary
meets $B_{1/2}$, the boundaries of the two phases coincide in the graph cylinder
and the bound improves to $C_\alpha d/U_2$
(Corollary~\ref{cor:large-common-graph}).

When $(\lambda_+,\lambda_-)=(1,0)$, the energy in \eqref{eq:energy} becomes
\[
 J_0(u;B_1)=\int_{B_1}\left(\tfrac12|\nabla u|^2+\chi_{\{u>0\}}\right)\,dx .
\]
There is no volume penalty on $\{u<0\}$. For the planar profiles used here,
the negative slope may vanish, while the positive slope stays bounded
away from zero. If $a_+=\sqrt{2+a_-^2}$, $a_-\ge0$ and, after
rotation, $M(u,a_\pm e_n,1,0)\le d_0(n)$, then
$\Gamma_u^+\cap B_{1/2}$ is either empty or the restriction of one
$C^{1,\alpha}$ graph for every $0<\alpha<1/2$
(Corollary~\ref{ACFACfreeboundaryreg}).

\subsection{Regularity of the branch set}
\label{subsec:branch-statement}

We return to positive weights. In the coordinates of Theorem~\ref{thm:intro-sheets} let $f^-\le f^+$
be the two graphs. The branch set is their common graph over the
relative boundary of $\{x':f^-(x')<f^+(x')\}$. Both the gap
$f^+-f^-$ and its gradient vanish there. To describe the opening
we use the following model from the thin obstacle problem. Put
\[
 P(s,t)\coloneqq -\operatorname{Re}(s+it)^{3/2},\quad t\ge0,
 \qquad c_\pm\coloneqq \frac{\lambda_\mp}{\lambda_+^2+\lambda_-^2}.
\]
We identify horizontal vectors with elements of
$e_n^\perp\simeq\R^{n-1}$. For $A>0$ and a horizontal unit vector
$\eta\in\partial B'_1$, the two model components are
\[
 m^\pm_{A,\eta}(y)
   \coloneqq \pm c_\pm A P(\eta\cdot y',\pm y_n),
 \qquad y\in B_1^\pm.
\]
The two subscripts record the amplitude and the direction. Later, when
the tangential vector $\xi=A\eta$ is the fitting variable, we also
write $m^\pm_\xi$ for the same pair.
For a function $h$ on the lower half-ball, define its reflection
across $\{y_n=0\}$ by
\begin{equation}\label{eq:half-ball-reflection}
 (\mathcal R h)(y',t)\coloneqq h(y',-t),\qquad t>0.
\end{equation}
With this convention,
\[
 \lambda_-m^+_{A,\eta}-\lambda_+\mathcal R m^-_{A,\eta}
     =A P(\eta\cdot y',y_n),\qquad P(s,0)=-(s^+)^{3/2}.
\]
For a horizontal vector $q$, adding $\beta_\pm q\cdot y'$ to
each component leaves this difference unchanged, since $\lambda_-\beta_+=\lambda_+\beta_-$.
Thus the difference detects the opening in the direction $\eta$,
while the vector $q$ describes a common tilt of the phase boundaries.

Let $U$ minimize \eqref{eq:energy} on $B_1$. Write
$\delta\coloneqq \delta_{1,0}$ and rotate a minimizing direction in
\eqref{eq:critical-minimum} to $e_n$. Suppose that both phase
boundaries meet $B_{1/2}$. For $\delta$ small,
the graph estimate of Subsection~\ref{subsec:quantitative-sheets} gives ordered graphs
$f^-\le f^+$, with the positive phase above $f^+$ and the negative
phase below $f^-$. For $\delta>0$ put
\[
 v^\pm(x)\coloneqq \frac{U(x)-\beta_\pm x_n}{\delta}
      \quad (x\in\Omega_U^\pm),\qquad
 G_\pm(y)\coloneqq (y',y_n+f^\pm(y')).
\]
The maps $G_\pm$ send the flat disk to the respective phase
boundaries. If $|f^\pm(0)|\le 1/32$, the graph estimate gives
$\sup_{B'_{1/2}}|f^\pm|<1/8$ for small $\delta$. Thus
$G_\pm(B_{1/2}^\pm)\subset B_1\cap\Omega_U^\pm$.

For a scalar function and a pair, respectively, write
\[
 [h]_r^2\coloneqq \frac1{|B_r^+|}\int_{B_r^+}|h|^2,
 \qquad [w]_r^2\coloneqq \frac1{|B_r^+|}
                      \left(\int_{B_r^+}|w^+|^2+\int_{B_r^-}|w^-|^2\right).
\]

\begin{maintheorem}[Regularity of the branch set]
\label{thm:intro-branch}
Fix $0<\alpha<1/2$. Let $U$ minimize \eqref{eq:energy} on $B_1$ and let
$0<\delta\le\delta_0$. In the minimizing coordinates above assume
that both phase boundaries intersect $B_{1/2}$ and that $|f^\pm(0)|\le1/32$.
For $A>0$, $\eta\in\partial B'_1$ and $q\in\mathbb R^{n-1}$, let
\[
 E^\pm(y)\coloneqq v^\pm(G_\pm(y))-m^\pm_{A,\eta}(y)-\beta_\pm q\cdot y',
 \qquad y\in B^\pm_{1/2}.
\]
Suppose these parameters can be chosen so that, for some $\gamma\ge0$,
\begin{equation}\label{eq:relative-opening}
 [(E^+,E^-)]_{1/2}\le\gamma,\qquad
 \epsilon\coloneqq \frac{\gamma+\delta}{A}\le c_\alpha .
\end{equation}
Then $\Gamma_U^*\cap B_{1/4}$ is a nonempty
$C^{1,\alpha}$ submanifold of codimension two in $\R^n$
and is the restriction of a graph over
$e_n^\perp\cap\eta^\perp$.
Locally the projection of this graph onto $e_n^\perp$ divides
the base into two sides. The phase boundaries separate strictly
on the side of increasing $\eta\cdot x'$ and coincide on the other. In dimension two there is exactly
one branch point in $B_{1/4}$.

Let $\nu$ be the common upward unit normal to the phase boundaries
and $\tau$ the unit conormal to the branch set tangent to the phase
boundaries and pointing toward separation (Figure~\ref{fig:branch-normals}). For $p,w\in\Gamma_U^*\cap B_{1/4}$,
\[
 |\nu(p)-\nu(w)|\le C\delta(\gamma+\delta)\,|p-w|^{1/2+\alpha},\qquad
 |\tau(p)-\tau(w)|\le C\epsilon\,|p-w|^\alpha .
\]
The positive constants $\delta_0,c_\alpha,C$ depend only on
$n,\lambda_\pm,\alpha$.
\end{maintheorem}

The first inequality in \eqref{eq:relative-opening} measures the errors
on the two half-balls after subtracting the common tilt $q$ with the
respective factors $\beta_+$ and $\beta_-$. The second compares
$\gamma+\delta$ with the amplitude $A$ of the opening.

Both the location of the branch set and the directions $\nu$ and $\tau$
are conclusions of the theorem. The comparison in \eqref{eq:relative-opening}
can be made with any $A,\eta,q$ satisfying its two bounds.

\subsection{A criterion from one limiting pair}
\label{subsec:limit-statement}

Theorem~\ref{thm:intro-branch} compares both components on a fixed
ball. Along a sequence of radii tending to zero it suffices to
recognize the opening in the weighted difference of a limiting pair.
The common tilt then follows from the choice of minimizing directions.

\begin{maintheorem}[One limiting pair determines the branch geometry]
\label{thm:intro-one-limit}
Let $u$ minimize \eqref{eq:energy} near an interior point $z$.
Suppose that, for some sequence $r_j\searrow0$, after a fixed rotation,
\[
 u_{r_j,z}\longrightarrow
       \beta_+x_n^+-\beta_-x_n^-
       \quad\hbox{in }L^2(B_1).
\]
Let $\delta_j\coloneqq \delta_{r_j,z}>0$, and let $O_j$ be the rotations
taking $e_n$ through the smallest angle to the unit directions minimizing $M(u,\beta_\pm\nu,r_j,z)$. Suppose the
signed residuals
\[
 v_j^\pm(x)\coloneqq 
       \frac{u_{r_j,z}(O_jx)-\beta_\pm x_n}{\delta_j},
\] 
defined on the positive and negative phases of the rotated rescaled minimizer,
respectively, and extended by zero outside those phases, converge in
distributions on the open half-balls to $v_0^\pm$. Put
$H\coloneqq \lambda_-v_0^+-\lambda_+\mathcal Rv_0^-$, where $\mathcal R$ is the
reflection in \eqref{eq:half-ball-reflection}. If, for some $A>0$
and horizontal unit vector $\eta$,
\[
 [H-AP(\eta\cdot x',x_n)]_{1/2}
                  <c_*A(1/2)^{3/2},
\]
then $z\in\Gamma_u^*$, and the branch set in a neighborhood of $z$
equals a graph of codimension two, locally $C^{1,\alpha}$ for every
$0<\alpha<1/2$. The constant $c_*>0$ depends only on the dimension
and the weights.

The normalized residual pair is unique. Using the minimizing direction and the rotation specified above at each
radius, we have convergence as $r\searrow0$ in $L^2(B_1)$, both for the values and for the phasewise
gradients. The gradients are taken within each phase before zero
extension.
\end{maintheorem}

At each sufficiently small radius $r$ we minimize
$M(u,\beta_\pm\nu,r,z)$ anew over unit vectors $\nu$.
The minimum $\delta_{r,z}$ is positive and the minimizing
direction $\nu_{r,z}$ is unique. We use the rotation through the smallest angle satisfying
$O_r e_n=\nu_{r,z}$, fixing the orthogonal complement of
$\operatorname{span}\{e_n,\nu_{r,z}\}$ and taking $O_r=I$
when $\nu_{r,z}=e_n$.
Corollary~\ref{ASWT30sequence} identifies the limiting pair in
\eqref{V0ZSatisfiesAssump2}. Its common tangential tilt cancels
from $H$ but is nonzero for unequal weights. The test on $H$
requires neither exact homogeneity nor a condition on its
transverse derivative.

\subsection{Reading guide for Theorems A, B and C}
\label{subsec:reading-guide}
\leavevmode\par\nobreak

\noindent\textit{Theorem~\ref{thm:intro-sheets}.}
Section~\ref{sec:setup} gives the planar comparisons.
The strip estimate in Section~\ref{sec:variational-estimates} yields the
compactness used in Section~\ref{sec:compactness}. Section~\ref{sec:linearized}
gives the estimates for the limiting problems. In Section~\ref{sec:flatness},
Theorem~\ref{flatnessimprovementfortheminimizationproblem} improves the
approximation on a smaller ball. Corollary~\ref{FreeBoundaryRegularity}
gives the phase graphs and their tangency, and
Corollary~\ref{branch-point-regularity} gives the uniform radius.

\smallskip\noindent\textit{Theorem~\ref{thm:intro-branch}.}
Start with the phase graphs from Section~\ref{sec:flatness}.
Section~\ref{sec:profiles} estimates how well the solution of the
linearized problem can be fitted by a translated and rotated
$3/2$-homogeneous profile. Section~\ref{sec:branch} transfers this
estimate to the minimizer and iterates it. The half-ball case of
Theorem~\ref{regularityofthesingularsettheorem} gives
Theorem~\ref{thm:intro-branch}.

\smallskip\noindent\textit{Theorem~\ref{thm:intro-one-limit}.}
In Section~\ref{sec:one-limit}, Corollary~\ref{ASWT30sequence} applies
the scalar estimates of Section~\ref{sec:profiles} to one limiting
pair. This gives the comparison required in Section~\ref{sec:branch}
at a smaller scale. The estimates there at all radii then give
uniqueness of the limiting pair.

Section~\ref{sec:zero-lower-weight} treats $\lambda_-=0$ separately.
The proofs of all three theorems use only the main text.

\subsection{The variational linearization and the structure of the proof}
\label{subsec:proof-outline}
\leavevmode\par\nobreak
\noindent\emph{The strip estimate.}
Near $Z_u$ the weight in \eqref{eq:weighted-error} degenerates.
To obtain an unweighted estimate we use the continuous height
\[
 T^{-1}(u)\coloneqq \frac{u^+}{a_+}-\frac{u^-}{a_-},
 \qquad a_\pm=\sqrt{\beta_\pm^2+S},\quad S\ge0.
\]
Let $u$ be a Lipschitz local minimizer near $\overline{B_R(z)}$.
If, for a unit vector $e$,
\[
 \sup_{B_R(z)}|T^{-1}(u(x))-e\cdot(x-z)|
                \le\varepsilon,\qquad 0<\varepsilon\le R/64,
\]
then Proposition~\ref{ASWT18uniform} gives
\[
 \begin{split}
 &\sum_{\sigma=\pm}\int_{B_{7R/8}(z)\cap\Omega_u^\sigma}
           |\nabla u-a_\sigma e|^2
       +S|Z_u\cap B_{7R/8}(z)|\\
 &\hspace{25mm}\le C_n\max(a_+^2,a_-^2)
                              \varepsilon^2R^{n-2}.
 \end{split}
\]
The zero-set term comes from completing the square on the two phases.
There the constant term is $-S$, whose integral is
$-S|B|+S|Z_u\cap B|$ on a ball $B$ (Lemma~\ref{ASWT18calibration}).
The height is harmonic near the top and bottom faces of an interior cylinder.
We interpolate its values on those faces and use the interpolant to construct
the comparison in Lemma~\ref{ASWT18heightclamp}. Wherever the comparison
changes the height, the new height agrees with one of two barriers.
Each barrier is strictly increasing in the vertical variable, so its
zero set has measure zero. This controls the original zero-set term
together with the gradient error. At $S=0$ the same comparison gives
the gradient estimate. The compactness obtained in
Section~\ref{sec:compactness} is interior. In Theorem~\ref{thm:intro-one-limit}
we obtain control on the full rescaled ball by first working
on a larger interior ball and then refitting.

\emph{The limiting problems.}
To see how the linearized thin obstacle system arises, let $u_j$ minimize on
$B_1$ with $0\in\Gamma_{u_j}^+\cup\Gamma_{u_j}^-$ and take admissible gradients $p_{\pm,j}=a_{\pm,j}e_n$ such that
\[
 M(u_j,p_{\pm,j},1,0)\le d_j,\qquad 0<d_j\longrightarrow0.
\]
Suppose first that the $L^2$ norms are bounded and that a fixed
$B_\theta$, $\theta<1$, contains a two-phase point for every $j$.
By Theorem~\ref{thm:original-limiting-alternatives}, after passage
to a subsequence the phases have the common limiting plane
$\{x_n=0\}$. Denote by $W^\pm$ the limits of
$(u_j-a_{\pm,j}x_n)/d_j$ on the respective phases. Write
$S_j\coloneqq a_{\pm,j}^2-\beta_\pm^2$ and take a further subsequence
with $S_j/d_j\to\kappa\in[0,\infty]$. If $\kappa<\infty$, then
$(a_{\pm,j}-\beta_\pm)/d_j\to\kappa/(2\beta_\pm)$ by \eqref{ASWT22reset}.
The limits relative to the critical slopes are therefore
\[
 Y^\pm\coloneqq W^\pm+\frac{\kappa}{2\beta_\pm}x_n .
\]
On the thin disk $B'_1$ define the trace gap and the pressure by
\[
 g\coloneqq\frac{\operatorname{Tr}Y^-}{\beta_-}
               -\frac{\operatorname{Tr}Y^+}{\beta_+},
 \qquad \pi\coloneqq\beta_+\partial_nY^+ .
\]
Here $\partial_n$ is the weak derivative in the positive $x_n$ direction
on both sides. By Lemmas~\ref{anotherboundarycond}
and~\ref{lem:pressure-complementarity}, $g\ge0$,
$\pi=\beta_-\partial_nY^-\ge0$ and $g\pi=0$ almost everywhere on $B'_1$.
These are the gap $G$ and pressure $P$ of Section~\ref{sec:compactness}.
With the reflection $\mathcal R$ from \eqref{eq:half-ball-reflection},
Theorem~\ref{thm:bounded-common-plane-system} shows that
$\beta_-Y^+-\beta_+\mathcal RY^-$ solves the thin obstacle problem and
$\beta_+Y^++\beta_-\mathcal RY^-$ extends evenly and harmonically across the disk.
For $\kappa=\infty$ the same theorem gives a linear transmission condition for $W^\pm$.

If the norms remain bounded but two-phase points eventually leave
every compact subset of $B_1$, the two limiting planes can be distinct.
For each phase with a nonempty limit we use its own mean translation
on $B_1$. After changing to the critical slope, its limiting field
satisfies a homogeneous Neumann condition on its plane.
If $\|u_j\|_{L^2(B_1)}\to\infty$, the residuals with divisor $d_j$,
with the original means or zero translations, tend to zero in $L^2(B_1)$.
Their phasewise gradients tend to zero in $L^2(B_R)$ for each
$R<1$, with zero extension after differentiation.
These alternatives and the estimates for the linearized
problem in Section~\ref{sec:linearized} yield the improvement of
flatness in Section~\ref{sec:flatness} and hence
Theorem~\ref{thm:intro-sheets}.

\emph{The branch set.}
For Theorem~\ref{thm:intro-branch} we first subtract the common affine
part of the pair. Section~\ref{sec:profiles} estimates the remainder
by fitting translated and rotated $3/2$ profiles.
Section~\ref{sec:branch} transfers these estimates to the boundaries of the two phases
and controls the errors introduced by the changes of coordinates.
At a fixed center the approximate directions converge as the scale tends
to zero. Comparing the
directions at two centers gives the estimates for $\nu$ and $\tau$
and the graph of the branch set. In Section~\ref{sec:one-limit} the
scalar test of Theorem~\ref{thm:intro-one-limit} locates the
opening at the center. The linear part of the complementary
harmonic function supplies the common tilt. This yields the
comparison in \eqref{eq:relative-opening} on a smaller ball, and
the iteration then determines the limiting pair at all scales.

\emph{The role of the appendix.}
The proofs of Theorems~\ref{thm:intro-sheets}--\ref{thm:intro-one-limit}
use only the results of the main text. In Section~\ref{sec:compactness} the phases
are compared on the original fitting ball. The phase removal inequality
\eqref{eq:phase-removal-inequality} gives the sign of the pressure, and
the domain variation in Lemma~\ref{ASWT19variation} gives the common flux
\eqref{ASWT22common}.

Appendix~\ref{sec:independent} addresses a related question. If one moves
the center and fits new slopes and translations on a smaller ball, which
estimates still hold for that fit? The appendix first identifies the phase
measures $\Delta u^\pm$ and bounds their densities from below by
$\beta_\pm$ (Corollary~\ref{ASWfluxdensity}). It then uses the
Alt--Caffarelli--Friedman comparison to control the new translations.
The resulting height bound permits a fresh application of
Proposition~\ref{ASWT18uniform} on the smaller ball.
Corollary~\ref{cor:refitted-limiting-system} then applies
Theorem~\ref{thm:original-limiting-alternatives} to identify the limiting system for these
new fits. The final slice and cube estimates, in
Subsection~\ref{subsec:physical-cubes}, give the separate slab bound
\eqref{eq:slab-energy-bound}.

%% file: sections/03_setup.tex
\section{Preliminaries}\label{sec:setup}

\subsection{The energy and the phases}

Let $n\ge1$. The geometric regularity statements concern $n\ge2$;
the elementary one-dimensional statements are treated separately.
Unless stated otherwise, $\lambda_+\ge\lambda_->0$ are fixed.
The critical slopes $\beta_\pm$ are given by \eqref{eq:critical-slopes}.
We identify the signs $+$ and $-$ with $1$ and $-1$ in products
and write $\sum_{\sigma=\pm}I_\sigma=I_++I_-$.
Put $\omega_n=|B_1|$. The part of the energy density that depends
only on the value of the function is
\[
 V(t)\coloneqq \lambda_+^2\chi_{\{t>0\}}+\lambda_-^2\chi_{\{t<0\}},
 \qquad J_O(u)=\int_O\left(\tfrac12|\nabla u|^2+V(u)\right)\,dx .
\]
For an open set $D\subset\R^n$, a local minimizer is a function
$u\in W^{1,2}_{\mathrm{loc}}(D)$ such that $J_O(u)\le J_O(v)$
for every open $O\Subset D$ and every $v$ with
$v-u\in W^{1,2}_0(O)$. Equivalently, we may test against all Sobolev
perturbations with compact support in $D$. Indeed, extending
$v-u$ by zero gives such a perturbation, and the difference of the
two energies is unchanged if we integrate over a larger relatively
compact open set. Conversely, every compactly supported perturbation
belongs to $W^{1,2}_0(O)$ for some such $O$ containing its support.
On a specified ball, minimality means comparison with every function
having the same Sobolev trace. This implies local minimality in the ball.

For a real number $t$, put $t^\pm\coloneqq \max\{\pm t,0\}$.
For the continuous representative of a minimizer
we write
\begin{equation}\label{eq:phase-sets}
 \Omega_u^+\coloneqq \{u>0\},\qquad
 \Omega_u^-\coloneqq \{u<0\},\qquad Z_u\coloneqq \{u=0\}.
\end{equation}
We abbreviate $\Omega_u^\pm$ by $\Omega^\pm$ when the function is fixed. All boundaries and closures used below are relative to the ambient
domain $D$. Set
\begin{equation}\label{eq:boundary-strata}
 \begin{split}
  \Gamma_u^\pm&\coloneqq \partial\Omega_u^\pm\cap D,\qquad
  \Gamma_u\coloneqq \Gamma_u^+\cup\Gamma_u^-,\\
  \Gamma_u''&\coloneqq \Gamma_u^+\cap\Gamma_u^-,\qquad
  \Gamma_u'\coloneqq \Gamma_u\setminus\Gamma_u'',\qquad
  \Gamma_u^*\coloneqq \overline{\Gamma_u'}^{\,D}\cap\Gamma_u''.
 \end{split}
\end{equation}
The sets $\Gamma_u'$, $\Gamma_u''$ and $\Gamma_u^*$ are,
respectively, the one-phase, two-phase and branch sets. Since
$\Gamma_u''$ is relatively closed, the last expression equals
$\overline{\Gamma_u'}^{\,D}\cap\overline{\Gamma_u''}^{\,D}$.

We use $B_r(z)$ for an open ball, $B_r\coloneqq B_r(0)$,
$x=(x',x_n)$, $\Pi\coloneqq \{x_n=0\}$ and $B'_r\coloneqq B_r\cap\Pi$.
Lebesgue measure is denoted by $|E|$ and Hausdorff measure by $\HH^k$.
For $1\le p<\infty$ we distinguish the usual norm
$\|f\|_{L^p(E)}=(\int_E|f|^p)^{1/p}$ from its averaged version
on sets with $0<|E|<\infty$,
\[
 \|f\|_{\widetilde L^p(E)}
 \coloneqq \left(\frac1{|E|}\int_E|f|^p\right)^{1/p},
 \qquad 1\le p<\infty.
\]

\subsection{Planar profiles and translations}

Recall from \eqref{eq:canonical-slope-set} that the admissible slopes are
\[
 \mathcal S_\lambda=\{(\beta_+,0),(0,\beta_-)\}\cup
 \{(\sqrt{\beta_+^2+S},\sqrt{\beta_-^2+S}): S\ge0\}.
\]

For $(a_+,a_-)\in\mathcal S_\lambda$ and $|e|=1$ set
\begin{equation}\label{eq:planar-profile}
 p(x)=a_+(e\cdot x-c_+)^+-a_-(e\cdot x-c_-)^-.
\end{equation}
When both slopes are positive, the common excess of their
squares over the squared critical slopes is
\begin{equation}\label{eq:common-excess}
 S=a_+^2-\beta_+^2=a_-^2-\beta_-^2.
\end{equation}
In particular $S=0$ at the critical slopes. We also use $t=\sqrt S$
to parametrize the pairs of positive slopes in $\mathcal S_\lambda$.

We denote by $\TP$ the family of these profiles with the following
restrictions on the translations $c_\pm$. We require $c_-\le c_+$.
When both slopes are positive, the distance between the planes is
$c_+-c_-$. This distance must vanish if $S>0$ and may be positive
if $S=0$. Figure~\ref{fig:planar-profiles} illustrates these cases.
If one slope is zero, its translation has no effect and may be taken
equal to that of the other plane.
On either phase the signed gradient used in \eqref{eq:weighted-error}
and the gradient of the corresponding phase part satisfy
\[
 \nabla p=a_\pm e,\qquad
 \nabla p^\pm=\pm a_\pm e
 \quad\text{on }\Omega_p^\pm.
\]

\input{figures/02_planar_profiles}

\subsection{Weighted gradient errors and the critical minimum}

For a scalar profile $p$, the superscripts in $p^\pm$ denote its
positive and negative parts. The subscripts in $p_\pm=a_\pm e$
denote the two constant vectors used to approximate $\nabla u$.
In particular, on $\{p<0\}$ we have $\nabla p=p_-$ and
$\nabla p^-=-p_-$. We often denote the vectors by $\nu_\pm$.
In $M$ we omit $(r,z)$ when $(r,z)=(1,0)$ and write
$a_\pm$ for $a_\pm e_n$ when the direction is $e_n$.

\begin{definition}\label{def:comparison-class}
Let $d\ge0$ and let $\nu_\pm=a_\pm e$ be admissible gradients.
We write $u\in F(d,\nu_\pm,r,z)$ if $u$ minimizes on $B_r(z)$ and
$M(u,\nu_\pm,r,z)\le d$. We denote the union of these classes over
all admissible gradients by $F(d,r,z)$ and put $F(d)=F(d,1,0)$.
\end{definition}

The number $d$ bounds the error for the specified vectors.
They need not minimize $M$, and the bound need not be attained.
When the center $z$ is required to lie on a particular phase
boundary, we specify that boundary explicitly.

We call the slopes \emph{compatible with the phases of $u$} on
$B_r(z)$ if, for each sign,
\begin{equation}\label{ASWphasecompatible}
 \int_{B_r(z)}u^\pm\,dx>0\quad\Longrightarrow\quad a_\pm>0.
\end{equation}
Thus every phase present in the ball must have a positive slope.
This condition does not follow from a small error. For the positive
constant minimizer in Example~\ref{ASWconstantcounterexample},
for instance, zero error requires $a_+=0$.

In \eqref{eq:critical-minimum} we fix the slopes $\beta_\pm$ and
minimize over their common direction. To see that the minimum is
attained, suppose that
\[
 \int_{B_r(z)} |u|(1+|\nabla u|^2)\,dx<\infty.
\]
For every unit vector $\nu$, the integrand on either phase satisfies
\[
 u^\pm|\nabla u-\beta_\pm\nu|^2
 \le 2u^\pm\bigl(|\nabla u|^2+\beta_\pm^2\bigr).
\]
The right-hand side is integrable and independent of $\nu$. By
dominated convergence, $M(u,\beta_\pm\nu,r,z)$ is continuous in $\nu$
and hence attains its minimum on $\mathbb S^{n-1}$. In particular, if
$u\in F(d,\beta_\pm e,r,z)$, then
$\delta_{r,z}\le M(u,\beta_\pm e,r,z)\le d$.
When the ball is fixed we write $\delta\coloneqq \delta_{r,z}$ and divide by $\delta$ only when
$\delta>0$. Lemma~\ref{ASWfitcontract} treats the minimum when the
slopes also vary over $\mathcal S_\lambda$.

\subsection{Scaling}

Let $Q$ be orthogonal and $B_r(z)\subset D$. Set
\begin{equation}\label{eq:spatial-rescaling}
 u_{z,r,Q}(y)\coloneqq \frac{u(z+rQy)}r.
\end{equation}
We abbreviate $u_{r,z}\coloneqq u_{z,r,I}$, where $I$ is the identity.
Since
\[
 \begin{gathered}
 \nabla u_{z,r,Q}(y)=Q^T\nabla u(z+rQy),\\
 u_{z,r,Q}^\pm(y)=r^{-1}u^\pm(z+rQy),\qquad dx=r^n\,dy,
 \end{gathered}
\]
the change of variables in \eqref{eq:weighted-error} gives
\begin{equation}\label{eq:error-rescaling}
 M(u_{z,r,Q},Q^T\nu_\pm,1,0)
 =M(u,\nu_\pm,r,z).
\end{equation}
The parameters and energy transform as
\[
 \begin{gathered}
 (a_\pm,\lambda_\pm,e,c_\pm)
 \mapsto\left(a_\pm,\lambda_\pm,Q^Te,
             \frac{c_\pm-e\cdot z}{r}\right),\\
 J_{B_1}(u_{z,r,Q})=r^{-n}J_{B_r(z)}(u).
 \end{gathered}
\]
The same factor $r^{-n}$ multiplies the energy of every competitor.
Since the change of variables carries the competitors for $u$ on
$B_r(z)$ bijectively onto those for $u_{z,r,Q}$ on $B_1$, it
preserves minimality.

Amplitude scaling is different. For $c>0$, put $\widetilde u\coloneqq u/c$.
Competitors and traces correspond under division by $c$, and
\[
 J_D^{\lambda_\pm/c}(\widetilde u)
 =c^{-2}J_D^{\lambda_\pm}(u).
\]
The transformed weights and slopes are $\lambda_\pm/c$ and
$a_\pm/c$. The weight in \eqref{eq:weighted-error} contributes
$c^{-1}$ and the squared gradient error contributes $c^{-2}$, so
\begin{equation}\label{eq:amplitude-rescaling}
 M(u/c,\nu_\pm/c,r,z)=c^{-3/2}M(u,\nu_\pm,r,z).
\end{equation}

For an affine reference $a_\pm\ell_\pm$ and $d>0$,
\[
 \frac{u/c-(a_\pm/c)\ell_\pm}{c^{-3/2}d}
 =c^{1/2}\frac{u-a_\pm\ell_\pm}{d}.
\]
As $c\to\infty$, the weights $\lambda_\pm/c$ tend to zero and
compactness for fixed positive weights no longer applies. Spatial translations
preserve the variational problem; addition of a constant to $u$ does not.

For fixed vectors $\nu_\pm$ and $B_r(z)\subset B_R(w)$, positivity of the
integrands gives
\begin{equation}\label{eq:witness-restriction}
 M(u,\nu_\pm,r,z)
 \le \left(\frac Rr\right)^{(n+1)/2}M(u,\nu_\pm,R,w).
\end{equation}
This estimate uses the same vectors on both balls. They need not
minimize the error on the smaller ball.

\subsection{Affine errors and translations on the two phases}

Fix $d>0$, admissible gradients $a_\pm e$ and finite constants $c_\pm$.
On each phase $\Omega_u^\pm$ define the signed residual
\begin{equation}\label{eq:phasewise-residual}
 v^\pm(x)\coloneqq \frac{u(x)-a_\pm(e\cdot x-c_\pm)}d.
\end{equation}
Here the superscript indicates the phase. In particular $v^-$ may have
either sign. Differentiating within each open phase gives
$\nabla v^\pm=d^{-1}(\nabla u-a_\pm e)$. Consequently, on
the unit ball,
\begin{equation}\label{eq:broken-error-identity}
 \sum_{\sigma=\pm}\int_{\Omega_u^\sigma\cap B_1}
 u^\sigma|\nabla v^\sigma|^2
 =d^{-2}M(u,a_\pm e,1,0)^2\le1
\end{equation}
whenever $u\in F(d,a_\pm e,1,0)$. The inequality is an equality precisely when
\[
 d=M(u,a_\pm e,1,0).
\]

We first differentiate $v^\pm$ in $\Omega_u^\pm$. Its gradient
extended by zero is the vector field $\chi_{\Omega_u^\pm}\nabla v^\pm$.
Differentiating $\chi_{\Omega_u^\pm}v^\pm$ instead could introduce
a distribution supported on the phase boundary.

%% file: figures/02_planar_profiles.tex
\begin{figure}[htbp]
\centering
\begin{tikzpicture}[asw,x=1.02cm,y=.75cm]
\foreach \x/\title in {0/{Critical, separated},4.25/{Critical, touching},8.5/{Supercritical, touching}} {
 \begin{scope}[shift={(\x,0)}]
 \draw[axisline] (-1.7,0)--(1.7,0) node[right,note] {$t$};
 \draw[axisline] (0,-1.6)--(0,2.1);
 \node[note,anchor=east] at (-.10,1.9) {$p(t)$};
 \node at (0,-2.05) {\title};
 \end{scope}}
\draw[minusline] (-1.6,-.60)--(-.4,0);
\draw[joint] (-.4,0)--(.44,0);
\draw[plusline] (.44,0)--(1.37,1.86);
\foreach \s/\lab in {-.4/{c_-},.44/{c_+}}{
 \fill[aswInk] (\s,0) circle (1.3pt);
 \node[below] at (\s,-.13) {$\lab$};}
\node[text=aswRed] at (-1.20,-.94) {$\beta_-$};
\node[text=aswBlue] at (1.51,.85) {$\beta_+$};
\begin{scope}[shift={(4.25,0)}]
\draw[minusline] (-1.6,-.80)--(0,0);
\draw[plusline] (0,0)--(.93,1.86);
\node[text=aswRed] at (-1.09,-1.12) {$\beta_-$};
\node[text=aswBlue] at (1.13,.91) {$\beta_+$};
\end{scope}
\begin{scope}[shift={(8.5,0)}]
\draw[minusline] (-1.46,-1.46)--(0,0);
\draw[plusline] (0,0)--(.85,{.85*sqrt(4.75)});
\node[text=aswRed] at (-1.27,-.55) {$a_-$};
\node[text=aswBlue] at (1.13,.91) {$a_+$};
\end{scope}
\end{tikzpicture}
\caption{Planar profiles from \eqref{eq:planar-profile}, all drawn on the same axes with $\beta_+=2$ and $\beta_-=1/2$. In the first two panels $S=0$. The zero interval $[c_-,c_+]$ can have positive length or reduce to one point. In the last panel $S=3/4$, so $a_- = 1$, $a_+=\sqrt{19}/2$ and the translations must agree.}
\label{fig:planar-profiles}
\end{figure}
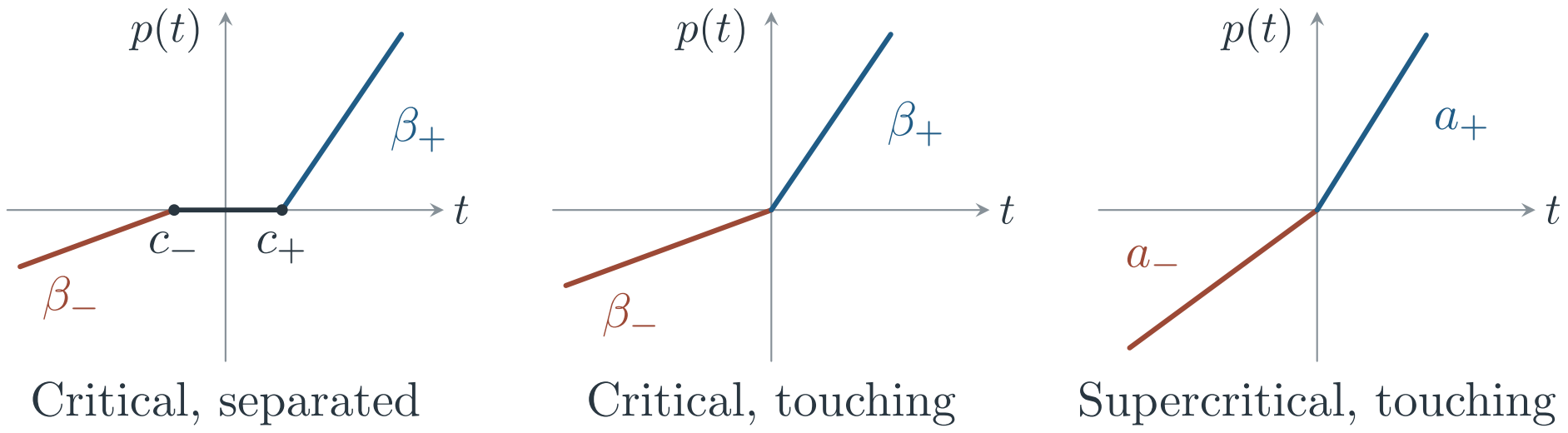

%% file: sections/03_foundations.tex
\subsection{Existence, nondegeneracy and an energy identity}

We recall the direct method for this energy
(see Alt, Caffarelli and Friedman \cite[Section~1]{ACF}).

\begin{lemma}\label{lem:existence}
For $f\in W^{1/2,2}(\partial B_1)$ the energy \eqref{eq:energy} attains its minimum among functions in $W^{1,2}(B_1)$ with Sobolev trace $f$.
\end{lemma}
\begin{proof} Choose an extension $F\in W^{1,2}(B_1)$ of $f$.
A minimizing sequence satisfies, by Poincar\'e's inequality,
\[
 \begin{gathered}
 u_j-F\in W^{1,2}_0(B_1),\qquad \sup_jJ_{B_1}(u_j)<\infty\\
 \Longrightarrow\quad\sup_j\|u_j\|_{W^{1,2}(B_1)}<\infty.
 \end{gathered}
\]
After extraction, weak compactness and the compact embedding into $L^2$ give
\[
 \begin{gathered}
 u_j\rightharpoonup u\text{ in }W^{1,2}(B_1),\qquad
 u-F\in W^{1,2}_0(B_1),\\
 u_j\to u\text{ in }L^2(B_1)\text{ and a.e.}
 \end{gathered}
\]
The function $V$ defined above is lower semicontinuous. In
particular, $V(0)=0\le\liminf_{t\to0}V(t)$.
Hence Fatou's lemma and weak lower semicontinuity give
\[
 J_{B_1}(u)\le\liminf_jJ_{B_1}(u_j)
 =\inf_{v-F\in W^{1,2}_0(B_1)}J_{B_1}(v).
\]\end{proof}

We give the basic estimates with their dependence on the two
penalties. For continuity we use the harmonic replacement argument
of Alt, Caffarelli and Friedman \cite[proof of Theorem~2.1]{ACF}.
The nondegeneracy estimate \eqref{ASWclearing} is the annular
comparison of Alt and Caffarelli \cite[Lemma~3.4]{AC}, applied to
each sign as in \cite[Theorem~3.1 and Remark~3.1]{ACF}. We use a
supremum in place of the boundary average and leave the opposite
phase unchanged.
\begin{lemma}\label{ASWbasicfacts}
Write $\Lambda\coloneqq \max\{\lambda_+,\lambda_-\}$ and
$A=\|u\|_{L^2(B_1)}$. A minimizer on $B_1$ has a continuous representative,
locally $C^\alpha$ for every $0<\alpha<1$, is harmonic in each phase,
and $u^+$ and $u^-$ are distributionally subharmonic. For compactly supported Lipschitz $\zeta$ in $B_1$,
\begin{equation}\label{ASWmultiplicative}
 \int\nabla u\cdot\nabla(\zeta u)=0.
\end{equation}
For $0<\alpha<1$, $\|u\|_{C^\alpha(B_{3/4})}\le C_{n,\alpha}(A+\Lambda)$.
There is $\varepsilon_n>0$ such that, for either sign and
$\overline{B_R(z)}\subset B_1$,
\begin{equation}\label{ASWclearing}
 \sup_{B_R(z)}u^\pm\le\varepsilon_n\lambda_\pm R
 \quad\Longrightarrow\quad u^\pm=0\ \hbox{in }B_{R/2}(z).
\end{equation}
\end{lemma}
\begin{proof} The competitors $(1+t\zeta)u$ preserve both phase sets
for sufficiently small positive and negative $t$; differentiation gives
\eqref{ASWmultiplicative}. With $\zeta=\eta^2$ and Cauchy's inequality,
\[
 \int\eta^2|\nabla u|^2\le4\int u^2|\nabla\eta|^2.
\]
If $h-u\in W^{1,2}_0(B_r(z))$ and $h$ is harmonic, orthogonality and
minimality give
\[
 \int_{B_r(z)}|\nabla(u-h)|^2\le2\Lambda^2|B_r|.
\]
The mean-value inequality for the subharmonic function $|\nabla h|^2$
therefore yields, for $0<\rho<r$,
\[
 \int_{B_\rho(z)}|\nabla u|^2
 \le2(\rho/r)^n\int_{B_r(z)}|\nabla u|^2+C_n\Lambda^2r^n.
\]
Fix $0<\alpha<1$ and choose
\[
 b=n-2+2\alpha<n,\qquad 0<\theta<\tfrac12,
 \qquad 2\theta^n\le\tfrac12\theta^b.
\]
For $z\in B_{3/4}$ set $E(r)\coloneqq r^{-b}\int_{B_r(z)}|\nabla u|^2$.
A cutoff supported in $B_{1/4}(z)$ gives $E(1/8)\le C_{n,\alpha}A^2$.
For $r\le1/8$ we have
\[
 E(\theta r)\le\tfrac12E(r)+C_{n,\alpha}\Lambda^2r^{2-2\alpha}.
\]
Iteration from $1/8$ bounds $E$ at the geometric radii.
For $\theta r\le\rho\le r$, inclusion of the balls gives
$E(\rho)\le\max\{1,\theta^{-b}\}E(r)$, also for
$b<0$ in dimension one. Consequently, for $0<\rho\le1/8$,
\[
 \int_{B_\rho(z)} |\nabla u|^2
 \le C_{n,\alpha}(A^2+\Lambda^2)\rho^{n-2+2\alpha}.
\]
By Cauchy--Schwarz,
$\int_{B_\rho(z)}|\nabla u|\le C_{n,\alpha}(A+\Lambda)\rho^{n-1+\alpha}$.
Morrey's theorem \cite[Theorem~7.19]{GT} now gives a representative
with oscillation at most $C_{n,\alpha}(A+\Lambda)\rho^\alpha$
on the smaller balls. Together with the bound $C_n A$ on the
absolute values of the averages at radius $1/8$, this proves the
claimed $C^\alpha$ estimate.
Other compact subsets admit the same argument with the initial radius
chosen according to their distance from $\partial B_1$.
Smooth variations compactly supported in either open phase preserve
the sign for small parameters and hence give harmonicity there.

For $w=u^+$ or $u^-$ let $h$ be harmonic in an interior ball with
boundary values $w$. Then $h\ge0$. For $\varepsilon>0$ the function
$(w-h-\varepsilon)^+$ is compactly supported in the positive set
of $w$ inside the ball. Testing harmonicity of $w-h$ there and
letting $\varepsilon\searrow0$ gives $w\le h$. Thus $w$ and
$|u|=u^++u^-$ are subharmonic. The mean-value inequality and
Cauchy--Schwarz give $\sup_{B_{7/8}}|u|\le C_nA$.

For \eqref{ASWclearing}, translate the center $z$ to the origin and put
$w\coloneqq u^+$, $M=\sup_{B_R}w$, $\rho=R/2$. The case $M=0$ is immediate.
Let $b=0$ on $B_\rho$, $\Delta b=0$ on the annulus, and $b=M$ on
$\partial B_R$. Solving $(r^{n-1}b')'=0$, also for $n=2$, gives
$0\le b'(\rho)\le C_nM/R$. Its zero extension is Lipschitz, so
$\min(w,b)-u^-$ is admissible. It preserves the negative phase and
the positive phase in the annulus, and removes the positive phase
in $B_\rho$. With $q=(w-b)^+$, the Dirichlet change on $\{w>b\}$ is
$-\nabla b\cdot\nabla q-\frac12|\nabla q|^2$; elsewhere in the
annulus it is zero. Minimality and omission of the last, nonpositive
term give
\[
 \begin{aligned}
 \frac12\int_{B_\rho}|\nabla w|^2+\lambda_+^2|\{w>0\}\cap B_\rho|
 &\le-\int_{B_R\setminus B_\rho}\nabla b\cdot\nabla q\\
 &\le \frac{C_nM}{R}\int_{\partial B_\rho}w.
 \end{aligned}
\]
Here $q$ has zero outer trace, and the inner outward normal of the
annulus is $-e_r$, which fixes the sign of the boundary term.
The divergence theorem for $xw/\rho$ in $B_\rho$ gives
\[
 \int_{\partial B_\rho}w
 \le\frac{nM}{\rho}|\{w>0\}\cap B_\rho|
       +\int_{B_\rho\cap\{w>0\}}|\nabla w|.
\]
Young's inequality consequently yields
\[
 \frac14\int_{B_\rho}|\nabla w|^2+\lambda_+^2|\{w>0\}\cap B_\rho|
 \le C_n(M/R)^2|\{w>0\}\cap B_\rho|.
\]
Choose $C_n\varepsilon_n^2<1$. The positive phase in $B_\rho$ has
measure zero, and continuity makes $w$ identically zero there.
For the negative phase use the competitor
$u^+-\min(u^-,b)$ and the coefficient $\lambda_-^2$; the same
expansion with $w=u^-$ proves the second assertion.\end{proof}

The following lower bound at a phase boundary is the direct
consequence of \eqref{ASWclearing} corresponding to
\cite[Corollary~3.2 and Remark~3.1]{ACF}.
\begin{lemma}\label{previousstep3NonDeg}
For a minimizer on $B_1$ there is $c_n>0$ such that, for either sign,
\[
 x^0\in\partial\Omega_u^\pm,\quad\overline{B_r(x^0)}\subset B_1
 \quad\Longrightarrow\quad
 \sup_{B_r(x^0)}u^\pm\ge c_n\lambda_\pm r.
\]
\end{lemma}
\begin{proof} Otherwise \eqref{ASWclearing}, with $c_n$ smaller
than the constant in that estimate, would make $u^\pm$ zero on
$B_{r/2}(x^0)$, contradicting the definition of a phase-boundary
point. The estimates for the two phases use their respective positive
penalties, without any ordering of those penalties.\end{proof}

\begin{lemma}[Completing the square in the energy]\label{ASWT18calibration}
Let $D$ be a bounded Lipschitz domain, let $|e|=1$, and take
positive slopes $a_\pm$ with
$a_\pm^2-\beta_\pm^2=S\ge0$ for both signs. For
$f\in W^{1,2}(D)$ use the a.e. phase sets $\Omega_f^+=\{f>0\}$,
$\Omega_f^-=\{f<0\}$, $Z_f=\{f=0\}$ and define
\[
 \begin{split}
 G(f)&\coloneqq a_+f^+-a_-f^-,\\
 E(f;D)&\coloneqq \sum_{\sigma=\pm}\int_{D\cap\Omega_f^\sigma}
                    |\nabla f-a_\sigma e|^2,\\
 \mathcal F(f;D)&\coloneqq E(f;D)+S|Z_f\cap D|.
 \end{split}
\]
Then
\begin{equation}\label{ASWT18identity}
 2J_D(f)=\mathcal F(f;D)-S|D|+2\int_D\partial_eG(f).
\end{equation}
In particular, on an equal-trace class in $W^{1,2}(D)$, minimizing
$J_D$ is equivalent to minimizing $\mathcal F(\cdot;D)$. Thus, if
$u$ minimizes near $\overline D$ and $v-u\in W^{1,2}_0(D)$, then
\begin{equation}\label{ASWT18calibratedcomparison}
 \mathcal F(u;D)\le\mathcal F(v;D).
\end{equation}
No phase or sign constraint on $v$ is imposed.
\end{lemma}
\begin{proof}
The Sobolev gradient vanishes a.e. on each fixed level set. Indeed,
on almost every coordinate line, absolute continuity and difference
quotients along density points of that set give derivative zero;
Fubini gives the assertion in $D$. Hence the chain rule gives
$\nabla G(f)=a_\pm\nabla f$ on $\Omega_f^\pm$ and zero on
$Z_f$. On $\Omega_f^\pm$,
\[
 |\nabla f|^2+\beta_\pm^2
 =|\nabla f-a_\pm e|^2+2a_\pm\partial_e f-S.
\]
On $Z_f$ both the energy density and $\partial_eG(f)$ vanish a.e.
Integration and $-|\{f\ne0\}\cap D|=-|D|+|Z_f\cap D|$ prove
\eqref{ASWT18identity}.

Write $L\coloneqq \max(a_+,a_-)$ and choose the bounded piecewise constant
slope $g$ of $G$. If $f_j\to f$ strongly in $W^{1,2}$, then along
every a.e. convergent subsequence
\[
 \begin{split}
 \|G(f_j)-G(f)\|_2&\le L\|f_j-f\|_2\longrightarrow0,\\
 \|\nabla G(f_j)-\nabla G(f)\|_2
 &\le L\|\nabla f_j-\nabla f\|_2
       +\|(g(f_j)-g(f))\nabla f\|_2\longrightarrow0.
 \end{split}
\]
The last limit is dominated convergence: $g(f_j)\to g(f)$ on
$\{f\ne0\}$ and $\nabla f=0$ a.e. on $Z_f$. The subsequence criterion
gives convergence for the full sequence. Smooth approximation and
continuity of the trace operator now give
\[
 \begin{gathered}
 \operatorname{Tr}G(f)=G(\operatorname{Tr}f),\\
 \operatorname{Tr}v=\operatorname{Tr}u
 \ \Longrightarrow\ G(v)-G(u)\in W^{1,2}_0(D)\\
 \Longrightarrow\quad \int_D\partial_e(G(v)-G(u))=0.
 \end{gathered}
\]
The last implication follows by $C_c^\infty(D)$ approximation, since
$D$ is bounded. The fluxes in \eqref{ASWT18identity} cancel, proving
the equivalence and \eqref{ASWT18calibratedcomparison}.
\end{proof}

For the half-plane minimizers see, for example,
\cite[Proposition~2.10]{Velichkov}. The slopes when the two phases
meet are the classical two-plane slopes of
\cite[Section~1.3, (TpS), and Lemma~2.2]{DSV2021}, with
$\beta_\pm$ in place of their $\lambda_\pm$.
We give a direct proof for the entire family \eqref{eq:planar-profile},
including separated planes. At a common interface we derive the jump condition by the domain
variation in the proof of \cite[Theorem~2.4]{ACF}. The preceding
identity gives sufficiency.
\begin{lemma}\label{structureofTP}
Among nonzero functions
\[
 a_+(e\cdot x-c_+)^+-a_-(e\cdot x-c_-)^-,
 \qquad a_\pm\ge0,\quad |e|=1,\quad c_-\le c_+,
\]
the global minimizers are precisely the elements of $\TP$. Up to rotations and translations they are:
\begin{enumerate}
\item\label{item1} $p=\sqrt2\lambda_+x_n^+$;
\item\label{item2} $p=-\sqrt2\lambda_-x_n^-$;
\item\label{item3} $p=\sqrt2\lambda_+x_n^+-\sqrt2\lambda_-(x_n+\gamma)^-$,
 with $\gamma>0$;
\item\label{item4} $p=a_+x_n^+-a_-x_n^-$, where
 $a_+^2-a_-^2=2(\lambda_+^2-\lambda_-^2)$ and
 $a_\pm\ge\sqrt2\lambda_\pm$.
\end{enumerate}
\end{lemma}
\begin{proof} First suppose the two phases meet. After a translation and a rotation,
their common interface is $\Pi=\{x_n=0\}$. To prove necessity, take
$\eta\in C_c^\infty(\R^n)$. On a ball containing its support use
$p_t=a_+(x_n-t\eta)^+-a_-(x_n-t\eta)^-$ for $|t|$ sufficiently small.
Since $1-t\partial_n\eta>0$, the moving interface has the unique
height $t\eta(x',0)+O(t^2)$, uniformly on the support. Integration
in $x_n$ gives the bulk variations $a_+^2\int_\Pi\eta$ and
$-a_-^2\int_\Pi\eta$; the moving boundaries contribute
$-(a_+^2/2+\lambda_+^2)\int_\Pi\eta$ and
$(a_-^2/2+\lambda_-^2)\int_\Pi\eta$. The root estimate and bounded
derivatives give an $o(t)$ remainder. Stationarity therefore yields
\[
0=\int_\Pi\eta\left[(a_+^2/2-\lambda_+^2)
                    -(a_-^2/2-\lambda_-^2)\right].
\]
If $\eta\ge0$ and $t\ge0$, the competitor
$a_+(x_n-t\eta)^+-a_-x_n^-$ moves the positive boundary upwards
and leaves the negative boundary fixed, so the phases remain disjoint. The same computation for the positive
phase alone gives
\begin{equation}\label{eq:opening-slope-bound}
 0\le (a_+^2/2-\lambda_+^2)\int_\Pi\eta.
\end{equation}
Moving only the negative boundary downwards by replacing $x_n^-$ with
$(-x_n-t\eta)^+$ gives the coefficient $a_-^2/2-\lambda_-^2$.
Consequently both coefficients are equal and nonnegative. At an isolated
interface, choose the support of $\eta$ away from the other phase and
translate the interface to $\Pi$. Both signs of the displacement are
admissible, so the active coefficient is zero. This yields exactly the
listed slopes, including separated profiles and profiles with only one phase.

For sufficiency, take any ball $D$ and any $v-p\in W^{1,2}_0(D)$.
For items \ref{item1}--\ref{item3}, apply Lemma \ref{ASWT18calibration}
with $a_\pm=\beta_\pm$ and $S=0$, even if one of the phases of $p$
is empty. On every nonempty phase of $p$ its signed gradient is
$a_\pm e$, so $E(p;D)=0$; the opening has no cost since $S=0$.
For item \ref{item4}, use the two slopes of $p$ and their common
$S\ge0$. The signed gradients again give $E(p;D)=0$, and the zero set
is contained in a hyperplane, hence has zero $n$-dimensional measure.
Thus in all cases $\mathcal F(p;D)=0\le\mathcal F(v;D)$. The exact
flux cancellation in \eqref{ASWT18identity} proves $J_D(p)\le J_D(v)$
without restricting the signs of the competitor. Rotations and
translations preserve the comparison.
\end{proof}

\begin{remark}\label{ASWdimensionone}
In dimension one the following elementary argument gives the interior Lipschitz bound and planar blow-ups. On an interval the restriction of $u$ to each component of $\{u\ne0\}$ is affine, by phase harmonicity. Such a component
cannot have both endpoints in the interval: continuity would give
zero values at both ends, contradicting its nonzero affine value.
There are consequently at most two components, each reaching an
endpoint of the interval. If a component meets $(-1/2,1/2)$, it
contains a segment of fixed length toward one endpoint of $(-1,1)$.
For an affine function $at+b$ on a segment of length $\ell$,
$\int(at+b)^2\,dt\ge a^2\ell^3/12$, by minimizing over $b$.
Thus its slope is bounded by $C\|u\|_{L^2(-1,1)}$. This proves
the interior Lipschitz estimate. At any free-boundary point the
function is exactly affine or zero on each side in a sufficiently
small interval. Two nonzero rays of the same sign are impossible.
Indeed, on a short interval about the zero the affine interpolant
of the endpoint values has that strict sign throughout. It preserves
the potential almost everywhere and strictly decreases the Dirichlet
energy, since the original function is not affine across the zero.
With opposite signs or one missing ray, every centered blow-up is
therefore planar. The profile minimizes on every bounded interval
by rescaling this exact local description, so its slopes are as in
Lemma \ref{structureofTP}.
A global minimizer with a two-phase point is likewise affine on
the two entire rays. These observations also cover the
one-dimensional cases of the tangent-ball and global-contact
arguments below.
\end{remark}

\subsection{Interior Lipschitz bounds and compactness}
We first give the estimate for a single subharmonic function
used in the ACF formula. We follow Petrosyan, Shahgholian and
Uraltseva \cite[estimate preceding Theorem~2.8]{PSU}, truncating
the kernel at the origin. If $n\ge2$ and $h$ is continuous,
nonnegative, locally $W^{1,2}$ and subharmonic on $B_1$, then
\begin{equation}\label{PrelEstForMonFunc}
 \int_{B_{1/2}}|x|^{2-n}|\nabla h|^2\le C_n\int_{B_1}h^2.
\end{equation}
For $n\ge3$, fix a nonnegative $\eta\in C_c^\infty(B_1)$ equal to
one on $B_{1/2}$. Put $k\coloneqq |x|^{2-n}$ and
$\varphi_\varepsilon=\eta\min\{k,\varepsilon^{2-n}\}$ for
$0<\varepsilon<1/2$. The radial derivative jumps from zero to
$(2-n)\varepsilon^{1-n}$ at $\varepsilon$. Since $k$ is harmonic
away from zero, distributionally
\[
 \Delta\varphi_\varepsilon
 =(2-n)\varepsilon^{1-n}\HH^{n-1}\lfloor\partial B_\varepsilon
   +(2\nabla\eta\cdot\nabla k+k\Delta\eta)\,dx .
\]
The density of the absolutely continuous term is supported in the cutoff annulus and bounded by $C_n$
for a fixed dimensional cutoff. Testing $\Delta h\ge0$ against $h$
times a nonnegative smooth test gives $\Delta(h^2/2)\ge|\nabla h|^2$.
Consequently
\[
 \int\varphi_\varepsilon|\nabla h|^2
 \le \tfrac12\int h^2\,d(\Delta\varphi_\varepsilon).
\]
Indeed one can first mollify $\varphi_\varepsilon$ and then pass
to the limit by continuity of $h$ on the compact support.
Discard the nonpositive surface term and let $\varepsilon\searrow0$
using monotone convergence on $B_{1/2}$.
For $n=2$, choose a cutoff $\eta$ equal to one on $B_{1/2}$ and supported in $B_1$ with $|\nabla\eta|\le C_n$. Testing subharmonicity with the nonnegative function $\eta^2 h$ gives
$\int\eta^2|\nabla h|^2\le -2\int\eta h\nabla h\cdot\nabla\eta$, hence $\int\eta^2|\nabla h|^2\le4\int h^2|\nabla\eta|^2$ by Cauchy's inequality. These arguments prove
\eqref{PrelEstForMonFunc} in both cases.

Here is the form of the Alt--Caffarelli--Friedman monotonicity
formula \cite[Lemma~5.1]{ACF} that we need, including its equality
case \cite[Theorems~2.4 and~2.9]{PSU}.
\begin{lemma}\label{ACF}
Let $n\ge2$ and $h_i\in C(B_R)\cap W^{1,2}_{\rm loc}(B_R)$ be
nonnegative, with $\Delta h_i\ge0$ distributionally, $h_1h_2=0$,
and $h_i(0)=0$. Then
\[
 \Psi(r,h_1,h_2)=r^{-4}
 \left(\int_{B_r}|x|^{2-n}|\nabla h_1|^2\,dx\right)
 \left(\int_{B_r}|x|^{2-n}|\nabla h_2|^2\,dx\right)
\]
is finite and nondecreasing for $0<r<R$. If it has equal values at
$0<r_1<r_2<R$, then in $B_{r_2}$ either one function is zero, or
$h_1=a(x\cdot e)^+$ and $h_2=b(x\cdot e)^-$ for a unit vector $e$
and $a,b>0$.
\end{lemma}
\begin{proof}
For every $r<R$, rescale \eqref{PrelEstForMonFunc}
on $B_r$ to control the integrals on $B_{r/2}$. On
$B_r\setminus B_{r/2}$ the weight is bounded and local Sobolev
integrability suffices. Thus $\Psi(r)$ is finite. After rescaling to
$B_1$, its monotonicity follows from the Alt--Caffarelli--Friedman
formula \cite{ACF}, as stated in \cite[Theorem 2.4]{PSU}.

If $\Psi(r_2)=0$, then for some $i$,
\[
 \int_{B_{r_2}}|x|^{2-n}|\nabla h_i|^2=0,
 \qquad h_i(0)=0\quad\Longrightarrow\quad h_i=0\text{ on }B_{r_2}.
\]
Otherwise the positive equality case of
\cite[Theorem 2.9]{PSU} at $r_1/R,r_2/R$ gives the stated pair of
linear half-space profiles on all of $B_{r_2}$ after rescaling.
For later use we record the scaling identity
\begin{equation}\label{eq:acf-scaling}
 \Psi(sr,h_1,h_2)
 =\Psi\bigl(s,h_1(r\,\cdot)/r,h_2(r\,\cdot)/r\bigr),
 \qquad sr<R.
\end{equation}
This identity follows by change of variables in both integrals. For $n=2$ the weight is $1$.
\end{proof}

For Lipschitz regularity see Alt, Caffarelli and Friedman
\cite[Theorem~5.3]{ACF} and, for the functional with two positive
penalties, De Philippis, Spolaor and Velichkov
\cite[Proposition~2.1]{DSV2021}. We give the proof to specify
the dependence on the $L^2$ norm and on the ratio of the weights.
We adapt one step of the blow-up argument of Caffarelli, Karp
and Shahgholian \cite[proof of Lemma~3.2, pp.~275--277]{CKS},
already credited in our original manuscript. To prove quadratic
growth, they use ACF monotonicity for $(D_e u)^\pm$ to rule out
a nonzero harmonic limit after rescaling. Here we prove linear
growth by applying the formula to the two parts of the minimizer
itself. We use no growth estimate from that paper.

\begin{proposition}\label{LipProp}
Every minimizer on $B_1$, with the standing assumption
$\lambda_+\ge\lambda_->0$, satisfies
\[
 \|u\|_{C^{0,1}(B_{1/2})}\le C\|u\|_{L^2(B_1)},
 \qquad C=C(n,\lambda_+/\lambda_-).
\]
The corresponding estimate holds on every $B_\theta$, $\theta<1$,
with additional dependence on $1-\theta$.
\end{proposition}
\begin{proof} Dimension one was treated in Remark
\ref{ASWdimensionone}; assume $n\ge2$. We give the blow-up argument,
including its normalization.
Put $A\coloneqq\|u\|_{L^2(B_1)}$. If $A=0$, then $u=0$ and the estimate holds. If $\Gamma_u\cap B_{3/4}$ is empty,
continuity implies that $u$ is harmonic or zero throughout $B_{3/4}$.
The Poisson formula, differentiated on a smaller concentric ball, gives
the assertion from $\sup_{B_{7/8}}|u|\le C_nA$.
Otherwise choose $z\in\Gamma_u\cap B_{3/4}$. At least one phase has
a boundary point there. Applying \eqref{ASWclearing} on $B_{1/16}(z)$
and using the same supremum bound shows $A\ge c_n\lambda_-$.
Consequently $w=u/A$ has $L^2$ norm $1$ and minimizes the same type
of functional with coefficients $\ell_\pm=\lambda_\pm/A$ bounded by
$C_n\lambda_+/\lambda_-$. Lemma \ref{ASWbasicfacts} gives a uniform
interior H\"older bound for this normalized family.

We claim that $\sup_{B_r(z)}|w|\le Cr$ for
$z\in\Gamma_w\cap B_{5/8}$ and $0<r\le r_0=1/16$.
If no uniform $C$ exists, choose $q_j\to\infty$, normalized minimizers
$w_j$, centers $z_j$, and the largest radius $r_j\le r_0$ at which
\begin{equation}\label{eq:last-crossing-radius}
 S_j(r_j)=q_jr_j,
 \qquad S_j(t)=\sup_{B_t(z_j)}|w_j|.
\end{equation}
Such a crossing exists by continuity of $S_j$ and the uniform bound
at $r_0$, after choosing $w_j,z_j$ with $S_j(t)/t>q_j$ at some scale.
The uniform $C^{1/2}$ estimate gives
\begin{equation}\label{eq:crossing-radius-decay}
 q_jr_j\le C r_j^{1/2},\qquad r_j\le Cq_j^{-2}\longrightarrow0,
\end{equation}
and the maximality of the chosen radius gives exactly
\begin{equation}\label{eq:growth-after-last-crossing}
 S_j(t)\le q_jt\quad(r_j\le t\le r_0).
\end{equation}
Set
\begin{equation}\label{eq:crossing-rescaling}
 v_j(x)\coloneqq \frac{w_j(z_j+r_jx)}{q_jr_j}.
\end{equation}
It minimizes, on expanding balls, the functional
\begin{equation}\label{eq:rescaled-penalties}
 \int\left(\tfrac12|\nabla v|^2
 +q_j^{-2}\ell_{j,+}^2\chi_{\{v>0\}}
 +q_j^{-2}\ell_{j,-}^2\chi_{\{v<0\}}\right).
\end{equation}
For each fixed $R\ge1$, \eqref{eq:growth-after-last-crossing} bounds
$\sup_{B_R}|v_j|$ by $R$. The cutoff and H\"older estimates of
Lemma \ref{ASWbasicfacts} therefore give a subsequence converging
locally uniformly and weakly in $W^{1,2}_{\rm loc}$ to $v$.
On any fixed ball, the harmonic replacement $h_j$ of $v_j$ satisfies
$\int|\nabla(v_j-h_j)|^2\le Cq_j^{-2}$; Poincar\'e's inequality
also gives $v_j-h_j\to0$ in $L^2$. Hence $v$ is harmonic, by testing
against compactly supported smooth functions. Moreover
\begin{equation}\label{SupVisOne}
 v(0)=0,\qquad \sup_{B_1}|v|=1,
\end{equation}
and
\begin{equation}\label{eq:entire-linear-bound}
 \sup_{B_R}|v|\le R\quad(R\ge1).
\end{equation}
For fixed $x$ and arbitrarily large $R$, differentiating the Poisson
formula twice gives
\[
 |D^2v(x)|\le C_nR^{-2}\sup_{B_R(x)}|v|\le C_n/R.
\]
Thus $v(x)=\eta\cdot x$, with $|\eta|=1$.

Applied after translation and a fixed-radius rescaling, \eqref{PrelEstForMonFunc} bounds
$\Psi(r_0,w_j(z_j+\cdot)^+,w_j(z_j+\cdot)^-)$ uniformly.
Monotonicity and \eqref{eq:acf-scaling} imply
\[
 \Psi(1,v_j^+,v_j^-)\le Cq_j^{-4}\longrightarrow0.
\]
The phase parts converge weakly in $W^{1,2}$ on compact sets, with their weak limits identified by local uniform convergence.
Weak lower semicontinuity first with the kernel truncated and then
monotone convergence imply $\Psi(1,v^+,v^-)=0$. This contradicts
$v=\eta\cdot x$, since each weighted integral then equals
$|\mathbb S^{n-1}|/4>0$. The claimed linear growth follows.

Returning to $u$, we obtain, whenever the distance below is small,
\begin{equation}\label{LipschitzGrowth}
 |u(x)|\le CA\,\operatorname{dist}(x,\Gamma_u),\qquad x\in B_{1/2}.
\end{equation}
For $x\in B_{1/2}$ in a phase, let $d=\dist(x,\Gamma_u)$.
If $0<d\le r_0/2$, a nearest boundary point $z\in B_{5/8}$ exists,
and the Poisson derivative estimate and linear growth give
\[
 B_{d/2}(x)\subset B_{3d/2}(z),\qquad
 |\nabla u(x)|\le\frac{C_n}{d}\sup_{B_{d/2}(x)}|u|
 \le\frac{C_n}{d}\,CAd\le C'A.
\]
If $d>r_0/2$, including absence of a free boundary, the fixed
harmonic ball $B_{r_0/4}(x)$ and the supremum bound give the same estimate.
On $\{u=0\}$ the Sobolev gradient vanishes a.e.; hence the gradient
bound holds a.e. throughout $B_{1/2}$ and proves Lipschitz continuity.
Repeating this argument with nested balls inside $B_1$ proves the
stated interior version. In particular it also justifies
\begin{equation}\label{IsC1alpha}
 \|u\|_{C^\alpha(B_{3/4})}\le C_\alpha A,
\end{equation}
and
\begin{equation}\label{DerIsBMOGiusti}
 \|\nabla u\|_{BMO(B_{3/4})}\le CA.
\end{equation}
The $L^\infty$ bound controls both the mean oscillation of $\nabla u$
and the absolute value of its mean. \end{proof}

For compactness under blow-up we follow the arguments of
Alt and Caffarelli \cite[Section~5, in particular Lemma~5.4]{AC}
and Alt, Caffarelli and Friedman \cite[Lemmas~6.1 and~6.2]{ACF}.
We state the result for an arbitrary locally $L^2$-bounded
sequence with fixed positive penalties. We include the argument
for both signs, since we need convergence of the two phase
indicators separately.
\begin{lemma}\label{ASWcompactness}
Let $u_j$ be minimizers for the fixed positive coefficients
$\lambda_\pm$ on an open set $D$, with locally bounded $L^2$ norms.
A subsequence converges locally uniformly and strongly in
$W^{1,2}_{\rm loc}$ to a minimizer $u$. Moreover
$\chi_{\{\pm u_j>0\}}\to\chi_{\{\pm u>0\}}$ in $L^1_{\rm loc}$,
the gradients of the positive and negative parts converge strongly locally in $L^2$, and each phase boundary converges locally in the Hausdorff sense:
for every compact $K\subset D$ and $\varepsilon>0$, eventually
\[
 \Gamma_{u_j}^\pm\cap K\subset N_\varepsilon(\Gamma_u^\pm),
 \qquad \Gamma_u^\pm\cap K\subset N_\varepsilon(\Gamma_{u_j}^\pm),
\]
where $N_\varepsilon$ denotes the open $\varepsilon$-neighborhood
and $N_\varepsilon(\emptyset)=\emptyset$. On compact subsets of $\{u>0\}$ or $\{u<0\}$, $u_j$ and all
its derivatives converge uniformly to the corresponding limits.
\end{lemma}
\begin{proof} Proposition \ref{LipProp}, rescaled on interior balls,
gives locally uniform Lipschitz bounds. Arzel\`a--Ascoli and weak
Sobolev compactness give the asserted uniform and weak limits.
Distributional convergence preserves subharmonicity of the phase
parts. On compact subsets of a limiting phase the approximants have
that sign and are harmonic. The limit is also harmonic in the
interior of its zero set. Thus the positive Laplacian measures of
$u^\pm$ are supported on $\{u=0\}$ and are annihilated by $u$.
Mollification of compactly supported Lipschitz tests, uniformly and
strongly in $W^{1,2}$, proves \eqref{ASWmultiplicative} for the limit.
For $\zeta\in C_c^1(D)$ it follows that
\[
 \int\zeta|\nabla u_j|^2
 =-\int u_j\nabla u_j\cdot\nabla\zeta
 \longrightarrow-\int u\nabla u\cdot\nabla\zeta
 =\int\zeta|\nabla u|^2.
\]
For a nonnegative cutoff equal to one on a compact subdomain,
weak convergence and convergence of the weighted norms give strong
$W^{1,2}$ convergence there.

Fix $\overline{B_R}\subset D$, and choose $\eta=1$ on $B_{R-\varepsilon}$,
$\eta=0$ near $\partial B_R$. The competitor
$\eta u+(1-\eta)u_j$ has Dirichlet energy converging to that of $u$.
Minimality, strong gradient convergence, and $0\le V\le\Lambda^2$ give
\[
 \limsup_j\int_{B_R}V(u_j)
 \le\int_{B_{R-\varepsilon}}V(u)
       +\Lambda^2|B_R\setminus B_{R-\varepsilon}|.
\]
Letting $\varepsilon\searrow0$ and using Fatou gives
$\int_{B_R}V(u_j)\to\int_{B_R}V(u)$. Signs converge pointwise on
$\{u\ne0\}$. Subtracting the integrals on that set, where dominated
convergence applies, gives
\[
 \min(\lambda_+^2,\lambda_-^2)
   |\{u_j\ne0\}\cap\{u=0\}\cap B_R|
 \le\int_{B_R\cap\{u=0\}}V(u_j)\longrightarrow0.
\]
Thus both indicators converge in $L^1$. For the phase gradients use
\[
 \|\chi_{\Omega_{u_j}^\sigma}\nabla u_j-\chi_{\Omega_u^\sigma}\nabla u\|_2
 \le \|\nabla u_j-\nabla u\|_2
    +\|\nabla u\|_\infty\|\chi_{\Omega_{u_j}^\sigma}-\chi_{\Omega_u^\sigma}\|_2
\]
on each compact interior region, with the appropriate minus sign for $\nabla u^-$.

Now take any open $O\Subset D$ and $v-u\in W^{1,2}_0(O)$,
extending the difference by zero. Cover $\overline O$ by finitely
many balls with union $G\Subset D$. For small $\varepsilon>0$ put
$G_\varepsilon\coloneqq N_\varepsilon(G)\Subset D$ and choose
$\eta_\varepsilon\in C_c^\infty(G_\varepsilon)$ equal to one
on $\overline G$. Compare $u_j$ on $G_\varepsilon$ with
\[
 v_j=u_j+\eta_\varepsilon(v-u_j).
\]
This competitor equals $v$ on $G$. On $G_\varepsilon\setminus G$
we have $v=u$ with equal gradients a.e., so at fixed $\varepsilon$
the strong local convergence makes the difference of the two
Dirichlet energies on the collar tend to zero. The potential
difference there is bounded above by $\Lambda^2$ times its volume.
Minimality and lower semicontinuity on $G$ give
\[
 J_G(u)\le\liminf_j J_G(u_j)
          \le J_G(v)+\Lambda^2|G_\varepsilon\setminus G|.
\]
Since $\partial G$ lies in finitely many spheres, the last term
tends to zero as $\varepsilon\searrow0$. Cancellation on
$G\setminus O$ gives $J_O(u)\le J_O(v)$ even if $|\partial O|>0$.
This comparison also applies with only the positive penalty, given
local strong convergence. In that case the preceding potential
argument controls only the positive indicator.

If phase-boundary points of $u_j$ converge to $x$ outside the
corresponding phase boundary of $u$, either $u$ has a strict sign
near $x$, or that phase vanishes on a ball about $x$.
Uniform convergence excludes the former; \eqref{ASWclearing}
excludes the latter. Conversely, if a ball about a phase-boundary
point of $u$ contains no corresponding boundary for a subsequence,
that phase of $u_j$ is either identically zero or positive harmonic
throughout the ball. Positivity somewhere of the limit excludes the
first alternative; the strong minimum principle at its zero excludes
the second. Compactness of $K$ makes the resulting two inclusions uniform on $K$ (take convergent subsequences of any violating points). Finally, on each compact subset of a nonzero limiting phase the functions are eventually harmonic on a fixed open neighborhood of that compact set, and the differentiated Poisson formula gives convergence of derivatives of every order.\end{proof}

We record the whole-ball consequence of this compactness argument
for phase indicators (cf.\ \cite[Lemma~6.1]{ACF} for blow-ups).
No convergence of the boundary traces is needed in the last step.
\begin{lemma}\label{previousstep3ConvergenceofCHI}
If $u_j$ are minimizers for the same positive coefficients on
$B_1$ and $u_j\to u_0$ strongly in $W^{1,2}(B_1)$, then
$\chi_{\{\pm u_j>0\}}\to\chi_{\{\pm u_0>0\}}$ strongly in
$L^1(B_1)$, for both signs.
\end{lemma}
\begin{proof} The norms are bounded, so Lemma \ref{ASWcompactness}
gives the assertion on each $B_{1-\varepsilon}$ along every
subsequence after further extraction. The locally uniform limit must
equal the given $L^2$ limit $u_0$. Thus the entire sequence of indicators
converges locally in $L^1$: a subsequence with its $L^1$ distance
bounded below would contradict that extraction. Finally
\[
 \|\chi_{\{\pm u_j>0\}}-\chi_{\{\pm u_0>0\}}\|_{L^1(B_1)}
 \le\|\chi_{\{\pm u_j>0\}}-\chi_{\{\pm u_0>0\}}\|_{L^1(B_{1-\varepsilon})}
      +|B_1\setminus B_{1-\varepsilon}|.
\]
Let $j\to\infty$ and then $\varepsilon\searrow0$. \end{proof}

\subsection{Minimizing the weighted gradient error}
\begin{lemma}\label{ASWfitcontract}
On $B_1$ put
\[
 \begin{gathered}
 m_\pm\coloneqq \int u^\pm,\qquad
 E_\pm\coloneqq \int u^\pm|\nabla u|^2,\qquad
 B_\pm\coloneqq \int u^\pm\nabla u,\\
 m\coloneqq m_++m_-,\qquad E\coloneqq E_++E_-.
 \end{gathered}
\]
The numbers $m_\pm$ are the weighted masses of the two phases, and
$B_\pm$ are their weighted gradient integrals. Suppose $m,E<\infty$.
The weighted error $M$ attains its minimum over $\mathcal S_\lambda\times\mathbb S^{n-1}$, and also with a prescribed direction.
The same is true if the additional restriction
\eqref{ASWphasecompatible} is imposed. If $m>0$, every minimizing
pair in any of these classes satisfies
\begin{equation}\label{ASWfitbound}
 \max(a_+,a_-)\le 2\sqrt{E/m}+2\beta_+.
\end{equation}
For any $a_\pm e$ with $M\le d$ and $|\nabla u|\le L$, the following
bound holds on each phase whose weighted mass $m_\pm$ is positive:
\begin{equation}\label{ASWwitnessbound}
 a_\pm\le L+d/\sqrt{m_\pm}.
\end{equation}
The minimizing gradients need not be unique. For gradients chosen
only to satisfy $M\le d$, the last bound deteriorates as the
corresponding mass tends to zero.
\end{lemma}
\begin{proof} Cauchy--Schwarz gives
$|B_\pm|\le\sqrt{m_\pm E_\pm}$ and the exact formula is
\begin{equation}\label{ASWmomentformula}
 M(u,a_\pm e)^2=E+m_+a_+^2+m_-a_-^2
             -2e\cdot(a_+B_++a_-B_-).
\end{equation}
It is continuous in the parameters. In the weighted product $L^2$
space, the reverse triangle inequality gives
\[
 M(u,a_\pm e)\ge
       \sqrt{m_+a_+^2+m_-a_-^2}-\sqrt E.
\]
On the branch $a_\pm=\sqrt{\beta_\pm^2+t^2}$,
\[
 t\sqrt m\le\sqrt{m_+a_+^2+m_-a_-^2}\le M+\sqrt E.
\]
Thus sublevel sets have bounded $t$ when $m>0$.
The other two slope pairs are isolated, and the direction sphere
is compact. Since $\beta_\pm>0$, imposing \eqref{ASWphasecompatible}
can exclude only isolated one-phase slope pairs. The remaining set is
closed and contains the critical pair $(\beta_+,\beta_-)$. This proves
attainment for $m>0$.
Comparison with the critical pair in any permitted direction gives
\[
 \begin{gathered}
 \min M\le\sqrt E+\beta_+\sqrt m,\qquad
 t\sqrt m\le2\sqrt E+\beta_+\sqrt m,\\
 a_\pm\le t+\beta_+\le2\sqrt{E/m}+2\beta_+.
 \end{gathered}
\]
This proves \eqref{ASWfitbound} when both slopes are positive. The one-phase
pairs satisfy the same bound. If $m=0$, $u=0$ a.e.; every fit has zero error and there is no bound on its slopes.
For \eqref{ASWwitnessbound} apply the reverse triangle inequality
in each phase with positive mass to get
$a_\pm\sqrt{m_\pm}\le\sqrt{E_\pm}+d
\le L\sqrt{m_\pm}+d$.
If $u\in F(d,a_\pm e,1,0)$, the required finiteness of $E$
follows from
$E\le2M^2+2(m_+a_+^2+m_-a_-^2)$ for these slopes.
For a critical
positive half-plane, both $(\beta_+,0)$ and $(\beta_+,\beta_-)$
are minimizing pairs in its direction. Thus even phase-compatible
fits need not be unique.\end{proof}

The same formula gives compactness of the minimizing slopes and directions.
On a fixed interior ball, suppose the values of $u_j$ are uniformly
bounded, $u_j\to u$ uniformly and strongly in $W^{1,2}$, and
$m(u)>0$, with fixed weights. Then minimizers of the
minimization of $M$ over all admissible gradients have convergent subsequences, and each
limit is a minimizing fit for $u$ (rescale the ball to $B_1$ if needed).
Indeed $m_{j,\pm}\to m_\pm$, and
\[
 |E_{j,\pm}-E_\pm|
 \le \|u_j^\pm-u^\pm\|_\infty\|\nabla u_j\|_2^2
 +\|u^\pm\|_\infty\big\||\nabla u_j|^2-|\nabla u|^2\big\|_1
 \longrightarrow0.
\]
The analogous estimate with one gradient proves convergence of
$B_{j,\pm}$. Formula \eqref{ASWfitbound} bounds the slopes;
\eqref{ASWmomentformula} passes both the minimizing value and its
comparison with every fixed competitor to the limit. This gives
subsequential convergence only, without a rate or a continuous
choice of minimizing parameters. A restriction depending on which
phases are present must be checked separately when a phase vanishes.

\begin{lemma}\label{ASWoffsetcontract}
Fix nonnegative slopes $a_\pm$, a unit direction $e$, a measurable fitting region $D\subset B_1$, and $u\in L^2(D)$; write $D_\pm\coloneqq D\cap\Omega_u^\pm$. For each nonzero weight
$w_\pm=a_\pm^2|D_\pm|$ set
\begin{equation}\label{eq:independent-offset}
 d_\pm\coloneqq \frac1{|D_\pm|}
              \int_{D_\pm}(e\cdot x-u/a_\pm).
\end{equation}
The sum of the squared affine approximation errors on the two phases has the form
\begin{equation}\label{ASWoffsetquadratic}
 \sum_{\sigma=\pm}\int_{D_\sigma}
       |u-a_\sigma(e\cdot x-c_\sigma)|^2
 =C_0+\sum_{\substack{\sigma=\pm\\ w_\sigma>0}}w_\sigma(c_\sigma-d_\sigma)^2.
\end{equation}
Thus the independent minimizing translations are $c_\pm=d_\pm$ on
the nonzero terms. If $(a_+,a_-)\in\mathcal S_\lambda$ and both quadratic weights are positive, put
$\overline d\coloneqq (w_+d_++w_-d_-)/(w_++w_-)$.
When both slopes are positive and $t>0$, the minimizing translations are both $\overline d$.
At the critical pair $t=0$ they are $d_-,d_+$ if $d_-\le d_+$, and are both
$\overline d$ otherwise. If just one quadratic weight vanishes, the value error is independent
of the corresponding translation. Choosing both translations equal
to the mean for the other phase always meets the constraint.
If both weights vanish, all admissible translations give the same error.
\end{lemma}
\begin{proof} Subtract the average of $e\cdot x-u/a_\pm$
on each phase. For $w_\pm>0$ the centered term has integral zero, and square completion gives
\begin{equation}\label{eq:offset-quadratic}
\begin{split}
 &\int_{D_\pm}|u-a_\pm(e\cdot x-c_\pm)|^2\\
 &\quad=\int_{D_\pm}|u-a_\pm(e\cdot x-d_\pm)|^2
       +w_\pm(c_\pm-d_\pm)^2.
\end{split}
\end{equation}
Summing proves \eqref{ASWoffsetquadratic}. When $a_\pm=0$ the
error is $u$ on that phase and is independent of the translation; when
$|D_\pm|=0$ there is no term. No division is made in either case.
With both weights positive, strict convexity and coercivity give
attainment on the closed admissible set in \eqref{eq:planar-profile}.
On its diagonal, differentiation gives $\overline d$. Under the order
constraint, the unconstrained pair is minimizing if ordered; otherwise
an interior minimum is impossible and the minimizer lies on the
diagonal. With one positive weight, set both translations equal to its
independent minimizer, which is feasible for every choice of admissible slopes.
With no positive weights the objective is constant. Finally, division
by $d^2$ gives the normalized residual error for $d>0$.\end{proof}

Figure~\ref{fig:translations} illustrates the case $d_->d_+$.
The common value $\overline d$ depends on the two quadratic weights.
\input{figures/09_translations}

\begin{example}[A common shift near the critical slopes.] The requirement that both phases have the same shift can remain restrictive even when the slopes approach their critical values from above.
For $0<h<1/2$ let
\[
 u_h=\beta_+(x_n-h)^+-\beta_-(x_n+h)^-.
\]
This is a minimizing critical profile. Choose $t_j>0$ tending to zero
and $a_{\pm,j}=\sqrt{\beta_\pm^2+t_j^2}$ in direction $e_n$.
For these admissible slopes we have
\[
 M(u_h,a_{\pm,j})^2
   =\sum_{\sigma=\pm} m_\sigma(a_{\sigma,j}-\beta_\sigma)^2
   =O(t_j^4)\longrightarrow0.
\]
Their two comparison planes must have the same translation. In the limit the least sum of squared value errors on the two phases over such translations is
\begin{equation}\label{ASWopeningfitloss}
 \frac{w_+w_-}{w_++w_-}(2h)^2>0,
 \qquad w_\pm=\beta_\pm^2|B_1\cap\Omega_{u_h}^\pm|.
\end{equation}
To see the limit directly, the averages on the two phases tend to $d_+=h$ and
$d_-=-h$, the centered quadratic terms tend to zero, and the preceding
formula on the diagonal gives \eqref{ASWopeningfitloss}.
For the critical slopes the gradient error is already zero, and separate
translations give an exact fit. The loss in \eqref{ASWopeningfitloss}
arises because the prescribed slopes approach the critical slopes
through values for which a common translation is compulsory.
As $h\searrow0$ the loss is of order $h^2$, whereas the squared
gradient error can be made arbitrarily small for each fixed $h$.
\end{example}

The phasewise residuals need not have matching traces at the interfaces,
so they are not in general Sobolev functions on the full ball. Subtraction
of the affine functions is not an invariance of the energy.
Adding a constant to $u$ need not preserve minimality either. If the
weights are unequal, adding a positive constant to a two-plane solution
with a common interface places the jump in the gradient inside the
positive phase. If the weights are
equal, adding a small positive constant to a separated critical profile
places a gradient jump inside a nonzero phase as well. In either case
harmonicity fails. When the weights are equal and the interfaces coincide, the profile is
affine, so a vertical shift amounts to a spatial translation.

%% file: figures/09_translations.tex
\begin{figure}[htbp]
\centering
\begin{tikzpicture}[asw,x=1.20cm,y=1.20cm]
\fill[aswBlue!8] (0,0)--(3.15,3.15)--(0,3.15)--cycle;
\draw[axisline] (0,0)--(3.55,0) node[right] {$c_-$};
\draw[axisline] (0,0)--(0,3.55) node[above] {$c_+$};
\draw[joint] (0,0)--(3.15,3.15);
\node[text=aswBlue] at (.71,2.38) {$c_-<c_+$};
\draw[leader] (2.47,.85)--(1.71,1.61);
\fill[aswRed] (2.55,.77) circle (2pt);
\fill[aswInk] (1.66,1.66) circle (2pt);
\node[anchor=west] at (2.67,.76) {$(d_-,d_+)$};
\node[anchor=west] at (2.54,1.66) {$(\overline d,\overline d)$};
\draw[aswGray,thin] (1.80,1.66)--(2.46,1.66);
\end{tikzpicture}
\caption{Fitting the two translations in Lemma~\ref{ASWoffsetcontract}. At critical slopes, all pairs on the shaded side of the diagonal, including the diagonal itself, are admissible. Here the independent fits satisfy $d_->d_+$, so the minimum lies on the diagonal at $(\overline d,\overline d)$. The arrow shows the fit for equal quadratic weights. At supercritical slopes only the diagonal is admissible.}
\label{fig:translations}
\end{figure}
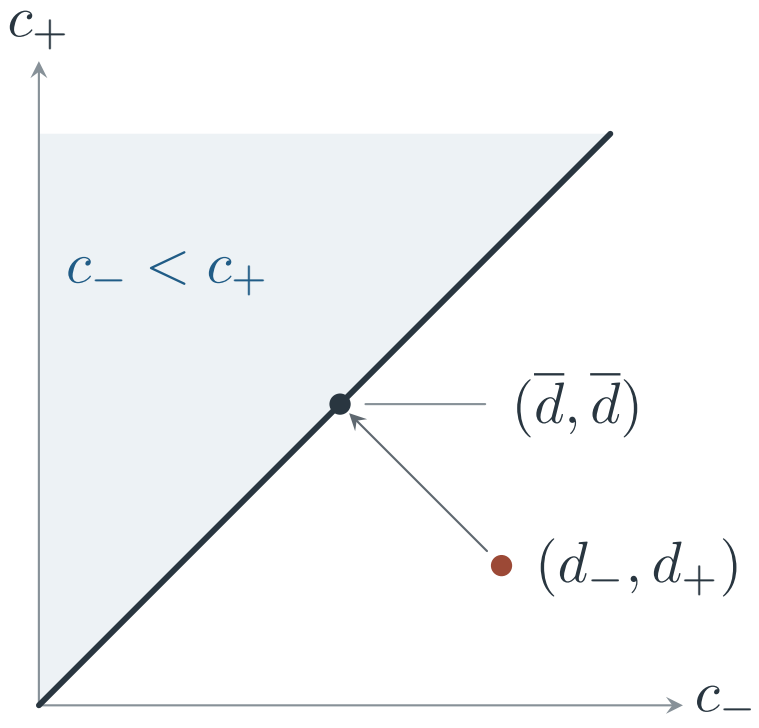

%% file: sections/03_tangents.tex
\subsection{Monotonicity and tangent profiles}

For $a\in\Gamma_u$, let $\Blo(u,a)$ be the set of locally uniform
and strong $W^{1,2}_{\rm loc}(\R^n)$ limits of $u_{r_j,a}$ as
$r_j\searrow0$. Interior Lipschitz bounds, $u(a)=0$ and
Lemma \ref{ASWcompactness}, applied on expanding balls with diagonal
extraction, show that this set is nonempty and consists of globally
Lipschitz minimizers. For each phase whose boundary contains $a$,
nondegeneracy at every fixed rescaled radius persists in the limit.

For the classification at a two-phase point, see
\cite[Lemma~6.6 and Remark~6.1]{ACF} for the planar case and
\cite[Lemma~2.2]{DSV2021} in arbitrary dimension. We give a proof
in all dimensions using the equality case of the ACF formula.
Here and below a \emph{contacting two-plane} is a profile
\eqref{eq:planar-profile} with both slopes positive and $c_+=c_-$.
\begin{lemma}\label{blowupistwoplane}
Let $x^0\in\Gamma''_u$. Every sequence $r_j\searrow0$ has a
subsequence for which, locally uniformly and strongly in
$W^{1,2}_{\rm loc}(\R^n)$,
\begin{equation}\label{blowup}
 u_{r_j,x^0}(x)=\frac{u(x^0+r_jx)}{r_j}
 \longrightarrow a_+(x\cdot e)^+-a_-(x\cdot e)^-.
\end{equation}
Here $|e|=1$, $a_\pm\ge\sqrt2\lambda_\pm$, and
$a_+^2-a_-^2=2(\lambda_+^2-\lambda_-^2)$.
The parameters may at this stage depend on the subsequence.
\end{lemma}
\begin{proof} For $n=1$ use Remark \ref{ASWdimensionone}.
For $n\ge2$, local Lipschitz continuity and $u(x^0)=0$ give
uniform Lipschitz and supremum bounds for these rescalings on every
fixed ball. Lemma \ref{ASWcompactness}, by diagonal extraction,
gives a global minimizing limit $v$. Nondegeneracy gives
\begin{equation}\label{nondegeneracyB9}
 \sup_{B_R}v^\pm\ge c_n\lambda_\pm R\quad(R>0),
\end{equation}
so neither phase disappears. Monotonicity and the local Lipschitz
bound imply that the finite limit
$\ell=\lim_{r\searrow0}\Psi(r,u(x^0+\cdot)^+,u(x^0+\cdot)^-)$
exists. If $L$ bounds the rescaled gradients, strong gradient
convergence applies away from zero, while
\[
 \int_{B_\varepsilon}|x|^{2-n}
       |\nabla u_{r_j,x^0}^\sigma|^2
 \le L^2|\mathbb S^{n-1}|\int_0^\varepsilon s\,ds
 =\tfrac12L^2|\mathbb S^{n-1}|\varepsilon^2.
\]
Letting first $j\to\infty$ and then $\varepsilon\searrow0$ gives,
for every $R>0$,
\begin{equation}\label{eq:constant-acf-limit}
 \Psi(R,v^+,v^-)
 =\lim_j\Psi(R,u_{r_j,x^0}^+,u_{r_j,x^0}^-)=\ell.
\end{equation}
Apply the equality case of Lemma \ref{ACF} on arbitrarily large
balls. Nondegeneracy excludes its zero alternative, and the
representations agree on overlapping balls. This gives the displayed
two-plane form. Its coefficients satisfy the conditions proved
independently in Lemma \ref{structureofTP}.\end{proof}

We recall the monotonicity formula of
\cite[Theorem~3.1]{WeissCPDE1998} in the normalization of
\eqref{eq:energy}. We include the calculation because we shall
also apply it to a single phase using only the two first variation
identities.
\begin{lemma}[Weiss monotonicity]\label{WeissMonFormula}
For a minimizer $u$ on $D$ and $B_\delta(z)\subset D$, put
\[
 W(u,r,z)\coloneqq r^{-n}\int_{B_r(z)}(|\nabla u|^2+2V(u))
             -r^{-n-1}\int_{\partial B_r(z)}u^2\,d\HH^{n-1}.
\]
For $0<\rho<R<\delta$, with $\nu=(x-z)/r$ the outward unit normal,
\begin{equation}\label{eq:Weiss-identity}
 W(u,R,z)-W(u,\rho,z)
 =2\int_\rho^R r^{-n}\int_{\partial B_r(z)}
               (\partial_\nu u-u/r)^2\,d\HH^{n-1}\,dr.
\end{equation}
Constancy on this interval implies degree-one homogeneity about $z$
on the corresponding annulus. Furthermore,
\begin{equation}\label{ScalingInvForW}
 W(u,r,z)=W(u_{r,z},1,0).
\end{equation}
Every $v\in\Blo(u,z)$, $z\in\Gamma_u$, is degree-one homogeneous.
\end{lemma}
\begin{proof}
First let $X\in C_c^1(D;\R^n)$ be supported in an interior ball.
For small $|t|$, $F_t(x)=x+tX(x)$ is a diffeomorphism and
$u\circ F_t$ has the same trace. Uniformly on the support,
\[
 \begin{aligned}
 DF_t(F_t^{-1}(y))&=I+tDX(y)+o(t),\\
 \det DF_t^{-1}(y)&=1-t\operatorname{div}X(y)+o(t).
 \end{aligned}
\]
Under the change of variables the value of $V$ at corresponding
points is unchanged, so only the Jacobian contributes to the
variation of the volume term. Minimality
for both signs of $t$ gives
\begin{equation}\label{WeakBdryCond}
 \int_D\left[\nabla u\cdot DX\nabla u
   -\left(\tfrac12|\nabla u|^2+V(u)\right)\operatorname{div} X\right]=0.
\end{equation}
Linearity and a smooth partition of unity extend this to arbitrary
compact supports, as also for \eqref{ASWmultiplicative}.

More generally suppose a locally Lipschitz function $w$ satisfies
these two identities, with a bounded potential density $P_w(x)$
in place of $V(u)$ in the inner variation. Translate $z$ to zero and put
\[
 \begin{aligned}
 D_w(r)&\coloneqq \int_{B_r}|\nabla w|^2,& P(r)&\coloneqq \int_{B_r}P_w,\\
 E(r)&\coloneqq D_w(r)+2P(r),& H(r)&\coloneqq \int_{\partial B_r}w^2.
 \end{aligned}
\]
Surface integrals use $\HH^{n-1}$. In the multiplicative identity,
take $\zeta=1$ on $B_r$ and linear from $1$ to $0$ on
$[r,r+\varepsilon]$. Local Lipschitz regularity permits smooth
approximation; $\varepsilon\searrow0$ at Lebesgue radii gives
\begin{equation}\label{eq:radial-mult}
 D_w(r)=\int_{\partial B_r}w\partial_\nu w.
\end{equation}
In the inner variation take $X(x)=x\zeta(|x|)$. For $s=|x|>0$,
$DX=\zeta I+s\zeta'\nu\otimes\nu$ and
$\operatorname{div} X=n\zeta+s\zeta'$. The integrand of the identity is thus
\[
 \zeta\bigl((1-n/2)|\nabla w|^2-nP_w\bigr)
 +s\zeta'\bigl((\partial_\nu w)^2-|\nabla w|^2/2-P_w\bigr).
\]
The coarea formula and the same cutoff limit give
\begin{equation}\label{eq:radial-domain}
 rE'(r)=(n-2)D_w(r)+2nP(r)
                      +2r\int_{\partial B_r}(\partial_\nu w)^2.
\end{equation}
The bulk integrals are locally absolutely continuous for $r>0$.
For the boundary integral, $H(r)=r^{n-1}\int_{\mathbb S^{n-1}}w(r\theta)^2$ gives
\[
 H'(r)=(n-1)H(r)/r+2\int_{\partial B_r}w\partial_\nu w
\]
for almost every $r$ and also local absolute continuity of $H$.
Using \eqref{eq:radial-mult} and \eqref{eq:radial-domain},
\[
 \begin{aligned}
 &\frac{d}{dr}\bigl(r^{-n}E-r^{-n-1}H\bigr)\\
 &\quad=2r^{-n}\int_{\partial B_r}(\partial_\nu w)^2
 -4r^{-n-1}\int_{\partial B_r}w\partial_\nu w
 +2r^{-n-2}\int_{\partial B_r}w^2\\
 &\quad=2r^{-n}\int_{\partial B_r}(\partial_\nu w-w/r)^2.
 \end{aligned}
\]
Integration proves \eqref{eq:Weiss-identity}, both for $w=u$ and for
any such separately stationary $w$.
If the derivative vanishes almost everywhere on an interval, then
$\partial_r(w(r\theta)/r)=0$ for almost every $(r,\theta)$ there.
Absolute continuity on almost every ray and continuity of $w$ give
the claimed homogeneity throughout the annulus.

The spatial change of variables proves \eqref{ScalingInvForW}.
At a free-boundary center the Lipschitz bound gives $|u(z+x)|\le L|x|$;
therefore $W(u,r,z)$ is bounded as $r\searrow0$, and its monotonicity
gives a finite density $W(u,0+,z)$. For a blow-up limit $v$, strong gradient and phase-indicator
convergence in the bulk and uniform convergence on the sphere give
\[
 W(v,R,0)=\lim_jW(u,r_jR,z)=W(u,0+,z)\qquad(R>0).
\]
Annular rigidity for every pair of radii gives homogeneity on $\R^n$.
\end{proof}

We next give a tangent-ball version of the blow-up argument.
The use of the Alt--Caffarelli--Friedman functional to classify
blow-ups follows \cite[Lemma~6.4, Corollary~6.5 and Lemma~6.6]{ACF}.
Here the tangent ball gives additional information in every dimension.
When the ball lies in a phase, its normal determines the plane
and the Poisson formula determines the slope in that phase.
\begin{lemma}\label{previousstep3BUPisTP}
Let $x^0\in\Gamma_u$ be an interior free-boundary point. Suppose an
open ball contained in one phase or in $\{u=0\}$ is tangent at $x^0$.
Then $u_{r,x^0}$ converges as $r\searrow0$ to a homogeneous element
of $\TP$. The convergence is locally uniform and strong in
$W^{1,2}_{\rm loc}$.
\end{lemma}
\begin{proof} Dimension one follows from Remark
\ref{ASWdimensionone}; the half-space fact used below is then
immediate from homogeneity on each ray. Assume $n\ge2$.
Shrink the tangent ball along its inward normal,
keeping the same tangency point, so that its closure lies in the minimizing domain.
The preceding compactness and Weiss arguments give degree-one
homogeneous minimizing subsequential limits, with convergence of their
phase indicators and persistence of each phase whose boundary contains $x^0$.

We record the elementary half-space fact needed here. If a nonnegative
Lipschitz, degree-one homogeneous function is harmonic in its
positivity set and is zero outside a half-space, then it equals
$a(x\cdot e)^+$ for some $a\ge0$. Its spherical restriction
$f\in H^1_0(H)$, on the corresponding hemisphere $H$, satisfies
\[
 \int_H|\nabla_S f|^2=(n-1)\int_H f^2.
\]
Indeed, write $v(r\theta)=rf(\theta)$ and test harmonicity in
$\{v>0\}$ with $\eta(r)(v-\varepsilon)^+$, where $\eta\in C_c^1(0,\infty)$
is nonnegative and not identically zero. The test is compactly supported in the positivity set;
letting $\varepsilon\searrow0$ is justified by bounded gradients on
the annular support and the vanishing Sobolev gradient on $\{v=0\}$.
Using polar coordinates gives
\[
 0=\int_0^\infty r^{n-1}\eta(r)\,dr\int_H(|\nabla_S f|^2+f^2)
   +\int_0^\infty r^n\eta'(r)\,dr\int_H f^2.
\]
Integration by parts in $r$ proves the displayed eigenvalue identity.
For $\phi(\theta)=\theta\cdot e$, the first eigenfunction on $H$,
the ground-state identity
\[
 \int_H\bigl(|\nabla_S g|^2-(n-1)g^2\bigr)
 =\int_H\phi^2|\nabla_S(g/\phi)|^2
\]
holds for $g=\phi k\in C_c^\infty(H)$: integration of
$\nabla_S\phi\cdot\nabla_S(\phi k^2)$ uses
$-\Delta_S\phi=(n-1)\phi$ and cancels the cross term and
$k^2|\nabla_S\phi|^2$. Approximation in $H^1_0(H)$, with
$g/\phi$ converging in $H^1$ on compact subsets, shows that equality
forces $f/\phi$ constant. This also covers $n=2$.

If the tangent ball lies in the zero set, both phases of $v$ are confined
to the opposite closed half-space. The fact just proved and
disjointness allow at most one nonzero phase. Nondegeneracy excludes
the zero limit and excludes this configuration at a two-phase point.
The slope is the critical slope of Lemma \ref{structureofTP}; the
normal is fixed by the tangent ball. Hence all subsequences agree.

If the ball lies in, say, $\Omega^+$ and $x^0$ is a two-phase point,
Lemma \ref{blowupistwoplane} already gives the two-plane form, whose
positive half-space must be the limiting half-space of the ball.
Its positive slope is unique. To see this directly, translate and
rotate so the ball is $B_s(se_n)$ and $x^0=0$. The Poisson formula gives
\[
 \frac{u(te_n)}t
 =\frac{2s-t}{n\omega_ns}
   \int_{\partial B_s(se_n)}\frac{u(y)}{|te_n-y|^n}\,d\HH^{n-1}(y),
 \qquad\omega_n=|B_1|.
\]
The nonnegative boundary values, Lipschitz bound and Fatou give
$u(y)|y|^{-n}\in L^1$ on the sphere. The identity
$|te_n-y|^2=(1-t/s)|y|^2+t^2$ permits dominated convergence for
$t<s/2$. The limit is positive, since otherwise the nonnegative
boundary data, and hence the positive harmonic function inside,
would vanish. This fixes $a_+$ and the jump identity of
Lemma \ref{structureofTP} fixes $a_-$. For a negative ball use
$u^-$ and fix $a_-$ first.

It remains to treat an interior positive ball at a one-phase point.
Here $v$ is nonnegative and harmonic in $\{x_n>0\}$, since compact
subsets of that half-space lie in the rescaled tangent ball.
The preceding normal-limit calculation makes it nonzero there.
For its spherical restriction $f$ on the upper hemisphere, use
$\phi(\theta)=\theta_n$ as a zero-trace test in
$-\Delta_S f=(n-1)f$. The weak identity extends by density to $\phi\in H^1_0(H)$, so
$\int_H\nabla_S f\cdot\nabla_S\phi=(n-1)\int_H f\phi$.
Integration by parts on $\phi$, whose
outward normal derivative on the equator is $-1$, gives
$\int_{\partial H} f\,d\HH^{n-2}=0$. The nonnegative continuous trace is thus
zero. The half-space fact now gives $v(x)=a x_n$ on $\{x_n>0\}$.
Its restriction to the other
half-space, extended by zero, is covered by the half-space fact,
and hence is $b x_n^-$ for some $b\ge0$. If $b>0$, $v>0$ a.e.
and its harmonic replacement on a ball is positive everywhere.
The potential term is unchanged and the Dirichlet term strictly
decreases, because $a x_n^++b x_n^-$ is not harmonic. This
contradicts minimality. Thus $b=0$ and
$a=\sqrt2\lambda_+$. This proves uniqueness here too; for a
negative one-phase point apply the argument to $-u$ with the
two coefficients interchanged.\end{proof}

\begin{corollary}\label{cor:planar-weiss-densities}
Put $I(t)\coloneqq \omega_n t$ and $\Theta_\pm=I(\lambda_\pm^2)$. At any interior two-phase point,
\[
 W(u,0+,x^0)=I(\lambda_+^2+\lambda_-^2).
\]
At a one-phase point admitting a one-plane blow-up, the density is
$I(\lambda_+^2)$ or $I(\lambda_-^2)$, according to the phase.
\end{corollary}
\begin{proof} Along a convergent blow-up sequence at a two-phase point,
\begin{equation}\label{BlowUpIsTwoPlaneSol}
 u_{r_j,x^0}\longrightarrow a_+(x\cdot e)^+-a_-(x\cdot e)^-.
\end{equation}
For this profile $p$, direct integration on the two hemispheres gives
\[
 \int_{B_1}|\nabla p|^2
 =\int_{\partial B_1}p^2
 =\frac{\omega_n}{2}(a_+^2+a_-^2).
\]
Their contributions to $W$ cancel, while the potential contribution
is $\omega_n(\lambda_+^2+\lambda_-^2)$. For the positive one-plane
only the positive hemisphere contributes, giving
$\omega_n\lambda_+^2$; for the negative one-plane it gives
$\omega_n\lambda_-^2$. The convergence justified in the previous
proof and \eqref{ScalingInvForW} identify these values with the
density of $u$. A separated two-plane is not homogeneous about
either interface at all scales and has no such constant density
formula at scales crossing its gap.\end{proof}

\begin{lemma}\label{ASWglobalcontact}
A globally Lipschitz minimizer on $\R^n$ with a two-phase
point is a contacting two-plane. Consequently, for fixed
$A<\infty$ and fixed positive weights, blow-ups of minimizers
with $\|u\|_{L^2(B_1)}\le A$, centered at two-phase points in
$B_{1/2}$, approach the class of contacting two-planes uniformly
as the scale tends to zero. Here approach means local uniform
and strong $W^{1,2}$ approximation, and local Hausdorff
approximation of each phase boundary.
\end{lemma}
\begin{proof} The one-dimensional classification is in Remark
\ref{ASWdimensionone}. For $n\ge2$, translate the two-phase point of a global minimizer
$v$ to zero. Its global Lipschitz bound and $v(0)=0$ bound
$W(v,R,0)$ for all $R>0$. Monotonicity gives finite limits at
zero and infinity. Along any sequence $R_j\to\infty$, a
subsequence of $v(R_j\,\cdot)/R_j$ converges by compactness to
a global minimizer $v_\infty$. Both phases persist by
nondegeneracy at zero. For every $s>0$,
$W(v_\infty,s,0)=W(v,\infty,0)$, so $v_\infty$ is homogeneous
of degree one. Its ACF functional is constant by scaling, and
its two factors are nonzero. Lemma \ref{ACF} therefore makes
$v_\infty$ a contacting two-plane. The density computation gives
\[
 W(v,\infty,0)=I(\lambda_+^2+\lambda_-^2)=W(v,0+,0).
\]
Monotonicity forces $W(v,R,0)$ to be constant. Thus $v$ itself
is homogeneous and the ACF equality case makes it a contacting
two-plane.

If the uniform assertion failed, take a sequence
$u_j$, two-phase centers $z_j\in B_{1/2}$, and scales $r_j\to0$.
The rescalings $u_j(z_j+r_j\,\cdot)/r_j$ have a common Lipschitz
bound on every fixed ball by Proposition \ref{LipProp}; their
values vanish at zero. Compactness gives a global limit with
that bound. Nondegeneracy of both phases at zero survives, so
zero is a two-phase point of the limit. The classification just
proved makes the limit a contacting two-plane, contradicting
the chosen failure of approximation. The strong and boundary
convergences are those of Lemma \ref{ASWcompactness}.
This argument requires centers on the two-phase set; it says
nothing by itself about arbitrary neighboring one-phase centers.\end{proof}

\begin{definition}\label{def:minimal-width}
For bounded nonempty $E\subset\R^n$ its minimal width is
\[
 \operatorname{md}(E)=\inf_{|e|=1}\bigl(\sup_{x\in E} x\cdot e
                                         -\inf_{x\in E}x\cdot e\bigr).
\]
Set $\operatorname{md}(\emptyset)\coloneqq 0$. This quantity measures the width of the narrowest slab containing
$E$. It gives no bound on the distance from points of the middle
plane of the slab to $E$.
\end{definition}
For each fixed minimizer and two-phase point $z$,
\[
 \frac{\operatorname{md}(\Gamma_u^\sigma\cap B_r(z))}{r}\longrightarrow0,
 \qquad \inf_{(a_+,a_-)\in\mathcal S_\lambda,\,|e|=1}
             M(u,a_\pm e,r,z)\longrightarrow0.
\]
Indeed, along a subsequence of any sequence $r_j\searrow0$,
the rescalings $u_{r_j,z}$ converge to a contacting two-plane by Lemma \ref{blowupistwoplane}.
Local Hausdorff convergence on a slightly larger ball puts each rescaled phase boundary in a
slab of vanishing width. Strong gradient convergence, the uniform
value bounds, and the moment formula \eqref{ASWmomentformula} give
convergence of $M$ to zero for the gradients of that plane. The same conclusions are
uniform over two-phase centers in a smaller ball for a prescribed
$L^2$ bound, by Lemma \ref{ASWglobalcontact}.

\begin{example}[Separated interfaces]
For $\gamma>0$, the critical profile
$p_\gamma=\beta_+x_n^+-\beta_-(x_n+\gamma)^-$ is a minimizer of
zero excess. In $B_{2\gamma}$ the convex hull of its two planar
patches contains the cylinder $\{|x'|<\gamma,-\gamma\le x_n\le0\}$,
and therefore a ball of radius $\gamma/2$. (In dimension one the
interval alone suffices.) Minimal width is unchanged by taking convex
hulls, so $\operatorname{md}(\Gamma_{p_\gamma}\cap B_{2\gamma})\ge\gamma$.
As $\gamma\searrow0$ this precludes a uniform vanishing relative
width of the union over even a bounded zero-excess family at arbitrary
free-boundary centers. By contrast the individual phase boundaries have width zero.
For $r>\gamma$, \eqref{eq:Weiss-identity} gives, at almost every such $r$,
\[
 W'(p_\gamma,r,0)=4\lambda_-^2\gamma^2r^{-n-2}
          \HH^{n-1}(\partial B_r\cap\{x_n<-\gamma\})>0.
\]
In fact the integrand vanishes on the positive phase and zero strip,
while $\partial_\nu p_\gamma-p_\gamma/r=-\beta_-\gamma/r$ on the
negative phase. This explains why contact and separation must be
kept distinct in the use of monotonicity.
\end{example}

\subsection{Bounds on the slopes and convergence to a two-plane}
\begin{lemma}\label{ASWanchoredcontract}
Fix $A<\infty$ and positive weights. Suppose $u$ is a minimizer on
$B_2$, $\|u\|_{L^2(B_2)}\le A$, and $0\in\Gamma''_u$.
There are $L,m_*,e_*>0$, depending only on $n,A,\lambda_\pm$, such
that on $B_1$
\[
 |u|\le L,\quad |\nabla u|\le L\ \hbox{a.e.},\qquad
 m_\pm\ge m_*,\qquad E_\pm\ge e_*.
\]
In particular, every pair of admissible gradients with
$M(u,a_\pm e)\le\delta<\sqrt{e_*}$ has both slopes positive and
\begin{equation}\label{ASWanchorbounds}
 \beta_\pm\le a_\pm\le L+\delta/\sqrt{m_*}.
\end{equation}

\end{lemma}
\begin{proof} The rescaled interior estimate of Proposition
\ref{LipProp} and $u(0)=0$ give the first two bounds. Increase $L$
if necessary so that $L\ge\max(\lambda_+,\lambda_-)$.
Nondegeneracy, Lemma \ref{previousstep3NonDeg}, at radius $1/4$
provides $y_\sigma\in B_{1/4}$ with
$u^\sigma(y_\sigma)\ge2h_\sigma$, where
$h_\sigma=c_0\lambda_\sigma$ and $c_0>0$ depends only on $n$ and
can be chosen at most $1/16$. On the ball
$Z_\sigma=B_{\rho_\sigma}(y_\sigma)$, where
$\rho_\sigma=h_\sigma/L\le1/16$, Lipschitz continuity gives
$u^\sigma\ge h_\sigma$. These balls lie in $B_{1/2}$, have volumes
$q_\sigma=|B_1|\rho_\sigma^n$, and belong to their respective
phases. In particular $m_\sigma\ge h_\sigma q_\sigma$.

For the gradient bound from below set $f\coloneqq (u^\sigma)^{3/2}$ on $B_1$.
It is in $W^{1,2}$ and
$\int|\nabla f|^2=(9/4)E_\sigma$. It vanishes on $Z_{-\sigma}$.
Here $-\sigma$ denotes the opposite sign.
Writing $\bar f$ for its average, the mean Poincar\'e inequality
and $q_{-\sigma}\bar f^2\le\int|f-\bar f|^2$ imply
\[
 \int f^2\le C_P(1+|B_1|/q_{-\sigma})\int|\nabla f|^2.
\]
The integral on the left is at least $h_\sigma^3q_\sigma$.
Thus one may take
\[
 m_* =\min_{\sigma=\pm} h_\sigma q_\sigma,\qquad
 e_* =\min_{\sigma=\pm}
 \frac{4h_\sigma^3q_\sigma}
 {9C_P(1+|B_1|/q_{-\sigma})}>0.
\]
If $a_\sigma=0$, its phase contributes $E_\sigma\ge e_*$ to
$M^2$, contradicting $\delta^2<e_*$. Both slopes are therefore positive, and
\eqref{ASWanchorbounds} follows from \eqref{ASWwitnessbound}.
\end{proof}

\begin{lemma}\label{ASWinterioranchor}
Fix $0<\theta<\eta<1$, $A<\infty$, and positive weights.
Let $u$ minimize on $B_1$, with $\|u\|_{L^2(B_1)}\le A$ and
$0\in\Gamma_u$. There are positive $L,m_*,e_*$ depending only on
$n,A,\lambda_\pm,\theta,\eta$ such that, for either choice of sign, if
$\Omega_u^\pm\cap B_\theta\ne\varnothing$, then
\[
 \int_{B_\eta}u^\pm\ge m_*,\qquad
 \int_{B_\eta}u^\pm|\nabla u|^2\ge e_*.
\]
Consequently, every pair of admissible gradients on $B_1$ with
$M\le\delta<\sqrt{e_*}$ satisfies
\[
 a_\pm=0\ \Longrightarrow\ u^\pm=0\text{ on }B_\theta,
 \qquad
 \max(a_+,a_-)\le L+\delta/\sqrt{m_*}+\beta_+.
\]
The phase compatibility here is on $B_\theta$, not necessarily on
the full fitting ball $B_1$.
\end{lemma}
\begin{proof} By Proposition~\ref{LipProp} we can choose a Lipschitz bound $L$ for $u$
on $B_\eta$ with $L\ge\max\{\lambda_+,\lambda_-\}$.
Continuity gives $u(0)=0$. If $y\in B_\theta\cap\Omega_u^\pm$,
the segment from zero to $y$ contains a point
$z\in\partial\Omega_u^\pm\cap B_\theta$: take the first endpoint
of the interval of that phase containing $y$ along the segment.
Put $R\coloneqq (\eta-\theta)/4$. Nondegeneracy on $B_R(z)$ gives a point
$y_\pm\in B_R(z)$ with $u^\pm(y_\pm)\ge2h_\pm$,
where $h_\pm=c_0\lambda_\pm R$ and $c_0>0$ depends only on
$n$ and is sufficiently small, with $c_0\le1/16$.
Let $\rho_\pm=h_\pm/L$. On
$P_\pm=B_{\rho_\pm}(y_\pm)$ we have
$u^\pm\ge h_\pm$, whereas on
$Z_\pm=B_{\rho_\pm/4}(z)$ we have
$u^\pm\le h_\pm/4$.
Both balls lie in $B_\eta$, since $\rho_\pm\le R/16$.
In particular $m_\pm(B_\eta)\ge h_\pm|P_\pm|$.

Set $f\coloneqq (u^\pm)^{3/2}$ and let $\bar f$ be its average on
$B_\eta$. If $\bar f\le h_\pm^{3/2}/2$, then
$|f-\bar f|\ge h_\pm^{3/2}/2$ on $P_\pm$.
If $\bar f>h_\pm^{3/2}/2$, then
$|f-\bar f|\ge3h_\pm^{3/2}/8$ on $Z_\pm$.
In either case, since $|P_\pm|=4^n|Z_\pm|$,
\[
 \frac9{64}h_\pm^3|Z_\pm|
 \le\int_{B_\eta}|f-\bar f|^2
 \le C_{P,\eta}\int_{B_\eta}|\nabla f|^2
 =\frac94 C_{P,\eta}
     \int_{B_\eta}u^\pm|\nabla u|^2.
\]
Take $m_*$ to be the smaller of $h_+|P_+|$ and $h_-|P_-|$.
Similarly, take $e_*$ to be the smaller of the two values
$h_\pm^3|Z_\pm|/(16C_{P,\eta})$.
These constants depend on the stated bounds, not on the chosen point.
A zero fitted slope on a phase meeting $B_\theta$ would contribute
at least $e_*$ to $M^2$, a contradiction. On a present phase the
weighted triangle inequality on $B_\eta$ gives
$a_\pm\le L+\delta/\sqrt{m_*}$.
At least one phase meets $B_\theta$ because zero is a free-boundary
point. If the pair is a one-phase pair, both slopes are at most
$\beta_+$. Otherwise its slopes differ in squared value by
$\beta_+^2-\beta_-^2$, so the other slope is at most
$a_\pm+\beta_+$. This proves the assertion without assuming that
the other phase exists. \end{proof}

\begin{corollary}\label{ASWanchoredlimit}
Consider a sequence in the class of Lemma \ref{ASWanchoredcontract}
with $\delta_j\to0$ and $M(u_j,a_{\pm,j}e_j)\le\delta_j$.
A subsequence converges uniformly on $\overline{B_1}$ and strongly
in $W^{1,2}(B_1)$ to a contacting plane through zero. This is a
qualitative assertion,
not an $O(\delta_j)$ estimate for values, traces or gradients without
their weights.
\end{corollary}
\begin{proof} Lemma \ref{ASWcompactness} applied on $B_2$ gives
uniform convergence on $\overline{B_1}$ and strong convergence
in $W^{1,2}(B_1)$ along a subsequence. Both boundaries still contain zero: the limit is zero
there, and nondegeneracy at every sufficiently small radius ensures
that each sign occurs arbitrarily close to zero. By
\eqref{ASWanchorbounds}, extract also $a_{\pm,j}\to a_\pm>0$
and $e_j\to e$. The weighted moment formula and the convergence
argument after Lemma \ref{ASWfitcontract} give $M(u,a_\pm e)=0$.
Hence $\nabla u=a_\pm e$ a.e. in each phase in $B_1$.

On a positive component $C$, Poincar\'e on overlapping interior
balls gives $u=a_+(e\cdot x-c)$. We call the intersection of a ball
with an open half-space a \emph{cap}. We use the same terminology
for cubes in the appendix. Here
$C$ is contained in the cap $B_1\cap\{e\cdot x>c\}$. As $u$ vanishes on
the relative boundary of $C$, this component is both open and closed in
the cap and therefore fills it. Caps with this fixed direction are
nested, so there is at most one positive component. Likewise the negative phase
is $B_1\cap\{e\cdot x<c_-\}$ with $u=a_-(e\cdot x-c_-)$. Since
both boundaries contain zero, $c=c_-=0$. The limiting slopes belong
to the closed set $\mathcal S_\lambda$. Applying this extraction to
any contradicting sequence proves qualitative uniform approximation
in the fixed bounded class.\end{proof}

For $\|u\|_{L^2(B_1)}\le A_0$, $z\in\Gamma''_u\cap B_{1/2}$ and
$r<1/8$, the Lipschitz bound on $B_{3/4}$ and $u(z)=0$ give
\[
 \|u_{r,z}\|_{L^2(B_2)}\le A(n,A_0,\lambda_\pm).
\]
Lemma \ref{ASWglobalcontact} gives uniform contact-plane approximation
as $r\searrow0$; bounded slopes and the uniform and strong gradient
convergences give vanishing excess by \eqref{ASWmomentformula}.
Thus Lemma \ref{ASWanchoredcontract} applies uniformly, including at
branch centers because $\Gamma_u^*\subset\Gamma_u''$. 

\subsection{Separate monotonicity and moving centers}\label{ASWmovinggeometry}

\begin{lemma}\label{ASWphasewiseWeiss}
Let $u$ be a minimizer on $D$, and let $U\Subset D$ be open with
$U\cap\Gamma''_u=\emptyset$. For $w=u^\pm$ and
$\xi\in C_c^1(U;\R^n)$, $\zeta\in C_c^1(U)$,
\begin{equation}\label{ASWseparatestationarity}
\begin{split}
 &\int_U\left[\nabla w\cdot D\xi\nabla w
       -\left(\tfrac12|\nabla w|^2+
               \lambda_\pm^2\chi_{\{w>0\}}\right)
                         \operatorname{div}\xi\right]=0,\\
 &\int_U\nabla w\cdot\nabla(\zeta w)=0.
\end{split}
\end{equation}
Consequently, whenever $\overline{B_R(z)}\subset U$, the functional
\begin{equation}\label{ASWphaseWdef}
 W_\pm(u,s,z)=s^{-n}\int_{B_s(z)}
       (|\nabla u^\pm|^2+2\lambda_\pm^2\chi_{\{u^\pm>0\}})
       -s^{-n-1}\int_{\partial B_s(z)}(u^\pm)^2\,d\HH^{n-1}
\end{equation}
satisfies, for $0<a<b<R$,
\begin{equation}\label{ASWphaseWidentity}
 W_\pm(u,b,z)-W_\pm(u,a,z)
 =2\int_a^b s^{-n}\int_{\partial B_s(z)}
       \left(\partial_\nu u^\pm-u^\pm/s\right)^2\,d\HH^{n-1}\,ds.
\end{equation}
The same identity holds for any locally Lipschitz phase part
satisfying \eqref{ASWseparatestationarity}; separate global
minimality is not required.
\end{lemma}
\begin{proof} Continuity gives
$\overline{\Omega_u^+}\cap\overline{\Omega_u^-}\cap D
=\Gamma''_u$. First take $\xi$ and $\zeta$ supported in an interior ball in $U$.
In a compact neighborhood of $\operatorname{supp}\xi$ contained in
$U$, the closed phase sets are disjoint and have positive distance
if both are present. For sufficiently small $|t|$,
$F_t(x)=x+t\xi(x)$ is a diffeomorphism preserving that neighborhood
and equal to the identity outside it. Thus the admissible competitor
\[
 u_t=u^+\circ F_t-u^-
\]
has disjoint phases and the original trace. Its energy splits into
the moved positive part and unchanged negative part; differentiation
at zero proves the first identity for $\sigma=+$. Use
$u_t=u^+-u^-\circ F_t$ for $\sigma=-$. An absent phase contributes
zero. The permitted $|t|$ depends on the phase separation.
The competitor $(1+t\zeta)u^+-u^-$, or
$u^+-(1+t\zeta)u^-$, preserves signs for small $|t|$ and gives the
second identity. This latter identity does not require absence of
two-phase points.

Linearity in the test fields and a smooth partition of unity on their
compact supports give the same identities for general supports in $U$.
Apply the radial calculation in the proof of Lemma \ref{WeissMonFormula}
with $P_w=\lambda_\sigma^2\chi_{\{w>0\}}$ and $w=u^\sigma$.
It gives \eqref{ASWphaseWidentity} and annular homogeneity in the
case of equality without requiring that $w$ minimize separately.
\end{proof}

Fix $e=e_n$, $c_+=0$ and let $c_-=-\gamma_j$ with
$\gamma_j>0$ tending to zero. Then the separated critical profiles
$u_j=\beta_+x_n^+-\beta_-(x_n+\gamma_j)^-$ converge locally
uniformly to the contacting critical profile $u$ with both translations
zero. The identities \eqref{ASWseparatestationarity} pass to this
limit. Indeed Lemma \ref{ASWcompactness} gives, locally,
\[
 \begin{gathered}
 \nabla u_j^\sigma\to\nabla u^\sigma\text{ in }L^2,
 \qquad \chi_{\{u_j^\sigma>0\}}\to\chi_{\{u^\sigma>0\}}
       \text{ in }L^1,\\
 \nabla u_j^\sigma\otimes\nabla u_j^\sigma
       \to\nabla u^\sigma\otimes\nabla u^\sigma\text{ in }L^1.
 \end{gathered}
\]
Hence both the quadratic and potential terms converge, even when
the limiting phases touch.

\begin{lemma}\label{ASWlowphaseWeiss}

Let $v$ be a globally Lipschitz minimizer on $\R^n$, with
$v(0)=0$ and $v\not\equiv0$. Suppose both phase parts satisfy
\eqref{ASWseparatestationarity} on all of $\R^n$ and
\begin{equation}\label{ASWphasecap}
 W_\pm(v,R,0)\le \Theta_\pm\qquad(R>0).
\end{equation}
Then $v$ is a critical one-plane, a separated critical two-plane,
or a contacting critical two-plane. In particular it belongs to
$\TP$. A phase that is identically zero is permitted.
\end{lemma}
\begin{proof} Write $L$ for a global Lipschitz bound. For a fixed
center $q$ and $R\ge2|q|$, comparison of the two balls and of the
two parametrizations of their spheres gives
\begin{equation}\label{ASWWeisscenterloss}
 |W_\sigma(v,R,q)-W_\sigma(v,R,0)|
 \le C_n(L^2+\lambda_\sigma^2)|q|/R.
\end{equation}
The symmetric difference of the balls has volume at most
$C_n|q|R^{n-1}$ and the bulk integrand is bounded by
$L^2+2\lambda_\sigma^2$. For the spherical term use
$|v^\sigma(q+R\theta)-v^\sigma(R\theta)|\le L|q|$ and
$|v^\sigma(q+R\theta)|+|v^\sigma(R\theta)|\le C LR$,
since $v(0)=0$. Multiplication by $R^{n-1}$ and division by
$R^{n+1}$ give the other contribution in
\eqref{ASWWeisscenterloss}. In particular the upper bound at
infinity in \eqref{ASWphasecap} holds at every fixed center.

If $v^\sigma\not\equiv0$, choose $y$ in its positivity set and a
nearest point $q$ of its complement. Such a point exists, because
zero belongs to the complement. The ball
$B_{|y-q|}(y)$ lies in that phase and is tangent at $q$.
Lemma \ref{previousstep3BUPisTP} gives a nonzero half-plane as the
blow-up of this phase at $q$, including when $q$ is a two-phase
point. For any slope $a>0$ of this half-plane the Dirichlet and
spherical terms cancel, while its potential term is
$\omega_n\lambda_\sigma^2$. Hence
\[
 W_\sigma(v,0+,q)=\Theta_\sigma.
\]
By Lemma \ref{ASWphasewiseWeiss} and the bound at infinity,
\[
 \begin{aligned}
 \Theta_\sigma=W_\sigma(v,0+,q)
 &\le W_\sigma(v,R,q)\\
 &\le\limsup_{s\to\infty}W_\sigma(v,s,q)\le\Theta_\sigma
 \qquad(R>0).
 \end{aligned}
\]
Thus $v^\sigma$ is homogeneous about $q$ and equals its tangent
half-plane on all of $\R^n$.
In the first identity of \eqref{ASWseparatestationarity} for that
half-plane, write the half-space as $\{(x-q)\cdot e>0\}$ and take
$\xi=e\varphi$, $\varphi\in C_c^1$. The first integrand is
$(a^2/2-\lambda_\sigma^2)\partial_e\varphi$ in that half-space
and zero outside. Integrating in the $e$ direction gives
$(a^2/2-\lambda_\sigma^2)\int_{\{(x-q)\cdot e=0\}}\varphi=0$.
The test integral can have either sign, so $a=\sqrt2\lambda_\sigma$. In particular the density $\Theta_\sigma$ alone cannot force this critical slope: it is independent of the slope of a half-plane.

Apply this argument to each nonzero phase. If both occur, their
positivity half-spaces are disjoint. Their normals must therefore
be opposite and their intercepts ordered. Indeed, if the two inward unit normals $e_1,e_2$ were not opposite, their sum would have positive dot product with both; large multiples of that sum would lie in both half-spaces. Disjointness along the common normal orders the two intercepts. This is exactly the separated or contacting
critical profile. If only one phase occurs, it is the critical
one-plane already found. The energy comparison in the proof of
Lemma \ref{structureofTP} verifies all these $\TP$ alternatives.\end{proof}

For relatively closed phase boundaries $E,F$ define the following measure of their distance in $\overline B_s$
\[
 b_s(E,F)=\max\left\{
 \sup_{x\in E\cap\overline B_s}\dist(x,F),
 \sup_{x\in F\cap\overline B_s}\dist(x,E)\right\}.
\]
Here $\sup\emptyset=0$ and $\dist(x,\emptyset)=+\infty$.
The sets in the distances are not first intersected with
$\overline B_s$; this avoids artificial failure when a plane crosses
the edge of the ball. The functions considered below are defined on
a larger ball. Put
\begin{equation}\label{ASWgeometricerror}
 \mathcal E(v,p)\coloneqq \|v-p\|_{L^\infty(B_2)}
   +\|\nabla v-\nabla p\|_{L^2(B_2)}
   +\sum_{\tau=\pm}b_1(\Gamma_v^\tau,\Gamma_p^\tau).
\end{equation}
An absent phase of a profile has empty phase boundary. On the
bounded balls used here \eqref{ASWclearing} ensures that if one phase
vanishes in the limit on a larger ball, it is absent on the smaller
ball for all sufficiently large indices.

\begin{proposition}\label{ASWnearcontactgeometry}

Fix $A<\infty$ and the positive weights. Let $u$ minimize on $B_2$
with $\|u\|_{L^2(B_2)}\le A$, and suppose
$K_u=\Gamma''_u\cap\overline B_1\ne\emptyset$.
For $x\in\Gamma_u^\pm\cap B_{1/2}$ set
$d\coloneqq \dist(x,K_u)$. There is a nondecreasing function
$\omega_A(t)\to0$ as $t\searrow0$, depending only on
$n,A,\lambda_\pm$, such that, whenever $0<r<1/8$ and $r+d<1/8$,
there is $p\in \TP$ with $0\in\Gamma_p^\pm$ and
\begin{equation}\label{ASWjointgeometry}
 \mathcal E(u_{r,x},p)\le\omega_A(r+d).
\end{equation}
Thus each phase boundary is approximated bilaterally at its own centers.
The comparison may have one phase, contact, or a critical zero strip.
The comparison slopes can be required to be at most
\[
 B=\max\{L,\sqrt2\lambda_+,\sqrt2\lambda_-\},
\]
where $L$ is the
uniform interior Lipschitz bound used below.
\end{proposition}
\begin{proof} The interior Lipschitz estimate gives a common bound
$L=L(n,A,\lambda_\pm)$ on $B_{3/2}$.
It suffices to consider arbitrary sequences of the stated type with
$r_j+d_j\to0$ and show that their infimum comparison errors tend
to zero. Pass to a fixed sign $\sigma$ along a subsequence.
Since $u_j(x_j)=0$, the functions
$v_j(y)=u_j(x_j+r_jy)/r_j$ have uniformly bounded values and
Lipschitz constants on every fixed ball. Lemma \ref{ASWcompactness}
and diagonal extraction give a global Lipschitz minimizing limit
$v$, with $0\in\Gamma_v^\sigma$. This phase persists by
nondegeneracy at $x_j$. In particular the limit is nonzero.

Choose $z_j\in K_{u_j}$ with $|x_j-z_j|=d_j$; compactness of
$K_{u_j}$ gives attainment. For large $j$, $z_j\in B_{5/8}$.
If $d_j/r_j$ stays bounded, rescale about $z_j$ by $r_j$.
Lemma \ref{ASWglobalcontact}, applied on $B_2$, gives a contacting
two-plane limit on every fixed ball. After a subsequence
$(x_j-z_j)/r_j$ converges. Translating the limit by this bounded
vector gives the limit about $x_j$. Its value at zero is zero, so
the translation is tangential to the contacting plane. Hence $v$
is itself a contacting plane through zero.

It remains to consider $d_j/r_j\to\infty$. Now $d_j>0$ and the
ball $B_{d_j}(x_j)$ contains no two-phase point; it is contained in
$B_1$ for large $j$. Rescale first at $z_j$ by $d_j$. Again
Lemma \ref{ASWglobalcontact} gives a contacting plane limit.
The vectors $(x_j-z_j)/d_j$ have length one; their limiting vector
lies in the limiting plane, because $u_j(x_j)=0$. Consequently
\[
 h_j(y)=u_j(x_j+d_jy)/d_j\longrightarrow p_0(y)
\]
locally uniformly and strongly in $W^{1,2}$, where $p_0$ is a
contacting plane through zero. Its slopes need not have been
assumed critical. Direct cancellation of the Dirichlet and
spherical terms for either half-plane gives
\[
 W_\tau(h_j,1/2,0)\longrightarrow \Theta_\tau,
                 \qquad \tau=+,-.
\]
The convergence of the bulk potential terms is the phase-indicator
convergence in Lemma \ref{ASWcompactness}; uniform convergence gives
the spherical terms at this fixed radius.
Separate stationarity holds on $B_{d_j}(x_j)$. For each fixed $R$,
eventually $Rr_j<d_j/2$, and \eqref{ASWphaseWidentity} gives
\[
 W_\tau(v_j,R,0)
 \le W_\tau(u_j,d_j/2,x_j)=W_\tau(h_j,1/2,0).
\]
Thus the limit satisfies \eqref{ASWphasecap} for both signs.
The separate inner identities also pass to $v$ on every
fixed ball, since $d_j/r_j\to\infty$, by the convergence argument
after Lemma \ref{ASWphasewiseWeiss}. Although the limit may have two-phase points,
Lemma~\ref{ASWlowphaseWeiss} applies to the two identities separately
and shows that $v$ is a critical profile in $\TP$.

In both cases local uniform and strong gradient convergence, and
local Hausdorff convergence of both phase boundaries on a larger ball, give
$\mathcal E(v_j,v)\to0$. The chosen phase boundary of $v$ passes
through zero. If its other phase vanishes, nondegeneracy on a larger
ball makes that phase of $v_j$ absent on $B_2$ for large $j$;
the empty-set convention in $b_1$ is therefore harmless.
This proves the sequential assertion.
Put
\[
 \begin{gathered}
 \mathcal P_B^\sigma\coloneqq 
 \{p\in\TP:0\in\Gamma_p^\sigma,\ \max(a_+,a_-)\le B\},\\
 H_A(t)\coloneqq \sup_{\substack{u,x,r,\sigma\text{ as above}\\r+d\le t}}
       \inf_{p\in\mathcal P_B^\sigma}\mathcal E(u_{r,x},p).
 \end{gathered}
\]
Here $t>0$ and an empty outer supremum is taken as zero.
The limits just obtained belong to $\mathcal P_B^\sigma$.
The infima are uniformly finite: if the other phase boundary
meets $\overline B_1$, use a critical contact comparison through
zero; otherwise use the chosen critical one-plane. The Lipschitz
bound controls the value and gradient terms, and the nonempty
boundary sets in $b_1$ then have distance bounded by $2$ from one
another. The sequential assertion gives $H_A(t)\to0$ as
$t\searrow0$. Thus
\[
 \omega_A(t)=2H_A(t)+t\searrow0\quad(t\searrow0)
\]
is nondecreasing in $t$ and permits a choice of profile without
attainment of the infimum.\end{proof}

\begin{proposition}\label{ASWalldeltascales}

Fix $A<\infty$ and positive weights. Suppose $u$ minimizes on
$B_2$, $\|u\|_{L^2(B_2)}\le A$, $0\in\Gamma''_u$, and
$M(u,a_\pm e,1,0)\le\delta$ for some admissible gradients
$a_\pm e$ and some $\delta>0$. There is a
nondecreasing modulus $\eta_A(\delta)\to0$ as $\delta\searrow0$
such that for every sign $\sigma$, every
$x\in\Gamma_u^\sigma\cap B_{1/2}$ and $0<r<1/8$, a profile
$p\in \TP$ with $0\in\Gamma_p^\sigma$ satisfies
\begin{equation}\label{ASWdeltageometry}
 \mathcal E(u_{r,x},p)\le\eta_A(\delta).
\end{equation}
This is a modulus in $\delta$, uniform in $x,r$. The comparison slopes may be required to be at most $B=\max\{L,\beta_+,\beta_-\}$ for the uniform interior Lipschitz bound $L=L(n,A,\lambda_\pm)$ on $B_{3/2}$.
\end{proposition}
\begin{proof} Suppose the conclusion failed sequentially for
$\delta_j\searrow0$. Corollary \ref{ASWanchoredlimit} gives,
after extraction, a contacting plane limit $p_0$ for $u_j$ on
$B_1$, uniformly and strongly in $W^{1,2}$, with convergence of
the phase boundaries there. Choose the contradicting centers
$x_j$ and radii $r_j$, and pass to $x_j\to x$ and a fixed sign.
If $r_j\to r>0$, the limit of $u_j(x_j+r_jy)/r_j$ on $B_2$ is
$p_0(x+ry)/r$. Here $p_0(x)=0$, so this is a contacting plane
through zero. Strong gradient convergence under these changing
coordinates follows by change of variables with $r_j$ bounded
below, and then dominated convergence for the piecewise constant
gradient of $p_0$ off its plane. Since $B_{2r_j}(x_j)\subset B_{3/4}$, local Hausdorff convergence in
$B_1$ suffices for convergence of the rescaled phase boundaries. This contradicts the positive comparison error.

Thus $r_j\to0$. Put
$d_j\coloneqq \dist(x_j,K_{u_j})$; $K_{u_j}$ contains zero.
If $d_j\to0$ along a subsequence, Proposition
\ref{ASWnearcontactgeometry} gives the desired contradiction.
In the remaining case $d_j\ge d_*>0$ after extraction.
Choose a fixed $s<\min(d_*/2,1/8)$. The balls $B_{2s}(x_j)$ have
no two-phase points. Convergence to $p_0$, with $p_0(x)=0$,
gives
\[
 W_\tau(u_j,s,x_j)\longrightarrow \Theta_\tau\qquad(\tau=+,-).
\]
For the bulk terms, change variables to $B_s$; strong gradient
and indicator convergence on a larger ball, together with the
vanishing measure of the translated symmetric difference, justify
this moving-center limit. Uniform convergence on that larger ball
justifies the spherical terms.
Rescale by $r_j$ at $x_j$. Compactness gives a nonzero global
minimizing limit $v$, retaining the chosen phase boundary at zero.
For fixed $R$ and large $j$, separate monotonicity on
$B_{2s}(x_j)$ gives
$W_\tau(u_{j,r_j,x_j},R,0)\le W_\tau(u_j,s,x_j)$.
The separate stationarity identities pass on every fixed ball as
well. Lemma \ref{ASWlowphaseWeiss} gives a critical $\TP$ limit.
Strong gradient convergence, uniform convergence of the functions
and local Hausdorff convergence of the boundaries make
the comparison error tend to zero, a contradiction.
The supremum construction at the end of Proposition
\ref{ASWnearcontactgeometry}, now over excess at most $\delta$,
gives $\eta_A$ and the asserted profile choices with the same slope bound $B$.\end{proof}

Suppose $\|v\|_{L^\infty(B_1)}\le L$ and the comparison slopes are
at most $B$. With $e_0=\|v-p\|_{L^\infty(B_1)}$ and
$e_1=\|\nabla v-\nabla p\|_{L^2(B_1)}$, we have
\begin{equation}\label{ASWgeotoexcess}
 M(v,a_\pm e,1,0)^2\le 2Le_1^2+8B^2|B_1|e_0.
\end{equation}
Indeed on each actual phase
$|\nabla v-a_\sigma e|^2\le2|\nabla v-\nabla p|^2+2|\nabla p-a_\sigma e|^2$.
The second term vanishes on its matching phase of $p$. Elsewhere
$v^\sigma\le e_0$ and $|\nabla p-a_\sigma e|\le2B$. Integration
using disjointness of the two actual phases gives the estimate.
Together with the bounded comparison slopes this supplies a small weighted error for the admissible gradients at the moving centers of the preceding
propositions, with a modulus in $r+d$ or $\delta$, respectively.

Under restriction to $B_r(x)\subset B_R(z)$, the excess obeys
\eqref{eq:witness-restriction}. For the same comparison profile put
$f\coloneqq u-p$. Then
\[
 \begin{split}
 f_{r,x}(y)&=\frac Rr\,
 f_{R,z}\left(\frac{x-z+ry}{R}\right),\\
 \|f_{r,x}\|_{L^\infty(B_1)}
 &\le\frac Rr\|f_{R,z}\|_{L^\infty(B_1)},\\
 \|\nabla f_{r,x}\|_{L^2(B_1)}
 &\le\left(\frac Rr\right)^{n/2}
       \|\nabla f_{R,z}\|_{L^2(B_1)}.
 \end{split}
\]
Normalized boundary distances likewise acquire the factor $R/r$,
provided both suprema are taken over points in the larger comparison
ball and distances are measured to the same sets before rescaling. Thus these estimates permit
recentering with bounded $R/r$.

In particular, for a minimizer on $B_2$ with norm bound $A$ and
$0\in\Gamma_u''$, every $x\in\Gamma_u\cap B_\rho$ has
$\dist(x,K_u)\le\rho$. Proposition \ref{ASWnearcontactgeometry}
then yields a common small comparison error for all $0<r\le\rho$
when $2\rho<1/8$, with modulus $\omega_A(2\rho)$. These hypotheses occur uniformly for the bounded branch-centered rescalings described after Corollary \ref{ASWanchoredlimit}.

\begin{proposition}\label{ASWgradientnearcontact}

Fix positive weights and $A<\infty$. For minimizers on $B_2$ with
$\|u\|_{L^2(B_2)}\le A$ and $0\in\Gamma''_u$, there is
$\rho>0$, depending only on $n,A,\lambda_\pm$, such that
\[
 |\nabla u(y)|\ge\lambda_\pm/\sqrt2
 \quad(y\in B_\rho\cap\Omega_u^\pm).
\]
Moreover there is $\delta_*>0$, with the same dependencies, such
that the bound holds throughout $B_{1/4}\cap\Omega_u^\pm$ if
$M(u,a_\pm e,1,0)\le\delta_*$ for some admissible gradients.
\end{proposition}
\begin{proof} We first give the distance-rescaling argument, including
phase persistence at the interior evaluation point. Suppose $y_j$ lies
in the chosen phase and $s_j=\dist(y_j,\Gamma_{u_j}^\sigma)>0$.
Choose a nearest boundary point $z_j$, and put
\[
 v_j(x)\coloneqq u_j(z_j+s_jx)/s_j,\qquad q_j\coloneqq (y_j-z_j)/s_j.
\]
Then $|q_j|=1$ and $B_1(q_j)$ lies in that phase. Assume the
rescalings converge uniformly on $B_2$ to a planar minimizer $p$,
with $0\in\Gamma_p^\sigma$, and have local minimizing compactness
on a larger ball. After extraction $q_j\to q$, $|q|=1$.
Every compact subset of $B_1(q)$ eventually lies in $B_1(q_j)$.
There $p\ge0$ for the positive phase and $p\le0$ for the negative phase, by uniform convergence. If $p^\sigma$ vanished
on a nonempty open ball inside $B_1(q)$, uniform convergence and
nondegeneracy would force $v_j^\sigma$ to vanish on a smaller ball,
contradicting its strict positivity there. The planar form therefore
implies $B_1(q)\subset\Omega_p^\sigma$.
The selected plane passes through zero and is disjoint from this
open unit ball. Its distance from $q$ is at least one and at most
$|q|=1$, hence is exactly one. Consequently
$p^\sigma(q)=a_\sigma\ge\sqrt2\lambda_\sigma$.
On $\overline{B_{1/4}(q)}$ the limit has a fixed strict sign, and for large $j$
the functions $v_j$ are harmonic there with the same sign.
For a harmonic function $h$ on $B_a(q)$, differentiation of the
Poisson kernel gives
$\sup_{B_{a/2}(q)}|\nabla h|\le C_n a^{-1}\sup_{B_a(q)}|h|$.
Apply this to $h=v_j-p$, with $a=1/4$. Since eventually
$q_j\in B_{1/8}(q)$, it follows that
\[
 |\nabla u_j(y_j)|=|\nabla v_j(q_j)|\longrightarrow
 |\nabla p(q)|=a_\sigma\ge\sqrt2\lambda_\sigma.
\]

If the first assertion failed, choose $u_j$ as stated and
$y_j\in B_{1/j}\cap\Omega_{u_j}^\sigma$ violating the bound,
passing to one fixed sign. Since zero belongs to both boundaries,
$s_j\le |y_j|$ and $|z_j|\le2|y_j|$. The nearest boundary point
exists inside the domain: a candidate at zero bounds the distance,
and minimizing sequences stay in a compact interior ball.
For $K_j=\Gamma''_{u_j}\cap\overline B_1$ we have
$\dist(z_j,K_j)\le |z_j|$.
Proposition \ref{ASWnearcontactgeometry} thus supplies planar
comparisons for $v_j$ with error tending to zero. Their slopes are
bounded, and their selected planes pass through zero. Extract their
directions and slopes; the opposite interface either has a finite
limiting translation or escapes every bounded ball. The resulting local limit is a planar minimizer retaining the selected phase. If the interface on the opposite side escapes to infinity, the surviving slope is critical, since supercritical pairs have a common translation. Minimizing compactness holds on expanding balls because $s_j\to0$ and the centers remain interior. The preceding interior argument contradicts
$|\nabla u_j(y_j)|<\lambda_\sigma/\sqrt2$.

For the second assertion suppose instead that excess tends to zero
and violating points $y_j$ lie in $B_{1/4}$. Corollary \ref{ASWanchoredlimit} gives a contact-plane limit $p_0$.
Again $s_j\le|y_j|$ and $z_j\in B_{1/2}$. If a subsequence has
$s_j\ge s_*>0$, the limit point $y$ lies strictly in the selected
phase of $p_0$: a boundary limit is excluded by phase-boundary
convergence and the distance bound; an opposite sign is excluded
by uniform convergence. The Poisson estimate on a fixed smaller
ball then gives gradient convergence to the corresponding slope
of $p_0$, a contradiction. If $s_j\to0$, Proposition
\ref{ASWalldeltascales} at $z_j$ and radius $s_j$ gives the planar
limits needed for the first part of the proof. This again contradicts
the chosen lower bound. These alternatives exhaust all subsequences
and prove a uniform positive threshold $\delta_*$.\end{proof}

The factor $1/\sqrt2$ is universal; the radius and excess threshold
are allowed to depend on the norm bound and the fixed positive
weights. The proof uses the smallest positive admissible slopes, and hence
also covers supercritical slopes. Translations, rotations and the
spatial rescaling in \eqref{eq:spatial-rescaling} preserve the gradient
bound with the corresponding rescaled hypotheses. The inequality
is an interior phase estimate, not a classical boundary trace.

%% file: sections/04_variational_estimates.tex
\section{Variational estimates}\label{sec:variational-estimates}

We use two kinds of variations. Decreasing the absolute value of
$u$ on one phase gives the sign of the corresponding boundary
inequality in the limit. Moving both phases by the same change
of variables gives an identity for the sum of their fluxes.
We work on the phases of $u$ itself. Neither the affine functions
subtracted from $u$ nor their translations have to minimize an error.

\subsection{Phase removal and a phasewise energy estimate}
As in the nondegeneracy argument
\cite[Lemma~3.4]{AC}, \cite[Theorem~3.1]{ACF}, we truncate one
phase while preserving the other. Here we retain the exact change
of energy on the set removed by the truncation before passing to
the first variation.
\begin{lemma}[Phase removal]\label{ASWphaseremoval}
Let $u$ be a local minimizer of \eqref{eq:energy} on an open set $G$,
and choose one of the two phases. Put $w\coloneqq u^\pm$, $\Omega=\{w>0\}$
and $\beta=\sqrt2\,\lambda_\pm$, with the same choice of sign throughout.
Let $\psi\ge0$ be Lipschitz with compact support in $G$.
For $t>0$ define
\[
 \begin{gathered}
 \eta_t\coloneqq \min\{w,t\psi\},\qquad u_t\coloneqq u\mp\eta_t,\\
 A_t\coloneqq \{w>t\psi\},\qquad Z_t\coloneqq \{0<w\le t\psi\}.
 \end{gathered}
\]
In a bounded open set $O\Subset G$ containing
$\operatorname{supp}\psi$, put
$\Delta J_t\coloneqq J_O(u_t)-J_O(u)$.
Then $u_t$ is admissible and
\begin{equation}\label{eq:phase-removal-variation}
\begin{split}
 0\le\Delta J_t={}&-t\int_{A_t}\nabla w\cdot\nabla\psi
       +\frac{t^2}{2}\int_{A_t}|\nabla\psi|^2\\
 &-\int_{Z_t}\left(\frac12|\nabla w|^2+\lambda_\pm^2\right).
\end{split}
\end{equation}
Integrals whose integrands contain $\psi$ or its gradient
are localized to its support; equivalently the sets are
intersected with $O$.
For every constant unit vector $q$, the same difference is
\begin{equation}\label{eq:phase-removal-calibration}
\begin{split}
 \Delta J_t={}&-t\int_{A_t}(\nabla w-\beta q)\cdot\nabla\psi
       +\frac{t^2}{2}\int_{A_t}|\nabla\psi|^2\\
 &-\frac12\int_{Z_t}|\nabla w-\beta q|^2.
\end{split}
\end{equation}
Consequently
\begin{equation}\label{eq:phase-removal-inequality}
 \int_\Omega(\nabla w-\beta q)\cdot\nabla\psi\le0.
\end{equation}
No free-boundary normal, gradient trace or limit of densities in shrinking layers
is required. The opposite phase is allowed to be present or absent.
\end{lemma}
\begin{proof} By local Lipschitz regularity and the Sobolev chain rule,
\[
 \eta_t\in W^{1,2}_0(O),\qquad
 (\pm u_t)^+=(w-t\psi)^+,\qquad
 (\mp u_t)^+=(\mp u)^+.
\]
Thus $u_t$ is admissible for every $t>0$ and creates no phase.

The selected gradient is $\nabla w-t\nabla\psi$ on $A_t$ and
zero on $Z_t$. At $w=t\psi$ the two gradients agree a.e. by the
level-set rule of Lemma~\ref{ASWT18calibration}. Expansion on $A_t$
and subtraction of the original energy on $Z_t$ give \eqref{eq:phase-removal-variation}.

Zero extension and integration on lines parallel to $q$ give
$\int\partial_q\eta_t=0$. The chain rule yields
\[
 \int_{Z_t}\partial_qw=-t\int_{A_t}\partial_q\psi.
\]
Use this in \eqref{eq:phase-removal-variation} and the algebraic equality
\[
 \frac12|\nabla w|^2+\lambda_\pm^2
      -\beta\partial_qw=\frac12|\nabla w-\beta q|^2.
\]
This proves \eqref{eq:phase-removal-calibration}.
Its last term is nonpositive. Dividing by $t>0$ therefore
gives
\[
 \int_{A_t}(\nabla w-\beta q)\cdot\nabla\psi
      \le\frac t2\int_{A_t}|\nabla\psi|^2.
\]
On the fixed compact support, Cauchy--Schwarz gives an integrable
majorant. Since
\[
 \chi_{A_t}\longrightarrow\chi_\Omega\quad(t\searrow0),\qquad
 \frac t2\int_{A_t}|\nabla\psi|^2\le
 \frac t2\int|\nabla\psi|^2\longrightarrow0,
\]
dominated convergence proves \eqref{eq:phase-removal-inequality}.
The limit is taken with the function and any subsequent tolerance fixed. For the negative phase the competitor is $u_t=u+\min\{u^-,t\psi\}$ and has precisely
the same energy calculation for $w=u^-$.\end{proof}

\begin{lemma}[Phasewise Caccioppoli inequality]\label{ASWphaseCaccioppoli}
Let $\overline B_R\subset G$, $0<r<R$, and retain $u,w,\Omega$
and $\beta$ from Lemma \ref{ASWphaseremoval}.
Fix a unit vector $q$, numbers $a\ge0$, $b\in\mathbb R$,
$d>0$, $B\ge0$ and $K\ge0$, and put
\[
 f\coloneqq \frac{w-aq\cdot x-b}{d}.
\]
Suppose that $f\ge-B$ on $\Omega\cap B_R$ and
$|a-\beta|\le Kd$. Then
\begin{equation}\label{ASWphaseCaccioppolibound}
 \begin{split}
 \|\nabla f\|_{L^2(\Omega\cap B_r)}
 &\le\frac{C_n}{R-r}
       \bigl(\|f\|_{L^2(\Omega\cap B_R)}+B|B_R|^{1/2}\bigr)\\
 &\qquad+2K|B_R|^{1/2}.
 \end{split}
\end{equation}
The affine function need not be a best fit or an admissible TP
profile. The conclusion concerns the gradient inside the actual
phase, not the distributional gradient of a zero extension.
\end{lemma}
\begin{proof} Choose $0\le\phi\le1$ smooth, compactly
supported in $B_R$, equal to one on $B_r$, with
$|\nabla\phi|\le C_n/(R-r)$.
The locally Lipschitz residual gives the admissible test
$\psi=\phi^2(f+B)^+$. Since $f+B\ge0$ on $\Omega\cap B_R$,
its gradient there is that of $\phi^2(f+B)$ a.e., also at the
zero level by the level-set rule. Substituting
$\nabla w-\beta q=d\nabla f+(a-\beta)q$ in
Lemma \ref{ASWphaseremoval} gives
\[
 d\int_\Omega\phi^2|\nabla f|^2
 \le-2d\int_\Omega\phi(f+B)\nabla f\cdot\nabla\phi
       -(a-\beta)\int_\Omega\partial_q[\phi^2(f+B)].
\]
Write
\[
 Y^2\coloneqq \int_\Omega\phi^2|\nabla f|^2,\quad
 H^2\coloneqq \int_\Omega(f+B)^2|\nabla\phi|^2,\quad
 T\coloneqq \int_\Omega\phi^2.
\]
Divide by $d$ and apply Cauchy--Schwarz separately to the
three terms. The result is
$Y^2\le2YH+KY\sqrt T+2KH\sqrt T$.
Using
\[
 2YH\le Y^2/4+4H^2,\quad
 KY\sqrt T\le Y^2/4+K^2T,\quad
 2KH\sqrt T\le H^2+K^2T
\]
gives $Y^2\le10H^2+4K^2T$.
Finally $T\le|B_R|$ and
$H\le C_n(R-r)^{-1}(\|f\|_2+B|B_R|^{1/2})$,
which proves the statement. Local Lipschitz regularity makes all
integrals finite for fixed $d>0$.\end{proof}

\subsection{Common domain variation}
We vary the domain as in the proof of Alt, Caffarelli and Friedman
\cite[Theorem~2.4]{ACF}. Their theorem assumes that the zero set has
measure zero. The identity derived in Lemma~\ref{WeissMonFormula} allows
us to retain the contribution from $Z_u$ when it has positive volume.
\begin{lemma}[Common flux]\label{ASWT19variation}
Let $u$ be a Lipschitz local minimizer of \eqref{eq:energy} in an
open set $D$, and let $X\in C_c^1(D;\R^n)$. Then
\begin{equation}\label{domainvariationforu}
 \int_D\left\{2\nabla u\cdot DX\nabla u
 -\left(|\nabla u|^2+2\sum_{\sigma=\pm}
           \lambda_\sigma^2\chi_{\Omega_u^\sigma}\right)
                       \operatorname{div}X\right\}=0.
\end{equation}
In particular, take positive admissible slopes
$a_\pm^2-2\lambda_\pm^2=S\ge0$, a number $d>0$,
and arbitrary constant translations $c_\pm$. On the actual phases put
\[
 V_\pm\coloneqq \frac{u-a_\pm(x_n-c_\pm)}d,
 \qquad Z\coloneqq \{u=0\}.
\]
For scalar $\eta\in C_c^1(D)$ define
\[
 \begin{split}
 L(\eta)&\coloneqq \sum_{\sigma=\pm}a_\sigma
        \int_{D\cap\Omega_u^\sigma}\nabla V_\sigma\cdot\nabla\eta,\\
 Q(\eta)&\coloneqq \sum_{\sigma=\pm}\int_{D\cap\Omega_u^\sigma}
 \left(2\partial_nV_\sigma\nabla V_\sigma\cdot\nabla\eta
              -|\nabla V_\sigma|^2\partial_n\eta\right).
 \end{split}
\]
There is the exact identity
\begin{equation}\label{domainvarinomegap}
             2dL(\eta)+d^2Q(\eta)
                       -S\int_{D\cap Z}\partial_n\eta=0.
\end{equation}
No free-boundary surface measure or normal trace is required. In
particular, for a compact $K\subset D$ containing $\operatorname{supp}\eta$,
\begin{equation}\label{eq:stress-remainder-bound}
 \begin{split}
 |L(\eta)|\le\|\nabla\eta\|_\infty\left(
 \frac{3d}{2}\sum_{\sigma=\pm}\int_{K\cap\Omega_u^\sigma}
                                      |\nabla V_\sigma|^2
             +\frac{S}{2d}|Z\cap K|\right).
 \end{split}
\end{equation}
\end{lemma}
\begin{proof}
The domain variation identity is twice \eqref{WeakBdryCond}, proved
by a compactly supported change of variables in the derivation of the
Weiss formula (Lemma \ref{WeissMonFormula}).
Set $X=\eta e_n$. On either phase write
$\nabla u=a_\sigma e_n+d\nabla V_\sigma$. The integrand in \eqref{domainvariationforu} becomes
\[
 \begin{split}
 &2(a_\sigma+d\partial_nV_\sigma)
     (a_\sigma\partial_n\eta+d\nabla V_\sigma\cdot\nabla\eta)\\
 &\quad-(a_\sigma^2+2a_\sigma d\partial_nV_\sigma
        +d^2|\nabla V_\sigma|^2+\beta_\sigma^2)\partial_n\eta\\
 &=S\partial_n\eta+2a_\sigma d\nabla V_\sigma\cdot\nabla\eta\\
 &\quad+d^2(2\partial_nV_\sigma\nabla V_\sigma\cdot\nabla\eta
              -|\nabla V_\sigma|^2\partial_n\eta).
 \end{split}
\]
The $\partial_nV_\sigma\partial_n\eta$ terms cancel. Both reference
vectors are signed gradients, including $a_-e_n$ on the negative
phase. The original integrand vanishes a.e. on $Z$, and
$\int_D\partial_n\eta=0$ gives
\[
 S\sum_{\sigma=\pm}\int_{D\cap\Omega_u^\sigma}\partial_n\eta
                       =-S\int_{D\cap Z}\partial_n\eta.
\]
This proves \eqref{domainvarinomegap}, retaining the zero-volume
term also when the phase boundaries separate. The quadratic integrand is
bounded by $3|\nabla V_\sigma|^2|\nabla\eta|$, giving \eqref{eq:stress-remainder-bound}.
\end{proof}

The identities extend to compactly supported Lipschitz tests by smooth
approximation: the coefficients of the test gradients are locally
bounded for fixed $d>0$, and the test gradients converge in $L^1$
with supports in a fixed larger compact set. In particular, if
$\sum_{\sigma=\pm}\int_{K\cap\Omega_u^\sigma}|\nabla V_\sigma|^2\le C_1$
and $S|Z\cap K|\le C_2d^2$, then
\[
 |L(\eta)|\le \tfrac12(3C_1+C_2)d\|\nabla\eta\|_\infty.
\]
Alternatively,
\[
 \sup_j S_j/d_j<\infty,\quad |Z_j\cap K|\to0
 \quad\Longrightarrow\quad
 \frac{S_j}{d_j}|Z_j\cap K|\to0;
\]
at $S=0$ this term vanishes. These conclusions use the common
domain variation; moving just one phase gives only a one-sided inequality.

\subsection{A radial Green identity}

We record the integration by parts with the radial weight in the
proof of \cite[Lemma~5.1]{ACF}. For comparison with a translated
profile the center need not be a zero of the function, so we keep
the term contributed by the inner sphere.
For $n\ge2$, let $u$ be a local minimizer on $D$ and $z\in D$.
Take $f=u^+$, $f=u^-$ or $f=a(e\cdot x-c)^+$ with $a\ge0$
and $|e|=1$. The last case also covers $a(e\cdot x-c)^-$
by reversing the signs of $e$ and $c$. For almost every $r>0$
with $\overline{B_r(z)}\subset D$ we have
\begin{equation}\label{ASWweakGreenACF}
 \begin{split}
 &\int_{B_r(z)}|x-z|^{2-n}|\nabla f|^2\\
 &\quad=\int_{\partial B_r(z)}\left(r^{2-n}f\partial_r f
           +\frac{n-2}{2}r^{1-n}f^2\right)d\HH^{n-1}\\
 &\qquad-\kappa_n f(z)^2,\qquad
 \kappa_n=\frac{(n-2)|\mathbb S^{n-1}|}{2}.
 \end{split}
\end{equation}
For a phase part, the variation $(1+t\varphi)f$, with
$\varphi\in C_c^\infty(D)$ and $|t|\|\varphi\|_\infty<1$, preserves
both signs and gives
\[
 \int\nabla f\cdot\nabla(f\varphi)=0,
 \qquad \Delta(f^2)=2|\nabla f|^2.
\]
For $f=a(e\cdot x-c)^+$, both $f^2$ and its first derivatives vanish on
the plane, and $\Delta(f^2)=2a^2$ where $e\cdot x>c$. Thus the same
distributional identity holds, without a free-boundary normal trace.

Translate $z$ to zero and put $k(x)\coloneqq |x|^{2-n}$. On an annulus
avoiding zero, $k$ is smooth and harmonic. In distributions there,
\[
 \operatorname{div}\bigl(k\nabla(f^2)-f^2\nabla k\bigr)
      =k\Delta(f^2)-f^2\Delta k=2k|\nabla f|^2.
\]
Test this divergence identity with smooth radial cutoffs converging
to the indicator of $\{\epsilon<|x|<r\}$. In polar coordinates
the boundary fluxes are limits of one-dimensional radial averages;
Lebesgue differentiation gives for almost every $\epsilon,r$,
$0<\epsilon<r$,
\[
 \begin{split}
 2\int_{B_r\setminus B_\epsilon} k|\nabla f|^2
 &=\int_{\partial B_r}(k\partial_r(f^2)-f^2\partial_r k)\,d\HH^{n-1}\\
 &\quad-\int_{\partial B_\epsilon}
              (k\partial_r(f^2)-f^2\partial_r k)\,d\HH^{n-1}.
 \end{split}
\]
The inner outward normal is $-e_r$. Local Lipschitz continuity gives
$f^2=f(0)^2+O(\epsilon)$ and bounded $\nabla(f^2)$, hence
\[
 \begin{gathered}
 \int_{\partial B_\epsilon}k\partial_r(f^2)=O(\epsilon),\qquad
 -\int_{\partial B_\epsilon}f^2\partial_r k
       \longrightarrow(n-2)|\mathbb S^{n-1}|f(0)^2,\\
 \int_{B_\epsilon}k|\nabla f|^2=O(\epsilon^2).
 \end{gathered}
\]
If $f(0)=0$, both surface terms are $O(\epsilon^2)$.
Let $\epsilon\searrow0$ through Lebesgue radii and divide by two.
This proves \eqref{ASWweakGreenACF}, including $n=2$ with
$k=1$, $\kappa_n=0$, and the correction term when $f(z)\ne0$.

\ifdim\dimexpr\pagegoal-\pagetotal\relax<6\baselineskip\newpage\fi
\subsection{Equal-weight comparisons}
\begin{lemma}[Energy identity for equal weights]\label{ASWT17calibration}
Assume $\lambda_+=\lambda_-=\lambda>0$, set
$\beta\coloneqq \sqrt2\lambda$, and let $u$ be a Lipschitz local
minimizer of the energy \eqref{eq:energy} on a
neighborhood of $\overline{B_R(z)}$. For a unit vector $e$
and a constant $a\ge\beta$, put
\[
 \Omega_f\coloneqq \{f\ne0\},\qquad S\coloneqq a^2-\beta^2,\qquad
 \mathcal E_a(f;B_R)\coloneqq 
          \int_{B_R(z)\cap\Omega_f}|\nabla f-ae|^2.
\]
For every $f\in W^{1,2}(B_R(z))$,
\begin{equation}\label{ASWT17energyidentity}
 2J_{B_R(z)}(f)=\mathcal E_a(f;B_R)
       -S|B_R(z)\cap\Omega_f|+2a\int_{B_R(z)}\partial_e f.
\end{equation}
In particular, if $v-u\in W^{1,2}_0(B_R(z))$,
minimality gives
\begin{equation}\label{ASWT17comparisonidentity}
 \mathcal E_a(u;B_R)
 \le\mathcal E_a(v;B_R)
                +S\bigl(|\Omega_u\cap B_R|-|\Omega_v\cap B_R|\bigr).
\end{equation}
\end{lemma}
\begin{proof}
Apply Lemma \ref{ASWT18calibration} with $a_+=a_-=a$, so that
$G(f)=af$, $E(f;B_R(z))=\mathcal E_a(f;B_R)$ and
$S|Z_f\cap B_R(z)|-S|B_R(z)|=-S|\Omega_f\cap B_R(z)|$.
Equations \eqref{ASWT18identity} and \eqref{ASWT18calibratedcomparison}
give the assertions. In particular the comparison allows
$v=u+\psi$ with $\psi$ Lipschitz and compactly supported in $B_R(z)$,
as well as general Sobolev competitors of the same trace as $u$.
\end{proof}

\begin{lemma}[Clipped cutoff comparison]\label{ASWT17clippedcomparison}
Use the data of Lemma \ref{ASWT17calibration}. In this subsection write $B_R$ for $B_R(z)$ when the center is omitted. Let
$p(x)=a(e\cdot(x-z)-c)$, $c\in\mathbb R$, and suppose
\[
 |u-p|\le\epsilon\quad\hbox{on }B_R(z),\qquad \epsilon>0.
\]
For $0\le\phi\le1$, $\phi\in C_c^1(B_R(z))$, set
\[
 w\coloneqq u-p,\qquad \eta\coloneqq \phi^2,\qquad t\coloneqq u-\eta w,
 \qquad v\coloneqq (t-\epsilon\eta)^+-(-t-\epsilon\eta)^+.
\]
Then $v-u$ is compactly supported and Lipschitz,
$\{v>0\}\subset\{u>0\}$ and
$\{v<0\}\subset\{u<0\}$. If
$A_\phi=\{u\ne0,\ v=0\}\cap B_R(z)$, then
\begin{equation}\label{ASWT17cutoffenergy}
 \begin{split}
 &\int_{B_R\cap\Omega_u}\eta|\nabla u-ae|^2
   +\int_{A_\phi}(1-\eta)|\nabla u-ae|^2\\
 &\hspace{12mm}\le
       16\epsilon^2\int_{B_R}|\nabla\phi|^2+S|A_\phi|.
 \end{split}
\end{equation}
\end{lemma}
\begin{proof}
Lipschitz composition gives a Lipschitz $v$, and $\eta=0$ implies
$v=u$. Thus $v-u$ is compactly supported with zero Sobolev trace. The phase inclusions follow from $|w|\le\epsilon$:
\[
 \begin{array}{lll}
 u>0:&t+\epsilon\eta=u+\eta(\epsilon-w)>0,&v\ge0,\\
 u<0:&t-\epsilon\eta=u-\eta(w+\epsilon)<0,&v\le0,\\
 u=0:&|t|=\eta|w|\le\epsilon\eta,&v=0.
 \end{array}
\]
Thus the old zero set is preserved and a phase can only be removed.

Write $q\coloneqq \nabla u-ae$. On the retained phase
$\{\sigma v>0\}$, the Lipschitz chain rule gives, almost
everywhere,
\begin{equation}\label{ASWT17competitorgradient}
 \nabla v-ae=(1-\eta)q-(w+\sigma\epsilon)\nabla\eta.
\end{equation}
For the negative phase this follows from $v=t+\epsilon\eta$;
it uses the signed gradient of $u$, not $\nabla u^-$.
The chain rule at a truncation level is valid with zero
level-set gradient as in Lemma \ref{ASWT18calibration}.
For $0<\eta\le1$, convexity of the squared norm gives
\[
 \begin{split}
 |(1-\eta)q-(w+\sigma\epsilon)\nabla\eta|^2
 &\le(1-\eta)|q|^2
             +\frac{(w+\sigma\epsilon)^2}{\eta}|\nabla\eta|^2\\
 &\le(1-\eta)|q|^2+16\epsilon^2|\nabla\phi|^2.
 \end{split}
\]
Here $|w+\sigma\epsilon|\le2\epsilon$ and
$|\nabla\eta|^2/\eta=4|\nabla\phi|^2$ where $\phi>0$.
Where $\phi=0$, its derivative is zero and $v=u$, so the
same inequality holds there without dividing by zero.
Integrating only on $\Omega_v$ yields
\[
 \mathcal E_a(v;B_R)
 \le\int_{\Omega_u\cap B_R}(1-\eta)|q|^2
      -\int_{A_\phi}(1-\eta)|q|^2
      +16\epsilon^2\int_{B_R}|\nabla\phi|^2.
\]
Since $\Omega_v\subset\Omega_u$, the volume difference in
\eqref{ASWT17comparisonidentity} is precisely $|A_\phi|$.
Substitution and rearrangement prove \eqref{ASWT17cutoffenergy}.
The comparison retains the full change of the phase penalty.\end{proof}

\begin{proposition}[Affine comparison]\label{ASWT17affinecaccioppoli}
Under the hypotheses of Lemma \ref{ASWT17clippedcomparison} on $u,p,\epsilon$,
for every $0<\theta<1$,
\begin{equation}\label{ASWT17affineenergy}
 \mathcal E_a(u;B_{\theta R}(z))
 \le C_{n,\theta}\epsilon^2 R^{n-2}
          +C_n\frac{S\epsilon}{a}R^{n-1}.
\end{equation}
In particular the bound is quadratic in $\epsilon$ at the
critical slope $a=\beta$. It is also quadratic, with a constant
depending on $K$, if
\begin{equation}\label{ASWT17nearcriticalcondition}
 (a-\beta)R\le K\epsilon.
\end{equation}
\end{proposition}
\begin{proof}
Choose $\phi$ equal to one on $B_{\theta R}(z)$, supported
strictly inside $B_R(z)$, with
$|\nabla\phi|\le C/((1-\theta)R)$.
A radial cutoff between $\theta R$ and $(1+\theta)R/2$
provides these properties, and
$\int|\nabla\phi|^2\le C_{n,\theta}R^{n-2}$.
On $A_\phi$, $|t|\le\epsilon\eta$ and
$u=t+\eta w$, so $|u|\le2\epsilon\eta\le2\epsilon$.
Consequently $|p|\le3\epsilon$, or
\[
 |e\cdot(x-z)-c|\le3\epsilon/a.
\]
Each perpendicular section of $B_R(z)$ has measure at most
$\omega_{n-1}R^{n-1}$. Fubini's theorem therefore gives
\begin{equation}\label{ASWT17lostvolume}
 |A_\phi|\le6\omega_{n-1}\frac{\epsilon}{a}R^{n-1}.
\end{equation}
For $n=1$, the sections have counting measure at most one and the
same bound holds with $\omega_0=1$. No graph representation
or connectivity of the phase fibers is used.
Drop the nonnegative second integral in
\eqref{ASWT17cutoffenergy} and use these two estimates to
prove \eqref{ASWT17affineenergy}. Finally
\[
 \frac{SR}{a\epsilon}
 =\frac{(a-\beta)(a+\beta)R}{a\epsilon}\le2K
\]
under \eqref{ASWT17nearcriticalcondition}, since $a\ge\beta$.
This proves the near-critical assertion. The translation $c$ is arbitrary;
no smallness of $\epsilon/(aR)$ has been assumed.\end{proof}

\begin{lemma}[Upper and lower barriers for the values of $u$]\label{ASWT17aclamplemma}
Let $\lambda_+=\lambda_-=\lambda>0$,
$\beta=\sqrt2\lambda$, and let $u$ be a Lipschitz local
minimizer on a neighborhood of the closure of a bounded Lipschitz cylinder
$\mathcal C=D'\times(t_-,t_+)$.
Suppose $h_\pm$ are $C^2$ on a neighborhood of its closure,
$h_-\le h_+$,
\[
 \partial_t h_\pm\ge\beta\quad\hbox{on }\mathcal C,
 \qquad h_-\le u\le h_+
                  \quad\hbox{in the trace sense on }\partial\mathcal C.
\]
Define
\[
 \begin{gathered}
 v\coloneqq \max\{h_-,\min\{u,h_+\}\},\\
 D_+\coloneqq \{u>h_+\}\cap\mathcal C,\quad
 D_-\coloneqq \{u<h_-\}\cap\mathcal C,\\
 W_+\coloneqq (u-h_+)^+,\qquad W_-\coloneqq (h_--u)^+,\qquad
 Z_u\coloneqq \{u=0\}.
 \end{gathered}
\]
Here $\Omega_u=\{u\ne0\}$. The signs on $D_\pm$ indicate upper and lower clamping,
not the positive and negative phases of $u$.
Then
\begin{equation}\label{ASWT17aclampidentity}
 \begin{split}
 &\sum_{\sigma=\pm}\int_{D_\sigma\cap\Omega_u}
                    |\nabla u-\nabla h_\sigma|^2
 +\sum_{\sigma=\pm}\int_{D_\sigma\cap Z_u}
                    (|\nabla h_\sigma|^2-\beta^2)\\
 &\hspace{9mm}\le
          2\int_{\mathcal C}(\Delta h_+)W_+
             -2\int_{\mathcal C}(\Delta h_-)W_-.
 \end{split}
\end{equation}
In particular, if $|\Delta h_\pm|\le L$ and
$0\le W_\pm\le B$, then
\begin{equation}\label{ASWT17aclampenergy}
 \sum_{\sigma=\pm}\int_{D_\sigma\cap\Omega_u}
                    |\nabla u-\nabla h_\sigma|^2
                \le2LB|\mathcal C|.
\end{equation}
\end{lemma}
\begin{proof}
Lipschitz composition and the trace assumptions give
\[
 W_\pm\in W^{1,2}_0(\mathcal C),\qquad
 v-u=-W_++W_-\in W^{1,2}_0(\mathcal C).
\]
Zero extension makes the replacement admissible.

Strict increase in $t$ and Fubini give $|\{h_\pm=0\}|=0$.
Since $v=h_\sigma$ on $D_\sigma$ and $v=u$ elsewhere,
\[
 |\Omega_v\setminus\Omega_u|
 =|Z_u\cap(D_+\cup D_-)|,\qquad
 |\Omega_u\setminus\Omega_v|=0.
\]
Equal weights make the penalty depend only on $\Omega_u$, so sign
changes inside the nonzero set have no cost.
Minimality, with the factor $1/2$ in \eqref{eq:energy}, gives
\[
 \sum_{\sigma=\pm}\int_{D_\sigma}
             (|\nabla u|^2-|\nabla h_\sigma|^2)
          \le\beta^2|Z_u\cap(D_+\cup D_-)|.
\]

On $D_+$, $\nabla(u-h_+)=\nabla W_+$, while on
$D_-$, $\nabla(u-h_-)=-\nabla W_-$.
The weak integration-by-parts identities, with zero boundary
trace, are therefore
\[
 \begin{aligned}
 \int_{D_+}\nabla h_+\cdot\nabla(u-h_+)
       &=-\int_{\mathcal C}(\Delta h_+)W_+,\\
 \int_{D_-}\nabla h_-\cdot\nabla(u-h_-)
       &=\int_{\mathcal C}(\Delta h_-)W_-.
 \end{aligned}
\]
The chain rule is valid almost everywhere at the truncation
levels because the gradient of a Sobolev function vanishes
almost everywhere on a level set. Expanding
$|\nabla u|^2-|\nabla h_\sigma|^2$ as the squared gradient
difference plus twice the corresponding mixed term proves
\eqref{ASWT17aclampidentity}; on $Z_u$ use $\nabla u=0$.
No free-boundary integration by parts is involved.
The second sum is nonnegative, since
$|\nabla h_\sigma|^2\ge(\partial_t h_\sigma)^2\ge\beta^2$.
Drop it and use disjointness of $D_+$ and $D_-$ to bound
the right side by $2LB(|D_+|+|D_-|)$.
This proves \eqref{ASWT17aclampenergy}.\end{proof}

%% file: sections/04_height_strip.tex
\subsection{Truncating the height between two barriers}

The aim is to obtain an unweighted estimate in a thin strip containing
the zero set. We make the comparison in terms of a rescaled height,
so that the same construction applies to different slopes.

Fix positive admissible slopes and write
\begin{equation}\label{eq:height-map}
 \begin{gathered}
 a_\pm^2-\beta_\pm^2=S\ge0,\qquad
 T(t)\coloneqq a_+t^+-a_-t^-,\qquad A_* \coloneqq \max\{a_+,a_-\},\\
 w\coloneqq T^{-1}(u)=\frac{u^+}{a_+}-\frac{u^-}{a_-}.
 \end{gathered}
\end{equation}
The map $T$ is continuous and strictly increasing. Both $T$ and its
inverse are Lipschitz, although the Lipschitz constant of the inverse
can depend on the smaller slope. For a fixed unit vector $e$ retain
the notation of Lemma~\ref{ASWT18calibration}:
\[
 E(f;D)=\sum_{\sigma=\pm}\int_{D\cap\Omega_f^\sigma}
                  |\nabla f-a_\sigma e|^2,
 \qquad \mathcal F(f;D)=E(f;D)+S|Z_f\cap D|.
\]

\begin{lemma}[Comparison by truncation of the height]\label{ASWT18heightclamp}
Let $u$ be a Lipschitz local minimizer near the closure of a bounded
Lipschitz cylinder $\mathcal C=D'\times(t_-,t_+)$, take $e=e_n$,
and use the two positive admissible slopes in \eqref{eq:height-map}.
Suppose that smooth functions $h_-\le h_+$, defined near
$\overline{\mathcal C}$, satisfy
\[
 \partial_t h_\pm\ge c_*>0\quad\hbox{on }\mathcal C,
 \qquad h_-\le w\le h_+
            \quad\hbox{in the trace sense on }\partial\mathcal C.
\]
Set
\[
 \begin{gathered}
 \widehat w\coloneqq \max\{h_-,\min\{w,h_+\}\},\qquad
 v\coloneqq T(\widehat w),\\
 D_+\coloneqq \{w>h_+\}\cap\mathcal C,\qquad
 D_-\coloneqq \{w<h_-\}\cap\mathcal C,\qquad D_0\coloneqq D_+\cup D_-.
 \end{gathered}
\]
Then
\begin{equation}\label{ASWT18clampbound}
 E(u;D_0)+S|Z_u\cap D_0|
 \le A_*^2\sum_{\tau=\pm}
                  \int_{D_\tau}|\nabla h_\tau-e_n|^2.
\end{equation}
On $D_+$ the upper barrier replaces $w$, and on $D_-$ the lower
barrier replaces it. Either region can meet either phase. The bound
in \eqref{ASWT18clampbound} is independent of $c_*>0$.
\end{lemma}
\begin{proof}
Lipschitz composition gives Lipschitz $w,\widehat w,v$.
The boundary enclosure gives $\widehat w=w$ and $v=u$ in trace,
so $v-u\in W^{1,2}_0(\mathcal C)$ and its zero extension is
admissible, even if the truncation changes the sign of $w$.

For each fixed $x'$, strict monotonicity of $h_\tau(x',\cdot)$
implies that it has at most one zero. Fubini's theorem therefore gives
$|\{h_\tau=0\}\cap\mathcal C|=0$. On $D_\tau$ one has
$v=T(h_\tau)$, and on its part where $\sigma h_\tau>0$ the
Sobolev chain rule gives
\[
 |\nabla v-a_\sigma e_n|^2
           =a_\sigma^2|\nabla h_\tau-e_n|^2.
\]
Thus $|Z_v\cap D_0|=0$. On $\mathcal C\setminus D_0$,
$v=u$ and $\nabla v=\nabla u$ a.e., by the level-set rule for $v-u$.
Cancellation in \eqref{ASWT18calibratedcomparison} gives
\[
 \begin{split}
 E(u;D_0)+S|Z_u\cap D_0|
 &=\mathcal F(u;D_0)\le\mathcal F(v;D_0)=E(v;D_0)\\
 &\le A_*^2\sum_{\tau=\pm}
                 \int_{D_\tau}|\nabla h_\tau-e_n|^2.
 \end{split}
\]
This is \eqref{ASWT18clampbound}.
\end{proof}

\input{figures/03_height_strip}

\subsection{Interpolation between the cylinder faces and the quadratic strip estimate}

\begin{proposition}[Quadratic estimate from height closeness]
\label{ASWT18uniform}
Let $a_\pm,\lambda_\pm,S,T,A_*$ be as in \eqref{eq:height-map},
and let $u$ be a Lipschitz local minimizer near
$\overline{B_R(z)}$. Suppose, for a unit vector $e$, that
\begin{equation}\label{ASWT18heighthypothesis}
 |T^{-1}(u(x))-e\cdot(x-z)|\le\epsilon
       \quad(x\in B_R(z)),\qquad 0<\epsilon\le R/64.
\end{equation}
Then
\begin{equation}\label{ASWT18uniformenergy}
 \begin{split}
 &\sum_{\sigma=\pm}\int_{B_{7R/8}(z)\cap\Omega_u^\sigma}
                 |\nabla u-a_\sigma e|^2
       +S|Z_u\cap B_{7R/8}(z)|\\
 &\hspace{25mm}\le C_n A_*^2\epsilon^2R^{n-2}.
 \end{split}
\end{equation}
The constant $C_n$ depends only on dimension. The factor $A_*^2$
accounts for the slopes. The estimate holds for every $S\ge0$,
including $S=0$.
\end{proposition}
\begin{proof}
First suppose $R=1$, $z=0$, $e=e_n$ and $n\ge2$. Set
\[
 q\coloneqq \frac18,\qquad r_o\coloneqq \frac{15}{16},\qquad r_i\coloneqq \frac78,
 \qquad \ell\coloneqq \frac1{64},\qquad
 \mathcal C\coloneqq B'_{r_o}\times(-q,q).
\]
The horizontal faces of $\mathcal C$ are
$\overline{B'_{r_o}}\times\{q\}$ and
$\overline{B'_{r_o}}\times\{-q\}$
(see Figure~\ref{fig:height-strip}).
Its closure lies strictly inside $B_1$.
For $|x'|\le r_o$, each ball of radius $\ell$ about $(x',\pm q)$
also lies inside $B_1$, since its center has norm at most
$\sqrt{229}/16<61/64$. On an upper ball, the hypothesis gives
\[
 w\ge q-\ell-\epsilon\ge\frac6{64}>0,
\]
and on a lower ball it gives $w\le-6/64<0$. Thus each ball centered on the upper face lies in
$\Omega_u^+$, and each ball centered on the lower face lies in
$\Omega_u^-$. By Lemma~\ref{ASWbasicfacts}, $w$ is harmonic on these
balls, since it equals $u/a_+$ on the former and $u/a_-$ on the latter.

To estimate derivatives on the faces, set $f=w-x_n$.
Then $f$ is harmonic and $|f|\le\epsilon$ on each ball.
Choose a smooth radial kernel $\zeta$ of integral one supported in
$B_{\ell/2}$. On the concentric ball of radius $\ell/2$ the
mean-value property gives $f=\zeta*f$ and hence, for $j=1,2$,
\[
 |D^j f|\le\|f\|_\infty\|D^j\zeta\|_{L^1}
           \le C_n\|f\|_\infty,
\]
where the supremum is taken over the ball of radius $\ell$.
The strict geometric and sign inequalities above remain valid in a
neighborhood of the closed base, so the errors on the two faces
\[
 F_+(x')=w(x',q)-q,\qquad
 F_-(x')=w(x',-q)+q
\]
are smooth there and satisfy
\begin{equation}\label{eq:height-cap-derivatives}
 |F_\pm|\le\epsilon,\qquad
 |\nabla'F_\pm|+|D'^2F_\pm|\le C_n\epsilon
                      \quad(|x'|\le r_o).
\end{equation}

Interpolate the heights on the two faces by
\[
 H(x',t)=t+\frac{q+t}{2q}F_+(x')
                  +\frac{q-t}{2q}F_-(x').
\]
For $-q\le t\le q$ the coefficients are nonnegative and sum to one;
$H=w$ on both faces. The bounds for $F_\pm$ and differentiation give
\begin{equation}\label{ASWT18capbounds}
 \begin{gathered}
 |H-t|\le\epsilon,\qquad |w-H|\le2\epsilon,\\
 |\nabla H-e_n|\le C_n\epsilon,\qquad
 |\Delta H|\le C_n\epsilon,\\
 \partial_tH=1+\frac{F_+-F_-}{2q}
                 \ge1-8\epsilon\ge\frac78.
 \end{gathered}
\end{equation}
Here $\partial_{tt}H=0$, so \eqref{eq:height-cap-derivatives}
also bounds the Laplacian.

Choose a smooth radial function $\psi$ on the base, with
$0\le\psi\le1$, equal to zero on $B'_{7/8}$ and equal to one for
$|x'|\ge29/32$. Its first two derivatives can be bounded by
dimensional constants because the transition annulus is fixed.
Put
\[
 h_\pm(x',t)\coloneqq H(x',t)\pm2\epsilon\psi(x').
\]
The bound $|w-H|\le2\epsilon$ gives $h_-\le w\le h_+$ on the lateral
boundary, where $\psi=1$. The same inequalities hold on the two
faces since $H=w$ there. Throughout the cylinder,
\[
 |\nabla h_\pm-e_n|\le C_n\epsilon,
 \qquad \partial_t h_\pm=\partial_tH\ge\frac78.
\]
Apply Lemma~\ref{ASWT18heightclamp} to these functions. Since $D_0$,
the set where we replace $w$, is contained in $\mathcal C$, we obtain
\begin{equation}\label{ASWT18activebound}
 E(u;D_0)+S|Z_u\cap D_0|\le C_n A_*^2\epsilon^2.
\end{equation}

On the inner cylinder $\mathcal C_i=B'_{7/8}\times(-q,q)$ the
cutoff and its gradient vanish, so $h_-=h_+=H$. On
$\mathcal C_i\setminus D_0$ it follows that $w=H$ and
$\nabla w=\nabla H$ almost everywhere. On the nonzero part of that
set the actual sign $\sigma$ therefore satisfies
\[
 |\nabla u-a_\sigma e_n|^2
       =a_\sigma^2|\nabla H-e_n|^2
       \le C_n A_*^2\epsilon^2.
\]
On $\mathcal C_i\setminus D_0$ the zero set of $u$ is contained in
$\{H=0\}$. This set has zero volume
by $\partial_tH\ge7/8$ and Fubini. Adding these contributions to
\eqref{ASWT18activebound} controls
$E(u;\mathcal C_i)+S|Z_u\cap\mathcal C_i|$.

On $B_{7/8}\setminus\mathcal C_i$, $|x_n|\ge q$ and the
radius-$\ell$ ball lies in $B_1$ with $|x_n|\ge q-\ell=7/64>\epsilon$.
Each such ball lies entirely in one phase, so the same interior
derivative estimate gives
$|\nabla w-e_n|\le C_n\epsilon$ there; there are no zeros, and
integration of $|\nabla u-a_\sigma e_n|^2\le C_nA_*^2\epsilon^2$
completes \eqref{ASWT18uniformenergy}.

For $n=1$ work on $(-1,1)$ with $e=1$, reflecting if necessary.
Let $H$ be the affine interpolant of $w(-1)$ and $w(1)$.
The value hypothesis holds at the endpoints by continuity. Its slope
$b$ satisfies $|b-1|\le\epsilon$, hence $b>0$. The function
$v=T(H)$ has the endpoint traces of $u$ and a zero set of measure
zero. The energy inequality \eqref{ASWT18calibratedcomparison} on $(-1,1)$ yields
\[
 \begin{split}
 E(u;(-1,1))+S|Z_u\cap(-1,1)|
 &\le E(T(H);(-1,1))\\
 &\le 2A_*^2|b-1|^2\le2A_*^2\epsilon^2.
 \end{split}
\]
Restriction gives the desired bound on $(-7/8,7/8)$.

Finally, for general $R,z,e$, choose an orthogonal matrix $Q$ with
$Qe_n=e$ and set $\widehat u(y)\coloneqq u(z+RQy)/R$. Spatial rescaling
preserves local minimality and the slopes and weights. Positive
homogeneity of $T$ gives
\[
 T^{-1}(\widehat u(y))
          =\frac{T^{-1}(u(z+RQy))}{R}.
\]
The unit height error is $\epsilon/R\le1/64$. Transporting the
center and direction by the same map gives
\[
 E(u;B_{7R/8}(z))+S|Z_u\cap B_{7R/8}(z)|
 \le R^n C_n A_*^2(\epsilon/R)^2
 =C_n A_*^2\epsilon^2R^{n-2},
\]
which is \eqref{ASWT18uniformenergy}.
\end{proof}

\begin{corollary}[Equal-weight affine estimate]
\label{ASWT17auniformaffine}\label{ASWT17acapconstruction}
Let $\lambda_+=\lambda_-=\lambda>0$, set $\beta\coloneqq \sqrt2\lambda$,
and let $u$ be a Lipschitz local minimizer near
$\overline{B_R(z)}$. Suppose that $a\ge\beta$, $|e|=1$, and
\[
 |u(x)-a e\cdot(x-z)|\le\eta
       \quad(x\in B_R(z)),\qquad 0<\eta\le aR/64.
\]
Then
\begin{equation}\label{ASWT17auniformaffineenergy}
 \begin{split}
 &\int_{B_{7R/8}(z)\cap\{u\ne0\}}|\nabla u-ae|^2
       +(a^2-\beta^2)|Z_u\cap B_{7R/8}(z)|\\
 &\hspace{27mm}\le C_n\eta^2R^{n-2}.
 \end{split}
\end{equation}
In particular, when $n\ge2$, $R=1$, $z=0$, $e=e_n$ and
$a-\beta\ge9\eta$, the comparison on the two faces gives
\begin{equation}\label{ASWT17asupercriticalenergy}
 \int_{B_{7/8}\cap\{u\ne0\}}|\nabla u-ae_n|^2
                         \le C_n\eta^2.
\end{equation}
All constants are independent of the slope gap, the opening size
and any upper bound for $a$.
\end{corollary}
\begin{proof}
For equal weights we have $a_+=a_-=a$,
so $T(t)=at$, $A_*=a$ and $S=a^2-\beta^2$. The value hypothesis
is precisely \eqref{ASWT18heighthypothesis} with
$\epsilon=\eta/a$. Thus \eqref{ASWT18uniformenergy} has right
side $C_n a^2(\eta/a)^2R^{n-2}=C_n\eta^2R^{n-2}$, proving
\eqref{ASWT17auniformaffineenergy} in every dimension and for
all $a\ge\beta$.

For a direct proof in the supercritical case, use the same
$q,r_o,r_i,\mathcal C,\psi$. The superscript $\mathrm{val}$ stands for
\emph{value}. On the top and bottom faces we measure the error of
$u=aw$ relative to $ax_n$. For these errors, the interpolant
of the face values and the two barriers, write
\begin{equation}\label{eq:cylinder-face-values}
 \begin{aligned}
 F^{\rm val}_+(x')&\coloneqq u(x',q)-aq=aF_+(x'),\\
 F^{\rm val}_-(x')&\coloneqq u(x',-q)+aq=aF_-(x'),\\
 H^{\rm val}&\coloneqq aH,\qquad
 h^{\rm val}_\pm\coloneqq H^{\rm val}\pm2\eta\psi.
 \end{aligned}
\end{equation}
Multiplying
\eqref{eq:height-cap-derivatives} by $a$ gives
\begin{equation}\label{ASWT17acapderivatives}
 |F^{\rm val}_\pm|\le\eta,
 \qquad |\nabla'F^{\rm val}_\pm|+|D'^2F^{\rm val}_\pm|
                                               \le C_n\eta.
\end{equation}
Since $H^{\rm val}$ interpolates the actual values of $u$ on the
two faces, the scaled version of \eqref{ASWT18capbounds} is
\begin{equation}\label{ASWT17aHbounds}
 \begin{gathered}
 |H^{\rm val}-at|\le\eta,\qquad |u-H^{\rm val}|\le2\eta,\\
 |\nabla H^{\rm val}-ae_n|+|\Delta H^{\rm val}|\le C_n\eta,
 \qquad \partial_tH^{\rm val}\ge a-8\eta.
 \end{gathered}
\end{equation}
The barriers enclose $u$ on the lateral boundary and on both faces.
For $W^{\rm val}_+=(u-h^{\rm val}_+)^+$ and
$W^{\rm val}_-=(h^{\rm val}_--u)^+$ one has throughout
$\mathcal C$
\begin{equation}\label{ASWT17abarrierbounds}
 \begin{gathered}
 |\Delta h^{\rm val}_\pm|\le C_n\eta,\qquad
 0\le W^{\rm val}_\pm\le2\eta,\\
 \partial_t h^{\rm val}_\pm\ge a-8\eta\ge\beta+\eta.
 \end{gathered}
\end{equation}
Thus the monotonicity hypothesis of the independent ordered-barrier
Lemma~\ref{ASWT17aclamplemma} holds on the entire cylinder with
the numerical choice $K_n=9$. Its energy bound is
$2LB|\mathcal C|\le C_n\eta^2$ with $L=C_n\eta$ and
$B=2\eta$. On $\mathcal C_i$ we have $\psi=0$, so \eqref{eq:cylinder-face-values}
gives $h^{\rm val}_+=h^{\rm val}_-=H^{\rm val}$ there. Thus
the gradient difference vanishes almost everywhere where
$u=H^{\rm val}$, and the bound controls the complementary set.
Equation~\eqref{ASWT17aHbounds} then controls the affine residual
on $\mathcal C_i$. Outside that cylinder in $B_{7/8}$, the
harmonic estimate near the two faces in the preceding proof bounds
$|\nabla u-ae_n|$ by $C_n\eta$. This also proves
\eqref{ASWT17asupercriticalenergy} using barriers for $u$ itself, with
the same domain and dimension-only constant.
\end{proof}

For unequal weights an ordinary value bound also supplies an explicit
height hypothesis. Put $m_* \coloneqq \min\{a_+,a_-\}>0$. If
\[
 |u(x)-T(e\cdot(x-z))|\le\eta\le m_*R/64
                         \quad(x\in B_R(z)),
\]
the $1/m_*$-Lipschitz inverse implies
\eqref{ASWT18heighthypothesis} with $\epsilon=\eta/m_*$. Hence
the right side of \eqref{ASWT18uniformenergy} is at most
$C_n(A_*/m_*)^2\eta^2R^{n-2}$. By \eqref{eq:common-excess},
\[
 \frac{A_*}{m_*}
 =\sqrt{\frac{S+\max\{\beta_+^2,\beta_-^2\}}{S+\min\{\beta_+^2,\beta_-^2\}}}
 \le\frac{\max\{\beta_+,\beta_-\}}{\min\{\beta_+,\beta_-\}}.
\]
This is uniform over admissible slopes for fixed positive weights.
At zero error $u$ is the reference profile. At positive error the
value or height hypothesis keeps the top and bottom faces within the respective open phases;
no connectivity of phase fibers or graph assumption enters the comparison.

%% file: figures/03_height_strip.tex
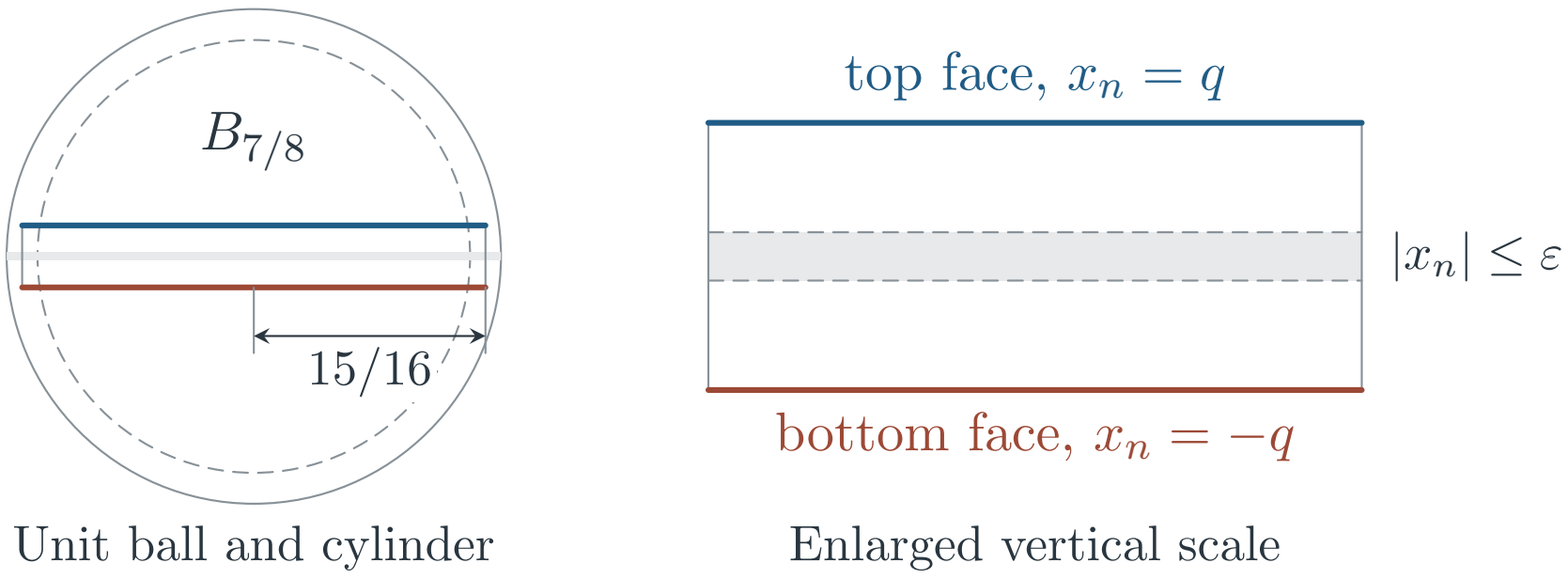
\begin{figure}[htbp]
\centering
\begin{tikzpicture}[asw,x=1cm,y=1cm]
\begin{scope}
\draw[aswGray] (0,0) circle (1.74);
\draw[guide] (0,0) circle (1.5225);
\begin{scope}
\clip (0,0) circle (1.74);
\fill[aswGray!20] (-1.75,-.027) rectangle (1.75,.027);
\end{scope}
\draw[aswGray] (-1.631,-.218) rectangle (1.631,.218);
\draw[plusline] (-1.631,.218)--(1.631,.218);
\draw[minusline] (-1.631,-.218)--(1.631,-.218);
\node at (0,.81) {$B_{7/8}$};
\draw[aswGray,thin] (0,-.22)--(0,-.68) (1.631,-.22)--(1.631,-.68);
\draw[aswInk,thin,<->] (0,-.56)--(1.631,-.56)
  node[midway,below=1pt,note,fill=white,inner sep=1pt] {$15/16$};
\node[note] at (0,-2.05) {Unit ball and cylinder};
\end{scope}
\begin{scope}[shift={(5.5,0)}]
\fill[aswGray!20] (-2.3,-.17) rectangle (2.3,.17);
\draw[guide] (-2.3,.17)--(2.3,.17) (-2.3,-.17)--(2.3,-.17);
\draw[aswGray] (-2.3,-.94) rectangle (2.3,.94);
\draw[plusline] (-2.3,.94)--(2.3,.94);
\draw[minusline] (-2.3,-.94)--(2.3,-.94);
\node[above,text=aswBlue] at (0,1.02) {top face, $x_n=q$};
\node[below,text=aswRed] at (0,-1.02) {bottom face, $x_n=-q$};
\node[anchor=west,note] at (2.42,0) {$|x_n|\le\varepsilon$};
\node[note] at (0,-2.05) {Enlarged vertical scale};
\end{scope}
\end{tikzpicture}
\caption{The cylinder $B'_{15/16}\times(-q,q)$ in Proposition~\ref{ASWT18uniform}, with $q=1/8$. The dashed circle bounds the ball where the energy is estimated. The shaded strip contains $Z_u$. The two horizontal faces lie in the open phases, where the boundary heights can be estimated by harmonicity.}
\label{fig:height-strip}
\end{figure}

%% file: sections/05_compactness.tex
\section{Limits of the normalized errors on the two phases}\label{sec:compactness}

Throughout this section we keep the gradients given in the
approximation hypothesis. Even when other gradients would reduce
the error on a smaller ball, we need estimates for the prescribed
ones. We choose the translations separately by averaging over
each phase in $B_1$.

Suppose first that the $L^2$ norms of the minimizers are bounded.
If a two-phase point stays in a fixed interior ball along a subsequence,
the boundaries of the two phases have a common limiting plane. If every compact
subset is eventually free of two-phase points, the limiting planes may
be separated. We treat unbounded $L^2$ norms separately, since the
comparison slopes may then tend to infinity.
Theorem~\ref{thm:original-limiting-alternatives} collects these three
cases and identifies the limit in each one.

\input{sections/05_original_witnesses}
\input{sections/05_pressure_compactness}

\input{sections/05_separated_phases}
\hypersetup{bookmarksdepth=3}
\input{sections/05_divergent_height}
\input{sections/05_divergent_rate}

\input{sections/05_limiting_alternatives}
\hypersetup{bookmarksdepth=2}

%% file: sections/05_original_witnesses.tex
\subsection{Representations at a bounded two-phase center}

\begin{lemma}\label{ASWrepresentationreduction}
Fix positive weights and $K<\infty$. Let $u$ minimize on $B_1$,
with $\|u\|_{L^2(B_1)}\le K$ and $0\in\Gamma''_u$.
There is $\varepsilon_*>0$, depending only on
$n,K,\lambda_\pm$, with the following property. If
\[
 p=(\nu_+\cdot x-b_+)^+-(\nu_-\cdot x-b_-)^-\in\TP,
 \qquad M(u,\nu_\pm,1,0)<\varepsilon_*,
\]
then the vectors in this representation satisfy
$\nu_\pm=a_\pm e$, where $|e|=1$, both $a_\pm$ are positive,
and $(a_+,a_-)\in\mathcal S_\lambda$.
Thus the given vectors themselves are admissible, so no change in the weighted error is necessary.
\end{lemma}
\begin{proof}
Write $l_\pm\coloneqq \nu_\pm\cdot x-b_\pm$. If both vectors are
nonzero, harmonicity of $p$ in its nonzero phases implies
\begin{equation}\label{ASWrepresentationplanes}
 \{l_+=0\}\cap\{l_-<0\}=\varnothing,
 \qquad
 \{l_-=0\}\cap\{l_+>0\}=\varnothing.
\end{equation}
At the first intersection $p=l_+^++l_-<0$ locally, but its
Laplacian contains $|\nu_+|\HH^{n-1}\lfloor\{l_+=0\}$, contradicting
harmonicity. At the second intersection the positive phase contains
the term $-|\nu_-|\HH^{n-1}\lfloor\{l_-=0\}$. For $n\ge2$,
a nonconstant affine function on a hyperplane takes both signs;
thus the exclusions force parallel normals. For $n=1$ this is automatic.

If $\nu_+=ae$, $\nu_-=be$ with $a,b>0$, the exclusions give
$b_-/b\le b_+/a$. This is an ordered representation of the form \eqref{eq:planar-profile}, and Lemma~\ref{structureofTP} gives the required
slope pair. If instead $\nu_+=ae$, $\nu_-=-be$, the exclusions
force the two planes to coincide, say at $e\cdot x=c$.
Then $p=(a-b)(e\cdot x-c)^+$ is a one-phase profile; its
nonzero coefficient is critical. A zero vector must contribute zero, since otherwise the other
interface has a gradient jump inside a nonzero phase; the remaining
term is a critical one-plane. Two zero vectors give a constant.
A nonzero constant cannot minimize globally: cutting it to zero on
$B_{R/2}$ and interpolating linearly to its trace on $\partial B_R$
saves $cR^n$ in potential at a cost $CR^{n-2}$. The zero function
is excluded from $\TP$.

It remains to exclude the zero-vector and opposite-vector
possibilities uniformly. Apply Lemma~\ref{ASWinterioranchor}
with $\theta=1/2$ and $\eta=3/4$. Both phases meet $B_{1/2}$.
Let $L,m_*,e_*$ be its constants, increasing $L$ if needed so
that $|u|\le L$ on $B_{3/4}$. The triangle inequalities in the
weighted space $L^2(u^\pm dx;B_{3/4})$ give, for arbitrary
vectors with $M\le\varepsilon$,
\[
 \frac{\sqrt{e_*}-\varepsilon}{\sqrt{L|B_{3/4}|}}
 \le |\nu_\pm|
 \le L+\frac{\varepsilon}{\sqrt{m_*}}.
\]
Thus zero vectors are excluded when $\varepsilon$ is small.
If opposite vectors could occur for arbitrarily small errors,
choose a sequence with errors tending to zero and write
$\nu_{j,+}=a_je_j$, $\nu_{j,-}=-b_je_j$.
The bounds and compactness give, after extraction,
\[
 \begin{gathered}
 a_j\to a>0,\qquad b_j\to b>0,\qquad e_j\to e,\\
 u_j\to u_0\quad\text{in }C^0_{\rm loc}(B_{3/4})\cap W^{1,2}(B_{3/4}),\\
 0\in\Gamma_{u_0}^+\cap\Gamma_{u_0}^-.
 \end{gathered}
\]
The last assertion is nondegeneracy. Vanishing weighted error gives
\[
 \nabla u_0=ae\text{ on }\Omega_{u_0}^+,
 \qquad \nabla u_0=-be\text{ on }\Omega_{u_0}^-.
\] As in the component
argument of Corollary~\ref{ASWanchoredlimit}, each connected component fills the cap where its affine formula has the
prescribed sign. For each sign the component with the origin on its boundary must be
$\{e\cdot x>0\}\cap B_{3/4}$. This would make
the two phases overlap. The contradiction proves the assertion.
\end{proof}

\subsection{Bounds for the prescribed gradients on the unit ball}

For this subsection consider arbitrary admissible gradients satisfying
\begin{equation}\label{eq:original-bounded-data}
 \begin{gathered}
 u_j\in F(d_j,a_{\pm,j}e_n,1,0),\qquad
 \|u_j\|_{L^2(B_1)}\le K,\qquad 0\in\Gamma_{u_j},\\
 0<d_j\longrightarrow0.
 \end{gathered}
\end{equation}
For each $j$ we have rotated the common direction to $e_n$. It changes neither the fitting ball nor the tolerance.
Write $u_j^+\coloneqq \max\{u_j,0\}$, $u_j^-=\max\{-u_j,0\}$,
$\Omega_j^\pm=\{u_j^\pm>0\}$ and $Z_j=\{u_j=0\}$.
On each nonempty phase with $a_{\pm,j}>0$, take the mean on the
original fitting ball,
\begin{equation}\label{eq:original-ball-means}
 c_{\pm,j}
 =\frac1{|\Omega_j^\pm\cap B_1|}
       \int_{\Omega_j^\pm\cap B_1}
       \left(x_n-\frac{u_j}{a_{\pm,j}}\right).
\end{equation}
These are the unique minimizing translations for the individual squared
value errors on the original phases in $B_1$. They need not be
ordered, and their choice does not impose optimality on the slopes.
All subsequent extractions are common to both signs and to a
countable exhaustion of $B_1$ by compact subballs. In dimension one,
integrals on a thin disk use counting measure on its single point.

\begin{lemma}[Limiting caps]\label{lem:original-cap-limit}
Under \eqref{eq:original-bounded-data}, the slopes are uniformly
bounded. After passage to a subsequence, $a_{\pm,j}\to a_{\pm,0}$ and
$u_j\to u_0$ locally uniformly and strongly in $W^{1,2}_{\rm loc}(B_1)$.
For each sign with $u_0^\pm\not\equiv0$, the limiting slope
satisfies $a_{\pm,0}\ge\beta_\pm$ and the corresponding phase
occupies a single cap,
\begin{equation}\label{eq:original-cap-limit}
 \begin{gathered}
 D_\pm=B_1\cap\{\pm(x_n-h_\pm)>0\},\\
 u_0^\pm=a_{\pm,0}\bigl(\pm(x_n-h_\pm)\bigr)^+.
 \end{gathered}
\end{equation}
At least one cap has the origin on its boundary. If both phases are
present in the limit, then $h_-\le h_+$. Set $D_\pm=\emptyset$ for
a phase absent in the limit. On each compact subset of
$B_1\setminus\overline{D_\pm}$ we have $u_j^\pm=0$ for all large $j$.
If, in addition, $z_j\in\Gamma''_{u_j}\cap B_\theta$ for a fixed
$\theta<1$, both limiting phases are nonempty and $h_+=h_-=0$.
\end{lemma}
\begin{proof}
Lemma~\ref{ASWinterioranchor} bounds both slopes,
since at least one phase meets every neighborhood of zero. It
also excludes a zero slope for a phase present on a
fixed compact subball, once $j$ is large. Thus each nonempty limiting phase
has slope at least $\beta_\sigma$. Proposition~\ref{LipProp} and
Lemma~\ref{ASWcompactness}, followed by diagonal extraction, give
the asserted convergence. On a ball compactly contained in a
nonzero phase of $u_0$, the functions eventually have that same
sign and converge harmonically. The lower bound for $u_j^\sigma$
on a smaller ball and the weighted error imply
$\nabla u_0=a_{\sigma,0}e_n$ there.

On each component, subtraction of the affine function gives a
constant. The component is open and closed in its connected cap:
continuity keeps a relative boundary value inside that cap nonzero.
Thus it fills the cap. Same-sign caps are nested and intersect, so
each sign has at most one component; disjointness gives $h_-\le h_+$.

Outside the closed limiting cap, uniform convergence to zero and
\eqref{ASWclearing} on finitely many doubled interior balls eliminate
the sign on each compact set. This also applies locally everywhere
when that sign vanishes in the limit. Pass to a subsequence with $0\in\Gamma_{u_j}^\sigma$ for one fixed sign
$\sigma$. By nondegeneracy at every sufficiently small fixed radius,
$\Omega_{u_0}^\sigma$ has points arbitrarily close to zero. Since
$u_0(0)=0$, it follows that $h_\sigma=0$.

For the last assertion extract $z_j\to z_0\in\overline{B_\theta}$.
Nondegeneracy on balls about $z_j$ of each fixed sufficiently small
radius preserves both signs at $z_0$. Hence both cap planes pass
through $z_0$, so $h_+=h_-=z_{0,n}$. At least one of these heights
is zero by the preceding argument, proving the claim.
\end{proof}

The conclusion about contact also holds for gradients given
in the vector representation of Lemma~\ref{ASWrepresentationreduction}.
Indeed, put
\[
 l\coloneqq (1-\theta)/2,\qquad \widehat u_j(y)\coloneqq u_j(z_j+ly)/l.
\]
Then
\[
 \|\widehat u_j\|_{L^2(B_1)}\le l^{-1-n/2}K,
 \qquad M(\widehat u_j,\nu_{\pm,j},1,0)
       \le l^{-(n+1)/2}d_j\longrightarrow0.
\]
The representation lemma shows that the given vectors are admissible, and
the subsequent means remain those on $B_1$.

Local convergence gives no control near $\partial B_1$, yet the
translations in \eqref{eq:original-ball-means} involve the whole
ball. We therefore fix an interior point of the limiting phase
and integrate along rays from this point to $\partial B_1$.
The two integrals below serve different purposes. The first
compares nonnegative functions, while the second retains the
signed affine function even where it is negative.
\begin{lemma}[Integration along rays from an interior point]\label{ASWT22rays}
Fix a nonempty limiting phase in Lemma~\ref{lem:original-cap-limit} and
choose a fixed point $p\in D_\pm$. Suppressing the index and
sign, put
\[
 \begin{gathered}
 E\coloneqq \sigma e_n,\qquad a\coloneqq a_{\sigma,j},\qquad f\coloneqq u_j^\sigma/a,\\
 \Omega\coloneqq \{f>0\},\qquad b\coloneqq E\cdot p-f(p),\qquad t\coloneqq E\cdot x-b.
 \end{gathered}
\]
Then $b\to\sigma h_\sigma$, and for all large $j$,
\begin{equation}\label{ASWT22raybound}
 \begin{split}
 \int_{B_1}|f-t^+|+\int_{\Omega\cap B_1}|f-t|&\le C d_j,\\
 |c_{\sigma,j}-\sigma b|&\le C d_j.
 \end{split}
\end{equation}
The constant may depend on the fixed surviving cap and the point $p$,
as well as $n,K,\lambda_\pm$. Both integrals are over the original
fitting ball, including its outer collar.
\end{lemma}
\begin{proof}
Write $d\coloneqq d_j$. The weighted hypothesis gives
\begin{equation}\label{eq:ray-weighted-energy}
 \int_{\Omega\cap B_1} f|\nabla f-E|^2\le d^2/a^3\le C d^2.
\end{equation}
On a fixed ball about $p$ inside the limiting cap, $f$ is eventually
harmonic and bounded below, with $c\le t(p)=f(p)\le C$.
The harmonic mean-value estimate and \eqref{eq:ray-weighted-energy}
give $|\nabla f-E|\le Cd$ on a smaller ball. Integration from $p$
then gives $|f-t|\le Cd$ there.

For almost every direction $\omega\in\mathbb S^{n-1}$ follow
the ray $x=p+l\omega$, beginning at a fixed radius $l_0>0$
inside this ball and ending at its first intersection with
$\partial B_1$. Its length is at most $2$, and
\[
 l_0^{n-1}\le l^{n-1}\le2^{n-1}\qquad(l\ge l_0).
\]
Set $F\coloneqq f^{3/2}$ and $G=(t^+)^{3/2}$. Along the ray,
\[
 F'=\tfrac32\sqrt f\,t'+e,
 \qquad e=\tfrac32\sqrt f\,(\nabla f-E)\cdot\omega,
 \qquad t'=E\cdot\omega.
\]
These identities include the zero set by the Sobolev chain rule.
Equation \eqref{eq:ray-weighted-energy} gives
$\int_{\mathbb S^{n-1}}\int_{l\ge l_0}|e|^2\,dl\,d\omega
\le Cd^2$.
For $t'\le0$, the differences $F-G$ and $\sqrt f-\sqrt{t^+}$ have the same sign, so
\[
 (|F-G|)'+\tfrac32|t'|\,|\sqrt f-\sqrt{t^+}|\le |e|
 \quad\hbox{a.e.}
\]
Thus both the supremum of $|F-G|$ and the integral of the
second term are bounded by
$D(\omega)=C(d+\int|e|\,dl)$, and
$\int D(\omega)^2\,d\omega\le Cd^2$.
For $t'>0$, $t\ge c>0$ on the entire segment and
\[
 |\sqrt f-\sqrt t|
 =\frac{|F-G|}{f+\sqrt{ft}+t}\le C|F-G|.
\]
The differential inequality
$(|F-G|)'\le C|F-G|+|e|$, multiplied by $e^{-Cl}$,
gives the same supremum bound.
If $t'\ge-c/4$, with a smaller fixed $c$ if necessary, then
$t\ge c/2$ all along the ray and $|f-t|\le C|F-G|$.
For the remaining directions $|t'|$ is bounded below; use the
bound on the integral of the square-root difference and the elementary inequality
\[
 |f-t^+|\le C\bigl(|F-G|+|\sqrt f-\sqrt{t^+}|\bigr),
\]
whose constant is uniform since $t^+$ is bounded. Integration
first along the rays and then in $\omega$, together with the estimate
on the ball about $p$, proves
$\int_{B_1}|f-t^+|\le Cd$.
The same bounds also give
\begin{equation}\label{eq:ray-negative-cubic}
 \int_{B_1\cap\{t<0\}}f^3
 +\int_{B_1\cap\{t=0\}}f^3\,d\HH^{n-1}\le Cd^2.
\end{equation}
For the volume term $G=0$ on $\{t<0\}$. For the plane term,
radial projection from $p$ onto the sphere has Jacobian
$t(p)/|x-p|^n$, bounded below on this plane inside $B_1$.
Thus its integral is controlled by $\int D^2$. In dimension one
there are two ray directions, and the plane integral is counting
measure; the same calculation applies.

To control the depth on $\Omega\cap\{t<0\}$, put
$X\coloneqq x-p$, $c_0=t(p)>c>0$ and $V_R=B_R\cap\{t<0\}$,
$|p|<R<1$. Then $X\cdot E=t-c_0\le-c_0$; its spherical
normal component is positive and its planar normal component is
$-c_0$. At almost every radius, the divergence theorem gives
\[
 \int_{V_R}\operatorname{div}(Xf^3)\ge-Cd^2
\]
by \eqref{eq:ray-negative-cubic}. Expanding the divergence and
using Cauchy--Schwarz in \eqref{eq:ray-weighted-energy} gives
\[
 3c_0\int_{V_R}f^2
 \le n\int_{V_R}f^3
      +Cd\left(\int_{V_R}f^3\right)^{1/2}+Cd^2
 \le Cd^2.
\]
The boundary integral of $\operatorname{div}(X(-t)f^2)$
is nonnegative, because its planar contribution is zero.
Its expansion, discarding the nonpositive terms, yields with
$I_R=\int_{V_R}(-t)f$,
\[
 2c_0I_R\le C\int_{V_R}f^2+Cd I_R^{1/2}.
\]
Here $-t$ is uniformly bounded, and the last term is bounded
by the weighted Cauchy--Schwarz inequality. Young's inequality
and then $R\uparrow1$ give
\begin{equation}\label{eq:ray-negative-depth-value}
 \int_{B_1\cap\{t<0\}}(-t)f\le Cd^2.
\end{equation}
These integrations use local Lipschitz regularity on compact
subdomains; monotone convergence removes the outer truncation.

Consider now $x\in\Omega$ with $t(x)<-2d$ and $|x|<1-2d$.
The contrapositive of \eqref{ASWclearing} on $B_{d/2}(x)$
supplies a point $y$ in that ball with $f(y)\ge c_1d$.
The mean-value inequality for the subharmonic function $f$ on
$B_{d/2}(y)$ gives $\int_{B_d(x)}f\ge c_2d^{n+1}$.
For $z\in B_d(x)$ we have $t(z)<0$ and
$-t(x)\le2(-t(z))$. Multiply the preceding lower bound by
$-t(x)$, integrate over these centers, and use Fubini:
\[
 d^{n+1}\int_{\Omega\cap\{t<-2d\}\cap B_{1-2d}}(-t)
 \le C d^n\int_{B_1\cap\{t<0\}}(-t)f\le Cd^{n+2}.
\]
The annulus $B_1\setminus B_{1-2d}$ has volume $O(d)$, the function $(-t)^+$ is bounded there, and
on $-2d\le t<0$ the depth is at most $2d$.
Consequently $\int_{\Omega\cap\{t<0\}}(-t)\le Cd$.
Since $|f-t|=|f-t^+|$ for $t\ge0$ and equals
$|f-t^+|+(-t)$ on $\Omega\cap\{t<0\}$, this proves the second
integral in \eqref{ASWT22raybound}.
Finally the ball about $p$ gives $|\Omega\cap B_1|\ge c>0$ and
\[
 c_{\sigma,j}-\sigma b
 =-\frac{\sigma}{|\Omega\cap B_1|}\int_{\Omega\cap B_1}(f-t).
\]
The translation bound follows without altering the fitting set.
\end{proof}

\subsection{Two local maximum estimates}

We use De Giorgi's iteration over superlevel sets, as in
\cite[Chapter~7, Theorems~7.2 and~7.3]{Giusti}. We give the
argument because in the second estimate the integration set is
a single phase with no a priori boundary regularity. We first
establish an energy inequality on each superlevel set, then
control the variation of the truncated function across the
phase boundary.
\begin{lemma}\label{ASWT22sup}
Let $G$ be an open set on which the minimizer $u$ has a uniform
Lipschitz bound. For concentric balls $B_r\subset B_R$ with
$0<r<R$ and $\overline{B_R}\subset G$, we have
\begin{equation}\label{ASWT22maximum}
 \sup_{B_r\cap D}v^+
 \le C(R-r)^{-n}\int_{B_R\cap D}v^+
\end{equation}
in each of the following two cases.
\begin{enumerate}
\item $D=G$ and $v=\pm(T^{-1}u-x_n+b)$, where
$T(t)=a_+t^+-a_-t^-$ and $a_\pm$ are positive admissible slopes with fixed positive lower and finite upper bounds;
\item $D=\Omega_u^\pm$ and
$v=u^\pm-\beta_\pm(E\cdot x-b)$, where $E=\sigma e_n$.
\end{enumerate}
The constant depends only on dimension, the stated Lipschitz
and slope bounds, and the weights. It is independent of the
translation $b$, the center and the radii of the balls.
We set the left-hand side equal to zero if $B_r\cap D=\emptyset$.
\end{lemma}
\begin{proof}
Fix the outer ball, set $H\coloneqq \sup_{B_R\cap D}v^+$, and write
$A(k,s)\coloneqq D\cap B_s\cap\{v>k\}$ for $k\ge0$.
The assertion is immediate if $H=0$; otherwise $H$ is finite.
Let $m=(r+R)/2$. We first prove
\begin{equation}\label{eq:maximum-phase-energy}
 \int_{A(k,m)\cap\{u\ne0\}}|\nabla v|^2
 \le \frac{CH^2}{(R-r)^2}|A(k,R)|.
\end{equation}
In the first case choose $0\le\zeta\le1$, equal to zero on
$B_m$, equal to one near $\partial B_R$, and with
$|\nabla\zeta|\le C/(R-r)$.
Write $v=\tau(T^{-1}u-x_n+b)$ with $\tau\in\{-1,1\}$.
For $\epsilon>0$ put
\[
 v_*=\min\{v,k+\epsilon+H\zeta\},\qquad
 u_*=T(x_n-b+\tau v_*).
\] The function $u_*$ is a Lipschitz competitor equal to $u$ near the sphere.
On the changed set the new height is
$x_n-b\pm(k+\epsilon+H\zeta)$. Its zero set has Lebesgue
measure zero for almost every $\epsilon>0$: for each $x$,
exactly one value of $\epsilon$ could make this expression zero,
and Fubini applies. In the energy inequality
\eqref{ASWT18calibratedcomparison}, the contribution of the original zero set is
nonnegative, whereas the new zero set contributes nothing
where $u$ has been changed.
The new squared phase error is at most
$C H^2|\nabla\zeta|^2$. The positive lower slope bound controls
$|\nabla v|^2$ on the old nonzero phases. Letting admissible
$\epsilon\searrow0$ proves \eqref{eq:maximum-phase-energy}.

In the second case the removal inequality
\eqref{eq:phase-removal-inequality}, with $q=E$, says
$\int_D\nabla v\cdot\nabla\psi\le0$ for every nonnegative
compactly supported Lipschitz test. The formula for $v$ defines
it on the whole region. Test with
$(1-\zeta)^2(v-k)^+$. Absorbing the cross term by
$2ab\le a^2/2+2b^2$ gives \eqref{eq:maximum-phase-energy},
now on $D$ throughout. This test remains nonnegative even
where the phase is absent.

Choose $0\le\phi\le1$, equal to one on $B_r$, supported in
$B_m$, and with $|\nabla\phi|\le C/(R-r)$. Set
$g\coloneqq \phi((v-k)^+)^2$. The gradient estimate and
Cauchy--Schwarz give
\begin{equation}\label{eq:maximum-phase-variation}
 \int_{D\cap\{u\ne0\}}|\nabla g|
 \le \frac{CH^2}{R-r}|A(k,R)|.
\end{equation}
In the first case $D=G$ and $\nabla v=\pm e_n$ on $Z_u$.
Thus $2\phi(v-k)^+\nabla v$ has fixed direction and nonnegative
magnitude. The identity $\int\partial_ng=0$ bounds its absolute
integral on $Z_u$ by $\int_{\{u\ne0\}}|\partial_ng|$ and the cutoff
term $\int_{Z_u}|\partial_n\phi|((v-k)^+)^2$. Therefore
\eqref{eq:maximum-phase-variation} also controls
$\int_{Z_u}|\nabla g|$.

In the second case put $\nu\coloneqq \Delta u^\sigma\ge0$.
Applying \eqref{eq:phase-removal-inequality} with $q=\pm e_i$ shows
that both $\nu\pm\beta_\sigma\partial_i\chi_D$ are positive
distributions. They are Radon measures: on a compact set,
testing against a fixed smooth nonnegative majorant of one
bounds the action on every test by its supremum norm.
Thus $\beta_\sigma|\partial_i\chi_D|\le\nu$, and summing
coordinates bounds $|D\chi_D|$ by $C_n\nu/\beta_\sigma$.
The product rule for $g\chi_D$ gives
\[
 |D(g\chi_D)|(\R^n)
 \le\int_D|\nabla g|+\frac{C_n}{\beta_\sigma}\int g\,d\nu.
\]
Also
$\int g\,d\nu=-\int_D\nabla g\cdot\nabla u^\sigma
\le L\int_D|\nabla g|$. Mollification of $g$, uniformly in value
and with gradients in $L^1$, justifies the product and testing rules
against the finite measures and bounded $\nabla u^\sigma$.
In both cases,
\begin{equation}\label{eq:maximum-bv-bound}
 |D(g\chi_D)|(\R^n)
 \le \frac{CH^2}{R-r}|A(k,R)|,
\end{equation}
where in the first case $g\chi_D=g$.

For completeness the Sobolev estimate used here follows directly
from integration on lines. For smooth compactly supported $G$,
put $G_i(\widehat x_i)\coloneqq \int|\partial_iG|\,dx_i$; then
$|G|\le G_i$ for each $i$. Repeated H\"older gives
\[
 \int_{\R^n}\prod_{i=1}^n G_i(\widehat x_i)^{1/(n-1)}
 \le\prod_{i=1}^n\left(\int_{\R^{n-1}}G_i\right)^{1/(n-1)}.
\]
Indeed, integrate first in $x_n$ using H\"older on the first
$n-1$ factors, then separate the last factor by H\"older with
exponent $n-1$ and apply the same inequality in dimension
$n-1$; dimension two is Fubini's theorem.
Consequently $\|G\|_{n/(n-1)}\le C_n\int|\nabla G|$.
Mollification and Fatou extend this to compactly supported
functions of bounded variation. With
$G=g\chi_D$, \eqref{eq:maximum-bv-bound} implies, for $l>k$,
\begin{equation}\label{eq:maximum-level-estimate}
 (l-k)^2|A(l,r)|^{1-1/n}
 \le \frac{CH^2}{R-r}|A(k,R)|\qquad(n>1).
\end{equation}
For $n=1$ the left side is $(l-k)^2$ whenever $A(l,r)$ is
nonempty, by the one-dimensional supremum estimate for $BV$.

Fix $0<\vartheta<2^{-n}$.
For $n>1$ take
$k_i=\vartheta H(1-2^{-i-1})$ and
$r_i=r+2^{-i}(R-r)$.
With $Y_i=|A(k_i,r_i)|/(R-r)^n$, the level estimate gives
$Y_{i+1}\le K_0 B^iY_i^{1+\alpha}$, where
$\alpha=1/(n-1)$ and $K_0,B>1$ depend only on the stated
bounds and $\vartheta$. If
$Y_0\le K_0^{-1/\alpha}B^{-1/\alpha^2}$, induction yields
$Y_i\le K_0^{-1/\alpha}B^{-1/\alpha^2-i/\alpha}$.
Thus $\sup_{B_r\cap D}v^+\le\vartheta H$.
If this smallness fails, $k_0|A(k_0,R)|\le\int_{B_R\cap D}v^+$
gives $H\le C_\vartheta(R-r)^{-n}\int v^+$.
For $n=1$, set $k\coloneqq \vartheta H/2$ and $l=\vartheta H$ in the
one-dimensional version of \eqref{eq:maximum-level-estimate}.
Either the integral is at least a fixed multiple of
$H(R-r)$, or the higher superlevel set is empty.
We have proved in every dimension
\[
 \sup_{B_r\cap D}v^+
 \le\vartheta\sup_{B_R\cap D}v^+
       +C_\vartheta(R-r)^{-n}\int_{B_R\cap D}v^+.
\]
With $s_i=R-2^{-i}(R-r)$, iteration gives
\[
 \sup_{B_r\cap D}v^+
 \le\vartheta^N\sup_{B_R\cap D}v^+
  +\frac{2^nC_\vartheta}{(R-r)^n}
       \left(\sum_{i=0}^{N-1}(2^n\vartheta)^i\right)
       \int_{B_R\cap D}v^+.
\]
Let $N\to\infty$; $2^n\vartheta<1$ and the outer supremum is
finite. This proves \eqref{ASWT22maximum}.
\end{proof}

\subsection{Quantitative control from an interior contact}

\begin{proposition}\label{ASWT22contact}
Assume \eqref{eq:original-bounded-data} and suppose
$z_j\in\Gamma''_{u_j}\cap B_\theta$ for some fixed $\theta<1$.
For every $R<1$ and all sufficiently large $j$,
\begin{equation}\label{ASWT22control}
 \begin{split}
 \max_{\sigma=\pm}|c_{\sigma,j}|
 +\|T_j^{-1}u_j-x_n\|_{L^\infty(B_R)}&\le C_Rd_j,\\
 \sum_{\sigma=\pm}\int_{\Omega_j^\sigma\cap B_R}
 |\nabla u_j-a_{\sigma,j}e_n|^2
       +S_j|Z_j\cap B_R|&\le C_Rd_j^2,
 \end{split}
\end{equation}
where $T_j(t)=a_{+,j}t^+-a_{-,j}t^-$ and
$S_j=a_{\pm,j}^2-\beta_\pm^2\ge0$.
The constants depend only on $n,K,\lambda_\pm,R,\theta$.
The translations are the original means \eqref{eq:original-ball-means}.
\end{proposition}
\begin{proof}
By Lemma~\ref{lem:original-cap-limit}, both limiting caps are
half-balls through zero and both slopes are positive and uniformly
bounded. Choose the fixed poles $p_\sigma=\sigma e_n/2$ in
Lemma~\ref{ASWT22rays}, and put $l_\sigma\coloneqq \sigma b_\sigma$.
Suppress $j$ and write
\[
 g\coloneqq l_+-l_-,\qquad D\coloneqq d+|g|,\qquad \xi\coloneqq x_n-l_+.
\]
The cap convergence gives $l_\sigma\to0$, hence $D\to0$.
The first ray integral and
$T^{-1}u=u^+/a_+-u^-/a_-$ imply
\[
 \int_{B_1}|T^{-1}u-\xi|\le C(d+|g|)=CD.
\]
Apply both signs of the first maximum estimate to obtain, on
each compact subball, $\|T^{-1}u-\xi\|_\infty\le C_RD$.
To obtain the second line of \eqref{ASWT22control} with $D$ in
place of $d$, fix $\rho=(1-R)/16$. Cover
$B_R\cap\{|\xi|<\rho/2\}$ by at most $C_{n,R}$ balls of radius
$\rho$ centered on $\{x_n=l_+\}\cap B_{R+\rho}$, using a
$\rho/2$-net of the projected set. Their doubles lie in $B_{R+3\rho}$.
On the doubles, Proposition~\ref{ASWT18uniform} applies with
height error $C_{R+3\rho}D\le 2\rho/64$ for large $j$,
controlling both the squared gradient error and $S$ times the volume of
the zero set on the covering balls. Outside
this neighborhood the sign is fixed and the affine error is harmonic
with absolute bound $C_RD$; its derivative is $O_R(D)$. All zeros
lie in the covered region. Thus the estimate holds without a bound
on $g/d$.

Suppose for contradiction that $|g|/d$ is unbounded. Along a
subsequence,
$d/D\to0$ and $g/D\to\alpha\in\{-1,1\}$.
Use the fixed cylinder
$B'_{1/4}\times\{|\xi|<1/4\}$, contained in a fixed compact
subball for all large $j$. For each vertical line let
$\xi^+(x')$ and $\xi^-(x')$ be its largest and smallest zero
heights. The height bound implies that $u$ is positive on the top face and
negative on the bottom face. Thus both zeros exist and lie in
$[-CD,CD]$. The extrema are measurable: for example, the condition
that a zero occurs in a specified closed height interval is a
closed condition on compact base subsets by continuity.

Fix $0<h<1/8$. The second ray integral and harmonic interior
estimates show, uniformly on the fixed slices $\xi=h$ and
$\xi=-h$, that
\[
 \frac{u/a_+-\xi}{D}\longrightarrow0\quad(\xi=h),
 \qquad
 \frac{u/a_--\xi}{D}\longrightarrow\alpha\quad(\xi=-h).
\]
For large $j$ there are no zeros between the upper slice and
$\xi^+$, or between the lower slice and $\xi^-$, so those
segments lie in the respective phases. The fundamental theorem
of calculus and Cauchy--Schwarz give the endpoint estimate
\begin{equation}\label{eq:contact-fibre-endpoint}
 \begin{split}
 &\int_{B'_{1/4}}
 \left|\frac{-\xi^+}{D}
       -\frac{u(x',l_++h)/a_+-h}{D}\right|^2\\
 &\quad\le\frac{h+CD}{a_+^2D^2}
 \int_{B'_{1/4}}\int_{\xi^+}^{h}
       |\partial_nu-a_+|^2\,d\xi\,dx'
 \le C(h+CD).
 \end{split}
\end{equation}
The lower segment has the identical estimate with its own
slope and endpoints. Letting first $j\to\infty$ and then $h\searrow0$ gives
\[
 \frac{\xi^+}{D}\to0,\qquad \frac{\xi^-}{D}\to-\alpha
 \quad\text{in }L^2(B'_{1/4}).
\]
Thus $\xi^-\le\xi^+$ implies $-\alpha\le0$, and
$\alpha\in\{-1,1\}$ gives $\alpha=1$.

Between the extreme zeros, the chain rule for the nonnegative
phase parts gives on almost every vertical line
\begin{equation}\label{eq:contact-phase-length}
 \begin{split}
 \int_{\xi^-}^{\xi^+}\chi_{\Omega^\sigma}\partial_nu\,d\xi&=0,\\
 \int_{\xi^-}^{\xi^+}\chi_{\Omega^\sigma}
          |\partial_nu-a_\sigma|^2\,d\xi
 &\ge a_\sigma^2
        |\Omega^\sigma\cap(\xi^-,\xi^+)|.
 \end{split}
\end{equation}
Indeed each phase part is zero at both endpoints, and expanding
the square leaves its nonnegative derivative square and its
$a_\sigma^2$ length term. The cylinder between the extreme zeros lies in $B_{1/2}$ for large
$j$. Combining \eqref{eq:contact-phase-length} with the bounds on the
gradient errors and on $S$ times the volume of the zero set gives
\[
 \begin{split}
 |Z\cap B_{1/2}|
 &\ge\int_{B'_{1/4}}(\xi^+-\xi^-)
   -\sum_{\sigma=\pm}\int_{B'_{1/4}}
           |\Omega^\sigma\cap(\xi^-,\xi^+)|\\
 &\ge cD-CD^2\ge\tfrac c2D,
 \qquad S|Z\cap B_{1/2}|\le CD^2.
 \end{split}
\]
Consequently $S\le CD$ and
\[
 0\le a_\sigma-\beta_\sigma
       =\frac{S}{a_\sigma+\beta_\sigma}\le CD.
\]

Apply the second maximum estimate at the actual contact point
$z_j$, for each sign, to
$v_\sigma=u^\sigma-\beta_\sigma\sigma(x_n-l_\sigma)$.
For each fixed $0<r<(1-\theta)/4$ use the concentric balls of
radii $r/2,r$, with the Lipschitz and preliminary height bounds
on the fixed ball $B_{(1+3\theta)/4}$. Continuity from each
nonempty phase allows evaluation at the contact center.
The preliminary height estimate at $z_j$ gives
$|z_{j,n}-l_\pm|\le CD$, so
$|x_n-l_\pm|\le r+CD$ on its radius-$r$ ball.
By the second ray integral and the slope estimate just proved,
\[
 \begin{split}
 \int_{B_r(z_j)\cap\Omega^\sigma}v_\sigma^+
 &\le\int_{B_r(z_j)\cap\Omega^\sigma}
      |u^\sigma-a_\sigma\sigma(x_n-l_\sigma)|
       +CD(r+CD)|B_r|\\
 &\le Cd+CD(r+CD)|B_r|.
 \end{split}
\]
Thus \eqref{ASWT22maximum} gives
\[
 \beta_\sigma\sigma(l_\sigma-z_{j,n})
 \le C r^{-n}d+CD(r+CD).
\]
Divide each inequality by $\beta_\pm$, sum over the signs,
and divide by $D$. Letting $j\to\infty$ gives
$1\le Cr$. The constants in the local maximum inequality are
independent of this radius. Letting $r\searrow0$ is therefore
a contradiction. Consequently $|g|\le Cd$.

The preliminary height bound now has $d$ in place of $D$.
Since $u(0)=0$, evaluating it at zero gives $|l_+|\le Cd$;
then also $|l_-|\le Cd$. The estimate for the translations on the whole ball
of Lemma~\ref{ASWT22rays} and the energy estimate complete
\eqref{ASWT22control}. The constants are uniform in the stated
bounded class: a failure of such a bound would produce a
sequence with the offending ratio tending to infinity, and the
same compactness and gap contradiction would apply to its
fixed limiting half-balls. This does not assert a quantitative
rate for the starting index.
\end{proof}

%% file: sections/05_pressure_compactness.tex
\subsection{Interior bounds for directional derivatives}

\begin{lemma}[Extension of a derivative excess]\label{ASWsubharmonicextension}
Let $D\subset B_{3/4}$ be open, let $F$ be Lipschitz on a
neighborhood of $\overline B_{3/4}$ and harmonic in $D$, and let
$e$ be a unit vector. Suppose that $k\ge0$ and
\[
 \|F\|_{L^2(D)}\le E,\qquad
 \limsup_{D\ni x\to z}\partial_eF(x)\le k
       \quad(z\in\partial D\cap B_{3/4}).
\]
Then
\begin{equation}\label{ASWderivativetransfer}
 \partial_eF\le k+C_nE\quad\hbox{in }D\cap B_{1/2}.
\end{equation}
\end{lemma}
\begin{proof}
Extend $h=(\partial_eF-k)^+$ by zero off $D$. It is bounded,
continuous across $\partial D$ by the limsup hypothesis, and
subharmonic in $D$ by convexity. On an interior ball let $H$ be
its harmonic extension; $H\ge0$. On each component of the ball
intersected with $D$, the boundary limsup of $h-H$ is nonpositive,
both on the sphere and on $\partial D$. The maximum principle gives
$h\le H$, also off $D$ since $h=0$. Thus $h$ is subharmonic on
$B_{3/4}$.

The nonnegative mollifications $h_\varepsilon$ are subharmonic on
smaller balls. For a compactly supported cutoff $\zeta$,
\[
 \begin{split}
 \int\zeta^2|\nabla h_\varepsilon|^2
 &\le-2\int\zeta h_\varepsilon
                   \nabla\zeta\cdot\nabla h_\varepsilon\\
 &\le\frac12\int\zeta^2|\nabla h_\varepsilon|^2
                  +2\int h_\varepsilon^2|\nabla\zeta|^2.
 \end{split}
\]
Local uniform convergence and weak Sobolev compactness imply
$h\in H^1_{\rm loc}(B_{3/4})$ and
\begin{equation}\label{ASWhCaccioppoli}
 \int\zeta^2|\nabla h|^2\le4\int h^2|\nabla\zeta|^2.
\end{equation}
Its Sobolev gradient vanishes almost everywhere on $\{h=0\}$
by the level-set property in the proof of Lemma~\ref{ASWT18calibration}.

Let $0<r<s<3/4$, let $\eta$ be one on $B_r$, supported
in $B_{(r+s)/2}$, with $|\nabla\eta|\le C/(s-r)$, and
write $N(t)\coloneqq \|h\|_{L^2(B_t)}$. Since $h>0$ implies
$\partial_eF=h+k$, full-ball integration by parts gives
\[
 \begin{split}
 N(r)^2&\le\int\eta^2h^2
 \le\int\eta^2h\,\partial_eF
 =-\int_D F\,\partial_e(\eta^2h)\\
 &\le E\left(\|\nabla h\|_{L^2(B_{(r+s)/2})}
                 +\frac{C}{s-r}N(s)\right)
 \le\frac{C E}{s-r}N(s).
 \end{split}
\]
Here $\eta^2h\in H^1_0$, the global function $F$ is
Lipschitz, and the test gradient vanishes almost everywhere
off $D$. The last step applies \eqref{ASWhCaccioppoli} with
a second cutoff supported in $B_s$. Young's inequality yields
\[
 N(r)^2\le\frac18N(s)^2+\frac{C_nE^2}{(s-r)^2}.
\]
For $r_j=5/8+(1-2^{-j})/8$, iteration gives
\[
 N(5/8)^2\le8^{-m}N(r_m)^2
       +C_nE^2\sum_{j=0}^{m-1}(4/8)^j.
\]
Boundedness of $h$ and $m\to\infty$ yield $N(5/8)\le C_nE$. The submean inequality on
$B_{1/8}(x)$ for $x\in B_{1/2}$ and Cauchy--Schwarz give
$h(x)\le C_nE$, proving \eqref{ASWderivativetransfer}.
\end{proof}

\begin{lemma}[Transfer between interior radii]\label{ASWinteriorradius}
Let $0<r<R$, let $F$ be Lipschitz near $\overline B_R$ and
harmonic in an open set $D\subset B_R$, and suppose
\[
 \|F\|_{L^2(D)}\le E,\qquad
 \limsup_{D\ni x\to z}\partial_eF(x)\le k
       \quad(z\in\partial D\cap B_R),\qquad k\ge0.
\]
Then
\[
 \partial_eF\le k+C_n(R-r)^{-n/2-1}E
                  \quad\hbox{in }D\cap B_r.
\]
\end{lemma}
\begin{proof}
For $x\in D\cap B_r$, put $s\coloneqq R-r$ and apply the preceding
lemma to $F_x(y)=F(x+sy)$ on its phase in $B_{3/4}$.
The physical closed ball lies strictly inside $B_R$, and
\[
 \begin{gathered}
 \|F_x\|_2\le s^{-n/2}E,\qquad \limsup\partial_eF_x\le sk\\
 \Longrightarrow\quad s\partial_eF(x)\le sk+C_ns^{-n/2}E.
 \end{gathered}
\]
Division by $s$ proves the assertion.
\end{proof}

\begin{lemma}[Comparison of translations in the $L^1$ fit]\label{ASWLoneoffset}
Let $D$ be measurable with $0<|D|<\infty$, let $a>0$,
$|e|=1$, and $f=u-ae\cdot x\in L^1(D)$.
For every trial translation $c_2$, a minimizer $c_1$ of
$\int_D|f+ac|$ exists and satisfies
\begin{equation}\label{ASWLonechange}
 a|c_1-c_2|\le\frac{2}{|D|}\|f+ac_2\|_{L^1(D)}.
\end{equation}
If the trial residual belongs to $L^2(D)$, the right side
is at most $2|D|^{-1/2}\|f+ac_2\|_{L^2(D)}$.
\end{lemma}
\begin{proof}
The objective changes by at most $a|D||c-\widetilde c|$
between two translations and is bounded below by
$a|D||c|-\|f\|_1$. It is continuous and coercive, so
attains its minimum. Minimality and the triangle inequality give
\[
 a|D||c_1-c_2|\le\|f+ac_1\|_1+\|f+ac_2\|_1
                         \le2\|f+ac_2\|_1.
\]
Division by $|D|$ proves the first assertion; Cauchy--Schwarz
proves the second. The argument neither differentiates the
absolute-value objective nor requires uniqueness.
\end{proof}

In particular, suppose a signed affine residual is bounded by
$M$ on a measurable set $D'\subset B_r(z)$ of positive measure:
$|u-a(e\cdot x-c)|\le M$ there. If $b'$ minimizes
$\int_{D'}|u-\nu'\cdot(x-z)-b|$, then
\begin{equation}\label{ASWLoneslopechange}
 |b'-(ae\cdot z-ac)|\le2\bigl(M+r|\nu'-ae|\bigr).
\end{equation}
Indeed $ae\cdot z-ac$ is a trial intercept with pointwise
error at most the quantity in parentheses, and the same
triangle argument applies to the additive intercept. No lower
bound for $|D'|$ is required in this pointwise version. A
translation is undetermined when the phase is absent or the slope
is zero. Independently chosen translations also need not meet an
ordering constraint or requirement of a common translation; any such constraint must
be imposed on the minimization set itself.

\subsection{An upper bound for the gradient near a two-phase point}

We retain the sequence, original gradients and whole-ball
means of Proposition~\ref{ASWT22contact}. In particular,
$z_j\in\Gamma_{u_j}''\cap B_\theta$ for one fixed
$\theta<1$, both limiting phases are
$B_1^\sigma=B_1\cap\{\sigma x_n>0\}$, and
\eqref{ASWT22control} holds on every compact subball.
All constants below have the same fixed-data dependence as
that proposition, with additional dependence on the indicated
interior buffers.

\begin{lemma}[Upper bound for the gradient in each phase]\label{ASWT22ceiling}
For every $R<1$ and all sufficiently large $j$,
\[
 |\nabla u_j|\le a_{\pm,j}+C_Rd_j
             \quad\hbox{in }\Omega_j^\pm\cap B_R.
\]
\end{lemma}
\begin{proof}
First suppose $n\ge2$ and fix $R<R'<R''<1$. We suppress
$j$. For any zero $z\in B_{R'}$, coarea applied to the
phase energy in \eqref{ASWT22control} selects a radius
\[
 (R''-R')/4<r<(R''-R')/2
\]
at which the radial identity \eqref{ASWweakGreenACF} holds
for both signs and
\[
 \sum_{\sigma=\pm}\int_{\partial B_r(z)\cap\Omega^\sigma}
              |\nabla u-a_\sigma e_n|^2\le C d^2.
\]
The two exceptional radius sets are null, so the selection is
simultaneous. The height estimate gives $|z_n|\le Cd$ and, on the sphere,
\[
 |u^\sigma-a_\sigma(\sigma(x-z)_n)^+|\le Cd.
\]
Where $u$ and the planar profile have the same sign, the
$L^1$ error in the radial derivative is $O(d)$ by
Cauchy--Schwarz. Where their phase indicators differ, both
values are $O(d)$ and both gradients are bounded.
The center values vanish. Comparison of the two surface terms in
\eqref{ASWweakGreenACF} therefore gives
\begin{equation}\label{eq:contact-ACF-factor}
 \begin{gathered}
 \Psi_\pm(u,r,z)=A_na_\pm^2+O(d),\\
 \Psi_\pm(u,l,z)=l^{-2}\int_{B_l(z)}
       |x-z|^{2-n}|\nabla u^\pm|^2,\qquad
 A_n=|\mathbb S^{n-1}|/4.
 \end{gathered}
\end{equation}
The value of $A_n$ is
$\int_{B_1^+}|x|^{2-n}\,dx$, by polar integration.
All constants are uniform in $z\in B_{R'}$.
The phase parts are continuous, nonnegative, subharmonic,
have disjoint positive sets and vanish at $z$. Lemma~\ref{ACF}
thus gives
\begin{equation}\label{eq:contact-ACF-product}
 \Psi_+(u,l,z)\Psi_-(u,l,z)
       \le A_n^2a_+^2a_-^2+Cd,\qquad
 0<l<(R''-R')/4.
\end{equation}

We next bound the limsup of the gradient as the point approaches the boundary from any direction within the phase. Fix a phase
boundary point $z\in B_{R'}$ and put
$M\coloneqq \limsup_{\Omega^\sigma\ni x\to z}|\nabla u(x)|$.
There is nothing to prove if $M\le a_\sigma$. Otherwise
choose $x_k\to z$ realizing $M$, let
$r_k=\dist(x_k,\Gamma_u^\sigma)$ and let $y_k$ be a nearest
boundary point. After extraction
$\vartheta_k=(x_k-y_k)/r_k\to\vartheta$, $|\vartheta|=1$.
The rescalings $v_k(x)=u(y_k+r_kx)/r_k$ have a uniform local
Lipschitz bound and vanish at zero. Compactness gives a global
minimizing limit $v$. The functions $v_k^\sigma$ are positive
harmonic in $B_1(\vartheta_k)$, and
\[
 |\nabla v_k^\sigma(\vartheta_k)|=|\nabla u(x_k)|\to M>0.
\]
The interior gradient estimate and Harnack give
$|\nabla v_k^\sigma(\vartheta_k)|\le C_n v_k^\sigma(\vartheta_k)$.
Thus $v^\sigma(\vartheta)>0$. Every compact subset of
$B_1(\vartheta)$ lies eventually in $B_1(\vartheta_k)$, so
harmonic convergence and the strong minimum principle give
$v^\sigma>0$ in $B_1(\vartheta)$ and $|\nabla v(\vartheta)|=M$.

On the component containing $\vartheta$, the limsup definition gives
$|\nabla v|\le M$. Since $\Delta|\nabla v|^2=2|D^2v|^2$,
the strong maximum principle makes $v$ affine there. Continuity
makes the component open and closed in its affine sign half-space,
which it therefore fills. Its boundary contains zero because
$v(0)=0$ and $0\in\partial B_1(\vartheta)$.

Lemma~\ref{previousstep3BUPisTP}, applied at zero to this
tangent ball, gives a planar tangent with selected slope $M$.
A one-phase tangent would have $M=\beta_\sigma\le a_\sigma$,
which is excluded. In a two-phase tangent put
$\Delta\coloneqq M^2-a_\sigma^2>0$. Its squared slopes are
$a_+^2+\Delta$ and $a_-^2+\Delta$ by the jump identity.
The bound \eqref{eq:contact-ACF-product} passes first to the
distance limit and then to this tangent. To justify the
weighted passage at a pole, omit a ball of radius
$\varepsilon$, use strong phase-gradient convergence on its
complement, and bound the omitted integral by
$C\int_0^\varepsilon t\,dt=C\varepsilon^2$ using the
Lipschitz bound. Scaling does not change $\Psi_+\Psi_-$.
Consequently
\[
 \Delta(a_+^2+a_-^2+\Delta)\le Cd.
\]
Since $a_\sigma\ge\beta_\sigma>0$,
\[
 0<\Delta\le\frac{Cd}{\beta_+^2+\beta_-^2},\qquad
 M-a_\sigma=\frac{\Delta}{M+a_\sigma}\le Cd.
\]
The bound is uniform at these boundary points.

The function $(|\nabla u|-a_\sigma-Cd)^+$ on the phase,
extended by zero off it, is continuous and subharmonic on
$B_{R'}$. This uses the harmonic-comparison extension argument
of Lemma~\ref{ASWsubharmonicextension}; inside the phase the
norm of the harmonic vector $\nabla u$ is subharmonic by
convexity. Its $L^2$ norm is at most
$\|\nabla u-a_\sigma e_n\|_{L^2(\Omega^\sigma\cap B_{R'})}
\le Cd$. The submean inequality on balls of a fixed radius
less than $R'-R$ gives the asserted interior bound.

For $n=1$, every nonzero phase component is an affine interval.
A nonzero affine function cannot have two interior zeros, so
each sign occupies a single interval adjoining an endpoint of
the ambient interval. The height estimate gives a fixed subinterval in each phase. The phase-energy bound on these
subintervals bounds the difference between the constant actual
signed slope and $a_\sigma$ by $Cd$. This proves the same
conclusion in dimension one.
\end{proof}

\subsection{Convergence on each phase and order of the limiting traces}

On the two phases set
\[
 V_{\pm,j}\coloneqq \frac{u_j-a_{\pm,j}(x_n-c_{\pm,j})}{d_j},
 \qquad U_{\pm,j}\coloneqq \frac{u_j-a_{\pm,j}x_n}{d_j}.
\]
We use the zero extensions
\[
 v_{\pm,j}\coloneqq \chi_{\Omega_j^\pm}V_{\pm,j},\qquad
 g_{\pm,j}\coloneqq \chi_{\Omega_j^\pm}\nabla V_{\pm,j}.
\]
The gradient in the second expression is taken on the open
phase before extension. The same convention applies to $U$.

\begin{proposition}[Compactness on each phase and length of the zero set on vertical lines]
\label{prop:original-broken-compactness}
After passing to a common subsequence we obtain
$a_{\pm,j}\to a_{\pm,0}\ge\beta_\pm$,
$a_{\pm,j}c_{\pm,j}/d_j\to k_\pm$, and harmonic
functions $w^\pm,W^\pm$ on $B_1^\pm$ such that
$W^\pm=w^\pm-k_\pm$. They are locally $H^1$ up
to the open disk $B'_1$. On every $B_R$, $R<1$,
\begin{equation}\label{eq:original-broken-convergence}
 \begin{aligned}
 v_{\pm,j}&\longrightarrow\chi_{B_1^\pm}w^\pm
                    &&\text{in }L^p(B_R),\quad1\le p<\infty,\\
 g_{\pm,j}&\longrightarrow\chi_{B_1^\pm}\nabla w^\pm
                    &&\text{in }L^q(B_R),\quad1\le q<2,\\
 g_{\pm,j}&\rightharpoonup\chi_{B_1^\pm}\nabla w^\pm
                    &&\text{weakly in }L^2(B_R).
 \end{aligned}
\end{equation}
The corresponding assertions hold for $U_{\pm,j}$ and
$W^\pm$. The common flux is
\begin{equation}\label{ASWT22common}
 \sum_{\sigma=\pm}a_{\sigma,0}
 \int_{B_1^\sigma}\nabla W^\sigma\cdot\nabla\eta=0,
                     \qquad\eta\in C_c^1(B_1).
\end{equation}
On the thin disk define
\begin{equation}\label{eq:original-trace-gap}
 G\coloneqq \frac{\operatorname{Tr}W^-}{a_{-,0}}
                  -\frac{\operatorname{Tr}W^+}{a_{+,0}}.
\end{equation}
Then $G\ge0$ almost everywhere. To describe the convergence of
the zero sets, fix a disk $Q'\subset\R^{n-1}$ and $H>0$ with
$Q'\times(-H,H)\Subset B_1$. For large $j$, let $z_j^+(x')$
and $z_j^-(x')$ be the largest and smallest heights in $(-H,H)$
at which $u_j(x',\cdot)$ vanishes. Then
\begin{equation}\label{eq:original-moving-zero-traces}
 \frac{z_j^\pm}{d_j}
       \longrightarrow-\frac{\operatorname{Tr}W^\pm}
                              {a_{\pm,0}}
                          \quad\hbox{strongly in }L^2(Q').
\end{equation}
If $\ell_j(x')$ is the total length of the zero set on that
fiber, then $\ell_j/d_j\to G$ strongly in $L^1$.
\end{proposition}
\begin{proof}
The slopes are bounded and bounded below; the translation bound
in \eqref{ASWT22control} makes $a_{\sigma,j}c_{\sigma,j}/d_j$
bounded. Extract their limits. The height bound puts every
zero in $|x_n|\le C_Rd_j$ and bounds both residuals on their
actual phases in $B_R$. The other part of
\eqref{ASWT22control} bounds their phase gradients in $L^2$.
Every fixed compact subset of $B_1^\sigma$ therefore lies
in the corresponding actual phase for all large $j$.
Harmonic interior estimates, followed by a diagonal extraction
over compact half-balls, give smooth local convergence there.
Uniform boundedness and almost-everywhere convergence give
the asserted strong convergence of the zero-extended values.

On $B_R\cap\{|x_n|<h\}$, H\"older's inequality gives
\[
 \int |\chi_{\Omega_j^\sigma}\nabla V_{\sigma,j}|^q
                  \le C_Rh^{1-q/2},\qquad1\le q<2.
\]
Fatou gives the same estimate for the limit. Harmonic convergence
outside the strip therefore yields
\[
 \limsup_{j\to\infty}
 \|g_{\sigma,j}-\chi_{B_1^\sigma}\nabla w^\sigma\|_{L^q(B_R)}^q
 \le C_Rh^{1-q/2}\longrightarrow0\qquad(h\searrow0).
\]
The $L^2$ bound gives weak compactness, and the strong $L^1$ limit
identifies every weak subsequential limit. On each half-ball the limit distributional
gradient is the obtained field, with finite local $L^2$ norm
up to the plane. This proves the claimed half-ball $H^1$
regularity. We do not claim that the zero extensions of the
values belong to $H^1$ across the plane.

Apply \eqref{eq:stress-remainder-bound} to the original residuals. On the compact
support of $\eta$, both the phase-energy term and the term
$S_j|Z_j|$ are bounded by $C_\eta d_j^2$ in unnormalized
variables. Hence the linear flux is $O_\eta(d_j)$.
Weak convergence and convergence of the slopes prove
\eqref{ASWT22common}; constants $k_\sigma$ do not affect it.

We give the trace argument on a cylinder
$Q'\times(-H,H)\Subset B_1$, shrinking the thin disk $Q'$
slightly if necessary. By the height estimate, $u_j$ is positive on the top face and negative
on the bottom face for large $j$. All zeros on a vertical segment lie in
$[-Cd_j,Cd_j]$. Their extreme heights are measurable
by continuity of $u_j$. Above the largest zero the entire
fiber is positive, and below the smallest it is negative.
For fixed $0<h<H$, the fundamental theorem on almost every
vertical line and Cauchy--Schwarz give
\[
 \int_{Q'}\left|
  \frac{U_{+,j}(x',h)}{a_{+,j}}+\frac{z_j^+(x')}{d_j}
             \right|^2dx'
 \le C(h+Cd_j).
\]
The negative phase gives the same estimate with $-h$ and
$z_j^-$. The right side uses precisely the $d_j^{-2}$-scaled
phase-energy bound on the cylinder. Smooth convergence on
the fixed slices and the half-ball trace inequality show that
$W^\sigma(x',\sigma h)\to\operatorname{Tr}W^\sigma$
in $L^2(Q')$ as $h\searrow0$. Taking $j\to\infty$
and then $h\searrow0$ in the displayed bound proves
\eqref{eq:original-moving-zero-traces}. Since $z_j^+\ge z_j^-$,
it also proves $G\ge0$.

Let $m_j^\sigma(x')$ denote the length of the selected phase
between these two extreme zeros. Its signed vertical gradient
has integral zero on that fiber: the absolutely continuous
function $u_j^\sigma$ vanishes at both endpoints, and its
derivative is $\sigma\partial_nu_j$ on the selected phase
and zero elsewhere. Therefore
\[
 \int_{(z_j^-,z_j^+)\cap\Omega_j^\sigma}
       |\partial_nu_j-a_{\sigma,j}|^2\,dt
       \ge a_{\sigma,j}^2m_j^\sigma(x').
\]
Integrating yields $\int_{Q'}(m_j^++m_j^-)\le Cd_j^2$.
All zeros of the fiber are between the extremes, and
\[
 \ell_j=z_j^+-z_j^--m_j^+-m_j^-.
\]
Division by $d_j$, the preceding bound, and the $L^2$
convergence of the extreme heights prove $\ell_j/d_j\to G$
in $L^1(Q')$. A finite cover gives every compact thin disk.
\end{proof}

The ratio of the squared-slope excess $S_j$ to the error bound
$d_j$ determines which boundary condition survives. Passing to
a further subsequence, set $\kappa=\lim S_j/d_j\in[0,\infty]$.
If $\kappa=\infty$, then on each such cylinder
\[
 \frac{S_j}{d_j}\int\frac{\ell_j}{d_j}\le C,
 \qquad \frac{\ell_j}{d_j}\to G\text{ in }L^1,
 \qquad \frac{S_j}{d_j}\to\infty
 \quad\Longrightarrow\quad \int G=0.
\]
Since $G\ge0$, it vanishes almost everywhere.
If $\kappa<\infty$, then $a_{\sigma,0}=\beta_\sigma$ and
\begin{equation}\label{ASWT22reset}
 \begin{gathered}
 Y_{\pm,j}\coloneqq \frac{u_j-\beta_\pm x_n}{d_j},\qquad
 Y^\pm\coloneqq W^\pm+\mu_\pm x_n,\qquad
 \mu_\pm\coloneqq \frac{\kappa}{2\beta_\pm},\\
 \frac{a_{\sigma,j}-\beta_\sigma}{d_j}
       =\frac{S_j/d_j}{a_{\sigma,j}+\beta_\sigma}
       \longrightarrow\mu_\sigma .
 \end{gathered}
\end{equation}
Replacing $a_{\pm,j}$ by $\beta_\pm$ in the affine functions
subtracted from $u_j$ adds the limiting linear terms $\mu_\pm x_n$.
This change preserves the convergence on each phase and the trace
gap, since the added terms vanish on the plane.
It also preserves the common flux, since
\[
 \sum_{\sigma=\pm}\beta_\sigma\mu_\sigma
        \int_{B_1^\sigma}\partial_n\eta
 =\frac\kappa2\int_{B_1}\partial_n\eta=0.
\]

\subsection{Pressure and complementarity}

\begin{lemma}[The nonnegative pressure]\label{anotherboundarycond}
Suppose $\kappa<\infty$. We call the common weighted vertical
derivative of $Y^\pm$ on the plane the \emph{pressure}. More precisely, there is
$P\in L^\infty_{\rm loc}(B'_1)$ such that
\begin{equation}\label{w+derivativeisNonNeg}
 \beta_+\partial_nY^+=\beta_-\partial_nY^-=P\ge0.
\end{equation}
Precisely, for every $\eta\in C_c^1(B_1)$,
\begin{equation}\label{eq:pressure-green-identity}
 \int_{B_1^\sigma}\nabla Y^\sigma\cdot\nabla\eta
       =-\frac{\sigma}{\beta_\sigma}\int_{B'_1}P\eta.
\end{equation}
Consequently
\begin{equation}\label{DerIneqOnBdry}
 \beta_-\partial_nY^++\beta_+\partial_nY^-
       =\left(\frac{\beta_-}{\beta_+}
                    +\frac{\beta_+}{\beta_-}\right)P\ge0.
\end{equation}
For $W$ the common weighted vertical derivative is
$P-\kappa/2$. The local bound on $P$ may depend on $\kappa$.
\end{lemma}
\begin{proof}
For a test $\eta\ge0$ on its whole support, use phase removal
\eqref{eq:phase-removal-inequality} with $q=\sigma e_n$.
Since $\nabla u_j^\sigma=\sigma\nabla u_j$ on the actual
phase, it gives
\[
 \sigma\int_{\Omega_j^\sigma}
                 \nabla Y_{\sigma,j}\cdot\nabla\eta\le0.
\]
By weak convergence on the two phases, the integral converges to the corresponding integral on the limiting half-ball.
The pairing depends only on the trace. Indeed, cut a smooth
zero-trace test off on $|x_n|<h$, with cutoff gradient $O(h^{-1})$
on $h<|x_n|<2h$. The test is $O(h)$ there, so the removed
and cutoff-gradient terms tend to zero in $L^2$. Harmonicity for
the cut-off test and passage in $H^1$ prove the claim.

Every nonnegative smooth thin test has a nonnegative smooth
lift, obtained by multiplication by a normal cutoff equal to
one near the plane. The two sign inequalities and the common
flux for $Y$ therefore define one nonnegative distribution
$P$ on the thin disk with \eqref{eq:pressure-green-identity}. The factors
and signs agree with the upper outward normal $-e_n$ and
the lower outward normal $e_n$.

It remains to show that this distribution has a bounded
density. Lemma~\ref{ASWT22ceiling}, the change to the critical slopes and
harmonic convergence imply
\[
 \partial_nY^+\le C_R+\mu_+
              \quad\hbox{on every interior upper half-ball}.
\]
Let $\psi\ge0$ be a smooth thin test, and choose its lift
$\psi(x')\chi(x_n)$ with $\chi=1$ near zero. Integrating
above $x_n=h$ and letting $h\searrow0$, the volume
pairing converges by $H^1$ and gives
\[
 P(\psi)=\beta_+\lim_{h\searrow0}
      \int\psi(x')\partial_nY^+(x',h)\,dx'
       \le\beta_+(C_R+\mu_+)\int\psi.
\]
Hence, on each compact thin disk,
\[
 0\le P\le\beta_+(C_R+\mu_+)\,\HH^{n-1},
\]
so $P$ has an $L^\infty$ density. The remaining assertions follow
from $\beta_\sigma\mu_\sigma=\kappa/2$.
\end{proof}

\begin{lemma}[Complementarity and continuity]\label{lem:pressure-complementarity}
Under the preceding hypotheses,
\[
 PG=0\quad\HH^{n-1}\text{-almost everywhere on }B'_1.
\]
The functions $Y^\pm$ are continuous up to the open thin
disk, locally $C^\alpha$ for every $0<\alpha<1$, with locally
bounded vertical derivatives on their sides. On the relatively
open set $\{G>0\}$ the two vertical derivatives vanish and
the even extensions of $Y^\pm$ are harmonic locally.
\end{lemma}
\begin{proof}
Take a smooth nonnegative $\eta$ compactly supported in $B_1$.
Define the continuous height error
\[
 f_j=T_\beta^{-1}(u_j)-x_n,\qquad
 T_\beta(t)=\beta_+t^+-\beta_-t^-.
\]
The compactly supported Lipschitz test $\eta f_j$ is admissible in
\eqref{domainvarinomegap} at slopes $\beta_\sigma$, $S=0$:
for fixed $j$, smooth approximation gives $L^1$ convergence of test
gradients against bounded stress coefficients. On $Z_j$ the stress
vanishes although $\nabla f_j=-e_n$; on $\Omega_j^\sigma$,
$f_j=d_jY_{\sigma,j}/\beta_\sigma$.

Insert this test and divide by $2d_j^2$. Writing
$y=Y_{\sigma,j}$ under the corresponding phase integral,
the exact expansion is
\begin{equation}\label{ASWT22quadratic}
 \begin{split}
 0={}&\sum_{\sigma=\pm}\int_{\Omega_j^\sigma}
 \left[\eta\left(1+\frac{d_j\partial_ny}{2\beta_\sigma}\right)
                   |\nabla y|^2
                  +y\nabla y\cdot\nabla\eta\right]+E_j,\\
 E_j={}&\sum_{\sigma=\pm}\int_{\Omega_j^\sigma}
 \frac{d_jy}{2\beta_\sigma}
 \left(2\partial_ny\nabla y\cdot\nabla\eta
                    -|\nabla y|^2\partial_n\eta\right).
 \end{split}
\end{equation}
Indeed the linear flux contributes
$\sum_{\sigma=\pm}\int[\eta|\nabla y|^2+y\nabla y\cdot\nabla\eta]$;
the quadratic stress contributes the remaining displayed
terms. The bounded values, bounded phase energies and finite
change to critical slopes give $E_j=O_\eta(d_j)$.

The gradient bound and $a_{\sigma,j}-\beta_\sigma=O(d_j)$ give
\[
 \frac{1+\partial_nu_j/\beta_\sigma}{2}
 \ge\frac{1-|\nabla u_j|/\beta_\sigma}{2}\ge-C_\eta d_j.
\]
Adding $C_\eta d_j$ costs $O_\eta(d_j)$ in the integral and
makes the energy term nonnegative. Off the plane, smooth convergence
gives its limit $\eta|\nabla Y^\sigma|^2$. Fatou and the strong
$L^2$ value/weak $L^2$ gradient pairing give
\[
 0\ge\sum_{\sigma=\pm}\int_{B_1^\sigma}
                 \nabla Y^\sigma\cdot\nabla(\eta Y^\sigma).
\]
We may use $\eta Y^\sigma$ as a half-ball test in
\eqref{eq:pressure-green-identity}. To justify this extension, reflect an
$H^1$ test evenly and approximate by smooth functions on a
slightly larger compact set. The normal-line estimate
\[
 \|\operatorname{Tr}v\|_2^2
                   \le2\|v\|_2\|\partial_nv\|_2
\]
for compactly supported half-space functions proves convergence
of the traces, while $P$ is locally bounded. Thus
\[
 \begin{split}
 0&\ge\sum_{\sigma=\pm}\int_{B_1^\sigma}
                  \nabla Y^\sigma\cdot\nabla(\eta Y^\sigma)\\
  &=\int_{B'_1}\eta P
       \left(\frac{\operatorname{Tr}Y^-}{\beta_-}
                   -\frac{\operatorname{Tr}Y^+}{\beta_+}\right)
    =\int_{B'_1}\eta PG\ge0.
 \end{split}
\]
This proves complementarity without requiring strong $L^2$
convergence of the phase gradients.

We prove the asserted boundary continuity directly. Let
$\widetilde Y^\sigma$ be the even reflection across the plane
of the function on its own side. Its distributional Laplacian is
\[
 \Delta\widetilde Y^\sigma
       =\frac{2\sigma}{\beta_\sigma}
                      P\,\HH^{n-1}\lfloor B'_1.
\]
Localize this bounded thin density by a cutoff equal to one
near a point under consideration and subtract its potential
with kernel
\[
 K(x)=
 \begin{cases}
 |x|/2,&n=1,\\
 \log|x|/(2\pi),&n=2,\\
 |x|^{2-n}/((2-n)|\mathbb S^{n-1}|),&n>2.
 \end{cases}
\]
The unit radial flux and local integrability give $\Delta K=\delta_0$.
The remainder is distributionally harmonic. Its mollifications
converge in local $L^1$; harmonic mean-value and derivative estimates
upgrade this to smooth local convergence and give its representative.

For points distance $r<1/4$ apart, radial integration within $2r$
on the thin plane gives a contribution $Cr(1+|\log r|)$.
Each farther dyadic annulus contributes $Cr$, using
$|\nabla K(x)|\le C|x|^{1-n}$, and there are
$O(1+|\log r|)$ annuli in the fixed support. Thus the modulus is
$Cr(1+|\log r|)$, bounded by $C_\alpha r^\alpha$ for every
$\alpha<1$. The vertical derivative off the plane is bounded by the integral of
\[
 C\frac{|x_n|}{(|x'-y'|^2+x_n^2)^{n/2}}
\]
against the bounded density; the substitution
$y'-x'=|x_n|z'$ bounds this integral independently of $x_n$.
For $n=1$ the potential is piecewise linear, with the same
conclusions. The harmonic remainder causes no difficulty.

The continuous representative of $G$ is nonnegative
everywhere because it is nonnegative almost everywhere.
On its relatively open positive set, complementarity gives
$P=0$ almost everywhere. The reflected functions are harmonic
there, and their even symmetry makes their vertical
derivatives vanish on the disk.
\end{proof}

For every $0<R<1$ the pair $Y$ also has the local variational characterization
\begin{equation}\label{eq:finite-load-variational-pair}
 \frac12\sum_{\sigma=\pm}\int_{B_R^\sigma}|\nabla Y^\sigma|^2
       \le\frac12\sum_{\sigma=\pm}\int_{B_R^\sigma}
                         |\nabla(Y^\sigma+\varphi^\sigma)|^2
\end{equation}
for half-ball $H^1$ perturbations supported away from the
spherical boundary and preserving the nonnegative trace gap.
Indeed, complementarity gives
\[
 \begin{aligned}
 &\frac12\sum_{\sigma=\pm}\int_{B_R^\sigma}
   \bigl(|\nabla(Y^\sigma+\varphi^\sigma)|^2-|\nabla Y^\sigma|^2\bigr)\\
 &\quad=\int_{B'_R}P(G_{\rm new}-G)
       +\frac12\sum_{\sigma=\pm}\int_{B_R^\sigma}|\nabla\varphi^\sigma|^2\\
 &\quad=\int_{B'_R}PG_{\rm new}
       +\frac12\sum_{\sigma=\pm}\int_{B_R^\sigma}|\nabla\varphi^\sigma|^2\ge0.
 \end{aligned}
\] In terms of $W$, this is the
same local minimization for
\[
 \frac12\sum_{\sigma=\pm}\int_{B_R^\sigma}|\nabla W^\sigma|^2
                       +\frac{\kappa}{2}\int_{B'_R}G.
\]
Indeed, on subtracting the two Dirichlet energy differences
for $Y$ and $W$, the extra term is
\[
 \begin{aligned}
 \sum_{\sigma=\pm}\mu_\sigma
         \int_{B_R^\sigma}\partial_n\varphi^\sigma
 &=\mu_-\int_{B'_R}\operatorname{Tr}\varphi^-
     -\mu_+\int_{B'_R}\operatorname{Tr}\varphi^+\\
 &=\frac{\kappa}{2}\int_{B'_R}(G_{\rm new}-G).
 \end{aligned}
\]
The flat outward normals are $-e_n$ above and $e_n$ below,
and $\mu_\pm=\kappa/(2\beta_\pm)$. The spherical term
vanishes for the increment $\varphi$. For the full field $W$
it cancels upon taking the difference.

\subsection{The common-plane limiting system}

\begin{theorem}[Boundary conditions for finite and infinite limits of the slope ratio]
\label{thm:bounded-common-plane-system}
For the bounded sequence of minimizers with an interior two-phase
point as above, use the subsequence of
Proposition~\ref{prop:original-broken-compactness} along which
$S_j/d_j\to\kappa$. The traces for zero translation satisfy
\begin{equation}\label{inequalityOnBdryInLim}
 a_{-,0}W^+-a_{+,0}W^-\le0\quad\hbox{on }B'_1.
\end{equation}
If $\kappa<\infty$, use the change to critical slopes in
\eqref{ASWT22reset} and the reflection \eqref{eq:half-ball-reflection}.
On $B_1^+$ put
\[
 \mathscr H\coloneqq \beta_+Y^++\beta_-\mathcal RY^-,
 \qquad
 \mathscr V\coloneqq \beta_-Y^+-\beta_+\mathcal RY^-.
\]
The sum $\mathscr H$ extends evenly and harmonically across
the open thin disk, and
\begin{equation}\label{NeumannCondThm}
 \partial_nY^\pm=0\quad\hbox{on }\{G>0\}\subset B'_1.
\end{equation}
The difference satisfies
\begin{equation}\label{TwoPhaseObstinThm}
 \begin{gathered}
 \Delta\mathscr V=0\quad\hbox{in }B_1^+,\\
 \mathscr V\le0,\qquad\partial_n\mathscr V\ge0,
       \qquad\mathscr V\partial_n\mathscr V=0
                                      \quad\hbox{on }B'_1,
 \end{gathered}
\end{equation}
where the derivative is the weak vertical derivative with
locally bounded density. These conclusions include $\kappa=0$.

If $\kappa=\infty$, then $G=0$ and $W$ solves the linear
transmission problem given by equality in
\eqref{inequalityOnBdryInLim} and the common flux
\eqref{ASWT22common}. For either value range of $\kappa$, equality of these
ordered traces almost everywhere on an open thin patch
gives the same linear transmission problem there. Both
traces have continuous representatives; the inequalities may
therefore be read pointwise. A strict gap on a set of
positive thin measure forces $\kappa<\infty$.
\end{theorem}
\begin{proof}
For $\kappa<\infty$, the pressure and complementarity lemmas give
\[
 \partial_n\mathscr H=0,\qquad
 \mathscr V=-\beta_+\beta_-G,\qquad
 \partial_n\mathscr V=
       \left(\frac{\beta_-}{\beta_+}
                     +\frac{\beta_+}{\beta_-}\right)P.
\]
Testing the even reflection of $\mathscr H$ against a smooth
full-ball test proves that its distributional Laplacian is
zero; the zero Neumann data cancels the plane contribution.
The preceding identities prove \eqref{TwoPhaseObstinThm},
and the positive-gap conclusion is the preceding lemma.

For either value range of $\kappa$ define instead
\[
 \mathscr H_W=a_{+,0}W^++a_{-,0}\mathcal RW^-,
 \qquad
 \mathscr V_W=a_{-,0}W^+-a_{+,0}\mathcal RW^-.
\]
The common flux makes the even reflection of $\mathscr H_W$
harmonic. On a thin patch where $G=0$ almost everywhere,
$\mathscr V_W$ has zero trace and its odd reflection is
harmonic. To see the latter, pair with the difference of a
test and its reflection; that difference has zero trace and
can be cut off at the plane in $H^1$ as in the pressure
proof. Interior harmonicity then makes the pairing vanish.
The matrix relating the reflected pair to
$(\mathscr H_W,\mathscr V_W)$ has determinant
$-(a_{+,0}^2+a_{-,0}^2)\ne0$. Thus the pair has smooth
one-sided representatives up to such a patch. When
$\kappa=\infty$, the $L^1$ convergence of $\ell_j/d_j$ and the bound on
$(S_j/d_j)\int(\ell_j/d_j)$ gave $G=0$ on the whole thin disk, proving the transmission
case and its continuity. In the finite case continuity follows
from the potential argument. Finally $G=0$ in the infinite
case excludes any strict gap of positive thin measure.
\end{proof}

\begin{remark}[Explicit estimates as hypotheses]
\label{rem:common-plane-explicit-inputs}
The common-plane conclusions have the following useful
conditional form. Let $u_j$ be minimizers with the same fixed
positive weights, with uniform interior Lipschitz bounds, and
let $a_{\pm,j}$ be positive admissible slopes bounded above
and below. Let $d_j\searrow0$, and choose constant translations
$c_{\pm,j}$ satisfying $|c_{\pm,j}|\le Cd_j$.
Suppose that, for every $R<1$,
\[
 \begin{split}
 \|T_j^{-1}u_j-x_n\|_{L^\infty(B_R)}&\le C_Rd_j,\\
 \sum_{\sigma=\pm}\int_{\Omega_j^\sigma\cap B_R}
       |\nabla u_j-a_{\sigma,j}e_n|^2
       +S_j|Z_j\cap B_R|&\le C_Rd_j^2.
 \end{split}
\]
Then Lemma~\ref{ASWT22ceiling}, the convergence on each phase,
the convergence of the traces and of the rescaled length of the zero set
on vertical lines, and the complete
limiting system for both ranges of $\kappa$ hold for these data. Indeed
the height estimate implies $u_j>0$ for $x_n>C_Rd_j$ and $u_j<0$ for
$x_n<-C_Rd_j$ in $B_R$. Every surface comparison and
distance rescaling in the proof of the gradient bound uses only these bounds and
the uniform Lipschitz estimate. The compactness and trace
proof uses only the displayed phase energy and translation bounds;
the remaining proofs use exactly that compactness, the
gradient bound and the variational identities. No contact point or
minimizing property of the selected translations enters those
arguments.

At each index with $a_{\pm,j}>0$ and
$|\Omega_j^\pm\cap B_1|>0$, the squared value error on
$\Omega_j^\pm\cap B_1$ is minimized uniquely by the
whole-ball mean \eqref{eq:original-ball-means}. Indeed, changing
that mean by $h$ adds $a_{\pm,j}^2h^2|\Omega_j^\pm\cap B_1|$
to the unnormalized squared error. The limiting $w^\pm$
depends on the supplied translation through the limit of
$a_{\pm,j}c_{\pm,j}/d_j$. A change $h_j=o(d_j)$ thus
leaves this limit unchanged for bounded slopes. Centering in
the limit need not imply exact minimization at each index, and
local convergence alone does not pass a whole-ball mean identity.
\end{remark}

%% file: sections/05_separated_phases.tex
\subsection{The boundary slope in a one-phase neighborhood}

We use the blow-up argument of Alt and Caffarelli for the
boundary gradient bound \cite[Section~6, up to Theorem~6.3]{AC}.
We include the argument for the exact limsup, since later we
need to approach a free-boundary point along arbitrary sequences
in the phase.
\begin{proposition}[Exact one-phase boundary limsup]
\label{ASWonephaseboundary}
Let $u\ge0$ be a local minimizer on an open set $O$, and put
$\beta\coloneqq \sqrt2\lambda_+$. At every $z\in\Gamma_u^+\cap O$,
\begin{equation}\label{eq:one-phase-gradient-limsup}
 \limsup_{\{u>0\}\ni x\to z}|\nabla u(x)|=\beta.
\end{equation}
Here the limit superior is taken over all points in the positive phase. The assertion also applies to the
selected nonnegative phase part in an open neighborhood containing
no points of the opposite phase, with its corresponding weight.
\end{proposition}
\begin{proof}
Fix a compact neighborhood of $z$ in $O$. Its Lipschitz bound makes
the limsup $M$ in \eqref{eq:one-phase-gradient-limsup} finite.
We first prove $M\ge\beta$. Choose positive points $x_j\to z$, set
$\rho_j\coloneqq \dist(x_j,\Gamma_u^+)$ and choose nearest boundary points
$y_j$. Then $\rho_j\le|x_j-z|$, $y_j\to z$, and for large $j$
the ball $B_{\rho_j}(x_j)$ lies in the positive phase and is
tangent at $y_j$. Write $\nu_j\coloneqq (x_j-y_j)/\rho_j$.
Lemma~\ref{previousstep3BUPisTP} gives the unique tangent
$\beta(\nu_j\cdot x)^+$ at this one-phase point. For fixed $j$, the convergence is uniform on a ball about $\nu_j$
inside the limiting positive half-space; harmonicity and the Poisson
formula give gradient convergence there. Choose
$0<t_j<\min\{\rho_j,1/j\}$ with
\[
 y_j+t_j\nu_j\in\{u>0\},\qquad
 \bigl||\nabla u(y_j+t_j\nu_j)|-\beta\bigr|<1/j.
\]
These points tend to $z$, proving the lower bound.

For the reverse inequality choose positive $x_j\to z$ with
$|\nabla u(x_j)|\to M$, and again take $\rho_j,y_j$ as above.
The rescalings
\[
 v_j(x)=\frac{u(x_j+\rho_jx)}{\rho_j}
\]
are minimizers on domains exhausting $\R^n$. They have a uniform
Lipschitz bound on every fixed ball and $0\le v_j(0)\le L$.
Lemma~\ref{ASWcompactness} and a diagonal extraction give a global
nonnegative minimizer $v$. After a further extraction,
$q_j=(y_j-x_j)/\rho_j\to q\in\partial B_1$, and uniform
convergence and the Lipschitz bound give $v(q)=0$.
Every $v_j$ is harmonic and positive on $B_1$. Thus $v$ is
harmonic there and $|\nabla v(0)|=M\ge\beta>0$; the strong
minimum principle gives $v>0$ on $B_1$.

At any point where $v>0$, harmonic gradient convergence and the
definition of $M$ give $|\nabla v|\le M$: the corresponding
physical points tend to $z$. On the connected positive component
$D$ containing $B_1$ the smooth subharmonic function
$|\nabla v|^2$ attains its maximum at zero, and
\[
 \Delta|\nabla v|^2=2|D^2v|^2.
\]
The strong maximum principle gives $D^2v=0$ on $D$, where the function is affine with gradient of length $M$. Continuity makes $D$ both open and closed
in the affine positive half-space, so it fills it. Since $v(q)=0$,
$B_1$ is tangent to its boundary at $q$.
Lemma~\ref{previousstep3BUPisTP} then gives $M=\beta$.
This proves the unrestricted limsup without a normal or gradient
limit at $z$. Dimension one also follows from
Remark~\ref{ASWdimensionone}.
\end{proof}

\subsection{Sequences with no two-phase points on compact subsets for large indices}

Consider again the bounded sequence of minimizers and the
translations obtained by averaging on each phase in $B_1$.
For $\sigma=\pm$, write
\[
 D_\sigma\coloneqq B_1\cap\{\sigma(x_n-h_\sigma)>0\}.
\]
We say that a phase \emph{survives} if $D_\sigma\ne\emptyset$.
We refer to $D_\sigma$ as the limiting cap of that phase. In
the next proposition the constants may depend on the cap and
the distance of the compact sets under consideration from
$\partial B_1$, as well as on the dimension, the norm bound
and the two weights.

\begin{proposition}[Separate critical limits]\label{ASWT22caps}
Suppose that every compact subset of $B_1$ eventually contains no
two-phase point. For each phase present in the limit,
\begin{equation}\label{eq:caps-slope-rate}
 0\le a_{\pm,j}-\beta_\pm\le C d_j.
\end{equation}
After a common subsequence extraction, the original signed residuals
\[
 V_{\pm,j}\coloneqq \frac{u_j-a_{\pm,j}(x_n-c_{\pm,j})}{d_j}
       \quad\hbox{on }\Omega_j^\pm
\]
converge, with values and phase gradients extended separately by
zero, strongly in every finite $L^p_{\rm loc}(B_1)$ for values,
strongly in $L^q_{\rm loc}(B_1)$ for gradients when $1\le q<2$,
and weakly in $L^2_{\rm loc}(B_1)$ for gradients, to
$\chi_{D_\pm}w^\pm$ and
$\chi_{D_\pm}\nabla w^\pm$, respectively.
The function $w^\pm$ is harmonic in $D_\pm$ and locally
$H^1$ up to its plane.

Extract also
$\mu_\pm=\lim_j(a_{\pm,j}-\beta_\pm)/d_j$.
Replacing each slope by its critical value while keeping the
translations fixed gives the limit
\begin{equation}\label{eq:caps-critical-reset}
 Y^\pm=w^\pm+\mu_\pm(x_n-h_\pm).
\end{equation}
It satisfies
\begin{equation}\label{eq:caps-Neumann}
 \int_{D_\pm}\nabla Y^\pm\cdot\nabla\eta=0
                 \qquad(\eta\in C_c^\infty(B_1)).
\end{equation}
Thus its weak vertical derivative vanishes on its own plane and its
even reflection across that plane is locally harmonic. A missing
limit phase contributes zero locally and imposes no boundary equation.
\end{proposition}
\begin{proof}
Fix a nonempty limiting phase and suppress its sign in the notation. Set
$w_j\coloneqq u_j^\sigma$, $a_j=a_{\sigma,j}$,
$\beta=\beta_\sigma$ and $E=\sigma e_n$. The cap argument gives $0<c\le\beta\le a_j\le C$ eventually.
For all sufficiently large $j$, the union of any fixed finite collection
of compact subsets contains no two-phase point.
Each selected boundary point there has a one-phase neighborhood,
whose size may depend on the point and on $j$.

\smallskip\noindent\emph{The derivative bound.}
Proposition~\ref{ASWonephaseboundary} gives boundary limsup at most
$\beta$ for $\partial_Ew_j$. The function
\[
 H_j=(\partial_Ew_j-a_j)^+\quad\hbox{on }\{w_j>0\},
 \qquad H_j=0\quad\hbox{elsewhere},
\]
is consequently continuous across the phase boundary. The
subharmonic gluing and cutoff argument of
Lemma~\ref{ASWsubharmonicextension} makes it subharmonic,
locally $H^1$, and gives
\begin{equation}\label{eq:caps-H-Caccioppoli}
 \int\zeta^2|\nabla H_j|^2
       \le4\int H_j^2|\nabla\zeta|^2
\end{equation}
for every compactly supported Lipschitz cutoff $\zeta$ in an open set compactly contained in $B_1$ and free of two-phase points. On concentric balls in such an open set put
$N_j(r)\coloneqq \|H_j\|_{L^2(B_r)}$. Take $\eta=1$ on $B_r$, supported
in $B_{(r+s)/2}$, with $|\nabla\eta|\le C/(s-r)$.
Since $\partial_Ew_j\ge a_j$ on $\{H_j>0\}$ and the zero extension
of $w_jH_j^2$ is $H^1$ for fixed $j$, integration on lines gives
\[
 a_jN_j(r)^2\le\int\eta^2H_j^2\partial_Ew_j
              =-\int w_j\partial_E(\eta^2H_j^2).
\]
Use $\int w_jH_j^2\le d_j^2$, boundedness of $w_j$,
Cauchy--Schwarz on the $H_j\nabla\eta$ and $\eta\nabla H_j$ terms,
and \eqref{eq:caps-H-Caccioppoli} with a second cutoff in $B_s$:

\[
 a_jN_j(r)^2\le\frac{C d_j}{s-r}N_j(s).
\]
Since $a_j\ge\beta>0$, Young's inequality implies
\[
 N_j(r)^2\le\tfrac18N_j(s)^2+\frac{C d_j^2}{(s-r)^2}.
\]
With $s_i=s-2^{-i}(s-r)$, iteration gives
\[
 N_j(r)^2\le8^{-m}N_j(s_m)^2
       +\frac{Cd_j^2}{(s-r)^2}\sum_{i=0}^{m-1}(4/8)^i.
\]
For fixed $j$, $H_j$ is bounded. Letting $m\to\infty$ gives
$N_j(r)\le Cd_j/(s-r)$, and the submean inequality on a further
interior ball gives
\begin{equation}\label{eq:caps-derivative-bound}
 \partial_Ew_j\le a_j+C d_j\quad\hbox{on }\{w_j>0\}
\end{equation}
on every compact subset of $B_1$.

\smallskip\noindent\emph{The critical-slope rate.}
Let $y$ be an interior point of the limiting plane and choose
$\ell>0$ with $\overline B_{6\ell}(y)\subset B_1$.
Consider the annulus centered at $q=y-2\ell E$, with radii
$\ell$ and $4\ell$. Its closed inner ball has a neighborhood
outside the closed limiting cap, so nondegeneracy makes it disjoint from
$\{w_j>0\}$ for large $j$. The point $p_0=y+\ell E$ lies
in a fixed interior phase ball. Define the radial harmonic function
\[
 B(x)=\frac{\displaystyle\int_{|x-q|}^{4\ell}s^{1-n}\,ds}
             {\displaystyle\int_\ell^{4\ell}s^{1-n}\,ds}.
\]
It takes values $1$ and $0$ on the inner and outer spheres.
In the selected phase within the annulus,
$a_j+C d_j-\partial_Ew_j$ is nonnegative harmonic, by
\eqref{eq:caps-derivative-bound}. Its lower boundary limit on
the free boundary is at least $a_j-\beta$, and there is no
selected phase near the inner sphere. On the outer sphere it is
nonnegative. The maximum principle therefore gives
\[
 a_j+C d_j-\partial_Ew_j\ge(a_j-\beta)B.
\]
For an arbitrary phase boundary, subtract $\varepsilon>0$ from
the lower barrier; its positive difference is compactly supported
in the phase. Apply the interior maximum principle and let
$\varepsilon\searrow0$.
On the fixed phase ball about $p_0$, the weight $w_j$ is bounded
below; the weighted error and the mean-value estimate for harmonic
derivatives give $|\partial_Ew_j(p_0)-a_j|\le C d_j$.
Consequently
\[
 0\le(a_j-\beta)B(p_0)
 \le a_j+Cd_j-\partial_Ew_j(p_0)\le Cd_j,
 \qquad B(p_0)>0,
\]
which proves \eqref{eq:caps-slope-rate}. The displayed formula for $B$
also applies when $n=1$ on either interval of the annulus.

\smallskip\noindent\emph{Bounds for the values and the energy near the moving planes.}
Fix the pole used in Lemma~\ref{ASWT22rays} and put
\[
 t_j(x)\coloneqq E\cdot x-b_j,
 \qquad b_j\longrightarrow\sigma h_\sigma.
\]
That lemma and \eqref{eq:caps-slope-rate} imply
\[
 \int_{\{w_j>0\}}|w_j-a_jt_j|\le C d_j,
 \qquad
 \int_{\{w_j>0\}}|w_j-\beta t_j|\le C d_j.
\]
The phase maximum inequality of Lemma~\ref{ASWT22sup} gives
$w_j-\beta t_j\le C d_j$ on the selected phase locally,
and hence $w_j-a_jt_j\le C d_j$ there as well.
For the lower bound use a fixed small cylinder parallel to $E$
about a point of the limiting plane, with its top lying in a compact
subset of the limit cap. On a neighborhood of that top the residual
$w_j-a_jt_j$ is harmonic; its preceding $L^1$ bound and the
interior mean-value estimate give absolute bound $C d_j$.
Inequality~\eqref{eq:caps-derivative-bound} holds almost everywhere
also off the phase, where $\nabla w_j=0$.
On almost every vertical line, integrate it downward from the top:
\[
 w_j(x)\ge a_jt_j(x)-C d_j.
\]
Continuity extends this conclusion to every point of the cylinder.
Interior harmonic estimates in the cap and nondegeneracy outside its
closure complete a finite covering of each compact set. Consequently,
on such sets,
\begin{equation}\label{eq:caps-height-energy-input}
 \begin{gathered}
 |w_j-a_jt_j|\le C d_j\quad\hbox{on }\{w_j>0\},\\
 \{t_j>C d_j\}\subset\{w_j>0\}
                  \subset\{t_j>-C d_j\}.
 \end{gathered}
\end{equation}
These strips are about the moving plane $t_j=0$; only its convergence
to the limiting plane, rather than a rate for $b_j-\sigma h_\sigma$,
is used.

For completeness, choose a compactly supported cutoff $\phi$ and
increase $C$ so that $w_j-\beta t_j+C d_j$ is positive on
the selected phase in its support. In
\eqref{eq:phase-removal-inequality}, take $q=E$ and the nonnegative
Lipschitz test $\phi^2(w_j-\beta t_j+C d_j)^+$.
Writing $r_j=\nabla w_j-\beta E$, its gradient on the phase
is $\phi^2r_j+2\phi(w_j-\beta t_j+C d_j)\nabla\phi$.
Cauchy--Schwarz and $2AB\le A^2/2+2B^2$ give
\[
 \int_{\{w_j>0\}}\phi^2|r_j|^2
 \le C d_j^2\int|\nabla\phi|^2.
\]
Together with \eqref{eq:caps-slope-rate} this bounds the phase
gradient error relative to $a_jE$ by $C d_j^2$ on compact
subsets.

Integration along rays gives an estimate for the mean over the entire
phase in $B_1$:
\[
 |c_{\sigma,j}-\sigma b_j|\le Cd_j,\qquad
 c_{\sigma,j}\to h_\sigma,
\]
and the preceding estimates give, for every compact $K\subset B_1$,
\[
 \|V_{\sigma,j}\|_{L^\infty(K\cap\Omega_j^\sigma)}
 +\|\nabla V_{\sigma,j}\|_{L^2(K\cap\Omega_j^\sigma)}\le C_K.
\]
Harmonic compactness inside the cap and nondegeneracy outside its closure
give a.e. convergence after extraction. Dominated convergence then
proves strong convergence of the values in every finite local $L^p$.
For gradients, harmonic convergence and nondegeneracy apply outside a
strip of width $2\varepsilon$ about the limiting plane. Inside it,
H\"older gives, for $1\le q<2$,
\[
 \int_{\text{strip}}|\chi_{\Omega_j^\sigma}\nabla V_{\sigma,j}|^q
       \le C\varepsilon^{1-q/2}.
\]
Fatou gives the same bound for the limit. First $j\to\infty$ off
the strip and then $\varepsilon\searrow0$ prove strong $L^q$
convergence, which identifies the weak $L^2$ limit. Fatou on an
exhaustion toward the plane gives local $H^1$ regularity there.
A countable exhaustion makes the extractions common.
The identity
\[
 \frac{u_j-\beta_\sigma(x_n-c_{\sigma,j})}{d_j}
 =V_{\sigma,j}
  +\frac{a_{\sigma,j}-\beta_\sigma}{d_j}(x_n-c_{\sigma,j})
\]
now proves \eqref{eq:caps-critical-reset} with the same convergence of values and gradients on each phase.

\smallskip\noindent\emph{A domain variation supported away from the opposite phase.}
Fix $\eta\in C_c^\infty(B_1)$ and a larger compact neighborhood.
For large $j$, the two closed phase supports there are disjoint
compact sets and hence have positive distance. Mollifying the
indicator of a small neighborhood of the selected set gives a smooth
$\zeta_j=1$ near that set and $\zeta_j=0$ near the other, with
$\nabla\zeta_j$ meeting neither phase on $\operatorname{supp}\eta$.
Its derivatives need no uniform bound.

Use the vector field $\eta\zeta_j e_n$ in
\eqref{domainvariationforu}, expanded at the critical pair, and
write $Y_{\sigma,j}\coloneqq (u_j-\beta_\sigma(x_n-c_{\sigma,j}))/d_j$
on the selected phase. The other phase contributes zero, the
derivative of $\zeta_j$ contributes zero, and the zero phase has
zero stress. Thus the exact identity is
\begin{equation}\label{eq:caps-isolated-stress}
 \begin{split}
 0={}&2\beta_\sigma d_j
       \int_{\Omega_j^\sigma}\nabla Y_{\sigma,j}\cdot\nabla\eta\\
 &+d_j^2\int_{\Omega_j^\sigma}
  \bigl(2\partial_nY_{\sigma,j}\nabla Y_{\sigma,j}\cdot\nabla\eta
                    -|\nabla Y_{\sigma,j}|^2\partial_n\eta\bigr).
 \end{split}
\end{equation}
Divide by $2\beta_\sigma d_j$. The second term is $O_\eta(d_j)$
by the local phase energy bound, and weak convergence in the first
term gives \eqref{eq:caps-Neumann}.
For a test crossing the plane, the integral of the gradient of the
even extension equals the integral on the cap against the sum of
that test and its reflection. This vanishes by
\eqref{eq:caps-Neumann}; hence the extension is weakly harmonic
and therefore smooth. Nondegeneracy proves the final missing-phase clause.
\end{proof}

\begin{corollary}[Contact-free interior patches]
\label{ASWcontactfreepatch}
If the original bounded sequence is eventually free of contact only
in $B_{3/4}$, then the separate critical Neumann conclusions hold
on each surviving plane within $B_{3/4}$.
In the common-plane situation satisfying \eqref{ASWT22control},
one necessarily has $S_j=O(d_j)$, and the critical untranslated
limits satisfy these separate conditions on $B'_{3/4}$.
\end{corollary}
\begin{proof}
On any compact patch of a surviving plane in $B_{3/4}$ the derivative
iteration, annular comparison, moving-plane value bounds, energy
test and isolated stress calculation in the preceding proof take
place in a fixed larger compact subset of $B_{3/4}$. The estimate along rays still uses the means over the phases in $B_1$. The argument therefore
applies on the patch, and an exhaustion gives the first assertion.

There is a direct check in the common-plane case. Isolate the positive
phase as in \eqref{eq:caps-isolated-stress}, but expand at $a_{+,j}$.
The constant term is $S_j\int_{\Omega_j^+}\partial_n\eta$.
The linear term is $O_\eta(d_j)$ and the quadratic term is
$O_\eta(d_j^2)$ by \eqref{ASWT22control}. Choose $\eta$ supported
in $B_{3/4}$ with $\int_{B'_{3/4}}\eta\ne0$. Phase convergence gives
\[
 \int_{\Omega_j^+}\partial_n\eta
       \longrightarrow-\int_{B'_{3/4}}\eta\ne0,
\]
so $S_j=O(d_j)$. Consequently $a_{\sigma,j}-\beta_\sigma=O(d_j)$;
replacing the slopes by $\beta_\sigma$ preserves the bounded phase energies. The
stress identity for each phase at the critical slopes then gives zero separate weak
vertical derivatives. Subtracting a constant from the
residual does not change this conclusion.
\end{proof}

\subsection{Cancelling vector representations in the bounded class}

\begin{proposition}\label{ASWboundedcancelling}
Consider the general vector representation in
Lemma~\ref{ASWrepresentationreduction}, with corrected weighted
error at most $d_j\searrow0$, original whole-ball phase means,
$\|u_j\|_{L^2(B_1)}\le K$ and $0\in\Gamma_{u_j}$.
Suppose its two nonzero vectors point in opposite directions and
cancel to represent a one-phase profile. After extraction only the
sign of the phase meeting the origin in its boundary survives locally. Rotate its own signed gradient
vector to $a_je_n$ with $a_j>0$, and let $\beta$ be its critical
slope. Then
\[
 |a_j-\beta|\le C d_j,
\]
and the compactness on each phase and separate critical Neumann conclusions
of Proposition~\ref{ASWT22caps} hold for this limiting phase, even
when $a_j<\beta$.
\end{proposition}
\begin{proof}
The weighted triangle inequalities in the proof of
Lemma~\ref{ASWrepresentationreduction}, applied to a phase whose boundary contains zero, bound its vector magnitude above and away from zero.
The two cancelling magnitudes differ by a fixed critical slope,
so both are bounded above. For any sign surviving in a fixed compact
set, the same argument gives a positive lower bound. If both signs
survived, local compactness and the weighted error would give two
nonempty affine caps pointing in the same direction: the negative
signed vector is reversed and taking the negative part reverses it
once more. Two such caps in a ball intersect. This contradicts
disjointness of the phases. Thus only the sign of the phase meeting the origin in its boundary survives;
nondegeneracy makes the other phase absent on compact subsets and hence
makes contact absent there. The surviving cap has its plane through
zero. The limit is a one-phase minimizer, and
Proposition~\ref{ASWonephaseboundary} gives $a_j\to\beta$.

Put $D_j\coloneqq d_j+|a_j-\beta|$, so $D_j\to0$.
The pole-ray proof in Lemma~\ref{ASWT22rays} uses only upper and
positive lower bounds for the selected magnitude, and hence still
gives an $O(d_j)$ integral error relative to its own affine function.
Use $(\partial_Eu_j^\sigma-\max\{a_j,\beta\})^+$ in the
derivative argument of Proposition~\ref{ASWT22caps}. Its weighted
square is bounded by the original weighted error. We obtain
$\partial_Eu_j^\sigma\le a_j+C D_j$ locally.
The integral error relative to $\beta$ is $O(D_j)$, so the phase
maximum inequality, downward integration from a fixed cap top and
the phase removal energy test give value error $O(D_j)$ and
phase energy $O(D_j^2)$. These are exactly the preceding proof's
steps with the indicated larger tolerance; the affine top error
relative to $a_j$ is still $O(d_j)$.

If $D_j/d_j$ were unbounded, take a subsequence with $d_j/D_j\to0$.
The fields
\[
 Z_j=\chi_{\Omega_j^\sigma}
              \frac{\nabla u_j-a_je_n}{D_j}
\]
are locally bounded in $L^2$. The original weighted error gives strong convergence to zero on
compact subsets of the limiting cap; nondegeneracy gives zero outside
its closure. Thus any weak $L^2$ limit is supported on the limiting
plane, a null set, and
\[
 Z_j\rightharpoonup0\qquad\text{in }L^2_{\rm loc}(B_1).
\]

Isolate the selected phase in the vertical stress identity. With
$r_j=\nabla u_j-a_je_n$, expansion gives
\[
 \begin{split}
 0={}&(a_j^2-\beta^2)\int_{\Omega_j^\sigma}\partial_n\eta
       +2a_j\int_{\Omega_j^\sigma}r_j\cdot\nabla\eta\\
 &+\int_{\Omega_j^\sigma}
       \bigl(2\partial_n(u_j-a_jx_n)r_j\cdot\nabla\eta
                              -|r_j|^2\partial_n\eta\bigr).
 \end{split}
\]
Choose a fixed smooth test with nonzero integral on the limiting
plane and divide by $D_j$. The second term tends to zero by the
weak convergence just proved; the last is $O_\eta(D_j)$.
After extraction $(a_j-\beta)/D_j\to1$ or $-1$, whereas the
phase integral tends to the nonzero signed thin integral. The first
term therefore has nonzero absolute limit
$2\beta|\int_{B'_1}\eta|$, a contradiction.
Thus $D_j=O(d_j)$. Repeating the established value, energy and
critical stress conclusions with this bound proves the assertion.
This identifies the limiting residual for the prescribed vectors,
irrespective of whether they minimize the error.
\end{proof}

\subsection{A bound independent of the size of the strict gap}

\begin{lemma}\label{MayChooseApmToLambdapm2}
In the bounded common-plane situation, suppose the continuous trace
gap $G$ is positive somewhere on $B'_{3/4}$. With the class and
buffers fixed, there is a constant independent of the size and depth
of $\{G>0\}$ such that, eventually along the extracted sequence,
\begin{equation}\label{eq:separated-slope-rate}
 0\le a_{\pm,j}-\beta_\pm\le C d_j.
\end{equation}
The critical convergence for zero translation \eqref{ASWT22reset} holds.
For the function defined by the two limits
$\widetilde w=Y^+\chi_{\{x_n>0\}}+Y^-\chi_{\{x_n<0\}}$,
\begin{equation}\label{eq:critical-limit-value-bound}
 \|\widetilde w\|_{L^2(B_{3/4})}
       \le C\liminf_j\|u_j\|_{L^2(B_1)}.
\end{equation}
The starting index may depend on the sequence.
\end{lemma}
\begin{proof}
If $\kappa=\infty$ the traces agree everywhere by continuity. Hence
$\kappa<\infty$.
Using the reflection \eqref{eq:half-ball-reflection}, consider the harmonic function formed with the original slopes
\[
 F=\frac{W^+}{\beta_+}-\frac{\mathcal RW^-}{\beta_-}
                         \quad\hbox{on }B_1^+.
\]
The common-plane value bound and continuity give
$|F|\le M$ on $\overline B_{7/8}^+$, with $M\ge1$
independent of $\kappa$. Its thin trace is $-G$.
On its relatively open negative-trace set, the critical limits
have zero vertical derivatives by \eqref{NeumannCondThm}.
The change of slopes in \eqref{ASWT22reset} therefore gives
\begin{equation}\label{eq:strict-gap-derivative}
 \partial_nF=-\frac\kappa2
                  (\beta_+^{-2}+\beta_-^{-2}).
\end{equation}

Choose $y\in B'_{3/4}$ with $F(y,0)<0$, and set
$r\coloneqq 1/16$, $K_0=8M/r^2$.
The minimum $m$ of
$F(x',0)+K_0|x'-y|^2$ on the closed thin disk of radius $r$
about $y$ is negative. On its edge this expression is at least
$-M+8M>0$, so a minimizing point $x'_*$ lies in the interior.
The polynomial
\[
 \begin{split}
 Q(x',t)&=m-K_0|x'-y|^2+K_0(n-1)t^2-Lt,\\
 L&=K_0(n-1)r+2M/r
 \end{split}
\]
is harmonic and is below $F$ on the flat disk by the definition
of $m$. On the hemisphere,
\[
 \begin{array}{ll}
 t\ge r/2:&Q\le-2Mt/r\le-M,\\
 t<r/2:&|x'-y|^2>3r^2/4,\quad Q\le m-6M\le-M,
 \end{array}
\]
using $t^2-rt\le0$ in both cases. Since $F\ge-M$, the maximum
principle gives $Q\le F$ in the half-ball.

At $(x'_*,0)$ there is equality and $F(x'_*,0)<0$.
Near this point both critical fields have harmonic even extensions,
so their difference formed with the original slopes has a classical vertical derivative.
At the touching point, the inward derivative and
\eqref{eq:strict-gap-derivative} give
\[
 -L\le\partial_nF(x'_*,0)
 =-\frac\kappa2(\beta_+^{-2}+\beta_-^{-2})
 \quad\Longrightarrow\quad
 \kappa\le\frac{2L}{\beta_+^{-2}+\beta_-^{-2}}.
\]
This bound depends only on the fixed class and buffers.
For $n=1$ the thin disk consists of one point, its measure is
counting measure, and the same comparison is the linear polynomial
$m-Lt$ on $(0,r)$.

Finally,
\[
 \frac{a_{\sigma,j}-\beta_\sigma}{d_j}
       =\frac{S_j/d_j}{a_{\sigma,j}+\beta_\sigma}
\]
and convergence of $S_j/d_j$ give \eqref{eq:separated-slope-rate}.
The bound for $W^\sigma$ and the bound on the change of slopes give
$\|\widetilde w\|_{L^2(B_{3/4})}\le C_0$. On a fixed interior pole
ball, the limiting common-plane slopes are at least $\beta_\sigma>0$,
so
\[
 \liminf_j\|u_j\|_{L^2(B_1)}\ge c_0>0,
 \qquad
 \|\widetilde w\|_{L^2(B_{3/4})}
 \le\frac{C_0}{c_0}\liminf_j\|u_j\|_{L^2(B_1)}.
\]
This proves \eqref{eq:critical-limit-value-bound}. After decreasing
$c_0$, the same inequality holds with $\|u_j\|_{L^2(B_1)}$ in place of
the lower limit for all sufficiently large $j$.
The residuals relative to the critical slopes therefore converge. Those
slopes need not minimize the weighted error or give the original bound
for that error.
\end{proof}

\subsection{Separated planes and the change to critical slopes}

\begin{example}\label{ex:separated-affine-reset}
Fix $d_j\searrow0$, $0<h_j\le1/2$ and a small constant
$\tau>0$. Put, with $t=x_n$,
\[
 u_j=\beta_+t^+-\beta_-(t+h_j)^-,
 \qquad a_{\pm,j}=\sqrt{\beta_\pm^2+\tau d_j}.
\]
The functions are critical separated-plane minimizers by
Lemma~\ref{structureofTP}. They have uniformly bounded norm,
$0\in\Gamma_{u_j}^+$, and no contact.
The two slopes are admissible. Since
\[
 0\le a_{\pm,j}-\beta_\pm
       \le\frac{\tau d_j}{2\beta_\pm},
\]
their weighted error is at most $d_j$ if $\tau$ is chosen
sufficiently small, using the uniformly bounded phase masses.
For the independent minimizing whole-ball translations the exact residual
on either actual phase is
\[
 \frac{\beta_\pm-a_{\pm,j}}{d_j}
       \left(t-\frac1{|\Omega_j^\pm|}
                         \int_{\Omega_j^\pm}x_n\,dx\right).
\]
If $h_j=d_j$, its limiting vertical derivative is
$-\tau/(2\beta_\pm)$ on each half-ball; the fitted-slope
residual does not have zero Neumann data. Changing to the critical slopes cancels
this derivative.

If instead $h_j=h\in(0,1/2)$, the negative limit has nonzero
trace on its own plane $t=-h$, because the mean height of that cap
is strictly below $-h$. Extending it by zero into the gap creates
a nonzero surface term in its distributional derivative. Thus the
zero extension is neither harmonic nor $W^{1,q}$ throughout the
negative half-ball, for any $q\ge1$. The phasewise compactness
assertions and the even critical extension across the phase's own
plane remain valid.
\end{example}

%% file: sections/05_divergent_height.tex
\subsection{Minimizers with unbounded \texorpdfstring{$L^2$}{L2} norm}

We keep the physical weights fixed and positive. The divergent
sequences considered below satisfy
\begin{equation}\label{eq:original-divergent-data}
 \begin{gathered}
 u_j\in F(d_j,a_{\pm,j}e_n,1,0),\qquad
 U_{2,j}\coloneqq\|u_j\|_{L^2(B_1)}\longrightarrow\infty,\qquad
 0\in\Gamma_{u_j},\\
 0<d_j\longrightarrow0,\qquad A_j=\max_{\sigma=\pm}a_{\sigma,j}.
 \end{gathered}
\end{equation}
For each $j$ rotate coordinates so that the given direction is $e_n$.
The rotation preserves $B_1$.
Whenever its slope and phase volume are positive, take
$c_{\sigma,j}$ to be the independent mean \eqref{eq:original-ball-means};
both means will be defined eventually. Write
$\Omega_j^\sigma\coloneqq \Omega_{u_j}^\sigma$ and $Z_j=\{u_j=0\}$.

\begin{lemma}[Lower amplitude bound]\label{ASWT20loweramplitude}
Let $u$ minimize on $B_1$, with $u(0)=0$ and
$U_2\coloneqq\|u\|_{L^2(B_1)}>0$. Let $a_\pm e$ be any pair of admissible gradients,
put $A_* \coloneqq \max(a_+,a_-)$, and suppose $M(u,a_\pm e)\le d$.
There are $c,\varepsilon_0>0$, depending only on dimension and the
ratio of the two weights, such that
\begin{equation}\label{ASWT20amplitudelower}
 d\le\varepsilon_0U_2^{3/2}\quad\Longrightarrow\quad A_*\ge cU_2.
\end{equation}
Consequently, under \eqref{eq:original-divergent-data}, $A_j\to\infty$.
Both fitted slopes are eventually positive, and their common excess
$S_j=a_{\pm,j}^2-2\lambda_\pm^2$ satisfies
\begin{equation}\label{ASWT20sloperatios}
 \min_{\sigma=\pm} a_{\sigma,j}\ge c' U_{2,j},\qquad
 \frac{a_{\sigma,j}}{A_j}\longrightarrow1,\qquad
 \frac{S_j}{A_j^2}\longrightarrow1.
\end{equation}
\end{lemma}
\begin{proof}
Put $z\coloneqq u/U_2$. Proposition~\ref{LipProp}, with the phase labels
exchanged if necessary, gives $|z(x)|\le L|x|$ on $B_{1/2}$;
the constant $L$ depends only on dimension and the weight ratio.
The weighted error and the pointwise squared triangle inequality give
\[
 E\coloneqq \int_{B_1}|u||\nabla u|^2
 \le2d^2+2A_*^2\int_{B_1}|u|
 \le2d^2+2|B_1|^{1/2}A_*^2U_2<\infty.
\]
Set $P\coloneqq \operatorname{sgn}(z)|z|^{3/2}$ and
$P_N=\max(-N,\min(P,N))$. The map defining $P_N$ is Lipschitz
as a function of $z$. The Sobolev chain rule therefore gives
\[
 \int_{B_1}|\nabla P_N|^2\le\frac{9E}{4U_2^3}.
\]
For $r<1/2$, let $\overline P_N$ denote the mean on $B_1$.
Poincar\'e's inequality and averaging over $B_r$ yield
\[
 \begin{split}
 \|P_N-\overline P_N\|_{L^2(B_1)}
     &\le C_n\|\nabla P_N\|_{L^2(B_1)},\\
 |\overline P_N|
     &\le (Lr)^{3/2}
       +C_n|B_r|^{-1/2}\|\nabla P_N\|_{L^2(B_1)}.
 \end{split}
\]
These estimates bound $P_N$ in $H^1(B_1)$. Fatou and weak
compactness give $P\in H^1(B_1)$; the chain rule on $\{|z|\le k\}$,
followed by exhaustion, gives $\nabla P=(3/2)|z|^{1/2}\nabla z$
and the same gradient bound. Since $\|z\|_2=1$,
\[
 \|P\|_{4/3}=1,\qquad
 \|P-\overline P\|_{4/3}\le|B_1|^{1/4}\|P-\overline P\|_2.
\]
Pass to the limit in the estimates above to obtain
\[
 1\le |B_1|^{3/4}(Lr)^{3/2}
                   +C_{n,r}\|\nabla P\|_2.
\]
Choose
\[
 0<r<\tfrac12,\qquad |B_1|^{3/4}(Lr)^{3/2}\le\tfrac12.
\]
Then $\|\nabla P\|_2\ge c_{n,r}>0$, and hence $E\ge c_0U_2^3$.
Taking $2\varepsilon_0^2\le c_0/2$, we obtain
\[
 c_0U_2^3\le E\le2\varepsilon_0^2U_2^3
                 +2|B_1|^{1/2}A_*^2U_2
 \quad\Longrightarrow\quad A_*^2\ge cU_2^2.
\]
This is \eqref{ASWT20amplitudelower}.

For \eqref{eq:original-divergent-data},
$d_j/U_{2,j}^{3/2}\to0$, so $A_j\ge cU_{2,j}\to\infty$.
The isolated one-phase pairs have $A_j\le\sqrt2\max\{\lambda_+,\lambda_-\}$
and are therefore excluded for large $j$. For two positive slopes we
have
\[
 \frac{a_{\sigma,j}^2}{A_j^2}
 =1-\frac{2(\max\lambda_\tau^2-\lambda_\sigma^2)}{A_j^2}\to1,
 \qquad
 \frac{S_j}{A_j^2}=1-\frac{2\max\{\lambda_+^2,\lambda_-^2\}}{A_j^2}\to1.
\]
Thus eventually $\min\{a_{+,j},a_{-,j}\}\ge A_j/2\ge cU_{2,j}/2$.
We used only $u(0)=0$ here. We did not assume a lower bound for either
phase volume.
\end{proof}

\begin{lemma}[The amplitude-normalized alternatives]
\label{ASWT20harmonicdichotomy}
Under \eqref{eq:original-divergent-data}, a subsequence of
$z_j=u_j/A_j$ converges strongly in $L^2(B_1)$, locally uniformly,
and strongly in $H^1_{\rm loc}(B_1)$ to either $0$ or $x_n$.
Writing $q_n=\|x_n\|_{L^2(B_1)}$, the corresponding alternatives
are $U_{2,j}/A_j\to0$ and $U_{2,j}/A_j\to q_n$.
\end{lemma}
\begin{proof}
Lemma~\ref{ASWT20loweramplitude} gives $\|z_j\|_2\le C$.
The Lipschitz estimate and $z_j(0)=0$ give local uniform bounds
and equicontinuity; finite nets and diagonal extraction give
$z_j\to z$ locally uniformly, $z(0)=0$. By
\eqref{eq:amplitude-rescaling}, $z_j$ minimizes with weights
$\lambda_\sigma/A_j$.
On a ball $D\Subset B_1$, let $h_j-z_j\in H^1_0(D)$ and
$\Delta h_j=0$. Minimality and orthogonality give
\[
 \frac12\int_D|\nabla(z_j-h_j)|^2
 \le\frac{\max\{\lambda_+^2,\lambda_-^2\}}{A_j^2}|D|.
\]
Poincar\'e gives $\|z_j-h_j\|_{H^1(D)}\to0$ and
$\sup_j\|h_j\|_{L^2(D)}<\infty$. Harmonic radial averaging gives,
for $D'\Subset D$ and each $m\ge0$,
\[
 \|D^mh_j\|_{L^\infty(D')}\le C_{D',D,m}\|h_j\|_{L^2(D)}\le C_{D',D,m}.
\]
After extraction $h_j\to z$ smoothly on smaller balls, so
$\Delta z=0$ and $z_j\to z$ strongly in $H^1$ there.
An exhaustion proves the local strong convergence on $B_1$.

The weighted inequality, divided by $A_j^3$, reads
\[
 \sum_{\sigma=\pm}\int_{B_1\cap\Omega_j^\sigma}
 |z_j|\left|\nabla z_j-\frac{a_{\sigma,j}}{A_j}e_n\right|^2
 \le\frac{d_j^2}{A_j^3}\longrightarrow0.
\]
On a compact ball where $z$ has a strict sign, $|z_j|$ is
bounded below for large $j$. Strong gradient convergence and
\eqref{ASWT20sloperatios} imply $\nabla z=e_n$ there.
If $z\not\equiv0$, such a ball exists. The Poisson-kernel power
series makes harmonic functions real analytic, so the constant
$z-x_n$ propagates along overlapping balls through $B_1$.
Its value at zero is zero, giving $z=x_n$. In dimension one this
follows directly because harmonic functions are affine.

We also control the outer collar of the original ball. The exact
weighted inequality gives
\[
 \int_{B_1}|z_j||\nabla z_j|^2
 \le 2d_j^2/A_j^3+2\int_{B_1}|z_j|\le C.
\]
For $P_j=\operatorname{sgn}(z_j)|z_j|^{3/2}$, the $L^{4/3}$ norm
and the gradients of all truncations are bounded. Poincar\'e bounds
their centered $L^2$ norms and the $L^{4/3}$ bound controls their
means. Passing through truncations gives $\|P_j\|_{H^1(B_1)}\le C$,
hence
\[
 \int_{B_1}|z_j|^3\le C,\qquad
 \int_{B_1\setminus B_r}|z_j|^2
       \le C|B_1\setminus B_r|^{1/3}\quad(0<r<1).
\]
On $B_r$ there is uniform convergence; the last estimate controls
the remaining $L^2$ mass uniformly in $j$. Let first $j\to\infty$
and then $r\uparrow1$. This proves strong $L^2(B_1)$ convergence
to the already identified $z$. Taking norms gives the two
alternatives for $U_{2,j}/A_j$.
\end{proof}

\begin{lemma}[Mass of a phase whose boundary contains the origin]\label{ASWT20aphasemass}
Let $u$ minimize on $B_1$ and suppose $0\in\Gamma_u$.
For every sign $\sigma$ with $0\in\Gamma_u^\sigma$,
\begin{equation}\label{ASWT20amasslower}
 \int_{B_{1/2}}u^\sigma\ge c_n\lambda_\sigma,
 \qquad \|u\|_{L^2(B_1)}\ge c'_n\lambda_\sigma.
\end{equation}
At least one such sign exists. These constants depend only on
dimension.
\end{lemma}
\begin{proof}
At least one phase has the origin on its boundary by the definition of
$\Gamma_u$. For each
such sign, every neighborhood of zero meets its phase, so
$u^\sigma$ cannot vanish identically on $B_{1/8}$.
The contrapositive of \eqref{ASWclearing}, with $R=1/4$, gives
\[
 \sup_{B_{1/4}}u^\sigma>\varepsilon_n\lambda_\sigma/4.
\]
Subharmonicity from Lemma~\ref{ASWbasicfacts}, applied on
$B_{1/4}(x)\subset B_{1/2}$ for $x\in B_{1/4}$, gives
\[
 u^\sigma(x)\le |B_{1/4}|^{-1}
                      \int_{B_{1/2}}u^\sigma.
\]
Taking the supremum proves the mass bound; Cauchy--Schwarz gives
the norm bound. The competitor in the nondegeneracy argument preserves the opposite phase.
\end{proof}

\begin{proposition}[Upper amplitude bound]\label{ASWT20aupperamplitude}
Let $u$ minimize on $B_1$, with $0\in\Gamma_u$, and put
\[
 \begin{gathered}
 U_2\coloneqq \|u\|_{L^2(B_1)},\qquad
 \lambda_* \coloneqq \min(\lambda_+,\lambda_-),\\
 \Lambda\coloneqq \max(\lambda_+,\lambda_-),\qquad
 \kappa_\lambda\coloneqq \Lambda/\lambda_*.
 \end{gathered}
\]
For every pair of admissible gradients $a_\pm e$ with $M(u,a_\pm e)\le d$,
\begin{equation}\label{ASWT20aupperbound}
 A_*\coloneqq \max_{\sigma=\pm} a_\sigma
       \le C(n,\kappa_\lambda)U_2+C_n\frac d{\sqrt{\lambda_*}}.
\end{equation}
In particular, under \eqref{eq:original-divergent-data},
\begin{equation}\label{ASWT20atwosided}
 cU_{2,j}\le\min_{\sigma=\pm} a_{\sigma,j}\le A_j\le CU_{2,j}
                  \quad\hbox{for all sufficiently large }j.
\end{equation}
The prescribed gradients need not satisfy the phase compatibility
condition.
\end{proposition}
\begin{proof}
Choose a phase whose boundary contains the origin as in Lemma~\ref{ASWT20aphasemass}, and
write $m_\sigma\coloneqq \int_{B_{1/2}}u^\sigma$.
Proposition~\ref{LipProp} gives
$|\nabla u|\le L(n,\kappa_\lambda)U_2$ almost everywhere on
$B_{1/2}$. The triangle inequality in $L^2(u^\sigma dx)$ gives
\[
 \begin{split}
 a_\sigma\sqrt{m_\sigma}
 &\le\left(\int_{B_{1/2}}u^\sigma|\nabla u|^2\right)^{1/2}
    +\left(\int_{B_{1/2}}u^\sigma
                         |\nabla u-a_\sigma e|^2\right)^{1/2}\\
 &\le L(n,\kappa_\lambda)U_2\sqrt{m_\sigma}+d.
 \end{split}
\]
Since $m_\sigma\ge c_n\lambda_\sigma$,
$a_\sigma\le LU_2+C_nd/\sqrt{\lambda_\sigma}$.
For all admissible slopes we have
\begin{equation}\label{ASWT20acanonicaltransfer}
 A_*\le a_\sigma+\sqrt2\Lambda.
\end{equation}
Indeed, if one slope vanishes then $A_*\le\sqrt2\Lambda$. If both are
positive, then $A_*^2-a_\sigma^2\le2\Lambda^2$, so
$A_*\le\sqrt{a_\sigma^2+2\Lambda^2}\le a_\sigma+\sqrt2\Lambda$.
This argument allows $a_\sigma=0$ even though $0\in\Gamma_u^\sigma$. Finally, \eqref{ASWT20amasslower} gives
$\Lambda\le\kappa_\lambda\lambda_\sigma\le C_n\kappa_\lambda U_2$.
Combining these estimates and $\lambda_\sigma\ge\lambda_*$
proves \eqref{ASWT20aupperbound}.

For \eqref{eq:original-divergent-data},
$d_j/(\sqrt{\lambda_*}U_{2,j})\to0$. The error term is therefore
absorbed by a fixed multiple of $U_{2,j}$ for large $j$.
Lemma~\ref{ASWT20loweramplitude} supplies the other inequalities
in \eqref{ASWT20atwosided}.
\end{proof}

The specified free boundary point is needed for this finite upper bound. For
example, the minimizing one-phase profile
$u_h=\sqrt2\lambda_+(x_n-1+h)^+$ has zero error for $(\beta_+ e_n,0)$ and satisfies $u_h(0)=0$ for $0<h<1/2$, whereas
$\|u_h\|_2\to0$ and $A_* =\sqrt2\lambda_+$. Its free boundary
does not pass through zero.
For $z\in\Gamma_u$ and a ball $B_r(z)$, set
\[
 U_{2,r}\coloneqq \|u\|_{L^2(B_r(z))},\qquad
 D_r^2\coloneqq \sum_{\sigma=\pm}\int_{B_r(z)}u^\sigma
                                      |\nabla u-a_\sigma e|^2.
\]
Applying \eqref{ASWT20aupperbound} to $u(z+rQy)/r$, with the same gradients in the new coordinates, gives the exact scaled form
\begin{equation}\label{ASWT20ascaledupper}
 A_*\le C(n,\kappa_\lambda)r^{-n/2-1}U_{2,r}
       +C_n\frac{r^{-(n+1)/2}D_r}{\sqrt{\lambda_*}}.
\end{equation}
Multiplication of $u,a_\sigma,\lambda_\sigma$ by $k>0$
multiplies $U_2$ by $k$ and $d$ by $k^{3/2}$, so both terms
of \eqref{ASWT20aupperbound} have the same amplitude scaling.

\begin{corollary}[The full affine limit and the global means]
\label{ASWT20auniquelimit}
Under \eqref{eq:original-divergent-data}, put
$q_n\coloneqq \sqrt{|B_1|/(n+2)}$. The whole rotated sequence satisfies
\begin{equation}\label{ASWT20afullconvergence}
 \begin{gathered}
 u_j/A_j\longrightarrow x_n
       \quad\hbox{in }L^2(B_1),\ C^0_{\rm loc}(B_1),\ H^1_{\rm loc}(B_1),\\
 U_{2,j}/A_j\longrightarrow q_n,\qquad
 a_{\pm,j}/U_{2,j}\longrightarrow q_n^{-1},\\
 u_j/U_{2,j}\longrightarrow q_n^{-1}x_n
                  \quad\hbox{in the same three senses}.
 \end{gathered}
\end{equation}
For fixed $R<1$ and $h>0$, the signs of $u_j$ and $x_n$ agree
on $B_R\cap\{|x_n|\ge h\}$ for all sufficiently large $j$.
Both actual phases occur eventually, and
\begin{equation}\label{ASWT20aphaseconvergence}
 \chi_{\Omega_j^\sigma}\longrightarrow
       \chi_{\{\sigma x_n>0\}}\quad\hbox{in }L^1(B_1).
\end{equation}
For $T_j(t)=a_{+,j}t^+-a_{-,j}t^-$,
\begin{equation}\label{ASWT20aqualitativeheight}
 \|T_j^{-1}(u_j)-x_n\|_{L^\infty(B_R)}\longrightarrow0
                                      \quad(R<1).
\end{equation}
The independent original $B_1$ translations satisfy
\begin{equation}\label{ASWT20aqualitativeoffsets}
 c_{\pm,j}\longrightarrow0,\qquad
 a_{\pm,j}c_{\pm,j}=o(A_j)=o(U_{2,j}).
\end{equation}
These are qualitative limits, with no asserted rate in $d_j$.
\end{corollary}
\begin{proof}
By \eqref{ASWT20atwosided}, $U_{2,j}/A_j\ge C^{-1}>0$ eventually.
Apply Lemma~\ref{ASWT20harmonicdichotomy} to any subsequence.
Its global $L^2$ convergence rules out the zero alternative.
Every subsequence therefore has a further subsequence converging to
$x_n$ in the three stated senses. The subsequence criterion proves
the first line of \eqref{ASWT20afullconvergence}. Symmetry and
radial integration give
$\int_{B_1}x_n^2=|B_1|/(n+2)$. Taking norms and using
$a_{\sigma,j}/A_j\to1$ proves the remaining lines.

On the compact set $\overline B_R\cap\{|x_n|\ge h\}$, the
uniform error in $u_j/A_j$ is eventually less than $h/2$.
This proves the sign assertion and the eventual presence of both
phases. Every point of $B_1\setminus\Pi$ has the correct eventual
sign. Dominated convergence therefore proves
\eqref{ASWT20aphaseconvergence}, including
$|\Omega_j^\sigma\cap B_1|\to|B_1|/2$ and $|Z_j\cap B_1|\to0$.
On an actual phase, $T_j^{-1}(u_j)=u_j/a_{\sigma,j}$, and it
is zero on $Z_j$. The slope ratios and the uniform local bound
for $u_j/A_j$ prove \eqref{ASWT20aqualitativeheight}.

For large $j$, both slopes and phase volumes are positive.
The original mean \eqref{eq:original-ball-means} and Cauchy--Schwarz give
\[
 |c_{\sigma,j}|
 \le |\Omega_j^\sigma\cap B_1|^{-1/2}
       \|x_n-u_j/a_{\sigma,j}\|_{L^2(B_1)}\longrightarrow0,
\]
because $|\Omega_j^\sigma\cap B_1|\to|B_1|/2$ and
$u_j/a_{\sigma,j}\to x_n$ globally in $L^2$.
The bounded ratios $a_{\sigma,j}/A_j$ and $a_{\sigma,j}/U_{2,j}$
complete \eqref{ASWT20aqualitativeoffsets}.
\end{proof}

\subsubsection{The error in the first variation for a general normalization}

For the original divisor $d_j$, write
$v_{\sigma,j}\coloneqq (u_j-a_{\sigma,j}(x_n-c_{\sigma,j}))/d_j$
on the actual phase, and set
$E_j(K)\coloneqq \sum_{\sigma=\pm}\int_{K\cap\Omega_j^\sigma}|\nabla v_{\sigma,j}|^2$.
For any positive numbers $P_j$ and scalar
$\eta\in C_c^1(B_1)$ supported in $K\Subset B_1$, the stress
estimate \eqref{eq:stress-remainder-bound}, divided by $P_j$, gives
\begin{equation}\label{eq:normalized-transmission-test}
 \begin{split}
 \left|\sum_{\sigma=\pm}\frac{a_{\sigma,j}}{P_j}
      \int_{\Omega_j^\sigma}\nabla v_{\sigma,j}\cdot\nabla\eta\right|
 \le\|\nabla\eta\|_\infty
 \left(\frac{3d_jE_j(K)}{2P_j}
          +\frac{S_j|Z_j\cap K|}{2d_jP_j}\right).
 \end{split}
\end{equation}
In particular, the sufficient residual conditions are
\begin{equation}\label{ASWT20residualrequirements}
 \frac{d_jE_j(K)}{P_j}\longrightarrow0,\qquad
 \frac{S_j|Z_j\cap K|}{d_jP_j}\longrightarrow0.
\end{equation}
With $P_j=A_j$, both coefficients on the left of \eqref{eq:normalized-transmission-test}
tend to one. If the phase fields converge strongly in $L^1(K)$
and both conditions in \eqref{ASWT20residualrequirements} hold,
the limit has common flux on that domain. To obtain this flux condition we must also control the integral over the
zero set.

\begin{proposition}[An explicit height criterion]
\label{ASWT20heightcriterion}
Fix positive weights, $6/7<R<1$ and $0\le H<\infty$.
Let $u_j$ be Lipschitz local minimizers on $B_1$, and let
$a_{\pm,j}>0$ be admissible slopes in direction $e_n$,
with $A_j=\max\{a_{+,j},a_{-,j}\}\to\infty$ and common excess
$S_j=a_{\pm,j}^2-2\lambda_\pm^2\ge0$.
Choose positive divisors $\tau_j$ with $\tau_j/A_j\to0$, and
retain fixed translations $c_{\pm,j}$. Suppose
\begin{equation}\label{ASWT20heightinputs}
 \begin{gathered}
 |T_j^{-1}(u_j(x))-x_n|\le H\tau_j/A_j\quad(x\in B_R),\\
 |a_{\pm,j}c_{\pm,j}|\le H\tau_j,\qquad
 T_j(t)=a_{+,j}t^+-a_{-,j}t^-.
 \end{gathered}
\end{equation}
Put $\rho\coloneqq 3/4$ and, on each actual phase, define
\[
 V_{\sigma,j}\coloneqq 
   \frac{u_j-a_{\sigma,j}(x_n-c_{\sigma,j})}{\tau_j},\qquad
 g_{\sigma,j}\coloneqq \chi_{\Omega_j^\sigma}\nabla V_{\sigma,j},\qquad
 v_j\coloneqq \sum_{\sigma=\pm}\chi_{\Omega_j^\sigma}V_{\sigma,j}.
\]
For all sufficiently large $j$,
\begin{equation}\label{ASWT20uniformenergy}
 \sum_{\sigma=\pm}\int_{B_\rho}|g_{\sigma,j}|^2\le C_nH^2,
 \qquad S_j|Z_j\cap B_\rho|\le C_nH^2\tau_j^2.
\end{equation}
Along one subsequence there are bounded harmonic functions
$w^\pm$ on $B_R^\sigma=B_R\cap\{\sigma x_n>0\}$, separately
in $H^1(B_\rho^\pm)$, such that, with
$w=\sum_{\sigma=\pm}\chi_{\{\sigma x_n>0\}}w^\sigma$,
\begin{equation}\label{ASWT20compactness}
 \begin{gathered}
 v_j\longrightarrow w\quad\hbox{strongly in }L^p(B_\rho)
                                      \quad(1\le p<\infty),\\
 g_{\sigma,j}\longrightarrow
    \chi_{\{\sigma x_n>0\}}\nabla w^\sigma
       \quad\hbox{strongly in }L^q(B_\rho)\quad(1\le q<2),\\
 g_{\sigma,j}\rightharpoonup
    \chi_{\{\sigma x_n>0\}}\nabla w^\sigma
                         \quad\hbox{weakly in }L^2(B_\rho),\\
 \sum_{\sigma=\pm}\int_{B_\rho^\sigma}\nabla w^\sigma\cdot\nabla\eta=0
                                  \quad(\eta\in C_c^1(B_\rho)).
 \end{gathered}
\end{equation}
The values and phase gradients converge locally smoothly in the two
open half-balls. The last identity states $N_++N_-=0$ for outward
weak conormal distributions on $B_\rho\cap\Pi$; in vertical
derivative notation it is $\partial_nw^-=\partial_nw^+$.

The continuous height
\begin{equation}\label{ASWT20continuousheight}
 F_j=\frac{A_j}{\tau_j}\bigl(T_j^{-1}(u_j)-x_n\bigr)
\end{equation}
is bounded in $H^1(B_\rho)$. After also extracting
$k_{\pm,j}=a_{\pm,j}c_{\pm,j}/\tau_j\to k_\pm$,
its limit is harmonic on all of $B_\rho$ and equals
$F=w^\pm-k_\pm$ on each half-ball.
If, in addition, $M(u_j,a_{\pm,j}e_n)\le d_j$ and
\begin{equation}\label{ASWT20vanishingratio}
 \frac{d_j^2}{A_j\tau_j^2}\longrightarrow0,
\end{equation}
then both $w^\pm$ are constants and the strong phase-gradient
limits in \eqref{ASWT20compactness} are zero.
Here $u_j(0)$ need not vanish and the prescribed gradients need not
minimize the error.
\end{proposition}
\begin{proof}
The relation between the two positive slopes gives $a_{\sigma,j}/A_j\to1$ and
$S_j/A_j^2\to1$. Discard finitely many indices so that
$a_{\sigma,j}\ge A_j/2$ and $S_j\ge A_j^2/2$.
Write $b_j\coloneqq H\tau_j/A_j\to0$. The first height bound makes
$u_j>0$ where $x_n>b_j$ and $u_j<0$ where $x_n<-b_j$ in
$B_R$. On either actual phase,
\[
 |u_j-a_{\sigma,j}x_n|\le H\tau_j,\qquad
 |V_{\sigma,j}|\le2H.
\]
Apply Proposition~\ref{ASWT18uniform} to $B_{6/7}$, which has
closure in $B_R$. For large $j$, $b_j\le(6/7)/64$, and
$7(6/7)/8=3/4$. The estimate is
\[
 \sum_{\sigma=\pm}\int_{B_\rho\cap\Omega_j^\sigma}
                   |\nabla u_j-a_{\sigma,j}e_n|^2
       +S_j|Z_j\cap B_\rho|
 \le C_n A_j^2b_j^2=C_nH^2\tau_j^2.
\]
This proves \eqref{ASWT20uniformenergy}. If $H=0$, apply the
same estimate with any positive height tolerance and let it decrease
to zero; the displayed inequality is then still valid.

On each compact subset of an open half-ball, $V_{\sigma,j}$ is
eventually harmonic in the correct phase and bounded by $2H$.
Harmonic averaging bounds all interior derivatives; diagonal
extraction gives smooth convergence to bounded harmonic $w^\sigma$.
Dominated convergence off $\Pi$ gives strong finite-$L^p$ convergence
on $B_\rho$. Fatou in \eqref{ASWT20uniformenergy} gives
$\nabla w^\sigma\in L^2(B_\rho^\sigma)$ and the separate $H^1$ bounds.

For $S_h=B_\rho\cap\{|x_n|<h\}$ and $1\le q<2$, H\"older's
inequality and the common $L^2$ bounds give
\[
 \int_{S_h}|g_{\sigma,j}
          -\chi_{\{\sigma x_n>0\}}\nabla w^\sigma|^q
 \le C_q |S_h|^{1-q/2}\le C_qh^{1-q/2}.
\]
On the complement in $\overline B_\rho$, compactness inside the
larger half-balls gives uniform gradient convergence. First
$j\to\infty$, then $h\searrow0$, prove strong $L^q$ convergence,
also for $n=1$. Strong $L^1$ convergence identifies pairings with
bounded fields; bounded truncation of an arbitrary $L^2$ test, using
the common $L^2$ bound, gives weak $L^2$ convergence.

Use Lemma~\ref{ASWT19variation} with the already chosen divisor
$\tau_j$ and divide its estimate by $A_j$. Both parts of the
residual are controlled by \eqref{ASWT20uniformenergy}, giving
\begin{equation}\label{ASWT20smallflux}
 \left|\sum_{\sigma=\pm}\frac{a_{\sigma,j}}{A_j}
           \int_{B_\rho}g_{\sigma,j}\cdot\nabla\eta\right|
 \le C_nH^2\frac{\tau_j}{A_j}\|\nabla\eta\|_\infty
 \longrightarrow0.
\end{equation}
The strong $L^1$ convergence and the slope ratios imply the last
line of \eqref{ASWT20compactness}.
For a smooth test on the flat disk, define $N_\sigma$ by pairing
$\nabla w^\sigma$ with the gradient of a smooth lifting supported
away from the spherical boundary. For two liftings the difference has zero flat trace. Zero extension
across the disk, translation into its half-space and mollification
approximate it by interior tests in $H^1$. Harmonicity and continuity
of the pairing give zero, proving independence of the lifting.
The outward normals $-e_n$ above and $e_n$ below give the conormal signs.

The Sobolev chain rule and the zero-level-set gradient property give
\[
 \nabla F_j=
 \begin{cases}
 (A_j/a_{\sigma,j})\nabla V_{\sigma,j},&\text{on }\Omega_j^\sigma,\\
 -(A_j/\tau_j)e_n,&\text{almost everywhere on }Z_j.
 \end{cases}
\]
The values are bounded by $H$. Since $S_j\ge A_j^2/2$,
\eqref{ASWT20uniformenergy} bounds the full squared gradient,
including its zero-set contribution. Thus $F_j$ is bounded in
$H^1(B_\rho)$. Extract the bounded constants $k_{\sigma,j}$ and a
weakly convergent $H^1$ subsequence. On an actual phase,
\[
 F_j=(A_j/a_{\sigma,j})(V_{\sigma,j}-k_{\sigma,j}).
\]
Pointwise convergence off the plane and the uniform value bound
identify its strong $L^2$ limit as $F=w^\sigma-k_\sigma$.
Moreover,
\[
 \begin{split}
 \left\|\nabla F_j-\sum_{\sigma=\pm} g_{\sigma,j}\right\|_{L^1(B_\rho)}
 &\le \max_{\sigma=\pm}|A_j/a_{\sigma,j}-1|
                          \sum_{\sigma=\pm}\|g_{\sigma,j}\|_{L^1(B_\rho)}\\
 &\quad +(A_j/\tau_j)|Z_j\cap B_\rho|\\
 &\le o(1)+C_nH^2\tau_j/A_j\longrightarrow0.
 \end{split}
\]
Thus the combined phase-field limit is the weak gradient of $F$,
and the common flux gives $\int\nabla F\cdot\nabla\eta=0$.
Mollification on interior balls, followed by $L^2$ convergence and
harmonic derivative estimates, gives its smooth harmonic representative.

Finally, on a compact set $K$ in either open half-ball at distance
at least $h>0$ from $\Pi$, one eventually has
$|u_j|\ge A_jh/4$. Consequently
\[
 \sum_{\sigma=\pm}\int_K|g_{\sigma,j}|^2
             \le\frac{4d_j^2}{A_jh\tau_j^2}.
\]
Under \eqref{ASWT20vanishingratio} this tends to zero.
Local smooth convergence then gives $\nabla w^\sigma=0$ on
each connected half-ball, and the already established strong
$L^q$ phase-gradient convergence has zero limit.
\end{proof}

The original choice $\tau_j=d_j$ satisfies
\eqref{ASWT20vanishingratio}, since $A_j\to\infty$, once the
explicit bounds on the heights and translations are given. The constant
half-ball limits can then be extended as constants to $B_1^\sigma$;
their extended gradients and conormal distributions vanish. Only the limiting functions are extended in this way. The convergence is
still local. With the smaller divisor $\tau_j=d_j/\sqrt{A_j}$,
the ratio in \eqref{ASWT20vanishingratio} equals one. That choice
requires the stronger bounds
\[
 |T_j^{-1}(u_j)-x_n|\le H d_j/A_j^{3/2},\qquad
 |a_{\sigma,j}c_{\sigma,j}|\le H d_j/\sqrt{A_j}.
\]
Thus a potentially nonconstant limit uses a different residual,
namely $\sqrt{A_j}$ times the residual at divisor $d_j$.

\subsubsection{Quasiminimality of the continuous height}\label{subsec:height-quasiminimality}

\begin{lemma}[The height quasiminimum]\label{ASWT20bquasiminimum}
Let $u$ be a local minimizer on $B_1$, and let $a_\pm>0$ be admissible slopes with common excess $S>0$. Put
\[
 \begin{gathered}
 A\coloneqq \max\{a_+,a_-\},\qquad \Lambda\coloneqq \max\{\lambda_+,\lambda_-\},\\
 T(t)\coloneqq a_+t^+-a_-t^-,\qquad f\coloneqq T^{-1}(u)-x_n.
 \end{gathered}
\]
For every ball $D\Subset B_1$ and every $g-f\in H^1_0(D)$,
\begin{equation}\label{ASWT20bquasiineq}
 \int_D|\nabla f|^2\le Q\int_D|\nabla g|^2,
 \qquad Q=\frac{A^2}{S}=1+\frac{2\Lambda^2}{S}.
\end{equation}
The same quasiminimum inequality holds after subtracting a constant
from $f$ or dividing it by any positive constant. If $h$ is the
harmonic function with the trace of $f$ on $D$, then
\begin{equation}\label{ASWT20bharmonicerror}
 \int_D|\nabla(f-h)|^2
 \le(Q-1)\int_D|\nabla h|^2
 \le(Q-1)\int_D|\nabla f|^2.
\end{equation}
\end{lemma}
\begin{proof}
Define $b(t)\coloneqq a_+^2$ for $t>0$, $b(t)=a_-^2$ for $t<0$,
and $b(0)=S$. Write $w\coloneqq T^{-1}(u)=x_n+f$.
On an actual phase, $\nabla u-a_\sigma e_n=a_\sigma\nabla f$.
On $\{w=0\}$, the Sobolev zero-level-set property gives
$\nabla w=0$, so $\nabla f=-e_n$ almost everywhere. Thus
\[
 \sum_{\sigma=\pm}\int_{D\cap\Omega_u^\sigma}
                    |\nabla u-a_\sigma e_n|^2+S|Z_u\cap D|
       =\int_D b(x_n+f)|\nabla f|^2.
\]
For a competitor $g$, set $v\coloneqq T(x_n+g)$. The maps $T$ and
$T^{-1}$ are Lipschitz and preserve the corresponding Sobolev
traces. Hence $v-u\in H^1_0(D)$, and its zero extension is an
admissible perturbation. Apply the same displayed identity to $v$.
The energy inequality \eqref{ASWT18calibratedcomparison}
gives
\[
 \int_D b(x_n+f)|\nabla f|^2
       \le\int_D b(x_n+g)|\nabla g|^2.
\]
Since $S\le b\le A^2=S+2\Lambda^2$, including on the zero set,
\[
 S\int_D|\nabla f|^2
 \le\int_D b(x_n+f)|\nabla f|^2
 \le\int_D b(x_n+g)|\nabla g|^2
 \le A^2\int_D|\nabla g|^2.
\]
Division by $S$ proves \eqref{ASWT20bquasiineq}.

For $\widetilde f=(f-c)/\alpha$, $c\in\R$, $\alpha>0$, set
$g\coloneqq \alpha\widetilde g+c$. Then
\[
 \widetilde g-\widetilde f\in H^1_0(D)
 \ \Longleftrightarrow\ g-f\in H^1_0(D),\qquad
 \alpha^2\int_D|\nabla\widetilde f|^2
 \le Q\alpha^2\int_D|\nabla\widetilde g|^2.
\]
Cancel $\alpha^2$. This transformation acts on the height inequality
and leaves the minimizer $u$ fixed.
Finally, harmonicity of $h$ and the zero trace of $f-h$ give
\[
 \int_D|\nabla f|^2
    =\int_D|\nabla h|^2+\int_D|\nabla(f-h)|^2.
\]
Use $h$ as the competitor in \eqref{ASWT20bquasiineq} to obtain
\eqref{ASWT20bharmonicerror}.
\end{proof}

\begin{lemma}[Interior estimates for Dirichlet quasiminimizers]
\label{ASWT20bregularity}
There is $\eta_n>0$ such that a continuous function
$f\in H^1_{\rm loc}(B_1)\cap L^2(B_1)$ satisfying
\eqref{ASWT20bquasiineq} on every ball $D\Subset B_1$, with
$1\le Q\le1+\eta_n$, obeys, for each $r<1$,
\begin{equation}\label{ASWT20bholder}
 \|f\|_{L^\infty(B_r)}+[f]_{C^{0,1/2}(B_r)}
      +\|\nabla f\|_{L^2(B_r)}
       \le C(n,r)\|f\|_{L^2(B_1)}.
\end{equation}
The corresponding radius-scaled estimate holds on every ball.
In particular, for a centered or positively normalized height
in Lemma~\ref{ASWT20bquasiminimum}, the estimate applies when
$Q=1+2\Lambda^2/S\le1+\eta_n$ and the transformed height belongs
to $L^2$ on the ball in question.
\end{lemma}
\begin{proof}
We first derive the local energy estimate using only $Q\le2$.
Let $B_s(z)\subset B_t(z)\Subset B_1$ and choose a Lipschitz
cutoff $\eta$ that is one on $B_s(z)$, zero on $\partial B_t(z)$,
and satisfies $|\nabla\eta|\le C/(t-s)$. Use
$g=(1-\eta)f$ on $B_t(z)$ in the quasiminimum inequality.
Write $\Psi(s)\coloneqq\int_{B_s(z)}|\nabla f|^2$. Since $g=0$ on
$B_s(z)$, its gradient vanishes there. On $B_t(z)\setminus B_s(z)$ we have
\[
 |\nabla g|^2\le2|\nabla f|^2+2f^2|\nabla\eta|^2.
\]
It follows that
\[
 \Psi(t)\le4\bigl(\Psi(t)-\Psi(s)\bigr)
       +\frac C{(t-s)^2}\int_{B_t(z)}f^2,
\]
and hence
\[
 \Psi(s)\le\frac34\Psi(t)
       +\frac C{(t-s)^2}\int_{B_t(z)}f^2.
\]
Fix an outer radius $s_o$ with $\overline B_{s_o}(z)\subset B_1$
and iterate on
$s_k=s+(s_o-s)(1-\zeta^k)$, where $\sqrt{3/4}<\zeta<1$.
After $m$ steps,
\[
 \Psi(s)\le(3/4)^m\Psi(s_o)
 +\frac C{(s_o-s)^2}\left(\sum_{k=0}^{m-1}
             \left(\frac{3}{4\zeta^2}\right)^k\right)
             \int_{B_{s_o}(z)}f^2.
\]
Since $3/(4\zeta^2)<1$, letting $m\to\infty$ gives
\begin{equation}\label{ASWT20bcaccioppoli}
 \int_{B_s(z)}|\nabla f|^2
       \le\frac C{(s_o-s)^2}\int_{B_{s_o}(z)}f^2.
\end{equation}

Let $h$ be the harmonic replacement of $f$ on $B_t(z)$.
The orthogonality proof of \eqref{ASWT20bharmonicerror} uses
only the quasiminimum inequality, so it applies to the present
$f$. The function $|\nabla h|^2$ is subharmonic, since
$\Delta|\nabla h|^2=2|D^2h|^2\ge0$.
Its averages on concentric balls are nondecreasing. Orthogonality
also gives $\int|\nabla h|^2\le\Psi(t)$, and therefore
\[
 \begin{split}
 \Psi(\theta t)
 &\le2\int_{B_{\theta t}(z)}|\nabla h|^2
        +2\int_{B_t(z)}|\nabla(f-h)|^2\\
 &\le2\bigl(\theta^n+Q-1\bigr)\Psi(t)
                       \qquad(0<\theta<1).
 \end{split}
\]
Take $\theta=1/8$ and $\eta_n=\theta^{n-1}/8$.
Then $2(\theta^n+\eta_n)=\tfrac12\theta^{n-1}$.
Iteration at the radii $t,\theta t,\theta^2t,\ldots$,
and monotonicity of $\Psi$ at intermediate radii, give
\begin{equation}\label{eq:divergent-height-energy-decay}
 \int_{B_s(z)}|\nabla f|^2
 \le C_n(s/t)^{n-1}\int_{B_t(z)}|\nabla f|^2
                           \quad(0<s\le t).
\end{equation}
Indeed, for $\theta^{k+1}t<s\le\theta^kt$, the iterated
bound is at most $\theta^{k(n-1)}\Psi(t)$, which is at most
$\theta^{-(n-1)}(s/t)^{n-1}\Psi(t)$.

Fix $r<1$ and let $t_0>0$ depend only on $1-r$, small enough
that $B_{2t_0}(z)\Subset B_1$ for every $z\in B_r$ and also
for centers in a fixed slightly larger ball. Apply
\eqref{ASWT20bcaccioppoli} with radii $t_0,2t_0$, followed by
\eqref{eq:divergent-height-energy-decay}. Uniformly for these
centers and $0<s\le t_0$,
\[
 \int_{B_s(z)}|\nabla f|^2
       \le C(n,r)s^{n-1}\|f\|_{L^2(B_1)}^2.
\]
By Cauchy--Schwarz,
\[
 \int_{B_s(z)}|\nabla f|
       \le C(n,r)s^{n-1+1/2}\|f\|_{L^2(B_1)}.
\]
Morrey's theorem \cite[Theorem~7.19]{GT} gives the local
$1/2$-H\"older estimate, also for $n=1$ by direct integration.
Comparing $f(z)$ with its average on $B_{t_0}(z)$ then gives
the supremum bound, since this average is bounded in absolute
value by $C(n,r)\|f\|_2$. For $|x-y|\ge t_0/4$ this bound
also gives the claimed H\"older estimate.
Equation \eqref{ASWT20bcaccioppoli} gives the gradient bound.

For completeness, on $B_L(z)$ the change of variables
$y=(x-z)/L$ gives, for $0<\theta<1$,
\[
 \begin{split}
 &\|f\|_{L^\infty(B_{\theta L}(z))}
  +L^{1/2}[f]_{C^{0,1/2}(B_{\theta L}(z))}
  +L^{1-n/2}\|\nabla f\|_{L^2(B_{\theta L}(z))}\\
 &\hspace{20mm}\le C(n,\theta)L^{-n/2}\|f\|_{L^2(B_L(z))}.
 \end{split}
\]
The quasiminimum constant is unchanged under this coordinate
change. This proves the claimed rescaling as well.
\end{proof}

\subsubsection{Strong compactness from the normalized height norm}

\begin{proposition}[Strong continuous-height compactness]
\label{ASWT20bheightcompactness}
Let $u_j$ be local minimizers on $B_1$ with fixed positive physical
weights and positive admissible slopes $a_{\pm,j}$. Suppose
$A_j=\max\{a_{+,j},a_{-,j}\}\to\infty$. Choose $\tau_j>0$ with
$\tau_j/A_j\to0$, and define
\[
 T_j(t)\coloneqq a_{+,j}t^+-a_{-,j}t^-,\qquad
 F_j\coloneqq \frac{A_j}{\tau_j}\bigl(T_j^{-1}(u_j)-x_n\bigr).
\]
Assume for one $0<R\le1$ that
\begin{equation}\label{ASWT20bactualnorminput}
 \sup_j\|F_j\|_{L^2(B_R)}<\infty.
\end{equation}
Along a subsequence, $F_j\to F$ locally uniformly and strongly
in $H^1_{\rm loc}(B_R)$, where $F$ is harmonic on $B_R$.
The actual phase indicators converge locally in $L^1$ to those
of the corresponding half-balls, and for every $K\Subset B_R$,
\begin{equation}\label{ASWT20bstrongfields}
 \begin{gathered}
 \frac{\chi_{\Omega_j^\sigma}}{\tau_j}
       (\nabla u_j-a_{\sigma,j}e_n)
 \longrightarrow\chi_{\{\sigma x_n>0\}}\nabla F
                         \quad\hbox{strongly in }L^2(K),\\
 \frac{A_j^2}{\tau_j^2}|Z_j\cap K|\longrightarrow0.
 \end{gathered}
\end{equation}
If specified translations satisfy
$k_{\pm,j}=a_{\pm,j}c_{\pm,j}/\tau_j=O(1)$,
then, after extracting their limits $k_\pm$, the residuals extended by zero from each phase converge strongly locally in $L^2$ to
\[
 (F+k_+)\chi_{\{x_n>0\}}+(F+k_-)\chi_{\{x_n<0\}}.
\]
If additionally $M(u_j,a_{\pm,j}e_n)\le d_j$ and
\begin{equation}\label{ASWT20bweightedratio}
 \frac{d_j^2}{A_j\tau_j^2}\longrightarrow0,
\end{equation}
then $F$ is constant. If also $u_j(0)=0$, then $F=0$, the full
sequence $F_j$ converges to zero locally uniformly and strongly
in $H^1_{\rm loc}(B_R)$, and its phase-gradient fields converge
to zero strongly in $L^2$ on compact subsets.
Finally, if $R=1$, the translations are the original independent
$B_1$ means, and these last two hypotheses hold, then
$k_{\pm,j}\to0$ without a separate translation bound.
In that case the full sequence of residuals on the two phases and of
phase-gradient fields tends to zero in $L^2$ on every fixed
interior ball.
\end{proposition}
\begin{proof}
The relation between the two positive slopes gives $S_j/A_j^2\to1$ and
$a_{\sigma,j}/A_j\to1$. In particular $S_j>0$ eventually,
and the comparison of Lemma~\ref{ASWT20bquasiminimum}
in \S\ref{subsec:height-quasiminimality} applies to $F_j$ with
\[
 Q_j-1=2\max\{\lambda_+^2,\lambda_-^2\}/S_j\longrightarrow0.
\]
Discard finitely many indices so that $Q_j\le1+\eta_n$.
Lemma~\ref{ASWT20bregularity}, rescaled inside $B_R$, gives
uniform local half-H\"older, supremum and gradient bounds.
Finite nets and equicontinuity on a nested exhaustion by compact
balls produce a locally uniform limit $F$. Weak Sobolev
compactness on the same exhaustion gives its weak $H^1$ limit.

We prove strong gradient convergence using the variational
comparison. On a ball $D\Subset B_R$, choose $h_j$ with
$\Delta h_j=0$ in $D$ and $h_j-F_j\in H^1_0(D)$.
By \eqref{ASWT20bharmonicerror} and the local gradient bound,
\[
 \|\nabla(F_j-h_j)\|_{L^2(D)}^2
       \le(Q_j-1)\|\nabla F_j\|_{L^2(D)}^2\longrightarrow0.
\]
Poincar\'e gives $\|F_j-h_j\|_{H^1(D)}\to0$.
Harmonic averaging bounds every derivative of $h_j$ on $D'\Subset D$
by $C_{D',D,m}\|h_j\|_{L^2(D)}$. After extraction,
\[
 h_j\to F\text{ smoothly on }D',\qquad \Delta F=0,\qquad
 \|\nabla F_j-\nabla F\|_{L^2(D')}\to0.
\]
A finite covering and diagonal extraction give strong
$H^1_{\rm loc}(B_R)$ convergence.

Write $w_j\coloneqq T_j^{-1}(u_j)=x_n+(\tau_j/A_j)F_j$.
The local supremum bound and $\tau_j/A_j\to0$ imply
$w_j\to x_n$ locally uniformly. Since $T_j$ is strictly
increasing and vanishes at zero, the signs of $w_j$ and $u_j$
agree. Off $\Pi$ the actual phase is therefore eventually the
correct one. Dominated convergence proves local indicator
convergence and $|Z_j\cap K|\to0$.
On the actual phase of sign $\sigma$,
\[
 \frac{\nabla u_j-a_{\sigma,j}e_n}{\tau_j}
                  =\frac{a_{\sigma,j}}{A_j}\nabla F_j.
\]
Subtract $\chi_{\{\sigma x_n>0\}}\nabla F$ after multiplying
by the actual indicator. The error is bounded by
\[
 \begin{split}
 &\left\|\frac{\chi_{\Omega_j^\sigma}}{\tau_j}
       (\nabla u_j-a_{\sigma,j}e_n)
       -\chi_{\{\sigma x_n>0\}}\nabla F\right\|_{L^2(K)}\\
 &\quad\le |a_{\sigma,j}/A_j-1|\,\|\nabla F_j\|_{L^2(K)}
       +\|\nabla F_j-\nabla F\|_{L^2(K)}\\
 &\qquad\quad+\|(\chi_{\Omega_j^\sigma}-\chi_{\{\sigma x_n>0\}})
                       \nabla F\|_{L^2(K)}\longrightarrow0.
 \end{split}
\]
The last term tends to zero by dominated convergence, since
$\nabla F$ is bounded on $K$.
This proves the first line of \eqref{ASWT20bstrongfields}.
On $Z_j$, the Sobolev zero-level-set identity gives
$\nabla F_j=-(A_j/\tau_j)e_n$ almost everywhere, so
\[
 \begin{split}
 \frac{A_j^2}{\tau_j^2}|Z_j\cap K|
 &=\int_{Z_j\cap K}|\nabla F_j|^2\\
 &\le2\|\nabla F_j-\nabla F\|_{L^2(K)}^2
          +2\int_{Z_j\cap K}|\nabla F|^2\longrightarrow0.
 \end{split}
\]
The last integral vanishes because the measures tend to zero and
$\nabla F$ is bounded on $K$. This establishes the second line.
On an actual phase the value residual is
$(a_{\sigma,j}/A_j)F_j+k_{\sigma,j}$. Local uniform bounds,
the convergent constants and indicator convergence prove the
asserted local $L^2$ convergence of the residuals on the two phases.
All derivatives here are taken on the phases before extension.

Let $K$ be compactly contained in either open half-ball and
let $h=\dist(K,\Pi)>0$. For large $j$, the correct phase
holds there and $|u_j|\ge A_jh/4$. The weighted error gives
\[
 \int_K|\nabla F_j|^2
   =\frac{A_j^2}{a_{\sigma,j}^2\tau_j^2}
                 \int_K|\nabla u_j-a_{\sigma,j}e_n|^2
   \le\frac{C d_j^2}{A_jh\tau_j^2}.
\]
Under \eqref{ASWT20bweightedratio}, the limiting gradient
vanishes on both open half-balls. It is the continuous gradient
of a harmonic function on the whole ball, hence vanishes
everywhere. Thus $F$ is constant. If $u_j(0)=0$, then
$F_j(0)=0$ and local uniform convergence makes this constant
zero. Every subsequence has a further subsequence with the same
zero limit. The subsequence criterion therefore gives convergence of the full
sequence in each of the indicated local norms.

For the last assertion use the norm bound on all of $B_1$.
On every $B_r$ the full sequence $F_j$ tends uniformly to zero;
on the collar Cauchy--Schwarz gives
\[
 \int_{B_1\setminus B_r}|F_j|
       \le C|B_1\setminus B_r|^{1/2}.
\]
Let $j\to\infty$ and then $r\uparrow1$. This proves
$F_j\to0$ in $L^1(B_1)$. The phase indicators converge
globally in $L^1(B_1)$ by dominated convergence at every point
off the plane, so $|\Omega_j^\sigma\cap B_1|\to|B_1|/2$.
For large $j$, differentiating the original independent means
and using $u_j/a_{\sigma,j}-x_n=(\tau_j/A_j)F_j$ on the
actual phase gives the exact equation
\begin{equation}\label{eq:divergent-normalized-global-means}
 k_{\sigma,j}
   =-\frac{a_{\sigma,j}}{A_j}
      \frac{1}{|\Omega_j^\sigma\cap B_1|}
                  \int_{\Omega_j^\sigma\cap B_1}F_j.
\end{equation}
The denominators stay positive, the slope ratios are bounded,
and the global $L^1$ norms tend to zero. Consequently
$k_{\sigma,j}\to0$. Substitution in the phase value formula,
together with \eqref{ASWT20bstrongfields}, proves the final
local $L^2$ conclusions for the full sequence.
\end{proof}

The height bound in Proposition~\ref{ASWT20heightcriterion}
implies the norm bound \eqref{ASWT20bactualnorminput} on $B_R$.
The preceding proposition therefore strengthens the phase-gradient convergence
to strong $L^2(B_{3/4})$ and its continuous-height convergence
to strong local $H^1$ convergence on $B_R$. This strengthening
uses the harmonic-replacement comparison, in addition to the
strip estimate. For $\tau_j=d_j$, if $M(u_j,a_{\pm,j}e_n)\le d_j$
and $u_j(0)=0$, then $d_j^2/(A_j\tau_j^2)=1/A_j\to0$
and the continuous height limit is zero. Specified translations can still
produce two different pairs of constant limits if only the local
norm bound and the stated translation bounds are known. The conclusion
about the original means in
\eqref{eq:divergent-normalized-global-means} requires the norm
bound on the whole original ball.

\subsubsection{The complete interval estimate}

\begin{corollary}[Unbounded $L^2$ norms in dimension one]
\label{ASWT20boneD}
Suppose $n=1$ and \eqref{eq:original-divergent-data} holds, with
the actual independent means on $(-1,1)$. Then, eventually,
\begin{equation}\label{ASWT20boneDrate}
 A_j\|T_j^{-1}(u_j)-x\|_{L^\infty(-1,1)}
      +\max_{\sigma=\pm}|a_{\sigma,j}c_{\sigma,j}|
       \le C\frac{d_j}{\sqrt{A_j}}.
\end{equation}
The original residuals on the two phases and their phase-gradient fields
converge to zero in $L^2(-1,1)$, with norms bounded by
$C/\sqrt{A_j}$. The constants in these eventual bounds are
absolute; the starting index can depend on the fixed weights
and the sequence.
\end{corollary}
\begin{proof}
The fitted direction has been rotated to $+1$.
The local uniform convergence in Corollary~\ref{ASWT20auniquelimit}
implies that, for large $j$,
$u_j(-1/2)<0<u_j(1/2)$. By Remark~\ref{ASWdimensionone}, every nonzero component is affine
and reaches an endpoint of $(-1,1)$, since two interior zeros would
force it to vanish. Thus there are exactly two components, negative
on the left and positive on the right, separated by $[y_j,z_j]$.
If $y_j<z_j$, each endpoint has an exact one-plane neighborhood.
Rescaling compact competitors into that neighborhood makes its
one-plane blow-up a global minimizer; Lemma~\ref{structureofTP}
gives slope $\beta_\sigma$. Each component has length at most two, so
\[
 \|u_j\|_{L^2(-1,1)}^2
       \le \frac83(\beta_+^2+\beta_-^2).
\]
Since $U_{2,j}\to\infty$, this possibility occurs for only finitely
many indices. Eventually $y_j=z_j$; the condition
$0\in\Gamma_{u_j}$ makes this unique zero equal to zero.
Consequently
\[
 u_j(x)=b_{+,j}x^+-b_{-,j}x^-,\qquad b_{\sigma,j}>0.
\]
Evaluating the affine limit at $x=1/2$ and $x=-1/2$ gives
$b_{\sigma,j}/A_j\to1$. The exact weighted error for the prescribed gradients is
\[
 M(u_j,a_{\pm,j})^2
      =\frac12\sum_{\sigma=\pm}
              b_{\sigma,j}(b_{\sigma,j}-a_{\sigma,j})^2
      \le d_j^2.
\]
For large $j$, both $b_{\sigma,j}$ and $a_{\sigma,j}$ are at
least $A_j/2$. It follows that
\[
 |b_{\sigma,j}-a_{\sigma,j}|
                          \le C d_j/\sqrt{A_j}.
\]
On either phase,
$T_j^{-1}(u_j)-x=(b_{\sigma,j}/a_{\sigma,j}-1)x$.
The two original independent means are exactly
\[
 c_{+,j}=\tfrac12(1-b_{+,j}/a_{+,j}),\qquad
 c_{-,j}=-\tfrac12(1-b_{-,j}/a_{-,j}).
\]
These identities prove \eqref{ASWT20boneDrate}.
More explicitly, the original residual on $(0,1)$ is
$(b_{+,j}-a_{+,j})(x-1/2)/d_j$, and on $(-1,0)$ it is
$(b_{-,j}-a_{-,j})(x+1/2)/d_j$. Its squared $L^2$ norm is
\[
 \frac1{12d_j^2}\sum_{\sigma=\pm}
                         (b_{\sigma,j}-a_{\sigma,j})^2.
\]
The squared $L^2$ norm of each phase-gradient field is
$(b_{\sigma,j}-a_{\sigma,j})^2/d_j^2$. The preceding slope
bound proves all the stated $A_j^{-1/2}$ norm rates on the
whole interval.
\end{proof}

The quasiminimum argument requires positive fitted slopes and
$S>0$; its coefficient on the zero set is exactly $S$.
These requirements are eventually satisfied for
\eqref{eq:original-divergent-data} by
\eqref{ASWT20sloperatios}. Equal weights and either ordering
of unequal positive weights give the same coefficient
$Q=1+2\max\{\lambda_+^2,\lambda_-^2\}/S$. No actual phase volume or
opening width enters that comparison. For varying weights,
the requirement ensuring $Q_j\to1$ would be
$2\max\{\lambda_{+,j}^2,\lambda_{-,j}^2\}/S_j\to0$.

Under $\widehat u(y)=u(z+rQy)/r$, transport the entire affine
reference $\ell(x)=e\cdot x-c$ as
$\widehat\ell(y)=\ell(z+rQy)/r$. Its direction is $Q^Te$ and
its translation is $(c-e\cdot z)/r$. The corresponding continuous
height is $\widehat f(y)=f(z+rQy)/r$, and the quasiminimum
constant is unchanged.
For the restricted weighted integral $D_r^2$ above, the unit-ball
tolerance is $r^{-(n+1)/2}D_r$. Thus a residual normalized by
that tolerance acquires the factor $r^{(n-1)/2}$ relative to
normalization by $D_r$ before the coordinate change.
For a separately chosen divisor, $\widehat\tau=\tau/r$ preserves
the residual values under composition; its weighted ratio becomes
$r^{1-n}D_r^2/(A\tau^2)$.
Multiplying $u$, its slopes and its physical weights by $k>0$
leaves the continuous height and $Q$ unchanged, while multiplying
the weighted tolerance by $k^{3/2}$. At the original tolerance,
$Af/d$ is therefore multiplied by $k^{-1/2}$. If instead the
chosen divisor is transported as $k\tau$, the normalized height
and the ratio $d^2/(A\tau^2)$ are unchanged. These identities
keep the original divisor and the improvement divisor distinct.

%% file: sections/05_divergent_rate.tex
\subsubsection{Cubic truncation and a tangential identity}

For a height function $f\in H^1(B_1)$, write
\[
 w=x_n+f,\qquad
 \mathcal D(f)\coloneqq \int_{B_1}|x_n+f|\,|\nabla f|^2.
\]
The following estimates do not prescribe the trace of $f$ on
the outer sphere.

\begin{lemma}[Cubic tails and tangential integration]
\label{ASWT20ctangentidentity}
There is $\rho_0=\rho_0(n)>0$ with the following property.
If $f\in H^1(B_1)$,
$N=\|f\|_{L^2(B_1)}\le\rho_0$ and $\mathcal D(f)<\infty$,
then
\begin{equation}\label{ASWT20ccubictail}
 \int_{\{|f|>4\}}|f|^3\le C_n\mathcal D(f),\qquad
 \int_{B_1}|x_n+f|f^2\le5N^2+C_n\mathcal D(f).
\end{equation}
In particular $f\in L^3(B_1)$. For the vector field
$X(x)=e_n-x_nx$ one has the exact identity
\begin{equation}\label{ASWT20ctangentformula}
 \begin{split}
 \int_{B_1}\bigl(1-(n+2)x_n^2\bigr)f^2
  ={}&\frac{2(n+1)}3\int_{B_1}x_nf^3\\
     &-2\int_{B_1}(x_n+f)f\,X\cdot\nabla f.
 \end{split}
\end{equation}
\end{lemma}
\begin{proof}
On $\{|f|>2\}$,
\[
 |x_n+f|\ge |f|-1\ge\tfrac12|f|.
\]
For $L>0$ define the Lipschitz composition
$V_L=\min\{L,(|f|-2)_+^{3/2}\}$. The Sobolev chain rule gives
\[
 \int_{B_1}|\nabla V_L|^2
 \le\frac94\int_{\{|f|>2\}}(|f|-2)|\nabla f|^2
 \le\frac92\mathcal D(f).
\]
Chebyshev's inequality gives
$|\{V_L\ne0\}|=|\{|f|>2\}|\le N^2/4$. Choose $\rho_0$
so that $\rho_0^2\le |B_1|$. If $\overline V_L$ is its
average on $B_1$, Cauchy--Schwarz on $\{V_L\ne0\}$ gives
\[
 |B_1|^{1/2}|\overline V_L|
 \le\left(\frac{|\{V_L\ne0\}|}{|B_1|}\right)^{1/2}
                  \|V_L\|_2
 \le\tfrac12\|V_L\|_2.
\]
The ball Poincar\'e inequality therefore implies
\[
 \|V_L\|_2
 \le\|V_L-\overline V_L\|_2
                  +|B_1|^{1/2}|\overline V_L|
 \le C_n\|\nabla V_L\|_2+\tfrac12\|V_L\|_2.
\]
After absorption, monotone convergence as $L\to\infty$
yields
\[
 \int_{B_1}(|f|-2)_+^3\le C_n\mathcal D(f).
\]
For $|f|>4$ one has $|f|\le2(|f|-2)$, whereas for
$|f|\le4$ one has $|f|^3\le4f^2$. Consequently
\[
 \int_{B_1}|f|^3\le4N^2+C_n\mathcal D(f).
\]
This proves the first assertion and, since
$|x_n+f|f^2\le f^2+|f|^3$, both inequalities in
\eqref{ASWT20ccubictail}.

Set
\[
 \Psi\coloneqq x_nf^2+\tfrac23f^3.
\]
On $\{|f|\le2\}$ its formal derivatives are integrable by
$f\in H^1(B_1)$. On $\{|f|>2\}$,
\[
 \begin{aligned}
 \int |f|^2|\nabla f|
 &\le\left(\int |f|^3\right)^{1/2}
       \left(\int |f||\nabla f|^2\right)^{1/2}\\
 &\le(2\mathcal D(f))^{1/2}
       \left(\int |f|^3\right)^{1/2}<\infty,
 \end{aligned}
\]
with integrals restricted to that set. Also $f\nabla f\in L^1$.
Apply the chain rule to two-sided truncations at height $k$;
the polynomial values and gradients converge in $L^1$ by these
bounds and dominated convergence. Thus $\Psi\in W^{1,1}(B_1)$ and
\[
 \nabla\Psi=f^2e_n+2(x_n+f)f\nabla f.
\]
In particular the last term is integrable; directly,
\[
 \int |x_n+f|\,|f|\,|\nabla f|
 \le \mathcal D(f)^{1/2}
          \left(\int |x_n+f|f^2\right)^{1/2}.
\]
Since $\operatorname{div}X=-(n+1)x_n$ and
$X\cdot e_n=1-x_n^2$, the product rule in $W^{1,1}$ gives
\[
 \operatorname{div}(X\Psi)
  =\bigl(1-(n+2)x_n^2\bigr)f^2
       -\tfrac23(n+1)x_nf^3
       +2(x_n+f)fX\cdot\nabla f.
\]

Take a radial cutoff $\eta_\epsilon=1$ on $B_{1-2\epsilon}$,
zero outside $B_{1-\epsilon}$, with
$|\nabla\eta_\epsilon|\le C/\epsilon$, $0<\epsilon<1/8$.
On the transition annulus,
\[
 X\cdot\nabla|x|
    =\frac{x_n(1-|x|^2)}{|x|},
 \qquad |X\cdot\nabla\eta_\epsilon|\le C.
\]
Thus integration by parts with this compactly supported
cutoff gives
\[
 \int\eta_\epsilon\operatorname{div}(X\Psi)
       =-\int\Psi X\cdot\nabla\eta_\epsilon
       \longrightarrow0.
\]
Absolute continuity of the $|\Psi|$ integral makes the right side
vanish on the shrinking annulus. Since the divergence is integrable,
the left side tends to its integral over $B_1$, proving
\eqref{ASWT20ctangentformula}.
\end{proof}

\subsubsection{Coercivity on the whole ball}

\begin{proposition}[A weighted estimate for heights vanishing at the origin]
\label{ASWT20ccoercivity}
There are positive constants $\eta_*,\rho_*,C_*$, depending
only on $n$, with the following property. Suppose
$f\in H^1(B_1)\cap C(B_1)$, $f(0)=0$,
$\|f\|_{L^2(B_1)}\le\rho_*$, and, for every ball
$D\Subset B_1$ and every $g-f\in H^1_0(D)$,
\[
 \int_D|\nabla f|^2\le Q\int_D|\nabla g|^2,
 \qquad 1\le Q\le1+\eta_*.
\]
Then
\begin{equation}\label{ASWT20cglobalheight}
 \|f\|_{L^2(B_1)}^2
       \le C_*\int_{B_1}|x_n+f|\,|\nabla f|^2.
\end{equation}
There is no condition on the outer trace.
\end{proposition}
\begin{proof}
Suppose the assertion fails. With $\rho_0$ from
Lemma~\ref{ASWT20ctangentidentity} and $\eta_n$ from
Lemma~\ref{ASWT20bregularity}, take the proposed constants
\[
 \rho_*^{(j)}=\eta_*^{(j)}
   =\min\{1/j,\rho_0,\eta_n/2\},\qquad C_*^{(j)}=j^2.
\]
Failure supplies $f_j$ with $\mathcal D(f_j)/\|f_j\|_2^2<j^{-2}$,
and thus
\[
 \begin{gathered}
  0<N_j=\|f_j\|_2\longrightarrow0,\qquad
  Q_j\longrightarrow1,\qquad f_j(0)=0,\\
  F_j=f_j/N_j,\qquad \|F_j\|_2=1,\qquad
  e_j=\mathcal D(f_j)/N_j^2\longrightarrow0.
 \end{gathered}
\]
The weighted energies here are finite, since an infinite
right-hand side cannot violate \eqref{ASWT20cglobalheight}.
Division by $N_j$ preserves the Dirichlet quasiminimum
inequality.

Lemma~\ref{ASWT20bregularity} bounds $F_j$ in $H^1$ and
$C^{0,1/2}$ on every fixed smaller ball. After a diagonal extraction $F_j\to F$ locally uniformly.
For a ball $D\Subset B_1$, let $h_j$ be harmonic on $D$ with
the trace of $F_j$. Orthogonality and the quasiminimum inequality,
as in \eqref{ASWT20bharmonicerror}, imply
\[
 \|\nabla(F_j-h_j)\|_{L^2(D)}^2
       \le (Q_j-1)\|\nabla F_j\|_{L^2(D)}^2
       \longrightarrow0.
\]
The energy is bounded by regularity on a slightly larger ball.
Poincar\'e and harmonic interior estimates give, for $D'\Subset D$,
\[
 \begin{gathered}
 \|F_j-h_j\|_{H^1(D)}\to0,\qquad h_j\to F\text{ smoothly on }D',\\
 \Delta F=0,\qquad F_j\to F\text{ in }H^1(D').
 \end{gathered}
\]
An exhaustion proves strong $H^1_{\rm loc}(B_1)$ convergence.

Write $w_j=x_n+f_j=x_n+N_jF_j$. It tends to $x_n$
locally uniformly. On every compact set inside either open
half-ball, $|w_j|$ is eventually bounded below by a positive
constant. Since
\[
 \int_{B_1}|w_j|\,|\nabla F_j|^2=e_j\longrightarrow0,
\]
the strong local convergence gives $\nabla F=0$ on both
half-balls. Continuity across $\Pi$ makes the two constants
equal, and $F(0)=\lim_jF_j(0)=0$ makes both zero.
Thus $F_j\to0$ locally uniformly and in $H^1_{\rm loc}$.
This does not yet exclude concentration near the outer sphere.

Fix $0<\delta<1/8$. Let $\vartheta_\delta$ be the even
continuous function given, for $t\ge0$, by
\[
 \vartheta_\delta(t)=
 \begin{cases}
 0,&0\le t\le\delta,\\
 (t-\delta)/\delta,&\delta<t<2\delta,\\
 1,&t\ge2\delta.
 \end{cases}
\]
Define
\[
 H_\delta(t)\coloneqq \int_0^t\vartheta_\delta(s)\,ds,
 \qquad
 G_{j,\delta}
       \coloneqq \frac{H_\delta(w_j)-H_\delta(x_n)}{N_j}.
\]
The odd function $H_\delta$ is $1$-Lipschitz. Therefore
$|G_{j,\delta}|\le|F_j|$ and $\|G_{j,\delta}\|_2\le1$.
The Sobolev chain rule, followed by addition and subtraction
of $\vartheta_\delta(w_j)e_n$, gives
\[
 \nabla G_{j,\delta}
  =\vartheta_\delta(w_j)\nabla F_j
      +\frac{\vartheta_\delta(w_j)-\vartheta_\delta(x_n)}
                   {N_j}e_n.
\]
Since $\vartheta_\delta(t)^2\le |t|/\delta$ and
$\vartheta_\delta$ is $1/\delta$-Lipschitz,
\[
 \|\nabla G_{j,\delta}\|_2
       \le(e_j/\delta)^{1/2}+1/\delta.
\]
For fixed $\delta$ this bounds $G_{j,\delta}$ in $H^1(B_1)$.
The Rellich--Kondrachov compactness theorem gives relative
compactness in $L^2(B_1)$, without any condition on the trace.
As $|G_{j,\delta}|\le|F_j|\to0$ locally
uniformly, every subsequential global $L^2$ limit is zero.
Consequently
\[
               G_{j,\delta}\longrightarrow0
                       \quad\hbox{in }L^2(B_1).
\]

We use the elementary secant estimate
\[
 |s-t|\le3|H_\delta(s)-H_\delta(t)|
       \quad\hbox{if }|t|\ge4\delta,\quad s\in\R.
\]
By odd symmetry take $t\ge4\delta$. The three cases give
\[
 \begin{array}{ll}
 s\ge2\delta:&|H_\delta(s)-H_\delta(t)|=|s-t|,\\
 |s|\le2\delta:&|s-t|\le t+2\delta\le3(t-2\delta)
                  \le3|H_\delta(s)-H_\delta(t)|,\\
 s\le-2\delta:&|H_\delta(s)-H_\delta(t)|
                  =t-s-3\delta\ge(t-s)/2.
 \end{array}
\]
Set $s\coloneqq w_j$, $t=x_n$ to obtain
\begin{equation}\label{ASWT20coffplanemass}
 \int_{\{|x_n|\ge4\delta\}}F_j^2
       \le9\|G_{j,\delta}\|_2^2\longrightarrow0.
\end{equation}
Since $\|F_j\|_2=1$,
\[
 \begin{split}
 \int_{B_1}|x_n|F_j^2
 &\le4\delta+\int_{\{|x_n|\ge4\delta\}}F_j^2,\\
 0\le\limsup_j\int_{B_1}x_n^2F_j^2
 &\le\limsup_j\int_{B_1}|x_n|F_j^2\le4\delta.
 \end{split}
\]
Let $\delta\searrow0$. Both weighted moments vanish, including
at the outer boundary away from $\Pi$.

To exclude concentration at that intersection, apply
Lemma~\ref{ASWT20ctangentidentity}. Its estimates give
\[
 \frac1{N_j^2}\int_{\{|f_j|>4\}}|f_j|^3\le C_ne_j,
 \qquad
 \int_{B_1}|w_j|F_j^2\le5+C_ne_j.
\]
On $\{|f_j|\le4\}$ one has
$|x_nf_j^3|/N_j^2\le4|x_n|F_j^2$. Thus
\[
 \frac1{N_j^2}\int_{B_1}x_nf_j^3\longrightarrow0.
\]
Also, using the boundedness of $X$ and weighted
Cauchy--Schwarz,
\[
 \left|\int_{B_1}w_jF_jX\cdot\nabla F_j\right|
   \le C_n e_j^{1/2}(5+C_ne_j)^{1/2}\longrightarrow0.
\]
Dividing \eqref{ASWT20ctangentformula} by $N_j^2$ now gives
\[
 \begin{split}
 1-(n+2)\int_{B_1}x_n^2F_j^2
 &=\frac{2(n+1)}{3N_j^2}\int_{B_1}x_nf_j^3
       -2\int_{B_1}w_jF_jX\cdot\nabla F_j\longrightarrow0,
 \end{split}
\]
whereas its left side tends to one. This contradiction proves
\eqref{ASWT20cglobalheight} with fixed dimension-only constants.
\end{proof}

The condition $f(0)=0$ is necessary: a
nonzero constant height, however small, has
$\mathcal D(f)=0$.

\subsubsection{Estimates in terms of the prescribed error for unbounded sequences}

\begin{proposition}[Sharp height and translation bounds]
\label{ASWT20cclosure}
Fix positive weights $\lambda_\pm$. Let $u_j$ be minimizers
on $B_1$ with
\[
 U_{2,j}\coloneqq\|u_j\|_{L^2(B_1)}\longrightarrow\infty,
 \qquad 0\in\Gamma_{u_j},\qquad 0<d_j\longrightarrow0.
\]
Let $(a_{+,j},a_{-,j})$ and $e_j$ be any admissible slopes and direction satisfying
\[
 \sum_{\sigma=\pm}\int_{B_1\cap\Omega_j^\sigma}
       u_j^\sigma|\nabla u_j-a_{\sigma,j}e_j|^2
          \le d_j^2.
\]
Rotate each supplied direction to $e_n$. The translations
$c_{\pm,j}$ are the independent value means on the
original ball: they minimize
\[
 \int_{B_1\cap\Omega_j^\pm}
             |u_j-a_{\pm,j}(x_n-c)|^2
                  \quad\hbox{over }c\in\R.
\]
The translation for an absent phase or for a zero fitted slope may be
set to zero. Write
\[
 A_j\coloneqq \max_{\sigma=\pm} a_{\sigma,j},\qquad
 T_j(t)\coloneqq a_{+,j}t^+-a_{-,j}t^-,\qquad
 f_j\coloneqq T_j^{-1}(u_j)-x_n .
\]
For all sufficiently large $j$, both slopes are positive,
the inverse is defined, and
\begin{equation}\label{ASWT20csharprate}
 A_j\|f_j\|_{L^2(B_1)}
       +\max_{\sigma=\pm}|a_{\sigma,j}c_{\sigma,j}|
             \le C_n\frac{d_j}{\sqrt{A_j}}.
\end{equation}
For every fixed $0<R<1$ one has
\begin{equation}\label{ASWT20cinteriorrate}
 \frac{A_j}{d_j}
 \left(\|f_j\|_{L^\infty(B_R)}
       +[f_j]_{C^{0,1/2}(B_R)}
       +\|\nabla f_j\|_{L^2(B_R)}\right)
             \le \frac{C_{n,R}}{\sqrt{A_j}} .
\end{equation}
Define the signed residual on each actual phase and its
zero-extended gradient field by
\[
 \begin{gathered}
 V_{\sigma,j}
   =\frac{u_j-a_{\sigma,j}(x_n-c_{\sigma,j})}{d_j}
            \quad\hbox{on }\Omega_j^\sigma,\\
 g_{\sigma,j}=\chi_{\Omega_j^\sigma}\nabla V_{\sigma,j},
 \qquad
 v_j=\sum_{\sigma=\pm}\chi_{\Omega_j^\sigma}V_{\sigma,j}.
 \end{gathered}
\]
Then
\begin{equation}\label{eq:divergent-residual-rate}
 \|v_j\|_{L^2(B_1)}
     +\sum_{\sigma=\pm}\|g_{\sigma,j}\|_{L^2(B_R)}
               \le\frac{C_{n,R}}{\sqrt{A_j}}.
\end{equation}
The constants are independent of the fixed weights; the
index after which they hold may depend on the weights and
the sequence.
\end{proposition}
\begin{proof}
The amplitude comparison \eqref{ASWT20atwosided} and the
whole-ball convergence \eqref{ASWT20afullconvergence} give
\[
 \begin{gathered}
 A_j\longrightarrow\infty,\qquad
 \frac{a_{\sigma,j}}{A_j}\longrightarrow1,\qquad
 \frac{S_j}{A_j^2}\longrightarrow1,\\
 \frac{u_j}{A_j}\longrightarrow x_n
                   \quad\hbox{in }L^2(B_1).
 \end{gathered}
\]
In particular the slopes and the common excess $S_j$ are
positive for large $j$. For $w_j=T_j^{-1}(u_j)$,
\[
 \begin{split}
 \|f_j\|_2
 &\le\|u_j/A_j-x_n\|_2
       +\|T_j^{-1}(u_j)-u_j/A_j\|_2\\
 &\le\|u_j/A_j-x_n\|_2
       +\max_{\sigma=\pm}|A_j/a_{\sigma,j}-1|
                         \|u_j/A_j\|_2
 \longrightarrow0.
 \end{split}
\]
The continuous representative vanishes at the original
free-boundary point, so $f_j(0)=0$.
Lemma~\ref{ASWT20bquasiminimum} gives the Dirichlet
quasiminimum property for $f_j$ with
\[
 Q_j=\frac{A_j^2}{S_j}
        =1+\frac{2\max_{\sigma=\pm}\lambda_\sigma^2}{S_j}
                \longrightarrow1.
\]
Since $T_j^{-1}$ is Lipschitz, $u_j\in H^1(B_1)$ gives
$f_j\in H^1(B_1)$ by composition. Thus all the hypotheses of
Proposition~\ref{ASWT20ccoercivity} hold eventually.
Even using only interior Sobolev regularity, apply the proposition
to $f_j(rx)/r$ for $1/2<r<1$. Its norm is at most
$2^{1+n/2}\|f_j\|_2$, its value at zero is zero and its
quasiminimum constant is unchanged. Scaling back gives
\[
 \int_{B_r}|f_j|^2
 \le C_* r\int_{B_r}|x_n+f_j|\,|\nabla f_j|^2.
\]
Letting $r\uparrow1$ recovers the same whole-ball inequality.

On $\Omega_j^\sigma$ the identities
\[
 u_j=a_{\sigma,j}w_j,\qquad
 u_j^\sigma=a_{\sigma,j}|w_j|,\qquad
 \nabla u_j-a_{\sigma,j}e_n
                     =a_{\sigma,j}\nabla f_j
\]
hold with the same signed reference gradient in both
phases. On $Z_j=\{u_j=0\}$ the weight $|w_j|$ vanishes.
The error for the prescribed gradients is therefore
exactly
\[
 \sum_{\sigma=\pm} a_{\sigma,j}^3
       \int_{B_1\cap\Omega_j^\sigma}
                        |w_j|\,|\nabla f_j|^2
       \le d_j^2.
\]
For large $j$, $\min_{\sigma=\pm} a_{\sigma,j}\ge A_j/2$.
Consequently
\begin{equation}\label{eq:divergent-weighted-height}
 \mathcal D(f_j)
       \le\frac{8d_j^2}{A_j^3},\qquad
 \|f_j\|_{L^2(B_1)}
       \le C_n\frac{d_j}{A_j^{3/2}}.
\end{equation}
The second estimate is \eqref{ASWT20cglobalheight}.
Applying Lemma~\ref{ASWT20bregularity} with this global
norm proves \eqref{ASWT20cinteriorrate}.

For each $\epsilon>0$, the phase mismatch is contained, up to
null sets, in $\{|x_n|\le\epsilon\}\cup
\{|u_j/A_j-x_n|\ge\epsilon\}$. Hence
\[
 \|\chi_{\Omega_j^\sigma}-\chi_{\{\sigma x_n>0\}}\|_{L^1(B_1)}
 \le C_n\epsilon+\epsilon^{-2}\|u_j/A_j-x_n\|_2^2.
\]
Letting first $j\to\infty$ and then $\epsilon\searrow0$ gives
\[
 \chi_{\Omega_j^\sigma}\longrightarrow
             \chi_{\{\sigma x_n>0\}}
          \quad\hbox{in }L^1(B_1),\qquad
 |\Omega_j^\sigma\cap B_1|\longrightarrow |B_1|/2.
\]
In particular each denominator below is eventually at
least $|B_1|/4$. Differentiating the original independent
quadratic mean problem gives the exact equation
\begin{equation}\label{eq:divergent-original-means}
 c_{\sigma,j}
       =-\frac{1}{|\Omega_j^\sigma\cap B_1|}
                     \int_{\Omega_j^\sigma\cap B_1}f_j .
\end{equation}
Cauchy--Schwarz yields
\[
 |a_{\sigma,j}c_{\sigma,j}|
   \le A_j|\Omega_j^\sigma\cap B_1|^{-1/2}
                      \|f_j\|_{L^2(B_1)}
   \le C_n\frac{d_j}{\sqrt{A_j}} .
\]
Together with \eqref{eq:divergent-weighted-height} this
proves \eqref{ASWT20csharprate}. In particular the estimate
controls the means over the whole original ball, including
its outer collars.

On the actual phases,
\[
 V_{\sigma,j}
       =\frac{a_{\sigma,j}}{d_j}(f_j+c_{\sigma,j}),
 \qquad
 \nabla V_{\sigma,j}
       =\frac{a_{\sigma,j}}{d_j}\nabla f_j.
\]
The minimizing constant cannot increase the squared norm
relative to $c=0$. Hence
\[
 \begin{split}
 \|v_j\|_{L^2(B_1)}^2
 &=\sum_{\sigma=\pm}\frac{a_{\sigma,j}^2}{d_j^2}
       \int_{\Omega_j^\sigma\cap B_1}
                         |f_j+c_{\sigma,j}|^2\\
 &\le\frac{A_j^2}{d_j^2}\|f_j\|_{L^2(B_1)}^2
       \le\frac{C_n}{A_j}.
 \end{split}
\]
Similarly,
\[
 \sum_{\sigma=\pm}\|g_{\sigma,j}\|_{L^2(B_R)}^2
       \le\frac{A_j^2}{d_j^2}
                     \|\nabla f_j\|_{L^2(B_R)}^2
       \le\frac{C_{n,R}}{A_j}.
\]
These two estimates prove \eqref{eq:divergent-residual-rate}.
They concern the phase-gradient fields and do not require
the function defined separately on the two phases $v_j$ to belong to $H^1(B_1)$.
\end{proof}

Since $A_j\to\infty$, the estimate also implies
\begin{equation}\label{ASWT20bcoercivity}
 A_j\|T_j^{-1}(u_j)-x_n\|_{L^2(B_1)}
                         \le C_nd_j
                    \quad\hbox{for all sufficiently large }j.
\end{equation}
The two-sided Lipschitz bounds for $T_j$ give, also across zero,
\[
 \min_{\sigma=\pm} a_{\sigma,j}\|f_j\|_{L^2(B_1)}
 \le\|u_j-T_j(x_n)\|_{L^2(B_1)}
 \le A_j\|f_j\|_{L^2(B_1)}.
\]
The value estimate therefore holds for the prescribed gradients on the
original ball.

\begin{corollary}[Zero limit at the original tolerance]
\label{convergenceofvjCor}
Under the hypotheses of Proposition~\ref{ASWT20cclosure},
the original residual, extended by zero on the zero set, satisfies
$v_j\to0$ in $L^2(B_1)$. For every $R<1$ and each sign,
$g_{\pm,j}\to0$ strongly in $L^2(B_R)$, and therefore
strongly in $L^q(B_R)$ for $1\le q<2$.
The limiting functions $w^+=w^-=0$ are harmonic throughout
the upper and lower half-balls. Their outward weak
conormal distributions satisfy
\begin{equation}\label{eq:limiting-conormal-balance}
 \langle N_++N_-,\eta|_\Pi\rangle=0
               \qquad(\eta\in C_c^\infty(B_1)).
\end{equation}
In dimension one the phase-gradient convergence holds in
$L^2(-1,1)$, and one also has
\[
 A_j\|f_j\|_{L^\infty(-1,1)}
       +\max_{\sigma=\pm}|a_{\sigma,j}c_{\sigma,j}|
                \le C\frac{d_j}{\sqrt{A_j}}.
\]
\end{corollary}
\begin{proof}
The quantitative bounds in
\eqref{eq:divergent-residual-rate} tend to zero.
H\"older's inequality gives each lower-exponent conclusion
on a fixed ball. Both weak conormals of the identically
zero limits are zero on all of $\Pi\cap B_1$, which proves
\eqref{eq:limiting-conormal-balance} for every displayed scalar test.
The full-interval assertions are precisely the conclusions
of Corollary~\ref{ASWT20boneD}, whose hypotheses are the
same original data.
\end{proof}

\subsubsection{Size of the zero set and a finer normalization}

On $Z_j$, the Sobolev level-set rule gives $\nabla w_j=0$
and hence $\nabla f_j=-e_n$ almost everywhere. Given
$K\Subset B_1$, choose $R<1$ with $K\subset B_R$.
The interior height bound and the phase-gradient estimate
therefore yield
\begin{equation}\label{ASWT20czerorate}
 |Z_j\cap K|\le \frac{C_Kd_j^2}{A_j^3},\qquad
 E_j(K)\coloneqq \sum_{\sigma=\pm}\int_{K\cap\Omega_j^\sigma}
                   |\nabla V_{\sigma,j}|^2
                      \le\frac{C_K}{A_j}.
\end{equation}
In the volume residual \eqref{eq:normalized-transmission-test}, take the external
normalization $P_j=A_j$. Since $0<S_j\le A_j^2$,
\[
 \frac{d_jE_j(K)}{A_j}\le\frac{C_Kd_j}{A_j^2},
 \qquad
 \frac{S_j|Z_j\cap K|}{d_jA_j}
                  \le\frac{C_Kd_j}{A_j^2}.
\]
Both terms in \eqref{ASWT20residualrequirements} thus
vanish. The same holds for $P_j=U_{2,j}$, because
\eqref{ASWT20atwosided} compares $U_{2,j}$ and $A_j$.
In particular the estimate includes the positive zero-phase
term from the exact domain variation.

Set now
\[
 \tau_j=\frac{d_j}{\sqrt{A_j}},\qquad
 F_j=\frac{A_j}{\tau_j}\bigl(T_j^{-1}(u_j)-x_n\bigr).
\]
The sharp whole-ball estimate gives
\[
 \|F_j\|_{L^2(B_1)}\le C_n,\qquad
 \max_{\sigma=\pm}\frac{|a_{\sigma,j}c_{\sigma,j}|}{\tau_j}
                      \le C_n,\qquad
 \frac{\tau_j}{A_j}\longrightarrow0.
\]
Consequently Proposition~\ref{ASWT20bheightcompactness}
gives, after extraction, a harmonic function $F$ on $B_1$ such that
$F_j\to F$ locally uniformly and strongly in $H^1(B_R)$ for
every $R<1$. On the whole ball the value bound gives
$F_j\rightharpoonup F$ in $L^2(B_1)$ by density, with
$\|F\|_{L^2(B_1)}\le C_n$. Since the phase indicators converge
strongly in $L^2(B_1)$, \eqref{eq:divergent-normalized-global-means}
gives
\[
 \frac{a_{\sigma,j}c_{\sigma,j}}{\tau_j}
 \longrightarrow -\frac{1}{|B_1^\sigma|}\int_{B_1^\sigma}F.
\]
The phase-gradient convergence in \eqref{ASWT20bstrongfields}
is interior. The weighted ratio is
\[
               \frac{d_j^2}{A_j\tau_j^2}=1.
\]
At this scale the normalized weighted gradient error need no longer tend
to zero.

For an explicit nonconstant limit, let $n\ge2$, take equal
fixed weights, and choose unit vectors $e_j$ with
$|e_j-e_n|=b_j^{-2}$, where $b_j\to\infty$, such that
$b_j^2(e_j-e_n)\to e_1$. The functions
$u_j(x)=b_je_j\cdot x$ are minimizing contacting planes
for large $j$, by Lemma~\ref{structureofTP}. Use the
admissible slopes $a_{+,j}=a_{-,j}=b_j$
and direction $e_n$. With $\widetilde m_n=\int_{B_1}|x_n|>0$,
rotational invariance gives exactly
\[
 d_j^2=M_j^2
      =\widetilde m_nb_j^3|e_j-e_n|^2=\frac{\widetilde m_n}{b_j},
 \qquad f_j=(e_j-e_n)\cdot x.
\]
Thus $A_j\|f_j\|_2$ has order $b_j^{-1}$, the same as
$d_j/\sqrt{A_j}$, while each nonzero interior
phase-gradient norm at divisor $d_j$ has order
$b_j^{-1/2}$. At divisor $\tau_j=\sqrt{\widetilde m_n}/b_j$ the
height limit is instead
\[
       F_j=\frac{b_j^2}{\sqrt{\widetilde m_n}}(e_j-e_n)\cdot x
                 \longrightarrow\frac{x_1}{\sqrt{\widetilde m_n}}.
\]
This computation uses the prescribed direction; minimizing the error
over all directions would select $e_j$ and give zero error.

Translations and rotations transport the ball, center and
reference affine function together. If $D_r^2$ is the raw
weighted error on $B_r(z)$, the change
$u_r(y)=u(z+ry)/r$ gives the normalized tolerance
$d_r=r^{-(n+1)/2}D_r$. The physical height is $r$ times
the height of $u_r$, so
\[
 \|T^{-1}(u)-e\cdot(x-z)\|_{L^2(B_r(z))}
       \le C_nr^{1/2}\frac{D_r}{A^{3/2}}
\]
whenever the scaled hypotheses of the sharp estimate hold.
Indeed the $L^2$ change of variables contributes
$r^{n/2+1}$, and
$r^{n/2+1}r^{-(n+1)/2}=r^{1/2}$.
Joint multiplication of $u,a_\sigma,\lambda_\sigma$
by $k>0$ leaves the height and the quasiminimum constant
unchanged and multiplies $D_r$ by $k^{3/2}$, so the
physical estimate is invariant under that change.

The argument allows either ordering of positive weights and requires
no connected phase fibers. Both whole-ball phase volumes are positive
before division in the means. Since $A_j\to\infty$, bounded-amplitude
critical and isolated one-phase pairs are eventually excluded. For
varying weights, one needs
$2\max_{\sigma=\pm}\lambda_{\sigma,j}^2/S_j\to0$ and must establish the amplitude bounds and qualitative convergence for that family.

Finally, at the original divisor $d_j$, replacing the original
translations by zero subtracts the constant
$a_{\sigma,j}c_{\sigma,j}/d_j=O(A_j^{-1/2})$ from
$V_{\sigma,j}$ on its phase. This preserves the whole-ball
zero value limit and every phase-gradient conclusion above.
At the smaller divisor $\tau_j$ the subtracted constants
need not vanish.

%% file: sections/05_limiting_alternatives.tex
\subsection{The three possible limits for prescribed gradients}

We can now identify the limits of the normalized errors for any choice
of admissible gradients. There are
three cases, according to the size of $\|u_j\|_{L^2(B_1)}$ and the
presence of a two-phase point in a fixed interior ball. In each case
we keep the means computed on the original fitting ball.

\begin{theorem}\label{thm:original-limiting-alternatives}
Fix positive weights. Let $u_j$ be minimizers on $B_1$ with
$0\in\Gamma_{u_j}$, and let $p_{\pm,j}=a_{\pm,j}e_j$ be
arbitrary admissible gradients such that
\[
 M(u_j,p_{\pm,j},1,0)\le d_j,\qquad 0<d_j\longrightarrow0.
\]
Rotate each $e_j$ to $e_n$, and use the original independent means
$c_{\pm,j}$ in \eqref{eq:original-ball-means} whenever the
corresponding positive slope and phase are present; set $c_{\pm,j}\coloneqq 0$
when $a_{\pm,j}=0$. On an absent phase set its residual to zero.
After extraction one of the following
alternatives holds.
\begin{enumerate}
\item The norms are bounded and every compact subset of $B_1$ is
eventually free of two-phase contact. Each phase present in the limit occupies a cap
\[
 D_\pm\coloneqq B_1\cap\{\pm(x_n-h_\pm)>0\}.
\]
For the residuals formed with the original phase means, the values and the
phasewise gradients converge in the sense of Proposition~\ref{ASWT22caps}. They converge to
$w^\pm$, harmonic in $D_\pm$ and locally $H^1$ up to its
plane. Moreover $a_{\pm,j}-\beta_\pm=O(d_j)$, and, after
extracting $\mu_\pm=\lim(a_{\pm,j}-\beta_\pm)/d_j$,
\[
 Y^\pm\coloneqq w^\pm+\mu_\pm(x_n-h_\pm)
\]
has zero weak vertical derivative on that plane and extends evenly
and harmonically across it locally. If a phase is absent in the limit, it eventually disappears
on each compact subset and contributes no boundary equation.

\item The norms are bounded and there are two-phase points in one
fixed $B_\theta$, $\theta<1$. Both limiting caps are the half-balls
$B_1^\pm$. The original residuals and the residuals with zero translation
have the convergence in \eqref{eq:original-broken-convergence}.
Their limits for zero translation $W^\pm$ have the common flux
\eqref{ASWT22common} and satisfy
\[
 G\coloneqq \frac{\operatorname{Tr}W^-}{a_{-,0}}
       -\frac{\operatorname{Tr}W^+}{a_{+,0}}\ge0
       \quad\hbox{on }B'_1.
\]
Put $S_j\coloneqq a_{\pm,j}^2-\beta_\pm^2$ and extract
$S_j/d_j\to\kappa\in[0,\infty]$. If $\kappa<\infty$, the
limiting slopes are critical and the corrected functions
\[
 Y^\pm\coloneqq W^\pm+\frac{\kappa}{2\beta_\pm}x_n
\]
have a common nonnegative locally bounded pressure satisfying
\[
 \beta_+\partial_nY^+=\beta_-\partial_nY^-=P,\qquad PG=0.
\]
Their reflected weighted sum is harmonic and their weighted difference
solves the scalar problem \eqref{TwoPhaseObstinThm}. These statements
include $\kappa=0$. If $\kappa=\infty$, then $G=0$ and $W$
solves the linear transmission problem with the original limiting
slopes. For both finite and infinite $\kappa$, equality of the ordered traces almost
everywhere on an open thin patch gives that linear problem there.
The precise reflection and continuity assertions are those of
Theorem~\ref{thm:bounded-common-plane-system}.

\item The norms tend to infinity. Put $A_j\coloneqq \max\{a_{+,j},a_{-,j}\}$.
Both slopes are eventually positive, $A_j\to\infty$, and
the original residual, extended by zero on the zero set, tends to zero in $L^2(B_1)$,
while its separately extended phase gradients tend to zero in
$L^2(B_R)$ for every $R<1$. These conclusions have rate
$O(A_j^{-1/2})$. They hold both with the original means and with
zero translations. In particular in this case the slopes diverge and we keep them in the normalization.
\end{enumerate}
In both bounded alternatives, value convergence is strong in every
finite local $L^p$; phase-gradient convergence is strong in local
$L^q$, $1\le q<2$, and weak in local $L^2$. Gradients are taken on
the actual phases before extension by zero.

In the bounded cases, if $B_{3/4}$ is eventually contact free,
the separate critical Neumann conditions still hold there on
each surviving plane, even when contact persists farther out.
In a common-plane limit this forces $S_j=O(d_j)$.
In the divergent case $B_{3/4}$ eventually contains contact.
\end{theorem}
\begin{proof}
Extract so that the norms are bounded or tend to infinity.
For bounded norms, either a fixed compact ball contains contact
infinitely often, or every compact ball is eventually contact free.
The first case gives alternative 2 by Proposition~\ref{ASWT22contact},
Proposition~\ref{prop:original-broken-compactness} and
Theorem~\ref{thm:bounded-common-plane-system}. The second gives
alternative 1 by Proposition~\ref{ASWT22caps} and
Lemma~\ref{lem:original-cap-limit}. The latter identifies the
limiting caps and shows that a phase absent in the limit eventually
disappears on each compact subset. A diagonal argument over a
countable exhaustion gives one subsequence for both phases.

For bounded norms and eventual absence of contact in $B_{3/4}$,
Corollary~\ref{ASWcontactfreepatch} on contact-free patches gives the local zero Neumann
condition on each plane. When the common-plane estimates hold,
choose $\eta\in C_c^\infty(B_{3/4})$ with nonzero thin integral.
Testing the stress identity on the positive phase alone gives
\[
 \begin{gathered}
 S_j\int_{\Omega_j^+}\partial_n\eta=O_\eta(d_j),\\
 \int_{\Omega_j^+}\partial_n\eta\longrightarrow-\int_{B'_1}\eta\ne0
 \quad\Longrightarrow\quad S_j=O(d_j).
 \end{gathered}
\]
Thus the local assertion agrees with the common-plane alternative.

In the divergent case Proposition~\ref{ASWT20cclosure} gives
\eqref{ASWT20csharprate} and \eqref{ASWT20cinteriorrate},
including the whole-ball mean equations. Writing $U_{\pm,j}$ for the residual with zero translation, we have
\[
 V_{\pm,j}-U_{\pm,j}
 =\frac{a_{\pm,j}c_{\pm,j}}{d_j}=O(A_j^{-1/2}),
 \qquad \nabla V_{\pm,j}=\nabla U_{\pm,j}
       \quad\text{on }\Omega_j^\pm.
\]
These bounds prove the third alternative.
If $B_{3/4}$ were contact free along a divergent subsequence,
isolate the positive phase as in \eqref{eq:caps-isolated-stress},
using the same fixed $\eta$ as above. Expanding at $a_{+,j}e_n$
and dividing by $A_j^2$, \eqref{eq:divergent-residual-rate} gives
\[
 0=\frac{S_j}{A_j^2}\int_{\Omega_j^+}\partial_n\eta
   +O_\eta\left(\frac{d_j}{A_j^{3/2}}+\frac{d_j^2}{A_j^3}\right).
\]
Since $S_j/A_j^2\to1$ and the phase indicators converge to
those of the half-balls, this contradicts $\int_{B'_1}\eta\ne0$.
In dimension one the stronger whole-interval conclusions of
Corollary~\ref{ASWT20boneD} remain available. No regularity of
the linearized scalar problem is used in this classification.
\end{proof}

\begin{remark}\label{rem:original-and-explicit-height-criteria}
Proposition~\ref{ASWT20heightcriterion} allows a general divisor.
It requires bounds on the height and translations on the larger ball
and does not require the free boundary point in the preceding theorem.
Proposition~\ref{ASWT20bheightcompactness} likewise requires a bound
on the continuous height for the chosen divisor. When the fitting ball,
slopes or translations change, these bounds must be checked for the new
fit. For the bounded common-plane case, see
Remark~\ref{rem:common-plane-explicit-inputs}.
\end{remark}

\subsubsection{The general vector representation at diverging norms}

\begin{proposition}\label{prop:divergent-cancellation-exclusion}
Let $u_j$ minimize on $B_1$, with $0\in\Gamma_{u_j}$,
$U_{2,j}\coloneqq\|u_j\|_{L^2(B_1)}\to\infty$ and $d_j\to0$. Suppose
\[
 P_j=(\nu_{+,j}\cdot x-b_{+,j})^+
       -(\nu_{-,j}\cdot x-b_{-,j})^-\in\TP,
 \qquad M(u_j,\nu_{\pm,j},1,0)\le d_j.
\]
Then the vectors in this representation are admissible for all
sufficiently large $j$. In particular the opposite-vector
representation of a critical one-phase profile is eventually
impossible. The original signed-gradient error is unchanged when
we write the same vectors in terms of admissible slopes and a common
direction.
\end{proposition}
\begin{proof}
Lemma~\ref{ASWrepresentationreduction}'s affine-plane argument uses
no norm bound: a zero vector gives an admissible one-phase profile,
and the only possible exception to admissibility has opposite vectors
whose magnitudes differ by a critical slope. Suppose such opposite
vectors occur along a subsequence.

For a phase with zero on its boundary, Lemma~\ref{ASWT20aphasemass}
gives $\int_{B_{1/2}}u_j^\sigma\ge c_n\lambda_\sigma$.
The interior Lipschitz bound and the weighted triangle inequality
give
\[
 |\nu_{\sigma,j}|
 \le C(n,\lambda_+/\lambda_-)U_{2,j}
       +C_n d_j/\sqrt{\lambda_\sigma}.
\]
The other magnitude differs by at most
$\sqrt2\max\{\lambda_+,\lambda_-\}$. Since the same mass bound gives
$U_{2,j}\ge c'_n\lambda_\sigma$, it follows that
\begin{equation}\label{eq:cancelling-amplitude-bound}
 \max_{\sigma=\pm}|\nu_{\sigma,j}|\le C U_{2,j}
 \quad\hbox{for all sufficiently large }j.
\end{equation}
This is the argument of Proposition~\ref{ASWT20aupperamplitude}
with the magnitude-difference identity in place of the inequality relating the admissible slopes; no optimality of the vectors is needed.

Put $z_j\coloneqq u_j/U_{2,j}$. Then $\|z_j\|_2=1$, and the weighted
error and \eqref{eq:cancelling-amplitude-bound} imply
\[
 \int_{B_1}|z_j||\nabla z_j|^2
 \le 2d_j^2/U_{2,j}^3
       +2\sum_{\sigma=\pm}\frac{|\nu_{\sigma,j}|^2}{U_{2,j}^2}
                    \int_{B_1}z_j^\sigma\le C.
\]
For $q_{j,k}=\min\{|z_j|^{3/2},k\}$, the chain rule bounds
$\int|\nabla q_{j,k}|^2$, and $\|z_j\|_2=1$ bounds its mean.
Whole-ball Poincar\'e and monotone convergence in $k$ give
$\int_{B_1}|z_j|^3\le C$, hence
\begin{equation}\label{eq:cancelling-outer-tail}
 \int_{B_1\setminus B_R}z_j^2
 \le C|B_1\setminus B_R|^{1/3}.
\end{equation}
The interior Lipschitz bounds, $z_j(0)=0$ and diagonal extraction
give a locally uniform limit $z$. By the tail estimate and Fatou,
\[
 \limsup_j\|z_j-z\|_{L^2(B_1)}^2
 \le C|B_1\setminus B_R|^{1/3}\longrightarrow0\qquad(R\uparrow1).
\]
Thus $\|z\|_2=1$.

This limit is harmonic. Indeed, on any ball $D\Subset B_1$,
let $h_j$ be the harmonic replacement of $z_j$. Minimality with
the rescaled physical weights $\lambda_\sigma/U_{2,j}$ and
Dirichlet orthogonality give
\[
 \int_D|\nabla(z_j-h_j)|^2
 \le\frac{2\max\{\lambda_+^2,\lambda_-^2\}}{U_{2,j}^2}|D|
 \longrightarrow0.
\]
Weak convergence of the local gradients then proves
$\int_D\nabla z\cdot\nabla\eta=0$ for every compactly
supported smooth test. Since $z(0)=0$ and $\|z\|_2=1$,
the strong maximum principle shows that both signs occur.

Extract limits of $\nu_{\sigma,j}/U_{2,j}$. On a ball compactly
inside either sign of $z$, harmonic convergence and the weighted
error, divided by $U_{2,j}^3$, show that $\nabla z$ is the
corresponding constant vector. A zero vector would give a nonzero constant component open and
closed in $B_1$, contradicting $z(0)=0$. Thus continuity and the
open-and-closed argument make each component its entire affine cap.
Opposite vectors give nonempty positive and negative caps pointing
in the same direction; they intersect, a contradiction.
\end{proof}

For bounded general vector data, Proposition~\ref{ASWboundedcancelling}
already gives the separate critical limit for the only surviving phase, whose boundary contains the origin, when cancellation occurs. Together with the preceding
proposition, this accounts for the general vector convention while
keeping its signed-gradient excess fixed.

%% file: sections/06_linearized_problem.tex
\section{The linearized variational problem}\label{sec:linearized}\label{SecThinObst}

We study the variational problem obtained at the critical slopes.
The limiting functions $w^+$ and $w^-$ are harmonic on opposite
sides of the disk $B'_R$. The ordering of the two phase boundaries
gives the trace inequality $w^+/\lambda_+\le w^-/\lambda_-$ on
the disk. Reflecting $w^-$ into the upper half-ball as in
\eqref{eq:half-ball-reflection}, we show that the difference
$\lambda_-w^+-\lambda_+\mathcal R w^-$ solves the thin obstacle
problem with a nonpositive trace. The sum
$\lambda_+w^++\lambda_-\mathcal R w^-$ has zero normal derivative
on the disk and extends harmonically by even reflection. Estimates
for these two functions give the estimates for the pair.

\input{sections/06_linearized_variation}
\input{sections/06_linearized_endpoint}

%% file: sections/06_linearized_variation.tex
\subsection{The scalar variational problem}

Write $t\coloneqq x_n$, $B_R^\pm=B_R\cap\{\pm t>0\}$ and
$B'_R=B_R\cap\Pi$. Centers on $\Pi$ are allowed throughout;
when the center is omitted it is zero. The superscripts on
the fields in this section indicate their domains and do not
denote positive and negative parts.

\begin{definition}[Scalar solution]\label{ASWT23scalar}
Let $X_R^\pm$ be the space of $H^1(B_R^\pm)$ functions
with zero trace on the open spherical part of the boundary,
and write $T$ for the trace on $B'_R$. A scalar solution is
$u\in H^1(B_R^+)$ such that $Tu\le0$ almost everywhere and
\begin{equation}\label{ASWT23vi}
 \int_{B_R^+}\nabla u\cdot\nabla f\ge0
 \qquad\text{for every }f\in X_R^+
                 \text{ with }T(u+f)\le0.
\end{equation}
Equivalently, $u$ minimizes the Dirichlet integral among
functions with its own spherical trace and nonpositive thin
trace.
\end{definition}

For a competitor $u+f$, convexity makes $u+sf$ admissible,
$0\le s\le1$, and minimality gives
\[
 0\le\frac{\int|\nabla(u+sf)|^2-\int|\nabla u|^2}{2s}
   =\int\nabla u\cdot\nabla f+\frac{s}{2}\int|\nabla f|^2
   \xrightarrow{s\searrow0}\int\nabla u\cdot\nabla f.
\]
Conversely,
\[
 \int|\nabla(u+f)|^2-\int|\nabla u|^2
       =2\int\nabla u\cdot\nabla f+\int|\nabla f|^2\ge0.
\]
Both signs of every interior test are admissible, so $u$ is
harmonic in the open half-ball.

For boundary tests take $f\in X_R^\pm$ on the corresponding half-ball, $0<h<R/4$, and let
$\chi_h$ be radial, equal to one for $r\le R-2h$, zero for
$r\ge R-h$, with $0\le\chi_h\le1$ and
$|\nabla\chi_h|\le2/h$. For almost every ray the spherical
endpoint value of $f$ is zero. Thus
\[
 |f(r\omega)|^2\le (R-r)
             \int_r^R|\partial_s f(s\omega)|^2\,ds .
\]
Integrating on the collar and comparing the radial weights
there gives
\[
 \int_{R-2h<|x|<R}|f|^2
       \le C_nh^2\int_{R-2h<|x|<R}|\nabla f|^2 .
\]
Hence
\[
 \|(1-\chi_h)f\|_{H^1}^2
 \le C_n\int_{R-2h<|x|<R}(|f|^2+|\nabla f|^2)\longrightarrow0.
\]
The increment $\chi_hf$ is feasible since
$u+\chi_hf=(1-\chi_h)u+\chi_h(u+f)$; tests may therefore
be restricted away from the sphere. For compactly supported half-space functions,
integration of $\partial_t(v^2)$ gives
\begin{equation}\label{eq:linearized-trace-bound}
 \|Tv\|_{L^2(\Pi)}^2
       \le2\|v\|_{L^2}\|\partial_t v\|_{L^2}.
\end{equation}
Applying a cutoff yields the corresponding local trace
bound. If in addition $Tf=0$, a cutoff removing
$|t|<h$ converges in $H^1$: on a vertical line,
$|f(x',t)|^2\le |t|\int_0^{|t|}
|\partial_t f(x',\pm s)|^2\,ds$, so the derivative of
the cutoff costs at most the gradient integral on
$|t|<2h$, which tends to zero. After both cutoffs the
function can be mollified in the interior. This proves,
in particular, the density of interior tests for a function
with zero full trace. The same arguments on intervals
give these assertions in dimension one.

For a harmonic $v\in H^1(B_R^\pm)$ define its weak
vertical derivative on the trace space of $X_R^\pm$ by
\begin{equation}\label{eq:linearized-vertical-derivative}
 \langle d_\pm v,Tf\rangle
       =\mp\int_{B_R^\pm}\nabla v\cdot\nabla f,
       \qquad f\in X_R^\pm .
\end{equation}
The value is independent of the lift: the difference of two
lifts has zero full trace and the preceding approximation
reduces the assertion to interior harmonicity. For a smooth
field this is $\partial_n v$ on both sides, since the
outward normal on the thin boundary of $B_R^\pm$ is
$\mp e_n$.

On the upper side \eqref{ASWT23vi} is
$\langle d_+u,Tf\rangle\le0$ for every feasible increment.
Taking the negative of a lift with nonnegative trace shows that
$d_+u$ is a nonnegative functional on nonnegative traces.
If $\eta$ is a bounded Lipschitz cutoff supported away
from the spherical boundary, both increments
$\pm s\eta u$ are feasible for sufficiently small $s>0$.
It follows that
\begin{equation}\label{eq:scalar-complementarity-test}
 \langle d_+u,T(\eta u)\rangle=0 .
\end{equation}
On an open thin patch where $Tu$ is bounded above locally
by a strictly negative constant, both signs of a sufficiently
small smooth trace increment are feasible; hence $d_+u=0$
there. At a general contact set the formulation is the
variational inequality itself, with no density of this
functional presupposed.

A useful converse applies when the harmonic field is
continuous up to the disk, its weak Green identity holds
through the boundary of its contact set, and $d_+u$ has a
locally bounded density. If $Tu\le0$, $d_+u\ge0$, and the
density vanishes on $\{Tu<0\}$, then the trace of a feasible
increment is nonpositive on $\{Tu=0\}$. The Green identity
therefore gives \eqref{ASWT23vi} first for increments away
from the sphere, and then for all increments by the radial
cutoffs above.

\subsection{Homogeneous profiles and approximation on a fixed ball}

The homogeneous solution of degree $3/2$ is the classical
profile at regular points of the thin obstacle problem
\cite{ACS}. We choose its sign to make the trace nonpositive.
Its derivative in the direction in which the membranes separate
gives the function of degree $1/2$ below.
\begin{definition}[Homogeneous profiles]\label{2dsolutiondef}
Suppose $n\ge2$. For $z=s+it=\rho e^{i\theta}$,
$0\le\theta\le\pi$, set
\[
 P(s,t)=p_{3/2}(s,t)\coloneqq -\operatorname{Re}z^{3/2},
 \qquad Q(s,t)=p_{1/2}(s,t)\coloneqq \operatorname{Re}z^{1/2},
\]
with both values zero at the origin. If
$\xi=A\nu\in\Pi$, $A>0$ and $|\nu|=1$, define
$p_k^\xi(x)\coloneqq A p_k(\nu\cdot x',t)$ for $k=1/2,3/2$.
Put $p_k^0\coloneqq 0$ without assigning a direction to zero.
The lower-side profile is obtained by reflection, that is,
by evaluation at $(x',-t)$.
\end{definition}

Figure~\ref{fig:scalar-profile} shows the signs of $P$. The indicated branch gives
\begin{equation}\label{eq:scalar-profile-traces}
 P(s,0)=-(s^+)^{3/2},\qquad
 \partial_tP(s,0)=\tfrac32\sqrt{s^-},\qquad
 \partial_sP=-\tfrac32Q .
\end{equation}
The powers are harmonic in the open upper half-plane.
For a compactly supported smooth test $f$, omit the semicylinder
$\{s^2+t^2<\epsilon^2,\ t>0\}$. On its curved boundary
$\Sigma_\epsilon$ within the test support,
\[
 \HH^{n-1}(\Sigma_\epsilon)\le C_f\epsilon,
 \quad \sup_{\Sigma_\epsilon}|\nabla P|\le C\sqrt\epsilon,
 \quad\left|\int_{\Sigma_\epsilon}f\partial_\nu P\right|
       \le C_f\epsilon^{3/2}\longrightarrow0.
\]
Thus integration by parts gives \eqref{eq:scalar-profile-traces}
without an edge term. Even extension and mollification
approximate compactly supported $H^1$ tests; the gradient
pairing and the locally bounded thin flux pass to the limit
by \eqref{eq:linearized-trace-bound}. The preceding converse
now proves \eqref{ASWT23vi} for every $p_{3/2}^\xi$,
including zero amplitude, and for each tangential translate
of such a profile. The function $Q$ is a mixed boundary
mode; its trace is not nonpositive. The scalar problem and
the pair decomposition below also apply when $n=1$, but
profile assertions involving $\nu$ require $n\ge2$.

\input{figures/04_scalar_profile}

\begin{definition}[Averaged profile norms]\label{Ltildespace}
For $0<|\Omega|<\infty$ and $1\le p<\infty$, use
\[
 \|f\|_{\widetilde L^p(\Omega)}
      \coloneqq \left(\frac1{|\Omega|}\int_\Omega|f|^p\right)^{1/p},
 \qquad [f]_r\coloneqq \|f\|_{\widetilde L^2(B_r^+)} .
\]
For a vector or reflected pair, $|f|$ is its Euclidean
norm. With $|\nu|=1$ and $\nu\in\Pi$, write
\[
 \nabla''_\nu\coloneqq (I-e_n\otimes e_n-\nu\otimes\nu)\nabla,
 \qquad \nabla''\coloneqq \nabla''_{e_1}.
\]
For the profile $p_{3/2}^{A\nu}$, $A>0$, the boundary between
zero and negative traces in $\Pi$ is the $(n-2)$-plane
$\Pi\cap\nu^\perp$. We call this plane the \emph{edge of the
profile}. The transverse gradient $\nabla''_\nu$ consists of
derivatives parallel to this edge. It is zero in dimension two.
\end{definition}

For $u\in L^2(B_1^+)$, continuity of
$\xi\mapsto p_{3/2}^\xi$ (also at zero) and coercivity,
\[
 [u-p_{3/2}^\xi]_1\ge |\xi|[P]_1-[u]_1
                         \xrightarrow{|\xi|\to\infty}\infty,
\]
give a best amplitude-direction fit. For a nonzero best
fit $\xi=A\nu$, call this fixed ball adapted to the fit if
\begin{equation}\label{eq:fixed-ball-stationarity}
 \left.\frac{d}{dh}
       [u-p_{3/2}^\xi(\,\cdot+h\nu)]_1^2
                                      \right|_{h=0}=0.
\end{equation}
Replacing $h\nu$ by $h\xi$ gives the same zero condition
because $A>0$. At positive fitting error the derivative
of the unsquared norm has the same zeros. At an exact fit,
however, that norm is
\[
 |h|\frac{3A}{2}[Q(\nu\cdot x',t)]_1+o(|h|),
\]
and is not differentiable at zero. Thus the squared-error
condition applies also to exact fits. Stationarity with respect to translation is an additional hypothesis on
this particular ball. It need not give a global minimum over translates,
and it must be checked anew if the center changes.

For the projection onto homogeneous profiles we follow the
orthogonality argument of Andersson for the vectorial Signorini
problem \cite[Lemma~13 of the preprint]{Signorini}. We also
keep track of translations, for which we impose a separate
stationarity condition.
Suppose the best fit is nonzero and the fixed ball is adapted
in the sense of \eqref{eq:fixed-ball-stationarity}. Rotate $\nu$ to $e_1$ and
put $E\coloneqq u/A-P(x_1,t)$ in these coordinates. With
$y=(x_2,\ldots,x_{n-1})$, $E$ is orthogonal in $L^2(B_1^+)$ to
\begin{equation}\label{ASWT23modes}
 Q,\qquad P,\qquad y_iQ\quad(1\le i\le n-2).
\end{equation}
Indeed, dividing the squared translation error by $A^2$ gives
\[
 0=\left.\frac{d}{dh}[u/A-P(x_1+h,t)]_1^2\right|_{h=0}
   =\frac{3}{|B_1^+|}\int_{B_1^+} E Q .
\]
This includes $E=0$. Amplitude and angular optimality alone
give the other moments, since the corresponding derivatives
of the unit profile are $P$ and $-3y_iQ/2$. All these
derivatives hold in $L^2$ by the integral difference quotient
and bounded continuity of $\nabla P$ on compact half-disks.
For $n=2$ the two tangential directions form a discrete
set, and there are no rotational equations.

\subsection{The ordered pair and its harmonic component}

The order of the traces below expresses the fact that the positive and
negative phases of the original minimizer cannot overlap. After reflection,
the two weighted combinations separate the contact condition from the
common displacement of the phase boundaries.

Fix any positive weights $\lambda_\pm$, without a required
ordering. Prescribe spherical data admitting at least one feasible
pair in $H^1(B_R^+)\times H^1(B_R^-)$ satisfying the
thin-trace order displayed below. Consider
\begin{equation}\label{twophasethin}
 \min\left\{
 \int_{B_R^+}|\nabla w^+|^2+
 \int_{B_R^-}|\nabla w^-|^2:
       \lambda_-Tw^+\le\lambda_+Tw^-\ \text{on }B'_R
                  \right\},
\end{equation}
with these spherical data fixed.

The feasible set is convex and closed in $H^1$ by trace
continuity. If $m$ is the energy infimum and $w_j,w_k$
belong to a minimizing sequence, their midpoint is feasible
and the parallelogram identity gives
\[
 \frac14\sum_{\sigma=\pm}
       \|\nabla(w_j^\sigma-w_k^\sigma)\|_2^2
 \le \frac{E(w_j)+E(w_k)}2-m\longrightarrow0 .
\]
Vertical integration from
$t=\sigma\sqrt{R^2-|x'|^2}$ and Cauchy--Schwarz give
\[
 f|_{\partial B_R\cap\{\sigma t>0\}}=0
 \quad\Longrightarrow\quad \|f\|_2\le R\|\partial_n f\|_2.
\]
Thus the minimizing sequence is Cauchy in $H^1$; its limit
has the prescribed trace, satisfies the order, and has energy $m$.
For two minimizers the same identities give $\nabla(w_1-w_2)=0$
and then $w_1=w_2$. No sign assumption is used, and the
argument applies also to half-intervals.

Reflect $w^-$ to the upper half-ball by \eqref{eq:half-ball-reflection} and put
\[
 D_\lambda\coloneqq \lambda_+^2+\lambda_-^2,\qquad
 H\coloneqq \lambda_-w^+-\lambda_+\mathcal Rw^-,
 \qquad N\coloneqq \lambda_+w^++\lambda_-\mathcal Rw^- .
\]
The weak Euler conditions for \eqref{twophasethin} are
interior harmonicity, $TH\le0$, and
\begin{equation}\label{EulerLagfor90}
 \begin{gathered}
 \lambda_+d_+w^+=\lambda_-d_-w^-,
 \qquad d_+w^+\ge0,\quad d_-w^-\ge0,\\
 \langle\lambda_-d_+w^++\lambda_+d_-w^-,Tf\rangle\le0
 \quad\bigl(f\in X_R^+,\ T(H+f)\le0\bigr).
 \end{gathered}
\end{equation}
All derivative equalities and inequalities here are on the
thin trace space. To derive them, differentiate the energy
along a feasible segment with increment $(g^+,g^-)$.
The linear term divided by two is
\[
 -\langle d_+w^+,Tg^+\rangle
       +\langle d_-w^-,Tg^-\rangle .
\]
Both signs of an interior increment first give harmonicity.
For $\phi\in X_R^+$, both signs of
$(\lambda_+\phi,\lambda_-\mathcal R^{-1}\phi)$ preserve
the trace difference and give the common flux equality.
An upper trace decrease and a lower trace increase are
always feasible, and give the individual signs.
Finally the increment
\[
 (g^+,g^-)=D_\lambda^{-1}
                  (\lambda_-f,-\lambda_+\mathcal R^{-1}f)
\]
changes $H$ to $H+f$ and proves the last inequality.

The inverse map and exact energy identity are
\begin{equation}\label{ASWT23inverse}
 \binom{w^+}{\mathcal Rw^-}
   =\frac1{D_\lambda}
       \binom{\lambda_-H+\lambda_+N}
             {-\lambda_+H+\lambda_-N},
\end{equation}
\begin{equation}\label{eq:linearized-energy-splitting}
 \int_{B_R^+}|\nabla w^+|^2+
 \int_{B_R^-}|\nabla w^-|^2
   =\frac1{D_\lambda}\int_{B_R^+}
                       (|\nabla H|^2+|\nabla N|^2).
\end{equation}
The rows of the forward map are orthogonal with squared
length $D_\lambda$, so the same identity holds for values
and reflected gradients. Reflection reverses only the normal
component. The spherical data transform independently and
the sole constraint is $TH\le0$; hence
\begin{equation}\label{Thinagain}
 \begin{gathered}
 H\text{ satisfies }\eqref{ASWT23vi},\qquad
 \Delta N=0,\quad d_+N=0,\\
 d_+H=\lambda_-d_+w^++\lambda_+d_-w^-,
 \qquad d_+N=\lambda_+d_+w^+-\lambda_-d_-w^-,\\
 d_+w^+=\frac{\lambda_-}{D_\lambda}d_+H,\qquad
 d_-w^-=\frac{\lambda_+}{D_\lambda}d_+H .
 \end{gathered}
\end{equation}
For a full-ball test $\phi$, test the weak Neumann equation
with $\phi(x',t)+\phi(x',-t)$. The even extension of $N$
is therefore distributionally harmonic, and smooth by
mollification and interior mean-value estimates.

Conversely, a scalar solution $H$ and a harmonic $N$ with
zero weak normal derivative give a minimizing pair through
\eqref{ASWT23inverse}. Every feasible pair increment
transforms into an arbitrary increment of $N$ and an
increment $f$ with $T(H+f)\le0$. The linear energy term
for $N$ is zero, that for $H$ is nonnegative, and the
quadratic terms are nonnegative. This also proves the
sufficiency of \eqref{EulerLagfor90}. Both original
vertical derivatives vanish on strict separation, in the
sense specified after \eqref{eq:scalar-complementarity-test}.
If one field is identically zero, common flux forces zero
Neumann datum for the other; the remaining trace inequality
still applies. The inverse transformation and the trace inequality here require both
weights to be positive. For example, $H=t$, $N=0$
has contact on the entire disk and original vertical
derivatives $\lambda_-/D_\lambda$ and
$\lambda_+/D_\lambda$.

In the case $\kappa<\infty$ of Theorem~\ref{thm:bounded-common-plane-system}, set
$w^\sigma\coloneqq Y^\sigma$. On every smaller centered half-ball
the local variational characterization
\eqref{eq:finite-load-variational-pair} extends to all
increments with zero spherical trace by the radial cutoffs already
proved. Thus the present decomposition applies there.
The fields of that theorem satisfy
$\mathscr V=\sqrt2H$, $\mathscr H=\sqrt2N$, and
\[
 d_\sigma Y^\sigma=P_{\rm flux}/\beta_\sigma,
 \qquad
 G=-\frac{TH}{\sqrt2\lambda_+\lambda_-},
\]
where $P_{\rm flux}$ denotes the pressure in
\eqref{w+derivativeisNonNeg}. With
$\mu_\sigma=\kappa/(2\beta_\sigma)$ and
$W^\sigma=Y^\sigma-\mu_\sigma t$, reflection gives
\begin{equation}\label{eq:linearized-unreset-load}
 \begin{gathered}
 H_W=H-(\lambda_-\mu_++\lambda_+\mu_-)t,\qquad N_W=N,\\
 \beta_\sigma d_\sigma W^\sigma=P_{\rm flux}-\kappa/2.
 \end{gathered}
\end{equation}
Here $\lambda_+\mu_+=\lambda_-\mu_-$, so the common
harmonic component does not change. The change to critical slopes removes the constant term from the scalar
boundary condition and gives the homogeneous variational inequality.

For $\kappa=\infty$ use the positive limiting slopes
$a_{\pm,0}$ in place of $\lambda_\pm$ in the transform.
The ordered traces coincide; the difference has zero
trace and odd harmonic extension, while the sum has even
harmonic extension by common flux. For the odd extension,
the difference of the reflected restrictions of an interior
test has zero thin trace; approximate it by interior
half-ball tests as above. This proves the claimed harmonic
identity. This transmission law imposes no positivity on
the difference derivative: the difference $-t$ with sum
zero satisfies the transmission conditions. Separate
limiting caps have their own planes and are subject to
their separate boundary equations.

\subsection{Pairs formed from a profile and a common affine function}

On the unit ball use the scalar amplitude convention
$H=p_{3/2}^\xi$. For every tangential affine function
$L(x')=b+q\cdot x'$ define, in reflected coordinates,
\begin{equation}\label{ASWT23model}
 M(L,\xi)=\frac1{D_\lambda}
       \binom{\lambda_-p_{3/2}^\xi+\lambda_+L}
             {-\lambda_+p_{3/2}^\xi+\lambda_-L}.
\end{equation}
These are solution pairs for their own spherical data.
The same is true with any tangential translate of the
profile. The coefficients of the scalar part are exactly
$c_+=\lambda_-/D_\lambda$ and
$c_-=\lambda_+/D_\lambda$; a common additional amplitude
is included in $|\xi|$. For
$\mathbf w=(w^+,\mathcal Rw^-)$, orthogonality gives
\begin{equation}\label{ASWT23objective}
 D_\lambda[\mathbf w-M(L,\xi)]_r^2
       =[H-p_{3/2}^\xi]_r^2+[N-L]_r^2 .
\end{equation}
The identity holds also for gradient errors and translated
profiles on a fixed ball. Thus pair least squares separates
into scalar and harmonic least squares, with the entire
common affine term (including its constant) retained.

The minimizing tangential affine function for $N$ is the
same on every concentric half-ball:
\begin{equation}\label{eq:linearized-common-affine}
 L_N(x')=N(0)+\nabla_{x'}N(0)\cdot x'.
\end{equation}
To verify this, use the even harmonic extension and set
$h\coloneqq N-L_N$. Mean value gives $\int_{B_r}h=0$. For $i<n$,
integration by parts gives
\[
 2\int_{B_r}x_i h
       =\int_{B_r}(r^2-|x|^2)\partial_i h=0 .
\]
The last equality follows by radial integration of the
spherical means of $\partial_i h$, since $\partial_i h(0)=0$.
Pass to $r=1$ by $L^2$ convergence and use evenness to
restrict to the upper half-ball. These are the normal equations;
the positive Gram matrix of $1,x_1,\ldots,x_{n-1}$ gives
uniqueness and \eqref{eq:linearized-common-affine}.
Moreover, for $0<s<1/4$,
\begin{equation}\label{ASWT23harmonic}
 [h]_s+s[\nabla h]_s\le C_ns^2[h]_1 .
\end{equation}
Indeed the even extension satisfies $h=h*\varphi$ on $B_{1/2}$
for a smooth radial unit mass supported in $B_{1/4}$. Hence
\[
 \|D^2h\|_{L^\infty(B_{1/2})}
 \le \|D^2\varphi\|_2\|h\|_{L^2(B_1)}\le C_n[h]_1.
\]
Since $h(0)=\nabla h(0)=0$, integration along segments gives
\[
 |h(x)|+|x||\nabla h(x)|\le C_n|x|^2[h]_1,
\]
and averaging gives \eqref{ASWT23harmonic}.

\subsection{Energy comparison between two solutions}

\begin{proposition}[Caccioppoli inequality for the difference of two solutions]
\label{W12ControlOfTheError}
Let $\mathbf w$ and $\mathbf m$ be two reflected solution
pairs of \eqref{twophasethin} on the same ball $B_R(z)$,
$z\in\Pi$, with the same positive weights and possibly
different spherical data. Set $E\coloneqq \mathbf w-\mathbf m$.
For every $0<\theta<1$,
\begin{equation}\label{W12L2Est}
 R[\nabla E]_{\theta R,z}
      \le\frac{2\theta^{-n/2}}{1-\theta}[E]_{R,z}.
\end{equation}
Here the norms average over $B_r^+(z)$. In particular,
$\mathbf m$ may be $M(L,\xi)$ with arbitrary tangential
affine $L$, any tangential translation of the profile,
and $\xi=0$. The same estimate holds for two scalar
solutions.
\end{proposition}
\begin{proof}
For a Lipschitz cutoff $0\le\eta\le1$ vanishing on the sphere,
the competitors
\[
 \mathbf w-\eta^2E=(1-\eta^2)\mathbf w+\eta^2\mathbf m,
 \qquad \mathbf m+\eta^2E=(1-\eta^2)\mathbf m+\eta^2\mathbf w
\]
preserve the spherical data and the convex thin-trace order.
Adding their variational inequalities on the reflected upper side gives
\[
 \begin{split}
 \int\eta^2|\nabla E|^2
  &\le-2\sum_i\int\eta E_i\nabla E_i\cdot\nabla\eta\\
  &\le2\left(\int\eta^2|\nabla E|^2\right)^{1/2}
          \left(\int|E|^2|\nabla\eta|^2\right)^{1/2}.
 \end{split}
\]
If the first integral is zero there is nothing to prove;
otherwise divide by its square root. Take $\eta=1$ on
$B_{\theta R}(z)$, linear in the radius down to zero at
$R$, so $|\nabla\eta|\le((1-\theta)R)^{-1}$. The resulting
ordinary-norm estimate is
\[
 \|\nabla E\|_{L^2(B_{\theta R}^+(z))}
       \le\frac2{(1-\theta)R}
                         \|E\|_{L^2(B_R^+(z))}.
\]
Since $|B_{\theta R}^+|=\theta^n|B_R^+|$, conversion
to averages gives \eqref{W12L2Est}. The indicated models
solve the variational problem by \eqref{Thinagain} and the profile Green
identity, including the zero profile. For scalar solutions
the same two convex increments preserve nonpositive
thin traces and give exactly the same proof.
\end{proof}

For example, at radius one and with $L=0$, the signed
errors on their original sides are
\[
 e^+=w^+-c_+p_{3/2}^\xi,\qquad
 e^-=w^-+c_-p_{3/2}^\xi(x',-t).
\]
If the sum of their two averaged $L^2$ norms is at most
$\delta$, then $[E]_1\le\delta$, and the ordinary-norm
estimate with $\theta=1/2$ gives, for each sign,
\[
 \|\nabla e^\pm\|_{L^2(B_{1/2}^\pm)}
       \le4|B_1^+|^{1/2}\delta .
\]
The same estimate applies to the complete pair error
with $L=L_N$. No optimal fitting, translation stationarity
or tangential-gradient hypothesis is needed.

\begin{example}[Scalar control and pair control]
\label{ex:scalar-pair-distinction}
Scalar profile accuracy alone does not bound the full pair error.
Indeed let $H=P(x_1,t)$ and
$N=b(x_1^2-t^2)$, with arbitrary $b\in\R$. The latter field is
even and harmonic, with zero affine jet at the origin. The inverse
formula \eqref{ASWT23inverse} therefore gives a minimizing pair,
by \eqref{Thinagain}, whose scalar profile error is zero. Its
pair gradient error from $M(0,e_1)$ nevertheless satisfies
\[
 \|\nabla(\mathbf w-M(0,e_1))\|_{L^2(B_{1/2}^+)}^2
 =\frac{4b^2}{D_\lambda}
        \int_{B_{1/2}^+}(x_1^2+t^2)>0\quad(b\ne0).
\]
Thus the common harmonic component must be included in the pair
comparison. This does not change the free boundary of the scalar problem, which is determined
by $H$.

The reflected sign is also necessary: for the exact model the lower
signed field is $w^-(x',t)=-c_-P(x_1,-t)$. Its correct error is
$w^-+c_-P(x_1,-t)=0$; subtraction with the opposite sign leaves
$-2c_-P(x_1,-t)$ even for the exact pair.
\end{example}

%% file: figures/04_scalar_profile.tex
\begin{figure}[htbp]
\centering
\begin{tikzpicture}[asw,x=1.30cm,y=1.30cm]
\fill[aswRed!11] (0,0)--(2,0) arc(0:60:2)--cycle;
\fill[aswBlue!10] (0,0)--(60:2) arc(60:180:2)--cycle;
\draw[aswGray] (2,0) arc(0:180:2);
\draw[guide] (0,0)--(60:2);
\draw[axisline] (0,0)--(0,2.25) node[above] {$t$};
\draw[axisline] (2.05,0)--(2.42,0) node[right] {$s$};
\draw[plusline] (-2,0)--(0,0);
\draw[minusline] (0,0)--(2,0);
\node at (-.93,.77) {$P>0$};
\node at (1.22,.44) {$P<0$};
\node[anchor=west,note] at (1.07,1.79) {$\theta=\pi/3,\ P=0$};
\node[below,align=center] at (-1.24,-.12) {Contact\\[-1pt]$P=0$};
\node[below,align=center] at (1.24,-.12) {Noncontact\\[-1pt]$P=-s^{3/2}$};
\fill[aswInk] (0,0) circle (1.6pt);
\end{tikzpicture}
\caption{The model $P=-\operatorname{Re}(s+it)^{3/2}$ on the upper half-plane. Its trace vanishes on the negative $s$-axis and is strictly negative on the positive $s$-axis. The dashed ray separates the signs in the interior. On the contact ray $\partial_t P=\tfrac32\sqrt{-s}$, and on the noncontact ray $\partial_t P=0$.}
\label{fig:scalar-profile}
\end{figure}
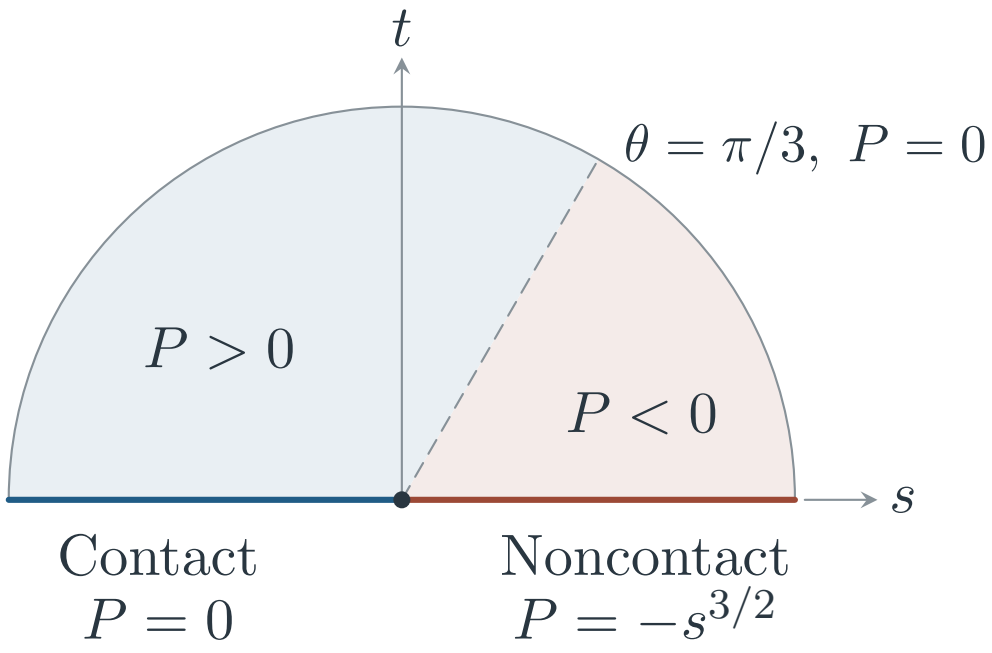

%% file: sections/06_linearized_endpoint.tex
\subsection{The scalar \texorpdfstring{$C^{1,1/2}$}{C(1,1/2)} estimate}

For a function on either half of a ball $B_R(z)$ centered
at $z\in\Pi$, define
\begin{equation}\label{eq:linearized-endpoint-norm}
 \begin{split}
 \mathcal C_{R,\theta}(v)
  \coloneqq {}&\sup_{B_{\theta R}^\sigma(z)}|v|
       +R\sup_{B_{\theta R}^\sigma(z)}|\nabla v|\\
     &+R^{3/2}
          [\nabla v]_{C^{1/2}(B_{\theta R}^\sigma(z))},
             \qquad 0<\theta<1.
 \end{split}
\end{equation}
The seminorm uses distinct points on the same side.
The estimates below also include the one-sided limits on
the thin disk. In the scalar unit-ball statements,
$\|\cdot\|_2$ is the ordinary $L^2(B_1^+)$ norm.

We use the optimal regularity theorem of Athanasopoulos and
Caffarelli \cite[pp.~50--51 and Theorem~5, p.~64]{AtC}. To
obtain the dependence on the $L^2$ norm we use the Weiss
functional for the thin obstacle problem at homogeneity $3/2$
\cite[Theorem~1.4.1]{GP}. We derive the monotonicity inequality
needed here by comparison with the homogeneous extension of the
boundary values.
\begin{lemma}[Optimal regularity with an $L^2$ bound]\label{EJcor}
Every solution of \eqref{ASWT23vi} on $B_1^+$ satisfies
\begin{equation}\label{ASWT33endpoint}
 \mathcal C_{1,\theta}(u)
            \le C_{n,\theta}\|u\|_{L^2(B_1^+)},
                 \qquad 0<\theta<1.
\end{equation}
For a bounded solution, in particular,
$\mathcal C_{1,1/2}(u)\le C_n\|u\|_\infty$.
\end{lemma}
\begin{proof}
In dimension one, harmonicity makes $u$ affine on the
half-interval. Equivalence of the coefficient norm and the
$L^2$ norm on affine functions gives all the assertions;
the gradient seminorm is zero. Assume $n\ge2$.

To obtain derivative traces, fix $i<n$ and put
$u_h(x)\coloneqq u(x+he_i)$. Choose a smooth cutoff
$0\le\eta\le1$ supported away from the spherical boundary
and take $|h|$ smaller than its support's distance to that
boundary. The increments
$\eta^2(u_h-u)$ for $u$ and $\eta^2(u-u_h)$ for $u_h$
are feasible: their thin traces are pointwise convex
combinations. The second test, translated back by $he_i$,
is supported in the original ball. With $v=u_h-u$,
addition of the two inequalities gives
\[
 \begin{split}
 \int\eta^2|\nabla v|^2
  &\le-2\int\eta v\nabla v\cdot\nabla\eta\\
  &\le\tfrac12\int\eta^2|\nabla v|^2
                          +2\int v^2|\nabla\eta|^2 .
 \end{split}
\]
On a slightly larger fixed support, segment integration
and Jensen's inequality give
\[
 \int\left|\frac{u(x+he_i)-u(x)}h\right|^2dx
 \le\int_0^1\int|\partial_i u(x+she_i)|^2\,dx\,ds .
\]
Writing $D_h^if=(f(\cdot+he_i)-f)/h$, for each $r<1$
choose $h_r>0$ smaller than the preceding support margin. Then
\[
 \sup_{0<|h|<h_r}\|D_h^i\nabla u\|_{L^2(B_r^+)}<\infty,
 \qquad
 \int D_h^i\nabla u\,\phi=-\int\nabla u\,D_{-h}^i\phi.
\]
Weak limits are therefore $\partial_i\nabla u\in L^2(B_r^+)$.
Since $\partial_{tt}u=-\sum_{i<n}\partial_{ii}u\in L^2(B_r^+)$,
$u\in H^2(B_r^+)$ for every $r<1$.

Smooth $H^2$ approximation on a flat patch gives
$d_+u=T\partial_tu$. The trace bound for $u,\nabla u$
makes their trace products locally integrable. Conormal positivity and
\eqref{eq:scalar-complementarity-test} imply, almost everywhere on $B'_1$,
\begin{equation}\label{eq:scalar-strong-boundary-data}
 Tu\le0,\qquad T\partial_tu\ge0,\qquad
                  (Tu)(T\partial_tu)=0.
\end{equation}

We verify the hypotheses of the theorem of Athanasopoulos and
Caffarelli.
Set $v(x',t)\coloneqq -u(x',|t|)\in H^1(B_1)$, with $Tv\ge0$.
For a full-ball competitor $w$ with the same outer trace and
$Tw\ge0$, both $w_\sigma(x',t)=-w(x',\sigma t)$, $t>0$,
are admissible for $u$. Hence
\[
 \int_{B_1}|\nabla w|^2
 =\sum_{\sigma=\pm}\int_{B_1^+}|\nabla w_\sigma|^2
 \ge2\int_{B_1^+}|\nabla u|^2
 =\int_{B_1}|\nabla v|^2.
\]
Zero extension covers local perturbations. The hypotheses are thus
zero obstacle, flat thin manifold, identity coefficients, symmetric
data and nonpositive upper vertical derivative.

Testing with small positive and negative multiples of $\eta v$ gives
\[
 \int\nabla v\cdot\nabla(\eta v)=0
 \quad\Longrightarrow\quad
 \Delta(v^2)=2|\nabla v|^2\ge0
\]
distributionally. Mollification and the ball mean inequality give
local boundedness from $\|v\|_2$. We use the cited theorem only for qualitative local $C^{1,1/2}$ regularity up to the disk. If the
higher-dimensional formulation is used when $n=2$,
extend $v$ constantly in an additional tangential
variable. On a cylinder, Fubini's theorem applies the
two-dimensional minimizing inequality to almost every
slice of a compact admissible variation, and its extra
derivative contributes a nonnegative square. The extended
function is a local three-dimensional minimizer; restrict
the resulting regularity to the original slice.

For the quantitative bound, independently of that theorem's constants, put
\[
 \Gamma\coloneqq \partial_{B'_1}\{Tu<0\}.
\]
Use the continuous trace. At $z\in\Gamma$,
$u(z)=\nabla u(z)=0$: the tangential derivatives vanish at a
trace maximum, and $\partial_tu(z)=0$ by continuity from strict
separation. For $B_r(z)\subset B_1$ and $k=3/2$, set
\[
 \begin{gathered}
 D(r)\coloneqq \int_{B_r^+(z)}|\nabla u|^2,\qquad
 F(r)\coloneqq \int_{S_r^+(z)}u^2,\\
 \mathcal W(r)\coloneqq r^{-n-1}\bigl(D(r)-kF(r)/r\bigr),
 \end{gathered}
\]
where $S_r^+(z)$ is the curved hemisphere.

For almost every admissible radius $r$, the homogeneous
competitor
\[
 \widetilde u(z+s\omega)=(s/r)^k u(z+r\omega),
                 \qquad 0<s<r,\quad \omega_n>0,
\]
has the same spherical trace and nonpositive thin trace.
Its radial and angular energies are integrable at zero:
the radial power is $s^{n+2k-3}=s^n$. It belongs to
$H^1$ and glues to $u$ outside the half-ball. Direct
polar integration and minimality give
\begin{equation}\label{eq:scalar-cone-energy}
 D(r)\le\frac r{n+1}
       \int_{S_r^+(z)}
          \left(|\nabla_{\rm tan}u|^2+\frac{k^2u^2}{r^2}\right).
\end{equation}
Here $\nabla_{\rm tan}$ is tangential to the sphere.

The radial integrals are locally absolutely continuous
for positive radii, and for almost every $r$,
\[
 D'(r)=\int_{S_r^+}|\nabla u|^2,\qquad
 F'(r)=\frac{n-1}{r}F(r)+2\int_{S_r^+}u\partial_ru .
\]
Differentiating $\mathcal W$ and using
\eqref{eq:scalar-cone-energy} gives
\[
 \begin{split}
 r^{n+1}\mathcal W'(r)
  &=D'-\frac{n+1}{r}D
       -\frac{2k}{r}\int_{S_r^+}u\partial_ru
       +\frac{2k^2}{r^2}F\\
  &\ge\int_{S_r^+}
                  \left(\partial_ru-\frac{k}{r}u\right)^2
   \ge0 .
 \end{split}
\]
The identity $D(r)=\int_{S_r^+}u\partial_ru$ follows
from the two multiplicative tests: take a radial cutoff
equal to one on $B_r(z)$ and decreasing linearly to zero
in the collar of width $h$, then let $h\searrow0$ at
a Lebesgue radius of the radial integrals. Therefore
\begin{equation}\label{ASWT24defect}
 \left(\frac{F(r)}{r^{n+2}}\right)'
                  =\frac{2\mathcal W(r)}r,
 \qquad \mathcal W(r)\ge0 .
\end{equation}
To prove that $\mathcal W$ is nonnegative, observe that qualitative $C^{1,1/2}$ and the vanishing of $u$ and $\nabla u$ at $z$
give $|u(z+x)|\le C_z|x|^{3/2}$ near zero, so
$F(r)/r^{n+2}$ is bounded there. If
$\mathcal W(r_0)=-c<0$ at a positive radius, monotonicity
would give $\mathcal W(r)\le-c$ for $0<r<r_0$.
Integration of the first identity would then force
\[
 \frac{F(r)}{r^{n+2}}
       \ge\frac{F(r_0)}{r_0^{n+2}}+2c\log(r_0/r)
                         \longrightarrow\infty .
\]
This proves the second assertion of \eqref{ASWT24defect}.

Consequently $F(r)/r^{n+2}$ is nondecreasing. By writing
$s=r\tau$,
\[
 r^{-n-3}\int_{B_r^+(z)}u^2
       =\int_0^1\tau^{n+2}
                    \frac{F(r\tau)}{(r\tau)^{n+2}}\,d\tau
\]
is also nondecreasing. We have obtained the quantitative
growth estimate
\begin{equation}\label{eq:scalar-zero-jet-growth}
 \|u\|_{L^2(B_r^+(z))}
       \le (r/R)^{(n+3)/2}
                     \|u\|_{L^2(B_R^+(z))}
                 \qquad(0<r\le R).
\end{equation}

Fix $\theta<1$ and put $h\coloneqq (1-\theta)/16$ and
$M=\|u\|_2$. For every
$z\in\Gamma\cap B_{\theta+2h}$ the ball $B_{4h}(z)$
lies in $B_1$, and \eqref{eq:scalar-zero-jet-growth} gives
\[
 \|u\|_{L^2(B_r^+(z))}
       \le (r/(4h))^{(n+3)/2}M,\qquad 0<r\le4h .
\]
For $x\in B_\theta^+$ set
$d(x)\coloneqq \min\{h,\dist(x,\Gamma)\}$, with $d(x)=h$
if $\Gamma$ is empty. The thin disk intersected by
$B_{d(x)/2}(x)$ is connected and misses $\Gamma$; its trace
is therefore either zero everywhere or strictly negative everywhere.
Reflect oddly in the first case and evenly in the second,
where $\partial_tu=0$. Matching traces give an $H^1$ extension;
testing with the difference or sum of reflected restrictions proves
harmonicity. No reflection is needed for a ball above the plane.

If $d(x)<h$, a nearest $z\in\Gamma$ exists in
$B_{\theta+2h}$: a minimizing sequence is confined to
a compact subdisk of $B'_1$, where $\Gamma$ is closed.
The ball and its reflected upper part lie in
$B_{2d(x)}(z)$. The squared integral of the continuation
is at most twice the upper integral there. If $d(x)=h$,
it is at most twice $M^2$. Convolve the harmonic
continuation with a smooth radial unit mass of radius
$d(x)/8$. Its differentiated kernel of order $j$ has
$L^2$ norm $C_{n,j}d(x)^{-n/2-j}$, and the preceding
growth estimate yields
\begin{equation}\label{eq:scalar-distance-derivatives}
 \sup_{B_{d(x)/4}(x)}|\nabla^ju|
       \le C_{n,\theta}M\,d(x)^{3/2-j},
                      \qquad j=0,1,2,
\end{equation}
on the continuation. In the case $d(x)=h$ the fixed
powers of $h$ are absorbed into $C_{n,\theta}$.

The first two terms of \eqref{ASWT33endpoint} follow.
For the gradient seminorm take $x,y\in B_\theta^+$
and $\rho=|x-y|$. If $\rho<d(x)/4$, the segment from
$x$ to $y$ lies in the ball of the Hessian estimate,
and
\[
 |\nabla u(x)-\nabla u(y)|
       \le C_{n,\theta}M\,d(x)^{-1/2}\rho
       \le C_{n,\theta}M\,\rho^{1/2}.
\]
Otherwise $d(x)\le4\rho$ and $d(y)\le d(x)+\rho\le5\rho$.
By \eqref{eq:scalar-distance-derivatives},
\[
 |\nabla u(x)-\nabla u(y)|
 \le C_{n,\theta}M\bigl(\sqrt{d(x)}+\sqrt{d(y)}\bigr)
 \le C_{n,\theta}M\sqrt\rho.
\]
Limits from above include the thin disk. Finally
$M\le|B_1^+|^{1/2}\|u\|_\infty$ proves the bounded-data
assertion.
\end{proof}

\subsection{Estimates after subtracting an arbitrary affine function}

\begin{lemma}[Scalar affine estimate]\label{CalphaLemThinObst}
For every scalar solution $u$ on $B_1^+$, every affine
function $l$ and every $0<\theta<1$,
\begin{equation}\label{ASWT33affine}
 \mathcal C_{1,\theta}(u-l)
        \le C_{n,\theta}\|u-l\|_{L^2(B_1^+)} .
\end{equation}
In particular, for every $0<\alpha\le1/2$,
\[
 [\nabla u]_{C^\alpha(B_{1/2}^+)}
        \le C_n\|u-l\|_{L^2(B_1^+)} .
\]
The affine function may have an arbitrary normal
component and need not be an optimal fit.
\end{lemma}
\begin{proof}
The difference $u-l$ is not assumed to be a scalar
solution. For $n=1$ it is affine, so norm equivalence
proves the assertion. Let $n\ge2$ and choose
\[
 a=\theta+(1-\theta)/3,\qquad
 b=\theta+2(1-\theta)/3 .
\]
Write $E\coloneqq \|u-l\|_2$. The preceding lemma gives continuous
trace and vertical derivative on $B'_b$, so the boundary
conditions \eqref{eq:scalar-strong-boundary-data} hold
pointwise.

Suppose first that both zero and strictly negative traces
occur on $B'_a$. Along a segment between such points,
there is $z\in B'_a$ of zero trace approached by strictly
negative trace points. As in the preceding proof,
$u(z)=0$ and $\nabla u(z)=0$. For $0<r<b-a$ the
endpoint estimate and integration along segments from
$z$ give
\[
 \sup_{B_r^+(z)}|u|
           \le C_{n,b}r^{3/2}\|u\|_2 .
\]
The Gram matrix of $1,x_1,\ldots,x_n$ on $B_1^+$
is positive definite. Apply its norm equivalence to
the affine function $l(z+rx)$ to obtain
\[
 |l(z)|+r|\nabla l|
       \le C_nr^{-n/2}\|l\|_{L^2(B_r^+(z))}.
\]
Since $|z|<1$ and $r<1$,
$\|l\|_2\le C_n(|l(z)|+|\nabla l|)$. The last two
inequalities yield
\[
 \|l\|_2
   \le C_nr^{-1-n/2}E
           +C_{n,b}r^{1/2}\bigl(E+\|l\|_2\bigr).
\]
Choose $r=r(n,\theta)>0$ with
$r<\min\{1,b-a\}$ and $C_{n,b}\sqrt r\le1/2$. Then
\[
 \|l\|_2+\|u\|_2\le C_{n,\theta}E,
 \qquad \mathcal C_{1,\theta}(u-l)
       \le C_{n,\theta}(\|u\|_2+\|l\|_2)
       \le C_{n,\theta}E
\]
by \eqref{ASWT33endpoint} and affine norm equivalence.
The choice is independent of the sizes of the two thin-trace sets.

It remains to consider the cases of strict separation everywhere and contact everywhere.
Write $l=L(x')+kt$ and $g=l-u$, which is harmonic.
For a smooth test $\phi$ compactly supported in $B_a$,
Green's identity on its upper half gives
\begin{equation}\label{eq:affine-coefficient-test}
 \int_{B_a^+}g\Delta\phi
       =\int_{B'_a}
                  \bigl(-g\partial_t\phi+\phi\partial_tg\bigr).
\end{equation}
The preceding $H^2$ regularity, or smooth approximation
on the flat patch, justifies this identity.

If $Tu<0$ throughout $B'_a$, then $\partial_tu=0$
there. Choose an even smooth $\phi$ of compact support
in $B_a$ with $\int_{B'_a}\phi=1$. Its normal derivative
on the plane is zero, and \eqref{eq:affine-coefficient-test}
gives
\[
 k=\int_{B_a^+}g\Delta\phi,\qquad
                     |k|\le C_{n,a}E .
\]
The function $u-L$ has zero Neumann datum on $B'_a$
and an even harmonic extension to $B_a$. Its $L^2$
norm is at most $C_{n,a}E$, because
$u-L=(u-l)+kt$ on the upper side. Harmonic convolution
with a fixed radius less than $(a-\theta)/2$ controls
its value, gradient and Hessian on $B_\theta$ by
$C_{n,\theta}E$. Subtracting the controlled term $kt$
proves \eqref{ASWT33affine} in this case.

If $Tu=0$ throughout $B'_a$, take
$\phi=-t\psi$ in \eqref{eq:affine-coefficient-test},
where $\psi\in C_c^\infty(B_a)$. Its thin trace is zero
and its thin normal derivative is $-\psi$, so
\[
 \int_{B'_a}L\psi
       =\int_{B_a^+}g\Delta(-t\psi).
\]
Fix a nonnegative radial bump $\psi_0$, positive near
zero, and take $\psi=\psi_0$ and then
$\psi=x_i\psi_0$, $i<n$. Integrals of odd monomials against this radial function on the thin disk
vanish,
whereas $\int\psi_0$ and $\int x_i^2\psi_0$ are positive.
It follows, one coefficient at a time, that
$|L(0)|+|\nabla_{x'}L|\le C_{n,a}E$.
Now $u-kt$ has zero thin trace and a harmonic odd
extension to $B_a$, with $L^2$ norm at most
$C_{n,a}E$. The same convolution estimate, followed by
subtraction of the controlled affine $L$, proves the
claim.

Both harmonic continuations follow from the reflected-test
argument above; in the odd case the matching zero traces give $H^1$
across the plane. The Hessian bound controls the $C^{1/2}$ gradient
seminorm by segment integration. The three cases exhaust the
continuous nonpositive thin traces. Finally, since $\nabla l$ is
constant and $\operatorname{diam}B_{1/2}^+=1$,
\[
 [\nabla u]_{C^\alpha(B_{1/2}^+)}
 \le[\nabla(u-l)]_{C^{1/2}(B_{1/2}^+)}
 \le C_n\|u-l\|_2,\qquad0<\alpha\le1/2.
\]
\end{proof}

The Neumann argument just used also proves a separate
fact that will be useful for the common harmonic field:
if $v$ is harmonic on $B_1^+$ with zero weak normal
derivative on $B'_1$, then, for every affine $m$,
\begin{equation}\label{eq:neumann-affine-endpoint}
 \mathcal C_{1,\theta}(v-m)
                  \le C_{n,\theta}\|v-m\|_2 .
\end{equation}
Only zero Neumann datum is needed: the even test in
\eqref{eq:affine-coefficient-test} controls the normal coefficient
of $m$, after which even reflection of the tangentially subtracted
field gives the required $L^2$ estimate.

\subsection{Uniform affine estimates for the pair}

\begin{lemma}[Pair affine estimate]\label{CalphaSeminormEst}
Let $w^\pm$ solve \eqref{EulerLagfor90} on the half-balls
of radius $R$ with the same center $z\in\Pi$, for any
positive weights $\lambda_\pm$. For arbitrary affine
functions $l_\pm$ and $0<\theta<1$,
\begin{equation}\label{ASWT33pair}
 \sum_{\sigma=\pm}\mathcal C_{R,\theta}(w^\sigma-l_\sigma)
 \le C_{n,\theta}
      \left(\sum_{\sigma=\pm}
        \|w^\sigma-l_\sigma\|_{\widetilde L^2(B_R^\sigma(z))}^2
      \right)^{1/2}.
\end{equation}
The constant is uniform over all positive weights.
There is no matching or order requirement on $l_+,l_-$.
\end{lemma}
\begin{proof}
Translate $z$ to zero and put $x=z+Ry$. Pull back the
fields and the affine functions without changing their
amplitudes. The trace order is preserved and both
Dirichlet integrals acquire the same factor $R^{n-2}$.
Moreover
\[
 \nabla_y v(z+Ry)=R\nabla_xv(z+Ry),\qquad
 [\nabla_y(v(z+R\,\cdot))]_{C^{1/2}}
           =R^{3/2}[\nabla_xv]_{C^{1/2}},
\]
on the corresponding domains; averaged value norms
are unchanged. It is therefore enough to prove the
unit-radius assertion.

Reflect the lower field and the lower affine function
to the upper half-ball. Apply to both resulting pairs
the orthogonal matrix
\[
 Q_\lambda=\frac1{\sqrt{D_\lambda}}
       \begin{pmatrix}
          \lambda_-&-\lambda_+\\
          \lambda_+&\lambda_-
       \end{pmatrix}.
\]
The transformed fields are $H/\sqrt{D_\lambda}$ and
$N/\sqrt{D_\lambda}$. Let $m_H,m_N$ denote the two
transformed affine functions, which may have arbitrary
normal coefficients. The lower normal coefficient
has changed sign under reflection. By \eqref{Thinagain},
the first field is a scalar solution, since positive
scaling preserves \eqref{ASWT23vi}; the second is
harmonic with zero weak Neumann datum. Apply
\eqref{ASWT33affine} with $m_H$ to the first, and
\eqref{eq:neumann-affine-endpoint} with $m_N$ to the
second.

Since $Q_\lambda^tQ_\lambda=I$, squared errors, gradient
errors and gradient differences are preserved pointwise, as are
their squared $L^2$ norms. The inverse matrix is orthogonal and reflection is an isometry. Summing
the two component suprema and seminorms therefore introduces at most a
numerical factor.
Converting unit-ball norms to averages by $|B_1^+|^{1/2}$ and
rescaling proves \eqref{ASWT33pair}, uniformly in the weights.
\end{proof}

\begin{corollary}[One-sided regularity of the two functions]\label{TwoPhaseThinReg1}
Every solution pair of \eqref{EulerLagfor90} on the
unit half-balls satisfies
\[
 \sum_{\sigma=\pm}
   \|w^\sigma\|_{C^{1,1/2}(\overline{B_\theta^\sigma})}
 \le C_{n,\theta}
       \left(\sum_{\sigma=\pm}
          \|w^\sigma\|_{L^2(B_1^\sigma)}^2\right)^{1/2},
                  \qquad 0<\theta<1.
\]
The constant is uniform over positive weights.
For arbitrary affine $l_\pm$, the combined affine
error likewise bounds each gradient seminorm of
exponent $0<\alpha\le1/2$ on the half-size ball.
\end{corollary}
\begin{proof}
Set $l_+=l_-=0$ in \eqref{ASWT33pair}. At $R=1$
the averaged norms become ordinary norms with
factor $|B_1^+|^{-1/2}$. The one-sided representatives
extend by uniform continuity to the closed smaller
half-balls. For the affine assertion use
\eqref{ASWT33pair}, constancy of $\nabla l_\pm$ and
diameter one at radius $1/2$. Neither a profile fit
nor an assumption about the thin free boundary enters
these estimates.
\end{proof}

%% file: sections/07_flatness_and_sheets.tex
\section{Improvement of flatness}\label{sec:flatness}

Fix a point on one of the two phase boundaries. At each scale
we ask whether the next smaller ball contains a two-phase point.
As long as it does, we improve both gradients simultaneously.
As soon as it does not, every smaller concentric ball is also
free of two-phase points, and we need to improve only the
gradient in the phase whose boundary contains the center.
We compare these approximate gradients at consecutive scales
and at nearby centers to obtain the normals to the two graphs.

\input{sections/07_improvement}
\input{sections/07_sheet_graphs}
\input{sections/07_large_slopes}

%% file: sections/07_improvement.tex
\subsection{Decay of the weighted gradient errors}

For a vector $b$, define the error on each phase by
\[
 M_\pm(b,r)^2
    =r^{-n-1}\int_{B_r} u^\pm|\nabla u-b|^2 .
\]
In particular $M_-(b,r)$ measures the error in approximating
$\nabla u$ on the negative phase by $b$.

The proof follows the compactness and linearization approach
of Andersson and Weiss \cite[Sections~6--8 of the preprint,
in particular Proposition~7.1 and Lemma~8.1]{crelle} to the
improvement of flatness.
For the corresponding viscosity argument in the one-phase case,
see De Silva \cite[Lemma~4.1]{DeSilva}. Here it is the weighted
gradient error that decreases. In particular we need estimates
uniform in the size of the two slopes.

\begin{theorem}\label{flatnessimprovementfortheminimizationproblem}
Fix $\lambda_\pm>0$. There is $C=C(n,\lambda_\pm)$ such
that for each $0<s\le1/32$ there is $d_s>0$, depending also
on $s$, with the following properties for minimizers in $B_1$.
Let $0\le d\le d_s$. Write $m_n\coloneqq \int_{B_1}x_n^+$.
\begin{enumerate}
\item Suppose $0\in\Gamma_u$, $p=(p_+,p_-)$ is a pair of admissible gradients and
$M(u,p_\pm,1,0)\le d$. Then $M(u,p_\pm,s,0)\le Cd$.
If there is a two-phase point in $B_s$, there exists
a pair of admissible gradients $q=(q_+,q_-)$ such that
\begin{equation}\label{eq:two-phase-gain}
 M(u,q_\pm,s,0)\le C\sqrt{s}\,d,\qquad
 \max\{|q_+-p_+|,|q_--p_-|\}\le Cd .
\end{equation}
This holds in particular at a two-phase center.
For \emph{every} minimizing pair $p^s$ at scale $s$,
even without a two-phase point in $B_s$,
\begin{equation}\label{eq:incident-vector-change}
 |p^s_\pm-p_\pm|\le Cd
 \quad\text{if }0\in\Gamma_u^\pm
 \ \text{or }\ \Gamma''_u\cap B_s\ne\varnothing .
\end{equation}
One may take $p$ to be any minimizing pair at scale one.
\item Suppose $0\in\Gamma_u^\pm$ and there is no
two-phase point in $B_1$. If $M_\pm(b,1)\le d$
for some vector $b$, there exists a unit vector $e_*$ with
\begin{equation}\label{ASWT25single}
 M_\pm(\beta_\pm e_*,s)\le Cs d,\qquad
 |\beta_\pm e_*-b|\le Cd .
\end{equation}
Both bounds hold for every unit vector $e_*$ minimizing $M_\pm(\beta_\pm
e_*,s)$.
\end{enumerate}
\end{theorem}
\begin{proof}
Fix $s$ and argue by contradiction along $d_j\searrow0$.
We prove subsequential upper-limit estimates for the errors divided
by $d_j$, with constants independent of $s$; twice these constants
give the assertions. For example, failure of the contraction gives
\begin{equation}\label{eq:failure-of-improvement}
  M(u_j,q_\pm,s,0)> C\sqrt{s}\,d_j
\end{equation}
for every admissible $q$ satisfying the parameter bound.
All rotations below act also on the vectors and preserve
the origin. No bound on $\|u\|_2$ is part of the assertion.

\smallskip
\noindent\textit{Passage of the weighted energy.}
Suppose on compact subballs $u_j^\sigma\to U^\sigma$
uniformly, with limiting positive region a cap $D_\sigma$
and zero weight elsewhere. Put
$g_j^\sigma\coloneqq \chi_{\Omega_j^\sigma}(\nabla u_j-p_{\sigma,j})/d_j$.
Suppose these fields are locally bounded in $L^2$ and
converge locally uniformly inside the cap to $\nabla W^\sigma$.
For any $q_{\sigma,j}=p_{\sigma,j}+d_j b_{\sigma,j}$ with
$b_{\sigma,j}\to b_\sigma$, and $0<r<1$, one has
\begin{equation}\label{ASWT25weighted}
 \lim_j \frac{M_{\sigma,j}(q_{\sigma,j},r)^2}{d_j^2}
 =r^{-n-1}\int_{D_\sigma\cap B_r}
       U^\sigma|\nabla W^\sigma-b_\sigma|^2 .
\end{equation}
Indeed, put $G_j\coloneqq \sqrt{u_j^\sigma}(g_j^\sigma-b_{\sigma,j})$
and $G=\sqrt{U^\sigma}(\nabla W^\sigma-b_\sigma)$, extended
by zero. For $h>0$, interior convergence, the phase $L^2$ bound
and Fatou give
\[
 \|G_j-G\|_{L^2(B_r\cap\{U^\sigma\ge h\})}\longrightarrow0,
 \quad
 \int_{B_r\cap\{U^\sigma<h\}}(|G_j|^2+|G|^2)
       \le C_r(h+o_j(1)).
\]
Taking $j\to\infty$ and then $h\searrow0$ proves strong
$L^2(B_r)$ convergence, also for an empty cap.

\smallskip
\noindent\textit{A bounded sequence with contact in $B_{1/2}$.}
Suppose in part 1 that $p_{\pm,j}=a_{\pm,j}e_n$,
$\sup_j\|u_j\|_2<\infty$ and $\Gamma''_{u_j}\cap B_{1/2}\ne\varnothing$.
Lemma \ref{ASWinterioranchor}, on slightly larger balls, excludes
the isolated branches. Extract so that
\[
 a_{\pm,j}^2-\beta_\pm^2=S_j\ge0,
 \qquad S_j/d_j\longrightarrow\kappa,
 \qquad a_{\pm,j}\longrightarrow a_{\pm,0}>0.
\]
The hypotheses on the prescribed gradients of Lemma \ref{ASWT22rays} hold;
the center is on the free boundary, but need not be a contact.
By \eqref{ASWT22control} and the convergence for zero translation following
Lemma \ref{ASWT22ceiling}, \eqref{ASWT25weighted} applies with
$U^\sigma=a_{\sigma,0}(\sigma x_n)^+$ and phasewise gradients.

Under the additional assumption that the continuous trace gap is positive
somewhere on $B'_{3/4}$, Lemma~\ref{MayChooseApmToLambdapm2}
also bounds the critical limit for zero translation $Y$:
\begin{equation}\label{eq:reset-value-bound}
 \|Y\|_{L^2(B_r)}\le C\qquad(0<r\le3/4).
\end{equation}
Here the constant depends on the fixed bounded class. We next estimate the gradients without assuming a strict gap.

For $\kappa<\infty$ apply \eqref{ASWT33pair} on $B_{3/4}$, $\theta=2/3$,
to $Y^\sigma$ with $l_\sigma=\mu_\sigma x_n$ from
\eqref{ASWT22reset}. The weak conditions on this smaller
disk follow from \eqref{TwoPhaseObstinThm}, the harmonic
sum and the radial cutoff argument in Definition \ref{ASWT23scalar}.
Here $Y^\sigma-l_\sigma=W^\sigma$, which is uniformly
bounded on the larger half-balls by \eqref{ASWT22control}
and the bounded slopes. Thus
\begin{equation}\label{ASWT33linear}
 \sum_{\sigma=\pm}\mathcal C_{1,1/2}(W^\sigma)\le C
\end{equation}
for the given norm bound and interior radii, independently of finite
$\kappa$. For $\kappa=\infty$ apply the interior harmonic
estimates to the even sum and odd difference in Theorem
\ref{thm:bounded-common-plane-system}, normalizing their matrix by
$(a_{+,0}^2+a_{-,0}^2)^{-1/2}$ and inverting as in
Lemma \ref{CalphaSeminormEst}. This gives the same bound.

Consequently for $w=W$, or $w=Y$ when $\kappa<\infty$ since
the added affine terms cancel, integration on segments
from zero gives, for $0<s_\alpha\le1/2$,
\begin{equation}\label{eq:linearized-taylor-remainder}
 \|w^\pm-w^\pm(0)-\nabla w^\pm(0)\cdot x\|
       _{\widetilde L^2(B_{s_\alpha}^\pm)}
       \le C s_\alpha^{3/2}.
\end{equation}
Here
\[
 \begin{aligned}
 w^\sigma(x)-w^\sigma(0)-\nabla w^\sigma(0)\cdot x
 &=\int_0^1(\nabla w^\sigma(\tau x)-\nabla w^\sigma(0))\cdot x\,d\tau,\\
 \int_0^1 C|\tau x|^{1/2}|x|\,d\tau&\le C|x|^{3/2}.
 \end{aligned}
\]
The constant term requires a value normalization; a bound for
$\nabla Y^\sigma(0)$ would also require a bound on $\kappa$.

Set $A\coloneqq \max_{\sigma=\pm} a_{\sigma,0}$. We need, with
constants depending only on dimension and the two weights,
\begin{equation}\label{ASWT25jet}
 \sqrt A\sum_{\sigma=\pm}
 \left(\|\nabla W^\sigma\|_\infty+
 [\nabla W^\sigma]_{C^{0,1/2}}\right)\le C
       \quad\text{on }\overline{B_{1/4}^\sigma}.
\end{equation}
For finite $\kappa$, $a_{\sigma,j}\to\beta_\sigma$ and
\eqref{ASWT20amplitudelower} gives, with $U_{2,j}\coloneqq\|u_j\|_2$,
\[
 U_{2,j}\le\max\{(d_j/\varepsilon_0)^{2/3},c^{-1}\max_{\sigma=\pm} a_{\sigma,j}\}.
\]
Hence \eqref{ASWT33linear} is independent of $\kappa$.

For infinite $\kappa$, \eqref{ASWT25weighted} at $3/4$
with the original vectors gives
\[
 \sum_{\sigma=\pm}\int_{B_{3/4}^\sigma}|x_n||\nabla W^\sigma|^2
       \le C/A ,
\]
since $\min\{a_{+,0},a_{-,0}\}\ge c_{\lambda_\pm} A$.
The orthogonally normalized even sum and odd difference
from Theorem \ref{thm:bounded-common-plane-system} are harmonic.
Thus the same integral bound, up to a factor two, holds
for their gradients on the full ball. For a harmonic
component $H$ of either gradient, put
$K^2\coloneqq \int_{B_{3/4}}|x_n|H^2$. Then
$\int_{B_{3/4}}|H|^{1/2}\le C_n K^{1/2}$ by
H\"older since $|x_n|^{-1/3}$ is integrable. With
$N(r)=\sup_{B_r}|H|$ the mean inequality yields
\[
 N(r)\le C_n(t-r)^{-n}N(t)^{1/2} K^{1/2}
 \le 2^{-2n-1}N(t)+C_n(t-r)^{-2n}K
\]
for $1/2\le r<t\le2/3$. Iterate on radii from $1/2$
to $2/3$ with geometrically halved gaps. The series
converges and $N(2/3)$ is finite, so $N(1/2)\le C_n K$.
Differentiating a fixed smooth radial averaging kernel
of radius $1/8$ bounds the first derivatives on $B_{1/4}$
by $C_nK$. Inverting the orthogonal transformation proves
\eqref{ASWT25jet}.

Consequently \eqref{ASWT25weighted} gives the claimed
$Cd_j$ bound for the unchanged pair in upper limit,
since $\int_{B_s}U^\sigma\le C_n A s^{n+1}$.
This step requires no contact inside $B_s$.

Now let $z_j\in\Gamma''_{u_j}\cap B_s$ tend to $y$.
By \eqref{ASWT22control}, $y_n=0$ and, after extraction,
$z_{j,n}/d_j\to l$. We claim
\begin{equation}\label{ASWT25touch}
 W^+(y)/a_{+,0}=W^-(y)/a_{-,0}.
\end{equation}
This holds everywhere on the disk when $\kappa=\infty$.
For $\kappa<\infty$, apply the second case of
\eqref{ASWT22maximum} on $B_r(z_j)$ and $B_{r/2}(z_j)$
for fixed small $r$ to the translated critical difference
\[
 u_j^\sigma-\sigma\beta_\sigma x_n
                       -\sigma d_jY^\sigma(y).
\]
Continuity bounds its positive part at $z_j$ by the phase
supremum. After division by $d_j$, \eqref{ASWT22reset} and
indicator convergence give
\[
 [\sigma(-\beta_\sigma l-Y^\sigma(y))]^+
 \le C\operatorname{osc}_{B_{2r}(y)\cap\{\sigma x_n\ge0\}}Y^\sigma
 \longrightarrow0\qquad(r\searrow0),
\]
where $j\to\infty$ is taken first. Trace order
\eqref{inequalityOnBdryInLim} and $Y=W$ on the disk yield
$W^+(y)/\beta_+=-l=W^-(y)/\beta_-$, proving
\eqref{ASWT25touch} without convergence at moving thin points.

The nonpositive trace difference in
\eqref{inequalityOnBdryInLim} has a maximum at $y$, so
its tangential derivative vanishes there. The common flux
\eqref{ASWT22common} holds pointwise there: integrate first
off the plane, pass to it using gradient continuity, and
test against arbitrary smooth thin functions. We obtain
\[
 b'=\nabla'W^\pm(y)/a_{\pm,0},\qquad
 L=a_{\pm,0}\partial_n W^\pm(y)
\]
independent of $\sigma$. For $\kappa<\infty$ $L+\kappa/2\ge0$
by \eqref{w+derivativeisNonNeg} and continuity. Put
\begin{equation}\label{ASWT25recover}
 \begin{split}
 e_j^*&\coloneqq (e_n+d_j(b',0))/|e_n+d_j(b',0)|,\\
 S_j^*&\coloneqq \max(0,S_j+2d_jL),\qquad
 q_{\pm,j}\coloneqq \sqrt{\beta_\pm^2+S_j^*}\,e_j^* .
 \end{split}
\end{equation}
These vectors are admissible, with equal translations also at $S_j^*=0$.
Moreover,
\[
 \begin{aligned}
 \kappa=\infty&\ \Longrightarrow\ S_j+2d_jL>0\quad(j\gg1),\\
 \kappa<\infty&\ \Longrightarrow\
 \frac{(S_j+2d_jL)^-}{d_j}\longrightarrow(\kappa+2L)^-=0.
 \end{aligned}
\]
Rationalizing the square roots and expanding the normalization gives
\[
 \frac{q_{\pm,j}-p_{\pm,j}}{d_j}
 \longrightarrow a_{\pm,0}(b',0)+
                   (L/a_{\pm,0})e_n=\nabla W^\pm(y).
\]
Let $C_*$ denote the bound in \eqref{ASWT25jet}, depending
only on $n,\lambda_\pm$. The limiting vector change has norm
at most $C_*/\sqrt A$. Since $|x-y|\le2s$ on $B_s^\pm$,
\eqref{ASWT25weighted} gives
\[
 \lim_j\frac{M(u_j,q_{\pm,j},s,0)^2}{d_j^2}
 \le m_n\sum_{\sigma=\pm} a_{\sigma,0}\frac{2s C_*^2}{A}
 \le 4m_n C_*^2s .
\]
Moreover $s^{-n-1}\int_{B_s}u_j^\pm\to a_{\pm,0}m_n$
for both signs. These masses are bounded below independently
of $s$ for all large $j$, the starting index allowed to
depend on $s$.

\smallskip
\noindent\textit{Divergent norms in part 1.}
Suppose $\|u_j\|_2\to\infty$ with the same assumption $0\in\Gamma_{u_j}$ and admissible gradients. By
\eqref{ASWT20atwosided} and \eqref{ASWT20sloperatios},
$A_j=\max\{a_{+,j},a_{-,j}\}\to\infty$,
$a_{\sigma,j}/A_j\to1$ and $S_j/A_j^2\to1$.
Set $\tau_j\coloneqq d_j/\sqrt{A_j}$, and
$F_j\coloneqq A_j(T_j^{-1}u_j-x_n)/\tau_j$.
By \eqref{ASWT20csharprate} its unit-ball $L^2$ norm
is bounded by $C_n$. Thus Proposition
\ref{ASWT20bheightcompactness} with divisor $\tau_j$ gives a harmonic
limit $F$ locally uniformly and strongly in $H^1$ on compact
subballs. Its $L^2$ norm is at most $C_n$, so its first
two derivatives on $B_{1/2}$ are bounded by $C_n$ by
radial averaging. For this normalization the ratio in the weighted error estimate equals
one.

For $q_{\sigma,j}=p_{\sigma,j}+\tau_j b_{\sigma,j}$,
$b_{\sigma,j}\to b_\sigma$, we have
\begin{equation}\label{ASWT25large}
 \lim_j\frac{M_{\sigma,j}(q_{\sigma,j},s)^2}{d_j^2}
 = s^{-n-1}\int_{B_s^\sigma}|x_n||\nabla F-b_\sigma|^2 .
\end{equation}
Indeed the weight after extracting $\tau_j^2/d_j^2$ is
$u_j^\sigma/A_j$, converging uniformly on $\overline B_s$
to $(\sigma x_n)^+$ by the height formula. On the phase
the gradient difference divided by $\tau_j$ is
$(a_{\sigma,j}/A_j)\nabla F_j-b_{\sigma,j}$, which can be
used on the whole ball since the weight vanishes elsewhere.
Strong $H^1(B_s)$ convergence proves the assertion and both
normalized masses divided by $A_j$ tend to $m_n$.

Taking $b_{\pm,j}=0$ gives the estimate at scale $s$ for the original
gradients.
For the improved fit put $B\coloneqq \nabla F(0)$,
\[
 e_j^*=\frac{e_n+(\tau_j/A_j)(B',0)}
               {|e_n+(\tau_j/A_j)(B',0)|},\qquad
 S_j^*=S_j+2A_j\tau_j B_n .
\]
Since $S_j/A_j^2\to1$ and $\tau_j/A_j\to0$, we have $S_j^*>0$ for large
$j$. Form $q_{\pm,j}$
as in \eqref{ASWT25recover}. The magnitudes divided by
$A_j$ tend to one, and their changes divided by $\tau_j$
are $2A_j B_n/(\sqrt{\beta_\pm^2+S_j^*}+a_{\pm,j})
\to B_n$. Hence $b_{\pm,j}\to B$ for both signs.
Since $|\nabla F(x)-B|\le C_n s$ on $B_s$ by the fixed
interior Hessian bound, \eqref{ASWT25large} bounds the limiting
squared pair ratio by $2m_n C_n^2s^2$, even without contact in $B_s$.
The vector changes are $O(\tau_j)$.

\smallskip
\noindent\textit{One sign in a ball without contact.}
We prove part 2 before finishing part 1. Put $w\coloneqq u^\sigma$,
$\Omega=\{w>0\}$, $\beta=\beta_\sigma$,
$\sigma b=a E$, $a=|b|$, $|E|=1$ (arbitrary if $a=0$).
Rotate $E$ to $e_n$. Thus $\int w|\nabla w-aE|^2\le d^2$.
Here $0\in\partial\Omega$ and $\Gamma''_u\cap B_1$ is empty.
We will use
\begin{equation}\label{ASWT25stress}
 \int_\Omega \left(2\partial_E w\,\nabla w\cdot\nabla\eta
             -(|\nabla w|^2+\beta^2)\partial_E\eta\right)=0
 \qquad(\eta\in C_c^1(B_1)).
\end{equation}
The closed phase supports are disjoint near the compact test support.
Multiply $\eta E$ in \eqref{domainvariationforu} by a smooth cutoff
equal to one near the chosen phase and zero near the other, with
derivative meeting neither phase on that support. This proves
\eqref{ASWT25stress} without a uniform separation distance.
At each boundary point the other phase is locally absent; hence
Proposition \ref{ASWonephaseboundary} applies, with signs and
weights interchanged when needed.

Write $U_2\coloneqq \|w\|_2$ on $B_1$. The proof of
\eqref{ASWT20amasslower} gives
$\int_{B_{1/2}}w\ge c_n\beta$ and $U_2\ge c_n\beta$.
Phase harmonicity gives
$\int\phi^2|\nabla w|^2\le4\int w^2|\nabla\phi|^2$
by testing with $\phi^2(w-\epsilon)^+$ and taking the limit.
The extension by zero of $(|\nabla w|-\beta)^+$ from $\Omega$
is continuous and subharmonic: it is subharmonic there by
convexity, has zero boundary values by the local limsup,
and harmonic comparison extends across the complement
as in Lemma \ref{ASWsubharmonicextension}. The mean inequality
and the preceding energy bound give, on each $B_R$, $R<1$,
\[
 |\nabla w|\le\beta+C_{n,R}U_2\quad\text{a.e.}
\]
Consequently $a\le\beta+C_n U_2+C_n d/\sqrt\beta$ by the
weighted triangle inequality on $B_{1/2}$.

Along a sequence $d_j\to0$, consider $v_j=w_j/U_{2,j}$,
$a_j/U_{2,j}\to a_0$ and $\beta/U_{2,j}\to b_0$ after extraction.
These ratios are bounded. The $v_j$ converge locally
uniformly on a subsequence by the Lipschitz bound and
$v_j(0)=0$. Their limit $v$ is nonzero. Indeed
\[
 \int v_j|\nabla v_j|^2\le
 2d_j^2/U_{2,j}^3+2(a_j/U_{2,j})^2\int v_j\le C .
\]
Poincar\'e applied to truncations of $v_j^{3/2}$, followed by
monotone convergence and H\"older, gives
\[
 \int_{B_1}v_j^3\le C,
 \qquad
 \int_{B_1\setminus B_{1-h}}v_j^2
 \le |B_1\setminus B_{1-h}|^{1/3}
       \left(\int_{B_1}v_j^3\right)^{2/3}\le Ch^{1/3}.
\]
Thus local convergence and then $h\searrow0$ give $\|v\|_2=1$.

Interior harmonic convergence and the normalized excess give
$\nabla v=a_0E$ on $\{v>0\}$. If $a_0=0$, a positive component
is constant and relatively closed in $B_1$, contrary to $v(0)=0$.
Otherwise each component is both open and closed in its affine cap;
parallel positive caps intersect. Thus $v=a_0(x_n-h)^+$,
$0\le h<1$. Moreover
$\nabla v_j\to\nabla v$ strongly locally in $L^2$:
for a smooth compact cutoff $\phi$,
\[
 \int\phi^2|\nabla v_j|^2
       =-\int 2\phi v_j\nabla v_j\cdot\nabla\phi .
\]
Use the preceding truncated tests for this identity, then
weak convergence of gradients on the right, and the same
identity for $v$. This proves convergence of the localized
norms.

If $b_0=0$, divide \eqref{ASWT25stress} by $U_{2,j}^2$.
The volume penalty disappears even without convergence of
indicators. The limit is $a_0^2\int_{\{x_n>h\}}\partial_n\eta=0$,
impossible for a bump meeting the plane. Thus $b_0>0$.
Nondegeneracy \eqref{ASWclearing} now excludes the sign locally
below the limit plane, so $0\in\partial\Omega_j$ forces $h=0$, and the indicators converge
almost everywhere. The same limit equation with
coefficient $a_0^2-b_0^2$ gives $a_0=b_0$. We have proved
$w_j\to\beta x_n^+$ locally uniformly and $a_j\to\beta$,
with $U_{2,j}$ bounded. These bounds hold uniformly for sufficiently small $d$:
otherwise a sequence violating them admits the extraction
just used. No assumption on the size of the other phase entered.

\smallskip
\noindent\textit{Rate on the separated phase boundary.}
Suppress $j$ and put $D\coloneqq d+|a-\beta|$. We give the
quantitative step since convergence to the critical
plane does not justify division by $d$.
With $p=e_n/2$, $c=p_n-w(p)/a$ and $t=x_n-c$,

$c\to0$, the ray argument of Lemma \ref{ASWT22rays} gives
\[
 \int_\Omega |w-at|\le C d .
\]
Indeed $a$ is bounded above and below, the pole is uniformly
inside the phase, the weighted ray error is at most $d^2/a^3$,
and the depth estimate uses only subharmonicity and nondegeneracy
for this sign. In particular that proof needs neither a second slope satisfying the jump condition nor a bound for the other field.
Thus $\int_\Omega|w-\beta t|\le CD$. The second maximum
estimate \eqref{ASWT22maximum} implies $w-\beta t\le C_R D$
in $\Omega\cap B_R$ for every fixed $R<1$. Its proof for
this case uses only the local Lipschitz bound for $w$
and phase removal.

For the lower bound we need $\partial_n w\le\beta+C_R D$.
Use $H=(\partial_n w-\max(a,\beta))^+$ on the phase and
zero elsewhere. It is continuous subharmonic by the local
boundary bound, and $\int wH^2\le d^2$. For $r<l<1$ in
a fixed compact range, take $\eta=1$ on $B_r$, supported
in $B_{(r+l)/2}$ with $|\nabla\eta|\le C/(l-r)$. Put
$N(l)\coloneqq \|H\|_{L^2(B_l)}$. Then
\[
 \beta N(r)^2\le\int\eta^2 H^2\partial_n w
  =-\int w\partial_n(\eta^2H^2)
  \le C d\,N(l)/(l-r).
\]
Here $w$ is bounded on the larger ball. Cauchy--Schwarz
uses $\int wH^2$ and the gradient bound
$\|\eta\nabla H\|_2\le C N(l)/(l-r)$ from
\eqref{ASWhCaccioppoli}; local boundedness makes the
product test admissible. Absorption, iteration on halved gaps
and the submean inequality give
\[
 N(r)^2\le\tfrac18N(l)^2+\frac{Cd^2}{(l-r)^2}
 \quad\Longrightarrow\quad N(R)^2\le C_Rd^2
 \quad\Longrightarrow\quad H\le C_Rd
\]
on smaller fixed balls. Hence $\partial_nw\le\beta+C_RD$,
also almost everywhere outside the phase.

On the top of each fixed small vertical cylinder crossing
the limiting plane and compactly inside $B_1$, $|w-at|\le Cd$
by harmonicity and the ray integral on a neighborhood.
Integrate the derivative bound downward, first on almost
every line, then use continuity. We obtain
$w\ge\beta t-C_R D$ there. A finite cover near the plane,
harmonic estimates strictly above and nondegeneracy strictly
below give the lower bound on $B_R$. At zero use both
bounds (the upper by approach through $\Omega$) to obtain
$|c|\le CD$. Thus on compact subballs
\[
 |w-\beta x_n|\le C_R D\quad\text{in }\Omega,\qquad
 \{x_n>C_R D\}\subset\Omega\subset\{x_n>-C_R D\}
\]
with inclusions restricted to those balls. In the removal
inequality \eqref{eq:phase-removal-inequality} take direction
$E$ and test with $\phi^2(w-\beta x_n+K D)^+$,
where $\phi$ is a compact cutoff and $K$ makes the
bracket strictly positive throughout the phase on its
support. Expanding yields
\[
 \int_\Omega\phi^2|\nabla w-\beta E|^2
       \le 4\int_\Omega(w-\beta x_n+K D)^2|\nabla\phi|^2
       \le C_\phi D^2 .
\]
This test uses no variation that fills the other phase.

If $D/d\to\infty$ on a subsequence,
$\chi_\Omega(\nabla w-a E)/D$ is bounded in local $L^2$
and weakly tends to zero: strictly above the plane use the
weighted bound, strictly below it use nondegeneracy, and then
density off the plane. Expanding \eqref{ASWT25stress} at $aE$
gives
\[
 0=(a^2-\beta^2)\int_\Omega\partial_n\eta
   +2a\int_\Omega(\nabla w-a E)\cdot\nabla\eta+O_\eta(D^2).
\]
After division by $D$ the last two terms tend to zero.
The absolute limit of the first is
$2\beta|\int_{B'_1}\eta|$, impossible for a suitable test.
Thus $D\le Cd$ uniformly.

The normalized functions $Y_j=(w_j-\beta x_n)/d_j$
on $\Omega_j$ are locally bounded there with phase gradients
locally bounded in $L^2$. Interior harmonic estimates give
subsequential smooth convergence on compact subsets above
the plane. The limit $Y$ belongs to $H^1$ up to each interior
disk by the bounds and exhaustion. Phase gradients extended
by zero converge weakly in local $L^2$ to its upper gradient
extended by zero: off the plane use interior convergence
and nondegeneracy. Expanding \eqref{ASWT25stress} at $\beta E$
and dividing by $2\beta d_j$ leaves
$\int_{B_1^+}\nabla Y\cdot\nabla\eta=0$ since the quadratic
term costs $O_\eta(d_j)$. The even extension is harmonic
by testing with the sum of reflected restrictions. Thus
$\partial_nY(0)=0$, and $|\nabla Y|+|D^2Y|\le C$ on
$B_{1/4}$ by radial averaging from the local value bound.

Take $E_j^*$ to be the normalization of
$E+(d_j/\beta)\nabla Y(0)$.
Then $\beta(E_j^*-E)/d_j\to\nabla Y(0)$.
Use \eqref{ASWT25weighted} for $w_j$, with reference
$\beta E$ and comparison $\beta E_j^*$; the gradient
difference in the limit is bounded by $Cs$ on $B_s^+$.
This proves \eqref{ASWT25single} with $e_*=\sigma E_j^*$
in the rotated coordinates, because $\nabla u=\sigma\nabla w$
on that phase and $|a-\beta|\le Cd$. The minimum over the
critical sphere exists by continuity. Any minimizing vector
has at most the same error and its distance from the constructed
one times $(s^{-n-1}\int_{B_s}w_j)^{1/2}$ is at most twice
that error by the triangle inequality. This mass factor
tends to $\sqrt{\beta m_n}$. This proves part 2.
In addition, the same limit calculation gives
\begin{equation}\label{ASWT25singleold}
 M_\sigma(b,s)\le Cd
\end{equation}
for the original vector: take a subsequential limit of
$(a-\beta)E/d$ in place of $\nabla Y(0)$ and use the
uniform gradient bound. The threshold may again depend
on the chosen scale.

\smallskip
\noindent\textit{Completion of part 1.}
The argument for \eqref{ASWT25singleold} works at every
fixed scale up to $1/4$, with the same constant. It remains
to handle balls free of contact on $B_{1/2}$, including
the possibility of a second cap meeting only a small portion
of $B_s$. For any sign present in $B_s$, take a point
$z\in\Gamma_u^\sigma\cap B_s$ by joining zero to a point
of that sign. Here $u(0)=0$. Rescale $B_{1/4}(z)$ to the
unit ball. Restricting the integral to $B_{1/4}(z)$ bounds the
rescaled error for phase $\sigma$ at $p_\sigma$ by $4^{(n+1)/2}d$.
Apply \eqref{ASWT25singleold} at radius $8s$, choosing $d$ small
enough for this radius. In the original coordinates we obtain the
estimate on $B_{2s}(z)$. Since $B_s\subset B_{2s}(z)$, the bound
on $B_s$ increases by at most a factor $2^{(n+1)/2}$. An absent phase contributes
zero. This proves $M(u,p_\pm,s,0)\le Cd$ without a cap-volume constant.
For bounded sequences with contact eventually absent on compact
sets, Proposition \ref{ASWT22caps} also gives
\eqref{ASWT25weighted} cap by cap, retaining each plane and its
original translations; missing caps are absent by nondegeneracy. Their tilts
need not agree.

For any minimizing pair $p^s$, put
$m_\sigma(s)\coloneqq s^{-n-1}\int_{B_s}u^\sigma$. Then
\[
 \sqrt{m_\sigma(s)}|p^s_\sigma-p_\sigma|
 \le M_\sigma(p^s_\sigma,s)+M_\sigma(p_\sigma,s)
 \le 2 M(u,p_\pm,s,0).
\]
When $0\in\Gamma_u^\sigma$, apply
\eqref{ASWT20amasslower} on the rescaled ball to get
$m_\sigma(s)\ge c_n\lambda_\sigma$. With contact in
$B_s$ use the two mass limits proved above. Their lower
bounds hold uniformly for sufficiently small $d$ at fixed $s$, since any contrary sequence has either a bounded
or a divergent norm subsequence. This proves
\eqref{eq:incident-vector-change}. Estimating the error of the original gradients directly on $B_s$ avoids
the factor $s^{-(n+1)/2}$ that would result from restriction alone.

This exhausts the alternatives, using subsequences with
contact in $B_{1/2}$ or without it, and, for the stronger
conclusion, with contact in $B_s$. When $d=0$ the original
vectors have zero error on restriction and the mass
argument still applies (each sign at an interior contact
has positive mass). In part 2 use positive tolerances
decreasing to zero; the distance estimate forces the
original vector to be critical and the mass gives
uniqueness. In dimension one put $m_1\coloneqq \int_0^1 t\,dt$.
The half-interval arguments use counting measure on the
disk. Harmonic functions there are affine, the thin
gradient has no components, and to read
\eqref{ASWT25jet} one bounds the constant derivatives by
\eqref{ASWT25weighted} at $3/4$ with unchanged vectors.
No tangential regularity assertion is needed.\end{proof}

\begin{remark}[Choice of scale and passage to a single phase]\label{rem:flatness-regime-switch}
For $0<\alpha<1/2$ first choose $s\le1/32$ such that
$C\sqrt s\le s^\alpha$ and $Cs\le s^\alpha$.
Use the larger of the constants in the theorem, increasing
it to at least one. Then choose the initial error bound at most
$d_s/C$. The joint step is now a contraction by $s^\alpha$
while contact persists in the smaller ball. It can be
repeated at a fixed two-phase center without any norm
cutoff, by the scaling in \eqref{eq:weighted-error}.

At a center on a specified phase boundary, if the smaller ball
is free of contact, the old vector there has single-sign
error at most $Cd$ by part 1. This one transition is
not necessarily a contraction. Rescale that ball and use
part 2 thereafter: all smaller concentric balls still
have no contact, and the error in the chosen phase is below the threshold. Thus the loss compared with the contraction estimate is at most $Cs^{-\alpha}$ once.
We can complete a vector of length $\beta_\sigma$ to an admissible pair
by taking the critical slope for the other phase, but its estimated error concerns only the
chosen phase boundary. For arbitrary centers and radii transport
the center, orientation and ball together; the physical
vectors do not acquire a factor of the radius. Neither
this conclusion nor the fixed-scale square-root gain
proves an endpoint estimate for nonlinear phase boundaries.
\end{remark}

%% file: sections/07_sheet_graphs.tex
\subsection{The individual phase boundaries}

Throughout this subsection $\lambda_\pm>0$ and
$C_\alpha=C(n,\lambda_\pm,\alpha)$. The weighted error controls
the limiting gradients at free boundary points. A translation of a planar solution leaves this error zero. To control
the location of a boundary we therefore also specify a point on it.

\begin{lemma}[Limiting gradients and crossing of the phase boundaries]\label{lem:incident-sheet-jets}
Fix $0<\alpha<1/2$. Suppose $u$ minimizes on $B_1$ and
$p_\pm=a_\pm e_n$ is a pair of admissible gradients with
$M(u,p_\pm,1,0)\le d\le d_\alpha$. For sufficiently small $d_\alpha$,
there is, for each sign, a vector field $B_\pm$ on
$\Gamma_u^\pm\cap B_{7/8}$ such that
\begin{equation}\label{eq:sheet-jet-bounds}
 \begin{split}
 |B_\pm(z)|&\ge\beta_\pm,\qquad
 |B_\pm(z)-p_\pm|\le C_\alpha d,\\
 |B_\pm(z)-B_\pm(y)|&\le C_\alpha d|z-y|^\alpha.
 \end{split}
\end{equation}
At each such $z$, as $r\searrow0$, the rescalings $u_{r,z}$
converge locally uniformly and in $W^{1,2}_{\rm loc}(\R^n)$
to the unique tangent $v$ of $u$ at $z$. This is a planar
minimizer. For each $\sigma$ such that $z\in\Gamma_u^\sigma$ we have
\begin{equation}\label{eq:sheet-tangent}
 v^\sigma(x)=(\sigma B_\sigma(z)\cdot x)^+.
\end{equation}
At a one-phase point the other part of $v$ vanishes.
At a two-phase point both vectors have the same unit direction.
On each nonempty phase boundary put $N_\pm\coloneqq B_\pm/|B_\pm|$.
Then
\begin{equation}\label{eq:sheet-normal-bounds}
 |N_\pm(z)-e_n|\le C_\alpha d,\qquad
 |N_\pm(z)-N_\pm(y)|\le C_\alpha d|z-y|^\alpha.
\end{equation}
For every compact set of unit directions on which
$\sigma N_\sigma(z)\cdot h>0$ (respectively $<0$),
all sufficiently short positive steps from $z$ in those
directions belong to $\Omega_u^\pm$ (respectively to
$B_1\setminus\overline{\Omega_u^\pm}$). The permissible step
length may depend on $u,z$ and the compact set of directions.
\end{lemma}

\begin{proof}
\emph{Iteration at a point of one phase boundary.}
With $C\ge1$ from Theorem
\ref{flatnessimprovementfortheminimizationproblem}, choose
\[
 0<s\le1/32,\qquad C\sqrt s\le s^\alpha,
 \qquad Cs\le s^\alpha;
\]
this fixes $d_s$. Put $R\coloneqq 1/16$, $r_i=Rs^i$, and fix
$z\in\Gamma_u^\sigma\cap B_{7/8}$. All these balls are
relatively compact in $B_1$. By restricting the integral for the prescribed gradients,
\begin{equation}\label{eq:sheet-initial-error}
 M(u,p_\pm,R,z)\le R^{-(n+1)/2}d\eqqcolon D_0.
\end{equation}
Take $d_\alpha$ so small that $CD_0\le d_s$. Write
\[
 M_\sigma(b,r,z)^2\coloneqq r^{-n-1}\int_{B_r(z)}u^\sigma
 |\nabla u-b|^2.
\]
The spatial rescaling
\eqref{eq:spatial-rescaling} leaves the comparison vectors unchanged
and preserves both numerical errors.

Start with $p_0=p$ and $b_0=p_\sigma$. If the pair $p_i$ is still
being iterated and $B_{r_{i+1}}(z)$ contains a two-phase point, apply
part 1 of Theorem \ref{flatnessimprovementfortheminimizationproblem}
to $u_{r_i,z}$ and tolerance $D_0s^{i\alpha}$. Choose an admissible pair with the improved error bound, denoted by $p_{i+1}$ and put $b_{i+1}\coloneqq p_{i+1,\sigma}$.
The conclusion and the induction hypothesis give
\begin{equation}\label{eq:sheet-pair-iteration}
 \begin{split}
 M(u,p_{i+1},r_{i+1},z)&\le s^\alpha D_0s^{i\alpha},\\
 \max_{\tau=\pm}|p_{i+1,\tau}-p_{i,\tau}|&\le C D_0s^{i\alpha}.
 \end{split}
\end{equation}
Any minimizing pair is also admissible: Lemma \ref{ASWfitcontract}
gives attainment, its error is no larger, and contact in the smaller
ball permits \eqref{eq:incident-vector-change} for both vectors.

If $k$ is the first index for which $B_{r_{k+1}}(z)$ contains no
two-phase point, keep
$b_{k+1}=b_k$. The estimate for the unchanged gradients in part 1 gives
$M_\sigma(b_{k+1},r_{k+1},z)\le CD_0s^{k\alpha}$.
The error need not decrease at this step. All smaller concentric balls
are now free of contact, and $z\in\Gamma_u^\sigma$ remains fixed.
The error at step $k+1$ is below $d_s$. Part 2 of the theorem
therefore applies to phase $\sigma$, and \eqref{ASWT25single} reduces
its error by a factor $s^\alpha$ at each subsequent step. Thus at step
$i\ge k+1$ the error is at most $CD_0s^{k\alpha}s^{(i-k-1)\alpha}$.
At each step we may take any vector of length $\beta_\sigma$ minimizing the error on phase
$\sigma$,
with the same bound on its change.
We no longer minimize the error on the other phase. If every ball contains a two-phase point, we continue to estimate both
gradients. Both cases give, with
$H=Cs^{-\alpha}D_0$,
\begin{equation}\label{eq:sheet-component-iteration}
 M_\sigma(b_i,r_i,z)\le Hs^{i\alpha},\qquad
 |b_{i+1}-b_i|\le CHs^{i\alpha}\quad(i\ge0).
\end{equation}
The factor $Cs^{-\alpha}$ accounts for the single step at which the
smaller ball may first contain no two-phase point.
Summing the geometric series gives a limit $B_\sigma(z)$ and
\begin{equation}\label{eq:incident-vector-limit}
 |B_\sigma(z)-b_i(z)|\le C_\alpha d r_i^\alpha,
 \qquad |B_\sigma(z)-p_\sigma|\le C_\alpha d.
\end{equation}
Here $C_\alpha$ absorbs the fixed factors involving $R$ and $s$.
The argument includes $d=0$ by the zero-error case of the improvement
theorem.

\smallskip\noindent\emph{Comparison at two centers.}
Take distinct $z,y\in\Gamma_u^\sigma\cap B_{7/8}$ with
$2|z-y|\le R$ and let $i$ be the largest index with
$2|z-y|\le r_i$. Then $B_{r_i/2}(z)\subset B_{r_i}(y)$
and $r_i<2|z-y|/s$. Use the triangle inequality for the
weighted $L^2$ norm on $B_{r_i/2}(z)$, with normalization
$r_i^{-n-1}$ for both errors. It gives
\[
 \left(r_i^{-n-1}\int_{B_{r_i/2}(z)}u^\sigma\right)^{1/2}
 |b_i(z)-b_i(y)|\le2Hs^{i\alpha}.
\]
By \eqref{ASWT20amasslower} applied to $u_{r_i,z}$ the
factor on the left is at least $(c_n\lambda_\sigma)^{1/2}$.
Together with \eqref{eq:incident-vector-limit} and the upper bound for $r_i$,
this proves
\begin{equation}\label{ASWT26vectors}
 |B_\sigma(z)-B_\sigma(y)|\le C_\alpha d |z-y|^\alpha.
\end{equation}
For $2|z-y|>R$ use
\[
 |B_\sigma(z)-B_\sigma(y)|\le2C_\alpha d
 \le2C_\alpha d(2/R)^\alpha|z-y|^\alpha.
\]
Only the lower mass bound for the phase under consideration has been used.

\smallskip\noindent\emph{Identification of every tangent.}
Fix $u,z$ and any sequence $r\searrow0$. The locally
Lipschitz bound in Proposition \ref{LipProp}, together with
$u(z)=0$, bounds $u_{r,z}$ on every fixed ball (the bound can
depend on the fixed $u$). Lemma \ref{ASWcompactness} and a
diagonal extraction give local uniform and strong local $W^{1,2}$
convergence to a global minimizer $v$ with $v(0)=0$.
We still have $0\in\partial\{\sigma v>0\}$: otherwise $v^\sigma$ would
vanish in a ball about zero, so uniform convergence and
\eqref{ASWclearing} would exclude $u_{r,z}^\sigma$ on a smaller
ball, contradicting $z\in\Gamma_u^\sigma$.
For each fixed $L\ge1$, take $i$ with $r_{i+1}<Lr\le r_i$,
for $r$ sufficiently small. Restriction and scaling show
\[
 L^{-n-1}\int_{B_L} u_{r,z}^\sigma
         |\nabla u_{r,z}-b_i(z)|^2
 \le s^{-n-1} H^2 s^{2i\alpha}\longrightarrow0.
\]
Uniform convergence of the weights and strong $L^2$ convergence
of the gradients give
\[
 \int_{B_L}v^\sigma|\nabla v-B_\sigma(z)|^2=0
 \quad\Longrightarrow\quad
 \nabla v=B_\sigma(z)\quad\hbox{on }\{\sigma v>0\},
\]
first almost everywhere, then pointwise by phase harmonicity.

If $B_\sigma(z)=0$, a nonempty component is constant and, by
continuity, both open and closed in $\R^n$, contrary to $v(0)=0$.
Otherwise $v=B_\sigma(z)\cdot x+c_U$ on each component $U$.
Continuity makes $U$ relatively closed in
$\{\sigma(B_\sigma(z)\cdot x+c_U)>0\}$: a limit point there has
a phase ball meeting $U$, hence belongs to $U$. Connectedness
gives equality with this half-space. Two such oriented half-spaces
intersect, so the component is unique; its boundary contains zero,
and $c_U=0$. This proves
\eqref{eq:sheet-tangent}.

At a one-phase point the other phase is absent in a neighborhood,
so the tangent is a one-phase profile. At a two-phase point the
iteration and the preceding identification apply to both signs on
the same rescaling sequence. The two oriented half-spaces are
disjoint; their boundary hyperplanes pass through zero, hence their
signed gradients must point in the same direction. In both cases
Lemma \ref{structureofTP} gives $|B_\sigma(z)|\ge\beta_\sigma$.
The tangent is determined by these vectors and by the phases whose boundaries contain $z$; every convergent subsequence has this limit. Compactness
therefore gives convergence for the full family of radii, and the
identification is independent of every admissible choice in the
iteration.

By reducing $d_\alpha$ in \eqref{eq:incident-vector-limit}, the lower bound for
$|B_\sigma(z)|$ excludes $a_\sigma=0$ when $z\in\Gamma_u^\sigma$.
Since $p_\sigma=a_\sigma e_n$, the inequality
$|v/|v|-w/|w||\le2|v-w|/|v|$ for nonzero vectors $v,w$,
applied with $v=B_\sigma(z)$, proves \eqref{eq:sheet-normal-bounds}
from \eqref{eq:incident-vector-limit} and \eqref{ASWT26vectors}. The constants depend
on the lower bound $\beta_\sigma$, not on an upper slope bound.

\smallskip\noindent\emph{Strict cones.}
On a compact set of unit directions with
$\sigma N_\sigma(z)\cdot h>0$, the tangent part is bounded below
by a positive number. Local uniform convergence proves phase
membership for all sufficiently small $r>0$ on the entire set.
For a compact set with $\sigma N_\sigma(z)\cdot h<0$, choose
$\rho>0$ so that every $B_\rho(h)$ is in the opposite open
half-space of the tangent. The limiting part vanishes throughout
these balls. Uniform convergence on a fixed larger ball gives
$\sup_{B_\rho(h)}u_{r,z}^\sigma\le\varepsilon_n\lambda_\sigma\rho$
for all $h$ in the set and all sufficiently small $r$.
By \eqref{ASWclearing}, $u_{r,z}^\sigma=0$ on $B_{\rho/2}(h)$.
Thus $z+rh$ lies outside the closure of the phase, as asserted.
\end{proof}

\begin{corollary}[Graphs and tangency of the phase boundaries]\label{FreeBoundaryRegularity}
Fix $0<\alpha<1/2$ and $\lambda_\pm>0$. Let $u$ minimize on $B_1$
and assume that a pair of admissible gradients $p_\pm=a_\pm e_n$
(after rotation) satisfies $M(u,p_\pm,1,0)\le d\le d_\alpha$.
This includes the minimum error over all admissible gradients by
Lemma \ref{ASWfitcontract}. For each sign $\sigma$ such that $\Gamma_u^\sigma$ meets
$B_{1/2}$ there is a function $f^\sigma$ on $B'_{1/2}$ such that,
on $D=B'_{1/2}\times(-5/8,5/8)$,
\begin{equation}\label{eq:sheet-coverage}
 \begin{split}
 \Gamma_u^\sigma\cap D
   &=\{(x',f^\sigma(x')):x'\in B'_{1/2}\},\\
 \Omega_u^\sigma\cap D
   &=\{x\in D:\sigma(x_n-f^\sigma(x'))>0\},\\
 \|f^\sigma-f^\sigma(0)\|_{C^{1,\alpha}(B'_{1/2})}
   &\le C_\alpha d.
 \end{split}
\end{equation}
The constants and threshold depend only on $n,\lambda_\pm,\alpha$.
A description in a ball is obtained by intersecting both sides
of the corresponding equality with that ball. If
$0\in\Gamma_u^\pm$, then $f^\pm(0)=0$. When both graphs
occur, $f^-\le f^+$ and $\nabla f^-=\nabla f^+$ at equality.
In particular, at a two-phase origin both full $C^{1,\alpha}$
norms are bounded by $C_\alpha d$.
\end{corollary}

\begin{proof}
\emph{Crossing on line segments.}
Use Lemma \ref{lem:incident-sheet-jets}. On the entire boundary of the chosen phase in $B_{7/8}$ one has $N_n\ge1/2$ and
$|N'|\le C_\alpha d$, after reducing $d_\alpha$ (we omit the
index $\sigma$ here). Choose $L=C_\alpha d$ with the constant
large enough that
\[
 \sigma h_n>L|h'|\quad\Longrightarrow\quad
 \sigma N(z)\cdot h>0
\]
for every such boundary point and nonzero direction $h$.
Choose $d_\alpha$ so that $L<1/8$. The opposite direction has
negative signed scalar product. This includes $L=0$ if $d=0$.
On a segment $x(t)=x_0+th\subset B_{7/8}$ with
$\sigma h_n>L|h'|$, each boundary parameter is a crossing from
outside $\overline{\Omega_u^\sigma}$ into $\Omega_u^\sigma$.
On compact segments these parameters form a closed discrete set,
including the one-sided endpoint condition, hence are finite.
Two consecutive crossings would require an intervening exit and
therefore another boundary parameter. Thus there is at most one.
By orienting a chord between any two phase-boundary points to have
$\sigma h_n>0$ when possible, we conclude that
\begin{equation}\label{eq:sheet-chord}
 |z_n-y_n|\le L|z'-y'|\quad
 (z,y\in\Gamma_u^\sigma\cap B_{7/8}).
\end{equation}
The length of the segment on which the crossing holds may depend on the
boundary point.

\smallskip\noindent\emph{Coverage.}
Fix a phase-boundary point $z\in B_{1/2}$ for the sign under consideration.
For every $x'\in B'_{1/2}$ the points $(x',\pm5/8)$ and the
segments joining them to $z$ lie in $B_{7/8}$, since the closed
cylinder with base radius $1/2$ and height $5/8$ lies there.
The absolute vertical differences exceed $1/8$, and the horizontal
differences are less than one. The segment to the endpoint with
height $\sigma5/8$ points strictly into the phase from $z$;
the opposite endpoint is reached strictly on the exterior side.
Indeed, any later boundary point on either segment would violate
\eqref{eq:sheet-chord}, and membership cannot change without a
boundary point. The vertical segment at $x'$ therefore joins the
phase to the exterior of its closure and meets the boundary.
By \eqref{eq:sheet-chord} the height is unique; call it
$f^\sigma(x')\in(-5/8,5/8)$. The crossing orientation gives
the phase equality in \eqref{eq:sheet-coverage}, and uniqueness
gives the boundary equality. The same chord estimate makes
$f^\sigma$ $L$-Lipschitz on the full disk.

\smallskip\noindent\emph{Differentiability and tangency.}
Let $z=(x',f^\sigma(x'))$. For any sequence $y'\to x'$ with
$y'\ne x'$, put $y=(y',f^\sigma(y'))$. Every limit of the unit
chord directions $(y-z)/|y-z|$ is perpendicular to $N(z)$.
Otherwise a subsequence would satisfy
$|N(z)\cdot(y-z)|\ge c|y-z|$ for some $c>0$. By
Lemma~\ref{lem:incident-sheet-jets}, such $y$ cannot lie on
the phase boundary when $|y-z|$ is sufficiently small.
By compactness of the sphere,
$N(z)\cdot(y-z)=o(|y-z|)$. The Lipschitz bound gives
$|y-z|\le\sqrt{1+L^2}|y'-x'|$. Since $N_n(z)\ge1/2$, we obtain
\[
 f^\sigma(y')-f^\sigma(x')=
 -\frac{N'(z)}{N_n(z)}\cdot(y'-x')+o(|y'-x'|).
\]
Hence the graph is differentiable at every point with
$\nabla f^\sigma(x')=-N'(z)/N_n(z)$. The map $N\mapsto-N'/N_n$
is Lipschitz on the part of the unit sphere with $N_n\ge1/2$.
The estimate \eqref{eq:sheet-normal-bounds} and the graph Lipschitz
bound therefore give
\[
 \sup_{B'_{1/2}}|\nabla f^\sigma|+
 [\nabla f^\sigma]_{C^\alpha(B'_{1/2})}\le C_\alpha d.
\]
Integration on the straight segment from zero to $x'$ also gives
$|f^\sigma(x')-f^\sigma(0)|\le C_\alpha d|x'|$.
This proves the claimed norm bound and, by uniqueness on the
vertical line, the zero intercept when the origin is on that phase boundary.

If both graphs occur, disjointness of the phases gives
\[
 f^+-f^-\ge0,\qquad
 f^+(x')=f^-(x')\ \Longrightarrow\
 \nabla f^+(x')-\nabla f^-(x')=0.
\]
This proves tangency and the full norm estimates at a common
origin. For $n=1$ the base disk is a singleton: the
crossing and coverage arguments apply to intervals, and the
statements about base derivatives have no content.
\end{proof}

\begin{remark}[Scaling, intercepts and the branch set]\label{rem:sheet-intercepts-branch}
The result at a general fitting ball $B_r(z)$ follows by
\eqref{eq:error-rescaling}. In the rotated coordinates the rescaled
graph is $\widetilde f(y')=(f(z'+ry')-z_n)/r$. Its
intercept-subtracted supremum equals the physical one divided by
$r$, its gradient supremum is unchanged, and its gradient
H\"older seminorm is the physical seminorm multiplied by $r^\alpha$,
on the corresponding base disks.

Both the location of the center and the presence of the phase in the
ball matter here. For example, take any contacting two-plane
translated to height $c\in(-1/2,1/2)$, with both slopes positive.
Its weighted error is zero and both graph intercepts equal $c$.
A separated critical pair with $c_-=0<c_+<1/2$ has zero error
and only one zero intercept even at the boundary center. An isolated
critical half-plane has no second phase boundary; $u=0$ has neither phase boundary and
has zero error for all admissible gradients. All these functions are minimizers
by Lemma \ref{structureofTP} or nonnegativity of the energy.
For the zero solution every direction gives the same error.

In a chart where both graphs occur, put
$U\coloneqq \{x'\in B'_{1/2}: f^-(x')<f^+(x')\}$. The one-phase points
in $D$ are precisely the two graph points over $U$. The two-phase
points are the common graph over the complement of $U$. The branch
set in $D$ is the common graph over the relative boundary
$\partial_{B'_{1/2}}U$. Indeed every contact point in the closure of
the one-phase set is approached by graph points over $U$, and
conversely the continuity of the graphs lifts every sequence in
$U$ approaching a point of its relative boundary to such a sequence
of one-phase points. The use of relative boundaries and the open
chart ensures that no artificial boundary of the cylinder is counted.
\end{remark}

%% file: sections/07_large_slopes.tex
\subsection{The height obtained by inverting a planar profile with large slopes}

In this subsection we allow either the fixed positive weights or
$(\lambda_+,\lambda_-)=(1,0)$. In the latter case the comparison
slopes are exactly
\[
 a_+=+\sqrt{2+a_-^2},\qquad a_-\ge0,
\]
with a common unit direction; no isolated negative comparison is
included. The numerical definition \eqref{eq:weighted-error} is
unchanged. For a pair with positive common excess write
\[
 A\coloneqq \max\{a_+,a_-\},\quad \Lambda\coloneqq \max\{\lambda_+,\lambda_-\},
 \quad S\coloneqq A^2-2\Lambda^2>0,
 \quad T(t)\coloneqq a_+t^+-a_-t^-.
\]
Thus both slopes are positive and $T$ has a Lipschitz inverse.

\begin{lemma}[Large-slope improvement]\label{ASWT26large}
Fix $0<\alpha<1$. There are $s\in(0,1/8)$, $A_0,C$ and
$\eta_0>0$, depending only on $n,\alpha$ and the fixed weights,
with the following property. Suppose $u$ minimizes on $B_1$,
$u(0)=0$, $|e|=1$, and
\[
 h=T^{-1}(u)-e\cdot x,\qquad
 \eta=\|h\|_{L^2(B_1)}\le\eta_0,
 \qquad A\ge A_0.
\]
There are admissible slopes $a_{\pm,*}$ with positive common
excess and a unit direction $e_*$ such that
\begin{equation}\label{eq:large-height-step}
 \begin{split}
 |e_*-e|+\max_{\sigma=\pm}|a_{\sigma,*}/a_\sigma-1|&\le C\eta,\\
 s^{-1-n/2}\|T_*^{-1}(u)-e_*\cdot x\|_{L^2(B_s)}
   &\le s^\alpha\eta.
 \end{split}
\end{equation}
If $A\ge2A_0$ and $\eta_0$ is further decreased, iteration gives
a unit vector $N$ with $|N-e|\le C\eta$ and
\begin{equation}\label{ASWT26zero}
 |N\cdot x|\le C\eta |x|^{1+\alpha}
 \quad\text{whenever }u(x)=0,\quad |x|<1/2.
\end{equation}
Moreover, $0\in\Gamma_u''$. Every compact set of unit directions on
which $N\cdot v>0$, respectively $N\cdot v<0$, consists of
directions entering the positive, respectively negative, phase for
all sufficiently short positive steps.
\end{lemma}

\begin{proof}
Rotate so that $e=e_n$. The proof of
Lemma~\ref{ASWT20bquasiminimum} also applies to the present
zero-lower-weight problem. To check this directly, the completed
square has coefficient $a_\sigma^2$ on the phase of sign $\sigma$ and
coefficient $S$ on the zero set. The competitor $T(x_n+g)$ has the
same trace as $u=T(x_n+h)$, and the fluxes in
\eqref{ASWT18identity} cancel. Since every coefficient lies in
$[S,A^2]$, the result is
\[
 \int_D|\nabla h|^2\le\frac{A^2}{S}\int_D|\nabla g|^2
 \quad(g-h\in H^1_0(D)),\qquad D\Subset B_1.
\]
There is no division by a Bernoulli weight here. In particular
$Q=A^2/S\longrightarrow1$ as $A\longrightarrow\infty$ in
both settings. Require $A_0>\sqrt2\Lambda$ large enough that
$2\Lambda^2/(A_0^2-2\Lambda^2)\le\eta_n$. Then at every step
with $A\ge A_0$ the height has $Q\le1+\eta_n$ and finite
$L^2(B_1)$ norm, so Lemma~\ref{ASWT20bregularity} and
\eqref{ASWT20bharmonicerror} apply.

For $\eta=0$ keep the parameters. Otherwise take
$A_j\to\infty$, $0<\eta_j\to0$. By \eqref{ASWT20bholder}
and \eqref{ASWT20bharmonicerror}, $h_j/\eta_j$ is locally bounded
in $H^1\cap C^{0,1/2}$ and differs from its harmonic replacement
by $o(1)$ in gradient $L^2$. After extraction,
\[
 \begin{gathered}
 h_j/\eta_j\longrightarrow H,\qquad \Delta H=0,\quad H(0)=0,\\
 \hbox{locally uniformly and strongly in }H^1_{\rm loc}.
 \end{gathered}
\]
The Poisson formula on $B_{1/2}$ bounds
$g=\nabla H(0)$ and $\|D^2H\|_{L^\infty(B_{1/4})}$ dimensionally.

Define the updated parameters by
\begin{equation}\label{eq:large-canonical-update}
 \begin{split}
 e_{*,j}&=\frac{e_n+\eta_jg}{|e_n+\eta_jg|},\\
 S_{*,j}&=S_j+2A_j^2\eta_jg_n,\qquad
 a_{\sigma,*,j}=(2\lambda_\sigma^2+S_{*,j})^{1/2}.
 \end{split}
\end{equation}
Because $S_j/A_j^2\to1$ and $g$ is bounded, $S_{*,j}>0$
eventually. The direction change and the relative slope changes
are at most $C\eta_j$. Taylor expansion at each positive
$a_{\sigma,j}^2$ gives
\[
 \frac{a_{\sigma,j}}{a_{\sigma,*,j}}
 =1-\eta_jg_n+o(\eta_j),\qquad
 e_{*,j}=e_n+\eta_j(g-g_ne_n)+O(\eta_j^2).
\]
On either actual sign, $T_{*,j}^{-1}(u_j)$ is the old inverse
height $x_n+h_j$ multiplied by the corresponding slope ratio.
The two descriptions agree at a zero. Thus, locally uniformly,
\[
 \frac{T_{*,j}^{-1}(u_j)-e_{*,j}\cdot x}{\eta_j}
 \longrightarrow H(x)-g\cdot x.
\]
Choose, in this order,
\[
 s\in(0,1/8),\quad C_ns<\tfrac12s^\alpha,
 \qquad C\ge C_n
\]
with $C$ also bounding the parameter changes. Since
\[
 s^{-1-n/2}\|H-g\cdot x\|_{L^2(B_s)}\le C_ns,
\]
failure of \eqref{eq:large-height-step} for every $A_0,\eta_0$
would give $A_j\to\infty$, $0<\eta_j\to0$ contradicting
the preceding convergence at this fixed $s$. Thus $A_0,\eta_0$
may now be chosen.

Apply the step to $u(s^ix)/s^i$. Using
$|\log(1+t)|\le2|t|$ for $|t|\le1/2$, we obtain
\[
 \eta_i\le\eta s^{i\alpha},\qquad
 |e_{i+1}-e_i|+
 \max_{\sigma=\pm}|\log a_{\sigma,i+1}-\log a_{\sigma,i}|
 \le C\eta s^{i\alpha}.
\]
Keep $s$ and $A_0$ fixed and decrease $\eta_0$ until
$C\eta_0/(1-s^\alpha)<\log2$. The sum of the changes in the logarithm
of each slope is then less than $\log2$. Thus $A_i\ge A/2\ge A_0$
at every step, and summing the changes of direction gives
a unit limit $N=\lim_i e_i$ with
\[
 |N-e_i|\le C\eta s^{i\alpha}.
\]
The height estimate \eqref{ASWT20bholder} on $B_{1/2}$ at
scale $i$ gives an error bounded by the same quantity. For
$s^{i+1}/2\le |x|<s^i/2$ it follows that
\[
 \left|T_i^{-1}(u(x))-N\cdot x\right|
       \le C\eta |x|^{1+\alpha}.
\]
Here $T_i^{-1}$ is applied to the unscaled value; its positive
homogeneity accounts for the factor $s^i$. This proves
\eqref{ASWT26zero}, and the sign of $u(x)$ is that of $N\cdot x$
whenever the latter dominates the right-hand side. This holds uniformly for sufficiently small nonzero $x$ with $|N\cdot
x|\ge c|x|$, for any fixed $c>0$. In particular the rays in directions $N$ and $-N$ show
that both phases meet every neighborhood of zero.
\end{proof}

\begin{lemma}[Uniform height bounds at every zero in the interior]\label{ASWT26entry}
Let $u$ minimize on $B_1$ for either weight setting of this
subsection and put $U_2\coloneqq \|u\|_{L^2(B_1)}$. Suppose a pair of admissible gradients satisfies
$M(u,a_\pm e,1,0)\le d\le\sqrt{U_2}$, and a phase boundary
meets $B_{7/8}$. In the zero-lower-weight case require that
the positive boundary meets this ball. For all sufficiently
large $U_2$ the following conclusions hold. First,
\[
 cU_2\le\min_{\sigma=\pm} a_\sigma\le A\le CU_2.
\]
At every zero $z\in B_{7/8}$, with $R=1/16$, the rescaled
minimizer satisfies the hypotheses of the iterated assertion in
Lemma~\ref{ASWT26large}, and its height obeys
\begin{equation}\label{ASWT26rate}
 \eta_z=
 \left\|T^{-1}\left(\frac{u(z+R\,\cdot)}R\right)
                 -e\cdot x\right\|_{L^2(B_1)}
 \le C\frac d{U_2^{3/2}}.
\end{equation}
Constants and the large-$U_2$ threshold may depend on the fixed
weights, $n$ and the chosen exponent in that lemma. The center of the original ball need not be a zero, and the prescribed
gradients need not minimize the error.
\end{lemma}

\begin{proof}
We first record which estimates remain valid for
$(1,0)$. The continuity, phase harmonicity and sign
subharmonicity proofs in Lemma~\ref{ASWbasicfacts} require
only an upper bound for the penalties. The proof of nondegeneracy for $u^+$ also applies, since the competitor
leaves the negative phase unchanged. Moreover $u$ is harmonic in the interior of
$\{u\le0\}$: harmonic replacement on a ball there is nonpositive
by the maximum principle, so its potential is zero and equality
of Dirichlet energies follows from minimality. It follows that
every negative boundary point belongs to the positive boundary.
Indeed, in an open nonpositive region harmonicity and the strong
maximum principle exclude a zero adjacent to a strictly negative
point.

There is a local Lipschitz bound
\begin{equation}\label{eq:zero-weight-local-lipschitz}
 \|u\|_{C^{0,1}(B_{31/32})}\le C_n(1+U_2).
\end{equation}
For $n\ge2$ normalize by $1+U_2$. Both normalized penalties are
bounded. If linear growth at free boundary points failed, the
rescalings in \eqref{eq:last-crossing-radius}--\eqref{eq:entire-linear-bound}
would converge to a nonzero linear function through the origin. As in that
proof, subharmonicity of the two parts and Lemma~\ref{ACF} force their
rescaled ACF product to tend to zero. Both half-space parts of the
limiting linear function have strictly positive weighted energy, a
contradiction. This argument also applies when the negative penalty
vanishes. Interior harmonic gradient estimates now give
\eqref{eq:zero-weight-local-lipschitz} on
a fixed interior cover. For $n=1$, every positive or negative
affine component reaches an endpoint of the minimizing interval;
otherwise its two zero endpoint values would force it to vanish.
An affine component meeting a fixed interior interval and its
boundary has length bounded below toward an outer endpoint, so
its slope is bounded by its $L^2$ norm. Components containing the
whole interior interval obey the same bound by the elementary
norm equivalence for affine functions. This proves the claimed
estimate in dimension one. For positive weights use
Proposition~\ref{LipProp}.

At the specified point choose a phase whose boundary contains it and
whose penalty is positive. Its mass on a fixed ball of radius $R/2$ is
bounded below by \eqref{ASWT20amasslower}; the proof of that
bound uses nondegeneracy only for the chosen sign. The weighted
triangle inequality, the Lipschitz bound, and restriction of the
error give
\[
 a_\sigma\le C(1+U_2)+Cd,
 \qquad A\le a_\sigma+\sqrt2\Lambda.
\]
The second inequality also covers a pair of slopes with one zero entry in
the positive-weight problem. Hence $A\le C(1+U_2)$.

To prove the lower bound, take any sequence $U_{2,j}\to\infty$,
rotate the prescribed direction to $e_n$, and write $v_j\coloneqq u_j/U_{2,j}$.
Harmonic replacement on each compact ball changes its gradient by
at most $C/U_{2,j}$ in $L^2$, by minimality. Local compactness and
the interior estimates for the harmonic replacements therefore
give local uniform and strong local $H^1$ convergence to a
harmonic function $v$. There is no loss of norm at the outer
boundary. Indeed the weighted error and the upper slope bound give
\[
 \int_{B_1}|v_j||\nabla v_j|^2
 \le \frac{2d_j^2}{U_{2,j}^3}
       +2\left(\frac{A_j}{U_{2,j}}\right)^2\int_{B_1}|v_j|
 \le C.
\]
For $F_{j,m}=\min(|v_j|,m)^{3/2}$ the chain rule gives
\[
 \|\nabla F_{j,m}\|_2^2\le\tfrac94
       \int_{B_1}|v_j||\nabla v_j|^2\le C,
 \qquad \|F_{j,m}\|_1\le C\|v_j\|_2^{3/2}=C.
\]
Poincar\'e and monotone convergence therefore yield
\[
 \int_{B_1}|v_j|^3\le C,
 \qquad \int_E|v_j|^2\le C|E|^{1/3}.
\]
Thus $\|v\|_{L^2(B_1)}=1$ by interior convergence and then
shrinking the outer collar.

After extraction both $a_{\sigma,j}/U_{2,j}$ have the same limit
$t\ge0$, by the relation between the two slopes (a sequence of one-phase slope pairs gives $t=0$). On every compact subset of $\{v\ne0\}$, the
scaled weighted error tends to zero and the weight is bounded
below; consequently $\nabla v=te_n$ there. Analyticity of the
nonzero harmonic function $v$ gives this identity throughout
$B_1$. A subsequential limit of the original boundary points
lies in $\overline{B_{7/8}}$ and is a zero of $v$ by local
uniform convergence. Therefore $t>0$: otherwise $v$ would be
the zero constant, contrary to its norm. This excludes every
sequence with vanishing lower ratio, and proves the two-sided
slope bounds.

For moving zeros $z_j\in B_{7/8}$ with $z_j\to z$,
$v(z)=0$ and $\nabla v=te_n$. In the rotated frame
\[
 h_j(x)=T_j^{-1}\left(\frac{u_j(z_j+Rx)}R\right)-x_n
 \longrightarrow \frac{v(z+Rx)}{Rt}-x_n=0
 \quad\text{uniformly on }\overline B_1.
\]
Indeed $7/8+R<1$ and both $a_{\sigma,j}/U_{2,j}\to t>0$.
Each $h_j$ is in $H^1(B_1)\cap C(B_1)$ by interior Lipschitz
regularity, vanishes at zero and satisfies the height comparison
of Lemma~\ref{ASWT26large} with $Q_j\to1$. Thus the smallness
conditions of Proposition~\ref{ASWT20ccoercivity} hold for the
defect $h_j$, uniformly over the moving zeros by this subsequence
argument. Suppressing $j$, on the phase $\sigma$ one has
\[
 |x_n+h|\,|\nabla h|^2
 =a_\sigma^{-3}
   \left(\frac{u(z+Rx)}R\right)^\sigma
   |\nabla u(z+Rx)-a_\sigma e_n|^2.
\]
On the zero set the left side vanishes. Hence
\[
 \eta_z^2\le C R^{-n-1}U_2^{-3}d^2.
\]
This is \eqref{ASWT26rate}. Increasing the large-$U_2$ threshold
also gives $A\ge2A_0$ and the small height threshold needed
for iteration, simultaneously at every such $z$.
\end{proof}

\begin{corollary}[Common graph at large norm]\label{cor:large-common-graph}
Under the hypotheses of Lemma~\ref{ASWT26entry}, with $U_2$
sufficiently large as in that lemma, rotate the
supplied direction $e$ to $e_n$. If a phase boundary meets
$B_{1/2}$, there is a single common zero graph on $B'_{1/2}$
in this frame. On $D=B'_{1/2}\times(-5/8,5/8)$ both boundaries
equal this graph, with the positive phase above and the negative
phase below. For every fixed $0<\alpha<1$,
\begin{equation}\label{eq:large-graph-rate}
 \|f-f(0)\|_{C^{1,\alpha}(B'_{1/2})}
 \le C_\alpha E,\qquad E=d/U_2^{3/2},
\end{equation}
provided the large-$U_2$ cutoff is chosen for that exponent.
\end{corollary}

\begin{proof}
Lemma~\ref{ASWT26entry} and the iterated estimate apply at
every zero in $B_{7/8}$. Thus all those zeros are contacts, with
strict positive and negative cones, and their normals differ
from $e_n$ by at most $C_\alpha E$. The line-segment crossing
argument in the proof of Corollary~\ref{FreeBoundaryRegularity}
uses only these cones. With $L=C_\alpha E<1/8$ it gives
\[
 |z_n-y_n|\le L|z'-y'|
 \quad(u(z)=u(y)=0,\ z,y\in B_{7/8}).
\]
As in that proof, every zero on a segment steeper than $L$ is
an isolated crossing from the negative to the positive phase;
compactness and the crossing orientation give at most one zero.
Join a fixed zero in $B_{1/2}$ to $(x',\pm5/8)$ for any
$x'\in B'_{1/2}$. Both segments stay in $B_{7/8}$, and their
vertical differences exceed $1/8$ while their horizontal
differences are less than one. Their endpoints lie in the two
opposite phases. Each vertical segment consequently has one
zero, proving the claimed exact graph and phase equalities.

At each graph point, \eqref{ASWT26zero} on $B_R(z)$ implies
that all limiting chord directions are perpendicular to its
normal. As the normal's last component is bounded below, the
Lipschitz graph is differentiable everywhere with
$\nabla f=-N'/N_n$. For two graph points at distance less
than $R/2$, the same estimate gives the Taylor remainder
\[
 |f(y')-f(x')-\nabla f(x')\cdot(y'-x')|
       \le C_\alpha E|x'-y'|^{1+\alpha}.
\]
For larger distances this follows from the slope bound, with
an additional fixed power of $R^{-1}$. To recover the gradient
seminorm even near the rim, let $\ell=|x'-y'|\le1/4$.
The ball of radius $\ell/2$ centered at $(1-2\ell)x'$ is
contained in $B'_{1/2}$, and its points are within $C\ell$
of both $x'$ and $y'$. On this ball the two tangent affine
functions differ by at most $C_\alpha E\ell^{1+\alpha}$.
Taking differences on diameters bounds the difference of their
gradients by $C_\alpha E\ell^\alpha$. For $\ell>1/4$ use
the slope bound directly. Integrating the slope from zero gives
the intercept-subtracted value bound. In dimension one the base
consists of one point, and the derivative assertions are empty.
\end{proof}

\subsection{A norm-scaled estimate and an exponent-independent radius}

\begin{lemma}[Norm-scaled phase boundary estimate]\label{OptimalEstLem}
Fix positive weights and $0<\alpha<1/2$. There are
$\delta_\alpha,C_\alpha>0$, depending only on these parameters
and $n$, such that the following holds. Let $u$ minimize on $B_1$, put
$U_2\coloneqq \|u\|_{L^2(B_1)}$ and suppose a pair of admissible gradients
$p_\pm=a_\pm e_n$ satisfies
\[
 M(u,p_\pm,1,0)\le\delta\sqrt{U_2},
 \qquad 0\le\delta\le\delta_\alpha.
\]
All coverage and ordering conclusions of
Corollary~\ref{FreeBoundaryRegularity} hold, and every phase boundary
meeting $B_{1/2}$ satisfies
\begin{equation}\label{eq:norm-scaled-sheet-bound}
 \|f^\pm-f^\pm(0)\|_{C^{1,\alpha}(B'_{1/2})}
 \le C_\alpha\delta.
\end{equation}
At a two-phase origin both full norms have this bound. For
sufficiently large $U_2$, if a phase boundary meets $B_{1/2}$, both phase boundaries
coincide in the stated cylinder and the right side can be
replaced by $C_\alpha\delta/U_2$. If $U_2=0$, there is no phase boundary.
\end{lemma}

\begin{proof}
Let $K\ge1$ be the cutoff in Lemma~\ref{ASWT26entry} and
Corollary~\ref{cor:large-common-graph}, and choose
\[
 \delta_\alpha\le\min\{1,d_\alpha/\sqrt K\},
\]
where $d_\alpha$ is the threshold in
Corollary~\ref{FreeBoundaryRegularity}. For a phase boundary meeting $B_{1/2}$ the hypothesis of incidence in $B_{7/8}$ is automatic.
With $d=\delta\sqrt{U_2}$ the two estimates are
\[
 U_2\ge K:\quad C_\alpha\delta/U_2,
 \qquad 0<U_2<K:\quad C_\alpha\sqrt K\,\delta.
\]
Absorb $\sqrt K$ into $C_\alpha$. The zero function has empty
boundary. Finally, a contacting two-plane
translated to height $1/4$ has zero error but nonzero intercept,
even for arbitrarily large common excess. Thus subtracting the
intercept is necessary when the center does not lie on the phase boundary.
\end{proof}

\begin{corollary}[A common radius for all exponents below one half]
\label{branch-point-regularity}
Let $\lambda_\pm>0$ be fixed and let $K<\infty$. There is
$\rho=\rho(n,\lambda_\pm,K)>0$ such that, for every minimizer
with $\|u\|_{L^2(B_1)}\le K$ and every
$z\in\Gamma_u''\cap B_{1/2}$, the boundaries of the two phases in
$B_\rho(z)$ are restrictions of two graphs through $z$, tangent
there, of class $C^{1,\alpha}$ for every $0<\alpha<1/2$.
The same radius works for all these exponents. No uniform bound
for their seminorms as $\alpha\uparrow1/2$ is asserted.
\end{corollary}

\begin{proof}
First fix exponent $1/4$. The uniform assertion in
Lemma~\ref{ASWglobalcontact}, applied on a slightly larger rescaled ball, gives a uniformly small weighted error on
$B_{4\rho}(z)$ for sufficiently small $\rho$. To see explicitly
why the error is small, a contrary sequence with radii tending to
zero has a globally Lipschitz limit by the common family bound.
Both phases persist at the moving contact center, and the global
classification makes the limit a contacting two-plane.
Local uniform convergence and strong $W^{1,2}$ convergence on
$B_2$ imply convergence of the weighted error on $B_1$ evaluated
at that limiting pair. The gradients of the limiting plane thus give the required small error
on the rescaled balls. The compactness and the threshold
are uniform in the bounded family.

Apply Corollary~\ref{FreeBoundaryRegularity} on $B_{4\rho}(z)$,
choosing the initial tolerance so that both graph slopes are below $1/8$.
This gives graphs over the disk of physical radius $2\rho$,
through $z$ and tangent wherever they meet. Over the closed disk
of radius $\rho$ the graphs lie inside $B_{2\rho}(z)$, within
the region of Lemma~\ref{lem:incident-sheet-jets}. The radius
is now fixed.
Fix $0<\alpha<1/2$. At each point of these closed smaller
graphs, Lemma~\ref{lem:incident-sheet-jets} gives a unique
tangent with locally uniform and strong local gradient
convergence. At a two-phase point use the two gradients of the tangent profile. At a
one-phase point take the critical slope on the phase present and zero on
the other side. On a sufficiently small ball
about the point the weighted error for these gradients is below
the new threshold. The graph corollary again gives the
desired local exponent.

These are local representations of the same graphs. In the original
frame, $\nabla f=-N'/N_n$ preserves their regularity since
$N_n\ge c>0$. A finite cover of the closed smaller graphs has
a Lebesgue number $l_\alpha>0$ in the base disk, using the
Lipschitz bound to pull the cover back to the base. For pairs closer than
$l_\alpha$ use the local estimates; for other pairs use
$2\|\nabla f\|_\infty/l_\alpha^\alpha$. Hence the graphs are
$C^{1,\alpha}$ on the original disk. The radius $\rho$, chosen
at exponent $1/4$, is unchanged; the seminorm may depend on $\alpha$.
\end{proof}

%% file: sections/08_zero_lower_weight.tex
\section{The positive free boundary when the negative weight vanishes}
\label{sec:zero-lower-weight}

Here $u$ minimizes
\[
 J_0(u;B)=\int_B\left(\tfrac12|\nabla u|^2+\chi_{\{u>0\}}\right)\,dx,
\]
with no sign restriction on the competitors. Only the positive phase carries
a volume penalty. The two prescribed gradients $a_\pm e$ have a common direction
$e$ and satisfy $a_+=\sqrt{2+a_-^2}$, $a_-\ge0$. Put
\[
 w\coloneqq u/\sqrt2,\qquad F\coloneqq \partial\{w>0\},\qquad
 P_b(t)\coloneqq \sqrt{1+b^2}\,t^+-bt^-,\quad b\ge0.
\]
In terms of $w$ the energy on $B$ is
$\int_B(|\nabla w|^2+\chi_{\{w>0\}})\,dx$. The corresponding plane
is $P_b(x\cdot e)$ with $b=a_-/\sqrt2$, and
\[
 M(w,(a_\pm/\sqrt2)e,1,0)=2^{-3/4}M(u,a_\pm e,1,0).
\]
For $b>0$, the profile has a nonzero slope on each side of its
zero plane. At $b=0$, it reduces to $t^+$. The proof must also
cover arbitrarily small positive $b$, so the estimates for the positive
boundary must remain uniform as $b\searrow0$.
Our argument adapts the method of De Silva, Ferrari and Salsa
\cite[Sections~3--6]{DSFS} to minimizers with zero source.
We give the comparison proofs below to keep track of the
constants as the negative slope tends to zero.
Corollary~\ref{ACFACfreeboundaryreg} uses these estimates to deduce
regularity of the positive free boundary from small weighted gradient
error, uniformly as the negative slope tends to zero.

\subsection{Comparison at the positive boundary and initial trapping}

We first verify the viscosity comparison conditions of
\cite[Definitions~2.1--2.3]{DSFS} directly from minimality.
In the comparison from above the touching function can have a
vanishing negative part.
\begin{lemma}[Comparison at the positive free boundary]\label{lem:signed-interface-tests}
A minimizer $w$ as above is harmonic in $\{w>0\}$ and in
the interior of $\{w\le0\}$. It obeys the following interface
tests. If a function that is smooth up to both sides of a smooth
interface touches $w$ at a point of $F$, and its expansion in
the positive normal direction is
$Pt^+-Qt^-+o(|x|)$ with $P>0$, $Q\ge0$, then
\[
 \begin{aligned}
 P^2-Q^2&\le1&&\hbox{for a touch from below},\\
 P^2-Q^2&\ge1&&\hbox{for a touch from above}.
 \end{aligned}
\]
In particular an upper test with zero negative part is allowed.
\end{lemma}

\begin{proof}
Harmonicity in the nonpositive interior and the local Lipschitz
bound were proved in Lemma~\ref{ASWT26entry}; phase harmonicity
and nondegeneracy of the positive phase follow from Lemma~\ref{ASWbasicfacts}
with just the positive penalty. In the compactness proof of
Lemma~\ref{ASWcompactness}, the multiplicative identity gives
local strong gradient convergence before any indicator limit.
Comparison in a thin annulus gives convergence of the positive indicator
and limiting minimality on arbitrary relatively compact open
sets. Nondegeneracy ensures that the center remains on the positive free
boundary in the limit.
No convergence of the negative indicator is required.
The two variations in the proof
of Lemma~\ref{WeissMonFormula} also apply when the negative
penalty is zero. Lipschitz growth bounds the density, and energy
and surface terms converge on fixed balls. Every tangent at a
positive boundary point is consequently a degree-one homogeneous
minimizer, with a nonempty positive phase.

In dimension one a homogeneous tangent is affine on each
half-interval. The touching inequality puts its positive
side on the positive half-interval; a second positive side
would be a positive cusp, excluded by strict Dirichlet decrease
under harmonic replacement. Thus it is
$a t^+-b t^-$ with $a>0$, $b\ge0$. Moving the common
endpoint gives $a^2-b^2=1$. The touching inequalities give
$P\le a,Q\ge b$ from below and $P\ge a,Q\le b$ from above,
proving both assertions. We may therefore assume $n\ge2$
for the ACF argument below.

Translate the touching point to zero and rotate the positive
normal to $e_n$, writing $t=x_n$. Let $v$ be such a tangent.
For an upper touch, $v^+$ is supported in $\{t\ge0\}$.
The ACF functional of $v^+$ and $t^-$ is positive and constant,
by homogeneity. Lemma~\ref{ACF} makes $v^+=a t^+$, with
$a>0$. For a lower touch, $v\ge Pt$ on $t>0$, so $v$ is
harmonic there and nonnegative on its flat boundary. Green's
identity with $t$ gives
\[
 0=\int_{\partial B_r^+}(v\partial_\nu t-t\partial_\nu v)
   =-\int_{B'_r}v,
 \qquad v|_{B'_r}\ge0,
\]
since the spherical integrand vanishes by homogeneity. To justify
the identity, first cut at $t=\varepsilon$ and use
$\varepsilon\partial_t v\to0$ from the Lipschitz bound.
Thus the trace vanishes. Odd reflection
makes the upper harmonic function linear, again $v=at$ for
$t>0$.

In the lower-touch case a nontrivial positive part below the
disk, extended by zero above, would be subharmonic by harmonic
comparison. Apply ACF to that part and $t^+$: homogeneity and
the equality case would make it a multiple of $t^-$. Two
positive half-spaces are impossible for a minimizer. Indeed
harmonic replacement of this nonnegative, nonharmonic function
on a ball strictly lowers Dirichlet energy; its positive
indicator, and that of the strictly positive replacement, equal
one almost everywhere, so the potential does not increase.
Thus in both touching cases the lower half-space is nonpositive.
There $v$ is harmonic, has zero trace on the disk, and is
homogeneous of degree one. Odd reflection gives
\[
 v=a t^+-b t^-,\qquad b\ge0.
\]
The common interface displacement calculation in
Lemma~\ref{structureofTP}, now for
$\int(|\nabla v|^2+\chi_{\{v>0\}})$, gives
$a^2-b^2=1$, including $b=0$.
The touching inequalities give
\[
 \begin{aligned}
 \hbox{lower touch}:&\quad P\le a,\ Q\ge b
      \quad\Longrightarrow\quad P^2-Q^2\le a^2-b^2=1,\\
 \hbox{upper touch}:&\quad P\ge a,\ Q\le b
      \quad\Longrightarrow\quad P^2-Q^2\ge a^2-b^2=1.
 \end{aligned}
\]
A lower comparison with a positive side forces its zero
touch to be in $F$. An upper comparison touching at $F$ must
have its own interface there, since positive points approach
the touching point. These observations justify using the tests
at the contacts when we translate the test functions below.
\end{proof}

The compactness argument below is analogous to that of De Silva,
Ferrari and Salsa \cite[Lemma~2.7]{DSFS}, who deduce uniform
approximation by a two-plane solution from geometric flatness.
Here a bound on the weighted gradient error gives trapping between
translates of a plane, with the same direction at every center.
\begin{lemma}[Two initial alternatives]\label{lem:signed-entry-alternatives}
Fix a bound $K$ on $\|u\|_{L^2(B_1)}$ and rotate the prescribed direction $e$ to $e_n$ once for all centers.
There is $L=L(n,K)$
such that, for every sufficiently small prescribed
$\varepsilon>0$, a sufficiently small weighted gradient error on $B_1$
gives the following at each $z\in F\cap B_{7/8}$.
For $R=1/16$ write $w_z(x)\coloneqq w(z+Rx)/R$. In these axes either
\begin{equation}\label{eq:signed-two-sided-entry}
 P_b(x_n-\varepsilon)\le w_z\le P_b(x_n+\varepsilon)
 \quad\hbox{on }B_1,\qquad 0<b\le L,
\end{equation}
or
\begin{equation}\label{eq:signed-degenerate-entry}
 (x_n-\varepsilon)^+\le w_z^+\le(x_n+\varepsilon)^+,\qquad
 \sup_{B_1}w_z^-\le\varepsilon^2.
\end{equation}
The threshold for the weighted error depends only on $n,K,\varepsilon$.
\end{lemma}

Figure~\ref{fig:entry-bounds} shows the two comparisons on a vertical
line. In \eqref{eq:signed-degenerate-entry} the trapping applies to
$w_z^+$, and a separate bound controls $w_z^-$.
\input{figures/10_entry_bounds}

\begin{proof}
The lower bound for the mass of the positive phase in the proof of
Lemma~\ref{ASWT26entry} and the Lipschitz estimate together give uniform
bounds for the two slopes. Suppose the
assertion fails along a sequence whose original errors tend to
zero. Extract the bounded slopes and the moving centers, and use
local uniform and strong gradient compactness on a slightly
larger ball than the rescaled $B_1$. Nondegeneracy gives $0\in\partial\{w_0>0\}$ for the limiting function
$w_0$. The vanishing error says that
the gradient equals the prescribed limiting vector in each nonempty phase.

The positive slope is at least one, since $w=u/\sqrt2$ and
$a_+^2=2+a_-^2$. Each positive component of the limit fills a cap
of the form $\{x_n>c\}$ intersected with the ball. These caps are
nested, so there is only one such component. Its boundary contains
the origin, hence $c=0$. On the lower half-ball the limit is
nonpositive and harmonic. By the strong maximum principle it is
either identically zero or strictly negative there. In the latter
case the vanishing gradient error makes it affine, with zero trace
on the disk.
The displacement identity in Lemma~\ref{lem:signed-interface-tests}
then identifies the limit as $P_b(x_n)$, $b\ge0$.

If $b>0$, the limiting $b$ is fixed on this subsequence.
A uniform error at most $b\varepsilon$ gives
\eqref{eq:signed-two-sided-entry}, since both slopes are at
least $b$. If $b=0$, uniform convergence gives
the negative supremum bound and the lower positive trapping.
For the upper positive trapping, first exclude the positive phase on $x_n\le-\varepsilon/2$, using uniform convergence and
nondegeneracy of the positive phase on a finite cover of that compact region
inside the larger ball. On $x_n\ge-\varepsilon/2$,
uniform convergence with error at most $\varepsilon/2$
gives the upper inequality; on the remaining lower region the
positive part is zero. This proves
\eqref{eq:signed-degenerate-entry}, contradicting the chosen
sequence in either case.
\end{proof}

\subsection{Improvement of flatness in the two cases}
\label{ASWT35pair}

The two assertions follow the proofs of De Silva, Ferrari
and Salsa \cite[Lemmas~5.1 and~5.2]{DSFS}. The oscillation
argument adapts their Harnack inequalities
\cite[Theorems~4.1 and~4.4]{DSFS}. We retain the dependence
of the change in the negative slope on that slope itself.
\begin{lemma}[Improvement of the two flatness bounds]\label{lem:signed-direct-gains}
Let $w$ be continuous, harmonic in its positive set and in the
interior of its nonpositive set, and satisfy the interface tests
of Lemma~\ref{lem:signed-interface-tests}. Suppose $0\in F$.
Fix $L<\infty$. For every sufficiently small fixed $s>0$ there
is $\varepsilon_s>0$ such that, if
$0<\varepsilon\le\varepsilon_s$, the following hold.

If $0<b\le L$ and
$P_b(x_n-\varepsilon)\le w\le P_b(x_n+\varepsilon)$
on $B_1$, there are a unit $\nu$ and $b_1>0$ such that
\begin{equation}\label{eq:signed-pair-gain}
 \begin{split}
 P_{b_1}(x\cdot\nu-s\varepsilon/2)
 &\le w(x)\le
 P_{b_1}(x\cdot\nu+s\varepsilon/2)\quad(x\in B_s),\\
 |\nu-e_n|&\le C\varepsilon,\qquad
 |b_1-b|\le Cb\varepsilon.
 \end{split}
\end{equation}
If instead \eqref{eq:signed-degenerate-entry} holds, the
conclusion is
\begin{equation}\label{eq:signed-positive-gain}
 (x\cdot\nu-s\varepsilon/2)^+
 \le w^+(x)\le(x\cdot\nu+s\varepsilon/2)^+\quad(x\in B_s),
 \qquad |\nu-e_n|\le C\varepsilon.
\end{equation}
The constant $C$ and the allowable range of $s$ depend only on
$n,L$. No positive lower bound for $b$ is imposed, and the second
assertion makes no improved assertion about $w^-$.
\end{lemma}

\begin{proof}
\smallskip\noindent\emph{Oscillation reduction.}
In the first case set
$H\coloneqq (P_b^{-1}(w)-x_n)/\varepsilon$ on the whole ball.
In the second set $H\coloneqq (w^+-x_n)/\varepsilon$ only on
$D=\overline{\{w>0\}}$, relative to the ball.
In both cases $|H|\le1$. In translated and rescaled coordinates
put $q\coloneqq x_n+c$ and take trapping planes at $q,q+h$, $0<h\ll1$.
In the degenerate case assume also $\sup w^-\le h^2$ and a center
in $D$. We shall reduce the width on $B_{1/32}$ to $\theta h$,
where $\theta=\theta(n,L)<1$.

If $|c|\ge1/10$, one sign is fixed on $B_{1/16}$ for small
$h$. In the degenerate case the negative alternative is
excluded by the center being in $D$. The two nonnegative
harmonic differences from the affine bounds, divided by the
corresponding positive slope, sum to $h$. One is at least
$h/2$ at the center; harmonic Harnack reduces the width on a
smaller ball by a fixed fraction. If $|c|<1/10$, use the
same argument at $y=e_n/4$ on $B_{1/16}(y)$, which is
entirely in the positive phase. On $B_{1/32}(y)$ one of the
bounds improves by $d h$, with a fixed $d>0$.

On the annulus $1/32<|x-y|<2/3$ take
\[
 \psi(x)=c_m\bigl(|x-y|^{-m}-(2/3)^{-m}\bigr),\qquad m>n,
\]
normalized to be one on the inner sphere and zero on the outer.
Then $\Delta\psi>0$, and $\partial_n\psi$ is bounded below
by a positive number where $|x_n|\le1/8$. Choose $0<k<d$.
According to the improved bound at $y$, slide, for $0\le l\le k$,
one of
\[
 R=q+kh(\psi-1)+lh,\qquad
 R=q+h-kh(\psi-1)-lh.
\]
In the two-slope case compare with $P_b(R)$. Ordering holds
at $l=0$ and on both rims throughout the slide; it is strict
on the rims for $l<k$. The side Laplacians have the strict
sign of a lower or upper comparison. At $R=0$ its squared
jump is $|\nabla R|^2$, greater than one for the lower slide
and less than one for the upper slide. Off $R=0$, a contact contradicts the harmonic maximum principle.
A lower zero contact lies in $F$ by the positive side of the test.
An upper zero contact also lies in $F$: otherwise harmonicity and
$w\le0$ force $w=0$ nearby, contradicting the negative test side.
The interface tests exclude the remaining contacts.

For the degenerate upper slide compare $R$ with $w^+$ on
$D$. A zero contact gives the forbidden upper test $R^+$
with slope less than one. For the lower slide use
$R^+-Mh^2R^-$, with $M$ fixed and large. The required negative
ordering follows from
\begin{equation}\label{eq:signed-negative-halfball}
 w^-\le C h^2 q^-\quad\hbox{locally on }B_{11/12}.
\end{equation}
The subharmonic function $w^-$ vanishes on $q\ge0$. At each nearby
projection onto $q=0$, compare on a fixed lower half-ball with the
odd harmonic extension of hemisphere values $h^2,-h^2$.
It is nonnegative below and has derivative $O(h^2)$ near its disk;
away from the disk use $\sup w^-\le h^2$. This proves
\eqref{eq:signed-negative-halfball} and the initial and rim
inequalities for large $M$. The jump of
the lower test is
$(1-M^2h^4)|\nabla R|^2>1$ for small $h$. Its zero contacts
belong to $F$ by its positive side and are excluded. Both
slides reach $l=k$. The positive minimum of $\psi$ on
$B_{1/32}$ gives the fixed-factor reduction claimed above.

\smallskip\noindent\emph{Convergence in the ball and on the closure of the positive phase.}
Start around points of $B_{1/2}$ and set
\[
 \rho_0\coloneqq 1/4,\qquad \rho_j\coloneqq \rho_0 32^{-j},\qquad
 h_j\coloneqq 2\varepsilon\theta^j/\rho_j.
\]
Increase $\theta<1$ so that $32\theta^2>1$. Then
$\varepsilon^2/(\rho_jh_j^2)=\rho_0(32\theta^2)^{-j}/4\le1$,
and the degenerate negative bound remains sufficient:
\[
 \varepsilon^2/\rho_j\le h_j^2.
\]
For fixed $j$, $h_j\to0$ as $\varepsilon\to0$ and the oscillation
of $H$ on its domain in the radius-$\rho_j$ ball is at most
$2\theta^j$. A smaller slab may be enlarged inside its predecessor.
Along any sequence of failures, finite nets and diagonal
extraction therefore give convergence on compact subsets of
$B_{1/2}$. In the degenerate case, $D_j$ tends locally there to
$\{x_n\ge0\}$ by trapping, and the values converge along every
sequence in $D_j$ tending to a point of this closed side in
$B_{1/2}$. In the two-slope case the convergence is locally
uniform across both sides of $B_{1/2}$, even when $b_j\searrow0$.

\smallskip\noindent\emph{Limiting interface tests.}
Write the limit as $H$; it vanishes at zero and is harmonic
on each open limiting side. In the two-slope case extract
$b_j\to b_0\ge0$ and put $A\coloneqq 1+b_0^2$, $B=b_0^2$.
We prove the limiting conditions
\begin{equation}\label{eq:signed-linear-conditions}
 \begin{aligned}
 A H_n^+-B H_n^-&=0&&\hbox{in the two-slope case},\\
 H_n^+&=0&&\hbox{in the degenerate case}.
 \end{aligned}
\end{equation}
The superscripts denote sides and both derivatives use the
same upward coordinate.

Consider a strict lower test $\phi$ at a disk point, with
positive side Laplacians and strictly positive proposed flux
in \eqref{eq:signed-linear-conditions}. Its two smooth pieces
have a common trace $f(x')$. In the degenerate case supply the
auxiliary lower piece $f(x')+C x_n^2$ with positive Laplacian.
Use a small closed ball on which all strict inequalities
persist, and arrange strict separation on a thin spherical
collar by a smaller quadratic perturbation. For a bounded
sliding parameter $l$, put
\[
 z\coloneqq x_n+\varepsilon_j(f(x')+l),\qquad
 R\coloneqq x_n+\varepsilon_j\bigl(\phi^\pm(x',z)+l\bigr)
       \quad\hbox{on }\{\pm z\ge0\}.
\]
The formula is well defined on a slightly smaller test ball.
Since $\phi^\pm(x',0)=f(x')$, $R$ has the same sign as $z$
for small $\varepsilon_j$, and their interfaces coincide.
Its side Laplacians are
$\varepsilon_j(\Delta\phi^\pm(x',z)+O(\varepsilon_j))$.
At the interface
\[
 \nabla R^\pm=(1+\varepsilon_j\phi_n^\pm)\nabla z.
\]
In the two-slope case use $P_{b_j}(R)$. Its squared jump is
\[
 1+2\varepsilon_j
   \bigl((1+b_j^2)\phi_n^+-b_j^2\phi_n^-\bigr)
     +O_L(\varepsilon_j^2)>1.
\]
Also $(R-x_n)/\varepsilon_j\to\phi+l$ uniformly.
Slide from a sufficiently negative fixed $l$ to a small positive
$l$. Rim ordering and failure of ordering near the touching point
produce an impossible first interior contact. Upper tests are
handled with reversed inequalities and a slide from above.

In the degenerate case the upper test uses $R$ on $D_j$.
For the lower test use $R^+-M\varepsilon_j^2R^-$.
Its jump is
$1+2\varepsilon_j\phi_n^++O(\varepsilon_j^2)>1$.
Convergence on $D_j$ gives the rim ordering there. For the rest
of the rim, \eqref{eq:signed-negative-halfball} gives
$w_j^-\le C\varepsilon_j^2(\varepsilon_j-x_n)^+$.
At a nonpositive rim point with $x_n\le-C_0\varepsilon_j$,
$-R$ dominates $\varepsilon_j-x_n$ by a fixed factor if
$C_0$ is large. At the remaining nonpositive points move
vertically upward to the first point of $F_j$, at height
$t_*\ge x_n$ in the trapping strip. The move is
$O(\varepsilon_j)$ and stays in the collar where the limiting
test is strictly separated. At that boundary point
$H_j=-t_*/\varepsilon_j$, so throughout the slide
\[
 -t_*/\varepsilon_j\ge f(x')+l+c_0
\]
for some $c_0>0$. It follows that
$-R\ge c_0\varepsilon_j/2$ at the original point.
Choose $M$ large to obtain strict ordering off $D_j$ also.
Initial ordering throughout the ball follows by taking $l$
negative enough that $R\le x_n-2\varepsilon_j$.
The first contact is again excluded. This proves the claimed
test form of \eqref{eq:signed-linear-conditions}, with no lower
bound on $b_j$.

\smallskip\noindent\emph{Reflected solution and expansion.}
We use the reflection and uniqueness argument of
\cite[Theorems~3.2--3.4]{DSFS} for the linear transmission
problem.
On a fixed smaller ball centered at zero construct a function
$G$ with the spherical data of $H$ and the claimed interface
condition. In the two-slope case let $h$ and $k$ be its upper
spherical data and reflected lower spherical data. Extend
$Ah+Bk$ evenly and $h-k$ oddly across the equator and solve
the two harmonic Dirichlet problems on the whole ball, obtaining
$N,D_0$. The upper and reflected lower pieces of $G$ are
\[
 G^+=\frac{N+B D_0}{A+B},\qquad
 G^-_{\rm reflected}=\frac{N-A D_0}{A+B}.
\]
They have the right data, common trace and flux. This remains
valid for $B=0$. In the degenerate case extend the upper data
evenly and solve harmonically.

To prove $H=G$, suppose $H-G$ has a positive interior maximum.
For small $\kappa>0$, $H-G+\kappa(|x|^2+|x_n|)$ still has one.
Off the disk harmonicity excludes it. On the disk,
$G-\kappa(|x|^2+|x_n|)$ plus a constant is an upper test with
negative side Laplacians and negative flux (or upper derivative).
A smaller quadratic perturbation makes the touch strict while
preserving these signs, contradicting the test exclusion. Reverse
signs for a negative minimum. Differentiating the harmonic
extensions now gives uniformly
\begin{equation}\label{eq:signed-linear-expansion}
 H(x)=g\cdot x'+p x_n^+-q x_n^-+O_L(|x|^2),\qquad
 (1+b_0^2)p=b_0^2q
\end{equation}
in the two-slope case, with bounded coefficients. In the
degenerate case the upper expansion is
$H(x)=g\cdot x'+O(|x|^2)$.

\smallskip\noindent\emph{Recovery of slopes and direction.}
Normalize $e_n+\varepsilon_j(g,0)$ to a unit $\nu_j$.
In the two-slope case take the exact admissible update
\begin{equation}\label{eq:signed-exact-update}
 b_{1,j}=b_j(1+\varepsilon_j q),\qquad
 a_{1,j}=\sqrt{1+b_{1,j}^2}.
\end{equation}
For $a_j=\sqrt{1+b_j^2}$,
\[
 \frac{a_j}{a_{1,j}}
 =1-\varepsilon_j\frac{b_j^2q}{1+b_j^2}
          +O_L(\varepsilon_j^2)
 =1-\varepsilon_jp+o(\varepsilon_j),\qquad
 \frac{b_j}{b_{1,j}}
 =1-\varepsilon_jq+O_L(\varepsilon_j^2).
\]
The latter is uniform for all positive $b_j$, however small.
The former requires only convergence of $b_j$, with no rate.
Where $w_j$ and $x_n$ have different signs, $|x_n|\le
\varepsilon_j$, so using the opposite linear piece contributes
only an additional $O(\varepsilon_j^2)$. Consequently, on
$B_{2s}$,
\[
 |P_{b_{1,j}}^{-1}(w_j)-x\cdot\nu_j|
       \le\varepsilon_j(C_Ls^2+o_j(1)).
\]
The parameter changes in \eqref{eq:signed-pair-gain} follow
directly from \eqref{eq:signed-exact-update}. In the degenerate
case the same estimate, with $w_j^+$ in place of the inverse
plane, holds on $D_j\cap B_{2s}$.

Choose $s$ with $C_Ls^2<s/4$, allowing for the $B_{2s}$ factor,
then take $j$ large so the error is less than $s\varepsilon_j/2$.
In the degenerate case the upper bound is automatic off $D_j$.
Suppose $x\in B_s\setminus D_j$ with
$x\cdot\nu_j>s\varepsilon_j/2$. Since
$|\nu_j-e_n|\le C\varepsilon_j$, we have $x_n\ge-C\varepsilon_j$.
Trapping gives $x_n\le\varepsilon_j$ and positivity at
$(x',2\varepsilon_j)$. The upward segment to that point has
length at most $(C+2)\varepsilon_j<s$, hence lies in $B_{2s}$.
Its first point $y$ in $D_j$ belongs to $F_j$, even if $w_j$
vanishes near $x$. But $w_j^+(y)=0$ and
$y\cdot\nu_j\ge x\cdot\nu_j>s\varepsilon_j/2$, contradicting
the estimate on $D_j$. This proves both gains.
\end{proof}

\begin{remark}[The order of the slope remainder]
The $o(\varepsilon_j)$ remainder in the upper slope ratio is
the appropriate uniform conclusion. For example, with $q=1$,
$b_0=1$ and $b_j=1+\sqrt{\varepsilon_j}$, one has $p=1/2$ and
\[
 \frac{b_j^2}{1+b_j^2}-\frac12
 =\frac12\sqrt{\varepsilon_j}+O(\varepsilon_j).
\]
Thus replacing $b_j$ by its limit in that coefficient can
create an error of order $\varepsilon_j^{3/2}$ in the slope
ratio. At each fixed improvement radius the proved
$o(\varepsilon_j)$ bound suffices.
\end{remark}

\subsection{Passage from a small negative part to two nonzero slopes}

We adapt the transition argument of De Silva, Ferrari and
Salsa \cite[Lemma~6.1]{DSFS}. When the bound on $w^-$ first fails, harmonic comparison on a smaller
ball gives a strictly positive slope on the negative side. We use the estimate on $B_2$ to control the
error on that ball.
\begin{lemma}[Transition to two nonzero slopes]
\label{lem:signed-buffered-switch}
Fix a sufficiently small $s<1/16$ in the range of
Lemma~\ref{lem:signed-direct-gains}, with room in the upper
slope bound. Start its iteration at a small width
$\varepsilon$. In the degenerate alternative recheck the
negative bound after every change of scale. If this bound
first fails at the new width $h$, the new coordinates have
the following properties:
\[
 w\text{ is defined on }B_2,\qquad
 \sup_{B_2}w^-\le 4h^2/s,\qquad \sup_{B_1}w^->h^2,
\]
and the positive trapping on $B_2$ has width $Dh$, where
$D=2/s+4C+2$. There is $a$ with $c_s\le a\le C_s$ such that
\begin{equation}\label{eq:signed-switch-linearization}
 \left|\frac{w^-}{h^2}-a x_n^-\right|\le C_sh
 \quad\text{on }B_{\sqrt h}.
\end{equation}
After rescaling this last ball to $B_1$, one has two-slope
trapping with lower slope $b=ah^2$ and width $C_s\sqrt h$.
For a sufficiently small initial width this restarts the
two-slope iteration, which then continues indefinitely.
\end{lemma}

\begin{proof}
Before failure the width is $2h$ and $\sup w^-\le4h^2$.
Rescaling by $s$ gives $\sup_{B_2}w^-\le4h^2/s$, since $2s<1$.
The old positive trapping and the tilt change at most $2Ch$ give
width $Dh$ on $B_2$; the gain gives width $h$ on $B_1$.

Write $t\coloneqq x_n$ and $V=w^-/h^2$. The function $V$ is
subharmonic, vanishes for $t\ge Dh$, and is harmonic for
$t<-Dh$. On the lower half-ball of radius $7/4$ centered
at $Dh e_n$, compare it with the odd harmonic extension of
the hemisphere values $4/s$ and $-4/s$. This extension
is nonnegative in the lower half-ball, zero on its disk,
and bounds $V$ on its lower hemisphere and disk. The
half-ball lies in $B_2$ for small $h$. Bounded interior
derivatives of the extension show that
\begin{equation}\label{eq:signed-switch-barrier}
 0\le V(x)\le C_s(Dh-t)^+
 \quad(x\in B_{5/4}).
\end{equation}

Now use the lower half-ball of radius $6/5$ centered at
$-Dh e_n$. It lies in the harmonic region of $V$.
Let $W$ be the odd Poisson extension of the lower
spherical data of $V$. Pairing reflected kernels gives
$W\ge0$ on the lower half. On the open hemisphere $V-W=0$,
whereas on the open disk $W=0$ and $0\le V\le C_sh$ by
\eqref{eq:signed-switch-barrier}. At any rim point $y$ the
odd data have upper limit at most $V(y)$ by continuity and
nonnegativity of $V$. The Poisson mass outside every neighborhood
of $y$ tends to zero as $x\to y$. Since the data are bounded,
$\limsup_{x\to y}W(x)\le V(y)$. Thus from below,
\[
 0\le\liminf_{x\to y}(V-W)(x)
 \le\limsup_{x\to y}(V-W)(x)\le V(y)\le C_sh .
\]
Comparison now gives
\[
 0\le V-W\le C_sh
\]
throughout the half-ball.
A point in $B_1$ with $V>1$ has, by
\eqref{eq:signed-switch-barrier}, distance at least
$c_s>0$ from the disk for small $h$, and stays a fixed
distance from the outer sphere. At that point $W>1/2$.

Let $a$ be the inward normal derivative of $W$ at the
disk center. It satisfies $c_s\le a\le C_s$. For the
lower bound, the normal derivative there of the paired
Poisson kernels is a positive constant times the
distance of the source point from the disk. At the
above interior point the paired kernel is at most a
constant times that same distance. Integrating the
nonnegative lower spherical data therefore gives
$W(x)\le C_s a$, so $a\ge c_s$. The upper bound
follows by differentiating the Poisson formula and the
uniform bound on its data. Tangential first derivatives
of $W$ vanish on the disk. Taylor expansion at its center,
together with $0\le V-W\le C_sh$, gives
\[
 |V-a t^-|\le C_sh
 \quad\text{when }|x|\le\sqrt h,\quad t<-Dh.
\]
The center displacement is $Dh$, and the quadratic
Taylor remainder is $O_s(h)$. In the remaining strip
$-Dh\le t\le Dh$, both $V$ and $at^-$ are $O_s(h)$
by \eqref{eq:signed-switch-barrier}; above it both are
zero. This proves \eqref{eq:signed-switch-linearization}.

Set $b\coloneqq ah^2$. The negative value error on $B_{\sqrt h}$
is at most $C_sh^3$. Since $a\ge c_s$, it is absorbed
by translating the negative affine piece by $K_sh$.
The positive part is trapped between $(t-h)^+$ and
$(t+h)^+$. Replacing its slope $1$ by
$\sqrt{1+b^2}=1+O_s(h^4)$ changes values on this ball
by $O_s(h^{9/2})$, also absorbed by that translation.
More explicitly, on $t\ge K_sh$ the positive inequalities
give the two required bounds, and on $t\le-K_sh$ the
negative error is absorbed by $bK_sh$. In the intermediate
strip the upper shifted plane is positive and the lower
one negative. The positive trapping controls the former;
the negative estimate controls the latter for $t\le h$,
and for $t>h$ positivity gives it directly. With one
sufficiently large $K_s$ this proves
\[
 P_b(t-K_sh)\le w(x)\le P_b(t+K_sh)
 \quad(|x|\le\sqrt h).
\]
Spatial rescaling by $\sqrt h$ keeps the slopes unchanged
and turns the translations into $K_s\sqrt h$.

Choose the original width so that the restarted width
$\varepsilon_0=K_s\sqrt h$ is below the gain threshold and
\[
 \sum_{i\ge0}|\log b_{i+1}-\log b_i|
 \le C\sum_{i\ge0}2^{-i}\varepsilon_0
 =2C\varepsilon_0<\log2.
\]
Thus $b/2<b_i<2b$ for every later step, within the reserved
upper bound. No further negative bound is needed.
\end{proof}

We now iterate the two estimates as in
\cite[Section~6, proof of Theorem~1.1]{DSFS}. We record the
bounds also at the intermediate radii because we need an
estimate at every positive free-boundary point in the same
coordinate system.
\begin{lemma}[A first H\"older estimate for the normal to the positive free boundary]
\label{lem:signed-first-graph}
Assume $\|u\|_{L^2(B_1)}\le K$ and keep the rotated coordinates of Lemma~\ref{lem:signed-entry-alternatives}. For sufficiently
small original error the positive boundary, if it meets $B_{1/2}$, is a single
graph on $B'_{9/16}$ in the cylinder
$B'_{9/16}\times(-5/8,5/8)$. Its positive side is above,
its slope can be made as small as desired, and it is
$C^{1,\gamma}$ for some $\gamma=\gamma(n,K)>0$.
The same statement holds in dimension one with a singleton
base and no derivative assertion.
\end{lemma}

\begin{proof}
For $n\ge2$ choose $L$ larger than twice the initial
slope and Lipschitz bounds, plus two, then fix
$s<1/16$ as in Lemma~\ref{lem:signed-buffered-switch}.
Lemma~\ref{lem:signed-entry-alternatives} supplies the
two initial alternatives at every positive boundary
center in $B_{7/8}$, with one common small width
$\varepsilon$. A two-slope initial alternative can be
iterated immediately. In the degenerate alternative
apply \eqref{eq:signed-positive-gain} and recheck the
negative bound each time. Either it holds forever or
Lemma~\ref{lem:signed-buffered-switch} gives the one
possible transition. All slope and direction changes
remain in the reserved bounds by summability.

We estimate the remaining change of direction, including the scales
between the two iterations.
Put
\[
 p\coloneqq \frac{\log2}{\log(1/s)},\qquad
 \gamma\coloneqq \frac{p}{2+p}.
\]
Before any switch, the width at relative radius
$r=s^k$ is $\varepsilon r^p$. If the switch occurs
at radius $r_*$ with $h=\varepsilon r_*^p$,
its angular tail is at most $C_s\sqrt h$ and its
restart radius is $r_*\sqrt h$. At intermediate radii
$r_*\sqrt h\le r\le r_*$ the old slab costs at most
$hr_*/r\le\sqrt h$. After the restart the widths
and angular tails at discrete radii are at most
\[
 C_s\sqrt h\left(\frac r{r_*\sqrt h}\right)^p.
\]
Since $\gamma(1+p/2)=p/2$, we have
\[
 \frac{\sqrt h}{(r_*\sqrt h)^\gamma}
 =\varepsilon^{(1-\gamma)/2}\le1,
 \qquad p/2>\gamma.
\]
These inequalities bound the restarted errors and the sums of the subsequent changes in direction starting before the
transition by $C_s r^\gamma$. Restriction between
consecutive ordinary scales costs at most $1/s$. Hence, at every
radius, the normalized slab and remaining tilt are bounded by
$C_s r^\gamma$, with total tilt at most $C_s\sqrt\varepsilon$.

At each actual positive boundary point in $B_{7/8}$ the
directions, expressed in the original coordinates after rotation, therefore
converge to a normal $N$ close to $e_n$.
The positive trapping gives strict interior cones,
and its upper bound gives strict exterior cones for
the closure of the positive set. The all-scale slab
gives a Taylor remainder of order $1+\gamma$.
The line-segment crossing proof in
Corollary~\ref{FreeBoundaryRegularity} now applies to
this one boundary: it uses the cone signs and their
common vertical orientation only, not a second
nondegeneracy estimate. Choose the slope bound less
than $1/16$. The cylinder with
$|x'|\le9/16$, $|x_n|\le5/8$ lies strictly inside
$B_{7/8}$. From a point on the positive free boundary in $B_{1/2}$ the
vertical differences to its upper and lower endpoints
exceed $1/8$, while the horizontal differences are
less than $17/16$. The crossing argument therefore
places these endpoints on opposite strict sides.
Each vertical line has exactly one boundary point,
and the positive phase is the region above it.
This proves coverage on the enlarged disk, including a neighborhood of the closure of $\overline{B'_{1/2}}$.

The chord bound gives a Lipschitz graph. Limiting
chords are perpendicular to $N$, so it is differentiable
with derivative $-N'/N_n$. Its Taylor remainder is
uniformly bounded by a constant times $|x'-y'|^{1+\gamma}$.
The affine comparison on an interior ball displaced
toward the center of the base disk, as in
Corollary~\ref{cor:large-common-graph}, then gives
a $\gamma$-Hölder gradient, including pairs near the rim.

For $n=1$, each affine positive component reaches an outer endpoint.
Affine replacement excludes two positive pieces adjacent at a zero.
At any other positive endpoint the opposite side is zero or an
affine negative interval; displacement gives slope magnitude at
least $\sqrt2$ in $u$ units. A leftward component ending in
$B_{7/8}$ has length at least $1/8$ and derivative differing from
$a_+\ge\sqrt2$ by at least $\sqrt2$, hence weighted error bounded below
by a dimensional positive constant. Small error excludes it.
Only a rightward interval remains, giving one boundary point with
the asserted orientation.
\end{proof}

\subsection{Higher regularity of the positive free boundary}

\begin{corollary}[Regularity of the positive free boundary]
\label{ACFACfreeboundaryreg}
There is $d_0(n)>0$ with the following property.
Let $u$ minimize $J_0$ on $B_1$, without a sign
restriction, and suppose after rotation that
\[
 a_+=\sqrt{2+a_-^2},\qquad a_-\ge0,\qquad
 M(u,a_\pm e_n,1,0)\le d_0(n).
\]
Then $\partial\{u>0\}\cap B_{1/2}$ is either empty
or the restriction of one graph over $B'_{1/2}$,
with the positive side above. This graph is
$C^{1,\alpha}$ for every $0<\alpha<1/2$.
It occurs in particular if $0\in\partial\{u>0\}$.
No linear estimate for its full norm is asserted.
\end{corollary}

\begin{proof}
If $F\cap B_{1/2}=\varnothing$, the assertion is immediate.
Otherwise fix a point of this intersection. Choose first the
large-norm cutoff $K=K(n)\ge1$ in
Lemma~\ref{ASWT26entry} and
Corollary~\ref{cor:large-common-graph}, with
$(\lambda_+,\lambda_-)=(1,0)$ and exponent $1/2$.
For this $K$ choose $d_0(n)\le1$ below the threshold of
Lemma~\ref{lem:signed-first-graph}, with slope bound $1/16$.
If $U_2\coloneqq\|u\|_{L^2(B_1)}\ge K$, the chosen point lies on the positive free boundary and hence on the
free boundary of $u$, and $d_0\le\sqrt{U_2}$ yields the graph even
with exponent $1/2$. If $U_2<K$, the latter lemma gives the graph
with exponent $\gamma(n,K)>0$ and proves the assertion in
dimension one.

It remains to upgrade the first exponent $\gamma$
in dimension at least two without reducing the
asserted base disk. Fix $\alpha<1/2$ and a small
graph cylinder about any point of the graph over
$\overline{B'_{1/2}}$. Its portion below the graph
is connected. There $w$ is nonpositive and harmonic,
so either it is identically zero or it is strictly
negative throughout that portion.

In the first case $u\ge0$ on a neighborhood.
It also minimizes the positive-weight energy with
$(\lambda_+,\lambda_-)=(1,1)$ there: the added
negative-phase cost is zero for $u$ and nonnegative
for every competitor. At a graph point the rescaled positive phases approach the tangent
half-space. The nondegeneracy estimate prevents the positive phase from
disappearing in the limit. The tangent is harmonic in that half-space
and zero on its boundary. Its odd reflection is harmonic and homogeneous
of degree one, hence linear. The interface displacement identity gives
the critical slope. Strong local
gradient convergence makes the weighted error at
the isolated critical pair arbitrarily small
on some sufficiently small ball. Apply
Corollary~\ref{FreeBoundaryRegularity} with the
chosen exponent on this neighborhood.

In the strictly negative case the negative part
has a positive linear lower bound along the inward
normal, uniformly on compact subpatches for this
fixed solution. To prove this, use normal coordinates
at a graph point, with $t>0$ directed inward below
the graph and $r=|x|$. A common $K\ge1$ can be
chosen so that $t>Kr^{1+\gamma}$ lies below
the graph. Consider
\[
 B(x)=t-2Kr^{1+\gamma}+D t^{1+\gamma}
 \quad(t>0),\qquad
 D\gamma>2K(n-1+\gamma).
\]
Indeed, $0<t\le r$ and $\gamma<1$ give
\[
 \Delta B=(1+\gamma)
 \bigl(D\gamma t^{\gamma-1}
       -2K(n-1+\gamma)r^{\gamma-1}\bigr)\ge0.
\]
Choose a small fixed ball with $Dr^\gamma<1/2$.
On $\{B>0\}$ one has
$t>(4K/3)r^{1+\gamma}$, so this set lies in the
negative phase. Its spherical part stays strictly
inside that phase by the margin $Kr^{1+\gamma}/3$.
Compactness of the centers and continuity of the
graph normals give a common small positive multiple
of $B$ below $w^-$ on that spherical part.
On the rest of the boundary $B=0$. Harmonic
comparison in $\{B>0\}$ proves the same inequality
inside. On the inward normal ray $B\ge t/2$
at small distances, proving the claimed lower bound.

At each fixed point a blow-up therefore has
nontrivial phases on both sides of the tangent
hyperplane. Homogeneity, harmonicity and odd
reflection identify it as $P_b$ in suitable
coordinates, with $b>0$. Along a blow-up sequence
uniform convergence yields arbitrarily tight
two-slope trapping on $B_2$ in rescaled coordinates. Since both slopes
of $P_b$ are at least $b>0$, a value error of $b h$ is absorbed by
translations of size $h$.
For any prescribed width $0<\varepsilon_0<1$, start in these
coordinates with translations $\pm\varepsilon_0/4$ on
$B_2$, using uniform value error at most $b\varepsilon_0/4$.
Write $\widetilde w$ for the rescaled solution. For any
rescaled positive boundary point $|y|<\varepsilon_0/4$,
$x\in B_1$ implies $x+y\in B_2$, so monotonicity gives
\[
 P_b(x_n-\varepsilon_0/2)\le\widetilde w(x+y)
                      \le P_b(x_n+\varepsilon_0/2).
\]
Indeed the plane argument changes by $y_n$. The transfer
cost in height is independent of $b>0$.

Keep $b$ in a compact subinterval of $(0,\infty)$
with the initial slope in its interior. The proof
of Lemma~\ref{lem:signed-direct-gains} gives the
refined two-slope improvement: at every fixed
sufficiently small $s$, the new rescaled width
is at most $Cs\varepsilon$, while direction
and relative slope changes are at most
$C\varepsilon$. Indeed
\eqref{eq:signed-linear-expansion} and
\eqref{eq:signed-exact-update} give an error
$\varepsilon(Cs^2+o(1))$ on the fixed $B_s$.
If the assertion with, say, twice this $C$
failed for arbitrarily small widths, the same
compactness argument would contradict it.
The constants are uniform on the chosen slope interval
$[b_-,b_+]\Subset(0,\infty)$. Fix $s$ first, then choose
$\varepsilon_0$ below the corresponding improvement threshold
and apply the preceding change of center with this width. Require
\[
 Cs<s^\alpha,\qquad
 \frac{C\varepsilon_0}{1-s^\alpha}
 <\operatorname{dist}(\log b,\partial[\log b_-,\log b_+]).
\]
Here $C$ includes the factor two in
$|\log(1+t)|\le2|t|$ for $|t|\le1/2$. Thus $\log b$ stays
within that interval throughout the iteration.
Iteration at all nearby centers gives a
Taylor remainder of order $1+\alpha$ there.
The affine comparison used above converts it
to a $C^{1,\alpha}$ graph.

Both cases concern the graph already constructed. Since
$N_n\ge c>0$ and $\nabla f=-N'/N_n$, the estimates hold in
its original frame. Use the larger disk of Lemma~\ref{lem:signed-first-graph} and a finite patch cover of
the graph over $\overline{B'_{1/2}}$. Its Lebesgue number
controls close pairs; the slope supremum controls the others.
This gives $C^{1,\alpha}$ on the full base disk. The seminorms
may depend on the solution and the local positive lower slope;
no uniform estimate as that slope vanishes is required.
\end{proof}

\begin{remark}[Empty boundary and normalization]
The zero function has zero weighted error for all allowed slopes and directions and has empty positive boundary. An exact
translated plane can likewise have zero error and nonzero
graph intercept. These examples explain the empty-boundary
alternative and the absence of a full-norm estimate without a prescribed
boundary point in Corollary~\ref{ACFACfreeboundaryreg}.
\end{remark}

%% file: figures/10_entry_bounds.tex
\begin{figure}[htbp]
\centering
\begin{tikzpicture}[asw,x=1cm,y=.95cm]
\begin{scope}
\fill[aswBlue!15] (-2,-.924)--(-.32,0)--(1.16,1.6891)--(1.8,1.6891)--(.32,0)--(-2,-1.276)--cycle;
\draw[axisline] (-2.15,0)--(2.03,0) node[right] {$t$};
\draw[axisline] (0,-1.38)--(0,1.85);
\draw[plusline] (-2,-.924)--(-.32,0)--(1.16,1.6891);
\draw[plusline] (-2,-1.276)--(.32,0)--(1.8,1.6891);

\node[anchor=east,note] (upper) at (-.17,1.42) {$P_b(t+\varepsilon)$};
\draw[leader] (upper.east)--(.66,1.12);
\node[anchor=west,note] (lower) at (.49,-.91) {$P_b(t-\varepsilon)$};
\draw[leader] (lower.north)--(1.04,.82);
\node at (0,-1.84) {Bounds for $w_z$};
\end{scope}
\begin{scope}[shift={(5.72,0)}]
\fill[aswBlue!15] (-.32,0)--(1.37,1.6891)--(2.01,1.6891)--(.32,0)--cycle;
\draw[axisline] (-2.15,0)--(2.42,0) node[right] {$t$};
\draw[axisline] (0,-1.38)--(0,1.85);
\draw[plusline] (-2,0)--(-.32,0)--(1.37,1.6891);
\draw[plusline] (-.32,0)--(.32,0)--(2.01,1.6891);
\node[align=center,note] at (-.98,-.84) {$w_z^-\le\varepsilon^2$};
\node at (0,-1.84) {Bounds for $w_z^+$};
\end{scope}
\end{tikzpicture}
\caption{The alternatives of Lemma~\ref{lem:signed-entry-alternatives} on a vertical line, with $t=x_n$. On the left the bounds are translates $P_b(t\pm\varepsilon)$ with $b>0$. On the right the translates $(t\pm\varepsilon)^+$ bound the positive part. The bound on the negative part in this case holds throughout the ball.}
\label{fig:entry-bounds}
\end{figure}
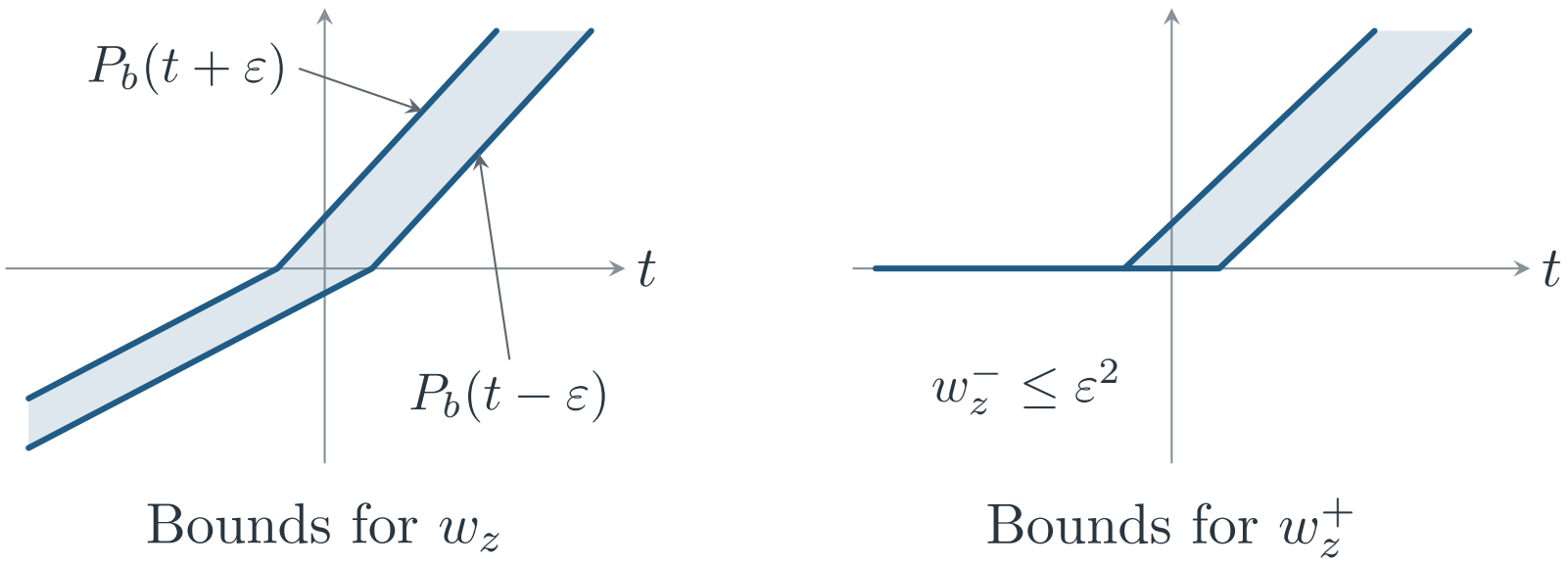

%% file: sections/09_profiles_and_coordinates.tex
\section{Profiles and adapted coordinates}\label{sec:profiles}

To study the branch set we need more than the first-order approximation
of the previous sections. We use the $3/2$-homogeneous solutions of the
thin obstacle problem as comparison functions. Their amplitude measures
the size of the opening, and their tangential direction distinguishes
the contact side from the side where the phases separate. A third
parameter translates the edge of the profile within the common plane.
Figure~\ref{fig:shifted-profile} illustrates this translation on a fixed ball.

Our starting point is Andersson's method for the vectorial
Signorini problem \cite[Proposition~3 and Theorem~2 of the
preprint]{Signorini}. The idea is to normalize the difference
from a best homogeneous profile and identify the modes of low
degree in the resulting mixed boundary problem. We give the
scalar argument below, including the treatment of translations,
and then estimate the common harmonic component separately.
No estimate for the vectorial problem is used.

\input{sections/09_mixed_modes}
\input{sections/09_scalar_edge}
\input{sections/09_profile_projection}

%% file: sections/09_mixed_modes.tex
\subsection{Mixed boundary conditions and decay of the error on an adapted ball}

Throughout this section $n\ge2$, and the scalar and reflected-pair
conventions are those of Section~\ref{sec:linearized}.
Write $P\coloneqq P(x_1,t)$, $Q=Q(x_1,t)$ and
$y=(x_2,\ldots,x_{n-1})$.

In the mixed boundary problem the translation of the profile
gives a mode of degree $1/2$. Varying its amplitude and direction
gives modes of degree $3/2$. Orthogonality to all these modes
leaves $5/2$ as the first possible degree. This explains the
extra power of $s$ in the following estimate.
\begin{lemma}\label{EJ}
For each fixed $0<s<1/8$ there is $\delta_s>0$, depending
only on $n,s$, such that any scalar solution $u$ for which $P$ is a best unshifted profile on
$B_1^+$, \eqref{eq:fixed-ball-stationarity} holds, and $[u-P]_1\le\delta_s$ satisfies
\begin{equation}\label{ASWT23strong}
 [u-P]_s+s[\nabla(u-P)]_s\le C_n s^{5/2}[u-P]_1.
\end{equation}
In particular for $0<\gamma<1/2$ and any sufficiently small
fixed $s=s_\gamma>0$ the following scale estimate holds:
\begin{equation}\label{thirteenstar}
 \max\{s^{-1/2-\gamma}[\nabla''u]_s,\,
           s^{-3/2-\gamma}[u-P]_s\}
 \le\max\{[\nabla''u]_1,[u-P]_1\}.
\end{equation}
Only the moments \eqref{ASWT23modes} of the error are needed
from the fit. The smallness threshold may decrease with $s$.
\end{lemma}
\begin{proof}
Put $e\coloneqq u-P$. For a cutoff $0\le\eta\le1$ supported away from
the spherical boundary, set
$L_v(f)\coloneqq \int_{B_1^+}\nabla v\cdot\nabla f$.
Then $L_u(\eta^2u)=L_P(\eta^2 P)=0$ by testing with small multiples of the solution times $\eta^2$,
$L_u(\eta^2P)\ge0$ and $L_P(\eta^2u)\ge0$ by the trace signs.
Consequently
\begin{equation}\label{ASWT23cost}
 \tfrac12\int\eta^2|\nabla e|^2
       +L_u(\eta^2P)+L_P(\eta^2u)
   \le 2\int e^2|\nabla\eta|^2 .
\end{equation}
Indeed expand $L_e(\eta^2e)$ and use Young's inequality on
the cutoff term. All volume integrals here are on the upper side.
We have used the variational inequalities for $u$ and $P$ separately.
Their difference need not solve an obstacle problem.

Let $\epsilon_j=[u_j-P]_1\searrow0$, $\epsilon_j>0$, and
$v_j=(u_j-P)/\epsilon_j$, with the stated moments.
By \eqref{ASWT23cost} and diagonal compactness,
\[
 \begin{array}{ll}
 v_j\rightharpoonup v&\text{in }L^2(B_1^+),\\
 v_j\rightharpoonup v\text{ in }H^1(B_r^+),\quad
 v_j\to v\text{ in }L^2(B_r^+)&(r<1),
 \end{array}
 \qquad[v]_1\le1.
\]
Here we used the Rellich--Kondrachov theorem on every smaller
half-ball and a diagonal subsequence.
Weak convergence on the whole fitting ball preserves
$\langle v,Q\rangle=\langle v,P\rangle=\langle v,y_iQ\rangle=0$.

The limit is harmonic in the interior. On compact thin patches
in $x_1<0$, choose $\eta=1$ nearby. Since
\[
 L_P(\eta^2 u_j)=\tfrac32\int_{B'_1}
                   \eta^2\sqrt{x_1^-}\,(-Tu_j)\le C_\eta\epsilon_j^2,
\]
the traces of $v_j$ tend to zero in $L^1$ there and weak trace
convergence gives $Tv=0$. On a compact thin patch in $x_1>0$
any smooth test $f$ supported over this patch away from the
sphere has $|Tf|\le C_f\eta^2(-TP)$ for an appropriate cutoff.
Both $C_f\eta^2P\pm f$ have nonpositive trace, so
$|L_{u_j}(f)|\le C_f L_{u_j}(\eta^2 P)=O_f(\epsilon_j^2)$.
Here $L_P(f)=0$, giving $L_v(f)=0$. Thus the limit has zero
Neumann condition on this side. No convergence of contact sets
or variation through a moving noncontact region has been used.

We now construct a complete family of homogeneous solutions with these
mixed boundary conditions. Set
$\psi_k\coloneqq \rho^{a}\cos(a\theta)$, $a=k+1/2$, $k=0,1,\ldots$,
in the $(x_1,t)$ plane. For each homogeneous polynomial $F_m$
of degree $m$ in $y$, form
\[
 H=\psi_k\sum_{j=0}^{\lfloor m/2\rfloor}
         b_j \rho^{2j}\Delta_y^j F_m,\qquad
 b_0=1,\quad b_j=-\frac{b_{j-1}}{4j(a+j)} .
\]
When there are no $y$ variables take constants only. These
are harmonic of degree $l=a+m$, since the planar Laplacian
of $\rho^{2j}\psi_k$ is $4j(a+j)\rho^{2j-2}\psi_k$ for $j>0$.
They obey the same mixed conditions and are locally $H^1$
through $\rho=0$, since the worst derivative is
$O(\rho^{-1/2})$ in two transverse variables.

Off the edge, odd reflection on the zero-trace side and even
reflection on the Neumann side give harmonic continuations: test
with the difference and sum of reflected restrictions, respectively.
Mollification and interior harmonic estimates give smoothness.
Across the edge take a logarithmic cutoff $\chi_h$, zero for
$\rho\le h^2$ and one for $\rho\ge h$. On each bounded region,
cylindrical integration gives
\[
 \int|\nabla\chi_h|^2\le \frac C{|\log h|}\longrightarrow0.
\]
For a bounded $H^1$ test, multiplication by $\chi_h$ converges in
$H^1$. For a general test $f$, truncate at $\pm M$ first:
\[
 T_Mf\longrightarrow f\text{ in }H^1,\qquad
 \lim_{M\to\infty}\lim_{h\searrow0}
             \|\chi_hT_Mf-f\|_{H^1}=0.
\]
Truncation preserves zero trace. Integrating by parts off the edge
and taking these limits proves the mixed weak equation for $v,H$.
The off-edge passage to $H^1$ tests uses smooth approximation and
the flat trace bound; the normal factor is zero on Neumann patches.

Let $Y$ denote the restriction of $H$ to the upper unit
hemisphere $\Sigma$. Testing the equation for $H$ against
$\zeta(r)Z(\omega)$ in polar coordinates $x=r\omega$, with
$\zeta$ supported in an interior annulus, gives
\[
 \int_\Sigma\nabla_\Sigma Y\cdot\nabla_\Sigma Z
     = l(l+n-2)\int_\Sigma YZ .
\]
Indeed the radial term is $l\int r^{l+n-2}\zeta'$ times
the second angular integral, and the tangential factor is
$\int r^{l+n-3}\zeta$. This holds for $H^1$ angular tests
vanishing on the Dirichlet part. Hence distinct degrees are
orthogonal. The traces span a dense subspace of $L^2(\Sigma)$.
To check this, parametrize by $|y|<1$, $0<\theta<\pi$,
$\rho=\sqrt{1-|y|^2}$. The surface measure is $dy\,d\theta$:
the graph factor $1/\rho$ in the $y$ variables cancels the
circle factor $\rho$. For fixed $k$, the restrictions span
$\psi_k$ times all polynomials in $y$. Indeed each term in
the formula for $H$, restricted to the sphere, is $\psi_k$
times a polynomial of degree at most $m$. For a basis of
homogeneous $F_m$ the corresponding $H$ are independent
(the leading coefficient at $\rho=0$ after removing $\psi_k$
is $F_m$). Restriction is injective at a fixed degree by
homogeneity. Orthogonality between different $m$ for fixed
$k$ and counting dimensions up through each degree prove the
span assertion. If a function is orthogonal to this span, each
of its cosine coefficients times $(1-|y|^2)^{a/2}$ is orthogonal
to all polynomials on the unit $y$-ball, hence zero by polynomial
density. The weight is positive almost everywhere. The cosines
$\cos((k+1/2)\theta)$ are complete on $(0,\pi)$: extend evenly
across zero and with sign reversal under translation by $2\pi$
to a $4\pi$-periodic function. Only odd cosine frequencies
remain, so Fourier completeness gives the assertion. For $n=2$
this last argument suffices directly.
Polynomial density follows from the Stone--Weierstrass
theorem on the closed ball and density of continuous functions
in $L^2$. The same argument on the circle gives trigonometric
density.

Orthonormalize within each degree. For each basis element, set
$f(r)\coloneqq \int_\Sigma v(r\omega)Y(\omega)\,d\omega$. Testing the
equation for $v$ with $\zeta Y$ and using the angular equation
for $Y$ gives
\[
 (r^{n-1}f')'=l(l+n-2)r^{n-3}f .
\]
For almost every radius the angular slice has the requisite
trace by the Sobolev slicing formula on annuli (approximate
by smooth functions there and integrate the squared tangential
gradients and the trace errors in $r$). Changing variable to $\log r$
gives $f(r)=a r^l+b r^{2-n-l}$. Since
\[
 \int_0^{1/2}|f'|^2r^{n-1}\,dr<\infty,
 \qquad\int_0^{1/2}r^{1-n-2l}\,dr=\infty,
\]
we have $b=0$. The modes of degrees $1/2,3/2$ are precisely
\eqref{ASWT23modes}; their coefficients vanish by whole-ball
orthogonality and $\int_0^1r^{2l+n-1}\,dr>0$.
If $b_l\ge0$ denotes the remaining degree-$l$ contribution
to $[v]_1^2$, Parseval gives
\[
 [v]_r^2=\sum_{l\ge5/2}r^{2l}b_l
       \le r^5\sum_{l\ge5/2}b_l=r^5[v]_1^2,
                   \qquad0<r<1.
\]

For the prescribed $s$, strong convergence on $B_{2s}^+$
therefore implies $[u-P]_{2s}\le 2(2s)^{5/2}[u-P]_1$
for all sufficiently small initial errors. Otherwise a sequence
violating it would give the limit just considered. The zero
error case is immediate. Apply \eqref{ASWT23cost} with cutoff
one on $B_s$, supported in $B_{2s}$, derivative at most $C/s$,
and compare the volumes to obtain \eqref{ASWT23strong}.
Since $\nabla'' P=0$, choosing $C_ns^{1-\gamma}\le1$ proves
\eqref{thirteenstar}.\end{proof}

\subsection{Decay for an ordered pair after subtracting the common affine part}

\begin{corollary}\label{TwoPhaseThinReg}

Let $\mathbf w$ be a solution pair for \eqref{twophasethin}.
Let $0<\alpha<1/2$. For every sufficiently small fixed
$s=s_\alpha>0$ there is $\delta_s>0$ such that if
$\xi=A\nu$, $A>0$, satisfies
\begin{equation}\label{Sumpmark1}
 [H-p_{3/2}^\xi]_1=\min_{\zeta\in\Pi}[H-p_{3/2}^\zeta]_1
             \le A\delta_s ,
\end{equation}
and the scalar condition \eqref{eq:fixed-ball-stationarity} holds for $H,\xi$,
then with
\begin{equation}\label{Sumpmark2}
 E=\mathbf w-M(L_N,\xi),\qquad
 \nabla''_\nu E=\nabla''_\nu\mathbf w
       -D^{-1}\binom{\lambda_+\nabla''_\nu L_N}
                       {\lambda_-\nabla''_\nu L_N}
\end{equation}
one has
\begin{equation}\label{thirteenstar2}
 \max\{s^{-3/2-\alpha}[E]_s,\,
             s^{-1/2-\alpha}[\nabla''_\nu E]_s\}
       \le [E]_1 .
\end{equation}
In fact $[E]_s+s[\nabla E]_s\le C_n s^2 [E]_1$ under the
same hypotheses. No initial derivative smallness is required.
\end{corollary}
\begin{proof}
Apply Lemma~\ref{EJ} to $H/A$ after rotating $\nu$ to $e_1$;
positive scaling preserves the variational inequality and the moments.
With $e_H=H-p_{3/2}^\xi$ and $h=N-L_N$,
\[
 \begin{split}
 [e_H]_s+s[\nabla e_H]_s&\le C_ns^{5/2}[e_H]_1,\\
 [h]_s+s[\nabla h]_s&\le C_ns^2[h]_1,\\
 [E]_s+s[\nabla E]_s&\le C_ns^2[E]_1
 \end{split}
\]
by \eqref{ASWT23harmonic} and the value/gradient identities
\eqref{ASWT23objective}. Taking $C_ns^{1/2-\alpha}\le1$
gives \eqref{thirteenstar2}, independently of the weight ratio.
The estimate involves only subtraction of the homogeneous profile when $L_N=0$.
\end{proof}

The choices are $\alpha$, then $s=s_\alpha$ satisfying the
dimensional bounds, then $\delta_s$. For $z\in\Pi$,
$L=b+q\cdot x'$ and a profile centered at $z$, rescaling gives
\[
 \begin{array}{c|c|c}
 \text{rescaling}&\text{profile amplitude}&\text{common affine term}\\ \hline
 w(z+rx)/r^{3/2}&A&r^{-3/2}L(z')+r^{-1/2}q\cdot x'\\
 w(z+rx)/r&A\sqrt r&r^{-1}L(z')+q\cdot x'
 \end{array}
\]
with the projected gradient rotated along with the profile direction.

\subsection{Necessity of removing the common affine part}

\begin{example}\label{ex:common-affine-obstruction}
Subtracting the homogeneous profile alone does not give decay for the
pair, even when the profile is a global best fit
for the sum of the two error norms and the derivative of the sum with respect to translation exists.

Take $n\ge3$, $\lambda_+=\lambda_-=1$, $c_+=c_-=1/2$,
write $Y\coloneqq x_2$ and $J=\operatorname{Re}(x_1+it)^{5/2}$.
For $0<\epsilon<1$ and $0<b<1$ set
\begin{equation}\label{ASWT23example}
 H\coloneqq P+\epsilon J,\qquad N\coloneqq bY,\qquad
 \mathbf w\coloneqq \tfrac12(H+bY,-H+bY).
\end{equation}
At $x_1>0$ the trace of $H$ is
$-x_1^{3/2}(1-\epsilon x_1)$ and the normal derivative is
zero. At $x_1<0$ the trace is zero and the vertical derivative is
$\tfrac32\sqrt{-x_1}+\tfrac52\epsilon(-x_1)^{3/2}$.
The same small semicylinder calculation as for $P$ verifies
the weak law. Hence these are solution pairs, even vanishing
at the center. Their errors before subtracting the common affine part at $P$ are arbitrarily
small, and $[\nabla''w^+]_1=[\nabla''\mathcal Rw^-]_1=b/2$.

We verify that the chosen profile minimizes the error. Write $\|\cdot\|\coloneqq [\,\cdot\,]_1$
with the corresponding inner product, and $\mathcal P$ for
orthogonal projection off $\operatorname{span}\{Y\}$.
For $p=A P(\nu\cdot x'+h,t)$, $A\ge0$, put $e\coloneqq H-p$.
The sum to be minimized satisfies
\[
 \tfrac12(\|e+bY\|+\|e-bY\|)
        \ge\sqrt{\|\mathcal P e\|^2+b^2\|Y\|^2}.
\]
This follows by convexity and evenness in the coefficient
of $Y$; equality holds at $p=P$ by oddness in $Y$.
We show for small $\epsilon$ that
$\|\mathcal P(H-p)\|\ge\epsilon\|J\|$, even allowing the
shift $h$.

Near $(1,e_1,0)$ use coordinates
$d=(A-1,\nu_2,\ldots,\nu_{n-1},h)$ with $\nu_1>0$.
Then $p-P=Bd+R(d)$, where the columns of $B$ are the modes
in \eqref{ASWT23modes} with their indicated nonzero derivative
factors, and $\|R(d)\|\le C|d|^2$. To check the remainder,
Taylor expand along the parameter segment for $t>0$. The
only unbounded second derivative factor is bounded by
$C|(\nu\cdot x'+h)+it|^{-1/2}$ uniformly along that segment
with the intermediate parameters. Its squared integral is
uniformly bounded by rotation and integration of $1/|z|$
on a bounded planar disk, followed by integration in the
remaining variables. Integrating the Taylor formula in norm
gives the bound. The columns remain independent after
$\mathcal P$: a combination equal to a multiple of $Y$ must
vanish by the distinct homogeneities $1/2,1,3/2$, and the
degree-$3/2$ columns are independent by parity and nonvanishing.
Hence $\|\mathcal P(p-P)\|\ge c|d|$ locally. Also $J$ is
orthogonal to $Y$ and the rotational columns by parity, and to
$Q,P$ by integration of the distinct half-integer cosines in
$\theta$ at each fixed $y,\rho$. Thus
\[
 \|\mathcal P(H-p)\|^2-\epsilon^2\|J\|^2
  =\|\mathcal P(p-P)\|^2-2\epsilon\langle J,p-P\rangle
  \ge(c^2-C\epsilon)|d|^2.
\]

For completeness $\|\mathcal P(p-P)\|$ is bounded below away
from this parameter neighborhood. Otherwise take a sequence
for which it tends to zero. If $h\to+\infty$, the unscaled
shifted profile divided by $h^{3/2}$ converges uniformly to
$-1$; if $h\to-\infty$, division by $\sqrt{|h|}$ gives
$\tfrac32t$ by expansion at the negative real ray from above.
Both limiting projections are nonzero and neither is proportional
to $\mathcal P P=P$. The bounded projected norms force the
correspondingly rescaled amplitudes to be bounded, excluding
both limits. For bounded $h$, the projected unit-amplitude
norm has a positive minimum by compactness, since the shifted
function is never affine on an open half-ball. Thus $A$ is
bounded. In the limit $p-P$ must be a multiple of $Y$.
Taking two $t$ derivatives in the interior, the singular
behavior of $\partial_{tt}P(0,t)$ as $t\searrow0$ forces
$A>0$ and $h=0$. Homogeneity then forces $p=P$; the boundary
ray and amplitude give $\nu=e_1$, $A=1$. This contradiction
proves the separation. The triangle inequality now gives the
projected minimum globally for sufficiently small $\epsilon$.

Consequently $P$ minimizes the required sum of the two norms,
in particular for the unshifted family. It also
minimizes the scalar error, since that dominates its projection
with equality at $P$. The derivative with respect to translation of the unsquared norm exists
and vanishes for $H$ and for the sum: the errors at $P$ are
nonzero and orthogonal to the translation mode $Q$, even for
each component with its respective coefficient. The profile direction
is $e_1$ and the transverse derivative assumption holds for
arbitrarily small prescribed thresholds. Choose
$\epsilon\|J\|\le b/2$; then the individual value errors at
scale one are at most
$b\sqrt{1/4+1/(n+2)}/2<b/2$, since $[Y]_1^2=1/(n+2)$.
Thus the unit-scale maximum of the individual value errors
and transverse-gradient norms is $b/2$. At every $0<s<1$,
the rescaled transverse-gradient term is
$s^{-1/2-\alpha}b/2>b/2$. Hence this decay estimate fails for arbitrarily small initial errors if the
common affine part is retained. The
obstruction is already present for equal weights. For arbitrary
positive weights the same $H,N$ satisfy the split least-squares
assumptions by \eqref{ASWT23objective}; the transverse derivatives before affine subtraction have nonzero constant size $\lambda_\pm b/D$.
For $n=2$ one may instead add a constant $N$ to an exact
profile and use the squared fit: the error before affine subtraction then
does not decay, although \eqref{eq:fixed-ball-stationarity} holds. This last test
does not assert differentiability of an unsquared exact fit.
\end{example}

%% file: sections/09_scalar_edge.tex
\subsection{Expansions centered on the scalar free boundary}

Throughout, $n\ge2$, $P=P(x_1,t)$, $y=(x_2,\ldots,x_{n-1})$,
and for a scalar solution $u$ write
$\Gamma(u)\coloneqq \partial_{B'_1}\{Tu<0\}$.
This is the free boundary of the scalar thin obstacle problem.
We write $[\,\cdot\,]_{r,z}$ for the averaged $L^2$ norm on
$B_r^+(z)$. In Lemma~\ref{EJ} the translation equation
\eqref{eq:fixed-ball-stationarity} excluded the mode $Q$.
When the center lies on $\Gamma(u)$, we can exclude the same
mode by the sign of the Weiss functional
\cite[Theorem~1.4.1]{GP}, as in \eqref{ASWT24defect}.
Stationarity under translations is then unnecessary.

\begin{lemma}\label{ASWT24anchor}

Let $u_j$ be scalar solutions, $0\in\Gamma(u_j)$,
$\epsilon_j=[u_j-P]_1>0$, $\epsilon_j\to0$.
Then along a subsequence $v_j=(u_j-P)/\epsilon_j$
converges weakly in $L^2(B_1^+)$ and strongly in
$H^1(B_r^+)$, $r<1$, to a mixed solution as in the
proof of Lemma \ref{EJ}, with no mode of degree $1/2$.
No fitting assumption is needed.
\end{lemma}
\begin{proof}
We use the part of the proof of Lemma~\ref{EJ} preceding the
orthogonality argument:
\eqref{ASWT23cost} gives compactness, and its two nonnegative boundary terms divided by $\epsilon_j$ tend to zero on fixed patches.
Thus $Tv=0$ on $x_1<0$ and $d_+v=0$ on $x_1>0$,
with the mixed weak equation justified by the same edge cutoff.

Before applying Young's inequality the exact identity reads
\[
 \int\eta^2|\nabla v_j|^2+
 \frac{L_{u_j}(\eta^2P)+L_P(\eta^2u_j)}{\epsilon_j^2}
       =-2\int\eta v_j\nabla v_j\cdot\nabla\eta
\]
for a fixed smooth cutoff as there. The right side tends to
$\int\eta^2|\nabla v|^2$ by local strong $L^2$, weak
gradient convergence and the mixed test $\eta^2 v$.
Since both boundary terms are nonnegative,
\[
 \limsup_j\|\eta\nabla v_j\|_2^2
 \le\|\eta\nabla v\|_2^2
 \le\liminf_j\|\eta\nabla v_j\|_2^2.
\]
Hence $v_j\to v$ in $H^1$ on smaller half-balls, and each boundary term divided by $\epsilon_j^2$ tends to zero. Taking $\eta=1$ on $B_r$, $r<1$, gives
\[
 0\le \int_{B'_r} (-Tu_j)\partial_tP=o(\epsilon_j^2).
\]
We use the Weiss functional in \eqref{ASWT24defect}
centered at zero: for a field $v$, put
$D_v(r)\coloneqq \int_{B_r^+}|\nabla v|^2$,
$F_v(r)=\int_{S_r^+}v^2$, and
$\mathcal W_v(r)=r^{-n-1}D_v(r)-\tfrac32r^{-n-2}F_v(r)$.
Expanding it, integrating the cross term
against $P$ and using $\partial_rP=3P/(2r)$ on the hemisphere,
we obtain
\begin{equation}\label{ASWT24cross}
 0\le \mathcal W_{u_j}(r)=
 \epsilon_j^2\mathcal W_{v_j}(r)+
 2r^{-n-1}\int_{B'_r}(-Tu_j)\partial_tP .
\end{equation}
The pure profile term is zero and the sign uses outward
normal $-e_n$. The formula follows also by radial cutoff
in the Green identity for $P$.

Strong local convergence and radial slicing give, along a
subsequence, $L^2$ convergence on almost every hemisphere;
hence $\mathcal W_v(r)\ge0$ for a.e.\ $r$. Radial tests give
$D_v=\int_{S_r^+}v\partial_rv$. Absolute continuity on annuli and
the derivative identity imply
\[
 (F_v/r^{n+2})'\ge0,\qquad [v]_r\le r^{3/2}[v]_1.
\]
A nonzero $Q$ coefficient would instead give
$[v]_r\ge c\sqrt r$ by angular orthogonality in Lemma~\ref{EJ},
a contradiction as $r\searrow0$.\end{proof}

\begin{lemma}\label{ASWT24strip}

For each fixed $0<b<1$ there are $c_b,C_b>0$ depending
only on $n,b$ such that if $u$ solves \eqref{ASWT23vi}
and $\epsilon=[u-P]_1\le c_b$, then
\[
 |z_1|\le C_b\epsilon\qquad (z\in\Gamma(u)\cap B'_b).
\]
For $\epsilon$ sufficiently small, points in $\overline{B'_b}$
with $x_1\ge d$ have strictly negative trace, and those
with $x_1\le-d$ have strictly positive vertical derivative,
for any prescribed $d>0$ (threshold depending also on $d$).
\end{lemma}
\begin{proof}
By \eqref{ASWT33endpoint}, compactness and $L^2$ identification,
$[u_j-P]_1\to0$ implies $u_j\to P$ in $C^1$ on each smaller
closed half-ball. The profile traces in Definition~\ref{2dsolutiondef}
give the strict assertions and $z_{j,1}\to0$, since both the solution and its gradient vanish at free-boundary points.
If the linear bound failed, take errors tending to zero
and $z_j\in\Gamma(u_j)\cap B'_b$ with
$|z_{j,1}|>j\epsilon_j$. Put $r\coloneqq (1-b)/2$,
$U_j(x)=r^{-3/2}u_j(z_j+rx)$, $h_j=z_{j,1}/r$.
Then $0\in\Gamma(U_j)$, and
\[
 [U_j-P(x_1+h_j,t)]_1\le
 r^{-(n+3)/2}\epsilon_j=o(|h_j|).
\]
As $h_j\to0$, $(U_j-P)/h_j$ tends strongly in $L^2$
to $-3Q/2$ by the translation derivative. Hence
$[U_j-P]_1/|h_j|\to3[Q]_1/2>0$. On a subsequence
of fixed shift sign Lemma \ref{ASWT24anchor} forbids
precisely this nonzero normalized mode. The case
$\epsilon=0$ follows from the profile itself.\end{proof}

\begin{lemma}\label{ASWT24expansion}

Fix $0<\alpha<1/2$. For a solution $u$ of
\eqref{ASWT23vi} with $\epsilon=[u-P]_1$ sufficiently
small and every $z\in\Gamma(u)\cap B'_{7/8}$ there is
$\xi_z=A_z\nu_z$ with $A_z>0$, $|\nu_z|=1$, satisfying
\begin{equation}\label{ASWT24tangent}
 \begin{split}
 |A_z-1|+|\nu_z-e_1|&\le C\epsilon,\\
 [u-p_{3/2}^{\xi_z}(\cdot-z)]_{r,z}
      &\le C\epsilon r^{3/2+\alpha}\qquad (0<r\le1/16).
 \end{split}
\end{equation}
The constants and thresholds here depend only on $n,\alpha$.
\end{lemma}
\begin{proof}
For each fixed $0<s<1/8$ and any scalar solution $U$
with $0\in\Gamma(U)$ and best unshifted fit $P$,
\begin{equation}\label{ASWT24step}
 [U-P]_s\le2s^{5/2}[U-P]_1
 \qquad\text{if } [U-P]_1\le\eta_s
\end{equation}
for some $\eta_s>0$. Indeed a contradicting sequence with
positive errors tending to zero has the limit of Lemma
\ref{ASWT24anchor}. The amplitude and rotation equations
of \eqref{ASWT23modes} pass on the whole fitting ball by
weak convergence, excluding all degree-$3/2$ terms;
degree $1/2$ has already been excluded. The expansion of
Lemma \ref{EJ} thus gives $[v]_s\le s^{5/2}[v]_1\le s^{5/2}$,
contrary to strong convergence there and the violation.
For a best profile of amplitude $A>0$, divide by $A$ and rotate. The
same estimate then holds provided the initial error is at most
$A\eta_s$.

Abbreviate $p_{3/2}^\xi$ by $p^\xi$. For parameters near
$e_1$ we have
\[
 c|\xi-\zeta|\le[p^\xi-p^\zeta]_1\le C|\xi-\zeta|.
\]
Indeed the map into $L^2$ is continuously differentiable
away from zero by Definition \ref{2dsolutiondef} and the
bounded continuous first derivatives of $P$ on compact
half-disks. Its derivative at $e_1$ has independent columns
$P,-3y_i Q/2$ by parity and nonvanishing. On a small convex
neighborhood the derivative differs from this fixed map in
operator norm by less than half its minimum on unit vectors;
integrate along the segment. Also closeness to $P$ forces
membership in that neighborhood: the norm fixes amplitude
in the limit and the trace determines direction, so compactness
of the unit directions suffices. This argument includes
the two discrete directions for $n=2$.

Choose $s$ so $2s\le s^\alpha$ and then fix $\eta_s$.
Let $r_i=s^i/16$, $U_i(x)=u(z+r_i x)/r_i^{3/2}$,
choose a best fit $p^{\xi_i}$ on $B_1^+$ and write
$e_i^*\coloneqq [U_i-p^{\xi_i}]_1$. These fits exist as explained
before \eqref{eq:fixed-ball-stationarity}. By Lemma \ref{ASWT24strip},
$[U_0-P]_1\le C\epsilon$ by changing variables and bounding
the shift $16z_1$ by the derivative estimate for $P$.
Hence $e_0^*+|\xi_0-e_1|\le C\epsilon$.

While $|\xi_i|\ge1/2$ and $e_i^*\le\eta_s/2$,
\eqref{ASWT24step} and homogeneity give
\[
 e_{i+1}^*\le[U_{i+1}-p^{\xi_i}]_1
             \le2s e_i^*\le s^\alpha e_i^* .
\]
Consequently
\[
 \begin{split}
 [p^{\xi_{i+1}}-p^{\xi_i}]_1&\le2s^\alpha e_i^*,\\
 [p^{\xi_{i+1}}-P]_1
 &\le[p^{\xi_0}-P]_1+
         \frac{2s^\alpha e_0^*}{1-s^\alpha}\le C\epsilon.
 \end{split}
\]
Choose $\epsilon$ so this bound stays in the parameter neighborhood
with $|\xi|\ge1/2$ and $e_0^*\le\eta_s/2$. This completes the induction.
The lower parameter bound gives
\[
 |\xi_i-\xi_z|\le\sum_{k=i}^\infty|\xi_{k+1}-\xi_k|
                  \le C\epsilon s^{i\alpha}.
\]
Rescale the triangle inequality to obtain \eqref{ASWT24tangent}
at $r_i$. For $r_{i+1}<r<r_i$, restriction from $r_i$ costs
at most $s^{-(n+3)/2-\alpha}$.\end{proof}

Uniqueness follows from homogeneity:
$[p^{\xi_z}-p^{\widetilde\xi_z}]_1\le Cr^\alpha$ at every small
radius, hence the profiles agree; their traces identify both parameters.

\subsection{A graph for the scalar free boundary}

For the classical local graph theorem at regular points of
the thin obstacle problem see Athanasopoulos, Caffarelli and
Salsa \cite[Theorem~5]{ACS}. We need a quantitative version
in which the same relative error controls both the location
of the graph and the oscillation of its normal. We deduce it
from the preceding expansions at two different points.
\begin{corollary}\label{ASWT24graph}

Let $\mathbf w$ be a solution pair, $0<\alpha<1/2$,
$\xi=A\nu$ with $A>0$, and put
$\epsilon\coloneqq [H-p_{3/2}^\xi]_1/A$. Suppose
$\epsilon\le c_{n,\alpha}$ for a sufficiently small positive
constant. Use orthonormal thin coordinates with first axis
$\nu$. Then
\[
 \Gamma(H)\cap B'_{3/4}
   = B'_{3/4}\cap\{(f(y),y,0): |y|<3/4\},
\]
where
\begin{equation}\label{EstFreeBdryTwoPhThin}
 \|f\|_{C^{1,\alpha}(\{|y|<3/4\})}
       \le C_{n,\alpha}\epsilon .
\end{equation}
The negative trace is on the side $x_1>f(y)$ in this disk.
In dimension two the graph is a point and the bound is on
its position. No fitting or stationarity is required.
The conclusion also holds directly for a scalar solution $H$:
take $N=0$ in \eqref{ASWT23inverse} to obtain a solution pair.
\end{corollary}
\begin{proof}
Apply the preceding lemmas to $u=H/A$ in these coordinates,
using \eqref{Thinagain}. For distinct $z,w\in\Gamma(u)\cap
B'_{7/8}$ and $d=|w-z|$ we claim
\begin{equation}\label{ASWT24secant}
 |\nu_z\cdot(w-z)|\le C\epsilon d^{1+\alpha},\qquad
 |\xi_z-\xi_w|\le C\epsilon d^\alpha .
\end{equation}
If $d>1/32$, use the strip bound at both points and
\eqref{ASWT24tangent}, since $\nu_z=e_1+O(\epsilon)$.
Otherwise rescale at $z$ by $2d$ and divide values by
$A_z(2d)^{3/2}$, rotating to $\nu_z$. By
\eqref{ASWT24tangent} the new unit error is at most
$C\epsilon d^\alpha$. Taking $\epsilon$ sufficiently small,
Lemma \ref{ASWT24strip} with $b=2/3$ applies at the image
of $w$, at distance $1/2$, and proves the first inequality.

Compare the two profiles on $B_d^+(w)\subset B_{2d}^+(z)$.
Each error in averaged norm there is at most
$C\epsilon d^{3/2+\alpha}$, enlarging the ball by a factor
two for the first profile. Changing the first profile's
center from $z$ to $w$ costs pointwise at most
$C\sqrt d\,|\nu_z\cdot(w-z)|$ by the explicit derivative.
Rescale by $d$ about $w$ and use the lower parameter bound
in the preceding proof. This gives the second inequality
of \eqref{ASWT24secant}.

In particular $|w_1-z_1|\le C\epsilon |w-z|$. With
$C\epsilon<1/2$ this gives uniqueness on each column and
a Lipschitz bound $2C\epsilon$ over the projected set.
For $|y|<3/4$ the whole column $|x_1|\le1/8$ belongs to
$B'_{7/8}$. At its left endpoint the derivative is strictly
positive, hence the trace is zero in a neighborhood by
complementarity; at the right endpoint the trace is strictly
negative, by Lemma \ref{ASWT24strip}. Thus the column meets
the relative boundary by continuity and connectedness.
All boundary points in $B'_{3/4}$ lie in this cylinder by
the strip bound. The two sides on each column are therefore
as asserted, also outside the cylinder by the strict
assertions of that lemma.

Write $z\coloneqq (f(y),y,0)$ and take the other point over $y+h$.
Since $d\le 2|h|$, \eqref{ASWT24secant} gives
\[
 |f(y+h)-f(y)+(\nu_{z,y}/\nu_{z,1})\cdot h|
           \le C\epsilon |h|^{1+\alpha},
\]
where $\nu_{z,y}$ denotes the components in the $y$ directions.
Thus, by \eqref{ASWT24secant} and $\nu_{z,1},A_z\ge1/2$,
\[
 \nabla f(y)=-\frac{\nu_{z,y}}{\nu_{z,1}},\qquad
 \|\nabla f\|_\infty+[\nabla f]_{C^\alpha}\le C\epsilon.
\]
The strip bound controls $\|f\|_\infty$.
For $n=2$ only the single column is needed.\end{proof}

In particular the bound holds under \eqref{Sumpmark1}
at the indicated smallness. For any common affine term
$L$, a pair error $[\mathbf w-M(L,\xi)]_1\le\delta$ gives
$\epsilon\le\sqrt D\,\delta/A$ by \eqref{ASWT23objective};
the same follows from a sum of the two separate error norms
at that profile. Thus the unit amplitude convention,
with the coefficients of \eqref{ASWT23model}, gives the
linear bound with weight dependence and no derivative
hypothesis. A different common positive multiplier rescales
$A$ accordingly. No absolute-error bound uniform down to
zero amplitude follows from mere closeness: for
$H=A P(x_1-h,t)$, $N=0$ and small fixed $h\ne0$, the
scalar error to $AP$ tends to zero with $A$, but the graph
remains at $h$. For a ball centered at $a\in\Pi$ of radius
$R$, the dimensionless error is
$[H-p_{3/2}^\xi(\cdot-a)]_{R,a}/(A R^{3/2})$;
apply the conclusion to coordinates $(x-a)/R$.

For $g=u-P$ in the unit normalization, on $B'_{3/4}$
we have $|\partial_tg|\le C\epsilon^{1/2}$ on $\{Tu<0\}$
and $|Tg|\le C\epsilon^{3/2}$ on $\{Tu=0\}$.
Indeed the first quantity there equals $|\partial_tP|$,
nonzero only for $f(y)<x_1<0$, and the second equals
$|TP|$, nonzero only for $0<x_1\le f(y)$. The powers
follow from the explicit profile. Thus only the position of the graph and the explicit traces of the
profile enter these two estimates.

%% file: sections/09_profile_projection.tex
\subsection{Global projection onto shifted profiles}

Use $n\ge2$, $r=1/2$, and the averaged $L^2$ inner product
$\langle\, ,\,\rangle_r$ on $B_r^+$, with norm $[\,\cdot\,]_r$.
Write $X_z(x)\coloneqq X(z+x)$ for a thin center $z$; a subscript
zero here means zero translation. We use $t=x_n$ and
reserve $s$ for signed displacement along a given thin
unit vector $\tau$. Such displacements preserve the disk
plane and commute with reflection. A normal component would
change the constraint plane. Put
\begin{equation}\label{TauShift}
 m(a,\nu,h)(x)\coloneqq aP(\nu\cdot x'+h,t),
 \qquad a\ge0,\quad \nu\in\Pi,\quad |\nu|=1,\quad h\in\mathbb R .
\end{equation}
Thus $m(a,\nu,0)=p_{3/2}^{a\nu}$. In coordinates centered
at $z$, a profile centered at $b$ has
$h=\nu\cdot(z-b)$, not $\nu\cdot b$.
On a fixed ball replacing the profile by its value at
$x+s\tau$ gives $h=s\nu\cdot\tau$; one must then also
differentiate this expression when varying $\nu$.
Allowing an independent $h$ avoids this coupling.

\input{figures/05_shifted_profile}

We minimize over amplitude, direction and translation
simultaneously. The point that requires care is the unrestricted
translation. Before using the Hessian near the reference profile,
we must exclude minimizing sequences for which $|h|$ tends to
infinity.
\begin{lemma}\label{ASWT34projection}
For $[X-P]_r$ sufficiently small the global minimum of
$[X-m(a,\nu,h)]_r^2$ is attained at a unique triple.
It lies in the chart
$\nu=(\sqrt{1-|\beta|^2},\beta)$ with
$q=(a,\beta,h)$ near $q_*=(1,0,0)$, and
\begin{equation}\label{eq:profile-parameter-estimate}
 |q-q_*|\le C_n[X-P]_r.
\end{equation}
The map from $X$ to the minimizing parameters is $C^1$ with bounded
derivative in this neighborhood.
For $n=2$ the chart is just the positive direction and
there are no $\beta$ variables.
\end{lemma}
\begin{proof}

The triangle inequality on the fixed half-ball gives
\begin{equation}\label{EstOfMinBelowApp}
 [X-m]_r\ge [P-m]_r-[X-P]_r .
\end{equation}
In particular the reference comparison is unshifted.
We show that $[P-m]_r\to0$ implies convergence of the
parameters to $(1,e_1,0)$. At $h\to+\infty$, the
unit-amplitude model divided by $h^{3/2}$ tends uniformly
to $-1$. At $h\to-\infty$, division by $\sqrt{|h|}$
gives the uniform limit $3t/2$: expand the real part from
above at the negative ray, where its vertical derivative
after negation is $3\sqrt{|h|}/2$ and the remaining error
on bounded displacements is $O(|h|^{-1/2})$. These limits
are independent of direction. Boundedness of $[m]_r$
then bounds the correspondingly multiplied amplitudes.
No resulting multiple of either limit equals $P$.
For bounded $h$, the unit-amplitude norm has positive
minimum on compact parameter sets: the profile is not
identically zero in the open half-ball. Thus $a$ is
bounded. In any limit with $m=P$, continuity gives equality
of traces. Their strictly negative regions force $h=0$
and $\nu=e_1$ by equality of the oriented half-disks;
then $a=1$. This proves the claimed separation. By
\eqref{EstOfMinBelowApp} and comparison with $P$,
when the initial error is sufficiently small, every minimizing sequence
eventually lies in an arbitrarily prescribed small closed
parameter neighborhood. Continuity gives a minimizer in
its interior (use a smaller neighborhood first).

In the chart the map $m:q\mapsto m(q)$ into $L^2$
is $C^2$. The first derivatives use bounded continuous
first derivatives of $P$. The second derivatives have
size at most
\[
 C(1+|(\nu\cdot x'+h)+it|^{-1/2}).
\]
Rotation, translation and polar integration give, uniformly in $q$,
\[
 \begin{split}
 \int_{B_r^+\cap\{|\nu\cdot x'+h+it|<d\}}|D_q^2m|^2
 &\le C\int_0^d(1+\rho^{-1})\rho\,d\rho\\
 &\le Cd,\qquad0<d<1.
 \end{split}
\]
For $q_j\to q$, use the radius-$2d$ tube bound on the
radius-$d$ limiting tube and uniform convergence off it:
$\limsup_j[D_q^2m(q_j)-D_q^2m(q)]_r^2\le Cd\to0$.
Integrating derivatives along parameter segments, first for $t>0$
and then in $L^2$, proves $C^2$ differentiability.

At $q_*$ the columns $m_i$ of the derivative are
$P,-3y_iQ/2,-3Q/2$, respectively, with $y$ the coordinates parallel to the edge. They are independent by degree and parity.
Consequently the Hessian of $\tfrac12[X-m]_r^2$,
\[
 B_{i,j}=\langle m_i,m_j\rangle_r
                -\langle X-m,m_{i,j}\rangle_r ,
\]
is bounded below by $c_n I$ in a small convex neighborhood
for all functions $X$ sufficiently close to $P$ in $[\,\cdot\,]_r$. The gradient equations
and their differential are
\begin{equation}\label{TauDerForOptCoord}
 \langle X-m,m_i\rangle_r=0,\qquad
 B\,dq=(\langle dX,m_i\rangle_r)_i .
\end{equation}
Strict convexity gives uniqueness. For two functions $X,Y$, integrate the Hessian of $\tfrac12[X-m]_r^2$
along the segment from $q(X)$ to $q(Y)$. This gives
\[
 \overline B\bigl(q(Y)-q(X)\bigr)
   =\bigl(\langle Y-X,m_i(q(Y))\rangle_r\bigr)_i,
 \qquad\overline B\ge c_n I.
\]
Thus $|q(Y)-q(X)|\le C_n[Y-X]_r$, giving
\eqref{eq:profile-parameter-estimate}. Continuity of $B,m_i$ gives
\eqref{TauDerForOptCoord} with remainder $o([dX]_r)$ and
a continuous differential.\end{proof}

\subsection{Selecting an adapted center}

We now vary the center of the half-ball and project on each such
ball separately. We choose the center for which the best profile
has zero displacement. This gives stationarity with respect to
translation of the profile on that \emph{fixed} ball. The last
two examples of this section explain why moving the ball in the
stationarity condition would change the argument.
\begin{proposition}\label{ChoosingTheRightCoordinatesForw}

Let $\mathbf w$ solve \eqref{twophasethin} on $B_1$,
$\lambda_\pm>0$, with $H,N,D$ as in \eqref{Thinagain}.
For $A>0$ assume
\begin{equation}\label{Sumpmark1Prop}
 \epsilon=[H-AP]_1/A\le c_n .
\end{equation}
For each unit $\tau\in\Pi$ with $\tau\cdot e_1\ge1/2$
there is a signed $s$ giving a center $z=s\tau$ and
a parameter $\xi=A_*\nu_*$, $A_*>0$, $|\nu_*|=1$, with
\begin{equation}\label{TranslateControl}
 |s|\le C_n\epsilon,
\end{equation}
\begin{equation}\label{RotationControl}
 |A_*/A-1|+|\nu_*-e_1|+|\xi-Ae_1|/A\le C_n\epsilon .
\end{equation}
On the recentered half-ball we have
\begin{equation}\label{eq:adapted-fit-error}
 [H_z-p_{3/2}^{\xi}]_r
 =\min_{a,\nu,h}[H_z-m(a,\nu,h)]_r
 \le A\epsilon ,
\end{equation}
and in particular
\begin{equation}\label{eq:recentered-translation-stationarity}
 \left.\frac{d}{dh}[H_z-m(A_*,\nu_*,h)]_r^2
       \right|_{h=0}=0 .
\end{equation}
The shift giving a centered joint minimum is unique in
a fixed small interval about zero. The same holds there
if we ask for a best unshifted fit with
\eqref{eq:recentered-translation-stationarity}. All constants so far depend
only on $n$. We impose no smallness condition on the initial transverse derivatives.

For any tangential affine $L$ put
\begin{equation}\label{Sumpmark2Prop}
 \delta\coloneqq [\mathbf w-M(L,Ae_1)]_1,\qquad
 D\delta^2=A^2\epsilon^2+[N-L]_1^2 .
\end{equation}
With $L_z(x')=L(z'+x')$ and
$E_z=\mathbf w_z-M(L_z,\xi)$ we have
\begin{equation}\label{Sumpmark2PropWithXI}
 [E_z]_r+[\nabla E_z]_r\le C_n\delta ,
 \qquad [E_z]_r\le\delta\quad
      \text{if }\sqrt D\,\delta/A\le c_n .
\end{equation}
Both estimates hold also when replacing $L_z$ by
$\ell_z(x')=N(z)+\nabla_{x'}N(z)\cdot x'$.
With $L=0$ this gives in particular
$[\nabla''_{\nu_*}\mathbf w_z]_r\le C_n\delta$.
For general $L$ the common affine derivative must be
subtracted in this last assertion.
\end{proposition}
\begin{proof}
Put $U\coloneqq H/A$. On $B_r^+$ take
$X=U_b$ with $b\in\Pi$, $|b|\le b_0$ for a small fixed
$b_0<1/8$. The reference data are
$P_b=m(1,e_1,b_1)$. Their distance to $P$ is
$O(|b_1|)$, and
$[U_b-P_b]_r\le r^{-n/2}\epsilon$. Apply
Lemma \ref{ASWT34projection} uniformly by choosing
$b_0$ first and then $c_n$ small. The selected parameters
$q(b)=(a(b),\beta(b),h(b))$, with direction $\nu(b)$,
satisfy
\begin{equation}\label{eq:fit-near-translated-profile}
 |a(b)-1|+|\nu(b)-e_1|+|h(b)-b_1|
       \le C_n\epsilon .
\end{equation}

Smoothing in the thin variables on a larger ball and passing in
$H^1$ gives the segment formula. Continuity of $L^2$ translations
(by approximation with continuous functions) then gives
$b\mapsto U_b\in C^1(L^2(B_r^+))$, with tangential derivatives.
For any unit $v\in\Pi$ we claim
\begin{equation}\label{ASWT34slope}
 |D_v a|+|D_v\beta|+
 |D_v h-\nu(b)\cdot v|\le C_n\epsilon .
\end{equation}
By the scalar comparison in \eqref{W12L2Est},
$[\nabla(U-P)]_{3/4}\le C_n\epsilon$.
Also the spatial gradient of $m$ is Lipschitz in $q$
as an $L^2$ field by the same tube integral as above:
the mixed parameter and space derivatives have the same
bound. Hence by \eqref{eq:fit-near-translated-profile}
\[
 [\partial_v U_b-(\nu(b)\cdot v)m_h(q(b))]_r
 \le C_n\epsilon ,
\]
since $\partial_v m=(\nu(b)\cdot v)m_h$.
Comparison with $P_b$ bounds the residual by $r^{-n/2}\epsilon$,
so $B_{\cdot h}=(\langle m_h,m_i\rangle_r)_i+O(\epsilon)$.
Subtracting $(\nu(b)\cdot v)B_{\cdot h}$ in
\eqref{TauDerForOptCoord} and using $\|B^{-1}\|\le C_n$
proves \eqref{ASWT34slope}.

In particular $\frac{d}{ds}h(s\tau)\ge1/4$ on
$[-b_0,b_0]$ for sufficiently small $\epsilon$,
and $|h(0)|\le C_n\epsilon$. The intermediate value
theorem gives a unique zero, with \eqref{TranslateControl}.
At this $z=s\tau$ use $A_*=Aa(z)$, $\nu_*=\nu(z)$.
This proves \eqref{RotationControl}, the minimizing identity
and the stationarity condition. Conversely any unshifted
best fit for these trial data is in the convex neighborhood
by the same separation and comparison with $P$ (decrease
$b_0,c_n$ if necessary). Its normal equations together
with \eqref{eq:recentered-translation-stationarity} give every equation of
the joint minimum, hence the same parameters.
If $\epsilon=0$ the zero is $s=0$ and $\xi=Ae_1$.

For the pair estimate, compare to the original translated
model on $B_{5/8}^+$ in the new coordinates. Its common
component is exactly $L_z$, and its scalar component
$AP_z$ differs from $p_{3/2}^{\xi}$ by at most
$C_n A\epsilon$ there in averaged norm by the bounded
first derivatives and \eqref{TranslateControl}--\eqref{RotationControl}.
As $B_{5/8}(z)\subset B_1$, restriction, \eqref{ASWT23objective}
and $A\epsilon\le\sqrt D\,\delta$ give
$[E_z]_{5/8}\le C_n\delta$. By \eqref{ASWT23harmonic}
and the projection argument preceding it, $\ell_z$ is the
best common affine fit on every such concentric ball.
It therefore cannot increase this error. Both models solve
the same thin constraint with their own spherical data.
Use \eqref{W12L2Est} between $5/8$ and $1/2$ for the
gradient bound. Differentiating parallel to the edge of the fitted profile eliminates
its contribution and proves the stated
transverse estimate. The same gradient bound relative to
the model holds on the original half-ball with the same
profile parameter and $L$ or $\ell_0$, since the
comparison there just omits the shift.

For the value estimates on the moving ball, we first prove a strict gain.
There is $\theta_n<1$ such that at the selected center
\begin{equation}\label{ASWT34gap}
 [U_z-P_z]_r\le\theta_n\epsilon
\end{equation}
when the initial error is sufficiently small. This includes $z=0$.
In fact the even reflection of $e^2$, $e=U-P$, satisfies
$\Delta(e^2)\ge2|\nabla e|^2$ in distributions.
For nonnegative smooth tests $\phi$ on the upper side
supported off the sphere, the convex increments
$-\phi e,\phi e$ for the two solutions, scaled to keep the
multipliers in $[0,1]$, give
$\int\nabla e\cdot\nabla(\phi e)\le0$.
Expanding and taking the sum of reflected tests proves
the assertion.

If \eqref{ASWT34gap} were false, we could choose a sequence $\epsilon_j\to0$ of positive
errors with the quotient in \eqref{ASWT34gap} at least
$1-o(1)$. By \eqref{W12L2Est} the normalized differences
$v_j=e_j/\epsilon_j$ have a weak limit $v$ on the unit
half-ball in $L^2$, strongly in $L^2$ and weakly in $H^1$
on every smaller half-ball after passing to a subsequence by the Rellich--Kondrachov theorem. Their even
reflections give
$\Delta(v^2)\ge2|\nabla v|^2$ by weak lower semicontinuity
with nonnegative tests. As $z_j\to0$, translation
continuity for $v$ and strong convergence on a larger ball
give $[v]_r\ge1$, whereas $[v]_1\le1$.

Mollify $v^2$ with a nonnegative kernel, writing $F_h=(v^2)*\rho_h$.
The divergence theorem and radial integration give, on inner balls,
\[
 \begin{gathered}
 \frac{d}{dR}\frac1{|B_R|}\int_{B_R}F_h
 =\frac1{2R|B_R|}\int_{B_R}(R^2-|x|^2)\Delta F_h\ge0,\\
 \Delta F_h\ge2(|\nabla v|^2*\rho_h).
 \end{gathered}
\]
Passing to the limit proves monotonicity of the ball means, including
radius one by monotone convergence of the integrals. Equality from
$r$ to $1$ forces $\nabla v=0$: positive gradient energy on any
smaller ball would give a fixed positive increase over a closed
radius interval above that ball and $r$, contradicting equality.
But on any compact thin patch strictly in $x_1<0$,
$Tv=0$: take the cutoff in \eqref{ASWT23cost} equal to
one there and use
$L_P(\eta^2 U_j)=\int\eta^2(-TU_j)\partial_tP$,
with $\partial_tP$ bounded below by a positive constant
on the patch. Thus the $L^1$ trace of $v_j$ there is
$O(\epsilon_j)$ and the weak trace limit vanishes.
The constant $v$ would be zero, a contradiction.
This proves \eqref{ASWT34gap}. Since $P_z$ is an allowed
shifted model, the scalar minimum in
\eqref{eq:adapted-fit-error} is at most $\theta_n A\epsilon$.

Write $N-L=B+g$ with $B=(N-L)(0)$. The even harmonic
function $g$ vanishes at zero, and
$[N-L]_1^2=B^2+[g]_1^2$ by mean value.
For all small $|z|$, $[g_z]_r\le\theta'_n[g]_1$
with $\theta'_n<1$. Indeed the same contradiction
argument applies to $g/[g]_1$ when nonzero: harmonic
interior derivative estimates give local uniform
compactness, and a constant limit is zero by its value
at zero. Moreover $|g(z)|\le C_n |z|[g]_1$ by the
interior gradient estimate. Thus
\[
 [(N-L)_z]_r^2
  = B^2+2B g(z)+[g_z]_r^2
  \le [N-L]_1^2+C_n B^2|z|^2
\]
by absorbing the mixed term in
$(1-(\theta'_n)^2)[g]_1^2$. Since $B^2\le D\delta^2$
and $|z|\le C_n\epsilon$, \eqref{ASWT23objective} gives
\[
 \begin{split}
 D[E_z]_r^2
 &\le\theta_n^2 A^2\epsilon^2+[N-L]_1^2
                             +C_nD\delta^2\epsilon^2\\
 &\le A^2\epsilon^2+[N-L]_1^2=D\delta^2
 \end{split}
\]
provided $C_nD\delta^2\le(1-\theta_n^2)A^2$.
Affine optimality gives the same bound for $\ell_z$.\end{proof}

\subsection{Rescaling and variation of the fitted center along the edge}
For a ball of radius $R$ about $b\in\Pi$, rotate the
reference axis to $e_1$ and apply the proposition to
$\mathbf w(b+Rx)/R^{3/2}$. The reference model is centered
at $b$, with amplitude $A$ in physical variables. If
$\delta_R$ is the averaged pair error there against that
model (including a chosen common affine term), then
\[
 \epsilon=\frac{[H-p_{3/2}^{Ae_1}(\cdot-b)]_{R,b}}{A R^{3/2}}
   \le \frac{\sqrt D\,\delta_R}{A R^{3/2}} .
\]
The rightmost ratio controls the stronger smallness
requirement. A common affine term rescales to
$L(b'+R x')/R^{3/2}$. The displacement and new parameter
in physical coordinates satisfy
\begin{equation}\label{TauEst123}
 |\Delta b|\le C_n R\epsilon,\qquad
 |\xi-Ae_1|\le C_n A\epsilon .
\end{equation}
The new ball is $B_{R/2}(b+\Delta b)$. The value error
plus $R$ times the gradient error there is bounded by
$C_n\delta_R$. In particular the unit normalization has $A=R=1$, $L=0$, $c_\pm=\lambda_\mp/D$.
For the piecewise field the whole-ball averaged squared
norm is one half the reflected pair average of the squared
norm. The same factor applies at both radii. Thus the
constant-one value comparison also holds in that convention.
With a denominator $d>0$ in place of $D$ in $c_\pm$,
the reference amplitude is $D/d$; there is no uniform
absolute-error shift estimate as this tends to zero.
Indeed the translated scalar profile $A P(x_1-b_1,t)$
with $N=0$ requires the fixed displacement $b_1$ along
$e_1$ for any small fixed $b_1\ne0$, even as its
absolute error tends to zero. At $A=0$ the zero field
selects no direction or center.

In the new coordinates $x\mapsto b+\Delta b+(R/2)x$,
divide values by $(R/2)^{3/2}$. Then the joint scalar
minimum gives \eqref{Sumpmark1} and \eqref{eq:fixed-ball-stationarity}
on the unit ball provided $2^{3/2}A\epsilon/A_*$ is
below the chosen threshold. We therefore fix the scale of improvement before choosing the
tolerance in the original comparison. At the new center $b+\Delta b$
we take the affine projection and subtract the common affine part as in
Corollary~\ref{TwoPhaseThinReg}.

In particular on the original unit ball take
$b=(0,y,0)$, $|y|<1/2$, and $R=1/2$.
The reference profile does not change and the rescaled
scalar error is at most $2^{(n+3)/2}\epsilon$ with the
original $\epsilon$ of \eqref{Sumpmark1Prop}.
One may take $\tau=e_1$. The centers
$b+s(y)e_1$ selected for these quarter-ball fits satisfy
\[
 |s(y)|\le C_n\epsilon,\qquad
 |s(y)-s(\widetilde y)|\le C_n\epsilon|y-\widetilde y|.
\]
Indeed on this thin cylinder fit the data
$H(b+s e_1+R\,\cdot)/(A R^{3/2})$ on $B_r^+$.
At each $b$ the preceding derivative estimates apply in
a fixed neighborhood, using the same uniquely determined
function giving the fitted shift on overlaps. In physical coordinates the
rescaled shift has derivative at least $1/(4R)$
along $e_1$ and derivatives parallel to the edge at most $C_n\epsilon/R$
throughout $|s|\le C_n\epsilon$ (enlarge the constant to
contain the roots, then decrease $\epsilon$). Integrate
first between the two positions along the edge at fixed $s$, then
along $e_1$ to the second zero. These are fitted centers;
the argument does not identify them with actual branch
points. In two dimensions there is only one base point.

\subsection{Comparison with the original fixed-ball fit}
Let $(a_0,\nu_0,h_0)$ fit $U$ on $B_r^+$ without
recentering. Since $\nu_0\cdot\tau\ge1/4$, this is
also a global fit among profiles with argument
$x-s_{\rm f}\tau$ on that fixed ball, with
$s_{\rm f}=-h_0/(\nu_0\cdot\tau)$. For the argument
$x+s_{\rm f}\tau$ reverse the sign of the parameter.
This holds for pair least squares as well, whether keeping
the common affine term fixed or optimizing it separately.
The original-ball fit satisfies the same order bounds on
shift, amplitude and direction, by \eqref{eq:fit-near-translated-profile}.
At the original center the scalar gap and monotonicity of
the mean square of $N-L$ also give the same estimate for the values with constant one there. In fact for the selected shift $s$,
\[
 |s-s_{\rm f}|+|a(z)-a_0|+|\nu_*-\nu_0|\le C_n\epsilon^2 .
\]
Integrate \eqref{ASWT34slope} over a segment of length
$O(\epsilon)$ to get the last two estimates and
$0=h_0+s\nu_0\cdot\tau+O(\epsilon^2)$. These statements
are for the squared pair norm. Minimizing the sum of
two separate norms is not justified by this argument.

\begin{example}[Quadratic discrepancy of fitted centers]\label{ex:quadratic-fit-centers}
We exhibit a case in which the distance between the two centers is of
precisely second order in the fitting error. Let $n>2$, $\kappa>0$ small, and on
$B_2^+$ put
\[
 S\coloneqq x_1-\kappa|x|^2,\quad d\coloneqq 1-2\kappa x_1+\kappa^2|x|^2,
\]
\[
 a=(n+1)/2,\qquad V_\kappa=d^{-a}P(S,t).
\]
This is a scalar solution. Indeed $d>0$,
$|\nabla S|^2=1-4\kappa S$ and $\partial_t S=-2\kappa t$.
By harmonicity and homogeneity in two variables, with
$F=P(S,t)$,
\[
 \Delta F=-2\kappa(n+1)P_s(S,t),\qquad
 \nabla d\cdot\nabla F=-2\kappa d P_s(S,t)+3\kappa^2 F.
\]
Here $P_s$ is the first argument derivative;
use $SP_{ss}+tP_{st}=P_s/2$ and
$\nabla d\cdot\nabla S=-2\kappa d+2\kappa^2 S$.
Since $\Delta d^{-a}=6a\kappa^2 d^{-a-1}$
by $|\nabla d|^2=4\kappa^2 d$, the product is harmonic.
At $t=0$ the prefactor is positive and its vertical
derivative and that of $S$ vanish. The trace and normal
signs and complementarity thus hold. The gradient extends
continuously, so integration above $t=\eta$ and passage to
zero gives the weak flux on compact patches, hence the
variational law by Definition \ref{ASWT23scalar} and its
testing argument. For a solution pair take $N=0$.
Uniformly on compact half-balls,
\[
 V_\kappa=P+\kappa W+o(\kappa),\qquad
 W=(n+1)x_1P+\tfrac32|x|^2Q .
\]
Here $W$ is a harmonic mixed mode of degree $5/2$:
harmonicity follows by distributional passage in the
difference quotients, the boundary conditions follow
from the formula off the edge, and its worst gradient
is locally $O((x_1^2+t^2)^{-1/4})$ on bounded sets.
The cutoff and angular calculation in Lemma \ref{EJ}
give orthogonality to $P,Q$ and the rotation columns.

On $B_r^+(b e_1)$ the fitted direction is $e_1$ by
uniqueness and symmetry in the coordinates parallel to the edge. Write the
fitted profile in the original coordinates as
$M_b(x)=a_bP(x_1+l_b,t)$, so $l_b=h(b e_1)-b$
using $V_\kappa$ as data. Uniformly for $|b|\le2\kappa$,
\[
 (a_b,l_b)=(1,0)+o(\kappa).
\]
Indeed the translated reference $P_{b e_1}$ fits with
parameters $(1,e_1,b)$; the difference of the data
divided by $\kappa$ converges uniformly to $W$. Apply the
continuous differential \eqref{TauDerForOptCoord}, which
annihilates $W$ at $P$.

Now differentiate the two normal equations with the
domain moving and with parameters $(a_b,l_b)$ in the
original frame. With $i$ ranging over these two parameters,
\begin{equation}\label{ASWT34surface}
 B_b\binom{a_b'}{l_b'}=
 \left(\frac1{|B_r^+|}\int_{S_r^+(b e_1)}
 (V_\kappa-M_b)(M_b)_i\,\frac{x_1-b}{r}\right)_i ,
\end{equation}
where $S_r^+$ is the curved hemisphere and $B_b$ the
two-variable Hessian on this ball. For the parameter
derivative use the same $L^2$ calculation as in
\eqref{TauDerForOptCoord}. With parameters held fixed,
integrate the continuous integrand first along lines
parallel to $e_1$: endpoint differentiation gives the
displayed boundary integral, with no thin-face term.

The matrix tends to the positive diagonal Gram matrix
of $P,-3Q/2$. After division by $\kappa$ the second
right-hand component tends to a nonzero constant since
\[
 \int_{S_r^+} WQ x_1\ne0 .
\]
Indeed, at fixed $\rho=(x_1^2+t^2)^{1/2}$ and coordinates along the edge the angular integral over $(0,\pi)$ equals
$\pi(3r^2\rho^2-(n+1)\rho^4)/8$ by cosine products.
The spherical averages of $\rho^2,\rho^4$ are respectively
$2r^2/n,8r^4/(n(n+2))$. For the fourth moment, rotating
two coordinates by $\pi/4$ shows the average of $x_i^4$
is three times that of $x_i^2x_j^2$ for $i\ne j$; expand
$|x|^4$ on the full sphere and use evenness. The indicated
combination has mean $-2(n-2)r^4/(n(n+2))$ before the
angular factor.

Consequently $l_b'=c\kappa+o(\kappa)$ with $c\ne0$
uniformly for $|b|\le2\kappa$; the first component in
\eqref{ASWT34surface} is $O(\kappa)$ by the uniform
expansion. Use $U(x)=V_\kappa(x+\kappa e_1)$ on the
unit ball, so the original observation center in the
coordinates of $V_\kappa$ is $b=\kappa$.
Its error is comparable to $\kappa$ since
$(U-P)/\kappa\to W-3Q/2$ uniformly, a nonzero limit.
The adapted observation center $b_*$ solves
$b_*+l_{b_*}=0$ and is $o(\kappa)$ by the opposite signs
at $\pm2\kappa$ and the uniform parameter estimate.
The original fixed-ball fit instead locates the edge at
$-l_\kappa$. Their difference is
$b_*+l_\kappa=l_\kappa-l_{b_*}=c\kappa^2+o(\kappa^2)$.
Thus the adapted center and the edge of the original-ball
best profile differ at quadratic order.
\end{example}

\subsection{Stationarity and a moving observation ball}
For a scalar residual $G(x,s)=H(x)-m(a,\nu,\pm s\,\nu\cdot\tau)(x)$,
with either choice of translation direction, differentiation gives
\begin{equation}\label{ASWT34moving}
 \frac{d}{ds}\int_{B_r^+(s\tau)}G^2
 =2\int_{B_r^+(s\tau)}G\,\partial_sG
   +\int_{S_r^+(s\tau)}G^2\,\frac{(x-s\tau)\cdot\tau}{r}.
\end{equation}
Here $\partial_s$ holds $x$ fixed. The formula holds
by the endpoint calculation above for continuous fields
on interior balls (in particular for our explicit test).
With $a,\nu$ fixed, only the first integral is captured by
a profile derivative on a fixed ball; at the centered
minimum it vanishes for the matching sign. An exact fit
does not in general even have an unsquared derivative:
for $H=P$, $a=1$, $\nu=\tau=e_1$, the moving norm is
$|s|(3/2)\|Q\|_{L^2(B_r^+)}+o(|s|)$ by translation to
a fixed ball and the first derivative formula.

\begin{example}[Nonzero derivative on a moving ball]\label{ex:moving-ball-stationarity}
Take $n=2$, $\tau=e_1$, $N=0$,
$J_j=\operatorname{Re}(x_1+it)^{j/2}$ and
\[
 H=P+\eta(J_5+J_7),\qquad 0<\eta<1/8.
\]
This is a scalar solution: on $x_1>0$ the trace is
$x_1^{3/2}(-1+\eta(x_1+x_1^2))<0$ with zero vertical
derivative; at $x_1=-u<0$ the trace vanishes with
vertical derivative
$\sqrt u(3+5\eta u-7\eta u^2)/2\ge0$. The gradient
is continuous up to the disk, giving the weak flux as
above. The sum of the extra modes is orthogonal to $P,Q$
on the fixed half-ball by angular integration. Hence
$(1,e_1,0)$ is the unique fixed-ball fit for small $\eta$
by Lemma \ref{ASWT34projection} and strict convexity in
its chart. With $N=0$ both correctly signed phasewise errors
are constant multiples of the scalar residual, so the
same fit minimizes even their sum of norms.
At that fit the first integral of \eqref{ASWT34moving}
vanishes for either sign. But the second is
\[
 \eta^2 r\int_0^\pi
  \big(r^{5/2}\cos(5\theta/2)+r^{7/2}\cos(7\theta/2)\big)^2
    \cos\theta\,d\theta
 =\tfrac{\pi}{2}\eta^2 r^7>0 .
\]
Only the cross product contributes by cosine orthogonality.
The norm is positive here, so neither its derivative nor
the derivative of its square vanishes. The example works
for every pair of positive weights by \eqref{ASWT23inverse};
the transverse derivative is zero. Thus stationarity with respect to translation of the profile on a fixed ball does not imply stationarity when the observation
ball moves. The condition \eqref{eq:recentered-translation-stationarity}
on the selected fixed ball supplies the orthogonality conditions used in Lemma~\ref{EJ}.
\end{example}

%% file: figures/05_shifted_profile.tex
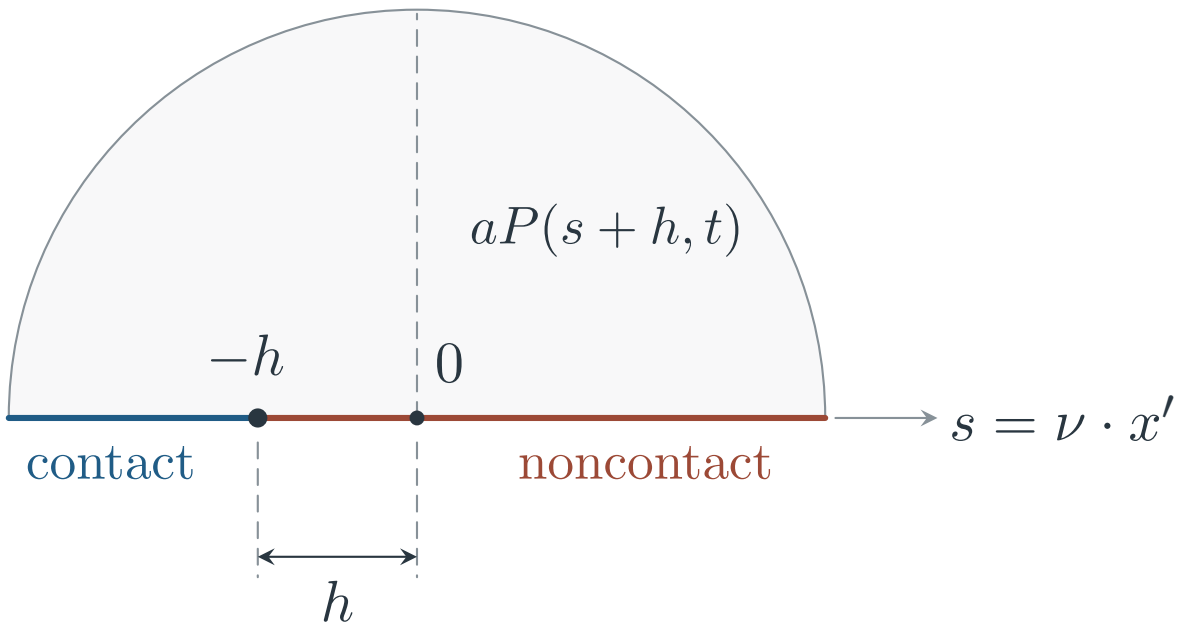
\begin{figure}[htbp]
\centering
\begin{tikzpicture}[asw,x=1.35cm,y=1.35cm]
\fill[aswGray!6] (2,0) arc(0:180:2)--cycle;
\draw[aswGray] (2,0) arc(0:180:2);
\draw[guide] (0,0)--(0,1.98);
\draw[plusline] (-2,0)--(-.78,0);
\draw[minusline] (-.78,0)--(2,0);
\draw[axisline] (2.05,0)--(2.55,0) node[right] {$s=\nu\cdot x'$};
\draw[guide] (-.78,-.12)--(-.78,-.78) (0,-.12)--(0,-.78);
\draw[<->,aswInk] (-.78,-.68)--(0,-.68);
\node[below] at (-.39,-.74) {$h$};
\fill[aswInk] (-.78,0) circle (1.8pt);
\fill[aswInk] (0,0) circle (1.4pt);
\node[above] at (-.84,.13) {$-h$};
\node[above right] at (.03,.12) {$0$};
\node[below,note,text=aswBlue] at (-1.50,-.08) {contact};
\node[below,note,text=aswRed] at (1.12,-.08) {noncontact};
\node[note] at (.93,.92) {$aP(s+h,t)$};
\end{tikzpicture}
\caption{A positive translation parameter in \eqref{TauShift}. The observation half-ball stays centered at $0$. The contact set on its diameter ends at $s=-h$, a distance $h$ to the left of the center. The picture assumes $a>0$ and $0<h<r$.}
\label{fig:shifted-profile}
\end{figure}

%% file: sections/10_branch_manifold.tex
\section{The branch set under relative approximation}\label{sec:branch}\label{SEcSingSet}

The preceding estimates concern a pair of functions on flat
half-balls. To apply them to a minimizer we first straighten
its two phase boundaries separately
(Figure~\ref{fig:vertical-charts}). The difference between the
resulting pair and a solution of the linearized problem contributes
to the error at the next scale. We measure that error relative
to the amplitude of the opening.

The choice of center requires two steps. The projection from
Section~\ref{sec:profiles} gives a center at which the approximation
improves. This center need not be a branch point. We first use
the improvement to locate any branch points that may be present.
We then prove existence by showing that on each line parallel to
$\eta$ in the base there is a transition from contact to separation
in the region under consideration. At a branch point we can repeat
the estimates on concentric balls.

Throughout this section both Bernoulli weights are positive.
Statements involving a tangential profile assume $n\ge2$.
Whenever we rotate one unit direction to a nearby one, we rotate
through the smaller angle in their span and fix its orthogonal
complement. For coincident directions we take the identity.

\emph{Proof of Theorem~\ref{thm:intro-branch}.}
Proposition~\ref{ApproxByTwoPhaseThinProp} supplies the graphs on a larger disk.
In the minimizing frame the two hypotheses in \eqref{eq:relative-opening}
are precisely \eqref{ASWT28input} and \eqref{ASWT30entry}.
The coefficient estimate \eqref{ASWT28bound} bounds $A$ when
$(\gamma+\delta)/A$ is small. Hence $\gamma+\delta\le C\epsilon$,
as required for \eqref{ASWT29interior}.
Theorem~\ref{regularityofthesingularsettheorem} with $L=1/2$
gives the graph in $B_{1/4}$ and the estimates for its two normal directions.
The full-ball comparison in the second case of
Theorem~\ref{regularityofthesingularsettheorem} gives $L=1$ and the graph in $B_{1/2}$.

\input{sections/10_physical_chart}
\input{sections/10_critical_moments}
\input{sections/10_selected_step}

\input{sections/10_buffered_refit}

\input{sections/10_forced_iteration}
\input{sections/10_anchored_return}
\input{sections/10_branch_entry}
\input{sections/10_all_radii}

\input{sections/10_branch_graph}

%% file: sections/10_physical_chart.tex
\subsection{Comparison after straightening the two phase boundaries}
The order constraint survives the two changes of variables
because both leave $x'$ fixed. The following proposition estimates
the error made by replacing the transformed Dirichlet integrals
by the ordinary Dirichlet integrals with the same outer data.
\begin{proposition}\label{ApproxByTwoPhaseThinProp}

{Fix positive weights and put $\beta_\pm\coloneqq \sqrt2\lambda_\pm$.
For some $\delta_0,C>0$ depending only on $n,\lambda_\pm$,
suppose after rotation that
\begin{equation}\label{AssUInFDelta}
 u\in F(\delta,\beta_\pm e_n,1,0),
 \qquad 0<\delta\le\delta_0 .
\end{equation}
On the two phases define the signed residuals:
\begin{equation}\label{DefOfWF}
 v^\pm(x)\coloneqq \frac{u(x)-\beta_\pm x_n}{\delta},
 \qquad x\in\Omega^\pm=\Omega_u^\pm.
\end{equation}
If the origin is a two-phase point, take $b=9/16$, $Q^\pm=B_b^\pm$.
There are ordered graphs $f^-\le f^+$ of the phase boundaries
in $B'_b\times(-5/8,5/8)$.
With their vertical changes of coordinates
\begin{equation}\label{eq:vertical-chart-maps}
 \begin{split}
 F_\pm(x)&\coloneqq (x',x_n-f^\pm(x')),\\
 G_\pm(y)&\coloneqq (y',y_n+f^\pm(y')), \qquad
 V^\pm\coloneqq v^\pm\circ G_\pm ,
 \end{split}
\end{equation}
there is a unique solution $w$ of \eqref{twophasethin}
on $Q^\pm$ with spherical traces $V^\pm$ and
$\lambda_-Tw^+\le\lambda_+Tw^-$ on the base.
Here $T$ denotes the trace from the indicated side. Then
\begin{equation}\label{ASWT27rate}
 \begin{split}
 \sum_{\sigma=\pm}\|V^\sigma-w^\sigma\|_{H^1(Q^\sigma)}
 &\le C\delta,\\
 \sum_{\sigma=\pm}\|v^\sigma-w^\sigma\circ F_\sigma\|
                 _{H^1(\Omega^\sigma\cap B_{1/2})}
 &\le C\delta .
 \end{split}
\end{equation}
No equality of traces across a gap is imposed.

If the origin need not be a two-phase point but a phase boundary meets $B_{1/2}$,
the same estimates hold on the cylinders specified
below, prescribing $V$ on every outer face. Include both
phase boundaries if both meet the ball or if the second touches
the first over the chart. If only one boundary is present, minimize the scalar Dirichlet integral
on the corresponding cylinder without a constraint at its base.
If neither boundary meets the ball, either $u$ vanishes there or the
ball lies in a single phase, where the corresponding residual is
harmonic.
\par}
\end{proposition}

\input{figures/06_vertical_charts}

\begin{proof}
{ Fix $\theta=1/4$ and apply the proof of
Corollary \ref{FreeBoundaryRegularity} with $\alpha=\theta$.
The pair in \eqref{AssUInFDelta} is admissible by
\eqref{eq:canonical-slope-set}; optimality is not required.
The crossing and chord bounds on $B_{7/8}$ hold with
$L=C\delta$. Use
\[
 D_b=B'_b\times(-5/8,5/8)\subset B_{27/32}.
\]
From a phase-boundary point in $B_{1/2}$ join to each endpoint
$(x',\pm5/8)$, $|x'|<b$. The vertical difference exceeds
$1/8$ and the horizontal one is at most $2b$. Thus the
endpoints are on opposite strict sides, and each vertical
line in the cylinder crosses exactly once. The same
argument starts the second graph from any contact on
the first one: take $2bL<1/128$, so this point of contact has height in absolute value at most $1/2+1/128$. Therefore,
for every included phase boundary, writing $k_\sigma=f^\sigma(0)$,
\[
 \begin{split}
 \Omega^\sigma\cap D_b
 &=D_b\cap\{\sigma(x_n-f^\sigma(x'))>0\},\\
 |k_\sigma|&\le 1/2+1/64,\qquad
 \|f^\sigma-k_\sigma\|_{C^{1,\theta}(B'_b)}
 \le C\delta .
 \end{split}
\]
Indeed the proof of \eqref{ASWT26vectors} holds throughout
$B_{7/8}$ and yields the same bound on the graph normals
as before. If the second phase boundary is omitted, its phase
is absent in $B_{1/2}$ by connectedness and the presence
of the first phase. The same connectedness argument and
interior harmonicity prove the alternative in which the phase boundary is absent.

Use the cylinders
\[
 Q^\sigma=\{(y',t): |y'|<b,\ 0<\sigma t<b-\sigma k_\sigma\}.
\]
Their heights lie between $1/32$ and $2$. The face opposite the base maps to height $\sigma b+f^\sigma-k_\sigma$; hence
\[
 \Omega^\sigma\cap B_{1/2}
 \subset G_\sigma(Q^\sigma)
 \subset \Omega^\sigma\cap D_b .
\]
If the origin is a two-phase point, use the half-balls $Q^\sigma$ of the statement:
$k_\pm=0$ and the displacements are at most $1/128$.
The same inclusions hold when $\max\{|k_+|,|k_-|\}\le1/32$, since
$1/32+1/128<b-1/2$. In either case $F_\sigma,G_\sigma$
are inverse on matching domains and are $O(\delta)$ from identity
in $C^{1,\theta}$ after removing the constant translations.
\par}
{\textit{A uniform bound up to the phase boundaries.}

At every $z\in\Gamma_u^\sigma\cap B_{7/8}$,
\eqref{eq:sheet-initial-error}, \eqref{eq:sheet-component-iteration}, \eqref{eq:incident-vector-limit}
and \eqref{ASWT26vectors} give, for $r_i=s^i/16$,
\begin{equation}\label{ASWT27scale}
 \begin{split}
 M_\sigma(b_i,r_i,z)+|b_i-B_\sigma(z)|
     &\le C\delta r_i^\theta,\\
 \|B_\sigma-\beta_\sigma e_n\|_{C^\theta}
     &\le C\delta .
 \end{split}
\end{equation}
Here $s$ is fixed before reducing $\delta_0$ to allow
the initial restriction loss $16^{(n+1)/2}$ and the
single switch in that iteration. The bound is independent
of the distance to the other phase boundary.

Let $x\in\Omega^\sigma\cap B_{55/64}$,
$h=\operatorname{dist}(x,\partial\Omega^\sigma)$,
$t=\min(h,1/128)$, taking phases inside $B_1$.
By \eqref{ASWclearing} there is $q\in B_{t/8}(x)$
with $u^\sigma(q)\ge c t$. For $y\in B_{t/8}(x)$,
$B_{t/8}(q)\subset B_{3t/8}(y)\subset B_{t/2}(x)$.
The means of the positive harmonic function $u^\sigma$
on these first two balls therefore give $u^\sigma(y)\ge
3^{-n}u^\sigma(q)$. The mean formula for the derivatives
of the signed $u$ and Cauchy--Schwarz yield
\[
 |\nabla u(x)-b_*|^2
 \le C t^{-n-1}\int_{B_{t/8}(x)}
           u^\sigma|\nabla u-b_*|^2
\]
for every constant vector $b_*$.
If $h\le 1/128$, choose a nearest point $z$ (in $B_{7/8}$)
and the largest $i$ with $r_i\ge2h$. The ball of integration
lies in $B_{r_i}(z)$, and $r_i<2h/s$. Taking $b_*=b_i$
and using \eqref{ASWT27scale} gives
\[
 |\nabla u(x)-B_\sigma(z)|\le C\delta h^\theta .
\]
For larger $h$ use $b_*=\beta_\sigma e_n$ and
\eqref{AssUInFDelta} directly. Consequently
$|\nabla v^\sigma|\le C$, with continuous boundary
values of $\nabla u$ given by $B_\sigma$.
\par}

{For $x\in\Omega^\sigma\cap B_{27/32}$, the oscillation
of $\nabla u$ on $B_{t/4}(x)$ is at most $C\delta t^\theta$.
Indeed for $h\le1/256$ all the nearest points needed
there are within $3h$ of one another, and for larger $h$
use the uniform bound after subtraction of $\beta_\sigma e_n$.
Differentiating a smooth radial average of mass one and
radius $t/4$ of the harmonic gradient, after subtracting
its central value, gives
$|D^2v^\sigma(x)|\le C t^{\theta-1}$.
For two points of distance $\ell<t/4$, the truncated distance
on their segment is at least $3t/4$, whence
\[
 |\nabla v^\sigma(x)-\nabla v^\sigma(y)|
 \le Ct^{\theta-1}\ell\le C\ell^\theta.
\]
For $\ell\ge t/4$ and $\ell<1/1024$,
the two boundary distances are at most $5\ell$ and the
nearest points are within $11\ell$; use
\eqref{ASWT27scale} and the preceding pointwise bound.
Larger $\ell$ only need the supremum bound. This proves
\begin{equation}\label{eq:sheet-residual-gradient-bound}
 \|\nabla v^\sigma\|_{C^\theta(\Omega^\sigma\cap B_{27/32})}
 \le C .
\end{equation}

On each chart
 the boundary value is fixed by $u=0$:
\begin{equation}\label{eq:residual-equation-and-trace}
 \Delta v^\sigma=0\text{ in }\Omega^\sigma,\qquad
 TV^\sigma=-\beta_\sigma f^\sigma/\delta .
\end{equation}
Vertical integration and \eqref{eq:sheet-residual-gradient-bound} bound
$v^\sigma+\beta_\sigma k_\sigma/\delta$ in $C^{1,\theta}$
on its part of $D_b$. At a common origin, the same
crossing argument from zero to $(x',\pm1/8)$ for
$|x'|<3/4$ gives graphs of height $O(\delta)$ there.
The vertical segments to points of $B_{3/4}$ are inside
$B_{27/32}$, so
\begin{equation}\label{VinLInfty}
 \max_{\sigma=\pm}\|v^\sigma\|_{L^\infty(\Omega^\sigma\cap B_{3/4})}
 \le C \qquad(0\in\Gamma''_u).
\end{equation}
The order constraint uses these traces. Subtracting separate constants
from the two components could change their order.
\par}
{\textit{Energy and orientation.}

With column gradients let $p_\sigma=\nabla'f^\sigma$,
$J_\sigma=(1+|p_\sigma|^2)^{1/2}$. Then
\begin{equation}\label{ASWT27metric}
 \begin{split}
 DF_\sigma(G_\sigma)&=(DG_\sigma)^{-1}
 =\begin{pmatrix} I&0\\-p_\sigma^t&1\end{pmatrix},
 \qquad \det DG_\sigma=1,\\
 A_\sigma&=|\det DG_\sigma|(DG_\sigma)^{-1}(DG_\sigma)^{-t}
 =\begin{pmatrix} I&-p_\sigma\\-p_\sigma^t&J_\sigma^2\end{pmatrix}.
 \end{split}
\end{equation}
Here the inverse matrix is taken at $y$. Thus
$\|A_\sigma-I\|_{C^\theta}\le C\delta$ with uniform
ellipticity. For any field $H$ on $Q^\sigma$ the physical
gradient of $H\circ F_\sigma$ at $G_\sigma(y)$ is
$(DG_\sigma)^{-t}\nabla H$. Bounded shear derivatives and unit
Jacobian extend this rule to $H^1$ by local mollification.
Testing harmonicity gives $\operatorname{div}(A_\sigma\nabla V^\sigma)=0$,
while \eqref{eq:sheet-residual-gradient-bound} gives $\|\nabla V^\sigma\|_\infty\le C$.
\par}
{By \eqref{eq:residual-equation-and-trace} the feasible order is

\begin{equation}\label{ASWT27cone}
 \frac{TV^+}{\beta_+}-\frac{TV^-}{\beta_-}
 =-\frac{f^+-f^-}{\delta}\le0 .
\end{equation}
This is precisely the constraint of \eqref{twophasethin}.
Equality holds exactly on the projection of contact.
On a single chart there is no constraint.

Write all derivatives of $u$ from their respective phases,
without negating the derivative on the lower side.

The blow-up identification in the proof of Corollary
\ref{FreeBoundaryRegularity} and the boundary limit above give
\begin{equation}\label{NormalOfTheFB}
 N_\sigma=(-p_\sigma,1)/J_\sigma,\qquad
 \nu_{\rm out}^\sigma=-\sigma N_\sigma,
\end{equation}
\begin{equation}\label{eq:sheet-gradient-trace}
 \nabla u|_{\sigma}=B_\sigma=a_\sigma N_\sigma,\qquad
 a_\sigma=|B_\sigma|,\qquad
 \|a_\sigma-\beta_\sigma\|_{C^\theta(B'_b)}\le C\delta ,
\end{equation}
where $B_\sigma$ is evaluated on the graph. The tangency
of the ordered graphs gives a common normal on contact.
By Lemma \ref{structureofTP} applied to the minimizing
blow-ups, $a_\sigma=\beta_\sigma$ at one-phase points, and
\begin{equation}\label{eq:common-contact-excess}
 S=a_+^2-\beta_+^2=a_-^2-\beta_-^2\ge0
 \qquad\text{at contact}.
\end{equation}
Thus $S$, set to zero elsewhere, equals
$a_\sigma^2-\beta_\sigma^2$ on each chart. When only one graph is present we have $S=0$. Expanding the squared gradients at contact
gives the identity with the \emph{vertical} derivatives
\begin{equation}\label{wBdryCondOnGammabis}
 \beta_+\partial_n v^+-\beta_-\partial_n v^-=
 \tfrac{\delta}{2}(|\nabla v^-|^2-|\nabla v^+|^2).
\end{equation}
\par}
{\textit{The common multiplier.}

The area element of the graph is $J_\sigma\,dy'$, since
the tangential Gram matrix is $I+p_\sigma p_\sigma^t$.
At one-phase points
\begin{equation}\label{eq:one-phase-normal-error}
 \partial_{N_\sigma}(u-\beta_\sigma x_n)
 =\beta_\sigma(1-J_\sigma^{-1})=O(\delta^2).
\end{equation}
On the entire base the upward conormal is
\begin{equation}\label{eq:sheet-conormal}
 q_\sigma=e_n\cdot A_\sigma\nabla V^\sigma
 =J_\sigma\partial_{N_\sigma}v^\sigma
 =\frac{J_\sigma a_\sigma-\beta_\sigma}{\delta}.
\end{equation}
Indeed the last row of $DF_\sigma$ is $J_\sigma N_\sigma^t$.
Set $m\coloneqq S/(2\delta)$. The exact identity
$2\beta_\sigma(a_\sigma-\beta_\sigma)
=S-(a_\sigma-\beta_\sigma)^2$ gives
\begin{equation}\label{ASWT27pressure}
 \begin{split}
 q_\sigma&=m/\beta_\sigma+R_\sigma,\\
 R_\sigma&=\frac1\delta\left(
 a_\sigma\frac{|p_\sigma|^2}{1+J_\sigma}
 -\frac{(a_\sigma-\beta_\sigma)^2}{2\beta_\sigma}\right).
 \end{split}
\end{equation}
The product estimate $[g^2]_\theta\le2\|g\|_\infty[g]_\theta$
gives
\[
 \||p_\sigma|^2\|_{C^\theta}
 +\|(a_\sigma-\beta_\sigma)^2\|_{C^\theta}\le C\delta^2,
 \qquad \|R_\sigma\|_{C^\theta}\le C\delta,
 \qquad 0\le m\le C,
\]
and $m=0$ wherever the order is strict. In particular
\begin{equation}\label{eq:sheet-flux-remainder}
 |q_\sigma|\le C\delta\quad\text{off contact},\qquad
 |\beta_+q_+-\beta_-q_-|\le C\delta
 \quad\text{on paired charts}.
\end{equation}
These estimates alone would miss the sign: on flat
half-balls $V^\sigma(y)=-y_n/\beta_\sigma$ has equal
zero traces and exact flux balance but negative pressure.
Decreasing the upper trace by a nonzero nonnegative smooth
bump supported in the disk, extended with zero spherical
data, gives a negative first variation.
\par}
{\textit{Variational inequality on the actual domains.}\par\nobreak

Write $I\coloneqq B'_b$ and
\[
 a_A(H,h)=\sum_{\sigma=\pm}\int_{Q^\sigma}
 A_\sigma\nabla H^\sigma\cdot\nabla h^\sigma,\qquad
 L(h)=\int_I (R_+Th^+-R_-Th^-) .
\]
Let $K$ consist of pairs $V+h$ with $h^\pm\in H^1(Q^\pm)$
zero on the outer boundary and satisfying
$T(V^++h^+)/\beta_+\le T(V^-+h^-)/\beta_-$
almost everywhere on $I$. For a single
chart keep only that component and omit the order.

Zero outer trace is equivalent to $H^1$ extension by zero within
the corresponding open half-space. Indeed, straighten each outer
Lipschitz boundary chart by a vertical shear. The absolutely
continuous representatives on transverse lines extend by zero at
their zero endpoints; integration by parts extends the weak
derivatives by zero. The shear rule follows almost everywhere,
or by mollifying the graph with bounded slopes. No extension through
$I$ is taken. Norm preservation makes this space closed.
For maximum vertical length $H_0\le2$, integration from the outer
endpoint and Cauchy--Schwarz give
\begin{equation}\label{ASWT27trace}
 \|h^\pm\|_2\le H_0\|\partial_n h^\pm\|_2,\qquad
 \|Th^\pm\|_{L^2(I)}
 \le\sqrt{H_0}\|\partial_n h^\pm\|_2 .
\end{equation}
Test the divergence equation by $h^\pm$ times a
cutoff increasing linearly from zero to one for
$\epsilon<\pm y_n<2\epsilon$, zero below and one
above this range. Away from the base, partition into interior and
outer charts, translate each zero-extended boundary piece inward
and mollify. These operations converge in $H^1$ and give interior
tests. The layer slices approach the trace in $L^2$ with error at
most $\sqrt{2\epsilon}\|\partial_n h^\pm\|_2$, while the bounded
flux converges pointwise at interior base points. The cutoff term
therefore tends to $\pm\int_Iq_\pm Th^\pm$, and for
$V+h\in K$,
\begin{equation}\label{eq:chart-green-identity}
 \begin{split}
 a_A(V,h)&=\int_I(q_-Th^--q_+Th^+),\\
 a_A(V,h)+L(h)
 &=\int_I m\left(\frac{Th^-}{\beta_-}
                 -\frac{Th^+}{\beta_+}\right)\ge0 .
 \end{split}
\end{equation}
The last integral is zero in the scalar case. For a
pair the integrand is nonnegative because \eqref{ASWT27cone}
is an equality wherever $m>0$. This argument requires no differentiability of the boundary of the
contact set.
By expanding the square, $V$ therefore minimizes on $K$
\begin{equation}\label{eq:perturbed-chart-energy}
 a_A(H,H)+2L(H).
\end{equation}
For this energy, written without a factor $1/2$, the coefficients of the surface
terms in flat and physical coordinates respectively are
\begin{equation}\label{eq:chart-surface-coefficients}
 E^\sigma=2\sigma R_\sigma,\qquad
 \widetilde E^\sigma=2\sigma R_\sigma/J_\sigma .
\end{equation}
In physical coordinates the traces are compared at the
same horizontal coordinate, even over the gap.
\par}
{\textit{Comparison.}

The set $K$ is nonempty by \eqref{ASWT27cone}, convex,
and closed by \eqref{ASWT27trace}. Let $a$ be $a_A$
with the identity matrix, and put $I_0\coloneqq \inf_{H\in K}a(H,H)$.
For a minimizing sequence $H_j\in K$, the parallelogram identity
gives
\[
 \begin{split}
 \|\nabla(H_j-H_k)\|_2^2
 &=2a(H_j,H_j)+2a(H_k,H_k)\\
 &\quad-4a\bigl((H_j+H_k)/2,(H_j+H_k)/2\bigr)\\
 &\le2(a(H_j,H_j)-I_0)+2(a(H_k,H_k)-I_0)\longrightarrow0.
 \end{split}
\]
By \eqref{ASWT27trace}, $H_j\to w$ in $H^1$; the same
identity gives uniqueness. This is precisely
the signed problem \eqref{twophasethin} on the round
domains, with the convention of \eqref{EulerLagfor90}.
On cylinders it gives that problem locally on every
contained pair of half-balls centered on the base, by
extending differences by zero past their spherical sides.

Put $d\coloneqq w-V$. The segment from $w$ to $V$ gives
\begin{equation}\label{eq:flat-comparison-inequality}
 0\le a(w,-d).
\end{equation}
Use \eqref{eq:chart-green-identity} in the direction $d$. Adding gives,
with $\|\nabla d\|_2^2=a(d,d)$,
\begin{equation}\label{ASWT27VI}
 \begin{split}
 \|\nabla d\|_2^2
 &\le (a_A-a)(V,d)+L(d)\\
 &\le C\delta\|\nabla V\|_2\|\nabla d\|_2+
       C\delta\sum_{\sigma=\pm}\|Td^\sigma\|_{L^2(I)}
 \le C\delta\|\nabla d\|_2.
 \end{split}
\end{equation}
Here both signs use \eqref{ASWT27trace}; the volume
and base area are bounded and \eqref{eq:sheet-residual-gradient-bound}
bounds the gradient after composition. This proves
the first estimate, including the zero-gradient case,
by the same vertical inequality. When $0\in\Gamma''_u$
one may also run this proof on $B_{1/2}^\pm$ with
its own spherical data for the flat estimate alone.
\par}

{On the smaller domains in the original coordinates the chain rule gives
\begin{equation}\label{ChangeOfVariables}
 \begin{split}
 \int_{G_\sigma(Q^\sigma)}
 |\nabla(v^\sigma-w^\sigma\circ F_\sigma)|^2
 &=\int_{Q^\sigma}\nabla d^\sigma\cdot
                 A_\sigma\nabla d^\sigma,\\
 \int_{G_\sigma(Q^\sigma)}
 |v^\sigma-w^\sigma\circ F_\sigma|^2
 &=\int_{Q^\sigma}|d^\sigma|^2 .
 \end{split}
\end{equation}
Both right sides are $O(\delta^2)$. The inclusions
already proved give \eqref{ASWT27rate}.

If only one chart is used, its scalar minimizer is
bounded by $\|V^\sigma\|_\infty$: truncation to this
interval preserves outer data, cannot increase energy,
and uniqueness forces equality with the truncation.
One can adjoin a constant on the missing half-cylinder,
large enough on the lower side or negative enough on
the upper side to ensure the order, prescribing that
constant on its outer faces. This pair minimizes since
each component already minimizes separately. It supplies
no additional physical phase boundary.
\par}
\end{proof}

%% file: figures/06_vertical_charts.tex
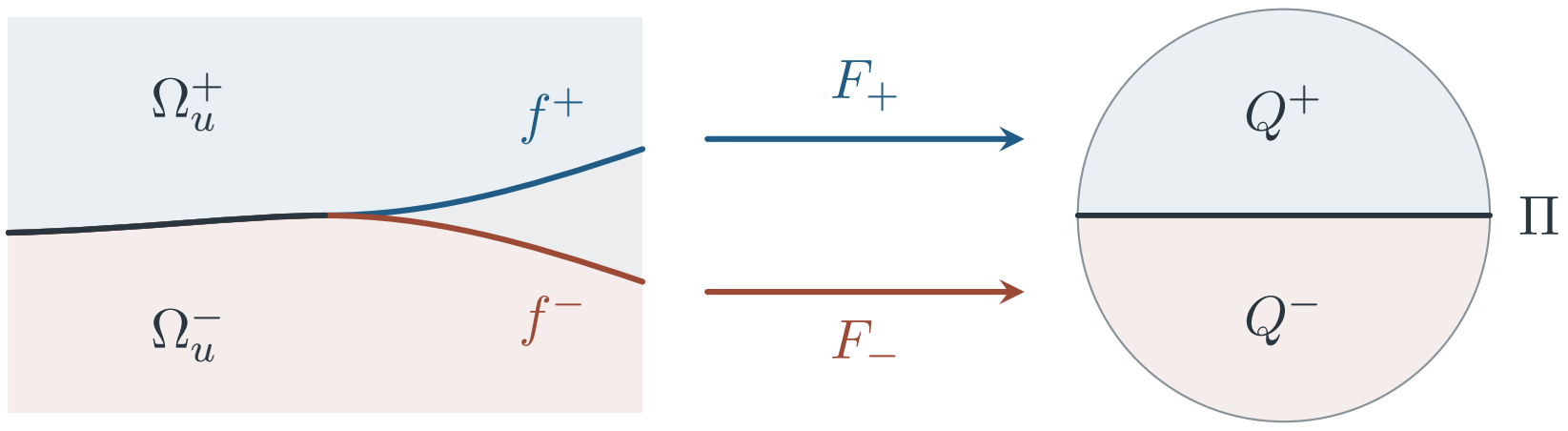
\begin{figure}[htbp]
\centering
\begin{tikzpicture}[asw,x=1cm,y=1cm]
\def\up{(-2.2,-.12).. controls (-1.35,-.1) and (-.55,0) .. (0,0)
 .. controls (.7,0) and (1.35,.17) .. (2.2,.46)}
\def\lo{(-2.2,-.12).. controls (-1.35,-.1) and (-.55,0) .. (0,0)
 .. controls (.7,0) and (1.35,-.17) .. (2.2,-.46)}
\fill[aswGray!16] (-2.2,-1.37) rectangle (2.2,1.37);
\fill[aswBlue!10] \up -- (2.2,1.37)--(-2.2,1.37)--cycle;
\fill[aswRed!10] \lo -- (2.2,-1.37)--(-2.2,-1.37)--cycle;
\draw[plusline] \up; \draw[minusline] \lo;
\draw[joint] (-2.2,-.12).. controls (-1.35,-.1) and (-.55,0) .. (0,0);
\node at (-.95,.79) {$\Omega_u^+$};
\node at (-.95,-.81) {$\Omega_u^-$};
\node[text=aswBlue] at (1.58,.69) {$f^+$};
\node[text=aswRed] at (1.58,-.71) {$f^-$};
\begin{scope}[shift={(6.65,0)}]
\fill[aswBlue!10] (1.43,0) arc(0:180:1.43)--cycle;
\fill[aswRed!10] (-1.43,0) arc(180:360:1.43)--cycle;
\draw[aswGray] (0,0) circle (1.43);
\draw[joint] (-1.43,0)--(1.43,0);
\node at (0,.71) {$Q^+$}; \node at (0,-.71) {$Q^-$};
\node[right] at (1.55,0) {$\Pi$};
\end{scope}
\draw[->,plusline] (2.65,.53)--(4.85,.53);
\draw[->,minusline] (2.65,-.53)--(4.85,-.53);
\node[above,text=aswBlue] at (3.75,.65) {$F_+$};
\node[below,text=aswRed] at (3.75,-.65) {$F_-$};
\end{tikzpicture}
\caption{The vertical charts in Proposition~\ref{ApproxByTwoPhaseThinProp}. Subtracting $f^+(x')$ from the vertical coordinate sends the upper graph to $\Pi$. Subtracting $f^-(x')$ sends the lower graph to the same plane. Where the graphs are separated, the two traces on $\Pi$ come from different physical points.}
\label{fig:vertical-charts}
\end{figure}

%% file: sections/10_critical_moments.tex
\subsection{Critical slopes, the common affine term and the error near the sphere}
{\paragraph{Reduction to critical slopes for bounded ratios of excess to error.}

Suppose $u(0)=0$ and a pair of positive admissible slopes with gradients
$a_\pm e_n$ has error at most $d>0$ with
$0\le a_\pm^2-\beta_\pm^2\le K_0d$, $d\le1$.
For $U_2\coloneqq\|u\|_{L^2(B_1)}$, \eqref{ASWT20amplitudelower} gives
\[
 \begin{cases}
 U_2<(d/\varepsilon_0)^{2/3},&d>\varepsilon_0U_2^{3/2},\\
 U_2\le c^{-1}\max_{\sigma=\pm} a_\sigma\le C_{K_0},
       &d\le\varepsilon_0U_2^{3/2},\ U_2>0.
 \end{cases}
\]
Hence $U_2\le C_{K_0}$, and the triangle inequality gives
\[
 M(u,\beta_\pm e_n,1,0)\le d+
 \max_{\sigma=\pm}|a_\sigma-\beta_\sigma|
 \left(\int_{B_1}|u|\right)^{1/2}\le C_{K_0}d ,
\]
since $|a_\pm-\beta_\pm|\le K_0 d/\beta_\pm$.
Apply the proposition with $\delta=C_{K_0}d\le\delta_0$
and multiply both fields by $\delta/d$. Positive dilation
preserves the cone and scales the outer data; the error
for the \emph{critical} residual divided by $d$ is
$O_{K_0}(d)$. The residual using $a_\pm$ differs by
$-(a_\pm-\beta_\pm)x_n/d$, generally not small.
For a fixed supercritical contacting plane and
$d\searrow0$ the fitted error is zero but the critical
error stays positive. Thus a uniform estimate for the critical residual requires control of
the ratio of the squared-slope excess to the error.
At center $z$ and scale $r$, apply the result to
$u(z+r y)/r$ in rotated coordinates. Thus the physical
field is $(u-\beta_\pm e\cdot(x-z))/(r\delta)$;
the squared value and gradient integrals for its error
are weighted by $r^{-n}$ and $r^{2-n}$, respectively.
The fitting integral carries $r^{-n-1}$.
\par}
{\paragraph{Planar configurations and zero excess.}

For a critical contacting plane with graph $p\cdot x'$,
$J=(1+|p|^2)^{1/2}$ and $|p|=O(\delta)$, one obtains
\[
 V^\pm(y)=\frac{\beta_\pm}{\delta}
 [-p\cdot y'+(J^{-1}-1)y_n],\qquad
 q_\pm=\frac{\beta_\pm}{\delta}(J-1).
\]
In fact, for the upward normal $N=(-p,1)/J$,
\[
 \partial_n v^\pm=\frac{\beta_\pm}{\delta}(J^{-1}-1),
 \qquad
 \partial_N v^\pm=\frac{\beta_\pm}{\delta}(1-J^{-1}).
\]
The chart conormal in \eqref{eq:sheet-conormal} is
$J\partial_N v^\pm$. It vanishes for this plane
precisely when $p=0$, in which case the chart is the identity.
Replacing the slopes by $\sqrt{\beta_\pm^2+S}$
at a flat common interface gives
$q_\pm=S/(\delta(a_\pm+\beta_\pm))$, with the
positive sign in \eqref{ASWT27pressure}. For horizontal
critical phase boundaries at $k_-\le k_+$ the fields are constants
$-\beta_\pm k_\pm/\delta$, the comparison is exact
and the constraint becomes active when the gap closes.
These formulas also hold at equal weights. No constant
requires division by the weight difference or the gap.

Even a best critical fit of zero error does not guarantee
an absolute bound in \eqref{VinLInfty} or two graphs:
take $u=\beta_+(x_n+2)^+$, or an isolated critical
half-plane through zero. Both are minimizing by Lemma
\ref{structureofTP} and the absent phase contributes
nothing. Even through a common origin, a nonzero tilt
can move the graph above the rim of $B_1$ near
$|x'|=1$. If the error vanishes, we may apply the estimates with any sufficiently
small positive tolerance, without dividing by the error. In fact then $\nabla u=\beta_\pm e_n$
throughout each phase by continuity of the interior
gradients. Each component is affine and fills its signed
half-ball cut by the corresponding zero plane, by relative
closedness there. A present phase boundary is horizontal and the
constant comparison above applies directly.
\par}

{The profile to be compared with the limiting pair near a
regular thin point $z$ is, in reflected coordinates,
$\mathbf w(z+x)\approx M(L,\xi)(x)$ as in
\eqref{ASWT23model}. A comparison of a critical residual $v$ with the pure profile requires $L=0$. With $c_\pm=\lambda_\mp/(\lambda_+^2+\lambda_-^2)$
and $p=p_{3/2}$ from Definition \ref{2dsolutiondef}, put
$v\coloneqq \sum_{\sigma=\pm}\chi_{\Omega_u^\sigma}v^\sigma$, extending each
field in \eqref{DefOfWF} by zero off its own phase.
A model condition in the unit frame and direction $e_1$ is
\begin{equation}\label{vApproxp}
 \|v-(c_+p(x_1,x_n)\chi_{\{x_n>0\}}
       -c_-p(x_1,-x_n)\chi_{\{x_n<0\}})\|_{L^2(B_1)}
 \le\gamma .
\end{equation}
The even extension $p(x_1,|x_n|)$ of the scalar profile is
continuous. The two coefficients in the signed model, however,
are different on opposite sides of $\Pi$. Thus the error
\begin{equation}\label{eq:unsheared-residual}
 v-(c_+\chi_{\{x_n>0\}}-c_-\chi_{\{x_n<0\}})p(x_1,|x_n|)
\end{equation}
can jump across a part of $\Pi$ lying inside a physical
phase. In graph coordinates, when the positive phase lies
above $f^+$ and the negative below $f^-$, the corresponding
phasewise expression is
\begin{equation}\label{eq:sheared-residual}
 v-\left(c_+p(x_1,x_n-f^+(x'))\chi_{\Omega_u^+}
        -c_-p(x_1,f^-(x')-x_n)\chi_{\Omega_u^-}\right).
\end{equation}
The model terms are locally Lipschitz on their own closures
for Lipschitz graphs by boundedness of the profile derivatives
on bounded half-disks. A jump may prevent the combined error from belonging to $H^1$ on the
whole ball. The graph representation must also be justified on the
domain of comparison. Proposition
\ref{ApproxByTwoPhaseThinProp} supplies a comparison
on the domains specified there.
The next calculation retains the common affine term
and tests the amplitude against the physical minimum.
\par}

{
We distinguish two choices of error. The class $N$ below uses
the best value error and the least projected gradient error,
minimized separately. For the iteration we use $\mathcal N_*$
defined after it. In this second class we specify one profile
and a common linear term, and estimate their combined error
on a smaller ball. In both cases $\delta$ is the minimum over
directions with the slopes fixed at $\beta_\pm$.
\begin{definition}\label{DefClassN}

Let $u$ minimize \eqref{eq:energy} on $B_r(z)$.
Put $D_\pm\coloneqq \Omega_u^\pm\cap B_r(z)$ and
\begin{equation}\label{DefOfNUrz}
 \delta^2=\min_{|\nu|=1} r^{-n-1}
 \sum_{\sigma=\pm}\int_{D_\sigma}|u|
                      |\nabla u-\beta_\sigma\nu|^2 .
\end{equation}
Choose a minimizing $\nu=\nu_{r,z}$, and an orthogonal
frame $O$ with $Oe_n=\nu$. For
$X=z+rOx$, $U(x)=u(X)/r$, set
\[
 \begin{aligned}
 V_{\rm ph}(X)&\coloneqq \sum_{\sigma=\pm}
 \frac{u(X)-\beta_\sigma\nu\cdot(X-z)}{r\delta}
                  \chi_{D_\sigma}(X),\\
 v(x)&\coloneqq \sum_{\sigma=\pm}\frac{U(x)-\beta_\sigma x_n}{\delta}
                  \chi_{\Omega_U^\sigma}(x).
 \end{aligned}
\]

Both expressions require $\delta>0$. When the minimum vanishes, the solution is affine on each phase
component as explained after Proposition~\ref{ApproxByTwoPhaseThinProp}. We differentiate the residuals
inside each phase before extending their gradients by zero.

For oriented phase boundaries $f^\pm$ in the unit frame, put
$F_\pm(x)\coloneqq (x',x_n-f^\pm(x'))$ and $G_\pm=F_\pm^{-1}$.
With $\xi=A\eta$ tangential, $A>0$, $|\eta|=1$, use
\begin{equation}\label{hatPDef}
 \begin{split}
 \hat p^\xi_{3/2}(x)&=A P(\eta\cdot x',\pm(F_\pm x)_n)
                  \quad (x\in\Omega_U^\pm),\\
 m^\pm_\xi(y)&=\pm c_\pm A P(\eta\cdot y',\pm y_n),
 \qquad B_\eta=I-e_n\otimes e_n-\eta\otimes\eta .
 \end{split}
\end{equation}
When $\xi=A\eta\ne0$, we also write $m^\pm_{A,\eta}=m^\pm_\xi$ to display the amplitude and direction separately. For $A=0$ set the profile to zero with no direction.
The value model at $X$ is $m_\xi^\pm(F_\pm x)$.
Equivalently its amplitude on physical lengths is
$A/r^{3/2}$ using the physical graph $r f^\pm(\cdot/r)$
in axes $O$ about $z$.

For the class $N$ we also require
$u\in F(\delta_F,\nu_\pm,2r,z)$ for some admissible gradients
$\nu_\pm$ and small $\delta_F$. Equivalently,
$U\in F(\delta_F,O^t\nu_\pm,2,0)$. We require the graph
description with the indicated orientations on the portions of
the phases used in $B_r(z)$. We write $u\in N(\delta,\gamma,r,z)$
if both inequalities below hold. The infima are taken over
$\xi\in e_n^\perp$ and $\eta\in\partial B'_1$, respectively.
\begin{equation}\label{DefOfXIrz}
 \inf_{\xi} r^{-n}\sum_{\sigma=\pm}\int_{D_\sigma}
 |V_{\rm ph}(X)-m^\sigma_\xi(F_\sigma x)|^2\,dX\le\gamma^2 ,
\end{equation}
\begin{equation}\label{ControllinNablaBis}
 \inf_{\eta}r^{2-n}\sum_{\sigma=\pm}\int_{D_\sigma}
 |OB_\eta O^t\nabla_X V_{\rm ph}|^2\,dX\le\gamma^2 .
\end{equation}

To check the scaling, observe that $V_{\rm ph}(z+rOx)=v(x)$,
$r O^t\nabla_XV_{\rm ph}=\nabla_x v$ and $\nabla U=O^t\nabla u$.
Under this change of variables, \eqref{DefOfNUrz},
\eqref{DefOfXIrz} and \eqref{ControllinNablaBis} become the
corresponding estimates on $B_1$ with $D_\pm$ replaced by
$B_1\cap\Omega_U^\pm$, $v$ in place of $V_{\rm ph}$ and
$B_\eta$ in place of $OB_\eta O^t$. In dimension two
$B_\eta=0$, so \eqref{ControllinNablaBis} is automatic.
\end{definition}

Expanding the square in \eqref{DefOfNUrz} shows that the
minimizing direction in unit coordinates is the direction of
$\sum_{\sigma=\pm}\beta_\sigma\int_{B_1\cap\Omega_U^\sigma}|U|\nabla U$
when this vector is nonzero. If it vanishes, every direction
minimizes the error. Suppose $F_\sigma(B_1\cap\Omega_U^\sigma)$ contains
$B_a^\sigma$ for some $a>0$. By the unit Jacobian and rotation,
the value model on that part has norm
$c_\sigma A\|P(y_1,y_n)\|_{L^2(B_a^+)}$. Thus a minimizing
sequence in \eqref{DefOfXIrz} has bounded amplitudes by the
triangle inequality there, using the zero model as competitor.
Pass to a convergent subsequence of amplitudes and directions.
The integrands converge pointwise on each phase, so
Fatou's lemma gives attainment even without a bound on the
outer chart heights. The amplitude may vanish.
The infimum in \eqref{ControllinNablaBis} is also attained,
by lower semicontinuity on the unit sphere in $e_n^\perp$.
In a fixed frame the least $\gamma$ is the larger of the two
square roots of the infima. No common optimizer is required.
We will estimate the projected gradient for the particular direction of
the chosen profile.
\par}

{\noindent\textbf{Admissible data for one step.}
Write $u\in\mathcal N_*(\delta,\gamma,r,z)$ with
parameters $(O,A\eta,q)$, where $A>0$, $\eta\in\partial B'_1$ and $q\in\mathbb R^{n-1}$, if \eqref{DefOfNUrz} holds at
$Oe_n$, $\delta>0$ is small, both phase boundaries meet $B_{1/2}$
in the unit frame, $|f^\pm(0)|\le 1/32$, and
\begin{equation}\label{ASWT28input}
 \left[\big(v^\sigma\circ G_\sigma-m^\sigma_{A,\eta}
                   -\beta_\sigma q\cdot y'\big)_\sigma
                         \right]_{1/2}\le\gamma .
\end{equation}
This is the pair error in \eqref{eq:relative-opening}. We reflect the lower component for the
averaged pair norm of Definition \ref{Ltildespace}.
This test in physical space is the sum of the two squared
errors on $z+rO G_\sigma(B_{1/2}^\sigma)$ divided by
$r^n|B_{1/2}^+|$, followed by a square root.
The phase boundaries exist on the needed disk by the crossing
argument of Proposition \ref{ApproxByTwoPhaseThinProp}.
The smallness of $(\delta+\gamma)/A$ is imposed in
the proposition below. We require neither a common
point at zero nor optimality of the profile parameter.

The minimum supplies \eqref{AssUInFDelta} in this frame.
Since $1/32+1/128<9/16-1/2$, we may take
$Q^\sigma=B_{9/16}^\sigma$ in the proof of
Proposition~\ref{ApproxByTwoPhaseThinProp}. Hence there is a
solution $w$ of \eqref{twophasethin} on these half-balls such that
\begin{equation}\label{vAnDwHAtClose}
 \sum_{\sigma=\pm}\|v^\sigma\circ G_\sigma-w^\sigma\|
                     _{H^1(B_{9/16}^\sigma)}\le C\delta .
\end{equation}
Writing $L_0(y')=\sqrt2 Dq\cdot y'$, $D=\lambda_+^2+\lambda_-^2$,
we obtain
\begin{equation}\label{ChangOfToEstw}
 [\mathbf w-M(L_0,A\eta)]_{1/2}\le C(\gamma+\delta).
\end{equation}
Here $M$ is \eqref{ASWT23model}, so its common part
is exactly $(\beta_\sigma q\cdot y')_\sigma$.
If a physical projected bound as in
\eqref{ControllinNablaBis} holds for this $\eta$,
then also
\begin{equation}\label{ChangOfToEstwNablaPrime}
 [B_\eta\nabla\mathbf w]_{1/2}\le C(\gamma+\delta).
\end{equation}
Indeed $DG_\sigma-I=O(\delta)$, the determinants are
one and \eqref{eq:sheet-residual-gradient-bound} bounds the gradients.
Only \eqref{ChangOfToEstw} is needed.

For $\gamma\le1$ or for $A>0$ with $\gamma/A$ sufficiently small one has
\begin{equation}\label{ASWT28bound}
 A+|q|+\delta^{-1}\max_{\sigma=\pm}|f^\sigma(0)|\le C .
\end{equation}
The same bound holds if the $L^2$ error in approximating
$v^\sigma$ by $m^\sigma_{A,\eta}\circ F_\sigma+\beta_\sigma q\cdot x'$,
summed in quadrature over $B_1\cap\Omega_U^\sigma$, is at most $\gamma$,
provided the critical minimum $\delta>0$ is small and both
phase boundaries meet $B_{1/2}$. Here one uses the oriented graphs,
without an initial bound on the intercepts. In particular
take $q=0$ for the absolute class \eqref{DefOfXIrz}.

Indeed in both cases use $B_{1/64}^\sigma$ first.
These half-balls lie in the flat cylinders of Proposition
\ref{ApproxByTwoPhaseThinProp}, whose heights are at least
$1/32$, and $G_\sigma(B_{1/64}^\sigma)\subset B_1\cap\Omega_U^\sigma$. The shear preserves volume. Vertical integration
from \eqref{eq:residual-equation-and-trace} bounds
$v^\sigma\circ G_\sigma+\beta_\sigma f^\sigma(0)/\delta$
there. Consequently
\[
 \|m^\sigma_{A,\eta}+\beta_\sigma q\cdot y'
          +\beta_\sigma f^\sigma(0)/\delta\|_{L^2(B_{1/64}^\sigma)}
 \le C(1+\gamma).
\]
The functions $1$, the tangential coordinates and
$P(\eta\cdot y',\sigma y_n)$ are independent by their degrees,
with a uniform Gram bound by rotation. Applying this on both sides gives
\[
 A+|q|+\delta^{-1}\max_{\sigma=\pm}|f^\sigma(0)|\le C_0(1+\gamma).
\]
For $A>0$ and $\gamma/A\le(2C_0)^{-1}$ absorb
$C_0\gamma\le A/2$. This proves \eqref{ASWT28bound}
in either regime. In particular
$\|f^\sigma\|_{C^1(B'_{9/16})}\le C\delta$.

Thus, under the same alternatives on $\gamma$, for sufficiently
small $\delta$ the full comparison gives $|f^\sigma(0)|\le1/32$,
hence the round charts of radius $9/16$. For $A>0$,
restriction gives \eqref{ASWT28input} with $C\gamma$,
including for a nonzero attaining fit of the absolute class.
At a two-phase origin the intercepts vanish directly.
The fitting identity alone cannot put a phase boundary through
the origin, as translated critical planes show. The value test alone gives no positive lower bound for the amplitude.

\par}

{\noindent\textbf{The normalization constant from minimization over the normal.}\par\nobreak

Let $\Pi$ denote the horizontal space and $\pi$ its projection.
On the two flat half-balls, using signed $y_n$,
set $m=m_\eta$ (unit amplitude) and write
\begin{equation}\label{ASWT28constants}
\begin{split}
 W_0&\coloneqq \sum_{\sigma=\pm}\beta_\sigma^3\int_{B_1^\sigma}|y_n|,\\
 W_0\mu\eta&=\sum_{\sigma=\pm}\beta_\sigma^2
       \int_{B_1^\sigma}|y_n|\pi\nabla m^\sigma,\\
 K^2&\coloneqq \sum_{\sigma=\pm}\beta_\sigma
       \int_{B_1^\sigma}|y_n|
              |\nabla m^\sigma-\beta_\sigma\mu\eta|^2 .
\end{split}
\end{equation}
We identify tangential vectors with their horizontal lifts.
In these axes the exact optimality equation is
$\sum_{\sigma=\pm}\beta_\sigma\int_{B_1\cap\Omega_U^\sigma}
 |U|\pi\nabla v^\sigma=0$.
The middle line follows by symmetry, with coefficient
$(\beta_+^2 c_+-\beta_-^2 c_-)\int_{B_1^+} y_n\partial_1P$
in axes $\eta=e_1$. Since $\partial_1P=-3Q/2$,
$\mu=0$ precisely for equal weights. The last line is
the minimum over tangential tilts, and $K>0$ since
the profile has a nonzero vertical derivative in the
interior. Both constants are independent of $\eta$.

\noindent\textit{A criterion in the original fitting norm.}

Suppose $\delta_j>0$ tends to zero and, on each phase of $U_j$
in $B_1$, the $L^2$ error in approximating $v_j^\sigma$ by
$m^\sigma_{A_j,\eta_j}\circ F_{j,\sigma}+
\beta_\sigma q_j\cdot x'$ tends to zero.
Assume both phase boundaries meet $B_{1/2}$ and the charts agree
with the oriented physical graphs where present.
Take uniformly bounded chart heights, or instead
assume $U_j(0)=0$. This last alternative needs no
global height bound. By the small-cylinder argument
of \eqref{ASWT28bound}, also valid with $q_j$, pass
to limits $A_j\to A_0\ge0$, $\eta_j\to\eta_0$,
$q_j\to q_0$ (choose any direction at zero).
Then
\begin{equation}\label{ASWT28defect}
 \begin{split}
 q_0&=-\mu A_0\eta_0,\qquad K A_0\le1,\\
 \lim_{R\uparrow1}\lim_{j\to\infty}
 \sum_{\sigma=\pm}\int_{(B_1\setminus B_R)\cap\Omega_{U_j}^\sigma}
 |U_j||\nabla v_j^\sigma|^2&=1-K^2 A_0^2 .
 \end{split}
\end{equation}

To prove this, first note that the $L^2$ norms of
$U_j$ are bounded by the value test with bounded charts.
At a zero use \eqref{ASWT20amplitudelower} exactly as
in the calculation for bounded ratios following
\eqref{ChangeOfVariables}, with critical slopes.
On each $B_R$, $R<1$, the gradients of $v_j$ in
the two signs are bounded by $C_R$: apply the proof
of \eqref{eq:sheet-residual-gradient-bound} on balls of fixed radius
$h=(1-R)/4$ centered there, with critical tolerance
$h^{-(n+1)/2}\delta_j$. Likewise the graph slopes
there are at most $C_R\delta_j$. Both phase boundaries have
height $O_R(\delta_j)$ on $B'_R$. Indeed start at
their central intercepts and continue along radial
segments in $B_{(1+R)/2}$, using the corresponding
interior slope bound. A first exit is impossible by
the integrated height bound, and a first interior
stop is impossible by closedness and the local crossing
property. Along a vertical chord a second crossing for
the same sign would violate the orientation at some
crossing. Vertical integration now bounds $v_j^\sigma$
on $B_R$ by $C_R$ (use a slightly larger ball).
Thus each open half-ball has the correct phase
eventually on compact subsets.

There the value test gives local $L^2$ convergence
to $m^\sigma_{A_0,\eta_0}+\beta_\sigma q_0\cdot x'$.
Harmonic interior estimates give local uniform convergence
of the gradients there. On each $B_R$ the weighted integrands,
extended by zero off their respective phases, are bounded by
$C_R$ and converge pointwise away from the equator. Thus their
integrals converge by dominated convergence.
On $E_R=B_1\setminus B_R$,
Cauchy--Schwarz gives
\[
 \begin{gathered}
 \sum_{\sigma=\pm}\left|\int_{E_R\cap\Omega_{U_j}^\sigma}
       \beta_\sigma|U_j|\pi\nabla v_j^\sigma\right|\\
 \le C\left(\sum_{\sigma=\pm}\int_{E_R\cap\Omega_{U_j}^\sigma}
       |U_j||\nabla v_j^\sigma|^2\right)^{1/2}
       \left(\int_{E_R}|U_j|\right)^{1/2}
 \le C|E_R|^{1/4}.
 \end{gathered}
\]
The exact moment equation at the minimum therefore yields
\[
 W_0(\mu A_0\eta_0+q_0)=0.
\]
The interior energy therefore tends, as $R\uparrow1$,
to $K^2 A_0^2$ by \eqref{ASWT28constants}.
Subtract from one to obtain \eqref{ASWT28defect}.
In particular the test without an affine term, $q_j=0$, excludes a nonzero
limit at unequal weights in this setting. For the fitted
minimum, \eqref{ASWT28fixed} below shows that the
leading coefficient one at fixed $s$ is recovered
precisely when no weighted energy is lost near the outer sphere. This criterion
by itself gives no rate.

}

%% file: sections/10_selected_step.tex
\subsection{Improvement after a change of center and normal}
{
\begin{proposition}\label{FlatnessImprovmentBranch}
Fix a sufficiently small $s>0$. There is $\epsilon_s>0$ with the
following property. If, in the unit frame,
\begin{equation}\label{AssumptionInPropo3}
 u\in\mathcal N_*(\delta,\gamma,1,0),\qquad
 \mathscr E\coloneqq \gamma+\delta\le\epsilon_s A ,
\end{equation}
then for each prescribed tangential unit vector $\omega$ with
$\omega\cdot\eta\ge1/2$ there are a center $a$ and a frame $O_1$
satisfying
\begin{equation}\label{ASWT28center}
 \begin{split}
 a&=\tau-\delta b e_n,\qquad \tau\in\mathbb R\omega,
 \qquad |\tau|\le C\mathscr E/A,\qquad |b|\le C\mathscr E/A,\\
 \|O_1-I\|&\le C\delta(|q|+\mathscr E+\sqrt{s}A).
 \end{split}
\end{equation}
The new minimum $\delta_1$ at $(s,a)$ is attained at
$O_1 e_n$. For a parameter $A_*\eta_*$ in the coordinate
axes, with $A_*>0$ and $|\eta_*|=1$, and $d=\sqrt{s}\delta$, one has
\begin{equation}\label{XiRotInPropo3}
 |A_*-A|+A|\eta_*-\eta|\le C\mathscr E ,
\end{equation}
\begin{equation}\label{EstimateofDelta1}
 \left|\frac{\delta_1}{d}-K A_*\right|
       \le \rho,\qquad
 \rho=C\sqrt{s}\,\gamma+C_s\delta,\qquad
 \frac12 K A\le\frac{\delta_1}{d}\le 2 K A .
\end{equation}
In the notation of \eqref{hatPDef} let $F_{1,\pm}$
denote the new maps that straighten the phase boundaries of $U_1(x)=u(a+sO_1 x)/s$.
For a pair of functions on the phases we write $\|\cdot\|_{\rm br}$
for the square root of the sum of their squared $H^1$ norms,
each taken over its own phase in $B_1$. With this convention we have
\begin{equation}\label{EstOfE}
 \left\|\left(
 \frac{U_1-\beta_\sigma x_n}{d}
 -m^\sigma_{A_*,\eta_*}\circ F_{1,\sigma}
 +\beta_\sigma\mu A_*\,\eta_*\cdot x'
                    \right)_\sigma\right\|_{\rm br}\le\rho .
\end{equation}
The constant $C$ is independent of $s$. Constants $C_s$
may also depend on $s$. On returning to the original ball $B_r(z)$ with frame $O$, the new
ball is $B_{rs}(z+rOa)$ and its frame is $OO_1$.
Figure~\ref{fig:selected-balls} illustrates two successive choices.
\end{proposition}

\input{figures/07_selected_balls}

\begin{proof}

Use \eqref{ChangOfToEstw} at radius $1/2$.
The scalar relative error of $H$ there is at most
$C\sqrt D \mathscr E/A$ after conversion to unit scale. Apply
Proposition \ref{ChoosingTheRightCoordinatesForw}
and \eqref{TauEst123} with the prescribed $\omega$.
They give $\tau$ and \eqref{XiRotInPropo3}. The shifted
scalar has a best centered fit on radius $1/4$ for which the derivative of the squared fitting error with respect to translation vanishes on that ball. In physical
coordinates of the present unit frame let
\[
 \sqrt2 D(b+p\cdot y')=
 N(\tau)+\nabla_{y'}N(\tau)\cdot y'
\]
be the common affine projection there, where $N$ here
denotes the even harmonic field of \eqref{Thinagain}.
The interior mean estimates on $N-L_0$ give
\begin{equation}\label{ASWT28affine}
 |b-q\cdot\tau|+|p-q|\le C\mathscr E .
\end{equation}
This proves the bound for $b$ using \eqref{ASWT28bound}.

In signed half-balls put
\[
 E^\pm(y)\coloneqq w^\pm(\tau+y)
        -m^\pm_{A_*,\eta_*}(y)-\beta_\pm(b+p\cdot y').
\]
By \eqref{Sumpmark2PropWithXI},
\begin{equation}\label{ChangOfToEstw5}
 [E]_{1/4}+[\nabla E]_{1/4}\le C\mathscr E .
\end{equation}

Rescale the recentered ball by $R=1/4$ and divide
values by $R^{3/2}$. The scalar error relative to
$A_*$ is at most $C \mathscr E/A$ by the splitting and
$A_*\ge A/2$. Apply the full gradient conclusion of
Corollary \ref{TwoPhaseThinReg} at the fixed ratio
$3s/R=12s$ after imposing its threshold. Thus
\begin{equation}\label{ChangOfToEstw57}
 [E]_{3s}+s[\nabla E]_{3s}\le C s^2 \mathscr E .
\end{equation}
The factor $C$ includes only fixed-radius losses. In
particular the estimate holds on a larger ball than
the one to be pulled back. Subtracting $b$ alone would
leave the constant common gradient.
\par

{Set $\ell\coloneqq |e_n+\delta p|$ and let $Q_0$ be the rotation specified at the beginning of this section
with $Q_0e_n=(e_n+\delta p)/\ell$. For
\begin{equation}\label{DefOfW2}
 X=a+sQ_0x,\qquad \widetilde U(x)=u(X)/s,\qquad
 Y_\sigma(x)=(F_\sigma X-\tau)/s ,
\end{equation}
one has exactly
\[
 X_n+\delta\{b+p\cdot(X'-\tau)\}=s\ell x_n .
\]
Thus the argument of the profile in the original coordinates contains
the shift with a plus sign.
The horizontal displacement is signed. For instance
$P(x_1+h,t)$ requires $-h e_1$ on that line.
The first variations of $A P(\eta\cdot x',t)$ for an
argument increment $h$ and a tangent rotation velocity
$v_0\perp\eta$ are $-3A Q h/2$ and
$-3A Q(v_0\cdot x')/2$. A displacement perpendicular
to $\eta$ leaves the model unchanged. These identities
follow by differentiation, with the same $L^2$ formulas
by boundedness of the first derivatives.

Here and in the second rotation below, if $\|Q-I\|\le C\delta$
and $X=a+sQx$, then
\[
 Y^Q_\sigma(x)=(F_\sigma X-\tau)/s,\qquad
 \|Y^Q_\sigma-I\|_{C^1}\le C_s\delta
\]
on $|x'|<2$, $|x_n|<2$, where $I$ is the identity map.
Indeed use \eqref{ASWT28bound}, $|b|\le C$, and first
take $s$ small, then $|\tau|<1/16$, $C_s\delta$ small.
The whole box maps under $X$ into $D_{9/16}$ of the chart
proof. The last coordinate of $Y^Q_\sigma$ has vertical
derivative at least $1/2$, and opposite signs at heights
$\pm 1$. Its unique zero $g_\sigma^Q$ satisfies
$\|g_\sigma^Q\|_{C^1}\le C_s\delta$ by differentiation.
It describes precisely the boundary of the corresponding
phase. The order follows from that of the old graphs.
Both phase boundaries therefore meet $B_{1/2}$ with intercepts
smaller than $1/32$. For $x\in B_2$ in that phase,
$Y^Q_\sigma(x)\in B_3^\sigma$ and
$F_\sigma X=\tau+sY^Q_\sigma(x)\in B_{9/16}^\sigma$.
All these bounds use only the estimates already available
before the step.

Put $D^\pm\coloneqq v^\pm\circ G_\pm-w^\pm$ on the
old charts. In each phase of $\widetilde U$,
\begin{equation}\label{UExact}
 \begin{split}
 \frac{\widetilde U-\beta_\sigma x_n}{d}
 &=m^\sigma_{A_*,\eta_*}(Y_\sigma)
             +\frac{\beta_\sigma(\ell-1)x_n}{d}\\
 &\quad+\frac{E^\sigma(sY_\sigma)
                +D^\sigma(\tau+sY_\sigma)}{s^{3/2}} .
 \end{split}
\end{equation}

Since $|\det DY_\sigma|=1$ and $DY_\sigma$ is bounded,
the $H^1$ norm of the last line of \eqref{UExact}, computed separately
on the two phases in $B_2$ and combined in quadrature, is at most
\[
 C s^{-3/2}[E]_{3s}+Cs^{-1/2}[\nabla E]_{3s}
 +Cs^{-(n+3)/2}\sum_{\sigma=\pm}\|D^\sigma\|_{H^1}
 \le C\sqrt s\,\mathscr E+C_s\delta.
\]
Since $(\ell-1)/d=O_s(\delta|p|^2)$, the corresponding $H^1$ norm
of the second term in the first line is at most $C_s\delta$.
\par}

{We next estimate how much the value and gradient of a profile change
under these maps.
Write $F^Q_\sigma x\coloneqq (x',x_n-g_\sigma^Q(x'))$.
On the phases in $B_1$ for $X=a+sQx$,
\begin{equation}\label{ASWT28transport}
 \|m^\sigma_{A_*,\eta_*}\circ Y^Q_\sigma-
         m^\sigma_{A_*,\eta_*}\circ F^Q_\sigma\|_{H^1}
 \le C_s A_*\delta .
\end{equation}
Both maps are within $C_s\delta$ of identity in $C^1$,
and so are all their convex interpolants. The derivative
bound on the convex box gives injectivity and uniformly
bounded inverse Jacobians. For each $x$ in the phase of sign $\sigma$,
the segment joining the two images lies in $\{\sigma y_n>0\}$.
There $|\nabla P|\le C$ on bounded sets, and
$|D^2P|\le C((\eta_*\cdot y')^2+y_n^2)^{-1/4}$.
The square of this bound is locally integrable in
the two variables $(\eta_*\cdot y',y_n)$.
For $Y_t=(1-t)F^Q_\sigma+tY^Q_\sigma$, integration along
these segments and Cauchy--Schwarz give
\[
 \begin{split}
 \|\nabla m(Y^Q_\sigma)-\nabla m(F^Q_\sigma)\|_2^2
 &\le\|Y^Q_\sigma-F^Q_\sigma\|_\infty^2
     \int_0^1\int|D^2m(Y_t(x))|^2\,dx\,dt\\
 &\le C_sA_*^2\delta^2,
 \qquad m=m^\sigma_{A_*,\eta_*}.
 \end{split}
\]
The derivative matrices in the chain rule contribute at most
$C_sA_*\delta$ to the gradient error. The value estimate follows
from the bound for $|\nabla P|$.

In the preliminary frame put
$Z^\sigma\coloneqq (\widetilde U-\beta_\sigma x_n)/d$,
$g^\sigma=g_\sigma^{Q_0}$, $M^\sigma=m^\sigma_{A_*,\eta_*}$.
By \eqref{UExact} and \eqref{ASWT28transport},
\begin{equation}\label{ASWT28pre}
 \|(Z^\sigma-M^\sigma\circ F^{Q_0}_\sigma)_\sigma
             \|_{\rm br}\le C\sqrt{s}\gamma+C_s\delta\eqqcolon \rho_0 .
\end{equation}
Here the norm uses $\widetilde U$. Also
$|\widetilde U-\beta_\sigma x_n|\le C_s\delta$
on $B_2\cap\Omega_{\widetilde U}^\sigma$ by \eqref{ASWT28bound}
and vertical integration. With each integral taken over
$B_1\cap\Omega_{\widetilde U}^\sigma$, put
\[
 W\coloneqq \sum_{\sigma=\pm}\beta_\sigma^2\int|\widetilde U|,\quad
 J\coloneqq \sum_{\sigma=\pm}\beta_\sigma\int|\widetilde U|\nabla Z^\sigma,
 \qquad T\coloneqq W e_n+dJ .
\]
Then
\begin{equation}\label{ASWT28moment}
 W=W_0+O_s(\delta),\quad |J|\le C,\quad
 \pi J=W_0\mu A_*\eta_*+O(C\rho_0+C_s\delta).
\end{equation}
To see this, first use Cauchy--Schwarz and the bounded
weight to replace $\nabla Z^\sigma$ by the model gradient
in \eqref{ASWT28pre}. Remove the shear derivative at cost
$C_s\delta$. Under $y=F_\sigma^{Q_0}x$ the domains
differ from $B_1^\sigma$ only in a spherical collar of
thickness $C_s\delta$, by the explicit inverse vertical
shift. The weight differs from $\beta_\sigma|y_n|$
by at most $C_s\delta$. The flat model derivatives are
bounded by $C A_*$. These observations prove all three
claims. They also show that for $h=\mu A_*\eta_*$,
\[
 \left|\sum_{\sigma=\pm}\int|\widetilde U|
 \left|\nabla(M^\sigma\circ F^{Q_0}_\sigma)-\beta_\sigma h
             \right|^2 -K^2 A_*^2\right|
 \le C_s\delta A_*^2 .
\]
If $I$ denotes the preceding integral, then
\[
 |\sqrt I-KA_*|
 =\frac{|I-K^2A_*^2|}{\sqrt I+KA_*}
 \le C_s\delta A_*.
\]
Add the model error in \eqref{ASWT28pre} after this estimate.

Since $W_0>0$, $T\ne0$ and the new normal in these
coordinates is uniquely $n_1=T/|T|$. Expansion of the
normalization map at $W e_n$ gives
\begin{equation}\label{ASWT28refit}
 \left|\frac{n_1-e_n}{d}-h\right|
 \le C\rho_0+C_s\delta .
\end{equation}
Indeed its differential is $\pi/W$ and the quadratic
remainder divided by $d$ is $O(d|J|^2)$.
The minimum divided by $d$ is the weighted norm of
$\nabla Z^\sigma-\beta_\sigma(n_1-e_n)/d$ with
weight $|\widetilde U|$. The triangle inequality and
the last square-root estimate give
\eqref{EstimateofDelta1}, enlarging constants and then
decreasing $\epsilon_s$ so that
$\rho\le KA/4$ and $|A_*-A|\le A/4$.

Choose $S$ by the same rotation convention with $S e_n=n_1$ and put
$O_1=Q_0 S$.
Since $\|S-I\|\le Cd A$, \eqref{ASWT28affine} proves
the frame estimate in \eqref{ASWT28center}.
Now $U_1=\widetilde U\circ S$, and its residual divided
by $d$ is
\[
 Z^\sigma(Sx)-\beta_\sigma
            ((n_1-e_n)/d)\cdot Sx .
\]
Apply \eqref{UExact} at $Sx$ in the phase containing that point.
The profile argument is $Y^{O_1}_\sigma(x)$.
Use \eqref{ASWT28transport} for $Q=O_1$ and
\eqref{ASWT28refit} for the linear part, observing
that $|S^t h-h|\le Cd A|h|$. This proves \eqref{EstOfE}
with $F_{1,\sigma}=F_\sigma^{O_1}$, and completes the
proof.
\par}
\end{proof}
}

%% file: figures/07_selected_balls.tex
\begin{figure}[htbp]
\centering
\begin{tikzpicture}[asw,x=1.06cm,y=1.06cm]
\fill[aswGray!7] (0,0) circle (1.92);
\draw[joint] (0,0) circle (1.92);
\fill[aswBlue!12] (.55,.14) circle (.864);
\draw[plusline] (.55,.14) circle (.864);
\fill[aswRed!15] (.82,.22) circle (.389);
\draw[minusline] (.82,.22) circle (.389);
\foreach \x/\y/\col in {0/0/aswInk,.55/.14/aswBlue,.82/.22/aswRed}
 \fill[\col] (\x,\y) circle (1.55pt);
\begin{scope}[shift={(2.48,1.01)}]
\draw[joint] (0,0)--(.63,0); \node[anchor=west] at (.82,0) {$B_{r_0}(z_0)$};
\draw[plusline] (0,-.77)--(.63,-.77); \node[anchor=west] at (.82,-.77) {$B_{s r_0}(z_1)$};
\draw[minusline] (0,-1.54)--(.63,-1.54); \node[anchor=west] at (.82,-1.54) {$B_{s^2r_0}(z_2)$};
\end{scope}
\end{tikzpicture}
\caption{Three successive balls in \eqref{ASWT28rec}. The dots mark the centers, from left to right $z_0,z_1,z_2$. At each step the radius is multiplied by $s$ and the center is selected again. The drawing enlarges the scale ratio and the shifts for visibility. A selected center need not be a branch point.}
\label{fig:selected-balls}
\end{figure}
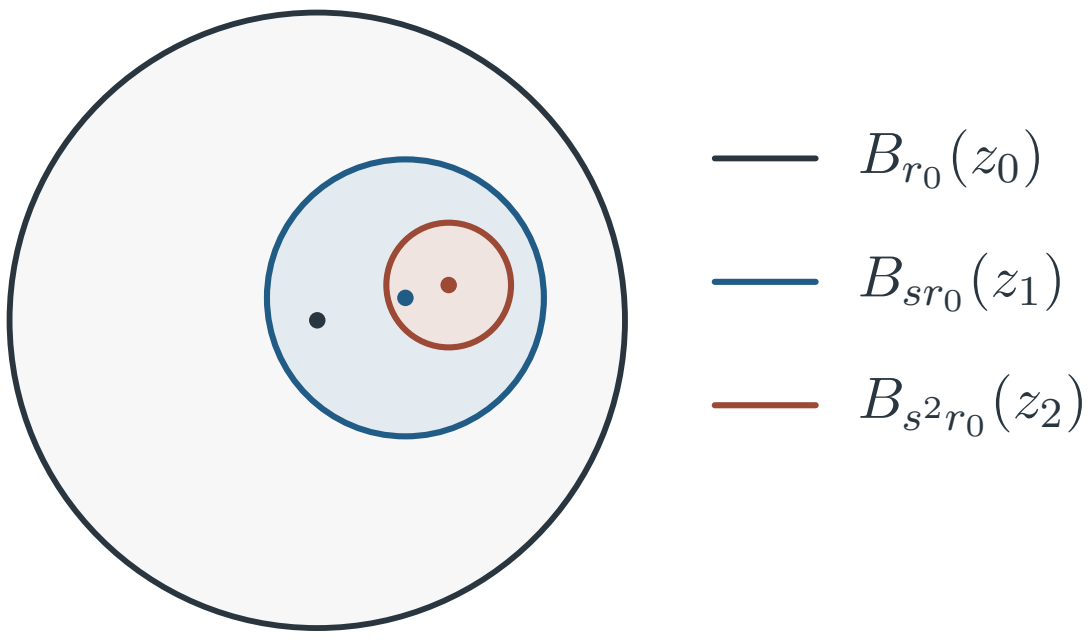

%% file: sections/10_buffered_refit.tex
\subsection{Minimizing over the normal after a change of center}
{

We use the unit coordinates of Definition \ref{DefClassN},
rescaling on each ball by $U_{r,z}(x)=U(z+rx)/r$.

Let $U$ minimize \eqref{eq:energy} on $B_1$ and let $d>0$
be the factor by which we divide the deviations from the critical planes. With $e_n$ an arbitrary initial
unit direction, put
\begin{equation}\label{DefOfW2prop}
 Z^\sigma\coloneqq (U-\beta_\sigma x_n)/d
 \quad\text{on }\Omega_U^\sigma,\qquad
 \beta_\sigma\coloneqq \sqrt2\lambda_\sigma .
\end{equation}

Suppose the phase boundaries are ordered graphs, with the positive phase
above $f^+$ and the negative phase below $f^-$. Assume
\begin{equation}\label{Ass1Prop32}
 \max_{\sigma=\pm}\big(\|f^\sigma\|_{C^1}
   +\|U-\beta_\sigma x_n\|_{L^\infty(B_1\cap\Omega_U^\sigma)}
                                  \big)\le\Delta .
\end{equation}
Here and in changes of frame assume the graph description
on a fixed neighborhood of the closed equatorial disk
with the same graph bound. The neighborhood can be arbitrarily thin if its width is fixed before we
choose the smallness threshold.
No continuation of the function past the spherical boundary
is needed for the norms. Assume $A+|q|\le L$ for a fixed
$L$, $A\ge0$, with $q$ tangential, and
\begin{equation}\label{eq:buffered-refit-hypothesis}
 \|(Z^\sigma-m^\sigma_{A,\eta}\circ F_\sigma
             -\beta_\sigma q\cdot x')_\sigma\|_{\rm br}
 \le \rho,\qquad E=\rho+\Delta+d .
\end{equation}

As in \eqref{EstOfE}, we compute the $H^1$ norm on each phase in $B_1$
and take the square root of the sum of the squares.
Write $\widehat v\coloneqq v/|v|$ for $v\ne0$.
In a physical frame $O$ at radius $R$, define
\begin{equation}\label{ASWT29axes}
 \begin{split}
 N&\coloneqq O\widehat{e_n+dq},\qquad
 T\coloneqq \widehat{(I-N\otimes N)O\eta},\\
 \mathcal A&\coloneqq d A T/\sqrt R .
 \end{split}
\end{equation}
The vector $N$ is the unit normal after including the common
linear term. In general it differs from the minimizing normal
for the plane alone. We project the direction $O\eta$ of
separation onto $N^\perp$ and normalize to obtain $T$. Finally,
$\mathcal A$ records the amplitude and direction in the
original coordinates. The factor $Rd/R^{3/2}$ comes from the
normalization of the residual and the homogeneity of $P$.

\begin{proposition}\label{ShiftingBallCor}

Under \eqref{DefOfW2prop}--\eqref{eq:buffered-refit-hypothesis}
with $E$ small, the minimizing normal $n_*$ in the
present axes is unique. The minimum of the critical gradient error $\delta_*$
satisfies
\begin{equation}\label{RotOfNu}
 \left|\frac{n_*-e_n}{d}-q-\mu A\eta\right|
       +|\delta_*/d-KA|\le CE .
\end{equation}
For $E\le c A$ and $A>0$ take the rotation
$S e_n=n_*$ and put
\[
 A_*\coloneqq \frac{d A}{\delta_*},\qquad
 \eta_*\coloneqq \eta,\qquad q_*\coloneqq -\mu A_*\eta .
\]
Then $\delta_*>0$ and, for $U_*=U\circ S$,
$v_*^\pm=(U_*-\beta_\pm x_n)/\delta_*$,
\begin{equation}\label{eq:refitted-broken-error}
 |K A_*-1|+\|(v_*^\sigma-m^\sigma_{A_*,\eta}\circ F_{*,\sigma}
            -\beta_\sigma q_*\cdot x')_\sigma\|_{\rm br}
 \le C E/A .
\end{equation}
Thus $U\in\mathcal N_*(\delta_*,CE/A,1,0)$
with frame $S$, and
\begin{equation}\label{Ass2Thm32prop}
 \left(\sum_{\sigma=\pm}\|B_\eta\nabla v_*^\sigma\|^2_{
 L^2(B_1\cap\Omega_{U_*}^\sigma)}\right)^{1/2}\le CE/A .
\end{equation}
In physical axes $OS$ with divisor $\delta_*$,
\begin{equation}\label{RotOfXi}
 |N_*-N|\le CdE,\quad |T_*-T|\le Cd,\quad
 \sqrt R\,|\mathcal A_*-\mathcal A|\le Cd^2 A .
\end{equation}
Constants may depend on $L$, the dimension and the
two weights.
\end{proposition}
\par}

{\textsl{Proof.}

With each integral taken over $B_1\cap\Omega_U^\sigma$, set
\[
 W=\sum_{\sigma=\pm}\beta_\sigma^2\int |U|,\qquad
 J=\sum_{\sigma=\pm}\beta_\sigma\int |U|\nabla Z^\sigma .
\]
The moment maximizing the cross term is
$W e_n+dJ$. By the unit Jacobian of $F_\sigma$,
the thickness $O(\Delta)$ of the spherical collar
after this shear and the bounded model derivatives,
\[
 W=W_0+O(\Delta),\quad |J|\le C,\quad
 \pi J=W_0(q+\mu A\eta)+O(\rho+\Delta).
\]
Indeed the error of the weight from $\beta_\sigma|y_n|$
in flat variables is $O(\Delta)$ and the error of
the derivative matrix from identity is $O(\Delta)$.
The error field contributes $O(\rho)$ by Cauchy--Schwarz.
These estimates and normalization prove the first bound
of \eqref{RotOfNu}. For the minimum divide the gradient
difference by $d$ and subtract
$\beta_\sigma(n_*-e_n)/d$. In the weighted norm this
leaves, up to $CE$,
\[
 \nabla(m^\sigma_{A,\eta}\circ F_\sigma)
                         -\beta_\sigma\mu A\eta .
\]
Writing $I$ for its squared norm, the same change of variables gives
\[
 |I-K^2A^2|\le C\Delta A^2,
 \qquad
 |\sqrt I-KA|\le\frac{C\Delta A^2}{\sqrt I+KA}
                 \le C\Delta A\quad(A>0).
\]
At $A=0$ the model vanishes. This proves the second bound
without dividing by the minimum.

For $E\le cA$ and $A>0$, $\delta_*/d\ge KA/2$.
The new residual before changing divisor is exactly
\[
 Z^\sigma(Sx)-\beta_\sigma((n_*-e_n)/d)\cdot Sx .
\]
The rotation is $O(d)$ from identity. By solving
$(Sx)_n-f^\sigma((Sx)')=0$ on vertical lines, whose
left side has derivative at least $1/2$, the new graphs
have $C^1$ norm $O(\Delta+d)$ on a slightly smaller neighborhood of the closed equatorial disk. On $B_1\cap\Omega_{U_*}^\sigma$ both $F_\sigma S$ and
$F_{*,\sigma}$ are within $C(\Delta+d)$ of identity
in $C^1$. As in \eqref{ASWT28transport}, all interpolants
are injective with bounded inverse Jacobian by their
derivative bound on the ball. The segments stay in
one half-space. The change of variables in the profile therefore gives an error of at
most
$CA(\Delta+d)$ in $\|\cdot\|_{\rm br}$. Subtracting the
linear term cancels $q$ up to $CE$ and leaves
$-\beta_\sigma\mu A\eta\cdot x'$.
This proves \eqref{eq:refitted-broken-error} after division by
$\delta_*/d$, since both inverse half-balls of radius
$1/2$ lie inside $B_1$ and the new intercepts are
smaller than $1/32$. Since $B_\eta$ annihilates both $e_n$ and $\eta$ and
$q_*$ is parallel to $\eta$, only the derivatives of the graph
functions contribute to the projected gradient of the model. This gives \eqref{Ass2Thm32prop}.

The identity $\delta_*q_*=-d\mu A\eta$ gives
$S(e_n+\delta_*q_*)=e_n+dq+O(dE)$.
Normalizing and projecting as in \eqref{ASWT29axes}
prove \eqref{RotOfXi}, using $\delta_*A_*=dA$.\qed

\noindent\textit{Best fits.}
Let $(\bar A\bar\eta,\bar q)$ minimize the joint value
error in the new frame, either on the two phases of $U_*$ in $B_1$
or as in \eqref{ASWT28input}. Allow $\bar A=0$.

Then for sufficiently small $E/A$ every minimizer satisfies
\begin{equation}\label{ASWT29best}
 |\bar A\bar\eta-A_*\eta|+|\bar q-q_*|
                           \le CE/A .
\end{equation}
Indeed both flat images contain $B_{1/3}^\sigma$.
On these half-balls the difference of the two models
has norm at most $CE/A$ by minimality and the triangle
inequality. For two arbitrary models, reflect the lower
component, multiply the upper by $\lambda_-$ and
subtract $\lambda_+$ times the reflected lower.
The common term cancels and the coefficient of $A P$
is $\lambda_-c_++\lambda_+c_-=1$. The tangential
gradient at $e_n/6$ of this harmonic combination is
$\partial_1P(0,1/6)A\eta$, with nonzero scalar factor.
Differentiated interior means bound the vector difference
by the pair norm. The combination with weights
$(\lambda_+,\lambda_-)$ cancels the profile and controls
$q$ by the norm of a linear function. This also proves
coercivity, hence attainment by continuity. Since $A_*$
is bounded away from zero, $|\bar\eta-\eta|\le CE/A$ as well.
The resulting changes to the right sides for $N,T$
and $\sqrt R\,\mathcal A$ are at most $CdE,CE/A,CdE$,
respectively. This compares vectors in a specified frame.
A fit forbidding $q$ has this comparison if the omitted
term is also within the error, in particular for equal
weights. No equality of the two optimizers in
Definition \ref{DefClassN} has been used.
\par}

{\noindent\textit{An interior gradient estimate from the value error.}

In the unit frame take $d=\delta$ in $\mathcal N_*$.
Alternatively, suppose that $\delta$ is the critical minimum on
$B_1$, that both phase boundaries meet $B_{1/2}$ and are oriented
graphs on the region of comparison, and that
\[
 \sum_{\sigma=\pm}\int_{B_1\cap\Omega_U^\sigma}
 |v^\sigma-m^\sigma_{A,\eta}\circ F_\sigma
                  -\beta_\sigma q\cdot x'|^2\le\gamma^2 .
\]
This includes the absolute $N$ tests with these phase boundaries,
using $q=0$. In both cases take $\mathscr E=\gamma+\delta$ small.
For small $\delta>0$ this smallness follows also from
$A>0$ and sufficiently small $\mathscr E/A$, since
\eqref{ASWT28bound} then gives $\mathscr E\le C(\mathscr E/A)$.
Put $R_0\coloneqq 1/2$ in the first case, $R_0=1$
in the second. For each fixed $R<R_0$, allowing the
smallness threshold to depend on $R$,
\begin{equation}\label{ASWT29interior}
 \|(v^\sigma-m^\sigma_{A,\eta}\circ F_\sigma
             -\beta_\sigma q\cdot x')_\sigma\|_{{\rm br},B_R}
 \le C_R \mathscr E,\qquad \Delta_R\le C_R\delta .
\end{equation}
Here $\Delta_R$ denotes the two bounds in
\eqref{Ass1Prop32} on that ball, on a slightly larger disk, still in the region of comparison. Use the coefficient bounds of \eqref{ASWT28bound}, starting on
its small cylinders in the full case. The local gradient and radial
continuation argument of \eqref{ASWT28defect}, on a larger compact
subball, gives the geometry and uniform gradient bounds. This
uses only restriction of the weighted error for the original critical
gradients and the intercept
bound. Neither the collar estimate nor a global height bound
from that argument is needed here.

For details take flat half-balls at radii strictly between
$R$ and $R_0$, keeping room on each side for the shear.
Set $V^\sigma\coloneqq v^\sigma\circ G_\sigma$,
$M^\sigma=m^\sigma_{A,\eta}+\beta_\sigma q\cdot y'$,
$D_1=V-M$. Then $\|D_1\|_2\le C\gamma$ there.
Choose one smooth cutoff $0\le\zeta\le1$ supported
inside the larger ball, equal to one on the smaller.
Use $-\zeta^2D_1$ in \eqref{eq:chart-green-identity} and
$\zeta^2D_1$ in the flat inequality for $M$. Both
competitors satisfy \eqref{ASWT27cone} by convexity.
The flat inequality follows also from the explicit
trace of $P$ and its upward derivative, since the common tangential affine term has zero conormal derivative. The metric error and
\eqref{ASWT27pressure}, with \eqref{ASWT27trace}, give
\[
 \|\zeta\nabla D_1\|_2^2
 \le 2\|\zeta\nabla D_1\|_2\|D_1\nabla\zeta\|_2+
 C_R\delta(\|\zeta\nabla D_1\|_2+\|D_1\|_2).
\]
Since $\|D_1\|_2\le C\gamma$, Young's inequality yields
\[
 \tfrac12\|\zeta\nabla D_1\|_2^2
 \le C_R(\gamma^2+\delta\gamma+\delta^2)
 \le C_R(\gamma+\delta)^2.
\]
Undoing the shear proves \eqref{ASWT29interior} at the smaller radius
without a gradient bound on the original sphere.

\noindent\textit{The translation formula.}
Assume \eqref{eq:buffered-refit-hypothesis} on
a region containing $B_r(z)$, with \eqref{Ass1Prop32} on a neighborhood of the closed disk in these
coordinates. Write
\[
 z\coloneqq (z',dh),\quad X\coloneqq z+rx,\quad
 t\coloneqq \eta\cdot z'/r,\qquad B\coloneqq (h+q\cdot z')/r .
\]
Here $0<r_0\le r\le1$ with $r_0$ fixed, $|h|\le L$, $|z'|\le1$.
Before rotating, the phase boundaries have defining functions
$g^\sigma(x')=(f^\sigma(z'+rx')-dh)/r$.
Write $F^z_\sigma x\coloneqq (x',x_n-g^\sigma(x'))$ and
$D^\sigma=Z^\sigma-m^\sigma_{A,\eta}\circ F_\sigma
-\beta_\sigma q\cdot x'$. On each translated sign,
\begin{equation}\label{RAFA2}
 \begin{split}
 \frac{U(X)/r-\beta_\sigma x_n}{d}
 &=\sqrt r\,m^\sigma_{A,\eta}(F^z_\sigma x+t\eta)\\
 &\quad+\beta_\sigma(q\cdot x'+B)+r^{-1}D^\sigma(X).
 \end{split}
\end{equation}
Indeed the old signed height is exactly $r(F^z_\sigma x)_n$.
The $L^2$ norms of the last term and of its gradient are respectively $r^{-1-n/2}\|D\|_2$
and $r^{-n/2}\|\nabla D\|_2$, with norms on $B_r(z)$.
For a fixed direction, the projected gradient before
refitting also rescales by $r^{-n/2}$ in norm, keeping
the old divisor. The critical comparison alone gives
\begin{equation}\label{RAFA1}
 \delta_{r,z}\le r^{-(n+1)/2}\delta_{1,0}
 \quad\text{if }B_r(z)\subset B_1
\end{equation}
by testing the old optimum. This inequality does not
prescribe the new divisor.

For bounded $t$, the cost of dropping $t\eta$ in
\eqref{RAFA2} is at most $C\sqrt r A|t|$ in $\|\cdot\|_{\rm br}$. Integrate along horizontal segments as in
\eqref{ASWT28transport}. Their translates have Jacobian
one in flat coordinates and the squared Hessian is
integrable on the enlarged bounded half-balls.
Thus with
\begin{equation}\label{RAFA3}
 E_z=C_{r_0,L}(\rho+\Delta+d+A|t|+|B|)
\end{equation}
Proposition \ref{ShiftingBallCor} applies with
$A$ replaced by $\sqrt r A$ and $E$ by $E_z$ if the
latter is small. The bounds for the new heights and
plane error before rotation are $O_{r_0,L}(\Delta+d)$.
In particular, writing $n_z$ for the new minimizing
normal in the old axes,
\begin{equation}\label{ASWT29move}
 \left|\frac{n_z-e_n}{d}-q-\mu\sqrt r A\eta\right|
 +\left|\frac{\delta_{r,z}}{d}-K\sqrt r A\right|\le C E_z .
\end{equation}
For $E_z\le c_{r_0}A$, $A>0$, the normalized parameters are $A_z=d\sqrt r A/\delta_{r,z}$,
$q_z=-\mu A_z\eta$ in the rotated coordinates. The resulting error including $|KA_z-1|$ is at most $C_{r_0} E_z/A$.
For these parameters $|N_z-N|\le CdE_z$ and
$|T_z-T|\le Cd$ in the original axes.
In particular for $\eta\cdot z'=0$ take
$h=-q\cdot z'$ to remove both translation errors.
This choice has $h=0$ when $q$ is parallel to $\eta$.
\par}

%% file: sections/10_forced_iteration.tex
\subsection{Iteration of the two error estimates and location of branch points}
In Proposition~\ref{FlatnessImprovmentBranch} the new residual
was divided by $\sqrt{s}\,\delta$. We now divide by the new
minimum $\delta_1$. This changes the amplitude as well as the
error. The term $C_s\delta$ in the resulting estimate explains
why we iterate the bounds for $\gamma$ and $\delta$ together.
{\begin{corollary}\label{FlatImpCor}

Under \eqref{AssumptionInPropo3}, put
\[
 A_1\coloneqq \frac{\sqrt{s}\delta}{\delta_1}A_*,
 \qquad \eta_1\coloneqq \eta_*,\qquad q_1\coloneqq -\mu A_1\eta_1 .
\]
With $v_1^\pm=(U_1-\beta_\pm x_n)/\delta_1$
and constants independent of the choice of parameters, we have
\begin{equation}\label{eq:selected-broken-error}
 \begin{split}
 &|K A_1-1|+
 \|(v_1^\sigma-m^\sigma_{A_1,\eta_1}\circ F_{1,\sigma}
                 -\beta_\sigma q_1\cdot x')_\sigma\|_{\rm br}\\
 &\hspace{35mm}\le (C\sqrt{s}\gamma+C_s\delta)/A ,
 \end{split}
\end{equation}
\begin{equation}\label{Ass2Thm32Cor}
 \left(\sum_{\sigma=\pm}\|B_{\eta_1}\nabla v_1^\sigma\|^2_{
       L^2(B_1\cap\Omega_{U_1}^\sigma)}\right)^{1/2}
 \le (C\sqrt{s}\gamma+C_s\delta)/A .
\end{equation}
Consequently $u\in\mathcal N_*(\delta_1,\gamma_1,s,a)$
with $O_1,A_1\eta_1,q_1$, where $\gamma_1$ can include
both left sides and satisfies
\begin{equation}\label{ASWT28joint}
 \gamma_1\le (C\sqrt{s}\gamma+C_s\delta)/A .
\end{equation}
\end{corollary}

\textsl{Proof.}
Divide \eqref{EstOfE} by $\delta_1/d$ and apply
\eqref{EstimateofDelta1}. For the projection the common
slope is parallel to $\eta_1$, and the profile contributes
only through the chart derivative, of size $C_s\delta$
after using $A_1\le C$. This proves the two bounds.
The new graph heights are $O_s(\delta)$, so the inverse
images of $B_{1/2}^\sigma$ lie inside $B_1$ and the change of variables with Jacobian one gives \eqref{ASWT28input}.
Here $\delta_1$ is the attained critical minimum, and
\eqref{EstimateofDelta1} gives $\delta_1>0$.\qed

\noindent\textbf{Iteration along the selected balls.}
Fix $0<\alpha<\theta<1/2$. Suppose first the initial amplitude is normalized, that is, $|K A_0-1|\le\gamma_0$.
Here $\delta_0,\gamma_0$ denote the initial errors. Include $|K A_j-1|$ in each later $\gamma_j$.
Whenever $\delta_j+\gamma_j$ is sufficiently small,
\eqref{XiRotInPropo3}, \eqref{EstimateofDelta1}
and \eqref{ASWT28joint} give
\begin{equation}\label{ASWT28rec}
 \begin{split}
 \delta_{j+1}&=\sqrt{s}\delta_j(1+t_j),\qquad
 |t_j|\le C\gamma_j+C_s\delta_j,\\
 \gamma_{j+1}&\le C\sqrt{s}\gamma_j+C_s\delta_j .
 \end{split}
\end{equation}
The coefficient $C$ of $\sqrt{s}\,\gamma_j$ is independent of $s$.
Choose $s$ so that the flat estimates apply and
$\max(2,C)\sqrt{s}\le s^\theta$. With this $s$ fixed, choose a
threshold for $\gamma_j+\delta_j$ so that the two constructions apply,
$1/2\le K A_j\le2$ and $C\gamma_j+C_s\delta_j\le1/2$.
Write $l\coloneqq s^\theta$. As long as the iterates satisfy this threshold,
\eqref{ASWT28rec} gives
\[
 \delta_j\le l^j\delta_0,\qquad
 \gamma_j\le l^j\gamma_0+C_s j l^{j-1}\delta_0 .
\]
Since $\sup_{j\ge1}j s^{(\theta-\alpha)j}<\infty$, these bounds
give $\gamma_j+\delta_j\le C_{s,\alpha}s^{j\alpha}(\gamma_0+\delta_0)$.
Choose the initial sum so that $C_{s,\alpha}(\gamma_0+\delta_0)$
is below the fixed threshold. Induction now gives the recurrence at
every step, with
\begin{equation}\label{ASWT28product}
 \gamma_j\le C_{s,\alpha}s^{j\alpha}(\gamma_0+\delta_0),
 \qquad
 c s^{j/2}\delta_0\le \delta_j\le C s^{j/2}\delta_0 .
\end{equation}
Indeed,
\[
 \frac{\delta_j}{s^{j/2}\delta_0}
 =\prod_{i=0}^{j-1}(1+t_i),\qquad
 \sum_i|\log(1+t_i)|\le2\sum_i|t_i|
 \le C_{s,\alpha}(\gamma_0+\delta_0).
\]
The product therefore converges to a positive limit.
For an initially unnormalized $A_0>0$, take
$(\gamma_0+\delta_0)/A_0$ small enough, using
\eqref{ASWT28bound} and \eqref{ASWT28joint}, so that the same argument applies from the second step on. The first factor is then
comparable to $K A_0$ and must be retained. The nested
balls are available since $|a|+s<1$ in every unit frame.

The two homogeneities give
\[
 \frac{m^\sigma_\xi(sy)+\beta_\sigma(b+sp\cdot y')}{s}
 =\sqrt s\,m^\sigma_\xi(y)+\beta_\sigma(b/s+p\cdot y').
\]
The tilt $(e_n+\delta p)/\ell$ removes the linear term in
\eqref{UExact}, leaving $\ell-1=\delta^2|p|^2/(1+\ell)$.
For unequal weights the subsequent minimum restores the projected
slope in \eqref{ASWT28refit}.
\par}

{\paragraph{The leading term in the error at a fixed center.}

In the notation of \eqref{ASWT28input} allow $A=0$,
take $\delta,\gamma$ small, and impose no relative
threshold. In particular use $q=0$ for the absolute value
test with both phase boundaries meeting $B_{1/2}$.
For fixed $0<s<1/8$ let $d_s^0$ denote the critical
error on $B_s$ with the original normal held fixed,
and $\delta_{s,0}$ the minimum. Then
\begin{equation}\label{ASWT28fixed}
 \begin{split}
 \left|\frac{d_s^0}{\delta}-
 \left(sK^2 A^2+W_0|q+\sqrt{s}\mu A\eta|^2\right)^{1/2}
                         \right|&\le C_s(\gamma+\delta),\\
 \left|\frac{\delta_{s,0}}{\delta}-\sqrt{s}K A\right|
                         &\le C_s(\gamma+\delta).
 \end{split}
\end{equation}
For $A=0$ read $A\eta=0$.

Indeed compare $\mathbf w$ to $M(L_0,A\eta)$ in
\eqref{W12L2Est} with $R=1/2$, $\theta=1/2$.
Both solve the same ordered pair problem, also at zero
amplitude. By \eqref{vAnDwHAtClose} and
\eqref{ChangOfToEstw} the flat gradient error of
$v^\sigma\circ G_\sigma$ from this model on $B_{1/4}$
is $O(\gamma+\delta)$. Write $U_s(x)\coloneqq U(sx)/s$ and
$F^s_\sigma x=F_\sigma(sx)/s$. Since the heights and
slopes are $O(\delta)$, for sufficiently small $\delta$
we have
$s F^s_\sigma(B_1\cap\Omega_{U_s}^\sigma)\subset B_{1/4}^\sigma$. Thus
\[
 \frac{\nabla U_s-\beta_\sigma e_n}{\delta}
 = \sqrt{s}\,(\nabla m^\sigma_{A,\eta})(F^s_\sigma x)
       +\beta_\sigma q+R^\sigma,\qquad
 \sum_{\sigma=\pm}\|R^\sigma\|_2\le C_s(\gamma+\delta).
\]
Here replacing the derivative of the shear by the identity
introduces an error bounded by $C\delta$, since the model gradient
is bounded. Rescaling the $L^2$ norm from $B_s$ to $B_1$ introduces
the factor $s^{-n/2}$.
The weight $|U_s|$ is bounded, so the remainder has
the same order in the weighted norm.

For a new unit normal $n'$ write $h\coloneqq (n'-e_n)/\delta$.
After subtracting $\beta_\sigma h$, change variables
by $F^s_\sigma$ in the leading norm. Its square differs
from the flat square by at most
$C_s\delta(A+|q-h|)^2$ by the weight and collar
argument of \eqref{ASWT28moment}. The flat norm controls
$A+|q-h|$ up to a constant depending on $s$, since a
profile gradient is nonconstant and the direction
sphere is compact. Hence the norm error for bounded
$h$ is $O_s(\delta)$, including when both coefficients
vanish. Taking $h=0$ gives the first line by orthogonal
projection. The minimizing $h$ stays bounded by this
comparison and the positive lower bound on
$\sum_{\sigma=\pm}\beta_\sigma^2\int |U_s|$. Its normal component
is $-\delta |h|^2/2$. Conversely any bounded tangential
$h_0$ can be realized up to $O_s(\delta)$ by normalizing
$e_n+\delta h_0$. Minimize the flat norm over these
tangential vectors. Its minimizer is
$q+\sqrt{s}\mu A\eta$, proving the second line.
The constant in this estimate depends on the chosen radius. It does not give the contraction in \eqref{ASWT28joint}.
\par}

{\noindent\textbf{Where a known branch point can lie.}

Assume the hypotheses of \eqref{ASWT29interior} with
$A>0$. There exist $c,C>0$ such that if $\mathscr E\le cA$,
each $x\in\Gamma^*_U$ in $B_{1/4}$ for $R_0=1/2$,
or in $B_{1/2}$ for $R_0=1$, satisfies
\begin{equation}\label{ASWT29location}
 A|\eta\cdot x'|+
 \left|x_n/\delta+q\cdot x'\right|\le C \mathscr E .
\end{equation}
The constants are independent of the particular parameters. We prove
existence of a branch point separately below.

\textsl{Proof.}
First $x_n=O(\delta)$, and
$|\eta\cdot x'|=o(1)$ uniformly as $\mathscr E/A\to0$.
On compact interior charts the fields
\[
 H^\sigma=(V^\sigma-\beta_\sigma q\cdot y')/A
\]
differ from $m^\sigma_\eta$ by $o(1)$ in $L^2$.
They are bounded in $C^{1,1/4}$ on smaller charts
uniformly even if $A\to0$. Indeed on any fixed
slightly larger interior ball \eqref{ASWT29interior}
gives
\[
 \|\nabla U-\beta_\sigma\widehat{e_n+\delta q}\|_{
             L^2(\Omega_U^\sigma\cap B_R)}
 \le C_R\delta(A+\mathscr E+\delta)\le C_R'\delta A .
\]
Use the bounded weight and apply the proof of
\eqref{eq:sheet-residual-gradient-bound} on fixed smaller balls in
the tilted axes with tolerance $C_R''\delta A$,
including the fixed dilation factors. Rotate back.
The error between the unit tilt and $e_n+\delta q$
is $O(\delta^2)$. This gives the uniform bound on the
physical gradients after subtraction and division by
$\delta A$. Composition with $G_\sigma$ preserves it
since the graphs have bounded $C^{1,1/4}$ norm and
the horizontal affine term is unchanged by the shear.
The value bound follows from the gradient and $L^2$
bounds. By compactness, including extraction of $\eta$,
the difference tends to zero in $C^1$ up to the base
on strictly smaller charts.

At a branch point both traces divided by $\beta_\sigma$
agree. Moreover each $a_\sigma=\beta_\sigma$ there,
by approximation by one-phase points, continuity and
\eqref{eq:common-contact-excess}. Hence $\partial_n H^+(x',0)$ is
$O(\delta/A)$ by the slope bound and
\eqref{NormalOfTheFB}. The model trace difference divided
by the respective weights is a negative multiple of
$(\eta\cdot x')_+^{3/2}$, and the upper normal derivative
is $3c_+\sqrt{(-\eta\cdot x')_+}/2$. Their simultaneous
vanishing in the limit proves the assertion.

To obtain the quantitative estimate, project $x'$ onto the edge of the
profile and lift the result to the plane with normal $N$. We first
change the center to the point $y$ given by
\[
 y'=x'-(\eta\cdot x')\eta,\qquad
 y=(y',-\delta q\cdot y'),\qquad r_f=1/8 .
\]
Apply \eqref{ASWT29interior} and \eqref{ASWT29move}
on $B_{r_f}(y)$, with $t=B=0$. There is fixed room
since $1/4+1/8<1/2$ and $1/2+1/8<1$.
Write $O_f,\delta_f,A_f,\gamma_f$ for the rotation and parameters at this new center. Then
\[
 \delta_f\asymp\delta A,\quad
 |KA_f-1|\le\gamma_f\le C\mathscr E/A,\qquad
 \|O_f-I\|\le C\delta .
\]
Here $\asymp$ means two positive constant bounds for
the ratio. Apply Proposition \ref{FlatnessImprovmentBranch}
and Corollary \ref{FlatImpCor} there at a small fixed
$s$ with displacement $a_f$ and relative frame $O_c$.
The composite center, radius and frame are
\[
 a=y+r_fO_f a_f,\quad l=r_f s,\quad O_+=O_f O_c .
\]
Use subscript $+$ for the new data in their own axes.
Then $x_+=O_+^t(x-a)/l$ is the same branch point in
these axes. We have $|x-y|\le|\eta\cdot x'|+C\delta$
and $|a_f|\le C\mathscr E/A$. After fixing $s$, take $\mathscr E/A$
small enough for $x_+\in B_{1/4}$, by the preliminary
localization. Thus the next round starts with $R_0=1/2$.
Equations \eqref{EstimateofDelta1} and \eqref{ASWT28joint}
give
\begin{equation}\label{ASWT29round}
 \delta_+\le C\sqrt{s}\,\delta A,\qquad
 |K A_+-1|\le\gamma_+
 \le C\sqrt{s}\,\gamma/A+C_s\delta/A .
\end{equation}
The constants multiplying $\sqrt{s}$ are independent of
$s$. The first step may have small $A$, but all later
amplitudes lie in $[1/(2K),2/K]$.

For one step of Proposition~\ref{FlatnessImprovmentBranch} starting
with amplitude bounded above and below, denoting the new parameters by subscript $1$, we have
\begin{equation}\label{ASWT29selected}
 \begin{split}
 |N_1-N|+|N\cdot a_{\rm sel}|&\le C_s\delta \mathscr E,\\
 |O_1\eta_1-\eta|&\le C_s \mathscr E,\qquad
 |\delta_1 A_1/\sqrt s-\delta A|\le C\delta \mathscr E .
 \end{split}
\end{equation}
Here the old frame is identity. Indeed,
\eqref{ASWT28center} and \eqref{ASWT28affine} give
$N\cdot a_{\rm sel}=\delta(q\cdot\tau-b)/|e_n+\delta q|$.
In the notation of \eqref{ASWT28refit},
$S e_n=e_n+\sqrt s\delta\mu A_*\eta_*+O(C_s\delta \mathscr E)$,
whereas $\delta_1 q_1=-\sqrt s\delta\mu A_*\eta_*$.
As $\|S-I\|=O(\sqrt s\delta)$ the two terms cancel
to this accuracy. The first rotation sends $e_n$
to $\widehat{e_n+\delta p}$ with $|p-q|\le C\mathscr E$.
The second line follows from \eqref{XiRotInPropo3}
and the definition of $A_1$.

Apply these estimates in the frame $O_f$ at $y$, with $\mathscr E_f=\gamma_f+\delta_f\le C\mathscr E/A$.
There $N_f$ in old axes differs from $N$ by at most
$C\delta \mathscr E$ by the translation estimate.
Since $N\cdot y=0$, $\delta_f \mathscr E_f\le C\delta \mathscr E$, and
the profile direction at $y$ is still $\eta$ in the coordinates of $O_f$,
\begin{equation}\label{ASWT29frame}
 |O_+\eta_+-\eta|\le C_s \mathscr E/A,\quad
 |O_+ N_+-N|+|N\cdot a|\le C_s\delta \mathscr E .
\end{equation}
Here $N_+$ is written locally in the new axes.
\par}

{Choose $s$ so small that, after the first round,
\[
 \delta_+\le\delta/4,\qquad
 \gamma_+\le\gamma/4+C_s'\delta,
 \qquad M_s\ge\max\{1,4C_s'\}.
\]
By \eqref{ASWT29round},
\[
 \gamma_++M_s\delta_+
 \le\tfrac14\gamma+(C_s'+M_s/4)\delta
 \le\tfrac12(\gamma+M_s\delta).
\]
After the initial round this quantity is at most $C_s\mathscr E/A$.
A sufficiently small initial $\mathscr E/A$ therefore preserves all the smallness conditions, including
the condition keeping the point inside, by induction.

Put $D_x\coloneqq |\eta\cdot x'|$, $H_x=|N\cdot x|/\delta$
in each unit frame. Project $x=a+l O_+x_+$, using
$\eta\cdot y'=0$, \eqref{ASWT29frame} and
$|x_+|\le1/4$. This gives
\[
 D_x\le C_s \mathscr E/A+lD_{x_+},\qquad
 H_x\le C_s \mathscr E+l(\delta_+/\delta)H_{x_+}.
\]
Both quantities are bounded throughout by the point
and graph bounds. From the second round on, summing
these inequalities bounds both quantities at the beginning of that step by $C_s \mathscr E_{\rm initial}/A_{\rm initial}$.
The remainders vanish by $l<1$ and the contraction of
$\delta$. In the initial round $\delta_+/\delta\le
C\sqrt{s} A$, which cancels the inverse amplitude in
the estimate for $H_x$. Since $s$ is now fixed and
$|e_n+\delta q|$ is bounded, this proves
\eqref{ASWT29location}.\qed

}

%% file: sections/10_anchored_return.tex
\subsection{Concentric estimates at a branch point}
{
\begin{corollary}\label{ASWT29anchored}

Let $0\in\Gamma^*_U$. For each sufficiently small fixed $s$,
assume \eqref{AssumptionInPropo3} with the relative threshold
chosen sufficiently small depending on $s$. We may then use
the ball $B_r(0)$ with $r=s/2$, retaining the original branch
point as center. With the minimizing error $\delta_r$ we can
choose parameters for $\mathcal N_*$ so that $\gamma_r$ bounds
the phasewise $H^1$ error, the projected gradient error and
$|KA_r-1|$, and
\begin{equation}\label{ASWT29decay}
 \begin{split}
 \left|\delta_r/(\sqrt r\,\delta)-K A\right|
       &\le C\gamma+C_s\delta ,\\
 \gamma_r&\le (C\sqrt r\,\gamma+C_s\delta)/A ,\\
 |N_r-N|&\le C_s\delta \mathscr E,\qquad
 |T_r-T|\le C_s \mathscr E/A ,\\
 |\delta_r A_r/\sqrt r-\delta A|&\le C\delta \mathscr E .
 \end{split}
\end{equation}
The constant $C$ is independent of $s$.
\end{corollary}

\textsl{Proof.}
Apply Proposition~\ref{FlatnessImprovmentBranch} at scale $s$. By \eqref{ASWT28center}
the old origin has coordinates $x=-O_1^t a/s$ in
$B_{1/4}$ after decreasing the threshold.
The constants in the location estimate \eqref{ASWT29location}
were obtained by fixing an auxiliary scale in its proof. They are
independent of the present choice of $s$. Apply that estimate
at this point, with $A_1$ bounded above and below.
Consequently
\[
 |\eta_1\cdot x'|+|x_n/\delta_1+q_1\cdot x'|
 \le C(\gamma_1+\delta_1).
\]
Use \eqref{RAFA2}--\eqref{ASWT29move} at $z=x$,
radius $1/2$ there. The estimate for the $H^1$ errors on both phases is
\eqref{eq:selected-broken-error}. Changing the graphs introduces an error of at most $C_s\delta$
by the proof of \eqref{UExact} and the second rotation.
All constants in this change of coordinates at radius $1/2$ are independent
of $s$. Thus the new normalized error and
$|\delta_r/(\delta_1/\sqrt2)-K A_1|$ are at most
$C\gamma_1+C_s\delta$. Now
\[
 \frac{\delta_r}{\sqrt r\,\delta}
 =\frac{\delta_r}{\delta_1/\sqrt2}
      \frac{\delta_1}{\sqrt s\,\delta},\qquad
 \delta_rA_r=\frac{\delta_1A_1}{\sqrt2}
            =\sqrt r\,\delta A_*.
\]
Equations \eqref{XiRotInPropo3}, \eqref{EstimateofDelta1}
and \eqref{ASWT28joint} give the first, second and last
estimates of \eqref{ASWT29decay}.

For general $A>0$, the proof of \eqref{ASWT29selected} gives
the same estimate for the normal. By \eqref{XiRotInPropo3} the
direction of separation changes by at most $C_s\mathscr E/A$.
Returning to the original center changes the corrected normal by at
most $C\delta_1(\gamma_1+C_s\delta)$ and the direction of separation
by at most $C\delta_1$. Since $\delta_1\le C\delta A$, the first
bound is at most $C_s\delta\mathscr E$. This proves the remaining
estimates.\qed

Suppose first that the initial amplitude satisfies $|KA-1|\le\gamma$.
Fix $0<\alpha<\theta<1/2$ as in \eqref{ASWT28rec}.
The first two inequalities of \eqref{ASWT29decay}
give the same recurrence with $r=s/2$ in place of $s$.
Indeed $1/(2K)\le A\le2/K$ once $\gamma$ is small.
The coefficient of $\sqrt r\,\gamma$ is therefore bounded
independently of $r$. First choose $r$ so that this coefficient
times $\sqrt r$ is at most $r^\theta$ and $2\sqrt r\le r^\theta$.
Then fix the threshold on $\gamma+\delta$ using $C_{2r}$. Thus \eqref{ASWT28product} holds
on the \emph{concentric} balls of radii $r^j$.
The increments of $N,T$ are bounded respectively by
\[
 C_{r,\alpha}\delta_0 \mathscr E_0\,r^{j(1/2+\alpha)},\qquad
 C_{r,\alpha} \mathscr E_0\,r^{j\alpha}.
\]
Indeed, at step $j$ the changes in $N$ and $T$ are bounded by
$C_s\delta_j\mathscr E_j$ and $C_s\mathscr E_j/A_j$,
respectively. Apply \eqref{ASWT28product} and use $A_j\ge1/(2K)$.
If $|KA-1|>\gamma$ initially, apply \eqref{ASWT29decay} once,
keeping the factor $KA$ in the estimate of $\delta_r/(\sqrt r\,\delta)$.
Since $|KA_r-1|\le\gamma_r$, the preceding argument applies
from that scale onward.
All these estimates hold with the same branch point as center at every
scale.
\par}

%% file: sections/10_branch_entry.tex
\subsection{Existence and regularity of the branch graph}
{
We now prove the branch set theorem. We first find at least
one branch point above each point of the $(n-2)$-dimensional
base $Y$ in the indicated disk. We then compare the limiting
normals and conormals at two branch points to prove uniqueness
in each column and differentiability of the graph.
\begin{theorem}\label{regularityofthesingularsettheorem}

Let $n\ge2$, $0<\alpha<1/2$ and $\lambda_+\ge\lambda_->0$, and put
$\beta_\pm=\sqrt2\,\lambda_\pm$. There are positive constants
$\delta_0,c_\alpha,C$ depending only on $n,\lambda_\pm,\alpha$ with
the following property. Let $U$ minimize \eqref{eq:energy} in $B_1$, write
$\Omega^\pm=\{\pm U>0\}$, and suppose both phase boundaries meet $B_{1/2}$.
Choose coordinates so that $e_n$ attains the critical minimum
\[
 \delta^2=\min_{|\nu|=1}\sum_{\sigma=\pm}
       \int_{B_1\cap\Omega^\sigma}|U|\,|\nabla U-\beta_\sigma\nu|^2\,dx,
 \qquad 0<\delta\le\delta_0 .
\]
On the comparison region write the phase boundaries as $x_n=f^\pm(x')$,
with $f^-\le f^+$, the positive phase above $f^+$ and the negative phase
below $f^-$. Set $F_\pm(x)=(x',x_n-f^\pm(x'))$ and $G_\pm=F_\pm^{-1}$.

For $A>0$, a unit vector $\eta\in e_n^\perp$, and $q\in\mathbb R^{n-1}$, put
\[
 \begin{aligned}
 P(s,t)&=-\operatorname{Re}(s+it)^{3/2}\quad(t\ge0),\qquad
 c_\pm=\frac{\lambda_\mp}{\lambda_+^2+\lambda_-^2},\\
 m^\pm_{A,\eta}(y)&=\pm c_\pm A P(\eta\cdot y',\pm y_n),\\
 E^\pm(x)&=\frac{U(x)-\beta_\pm x_n}{\delta}
          -m^\pm_{A,\eta}(F_\pm x)-\beta_\pm q\cdot x'.
 \end{aligned}
\]
Assume one of the following comparisons for some $\gamma\ge0$.
\begin{itemize}
\item For $L=1/2$, assume $|f^\pm(0)|\le 1/32$ and
\[
  \frac{1}{|B_{1/2}^+|}
  \sum_{\sigma=\pm}\int_{B_{1/2}^\sigma}
             |E^\sigma(G_\sigma y)|^2\,dy\le\gamma^2 .
\]
\item For $L=1$, assume the value estimate on the full unit ball,
\[
  \sum_{\sigma=\pm}\int_{B_1\cap\Omega^\sigma}
           |E^\sigma(x)|^2\,dx\le\gamma^2 .
\]
\end{itemize}
In either case suppose that the error relative to the opening amplitude satisfies
\begin{equation}\label{ASWT30entry}
 \epsilon\coloneqq\frac{\gamma+\delta}{A}\le c_\alpha .
\end{equation}
In these coordinates let $Y=e_n^\perp\cap\eta^\perp$ and
$D_Y=Y\cap B_{5L/8}$. Write $\Gamma_U^*$ for the two-phase points
approached by one-phase points.
There are $C^{1,\alpha}$ functions $a,b$ on $D_Y$
such that, with $p(y)=y+a(y)\eta+b(y)e_n$,
\begin{equation}\label{ASWT30graph}
 \Gamma^*_U\cap B_{L/2}
   = B_{L/2}\cap\{p(y):y\in D_Y\}.
\end{equation}
For each $y\in D_Y$ there is exactly one branch
point in the column $y+h\eta+t e_n$ with
$|h|,|t|<L/8$, namely $p(y)$. The phase boundaries there
coincide for $h\le a(y)$ and are strictly separated
for $h>a(y)$. On $D_Y$,
\[
 \|a\|_{C^{1,\alpha}}\le C\epsilon,\qquad
 \|b\|_{C^{1,\alpha}}\le C\delta .
\]

The upward common phase-boundary normal $\nu(p)$ and the unit
vector $\tau(p)$ tangent to the phase boundary, normal to the
branch graph and pointing toward separation, form an
orthonormal basis of its normal space. For points $p,w$
on this graph, with $d=|p-w|$,
\begin{equation}\label{OscOfNuThm}
 |\nu(p)-\nu(w)|\le C\delta(\gamma+\delta)\,d^{1/2+\alpha},
\end{equation}
\begin{equation}\label{OscOfXiThm}
 |\tau(p)-\tau(w)|\le C\epsilon\,d^\alpha .
\end{equation}
Since $1/2+\alpha>2\alpha$, the first estimate also gives the exponent
$2\alpha$.
In dimension two the branch set in $B_{L/2}$ consists of exactly one point.

At each such $p$, the minimizing directions for the critical gradient
error on $B_r(p)$ converge to $\nu(p)$ as $r\downarrow0$. In the
corresponding minimizing coordinates let $\xi_r=A_r\eta_r$ be any
vector minimizing the squared value error on the phases of the rescaled minimizer in $B_1$ with $q=0$, as in \eqref{DefOfXIrz}. In ambient coordinates
these vectors converge to $\tau(p)/K$. Here $K>0$ is the unit-profile
constant of \eqref{ASWT28constants}, given equivalently by
\[
 K^2=\min_{b\in e_n^\perp}\sum_{\sigma=\pm}\beta_\sigma
       \int_{B_1^\sigma}|y_n|\,
          |\nabla m^\sigma_{1,\eta}(y)-\beta_\sigma b|^2\,dy .
\]
\end{theorem}

In the proof we write $\mathscr E\coloneqq\gamma+\delta$. In either case \eqref{ASWT30entry} implies that $\mathscr E$ is small
by \eqref{ASWT28bound}. For the absolute class $N$ with small
$\delta>0$ one may take $L=1$ and $q=0$ if both phase boundaries meet
$B_{1/2}$ and a value fit satisfies \eqref{ASWT30entry}.
Neither a preliminary choice of a branch center nor
a best profile is required in \eqref{ASWT30entry}.
\par}

\input{figures/08_branch_normals}

{\paragraph{1. Estimates after recentering near the predicted branch set.}
Assume the hypotheses of
\eqref{ASWT29interior} with $A>0$ and $\mathscr E/A$ small. First fix $L_2$. The smallness threshold may depend on $L_2$.
For $R_0=1$, take $|z|\le1/2$ and $r=1/8$.
For $R_0=1/2$, take $|z|\le1/4$ and $r=1/8$.
Suppose
\[
 A|\eta\cdot z'|+|z_n/\delta+q\cdot z'|\le L_2 \mathscr E .
\]
These inequalities hold when $\eta\cdot z'=0$ and $z_n=-\delta q\cdot
z'$, and by \eqref{ASWT29location},
they hold at every branch point in the indicated region with a fixed $L_2$. With constants also depending on
$L_2$, the parameters in \eqref{ASWT29move} satisfy $\gamma_z+|KA_z-1|\le C\mathscr E/A$ and
\begin{equation}\label{MLMSnu}
 |N_z-N|\le C\delta \mathscr E,\qquad
 |n_z-e_n-\delta(q+\mu\sqrt r A\eta)|\le C\delta \mathscr E ,
\end{equation}
\begin{equation}\label{MLMSxi}
 |T_z-T|\le C\mathscr E/A,\qquad
 |\delta_{r,z}A_z T_z/\sqrt r-\delta A T|
                  \le C\delta \mathscr E .
\end{equation}
Indeed $|z_n|=O(\delta)$, and
\eqref{ASWT29interior} gives \eqref{RAFA3} with
$E_z\le C\mathscr E$. Apply \eqref{RotOfXi} with the factor
$\sqrt r$ from \eqref{RAFA2}. The bounds persist
for any best joint fit by \eqref{ASWT29best}.
For this choice of parameters the normalized error controls both the
phasewise $H^1$ error and the projected gradient.

With the value bound on all of $B_1$ one may instead take $r=1/2$
on $|z|\le1/2-\kappa$, for any fixed $\kappa>0$,
at the expense of constants and thresholds depending
on $\kappa$. If the $H^1$ bound holds on both phases throughout $B_1$, the graphs
extend to a neighborhood of the closed base disk, and $\rho+\Delta+\delta\le C \mathscr E$ in
\eqref{Ass1Prop32}--\eqref{eq:buffered-refit-hypothesis},
$r=1/2$ works all the way to $|z|=1/2$ under the same
location condition, by direct restriction.
In particular Proposition~\ref{FlatnessImprovmentBranch} gives this bound, including
the error due to the graphs.
For $q=-\mu A\eta$ the minimizing normal increment is
$\delta\mu(\sqrt r-1)A\eta+O(\delta \mathscr E)$, which explains
why the corrected normal is used. The center selected by the projection may still lie outside
$\Gamma^*_U$.

\par}

{\paragraph{2. Existence in fixed columns.}

On compact subdisks of $B'_L$ the two heights are
$O(\delta)$, with the same bound for the slopes, by
\eqref{ASWT29interior}. Write
\[
 G\coloneqq \{x':f^+(x')>f^-(x')\}.
\]
Locally in these charts,
\begin{equation}\label{ASWT30trace}
 \Gamma^*_U=\{(x',f^+(x')):x'\in\partial G\},
\end{equation}
where the boundary is relative to the open base.
Indeed the two-phase set consists precisely of the
common graph over the closed equality set. The one-phase
points are the two separated graphs over $G$.
Taking the relative closures in the boundary strata
\eqref{eq:boundary-strata} proves \eqref{ASWT30trace}.

Uniformly on $|x'|\le 3L/4$, for sufficiently small
$\epsilon$, we have
\begin{equation}\label{ASWT30sides}
 \begin{split}
 \eta\cdot x'\ge L/8&\ \Longrightarrow\ x'\in G,\\
 \eta\cdot x'\le-L/8&\ \Longrightarrow\
                 x'\in\operatorname{int}(G^c).
 \end{split}
\end{equation}
To verify the signs use the compactness in the first
part of the proof of \eqref{ASWT29location} on this
strictly interior disk. The fields
$(v^\sigma\circ G_\sigma-\beta_\sigma q\cdot x')/A$
approach $m^\sigma_\eta$ in $C^1$ up to the base
as $\epsilon\to0$, uniformly after aligning $\eta$.
That argument uses only the tilted comparison and
the assumed bounds, before any choice of a branch point.
Write these fields as $H^\sigma$. For a fixed $c_L>0$,
their limiting traces and derivatives give
\[
 \begin{aligned}
 \eta\cdot x'\ge L/8&:\quad
 \frac{TH^+}{\beta_+}-\frac{TH^-}{\beta_-}
       =-\frac{f^+-f^-}{\delta A}\le-c_L,\\
 \eta\cdot x'\le-L/8&:\quad \partial_nH^+\ge c_L.
 \end{aligned}
\]
At a separated upper point, the critical slope and the
$O(\delta)$ graph tilt instead give
$|\partial_nH^+|\le C\delta/A\le C\epsilon<c_L$.
Continuity gives the same exclusion on a neighborhood, proving
both assertions also for arbitrarily small amplitudes.

For $|y|<5L/8$ the segment $y+h\eta$, $|h|\le L/8$,
lies in $B'_{3L/4}$. It joins the two strict regimes,
so it meets $\partial G$. The heights there have
absolute value less than $L/8$. Thus every column contains a branch point of $U$. We have yet to prove
uniqueness. This construction needs no identification
of a shifted comparison center with an upper graph point.

For use throughout the proof let
$\mathcal B=\Gamma^*_U\cap B_{3L/4}$, which contains
all the branch points in the indicated columns.
For $p\in\mathcal B$,
\begin{equation}\label{ASWT30strip}
 |\eta\cdot p|\le C\epsilon,\qquad
 |N\cdot p|\le C\delta \mathscr E,\qquad N=\widehat{e_n+\delta q}.
\end{equation}
The qualitative part of \eqref{ASWT29location} applies
on $B_{3L/4}$ by compact interior comparison, as above.
Use the same projected point $y$ as in its proof,
with the fixed radius $L/8$. The horizontal
projection has length at most $3L/4$, the lift is
$O(\delta)$ and $3L/4+L/8<L$. Thus
\eqref{ASWT29interior} and \eqref{ASWT29move} apply
with a fixed margin. We have $|p-y|=o(1)$ as $\epsilon\to0$. All subsequent iterations
take place on the original inner balls of that proof.
In particular \eqref{ASWT29round}--\eqref{ASWT29frame}
and the two projection sums apply with only fixed
changes to the constants, giving \eqref{ASWT30strip}.

Now use \eqref{RAFA2} at $p$ itself with $R_*=L/8$.
The two translation costs in \eqref{RAFA3} are
$O(\mathscr E)$ by \eqref{ASWT30strip}. The estimates of Step 1
therefore hold at every $p\in\mathcal B$ with this
radius. In particular
\begin{equation}\label{UImpInTHM}
 \begin{split}
 \delta_{R_*,p}&\asymp\delta A\sqrt{R_*},\qquad
 \gamma_{R_*,p}+\delta_{R_*,p}\le C\epsilon,\\
 |N_{R_*,p}-N|&\le C\delta \mathscr E,\qquad
 |T_{R_*,p}-T|\le C\epsilon .
 \end{split}
\end{equation}
Here and below $\gamma_{R,p}$ denotes an available
bound including $|K A_{R,p}-1|$ and the phasewise $H^1$ error for the chosen parameters. It need not be the least error.
We use \eqref{ASWT29axes} in the original axes at
all radii. The initial corrected direction there is $T$.
\par}

%% file: figures/08_branch_normals.tex
\begin{figure}[htbp]
\centering
\begin{tikzpicture}[asw,x=1.20cm,y=1.02cm]
\coordinate (front) at (.265984,-.29312);
\coordinate (back) at (-.62,1.18);
\coordinate (p) at (0,0);
\def\toBack{.. controls +(-.388256,.37488) and +(.2024,-.6072)
               .. ++(-.885984,1.47312)}
\def\toFront{.. controls +(.2024,-.6072) and +(-.388256,.37488)
                .. ++(.885984,-1.47312)}
\def\commonToSeam{.. controls +(.85,-.44) and +(-.85,0) .. ++(2.55,-.66)}
\def\seamToCommon{.. controls +(-.85,0) and +(.85,-.44) .. ++(-2.55,.66)}
\def\upperOut{.. controls +(0,0) and +(-1.90,-1.55) .. ++(2.85,1.55)}
\def\upperIn{.. controls +(-1.90,-1.55) and +(0,0) .. ++(-2.85,-1.55)}
\def\lowerOut{.. controls +(0,0) and +(-1.90,1.55) .. ++(2.85,-1.55)}
\def\lowerIn{.. controls +(-1.90,1.55) and +(0,0) .. ++(-2.85,1.55)}

\path[fill=aswRed!18,draw=aswRed,line width=.85pt]
  (front) \lowerOut \toBack \lowerIn \toFront -- cycle;
\draw[aswRed!65,line width=.35pt] (-.3186,.4815) \lowerOut;
\path[fill=aswBlue!21,draw=aswBlue,line width=.90pt]
  (-2.284016,.36688) \commonToSeam \upperOut \toBack
  \upperIn \seamToCommon \toFront -- cycle;

\draw[aswBlue!65,line width=.35pt] (-2.8686,1.1415) \commonToSeam \upperOut;

\draw[aswInk,line width=.85pt,dash pattern=on 2.4pt off 2.2pt]
   (front) \toBack;
\draw[->,aswInk,line width=.95pt] (p)--(0,2.36) node[above=2pt] {$\nu(p)$};
\draw[->,aswInk,line width=.95pt] (p)--(3.43,0) node[right=2pt] {$\tau(p)$};
\fill[aswInk] (p) circle (1.7pt);

\node (shared) at (-3.28,-.35) {$\Gamma_u''$};
\draw[aswInk!75,thin] (shared.north east)--(-2.54,.02)--(-1.90,.41);
\node[anchor=east] (point) at (-.28,-.80) {$p\in\Gamma_u^*$};
\draw[aswInk!75,thin] (point.north east)--(-.06,-.12);
\node[anchor=west,text=aswBlue] (up) at (3.33,2.38) {$\Gamma_u^+$};
\draw[aswBlue,thin] (up.west)--(3.11,2.38)--(2.4694,2.1495);
\node[anchor=west,text=aswRed] (down) at (3.33,-1.35) {$\Gamma_u^-$};
\draw[aswRed,thin] (down.west)--(3.19,-1.35)--(2.8114,-1.5005);
\end{tikzpicture}
\caption{The phase boundaries near a branch point in dimension three.
The positive phase boundary $\Gamma_u^+$ is blue. On $\Gamma_u''$ it
coincides with $\Gamma_u^-$. The dashed curve represents the branch
set $\Gamma_u^*$. On the side where the phases separate, the negative
phase boundary is shown in red.
At $p$, $\nu(p)$ is the common upward normal and $\tau(p)$ is the conormal
in the common tangent plane pointing toward the opening.
See Theorem~\ref{regularityofthesingularsettheorem}.}
\label{fig:branch-normals}
\end{figure}
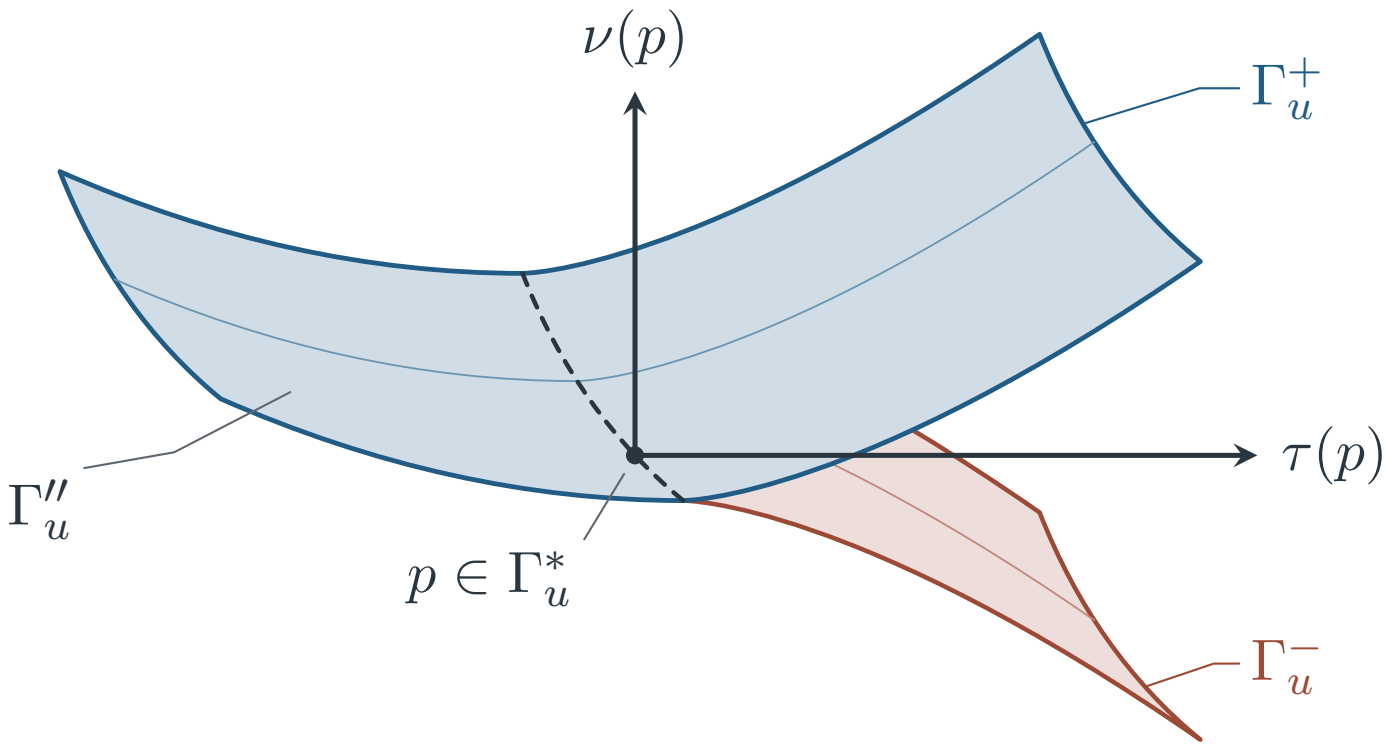

%% file: sections/10_all_radii.tex
{\paragraph{3. Limits at all radii.}

Fix $p\in\mathcal B$ and abbreviate the subscript
$(R,p)$ to $R$. Write $D_0\coloneqq \delta A$, so that
$D_0\epsilon=\delta \mathscr E$. Apply Corollary
\ref{ASWT29anchored} successively from
\eqref{UImpInTHM} at a fixed ratio $\ell$ chosen
using an intermediate exponent $\alpha<\theta<1/2$ as in \eqref{ASWT28rec}.
For $R=R_*\ell^j$, $j\ge0$, we obtain
\begin{equation}\label{kSeqIsCauchy}
 \begin{split}
 \delta_R&\asymp D_0\sqrt R,\qquad
 \gamma_R+\delta_R\le C\epsilon R^\alpha,\\
 |N_{\ell R}-N_R|&\le C\delta \mathscr E\,R^{1/2+\alpha},\\
 |T_{\ell R}-T_R|&\le C\epsilon R^\alpha .
 \end{split}
\end{equation}
Indeed after \eqref{UImpInTHM} the amplitude is in
$[1/(2K),2/K]$, the first two recurrences are
\eqref{ASWT28rec} and \eqref{ASWT28product}, and
$\delta_R(\gamma_R+\delta_R)\le C\delta \mathscr E\,R^{1/2+\alpha}$.
The bound $D_0\le C\epsilon$ follows from \eqref{ASWT28bound}.
The choice $\theta>\alpha$ ensures that $j\ell^{j\theta}\le C\ell^{j\alpha}$
in the iterated error estimate. In particular for $R_i=R_*\ell^i$,
\[
 \frac{\delta_{R_j}}{\sqrt{R_j}}
   =\frac{\delta_{R_*}}{\sqrt{R_*}}\prod_{i<j}(1+t_i),
 \qquad |t_i|\le C_\ell\epsilon R_i^\alpha\le 1/2 .
\]
The logarithms are absolutely summable by
$|\log(1+t_i)|\le2|t_i|$, so the limiting product is positive.

Put $\mathcal C_R\coloneqq \delta_R A_R/\sqrt R$ in this calculation,
where $A_R$ is the normalized amplitude. By
\eqref{ASWT29decay},
$|\mathcal C_{\ell R}-\mathcal C_R|\le C\delta \mathscr E\,R^\alpha$.
Thus there are orthogonal unit limits $\nu(p),\tau(p)$
and a positive $\mathcal C(p)\asymp D_0$ with
\begin{equation}\label{eq:limit-normal-rate}
 |N_R-\nu(p)|\le C\delta \mathscr E\,R^{1/2+\alpha},
\end{equation}
\begin{equation}\label{eq:limit-conormal-rate}
 |T_R-\tau(p)|+D_0^{-1}|\mathcal C_R-\mathcal C(p)|
                       \le C\epsilon R^\alpha .
\end{equation}
Indeed, for $R=R_*\ell^j$ and $\zeta>0$,
\[
 \sum_{i=j}^\infty(R_*\ell^i)^\zeta
       =\frac{R^\zeta}{1-\ell^\zeta}.
\]
Use $\zeta=\alpha$ and $\zeta=1/2+\alpha$; all constants
are uniform on $\mathcal B$.

At each radius $R_*\ell^j$ keep the parameters obtained by iteration at
$p$.
For $\ell<t<1$ use \eqref{ASWT29move} at the
same center in the radius $R$ frame, with $z=0$, $r=t$
and $r_0=\ell$, so both translation costs vanish. The estimates on the two phases give $\rho\le\gamma_R$ and
$\Delta\le C_\ell\delta_R$ on a fixed neighborhood of the closed base disk.
At the first radius, \eqref{ASWT29interior} and \eqref{MLMSnu}
give unweighted $L^2$ gradient error $O(\delta A)$ for the new plane
on $B_{3R_*/2}(p)\subset B_{15L/16}$, after scaling by $R_*$:
the common term $\beta_\sigma q$ cancels and $\mathscr E\le c_\alpha A$.
The weight is bounded. Apply the local proof of
\eqref{eq:sheet-residual-gradient-bound}, continue from the common point and
integrate vertically. At later radii restrict the previous critical
comparison to $B_{2R}(p)$. By \eqref{ASWT29decay} and
\eqref{ASWT29axes}, the plane change is
$O(\delta_{R/\ell})=O_\ell(\delta_R)$. Since the weight is bounded and the ratio of successive radii is fixed,
we obtain the same estimate. The inequality $2\ell<1$ leaves room to
enlarge the disk slightly.

Thus $E_z\le C_\ell(\gamma_R+\delta_R)$ and $A_R$ is bounded
above and away from zero. By \eqref{ASWT29move} and
\eqref{eq:refitted-broken-error}, after reducing the initial threshold,
\[
 \delta_{tR}\asymp_\ell\delta_R>0,\qquad
 A_{tR}=\frac{\delta_R\sqrt t\, A_R}{\delta_{tR}},\qquad
 \gamma_{tR}+\delta_{tR}\le C_\ell\epsilon R^\alpha .
\]
This includes the error in the normalization of the amplitude and the $H^1$ error on
each rescaled phase. After rotation the graphs still extend beyond the closed base disk with
bound $C_\ell\delta_{tR}$.
The transferred coefficient is exactly
$\mathcal C_{tR}=\mathcal C_R$, whereas at $\ell R$ we use
the increment bound above. Both constructions give
$q_{tR}=-\mu A_{tR}\eta_{tR}$ in their fitted axes.
By \eqref{RotOfXi} the changes of $N,T$ at intermediate radii
are bounded by $C_\ell\delta_R(\gamma_R+\delta_R)$ and
$C_\ell\delta_R$, respectively. Since $t\ge\ell$,
\eqref{eq:limit-normal-rate}--\eqref{eq:limit-conormal-rate} hold on
the entire interval $0<R\le R_*$ with these parameters.
In particular
\begin{equation}\label{ThatNUkConve}
 \nu_{R,p}\longrightarrow\nu(p),\qquad
 \delta_{R,p}/\sqrt R\longrightarrow K \mathcal C(p) .
\end{equation}
For the first limit use $|\nu_{R,p}-N_R|\le C\delta_R$.
For the second use $\delta_R/\sqrt R=\mathcal C_R/A_R$
and $KA_R\to1$.
The minimizing normal is unique at these scales.
Since the phase boundaries at $p$ have slope $O(\delta_R)$
in these axes and the two upward normals agree,
$\nu(p)$ is their actual common normal.

We verify that $\tau(p)$ too is intrinsic. For joint
best fits this follows from \eqref{ASWT29best}. For
a pure profile best fit, work in the same minimizing
frame, with parameters $(A_R\eta_R,q_R)$ and model
$m^\sigma_{A_R,\eta_R}\circ F_{R,\sigma}$.
Let $P_1$ be the optimal pure profile minus this model
on the two phases of the rescaled minimizer in $B_1$. On the flat half-balls, reflection
gives zero pairing of the corresponding difference with
$(\beta_\sigma q_R\cdot x')_\sigma$, since
$\beta_+c_+=\beta_-c_-$. On the actual domains its
pairing has absolute value at most
$C\delta_R|\xi-A_R\eta_R|$, where $\xi$ is the pure
best parameter in these axes. Indeed the shear preserves
$x'$ and volume. Only collars of width $C\delta_R$
remain, and on bounded half-balls the value difference
is bounded by $C|\xi-A_R\eta_R|$. This follows by
splitting off the amplitude difference and using the
bounded derivative of $P$ times the smaller amplitude.

The argument by interior means in \eqref{ASWT29best}
gives $|\xi-A_R\eta_R|\le C\|P_1\|_2$. Testing
minimality against the same profile with the affine term omitted gives
\[
 \|P_1\|_2^2\le
 2\gamma_R\|P_1\|_2+C\delta_R|\xi-A_R\eta_R|.
\]
Consequently
\[
 \|P_1\|_2^2\le C(\gamma_R+\delta_R)\|P_1\|_2
 \quad\Longrightarrow\quad
 |\xi-A_R\eta_R|\le C(\gamma_R+\delta_R).
\]
Returning to ambient axes, the projection in
\eqref{ASWT29axes} changes the unit direction by
$O(\delta_R)$. Therefore, writing $\xi_{R,p}^{\rm amb}$
for any value minimizer in those axes,
\begin{equation}\label{ThatXIkConve}
 |K\xi_{R,p}^{\rm amb}-\tau(p)|\le C\epsilon R^\alpha .
\end{equation}
Changing bases within the minimizing plane acts
orthogonally on the entire fitting problem. This proves
uniqueness of the limit, including if the iteration
is restarted on different admissible radii.
The same is true of $\mathcal C(p)$ by \eqref{ThatNUkConve}.
\par}

%% file: sections/10_branch_graph.tex
{\paragraph{4. Two centers in a common frame.}

For all $p,w\in\mathcal B$ put $v\coloneqq w-p$, $d=|v|$.
We claim \eqref{OscOfNuThm}--\eqref{OscOfXiThm}
on this whole set, together with
\begin{equation}\label{eq:branch-secant-bounds}
 \begin{split}
 |\nu(p)\cdot v|&\le C\delta \mathscr E\,d^{3/2+\alpha},\\
 |\tau(p)\cdot v|&\le C\epsilon\,d^{1+\alpha}.
 \end{split}
\end{equation}
We also have
\begin{equation}\label{ASWT30coefficient}
 |\mathcal C(p)-\mathcal C(w)|\le C\delta \mathscr E\,d^\alpha .
\end{equation}
For $d\ge R_*/8$ use \eqref{ASWT30strip} at both
points, \eqref{UImpInTHM} and the sums
\eqref{eq:limit-normal-rate}--\eqref{eq:limit-conormal-rate}.
Indeed, the choice of parameters at $R_*$ and the estimates for
the sums give $|\nu(p)-N|\le C\delta\mathscr E$ and
$|\mathcal C(p)-\delta A|\le C\delta\mathscr E$.
Also $|\tau(p)-\eta|\le C\epsilon$ since $|T-\eta|\le C\delta$.
The same estimates hold at $w$.

For $0<d<R_*/8$ use the radius $R=8d$ at $p$.
Write $O_R$ for its frame in the original axes and
$x=O_R^t v/R$. Then $|x|=1/8$ and this is a branch
point in the unit problem at $p$. Set $\mathscr E_R\coloneqq \gamma_R+\delta_R$.
By \eqref{ASWT29location},
\[
 |\eta_R\cdot x'|\le C \mathscr E_R,\qquad
 |(e_n+\delta_R q_R)\cdot x|\le C\delta_R \mathscr E_R .
\]
The lower bound for $A_R$ was used here.
Projecting $\eta_R$ onto the hyperplane perpendicular to the
corrected normal in these coordinates and normalizing preserves the
first bound up to a constant. Indeed, the second inequality bounds
the scalar product of $x$ with the removed component by
$C\delta_R\mathscr E_R$, and the projected vector has length
bounded away from zero. Multiply by $R$
and use \eqref{eq:limit-normal-rate}--\eqref{eq:limit-conormal-rate}.
This proves \eqref{eq:branch-secant-bounds}.

Apply Step 1 with $L=1/2$ in this unit
problem at $x$, using $r=1/8$. The physical center
is now $w$, the radius $R/8$ and the frame is $O_R$
composed with the rotation to the local minimizing direction. Use hats for these
new data in ambient axes. Equations
\eqref{MLMSnu}--\eqref{MLMSxi} give
\begin{equation}\label{eq:comparison-of-branch-frames}
 \begin{split}
 |\widehat N-N_R|&\le C\delta_R \mathscr E_R,\qquad
 |\widehat T-T_R|\le C \mathscr E_R,\\
 |\widehat{\mathcal C}-\mathcal C_R|&\le C\delta_R \mathscr E_R/\sqrt R .
 \end{split}
\end{equation}
Here $\widehat{\mathcal C}$ uses the physical radius $R/8$.
The new amplitude satisfies $|K\widehat A-1|\le C\mathscr E_R$,
the new error is at most $C\mathscr E_R$ and the new excess
is comparable to $\delta_R$. At this same physical
point $w$ repeat the concentric summation of Step 3
from these data. The distances from the hatted
parameters to their respective limits have the same
bounds as the right sides of \eqref{eq:comparison-of-branch-frames}.
For example the normal sum is bounded by
$C\widehat\delta(\widehat\gamma+\widehat\delta)$.
The limits are the ones already identified at $w$
by \eqref{ThatNUkConve} and \eqref{ThatXIkConve}.
Using the corresponding estimates at $p$ proves
\eqref{OscOfNuThm}, \eqref{OscOfXiThm} and
\eqref{ASWT30coefficient}. At $d=0$ the conclusions
are immediate. This argument compares the two vectors
themselves, including their orientations.
\par}

{\paragraph{5. Projection, coverage and tangency.}

By \eqref{eq:branch-secant-bounds} and the estimates for $|\tau(p)-\eta|$ and $|\nu(p)-N|$ in Step~4, using $|N-e_n|\le C\delta$,
\[
 |\eta\cdot v|\le C\epsilon |v|,\qquad
 |e_n\cdot v|\le C\delta |v| .
\]
For the orthogonal projection $\pi_Y$ to $Y$, small $\epsilon$
therefore gives
\[
 |\pi_Yv|^2=|v|^2-|\eta\cdot v|^2-|e_n\cdot v|^2
 \ge(1-C\epsilon^2-C\delta^2)|v|^2\ge\tfrac14|v|^2.
\]
This proves injectivity on the entire set, including points on distinct components. Step 2 gives the point $p(y)$ on every
column and guarantees that it lies in $\mathcal B$.
Each $p\in\Gamma^*_U\cap B_{L/2}$ projects into $D_Y$
and must coincide with the constructed point over that
projection. The reverse inclusion in \eqref{ASWT30graph}
holds by construction. The estimates also show that
$a,b$ are Lipschitz with constants $C\epsilon,C\delta$.
Their absolute values have the same respective bounds
by \eqref{ASWT30strip} and the heights of the phase boundaries.

On every column, each point of $\partial G$ on the
given interval lifts to a branch point in $\mathcal B$.
Thus there is precisely one such coordinate. By
\eqref{ASWT30sides}, openness of $G$ and connectedness
on either side, all points to its right are in $G$
and all points to its left in the interior of its
complement. Thus, on the column over $y$, the graphs coincide for $h\le a(y)$
and are separated for $h>a(y)$. If $n=2$,
$Y=\{0\}$ and the point thus obtained belongs to
$B_{L/2}$ by the column bounds.

Let $E=\operatorname{span}\{\eta,e_n\}$. Define the
two-row map $M_p v=(\tau(p)\cdot v,\nu(p)\cdot v)$
and let $J_p=M_p|_E$ in the ordered basis $(\eta,e_n)$.
This matrix differs from the identity by $O(\epsilon)$
and is uniformly invertible. For $p=p(y)$ and
$w=p(y+h)$ we have $|w-p|\le2|h|$. Thus
\eqref{eq:branch-secant-bounds} yields
\begin{equation}\label{ASWT30derivative}
 \binom{a(y+h)-a(y)}{b(y+h)-b(y)}
       =-J_p^{-1}M_p h+O(\epsilon |h|^{1+\alpha}).
\end{equation}
In particular the derivatives exist. The two normal estimates and
\[
 J_p^{-1}-J_w^{-1}=J_p^{-1}(J_w-J_p)J_w^{-1},
 \qquad \|J_p^{-1}-J_w^{-1}\|\le C\epsilon|p-w|^\alpha
\]
give $[Da]_{C^\alpha}+[Db]_{C^\alpha}\le C\epsilon$.
For the better bound on $b$ use
the second row,
\[
 Db(y)h=-\frac{\nu(p)\cdot h+
               (\nu(p)\cdot\eta)Da(y)h}{\nu(p)\cdot e_n}.
\]
The tangential components of $\nu(p)$ are $O(\delta)$
and its seminorm of exponent $\alpha$ is $O(\delta \mathscr E)$.
Together with the first-row estimate this gives
$[Db]_{C^\alpha}\le C\delta$. Formula
\eqref{ASWT30derivative} identifies the tangent space
as $\ker M_p$ by dimension. The unit vector $\tau(p)$
is perpendicular to the common upward normal and has
positive component along the increasing column tangent
$\eta+(\partial_\eta f^+)e_n$, by its closeness to
$\eta$ and the slope bound. Thus its sign is the one
pointing toward the gap. This proves Theorem
\ref{regularityofthesingularsettheorem}.\qed
\par}

%% file: sections/11_one_limit_and_examples.tex
\section{Regular branch points and examples}\label{sec:one-limit}

To apply Theorem~\ref{thm:intro-branch} we need a relative
error bound for the minimizer at one scale. We first show how
to obtain this bound from the weighted difference of a single
limiting pair. We then prove that every sequence of radii gives
the same limit. The examples distinguish the roles of the
normalizing minimum, the center of the ball and the size of the
error relative to the amplitude.

\subsection{A criterion from one limiting pair}
{
\begin{corollary}\label{ASWT30sequence}
Let $u$ minimize \eqref{eq:energy} near an interior point
$z$, and $r_j\searrow0$. After a fixed rotation
assume
\[
 u_{r_j,z}\longrightarrow
 \mathcal T(x_n)=\beta_+ x_n^+-\beta_- x_n^-
 \quad\text{in } L^2(B_1).
\]
Assume $\delta_j=\delta_{r_j,z}>0$. Let $O_j$ rotate $e_n$ to the
minimizing direction $\nu_{r_j,z}$ through the smallest angle, as in
Theorem~\ref{thm:intro-one-limit}.
Suppose the normalized signed residuals
\[
 v_j^\pm(x)=
 \big(u_{r_j,z}(O_j x)-\beta_\pm x_n\big)/\delta_j
\]
on their respective phases have limits $v_0^\pm$
in distributions on the open half-balls, where each residual is extended by zero outside its phase. Put
$H\coloneqq \lambda_-v_0^+-\lambda_+\mathcal Rv_0^-$, with
$\mathcal R$ as in \eqref{eq:half-ball-reflection}.
For some $A>0$ and tangential unit vector $\eta$
assume
\begin{equation}\label{V0ZSatisfiesAssump}
 [H-A P(\eta\cdot x',x_n)]_{1/2}
                         <c_* A(1/2)^{3/2} .
\end{equation}
Here $c_*>0$ depends only on the dimension and the
weights. Then $z$ is a branch point. In a neighborhood
of $z$ the branch set equals a graph of codimension
two, locally $C^{1,\alpha}$ for every $0<\alpha<1/2$.
With $\tau=\tau(z)$ from Theorem
\ref{regularityofthesingularsettheorem} in these axes,
the whole limiting pair is
\begin{equation}\label{V0ZSatisfiesAssump2}
 \begin{split}
 v_0^\pm(x)&=m^\pm_{\tau/K}(x)
                   -\beta_\pm(\mu/K)\tau\cdot x',\\
 B_\tau\nabla v_0^\pm&=0 .
 \end{split}
\end{equation}
At every sufficiently small radius $r$ the minimum in
\eqref{DefOfNUrz} is $\delta_{r,z}^2>0$. Use the divisor
$\delta_{r,z}$ and the rotation through the smallest angle from $e_n$ to the unique
minimizing direction $\nu_{r,z}$ at that radius.
Extend each residual and its gradient by zero outside its phase. In these frames both converge in $L^2(B_1)$ as $r\searrow0$
through all radii to the corresponding fields of the pair
in \eqref{V0ZSatisfiesAssump2}.
The hypothesis \eqref{V0ZSatisfiesAssump} involves only values of $H$.
The vanishing of the transverse derivatives is a conclusion.
\end{corollary}

\textsl{Proof.}

By Proposition \ref{LipProp}, the rescalings have
a common Lipschitz bound since $u$ is fixed.
The first limit implies $u(z)=0$ and uniform convergence
on the unit ball by equicontinuity. Both signs occur
arbitrarily near $z$, so $z\in\Gamma''_u$.
The convergence of gradients on compact subsets of
the two open half-balls follows by harmonicity.
The common bound and dominated convergence give
\[
 \delta_j^2\le\sum_{\sigma=\pm}\int_{B_1\cap\Omega_{u_{r_j,z}}^\sigma}
 |u_{r_j,z}|\,|\nabla u_{r_j,z}-\beta_\sigma e_n|^2
 \longrightarrow0.
\]
The vector determining the minimizing direction tends to $W_0e_n$, hence $O_j\to I$.
In the fitted frames the two intercepts are zero.
Fix $0<R<1$. As in the proof of \eqref{ASWT28defect},
use \eqref{eq:sheet-residual-gradient-bound} on balls of radius
$h=(1-R)/8$ centered in $B_{(1+R)/2}$ with tolerance
$h^{-(n+1)/2}\delta_j$. Continuation from zero gives
graphs of $C^{1,1/4}$ norm $O_R(\delta_j)$ on a slightly
larger disk than $B'_R$. By vertical integration the fields
$V_j^\pm\coloneqq v_j^\pm\circ G_{j,\pm}$ are bounded in
$C^{1,1/4}(\overline{B_R^\pm})$. They converge there in
$C^1$ to $v_0^\pm$, since the shears tend to the identity
and the distributional limits identify every subsequential
limit off the base. Both limiting traces vanish at zero.

The order \eqref{ASWT27cone} passes to the limit.
In \eqref{ASWT27pressure} the remainder is $O_R(\delta_j)$
and the conormals tend uniformly to the vertical derivatives.
Thus $m=\beta_+\partial_n v_0^+=\beta_-\partial_n v_0^-\ge0$
on $B'_R$, and $m=0$ at strict inequality by trace convergence.
The limits are harmonic in the open half-balls. For any
$H^1$ pair increment $\varphi$ with zero spherical traces
preserving the order, the base cutoff in \eqref{eq:chart-green-identity}
therefore gives
\[
 \sum_{\sigma=\pm}\int_{B_R^\sigma}
      \nabla v_0^\sigma\cdot\nabla\varphi^\sigma
 =\int_{B'_R}m\left(\frac{T\varphi^-}{\beta_-}
                   -\frac{T\varphi^+}{\beta_+}\right)\ge0 .
\]
The sign follows from equality of the scaled traces where
$m>0$. Hence on every such pair of half-balls the limit
minimizes \eqref{twophasethin} with its own spherical data.
Fix now $1/2<R<1$, say $R=3/4$, and use
\eqref{ASWT23inverse}--\eqref{Thinagain} there. Denote the
common even harmonic field by $N_{\rm h}$.

Rescale $H$ to the unit half-ball by writing
$h(x)=H(x/2)/(A(1/2)^{3/2})$ and take $\eta=e_1$
in thin coordinates. Then $[h-P]_1<c_*$.
Use the strict assertions of Lemma \ref{ASWT24strip}.
We have $Th(e_1/4)<0$, so $TH(e_1/8)<0$.
By convergence and \eqref{ASWT27cone} the physical
phase boundaries above $e_1/8$ in the unit frame are separated
for large $j$. Their
one-phase points approach $z$, so contact at $z$
gives $z\in\Gamma^*_u$. In particular the actual
slopes at $z$ are both critical, as in the proof
of \eqref{ASWT29location}. By \eqref{NormalOfTheFB},
\[
 \partial_n V_j^\sigma(0)
 =\frac{\beta_\sigma}{\delta_j}
       \left((1+|\nabla'f_j^\sigma(0)|^2)^{-1/2}-1\right)
 =O(\delta_j).
\]
Consequently $h(0)=\partial_n h(0)=0$.

Apply Corollary \ref{ASWT24graph} at exponent $1/4$
to the scalar function $h$. Denote the point of the scalar free boundary on the central column by $d e_1$, $|d|\le Cc_*$.
Since the negative trace lies to its right, $d\ge0$.
If $d>0$, take $c_*$ small enough for $2d\le1/16$.
At this point of the scalar free boundary \eqref{ASWT24tangent}
gives an amplitude $1+O(c_*)$ and a direction
$e_1+O(c_*)$. At scale $2d$, after normalization
and rotation, the error is at most $Cc_*(2d)^{1/4}$.
The image of zero is at distance $1/2$ with coordinate in the direction of separation at most $-1/4$. The strict derivative
conclusion of Lemma \ref{ASWT24strip} there contradicts
$\partial_n h(0)=0$. This proves $0\in\Gamma(h)$.
All scalar thresholds here use only exponent $1/4$.
\par}

{At zero, \eqref{ASWT24tangent} rescaled back gives
$A'>0$, $\eta'$ unit, with $A'\asymp A$ and
\[
 [H-A'P(\eta'\cdot x',x_n)]_t
                      \le C A t^{3/2+1/4}
\]
for $0<t\le1/32$. As $N_{\rm h}(0)=0$
and $N_{\rm h}$ is even harmonic, write
$N_{\rm h}=\sqrt2 D_\lambda q'\cdot x'+O(C_v |x|^2)$
on $B_{R/2}$, where $D_\lambda=\lambda_+^2+\lambda_-^2$.
The interior bounds above control $[H]_{1/2}$ and
$[N_{\rm h}]_{1/2}$. Since $c_*<\tfrac12[P]_1$, the scalar test
bounds $A$ by homogeneity and the triangle inequality.
Interior harmonic estimates bound $|q'|$ and $C_v$.
Thus one fixed $L$ bounds $|q'|+\sqrt t A'$ independently
of $t,j$. Take $2t\le1/32<R$. By \eqref{ASWT23inverse},
for the pair
$E^\sigma=v_0^\sigma-m^\sigma_{A',\eta'}
                  -\beta_\sigma q'\cdot x'$
we have $[E]_{2t}\le CA(2t)^{7/4}+C_v(2t)^2$.
Both $v_0$ and the model with the common linear term $\beta_\sigma
q'\cdot x'$ solve the flat problem by \eqref{ASWT23model}.
Restriction and \eqref{W12L2Est} with ratio $1/2$ give
\begin{equation}\label{ASWT30pair}
 t^{-1}[E]_t+[\nabla E]_t
                    \le C A t^{1/2+1/4}+C_v t .
\end{equation}
Now rescale at radius $tr_j$, keeping the rotation $O_j$ and dividing by
$\delta_j$. The resulting residual on the unit ball is $v_j^\sigma(tx)/t$.
For fixed $t$ the hypotheses
\eqref{Ass1Prop32}--\eqref{eq:buffered-refit-hypothesis}
hold there with $\Delta=O_t(\delta_j)$, amplitude
$\sqrt t A'$, slope $q'$ and
\[
 \rho\le C A t^{1/2+1/4}+C_v t+o_{j,t}(1),
\]
where the last term tends to zero as $j\to\infty$
at fixed $t$. Indeed the new graphs $f_j^\sigma(tx')/t$
are defined on a larger disk, say $|x'|<3/2$. Their shears
$F_{j,\sigma}(tx)/t$ take both phases in the unit ball into
$B_{3/2}^\sigma$ for large $j$ and tend to the identity
in $C^1$. There $V_j^\sigma(ty)/t$ converges in $C^1$
to $v_0^\sigma(ty)/t$ by convergence on $B_{2t}^\sigma$.
The flat comparison error is $E^\sigma(ty)/t$, since
the profile is $3/2$-homogeneous and the tilt linear.
The chain rule and convergence of the image indicators
give the asserted bound in the phasewise $H^1$ norm on the entire new ball
by \eqref{ASWT30pair}.
For this fixed limiting pair and any prescribed $\varepsilon>0$,
choose in order
\[
 \begin{aligned}
 &t:\quad C(A/A')t^{1/4}+(C_v/A')\sqrt t<\varepsilon/2,\\
 &j\ge j_0(t):\quad
 \frac{o_{j,t}(1)+\Delta+\delta_j}{\sqrt t A'}<\varepsilon/2.
 \end{aligned}
\]
Thus $(\rho+\Delta+\delta_j)/(\sqrt t A')<\varepsilon$.
For sufficiently small $\varepsilon$, Proposition
\ref{ShiftingBallCor} gives a positive new minimum
$\delta_*\asymp\delta_j\sqrt t A'$ and parameters satisfying the hypotheses of $\mathcal N_*$ with error $O(\varepsilon)$
and $KA_*=1+O(\varepsilon)$. We may take $j$ still
larger to make $\delta_*$ small. The point remains
$z$, and the new frame is the composition of $O_j$ with the rotation to the new
minimizing direction. Apply Theorem
\ref{regularityofthesingularsettheorem} first with
$\alpha=1/4$.

All graph points in a smaller neighborhood have
normalized errors tending uniformly to zero by
\eqref{kSeqIsCauchy}. At each of them we may thus
restart with any fixed exponent below $1/2$.
The resulting graphs describe the same set. Projection
to the original base is invertible on their tangent
spaces by \eqref{ASWT30derivative}. The inverse function
theorem gives the same local regularity in that base
(the derivative of the inverse is the inverse derivative
matrix). This gives all the asserted local exponents
in one neighborhood.

The limiting upward normal at $z$ is $e_n$ by the
first blow-up and \eqref{ThatNUkConve}. In Step 3
of the proof of Theorem \ref{regularityofthesingularsettheorem},
use the parameters obtained by iteration at $z$ at the discrete radii
$R_i=R_0\ell^i$ with $R_0$ the first physical radius there.
Their minima stay positive since the factors in
\eqref{ASWT28product} have absolutely summable logarithms.
For $R=\theta R_i$, $\ell<\theta<1$, use
\eqref{ASWT29move} at zero translation. Thus
\eqref{kSeqIsCauchy} and the intervening estimates
show that the $H^1$ errors on both phases tend to zero through all radii.
For each $R$, let $O_R$ be the rotation of smallest angle taking
$e_n$ to $\nu_{R,z}$. In these coordinates the parameters satisfy
\[
 A_R\to 1/K,\qquad \eta_R\to\tau,\qquad
 q_R=-\mu A_R\eta_R .
\]
Indeed, the error bounds $|KA_R-1|$. A tangential orthogonal change
of axes preserves both the identity for $q_R$ and the phasewise
$H^1$ norm. By \eqref{ASWT29axes},
$|O_R\eta_R-T_R|\le C\delta_{R,z}$. Since $O_R\to I$ and
$T_R\to\tau$ by \eqref{eq:limit-conormal-rate}, we obtain
$\eta_R\to\tau$. The graph functions tend to
zero in $C^1$, hence the phase indicators converge almost
everywhere and the shears tend to the identity. The models
and their phasewise derivatives are uniformly bounded.
Write $v_*^\sigma$ for the right side of the first line
of \eqref{V0ZSatisfiesAssump2}. Dominated convergence for
the models and the convergence of the two phasewise errors to zero give
\[
 \begin{split}
 \chi_{\Omega_R^\sigma}v_R^\sigma
   &\longrightarrow\chi_{B_1^\sigma}v_*^\sigma,\\
 \chi_{\Omega_R^\sigma}\nabla v_R^\sigma
   &\longrightarrow\chi_{B_1^\sigma}\nabla v_*^\sigma
 \end{split}
 \qquad\hbox{strongly in }L^2(B_1),
\]
where $\Omega_R^\sigma$ is the phase of sign $\sigma$ in these coordinates
and each gradient is taken before extension. Along $r_j$
the distributional limits give $v_0^\sigma=v_*^\sigma$.
Both terms depend only on $\tau\cdot x'$ and $x_n$,
proving also the second line of \eqref{V0ZSatisfiesAssump2}.
For equal weights the limiting pair consists of the homogeneous profile
alone.
For unequal weights the extra common term is nonzero and
orthogonal to every pure profile on the reflected pair
since $\beta_+c_+=\beta_-c_-$.
Thus for unequal weights the homogeneous profile alone cannot represent
the limit in the minimizing coordinates. Both phase coefficients and
the indicated sign of the lower component are essential.
\qed
\par}

\input{sections/11_weight_dependence}

\input{sections/11_model_examples}

\input{sections/11_isolated_contact}

\input{sections/11_fit_limits}

%% file: sections/11_weight_dependence.tex
\subsection{Dependence of the graph radius on the weights}

For a planar example with a branch point and equal weights,
see David, Engelstein, Smit Vega Garcia and Toro
\cite[Theorem~1.2]{DESGT}. Here we need a sequence with a
prescribed harmonic limit as the weights vanish. To prove the
existence of a branch point near the origin, we adapt the second
variation argument underlying the one-phase stability inequality of
Caffarelli, Jerison and Kenig \cite[main lemma]{CJK}, stated in
\cite[Section~2.3, (2.4)]{JS}. We compute the two energy variations
directly, since the perturbations also affect the two-phase set.
\begin{example}[No radius uniform in the Bernoulli weights]
\label{ex:weight-dependent-radius}
In dimension two there are minimizers $w_j$ on $B_1$ with equal positive
weights $\lambda_{+,j}=\lambda_{-,j}=\lambda_j\searrow0$,
after passage to a subsequence, such that
\[
 \begin{gathered}
 \|w_j\|_{L^2(B_1)}=1,\qquad
 0\in\Gamma_{w_j}^*,\\
 w_j\longrightarrow \sqrt{8/\pi}\,
       \operatorname{Re}(x_1+i x_2)^3
 \quad\hbox{locally uniformly in }B_1.
 \end{gathered}
\]
Fix $0<R<1$ and $\sigma\in\{+,-\}$. For all sufficiently
large $j$, the set $\Gamma_{w_j}^\sigma\cap B_R$ cannot be
contained in the graph of a function over any line, even if the
line is chosen separately for each $j$.
In particular the radius in
Corollary~\ref{branch-point-regularity} cannot be independent of
the weights, even when their ratio and the norm of the minimizer
are both fixed at one.
\end{example}

\begin{proof}
Write $P_3(x)\coloneqq \operatorname{Re}(x_1+i x_2)^3$. For $0<k<1$
choose, by Lemma~\ref{lem:existence}, a minimizer $u_k$ with trace
$P_3$ on $\partial B_1$ for
\[
 J_k(v)=\int_{B_1}\left(\frac12|\nabla v|^2
                             +k^2\chi_{\{v\ne0\}}\right).
\]
All subsequent comparisons have this same boundary trace.

\smallskip\noindent\emph{Convergence to the harmonic cubic and size of the zero set.}
Since $P_3$ is harmonic and $u_k-P_3\in W^{1,2}_0(B_1)$,
\[
 \int_{B_1}|\nabla u_k|^2
   =\int_{B_1}|\nabla P_3|^2
                     +\int_{B_1}|\nabla(u_k-P_3)|^2.
\]
The zero set of $P_3$ is the union of three lines and has zero
area. Comparison with $P_3$, and the identity
$\nabla u_k=0$ almost everywhere on $Z_k=\{u_k=0\}$, therefore
give exactly
\begin{equation}\label{ASWT26saddle}
 \int_{Z_k}9|x|^4
 \le\int_{B_1}|\nabla(u_k-P_3)|^2
 \le 2k^2|Z_k|.
\end{equation}
Since $|\nabla P_3|^2=9|x|^4$, Poincar\'e and
Proposition~\ref{LipProp} give
\[
 \|u_k-P_3\|_{W^{1,2}(B_1)}\le Ck,\qquad
 \sup_k\|u_k\|_{C^{0,1}(B_R)}<\infty\quad(R<1).
\]
The weight ratio is fixed. Equicontinuity therefore also gives
$u_k\to P_3$ locally uniformly.

For each $k$ one has $|Z_k|>0$. Otherwise
\eqref{ASWT26saddle} and the trace condition give $u_k=P_3$.
Choose $r>0$ with $r^2\le\varepsilon_2 k$ in
\eqref{ASWclearing}. Since $\sup_{B_r}P_3^+\le r^3$, the nondegeneracy estimate would make $P_3^+$ vanish in $B_{r/2}$,
which is false. Moreover, for every fixed $\rho>0$,
\begin{equation}\label{eq:weight-example-positive-area}
 |Z_k\cap B_\rho|>0\qquad\hbox{for all sufficiently small }k.
\end{equation}
Otherwise \eqref{ASWT26saddle} gives
\[
 9\rho^4|Z_k|\le2k^2|Z_k|,
 \qquad |Z_k|>0,
 \qquad 9\rho^4\le2k^2,
\]
which is impossible for small $k$.

\smallskip\noindent\emph{Two-phase points away from the origin.}
On each compact annulus in $B_1\setminus\{0\}$, every zero of
$u_k$ is a two-phase point for small $k$. To prove the uniform
assertion, a contrary sequence has zeros $z_k\to z\ne0$ in
such an annulus that are not two-phase points. Uniform convergence
gives $P_3(z)=0$, and $|\nabla P_3(z)|=3|z|^2>0$. Set
\[
 a\coloneqq |\nabla P_3(z)|,\qquad
 e\coloneqq \nabla P_3(z)/a,\qquad A_k\coloneqq a/k.
\]
For a fixed small $r>0$ with $\overline{B_r(z_k)}\subset B_1$,
the rescaled function
$\widehat u_k(x)=u_k(z_k+rx)/(kr)$ minimizes with weights $(1,1)$
and vanishes at zero. Its comparison slopes are both $A_k$,
which are admissible since $A_k\ge\sqrt2$ for small $k$. The inverse-plane error is
\begin{equation}\label{eq:weight-example-annular-height}
 \left\|\frac{u_k(z_k+r\,\cdot)}{ra}-e\cdot x
                       \right\|_{L^\infty(B_1)}
 \le C_z r+o_k(1).
\end{equation}
To see this, subtract $P_3(z_k)$ in the Taylor expansion of
$P_3(z_k+rx)$. Its constant term differs from $u_k(z_k)=0$
by $o_k(1)$, its linear coefficient tends to $\nabla P_3(z)$,
and its quadratic remainder is at most $C_zr^2$. The radius
is fixed before $k$ tends to zero.

Let $\eta_0,A_0$ be the constants of Lemma~\ref{ASWT26large}
for exponent $1/4$ and weights $(1,1)$. Choose first $r$ and then
$k$ so that
\[
 C_zr<\eta_0/2,\qquad |o_k(1)|<\eta_0/2,
 \qquad A_k\ge2A_0,
\]
absorbing the $L^\infty$-to-$L^2$ factor in $C_z,o_k(1)$.
Lemma~\ref{ASWT26large} now gives
$0\in\Gamma_{\widehat u_k}''$, hence $z_k\in\Gamma_{u_k}''$,
contrary to the choice of $z_k$.

For each sufficiently small fixed $k$, the part of the zero set in this annulus has
area zero. At each of its points,
Corollary~\ref{branch-point-regularity}, with that fixed positive
weight, gives the two local phase graphs. In an annular neighborhood
where every zero is a contact these graphs coincide: a strict gap
would contain zeros that are not contacts. A countable cover by
these graph neighborhoods proves the area assertion. Applying the
contact conclusion on a slightly larger annulus also shows that
there are no branch points in the smaller annulus.

\smallskip\noindent\emph{One-phase curves in the absence of branch points.}
Suppose, towards a contradiction, that a sequence $k\searrow0$
has no branch point in $B_{1/2}$. The one-phase boundary
$\Gamma'_{u_k}\cap B_{1/2}$ is then relatively closed: any
limit point on the free boundary that is a contact would, by
definition, be a branch point. The conclusion on compact annuli places this
one-phase boundary in $B_{1/32}$ for small $k$, so it is compact.
We now fix one such $k$; all radii and smoothness bounds in the
following collar construction may depend on it. Put $\beta\coloneqq \sqrt2 k$.

Near a one-phase point only one phase is present. Changing the
sign of $u_k$ if necessary, take a nonnegative homogeneous minimizing
blow-up, using Lemma~\ref{ASWcompactness}, nondegeneracy and
Lemma~\ref{WeissMonFormula}. It is nonzero and, in polar
coordinates, has the form $r g(\theta)$. On a positive angular
interval, harmonicity gives $g''+g=0$. Each such interval has
length $\pi$: its endpoints have value zero, and its interior
values are positive. Positivity on the whole circle is impossible
for a periodic solution of this equation. There can therefore be
one or two positive intervals. With two intervals the function is
positive almost everywhere in the disk. Its harmonic replacement
is strictly positive in the disk and has the same potential term,
but strictly smaller Dirichlet energy; equality would make the
original nonnegative two-sided linear cusp harmonic. Thus there
is exactly one interval. The blow-up is a half-plane solution,
and Lemma~\ref{structureofTP} gives its slope $\beta$.

Strong local gradient convergence and bounded values make the
weighted error of this isolated half-plane arbitrarily small at
some sufficiently small scale. Corollary~\ref{FreeBoundaryRegularity}
then gives a local $C^{1,1/4}$ curve, with the nonzero phase on one side and zero on the other. The use of that corollary is at
fixed $k$ and does not require a radius uniform as $k\searrow0$.

At a contact in $B_{1/2}$, absence of branches gives a neighborhood
with no one-phase points. The two local graphs supplied by
Corollary~\ref{branch-point-regularity} coincide there. Thus no
contact is approached by interior zero points. If
$O_k=\operatorname{int}\{u_k=0\}$, it follows that, in $B_{1/2}$,
\[
 \partial O_k=\Gamma'_{u_k}.
\]
The inclusion from right to left follows from the one-phase graph
just obtained; the reverse inclusion uses the preceding exclusion
of contacts. Each one-phase curve has a fixed sign on its nonzero side on
every connected component, since that sign is locally constant.

\smallskip\noindent\emph{Analytic extension through each curve.}
We supply the regularity needed for a signed normal-coordinate
calculation. Let $v=|u_k|$ in a one-phase chart, and let $N$ be
the unit normal pointing into its phase. Its phase gradient extends
continuously to the curve with value $\beta N$. Indeed, let interior
points approach a point on the curve, choose nearest boundary points,
and dilate by the respective distances. The $C^1$ graph converges
on compact sets to its tangent line. The Lipschitz bound, nondegeneracy
and compactness give a nonnegative globally Lipschitz minimizing
limit, harmonic on one tangent half-plane and zero on the other.
Odd reflection across the line is harmonic on the whole plane:
the zero trace permits the weak reflection identity, obtained by
testing on the two half-planes and canceling their reflected tests.
For the reflected function $v_0$, the Poisson formula and linear
growth give
\[
 |D^2v_0(x)|\le C R^{-2}\sup_{B_R(x)}|v_0|
                 \le C_x/R\longrightarrow0.
\]
It is therefore linear, and its half-plane slope is $\beta$ by
Lemma~\ref{structureofTP}. Interior harmonic differentiation at
the rescaled points of distance one proves the asserted gradient
limit. This argument applies to every approaching sequence.

We use harmonic conjugate coordinates, as in the conformal
hodograph transformation of \cite[Section~4.2]{DSV2025}. Here
the constant magnitude of the gradient gives analytic extension
by Schwarz reflection.
In a simply connected portion of the phase adjacent to the curve, choose a harmonic
conjugate $q$ so that $F=q+i v$ is holomorphic. The continuous
extension of $\nabla v$ gives a $C^1$ extension of $q$ to the
curve by integration, since $\nabla q=(v_{x_2},-v_{x_1})$.
The Jacobian of $F$ at the curve is $\beta^2>0$, and its boundary
values lie on the real axis. To apply the inverse function theorem
up to the edge, flatten the $C^1$ graph and extend each component
of the resulting map from $t\ge0$ to $t<0$ by
$2F(s,0)-F(s,-t)$. Its first derivatives agree at $t=0$, so this
is a $C^1$ extension with nonzero Jacobian there. Hence the local
inverse $G$ is holomorphic on an upper half-neighborhood and $C^1$
up to its real boundary interval, with $|G'|=1/\beta$ on that
interval.

Shrink this neighborhood so that $G'$ never vanishes. A continuous
branch of the holomorphic logarithm of $\beta G'$ has real part
zero on the interval. Extend the logarithm below the interval by
minus its conjugate at the reflected point. The extension is
continuous, and its integrals around triangles crossing the interval
vanish by splitting the triangle above and below and canceling the
limiting integrals on the interval. Morera's criterion therefore
makes the extension holomorphic. Exponentiating and integrating
extend $G$ holomorphically with nonzero derivative. Its inverse
extends $F$ through the curve. Consequently the curve is analytic
and $v$ extends harmonically through it. Extensions from overlapping
charts agree because they agree in the open phase adjacent to the curve.

\smallskip\noindent\emph{Closed curves and their orientation.}
The compact one-phase boundary is a finite union of disjoint simple
closed analytic curves. Indeed, it is an embedded one-dimensional
manifold without boundary. A finite cover by connected graph charts
bounds the number of components, and each compact connected component
is a circle.

Fix one such curve $C$. By the Jordan curve theorem
\cite[Theorem~63.4]{Munkres}, $C$ bounds a domain $D_C$ and also
forms the boundary of the unbounded component of $\R^2\setminus C$.
Since $C\subset B_{1/32}$, every point outside this disk can be
joined to infinity without meeting $C$. Thus $D_C\subset B_{1/32}$.
Both subharmonic functions $u_k^\pm$ vanish on $C$. The maximum
principle gives $u_k^\pm=0$ in $D_C$, so the adjacent nonzero
phase lies on the unbounded side of $C$.

Orient the unit tangent $T$ of $C$ so that the phase normal $N$
is its right normal, and use arclength $l$. Write $N'=\kappa T$.
Then
\begin{equation}\label{eq:weight-example-turning}
 \int_C\kappa\,dl=2\pi.
\end{equation}
Indeed, the bounded side of $C$ lies to the left of the
oriented tangent, since the phase lies on the unbounded side.
By the turning theorem of Hopf \cite[Section~2]{Hopf}, the total
change of a continuous tangent angle $\theta$ in one traversal
is $2\pi$. With $T=(\cos\theta,\sin\theta)$, its right normal
satisfies $N'=\theta'T$, giving \eqref{eq:weight-example-turning}.

There is at least one of these circles. If there were none,
$O_k\cap B_{1/2}$ would have no relative boundary, so it would be
empty or the whole connected disk. The annular contact conclusion
and the signs of $P_3$ exclude the latter. The remaining zero set
would be locally covered by the coincident contact graphs and have
area zero, contrary to \eqref{eq:weight-example-positive-area}.
Denote the circles by $C_1,\ldots,C_m$, where $m\ge1$.

\smallskip\noindent\emph{Second variation along the closed one-phase curves.}
Choose mutually disjoint normal collars of these finitely many
curves, with closures in $B_{1/16}$. Such collars exist by the
inverse function theorem for the normal maps and compactness:
nonadjacent compact arcs of an embedded circle have positive
separation, and distinct circles also have positive separation.
Let $\epsilon_i\in\{+1,-1\}$ be the sign of $u_k$ in the phase
adjacent to $C_i$. On the collar of $C_i$, let $g_i$ be the
harmonic extension of $|u_k|$ from this phase across the curve.
In signed normal distance $t$, positive into that phase,
$g_i$ is positive for $t>0$ and negative for $t<0$ after reducing
the collar, and $u_k=\epsilon_i(g_i)^+$ there. The zero-side collar
belongs to $O_k$.

Let the radial Lipschitz function $\phi$ equal one on $B_{1/16}$,
zero outside $B_{1/3}$, and be affine in $\log|x|$ in between.
Then
\[
 \int_{B_1}|\nabla\phi|^2
       =\frac{2\pi}{\log(16/3)}<2\pi.
\]
Away from the collars define a competitor by $u_k+\tau\phi$
outside $O_k$, and by zero in $O_k$. In the collar of $C_i$
define it instead by
\[
 u_{k,\tau}=\epsilon_i(g_i+\epsilon_i\tau)^+.
\]
For this fixed $k$, take $|\tau|$ smaller than the positive
minimum of $|g_i|$ on all the collar edges. At the phase-side
edge the new formula is $u_k+\tau$, and at the zero-side edge
it is zero. Since $\phi=1$ throughout the collars, these traces
agree with the formulas outside. The piecewise functions therefore
glue to a Sobolev competitor with unchanged trace on $\partial B_1$.
The construction works for both signs of $\tau$. There is no
interface of $O_k$ in the support of $\phi$ outside the collars,
because $\partial O_k=\bigcup_iC_i$ there.

Outside $O_k$ and the collars, the original potential is $k^2$
almost everywhere. Indeed all remaining zeros in the support of
$\phi$ lie on the local contact graphs and form a null set. The
new potential is at most $k^2$, even if the addition changes sign.
The Dirichlet change there is
\[
 \tau\nabla u_k\cdot\nabla\phi
                  +\frac{\tau^2}{2}|\nabla\phi|^2.
\]
The sum of these changes for $\tau$ and $-\tau$ is therefore
at most $\tau^2\int|\nabla\phi|^2$. In $O_k$ outside the
collars there is no change.

It remains to compute the collar changes. On $C_i$ use the
orientation just fixed and the coordinates
$x=\gamma(l)+tN(l)$. Their area factor is $1+\kappa(l)t$.
At $t=0$, one has $g_i=0$, $(g_i)_t=\beta$ and
$(g_i)_l=(g_i)_{ll}=0$. The Laplace equation in these coordinates
gives $(g_i)_{tt}=-\kappa\beta$ at $t=0$. Consequently,
uniformly along the finite collection of curves for this fixed $k$,
\begin{equation}\label{eq:weight-example-layer}
 \begin{split}
 g_i(l,t)&=\beta t-\tfrac12\kappa(l)\beta t^2+O_k(|t|^3),\\
 \left(\tfrac12|\nabla g_i|^2+k^2\right)(1+\kappa(l)t)
                    &=\beta^2+O_k(t^2).
 \end{split}
\end{equation}
For the second identity, $|(g_i)_t|^2=
\beta^2-2\kappa\beta^2t+O_k(t^2)$ and the tangential derivative
has zero constant term. Since $k^2=\beta^2/2$, the linear
terms cancel after multiplication by the area factor.

The new zero is at the unique small solution of
$g_i(l,t_\tau)+\epsilon_i\tau=0$. The first identity gives
\[
 t_\tau(l)=-\frac{\epsilon_i\tau}{\beta}
          +\frac{\kappa(l)\tau^2}{2\beta^2}
          +O_k(|\tau|^3).
\]
The gradient in the part retained by the positive-part truncation
is still $\epsilon_i\nabla g_i$. Thus the exact collar energy
change per unit arclength is the oriented integral of the second
density in \eqref{eq:weight-example-layer} from $t_\tau$ to zero.
It equals
\[
 \epsilon_i\beta\tau-\frac{\kappa(l)}2\tau^2
                                      +O_k(|\tau|^3).
\]
This calculation includes both removal and addition of a layer.
Adding the two competitors cancels all first-order terms and,
by \eqref{eq:weight-example-turning}, gives
\begin{equation}\label{eq:weight-example-paired-variation}
 \begin{split}
 &J_k(u_{k,\tau})+J_k(u_{k,-\tau})-2J_k(u_k)\\
 &\qquad\le
 \tau^2\left(\frac{2\pi}{\log(16/3)}-2\pi m\right)
                                  +O_k(|\tau|^3).
 \end{split}
\end{equation}
Since $m\ge1$,
\[
 \frac{2\pi}{\log(16/3)}-2\pi m
 \le2\pi\bigl(1/\log(16/3)-1\bigr)<0.
\]
For this fixed $k$, minimality of $u_k$ gives
$J_k(u_{k,\pm\tau})-J_k(u_k)\ge0$ for both signs.
Dividing \eqref{eq:weight-example-paired-variation} by
$\tau^2$ and letting $\tau\searrow0$ contradicts the
strict negativity above. This proves the existence
of branch points $z_k\in B_{1/2}$ for all sufficiently small $k$.
The conclusion on compact annuli, used on slightly larger annuli, shows that
every such choice satisfies $z_k\to0$.

\smallskip\noindent\emph{Exact normalization and arbitrary graph directions.}
Define on $B_1$
\begin{equation}\label{eq:weight-example-unit-normalization}
 v_k(x)=2u_k(z_k+x/2),\qquad
 N_k=\|v_k\|_{L^2(B_1)},\qquad
 w_k=v_k/N_k.
\end{equation}
Spatial scaling leaves the weights of $v_k$ equal to $k$;
amplitude scaling gives $w_k$ the equal weights $k/N_k$.
Both scalings preserve minimality and the branch-point condition.
Uniform convergence on a fixed disk containing
$z_k+\overline{B_{1/2}}$ gives
\[
 v_k\longrightarrow 2P_3(x/2)=P_3(x)/4
       \quad\hbox{uniformly on }\overline{B_1}.
\]
Polar integration gives $\|P_3\|_{L^2(B_1)}^2=\pi/8$, so
$N_k\to\sqrt{\pi/8}/4>0$. Hence $\|w_k\|_2=1$,
$k/N_k\to0$ and $w_k\to\sqrt{8/\pi}\,P_3$. A subsequence
makes the positive weights decrease strictly, if desired.

Fix $0<R<1$ and either sign $\sigma$. Suppose along a subsequence
that $\Gamma_{w_k}^\sigma\cap B_R$ is contained in a graph in
unit vertical direction $e_k$. Pass to a subsequence with
$e_k\to e$. Of the three distinct nodal lines of $P_3$, at
least two are transverse to $e$. A line parallel to $e$ and
displaced slightly from zero meets those two nodal lines at
distinct nonzero points in $B_{R/2}$. Around these crossings take
two disjoint short segments on that same line, with closures in
$B_R$, whose endpoints have opposite signs of $P_3$. Such segments
exist because the directional derivative of $P_3$ at each selected
crossing is nonzero.

Rotate both segments by rotations tending to the identity that
send $e$ to $e_k$. Their four endpoint signs persist for $w_k$
by uniform convergence. Each rotated segment therefore contains
a point of $\Gamma_{w_k}^+$ and a point of
$\Gamma_{w_k}^-$: the positive and negative open subsets of its
parameter interval both have a relative boundary between the
opposite-sign endpoints. The two disjoint segments thus yield
two distinct points of the specified phase boundary on one line
parallel to $e_k$, contrary to single-valuedness of the graph.
This proves the assertion for either individual boundary and for
every choice of directions.
\end{proof}

%% file: sections/11_model_examples.tex
\subsection{Free boundary centers, common directions and admissible translations}

In the examples below the minimum of the weighted error is
taken over the slopes in \eqref{eq:canonical-slope-set} and over
their common direction. We begin with a minimizer for which the
error vanishes although the gradients with zero error assign
zero slope to the only phase present in the ball.

\begin{example}[A constant minimizer]\label{ASWconstantcounterexample}
For every dimension and positive weights, let
$H\ge\sqrt8\lambda_+$. Then $u\equiv H$ minimizes $J_{B_1}$
with its boundary values. Its minimum weighted gradient error is zero,
and every zero-error fit has $a_+=0$ and $a_-=\beta_-$.
For every tolerance $d>0$ and all choices of translation the residual on
$B_1$ is $H/d$. In particular,
\[
 \|v\|_{L^2(B_{3/4})}^2=H^2|B_{3/4}|/d^2.
\]
Every phase-compatible pair of admissible gradients instead satisfies
$M^2\ge H|B_1|\beta_+^2$.
For $u\equiv-H$ the corresponding assertions hold with
$H\ge\sqrt8\lambda_-$, the slopes $(\beta_+,0)$ and
residual $-H/d$.
\end{example}
\begin{proof}
For a competitor $v-H\in W^{1,2}_0(B_1)$, the truncation
$w=\min(H,\max(v,0))$ preserves the trace and decreases the
energy. Put $f\coloneqq H-w$ and $Z=\{w=0\}$. Zero extension to
$(-1,1)^n$ gives
\[
 \int f^2\le4\int|\nabla f|^2.
\]
Indeed, for a smooth compactly supported function the fundamental
theorem of calculus and Cauchy--Schwarz give
\[
 |f(s,x')|^2\le2\int_{-1}^1|\partial_1f(t,x')|^2\,dt.
\]
Integrate in $s,x'$ and then use density. Since $f=H$ on $Z$,
\[
 J_{B_1}(w)-J_{B_1}(H)
 =\frac12\int|\nabla w|^2-\lambda_+^2|Z|
 \ge(H^2/8-\lambda_+^2)|Z|\ge0.
\]
The profile with slopes $(0,\beta_-)$ has zero comparison gradient
on the actual positive phase, so its error is zero. Conversely that
phase contributes $H|B_1|a_+^2$ to the error of any admissible choice of gradients;
thus every zero-error fit has $a_+=0$. Its translations have no effect
on the positive residual. Phase compatibility excludes this pair,
and every remaining value of $a_+$ is at least $\beta_+$.
This proves the lower bound. For the negative constant use
$w=-\min(H,\max(-v,0))$ and $f=H+w$; the identical calculation
uses $\lambda_-^2$.
\end{proof}

This example has no free-boundary point. Keeping $H$ fixed shows
that an upper norm bound alone does not turn an unrestricted
choice of gradients with zero error into a phase-compatible one with error $Cd$.
The construction is preserved by spatial scaling, with the weights
unchanged.

\begin{example}[Common fits at separated phase boundaries]\label{ex:separated-common-fit}
Write
\[
 \mathcal E(r)\coloneqq \min_{(a_+,a_-)\in\mathcal S_\lambda,\ |e|=1}
                       M(u,a_\pm e,r,0).
\] 
If the origin is not on the free boundary, this quantity can increase
when the ball is replaced by a smaller concentric ball, even if it is
arbitrarily small at radius one. Even if the origin is a one-phase
point, two separated phase boundaries can retain the whole common
directional error at every fixed smaller radius.
\end{example}
\begin{proof}
First set $u\coloneqq K+(\beta_+-h)x_n$, where
$0<h<\beta_+/2$ and $K>\beta_+$ is fixed and sufficiently large.
For a same-trace competitor $v$, harmonicity gives the Dirichlet
increase $\frac12\int|\nabla(v-u)|^2$. On $Z=\{v\le0\}$
one has $|v-u|\ge K-\beta_+$. The preceding Poincar\'e
inequality therefore bounds the increase from below by
$(K-\beta_+)^2|Z|/8$. The potential saving is at most
$\lambda_+^2|Z|$, proving minimality if
$K-\beta_+\ge\sqrt8\lambda_+$.
Among the allowed positive comparison vectors, the nearest to
$(\beta_+-h)e_n$ is $\beta_+e_n$: the zero vector is farther
because $h<\beta_+/2$, and the other allowed magnitudes are
at least $\beta_+$. Since the linear part integrates to zero,
\[
 \mathcal E(r)^2=K|B_1|h^2/r\qquad(0<r\le1).
\]

For the construction with a one-phase point at the origin assume $n\ge2$, put
$f_h\coloneqq (e_n+h e_1)/\sqrt{1+h^2}$, and define
\begin{equation}\label{ASWT25tilt}
 u_h\coloneqq \beta_+x_n^+-\beta_-(f_h\cdot x+2h)^-
                    \quad\hbox{on }B_1.
\end{equation}
Its two nonnegative components have disjoint supports: on $x_n>0$
one has $f_h\cdot x+2h>x_n+h>0$, using $|f_h-e_n|\le h$.
The origin belongs to the positive boundary. For a nonnegative
Sobolev function $w$ and a unit vector $E$,
\[
 \int\bigl(|\nabla w|^2+\beta^2\chi_{\{w>0\}}\bigr)
 =\int_{\{w>0\}}|\nabla w-\beta E|^2
                          +2\beta\int\partial_Ew.
\]
Apply this identity to the positive and negative parts of a
competitor, with $E=e_n$ and $E=-f_h$, respectively. Both fluxes
are fixed by the traces, and both squares vanish for $u_h$.
Thus $u_h$ minimizes against all competitors on $B_1$.

Fix $r\in(0,1]$ and let $h\searrow0$. The normalized masses
\[
 m_\sigma(r)=r^{-n-1}\int_{B_r}u_h^\sigma
       \longrightarrow\beta_\sigma m_n,
 \qquad m_n=\int_{B_1}x_n^+>0,
\]
follow by dilation and dominated convergence. Each isolated
one-phase fit has an error bounded below away from zero, whereas
the critical pair in direction $e_n$ has error $O(h)$.
For pairs with two positive slopes and either true direction
$f=e_n,f_h$, the identity
\[
 |\beta_\sigma f-a_\sigma e|^2
 =(a_\sigma-\beta_\sigma)^2+
                       a_\sigma\beta_\sigma|f-e|^2
\]
shows that decreasing the common excess to zero cannot increase
the error. Hence the minimizing magnitudes are critical.
With $B_\sigma=m_\sigma(r)\beta_\sigma^2$, minimization over
the sphere and rationalization give
\begin{equation}\label{eq:separated-exact-minimum}
 \mathcal E(r)^2
 =2\bigl(B_++B_--|B_+e_n+B_-f_h|\bigr)
 =\frac{2B_+B_-|e_n-f_h|^2}
 {B_++B_-+|B_+e_n+B_-f_h|}.
\end{equation}
Consequently $\mathcal E(1)\to0$ and
$\mathcal E(r)/\mathcal E(1)\to1$ for every fixed $r>0$.
Both phases meet $B_r$ for all sufficiently small $h$.
\end{proof}

\begin{remark}[Absent phases and dependence on the weights]
\label{rem:slope-qualifications}
For $u=\beta_+x_n^+$, both pairs of admissible gradients
$(\beta_+e_n,0)$ and $(\beta_+e_n,\beta_-e_n)$ minimize at
every radius. For $u=0$ every pair minimizes. Thus an absent
comparison component cannot be controlled for arbitrary choices
of minimizing pair.

Even at two-phase centers the constant in a slope-change bound
by the weighted error must depend on the weights. To see this in
every $n\ge2$, take equal critical slopes $\beta_+=\beta_-=k>0$
and
\[
 u=k(2x_n+hP_3),\qquad P_3=x_n^3-3x_nx_1^2,
\]
on $B_2$, with $h>0$ small. The signs are those of $x_n$ and
$\partial_nu\ge k$. Harmonicity and the Sobolev chain rule on
$\{v=0\}$ show that every same-trace competitor has Dirichlet
increase at least $k^2|\{v=0\}|/2$, which covers the entire
possible potential saving. Thus $u$ is a minimizer.
For each fixed $r$, the two one-phase choices cost at least
$c_nk^{3/2}$ in $M$, while the vector $2ke_n$ costs at most
$C_nk^{3/2}h$. The weighted gradient mean is vertical by
reflection in every horizontal coordinate. Its magnitude exceeds
$k$ for small $h$, so it is the minimizer over all admissible gradients. After
dilation to $B_1$, its vertical component divided by $k$ equals
\[
 2+3hr^2
 \frac{\int_{B_1}|x_n|(x_n^2-x_1^2)}{\int_{B_1}|x_n|}
                      +O_n(h^2r^4).
\]
The quotient is strictly positive. Interchanging $x_n$ and $x_1$
in the numerator and averaging rewrites it as the integral of
$(|x_n|-|x_1|)^2(|x_n|+|x_1|)/2$. For any fixed $r\le1/2$
the change from the unit optimum is therefore at least $c_nkh$,
whereas the unit error is at most $C_nk^{3/2}h$. Their ratio
is unbounded as $k\searrow0$. After fixing $k$, decreasing
$h$ meets any prescribed positive error threshold.
\end{remark}

\begin{example}[Independent translations of the two planes]\label{ASWACFcounterexample}
In dimension two let $\lambda_+=\lambda_-=\lambda>0$,
$\beta=\sqrt2\lambda$, $B=2\beta$ and $0<\epsilon\le1/100$.
The harmonic function
\begin{equation}\label{ASWcubicexample}
 u_\epsilon(x,t)=Bt[1+\epsilon(t^2-3x^2)]
\end{equation}
is a minimizer on every subdomain of $B_2$. Its phases are exactly
the two half-disks. The pair of admissible gradients minimizing the error on $B_1$
is uniquely $\nu_+=\nu_-=ae_t$, where
\begin{equation}\label{ASWcubicbestfit}
 \frac aB=
 \frac{1+2\epsilon/5+27\epsilon^2/35}{1-\epsilon/5}>1.
\end{equation}
The translations minimizing the unweighted squared error on the two phases are
$c_+=h_\epsilon$, $c_-=-h_\epsilon$, with
\begin{equation}\label{ASWcubicgap}
 h_\epsilon=\frac4{3\pi}
 \left[1-
 \frac{(1-\epsilon/5)^2}{1+2\epsilon/5+27\epsilon^2/35}
 \right]
 =\frac{16\epsilon}{15\pi}+O(\epsilon^2)>0.
\end{equation}
Thus the independently fitted profile has supercritical slopes
and a positive gap, and is not an element of $\TP$.
\end{example}
\begin{proof}
The bracket in \eqref{ASWcubicexample} is positive on $B_2$ and
\[
 \partial_tu_\epsilon=B[1+3\epsilon(t^2-x^2)]
                     \ge B(1-12\epsilon)>\beta.
\]
For $v-u_\epsilon\in H^1_0(D)$, $D\subset B_2$, harmonicity
and the null area of the nodal line give the exact identity
\[
 J_D(v)-J_D(u_\epsilon)
 =\frac12\int_D|\nabla(v-u_\epsilon)|^2
                           -\lambda^2|\{v=0\}\cap D|.
\]
On that zero set $\nabla v=0$ a.e.; hence the first term there
is at least $\beta^2|\{v=0\}\cap D|/2$. This proves
unrestricted minimality.

For two positive admissible slopes, equality of the weights means
that both comparison vectors are the same vector. The strictly
convex quadratic
$\int_{B_1}|u_\epsilon||\nabla u_\epsilon-\nu|^2$
has its unique unconstrained minimum at the weighted gradient
mean. Its horizontal component vanishes by symmetry. The moments
\[
 \int|t|=\frac43,\quad
 \int|t|t^2=\frac8{15},\quad
 \int|t|x^2=\frac4{15},
\]
\[
 \int|t|t^4=\frac{32}{105},\quad
 \int|t|t^2x^2=\frac8{105},\quad
 \int|t|x^4=\frac4{35}
\]
are over $B_1$. They follow by integrating first in
$|x|<\sqrt{1-t^2}$ and then in $0<t<1$, and doubling.
They give
\[
 \int|u_\epsilon|=B(4/3-4\epsilon/15),\qquad
 \int|u_\epsilon|\partial_tu_\epsilon
       =B^2(4/3+8\epsilon/15+36\epsilon^2/35),
\]
and hence \eqref{ASWcubicbestfit}. Since $a>B>\beta$, this
vector is allowed. Either one-phase choice has zero slope
on one actual half-ball, where $|u_\epsilon|\ge B|t|/2$ and
$|\nabla u_\epsilon|\ge B/2$. Its squared error is therefore
at least $B^3/12$. For the trial vector $Be_t$,
$|\nabla u_\epsilon-Be_t|^2=9B^2\epsilon^2|(x,t)|^4$
and $|u_\epsilon|\le(1+3\epsilon)B|t|$. Its squared error is
at most $36(1+3\epsilon)B^3\epsilon^2/7<13B^3\epsilon^2$,
which is smaller than $B^3/12$ in the stated range.
This proves global optimality, also when the direction is
prescribed to be $e_t$.

The mean of $t$ on the positive half-ball is $4/(3\pi)$ and
the mean of $u_\epsilon$ there is
$4B(1-\epsilon/5)/(3\pi)$. Subtracting the latter divided
by $a$ proves the strict positivity of the translation in \eqref{ASWcubicgap}; oddness
in $t$ proves the negative one. If $d_\epsilon$ denotes the
minimum weighted error, the horizontal derivative and its zero
fitted component give
\[
 \frac{48}{35}B^3\epsilon^2\le d_\epsilon^2
                                  \le13B^3\epsilon^2.
\]
Indeed the lower bound is
$18B^3\epsilon^2\int_{B_1}|t|t^2x^2$.
Thus $d_\epsilon>0$ tends to zero and is below
$\|u_\epsilon\|_2$ for all sufficiently small $\epsilon$.

The independently fitted function is
\[
 p_\epsilon=a(t-h_\epsilon)^+-a(t+h_\epsilon)^-.
\]
At the actual zero $0$, both truncated comparison values vanish,
so both values satisfy any prescribed positive error bound. Yet $p_\epsilon=0$ throughout $B_r$ whenever
$0<r<h_\epsilon$. In contrast, with
$\Psi_\sigma(u,r)=r^{-2}\int_{B_r\cap\Omega_u^\sigma}
|\nabla u|^2$ in dimension two, direct integration gives
\[
 \Psi_\pm(u_\epsilon,r)
  =\frac{\pi B^2}{2}(1+3\epsilon^2r^4)>0.
\]
Here one uses
$|\nabla u_\epsilon|^2
 =B^2[1+6\epsilon(t^2-x^2)+9\epsilon^2(x^2+t^2)^2]$.
The shifted profile energies on these balls are zero. Finally,
Lemma~\ref{structureofTP} excludes its positive gap at the
supercritical slope $a$. The gap is $O(d_\epsilon)$ for fixed
$B$; this example concerns fitting the two translations independently,
not an admissible constrained refit.
\end{proof}

\subsection{Harmonic modes and realization of the linearized model}

The gradients below are taken inside each phase before extension
by zero.

\begin{lemma}[Even harmonic modes]\label{lem:even-harmonic-modes}
In the plane, for equal critical slopes $\beta>0$ and even
$k\ge2$, set
\[
 h_k(x,t)\coloneqq a_k\operatorname{Re}(x+it)^k,
 \qquad a_k^2\coloneqq \frac{2k+1}{4\beta k^2}.
\]
Then
\begin{equation}\label{ASWT28mode}
 \int_{B_1}\beta|t||\nabla h_k|^2=1,
 \qquad
 \int_{B_1}h_k^2=\frac{\pi a_k^2}{2k+2}\longrightarrow0.
\end{equation}
For $s>0$ the gradient of $h_k(sx,st)/s$ has norm
$s^{k-1}$ in $L^2(B_1,\beta|t|\,dx\,dt)$.
\end{lemma}
\begin{proof}
Since $|\nabla h_k|^2=a_k^2k^2r^{2k-2}$,
\[
 \begin{aligned}
 \int_{B_1}\beta|t||\nabla h_k|^2
 &=\beta a_k^2k^2\int_0^1r^{2k}\,dr
                      \int_0^{2\pi}|\sin\theta|\,d\theta=1,\\
 \int_{B_1}h_k^2
 &=a_k^2\int_0^1r^{2k+1}\,dr
                   \int_0^{2\pi}\cos^2(k\theta)\,d\theta
   =\frac{\pi a_k^2}{2k+2}.
 \end{aligned}
\]
Homogeneity proves the last assertion.
\end{proof}

\begin{example}[A vanishing fitted amplitude]\label{ex:small-common-mode}
There are planar minimizers through a common zero with both
absolute tests in Definition~\ref{DefClassN} tending to zero,
but with limiting best profile amplitude zero. For any fixed
$s\in(0,1)$ their critical errors can satisfy
$\delta_{s,0}/(\sqrt{s}\,\delta_{1,0})\to0$.
\end{example}
\begin{proof}
Fix an even $k$ and put
$u\coloneqq (\beta+B\epsilon^2)t+\epsilon h_k$ on $B_4$.
Choose $B=B(k)$ large and then $\epsilon>0$ small. The
function is harmonic, even in $x$, and $\partial_tu\ge\beta/2$.
Because $h_k$ is even in $t$, $|\partial_t h_k|\le C_k|t|$
on this ball. Expansion of the square and
$\beta|t|\le|u|+\epsilon\sup_{B_4}|h_k|$ give
\[
 |\nabla u|^2-\beta^2
 \ge(2\beta B-C_k)\epsilon^2-C_k\epsilon|u|,
\]
where $C_k$ can be chosen independently of $B$ after reducing
$\epsilon$ for the fixed $B$.

For a competitor $u+w$, $w\in H^1_0(B_4)$, put
$Z\coloneqq \{u+w=0\}$ and
$I=\int_{B_4\setminus Z}|\nabla w|^2$. Strict vertical
monotonicity makes $\{u=0\}$ a null set. Harmonicity therefore
gives
\[
 2\bigl(J_{B_4}(u+w)-J_{B_4}(u)\bigr)
 =I+\int_Z(|\nabla u|^2-\beta^2).
\]
On almost every vertical chord, $w$ vanishes at both endpoints
and $\partial_tw=-\partial_tu<0$ a.e. on $Z$. Its positive
values are bounded by the integral of $(\partial_tw)^+$ from
the lower endpoint; its negative values are bounded in magnitude
by the same integral towards the upper endpoint. Cauchy--Schwarz
on chords of length at most eight, followed by Fubini, gives
$\|w\|_2\le8\sqrt I$. Thus
\[
 \int_Z C_k\epsilon|u|
 =\int_Z C_k\epsilon|w|
 \le8C_k\epsilon |Z|^{1/2}\sqrt I
 \le I/2+C_k'\epsilon^2|Z|.
\]
Choosing $2\beta B\ge C_k+C_k'$ proves minimality against
all competitors.

The origin lies on the common graph. The critical minimizing
normal is exactly $e_t$: its horizontal moment is zero by
evenness in $x$, and its vertical moment is positive. For fixed
$k$, dominated convergence in the actual phases and
\eqref{ASWT28mode} give
\[
 \delta_{1,0}/\epsilon\longrightarrow1,
 \qquad \delta_{s,0}/\epsilon\longrightarrow s^{k-1}.
\]
The preliminary error on $B_2$ tends to zero. The normalized
values converge phasewise to the common harmonic field $h_k$,
and the graphs tend to zero in $C^1$ by the implicit function
theorem. The value test with zero amplitude costs
$\|h_k\|_2$ in the limit, and the planar transverse test is
identically zero. A common field is orthogonal, in the flat
pair value norm, to every oppositely signed reflected profile.
The model norm bounds every optimizing amplitude; compactness
then shows that all such amplitudes tend to zero at fixed $k$.
Finally take $k\to\infty$ through even integers and choose
$\epsilon(k)$ sufficiently small for these conclusions at both
fixed radii. Then both absolute tests tend to zero and
$s^{k-1}/\sqrt{s}\to0$.
\end{proof}

The following construction prescribes the limiting residual
pair of a family of minimizers. For related constructions of
planar minimizers exhibiting cusps, see
\cite[Theorem~1.8 and Appendix~A]{DSV2025}. We choose the
boundary data by inverting the desired expansion on each phase.
The energy comparison then identifies the limit on the whole
ball, including the contribution of the common harmonic term.
\begin{proposition}[Realization of the profile]\label{prop:model-realization}
Let $n\ge2$. Fix positive weights, let $K$ be as in \eqref{ASWT28constants},
and put $A\coloneqq 1/K$. On the two half-balls let
$W^\sigma=m^\sigma_{A,e_1}$. In the planar equal-weight case
one may also take
\[
 W^\sigma=m^\sigma_{A,e_1}+b h_k,
 \qquad b\ge0,\quad k\ge2\text{ even},
\]
with $b,k$ fixed. There are minimizers $u_\epsilon$ on $B_4$
and branch points $z_\epsilon\to0$ such that
$(z_\epsilon)_n=o(\epsilon)$ and
\[
 \chi_{\Omega_{u_\epsilon}^\pm}
 \frac{u_\epsilon-\beta_\pm x_n}{\epsilon}
       \longrightarrow\chi_{B_4^\pm}W^\pm
                       \quad\hbox{strongly in }L^2(B_4).
\]
The corresponding phasewise gradients extended by zero converge strongly in
$L^2(B_4)$. On compact interior graph charts the pulled-back
values and first derivatives converge uniformly. The preliminary
weighted error on $B_2(z_\epsilon)$ is $O(\epsilon)$.
\end{proposition}
\begin{proof}
All constants in this construction may depend on the fixed
$W$. By \eqref{ASWT23inverse}--\eqref{Thinagain}, $W$
uniquely minimizes the ordered pair Dirichlet energy with its
outer data on $B_4$: the scalar obstacle component is $AP$,
and the common component is even harmonic. The fields extend
as Lipschitz functions to the closed half-balls of radius six.
For fixed $x'$, define the trial function by inversion of
\begin{equation}\label{ASWT28trial}
 t=y-\epsilon W^\sigma(x',y)/\beta_\sigma,
 \qquad u^{\rm tr}_\epsilon(x',t)=\beta_\sigma y,
 \qquad \sigma y>0.
\end{equation}
The derivatives of the two maps in $y$ lie between $1/2$ and
$3/2$ for small $\epsilon$. Their endpoints at $y=0$ are
ordered because
$TW^+/\beta_+\le TW^-/\beta_-$. Set the function to zero
between these endpoints. The radius-six extensions provide
the columns needed over $B_4$, including its spherical boundary.
Both inverse maps have bounded derivatives. The two formulas for $u^{\rm
tr}_\epsilon$ give zero at their respective endpoints, so extension by
zero across the gap gives a Lipschitz function.

Set $\mathcal T(t)\coloneqq \beta_+t^+-\beta_-t^-$.
The direct method gives a minimizer with the trial trace:
bounded energy and Poincar\'e give weak compactness in $H^1$,
strong $L^2$ convergence supplies an a.e. convergent subsequence,
and Fatou applies separately to the two open signs. We can choose
this minimizer to satisfy
\begin{equation}\label{ASWT28clamp}
 |\mathcal T^{-1}(u_\epsilon)-t|\le C\epsilon.
\end{equation}
Indeed the trial function lies between
$\mathcal T(t-C\epsilon)$ and $\mathcal T(t+C\epsilon)$.
Both bounding functions are planar minimizers. For Sobolev functions,
pointwise sorting of the gradients and phases gives
\[
 J(a\wedge b)+J(a\vee b)=J(a)+J(b).
\]
The traces are ordered. Minimality on both sides of this identity
therefore permits clipping at each bound and proves
\eqref{ASWT28clamp}.

On each phase $\Omega_{u_\epsilon}^\sigma$, put
$w_\epsilon^\sigma\coloneqq (u_\epsilon-\beta_\sigma t)/\epsilon$.
Define $P_\epsilon^\sigma$ to be $\nabla w_\epsilon^\sigma$ on that
phase and zero elsewhere. The energy identity at critical slopes \eqref{ASWT18identity}
and the trial comparison give
\begin{equation}\label{ASWT28upper}
 \limsup_{\epsilon\searrow0}
 \sum_{\sigma=\pm}\|P_\epsilon^\sigma\|_{L^2(B_4)}^2
 \le\sum_{\sigma=\pm}\int_{B_4^\sigma}|\nabla W^\sigma|^2.
\end{equation}
To verify this bound, the trial residual in its own sign is
exactly $W^\sigma(x',y)$. The inverse derivative matrix differs
from the identity by $O(\epsilon)$, the graphs have height
$O(\epsilon)$, and each point off $t=0$ eventually has the
correct sign. Boundedness of $W$ and its first derivatives gives
convergence of the integral of the squared gradient error by dominated
convergence. The integrand vanishes in the gap.

For every fixed $h>0$, \eqref{ASWT28clamp} puts the correct
phase throughout $\{\sigma t>h\}\cap B_4$ for small
$\epsilon$. The residuals are uniformly bounded there by \eqref{ASWT28clamp}. Weak $H^1$ compactness on these caps and then exhaustion
as $h\searrow0$ give a pair $w\in H^1(B_4^+)\times
H^1(B_4^-)$. On spherical caps away from the equator the trial
residuals converge uniformly to $W$, so weak trace convergence
gives precisely its outer data. The weak $L^2$ limit of the
extended gradients is the corresponding pair gradient off the
null plane.

To obtain the thin order, define the single Sobolev function
$q_\epsilon=(\mathcal T^{-1}(u_\epsilon)-t)/\epsilon$.
In the phase of sign $\sigma$ its vertical derivative is
$(P_\epsilon^\sigma)_n/\beta_\sigma$, and on the zero set
it is $-1/\epsilon$. Thus, on every interior base disk,
\[
 \begin{split}
 q_\epsilon(x',h)-q_\epsilon(x',-h)
 &=\int_{-h}^h\sum_{\sigma=\pm}
       (P_\epsilon^\sigma)_n/\beta_\sigma\,dt\\
 &\quad-\epsilon^{-1}\int_{-h}^h
                         \chi_{\{u_\epsilon=0\}}\,dt.
 \end{split}
\]
The first integral has $L^2$ norm at most $C\sqrt h$.
Test against nonnegative base functions, pass to weak traces at
fixed $h$ on slightly larger caps, and let $h\searrow0$.
The vertical $H^1$ trace estimate then yields
$Tw^+/\beta_+\le Tw^-/\beta_-$, the required order.
Writing $\mathcal D$ for the pair Dirichlet energy, minimality,
weak lower semicontinuity and \eqref{ASWT28upper} give
\[
 \mathcal D(W)\le\mathcal D(w)
 \le\liminf_{\epsilon\searrow0}\sum_{\sigma=\pm}\|P_\epsilon^\sigma\|_2^2
 \le\limsup_{\epsilon\searrow0}\sum_{\sigma=\pm}\|P_\epsilon^\sigma\|_2^2
 \le\mathcal D(W).
\]
Strict convexity with fixed outer data gives $w=W$; equality of
the norms upgrades weak to strong convergence of the extended
phase gradients on $B_4$, for the full family. The bounds \eqref{ASWT28clamp} and local compactness give strong phasewise values as well.

The pointwise bounds \eqref{ASWT28clamp}, the energy estimate and boundedness of the weights
give an original-frame weighted error $O(\epsilon)$ on $B_4$.
Both signs occur on opposite sides within $C\epsilon$ of the
midplane. The graph construction for a center that need not be a two-phase point in the proof of
Proposition~\ref{ApproxByTwoPhaseThinProp}, applied at this
radius, supplies both graphs over $|x'|\le2$, with
$C^{1,1/4}$ norm $O(\epsilon)$ after removing their intercepts.
The intercepts themselves are $O(\epsilon)$ by \eqref{ASWT28clamp}.
For any compact part of the equatorial disk in $B_4$
at distance at least $a>0$ from $\partial B_4$, cover it
by finitely many disks $B'_{h/2}(y')$, $h=a/4$.
On each $B_h(y',0)$ the rescaled weighted tolerance is
at most $C h^{-(n+1)/2}\epsilon$. By \eqref{ASWT28clamp}, both
phase boundaries meet $B_{h/2}(y',0)$ on its central vertical line
for small $\epsilon$, so the same construction applies. The graphs agree
on overlaps by the sign description and \eqref{ASWT28clamp}.
Estimate \eqref{eq:sheet-residual-gradient-bound} with this tolerance,
followed by rescaling and vertical integration from the
graphs, bounds the pulled-back residuals in $C^{1,1/4}$
on the inner charts with constants depending on $a,W$.
On compact subsets off the base use interior harmonic
estimates and \eqref{ASWT28clamp}.
Every limit agrees with $W$ away from the base by the preceding
strong convergence. Continuity then identifies its values and
first derivatives on the base as well. In particular,
\[
 f_\epsilon^\sigma/\epsilon
              \longrightarrow-TW^\sigma/\beta_\sigma
\]
locally uniformly.

It remains to locate a branch point of the minimizer. On the line
$x'=xe_1$, any fixed small $x>0$ has a strictly positive
limiting gap, since $P(x,0)=-x^{3/2}$. The common even mode,
when present, cancels from the gap. For fixed small $x<0$,
\[
 \partial_tW^+(xe_1,0)
                     =\tfrac32c_+A\sqrt{-x}>0.
\]
At a separated positive phase boundary the physical normal derivative
has magnitude $\beta_+$ by \eqref{eq:common-contact-excess}; its slope is
$O(\epsilon)$, so
$(\partial_tu_\epsilon-\beta_+)/\epsilon=O(\epsilon)$
there. The uniform derivative limit excludes separation at
this negative coordinate for small $\epsilon$. Between a
contact coordinate and a strict-gap coordinate lies an endpoint
of a component where $f_\epsilon^+>f_\epsilon^-$. At that
endpoint the phase boundaries meet, and separated boundary points approach
it, so it belongs to $\Gamma_{u_\epsilon}^*$ by
\eqref{eq:boundary-strata}. Letting the two fixed coordinates
approach zero along a diagonal selects $z_\epsilon\to0$.
Because $W(0)=0$ and the scaled graphs converge uniformly,
$(z_\epsilon)_n=o(\epsilon)$. Restriction to
$B_2(z_\epsilon)\subset B_4$ gives the preliminary error
there. No uniqueness of the chosen branch point is asserted.
\end{proof}

\subsection{Loss of weighted energy near the outer sphere}

\begin{proposition}\label{prop:collar-sharpness}
Fix $s\in(0,1)$ and equal positive weights in the plane.
For each $\ell\in[0,1]$ there is a sequence of minimizers
with branch points $z_j$ such that
\[
 \frac{\delta_{s,z_j}}{\sqrt{s}\,\delta_{1,z_j}}
 \longrightarrow\ell
\]
while the preliminary flatness and both absolute tests
tend to zero. Along the sequence constructed for $\ell$,
every best profile amplitude at radius one tends to $\ell/K$
and the limiting energy near the sphere in \eqref{ASWT28defect}
is $1-\ell^2$. In particular some energy may be lost at the sphere even if the limiting amplitude is
positive.
\end{proposition}
\begin{proof}
Use Proposition~\ref{prop:model-realization} with
$W^\sigma=m^\sigma_{A,e_1}+b h_k$, $A=1/K$, for fixed
$b,k$. Recenter at $z_\epsilon$. Strong gradient convergence
is preserved under these translations: insert the fixed limit
between the translated gradients, use the strong convergence on
$B_4$, and use translation continuity of the fixed $L^2$ limit
on smaller balls. The weights converge uniformly to $\beta|t|$
by \eqref{ASWT28clamp}. In the first-order tangential fitting moment the
two profile terms cancel by reflection, while $\partial_xh_k$
is odd in $x$. The mass denominator stays positive. The exact
normal formula following Definition~\ref{DefClassN} therefore
gives $\nu_{r,z_\epsilon}=e_t+o(\epsilon)$ at the unit and
every fixed smaller radius. Rotating to these normals through the smallest angle
changes normalized values and gradients by $o(1)$; for values
the translation also uses $(z_\epsilon)_n=o(\epsilon)$.

At equal weights $\mu=0$, so the profile gradient has weighted
squared norm $K^2A^2=1$. The cross term with $h_k$ vanishes
on every concentric disk: reflection changes the sign of the
profile's horizontal derivative and of the harmonic mode's
vertical derivative in exactly the two complementary terms.
Homogeneity and \eqref{ASWT28mode} now give
\begin{equation}\label{ASWT28bad}
 \frac{\delta_{1,z_\epsilon}}\epsilon\longrightarrow
                         \sqrt{1+b^2},\qquad
 \frac{\delta_{s,z_\epsilon}}\epsilon\longrightarrow
                         \sqrt{s+b^2s^{2k-2}}.
\end{equation}
The second limit also holds without refitting the first frame.
In general a mode of degree $l$ contributes $s^{2l-2}$ to
the squared norm after the spatial dilation by $s$.

The unit normalized value pair tends to
$(m_{A,e_1}+b h_k)/\sqrt{1+b^2}$. Its profile test at
amplitude $A/\sqrt{1+b^2}$ costs
$b\|h_k\|_2/\sqrt{1+b^2}$, and the transverse test is zero.
In fact every best parameter tends to
$(A/\sqrt{1+b^2})e_1$ for fixed $b,k$. On the flat pair the
common harmonic field is orthogonal to every signed reflected
profile; the remaining least-squares problem has this unique
minimum, since the two traces identify the oriented profile.
The actual-domain amplitudes are bounded by the norm of the
model on a fixed inner half-ball. On bounded parameter sets,
vanishing graph heights and bounded residuals give uniform
convergence of the pairings and model norms. Compactness
therefore transfers the unique minimum to all minimizing
parameters.

Let $k\to\infty$ through even integers and choose
$\epsilon(k)$ sufficiently small that all the preceding limits,
the preliminary error and the errors of the two absolute tests
have their stated limits. For fixed $b\ge0$,
\[
 \frac{\delta_{s,z_{\epsilon(k)}}}
           {\sqrt{s}\,\delta_{1,z_{\epsilon(k)}}}
 \longrightarrow\frac1{\sqrt{1+b^2}}=\ell.
\]
This realizes any $0<\ell\le1$ by taking
$b=(\ell^{-2}-1)^{1/2}$.
The endpoint $\ell=0$ is obtained by taking, for example,
$b=k$ before the final choice of $\epsilon(k)$; for every
fixed $s<1$, $k^2s^{2k-3}\to0$, and
$b\|h_k\|_2/\sqrt{1+b^2}\le\|h_k\|_2\to0$.
In both cases choose the diagonal so that all best unit
amplitudes differ from $A/\sqrt{1+b^2}$ by at most $1/k$.
They tend to $A\ell$, and \eqref{ASWT28defect} gives
the collar energy $1-\ell^2$.
\end{proof}

We call the case $W^\sigma=m^\sigma_{A,e_1}$ in
Proposition~\ref{prop:model-realization} the \emph{pure profile}
case. This means that the prescribed pair has no additional
common harmonic term in the original coordinates.
\begin{remark}[Pure profiles and unequal weights]
\label{rem:realized-common-tilt}
For the pure realization with arbitrary positive weights in
any dimension $n\ge2$, the original-frame optimal direction and
unit minimum satisfy
\[
 \nu_{1,z_\epsilon}
     =e_n+\epsilon\mu A e_1+o(\epsilon),\qquad
 \delta_{1,z_\epsilon}/\epsilon\longrightarrow KA=1.
\]
Indeed the masses, gradient moments and minimum converge by the
strong convergence in Proposition~\ref{prop:model-realization};
their tangential moment is $W_0\mu A e_1$ by
\eqref{ASWT28constants}. Expanding the normalized moment vector
at $W_0e_n$ gives the displayed direction and the last line of
\eqref{ASWT28constants} gives the minimum. Choose the rotation through the smallest angle with $O_\epsilon e_n=\nu_{1,z_\epsilon}$, so that
$O_\epsilon\to I$ in the fixed axes. Subtracting its plane
changes the residual, before division by
$\delta_{1,z_\epsilon}/\epsilon$, by
\[
 \frac{\beta_\pm(e_n-\nu_{1,z_\epsilon})
                      \cdot O_\epsilon x}{\epsilon}
            \longrightarrow-\beta_\pm\mu A x_1.
\]
Thus the optimizing-frame limiting pair is exactly
$m^\sigma_{A,e_1}-\beta_\sigma\mu A x_1$, as required by
\eqref{ASWT28defect}. The common tangential tilt is present
when the weights are unequal.

Use the same rotation convention at every fixed smaller radius $s$.
The pure profile has factor
$\sqrt{s}$ before normalization. Repeating the same moment
calculation gives $\delta_{s,z_\epsilon}/\epsilon\to\sqrt{s}$.
Consequently its amplitude after normalization by the new
minimum remains $A$, together with the same fitted common tilt.
No weighted energy is lost at the unit sphere. These limits persist under
tangential shifts tending to zero in the fitted axes, by
translation continuity on the interior charts.
\end{remark}

%% file: sections/11_isolated_contact.tex
\subsection{Isolated contact and the need for relative approximation}

Isolated contact of two analytic curves is one of the planar
possibilities in \cite[Theorem~1.6(b.1) and Corollary~1.7]{DSV2025}.
We construct an isolated contact in three dimensions by prescribing
two analytic graphs. The local existence step is the
Cauchy--Kovalevskaya theorem \cite[Section~4.6.3]{EvansPDE}.
To verify minimality we use the classical Weierstrass method
of a field of extremals, reviewed for local functionals in
\cite[Section~3]{CEFN}. Vertical translations of each harmonic
function supply the family of extremals, and its normal derivative
on the graph determines the volume term.
\begin{proposition}\label{prop:isolated-contact}
Let $n=3$, $x'=(x_1,x_2)$, $t=x_3$, and
$\lambda_+=\lambda_-=1/2$, so that
$\beta_+=\beta_-=\beta=1/\sqrt2$ and $c_+=c_-=1$.
For every even integer $k\ge2$ and $0<\kappa\le1/2$,
put
\[
 h_i(x',t)\coloneqq \operatorname{Re}(x_i+it)^k,
 \qquad H_k\coloneqq h_1+\kappa h_2 .
\]
There is a neighborhood of zero on which a minimizer
of \eqref{eq:energy} has the exact phase boundaries
\begin{equation}\label{ASWT30sheets}
 t=f^\pm(x')=\pm H_k(x',0)/\beta.
\end{equation}
Its branch set in this neighborhood is $\{0\}$.
In particular it does not equal a relatively open
piece of a manifold of codimension two.

For every sufficiently small $r>0$, the minimizing
normal in \eqref{DefOfNUrz} is exactly $e_3$ and the
minimum $\delta_{r,0}$ is positive. Define
\[
 L(H)^2\coloneqq \int_{B_1}\beta|t|\,|\nabla H|^2,
 \qquad L_k^*\coloneqq L(H_k)>0.
\]
The signed residuals, in this fixed minimizing frame,
satisfy
\begin{equation}\label{ASWT30high}
 \frac{\delta_{r,0}}{r^{k-1}}\longrightarrow L_k^*,
 \qquad
 v_{r,0}^\pm\longrightarrow\mp H_k/L_k^*
 \quad\hbox{on }B_1^\pm .
\end{equation}
The convergence holds strongly for values and for
phasewise gradients in $L^2$, with zero extension
from each respective sign.

For each fixed $k$ one can choose $\kappa>0$ so that
the limiting projected derivative error in direction
$e_1$ is at most $1/k$, while the limiting value error
in \eqref{DefOfXIrz} is at most $C/k$. Consequently,
given any positive absolute thresholds, one fixed
minimizer satisfies both tests
\eqref{DefOfXIrz}--\eqref{ControllinNablaBis}, with
arbitrarily small actual excess, at every sufficiently
small radius. Its best pure profile amplitude is
nevertheless positive at all these radii. Its limiting
pair is not a nonzero profile of degree $3/2$, and
no horizontal unit vector makes its transverse
derivative vanish.
\end{proposition}

Figure~\ref{fig:isolated-contact} shows the phase boundaries and their
gap in the quadratic example.
\input{figures/12_isolated_contact}

\begin{proof}
We first construct analytic harmonic fields near the
prescribed phase boundaries. For either polynomial graph
$f=f^\sigma$, seek a harmonic function $w=w^\sigma$
with
\[
 w(x',f(x'))=0,\qquad
 \partial_{\nu_f}w(x',f(x'))=\beta,
 \qquad
 \nu_f=\frac{(-\nabla'f,1)}{(1+|\nabla'f|^2)^{1/2}}.
\]
This is a local construction of a field across the
graph; no regularity of an unknown free boundary is
assumed. Set $s\coloneqq t-f(x')$, $W(x',s)=w(x',s+f(x'))$,
and $J^2=1+\sum_i f_i^2$. The equation and Cauchy data
become
\begin{equation}\label{eq:isolated-analytic-data}
 \begin{gathered}
 J^2W_{ss}=-\Delta'W+2\nabla'f\cdot\nabla'W_s
                         +(\Delta'f)W_s,\\
 W(x',0)=0,\qquad W_s(x',0)=\beta/J.
 \end{gathered}
\end{equation}
We choose the square root $J$ positive at zero. Since $J^2(0)=1$,
we can solve the equation for $W_{ss}$ with analytic coefficients
near zero. The initial data are analytic and $\{s=0\}$ is
noncharacteristic. The Cauchy--Kovalevskaya theorem therefore
gives a unique real analytic solution near zero. In particular
$w_t(0)=\beta$, so $w_t>0$ in a smaller neighborhood.

On the graph, $w_t=\beta/J$ and
$\nabla'w=-w_t\nabla'f$. Since $f$ is homogeneous
of degree $k$, Taylor expansion along vertical
segments gives
\[
 w(x',0)=-\beta f(x')+O(|x'|^{k+1}),\qquad
 w_t(x',0)=\beta+O(|x'|^k).
\]
For the first identity use $J-1=O(|x'|^{2k-2})$
and the boundedness of $w_{tt}$; for the second use
$w_t(x',0)-w_t(x',f)=O(|f|)$ and $2k-2\ge k$.
A harmonic Taylor polynomial is determined by its
value and vertical derivative at $t=0$, since its
successive vertical derivatives satisfy
$\partial_t^2=-\Delta'$. Thus
\begin{equation}\label{ASWT30jet}
 w^\sigma(x)=\beta t-\sigma H_k(x)+O(|x|^{k+1}),
 \qquad
 \nabla w^\sigma=\beta e_3-\sigma\nabla H_k+O(|x|^k).
\end{equation}
All constants here may depend on $k,\kappa$.
The data and equation are invariant under each
horizontal reflection. Analytic uniqueness therefore
makes both fields even in $x_1$ and in $x_2$.

We next verify minimality against all Sobolev
competitors. For either field let $g=\sigma w^\sigma$.
Choose a box where $|g_t|\ge\beta/2$ and then a
smaller concentric ball $D$. There is $M_0>\sup_Dg^+$
such that, for every $x'$ in the projection of $D$
and every $0\le z\le M_0$, the unique level
$g(x',t_z(x'))=z$ lies in the box. To make this
choice, first take a fixed height range in the box;
monotonicity supplies a uniform interval of level
values for all nearby $x'$. Shrinking $D$ makes its
positive values smaller than the upper endpoint.
Nonnegative competitors may be truncated at $M_0$
without changing their trace or increasing their
energy. Define, for $x\in D$,
\[
 P_0(x,z)=\nabla g(x',t_z(x')).
\]
At fixed $z$ this field is independent of the physical
coordinate $x_3$. The inverse identities
$\partial_i t_z=-g_i/g_t$ and
$\partial_z t_z=1/g_t$, and harmonicity of $g$, yield
\[
 \operatorname{div}_xP_0
 =\Delta'g-\sum_{i=1}^2g_{it}g_i/g_t
 =-\partial_z(|P_0|^2/2).
\]
Moreover $|P_0(x,0)|=\beta$. For $0\le v\le M_0$
the Sobolev chain rule and completion of the square give
\begin{equation}\label{ASWT30cal}
 \begin{split}
 \operatorname{div}_x\int_0^{v(x)}P_0(x,z)\,dz
 &=P_0(x,v)\cdot\nabla v
                  +(\beta^2-|P_0(x,v)|^2)/2\\
 &\le\tfrac12|\nabla v|^2
                    +\tfrac12\beta^2\chi_{\{v>0\}}.
 \end{split}
\end{equation}
On $\{v=0\}$ both sides vanish almost everywhere;
on $\{v>0\}$ the inequality is square completion.
Equality holds for $v=g^+$ because $t_{g(x)}(x')=x_3$ wherever
$g>0$. The integral of the divergence depends only
on the trace: for two bounded competitors with the
same trace the difference of the displayed vector
fields lies in $H^1_0(D;\mathbb R^3)$, and its
divergence has integral zero by approximation with
compactly supported smooth fields. This proves
one-phase minimality for $g^+$, also when $g_t<0$.

Now define
\[
 u\coloneqq (w^+)^+-(-w^-)^+ .
\]
The superscripts on $w^\sigma$ index the two analytic
fields. The sets where their respective contributions to $u$ are nonzero are $t>f^+(x')$ and
$t<f^-(x')$, respectively. They are disjoint because
$H_k(x',0)=x_1^k+\kappa x_2^k\ge0$. Every signed competitor
$v$ has the corresponding traces on its positive and negative parts.
Writing $J_\beta$ for the one-phase energy with penalty $\beta^2/2$,
applying \eqref{ASWT30cal} separately to the two signs gives
\[
 \begin{aligned}
 J_D(v)&=J_\beta(v^+;D)+J_\beta(v^-;D)\\
 &\ge J_\beta((w^+)^+;D)+J_\beta((-w^-)^+;D)=J_D(u).
 \end{aligned}
\]
The same argument applies on every smaller ball. The phase boundaries
meet precisely at zero, and every
other point of either phase boundary is one-phase. Hence
$\Gamma_u''=\Gamma_u^*=\{0\}$ locally. This singleton
cannot equal an open piece of a one-dimensional
manifold, even though it is contained in many such
manifolds.

We now compute the minimizing direction and the errors in the two tests.
On each sufficiently small centered ball, the moment
\[
 \sum_{\sigma=\pm}\beta\int_{B_r\cap\Omega_u^\sigma}|u|\nabla u
\]
has zero horizontal components by reflection. Its vertical
component is strictly positive by vertical monotonicity
and the presence of both phases. Expansion of
\eqref{DefOfNUrz} thus makes $e_3$ the unique minimizing
normal. Write $L_i\coloneqq L(h_i)$. Symmetry gives $L_1=L_2>0$,
and the triangle inequality gives
$L_k^*\ge(1-\kappa)L_1\ge L_1/2$.

For $u_r(x)=u(rx)/r$, the graph heights are
\[
 f_r^\sigma(x')=\sigma r^{k-1}H_k(x',0)/\beta.
\]
On either actual phase, \eqref{ASWT30jet} gives
\[
 \frac{u_r-\beta t}{r^{k-1}}
       =-\sigma H_k+O_k(r),\qquad
 \frac{\nabla u_r-\beta e_3}{r^{k-1}}
       =-\sigma\nabla H_k+O_k(r),
\]
uniformly on the closed unit ball. The corresponding
analytic fields are defined across the phase boundaries, so these
uniform estimates apply on the varying phase domains.
The weights $|u_r|$ tend uniformly to $\beta|t|$, and
the phase indicators tend almost everywhere to the
half-ball indicators. Dominated convergence in the
minimizing integral proves \eqref{ASWT30high}, including
positivity of $\delta_{r,0}$ for small $r$. The same
argument for the bounded residuals and their phasewise
gradients gives the asserted strong convergence after
zero extension. The gradients are taken before this
extension; no global Sobolev assertion across the
interfaces is used. Testing the critical pair on the
double ball also gives a preliminary $F$ tolerance
tending to zero.

The value-to-energy ratio is explicit. In polar
coordinates in $(x_1,t)$, integration in $x_2$ gives
\begin{equation}\label{ASWT30ratio}
 \frac{\|h_1\|_{L^2(B_1)}^2}{L_1^2}
 =\frac{\pi}{4\beta k^2}
   \frac{\int_0^1 s^{2k+1}\sqrt{1-s^2}\,ds}
        {\int_0^1 s^{2k}\sqrt{1-s^2}\,ds}
 \le\frac{\pi}{4\beta k^2}.
\end{equation}
Here the angular integral of $\cos^2(k\theta)$ is
$\pi$, that of $|\sin\theta|$ is $4$, and
$|\nabla h_1|^2=k^2s^{2k-2}$. Consequently
$\|H_k\|_2/L_k^*\le C/k$, with $C$ independent of
$k,\kappa$. For fixed $k$ choose $\kappa>0$ so small
that
\[
 2\kappa\|\partial_2h_2\|_2/L_1\le1/k.
\]
Since $B_{e_1}$ projects onto the $x_2$ direction,
this bounds the limiting projected derivative norm
by $1/k$. Use the same direction $e_1$ and the trial
amplitude $A=1/k$ for the value test. Its error is
at most $C/k$ by the preceding value estimate and
the fixed norm of the unit profile.

For each fixed $k,\kappa$, the actual graph shears
tend to the identity in $C^1$ as $r\searrow0$.
The strong limits already proved therefore transfer
both estimates to the physical tests
\eqref{DefOfXIrz}--\eqref{ControllinNablaBis}.
For prescribed positive thresholds $\varepsilon_v,\varepsilon_\nabla$,
choose in order
\[
 \begin{gathered}
 k\in2\mathbb N:\quad C/k<\varepsilon_v/2,\quad
 1/k<\varepsilon_\nabla/2;\\
 \kappa=\kappa(k)>0;\qquad
 r_0=r_0(k,\kappa,\varepsilon_v,\varepsilon_\nabla)>0.
 \end{gathered}
\]
Construct the local minimizer after choosing $k,\kappa$.
The two tests then hold for every $0<r<r_0$, while the actual
excess and preliminary double-ball tolerance tend to zero.
Restriction and dilation give the unit-scale class of
Definition \ref{DefClassN}. The neighborhood of the
initial construction may depend on $k,\kappa$;
it is chosen before these small radii.

We next show that the minimizing amplitude is strictly positive. On $B_1^+$ write
$P\coloneqq P(x_1,t)$. Green's identity and the two homogeneity
degrees give
\begin{equation}\label{eq:isolated-positive-pairing}
 (3/2-k)\int_{\partial B_1\cap\{t>0\}}H_kP
       =\int_{B'_1}H_k\,\partial_tP>0.
\end{equation}
Indeed $\partial_tH_k=0$ on $t=0$,
$H_k(x',0)\ge0$, and $\partial_tP$ is positive on
$x_1<0$ and zero on $x_1>0$. The edge contributes no
extra term: remove a narrow neighborhood, use the
bounded first derivatives, and let its width vanish.
Since $k>3/2$, radial integration of
\eqref{eq:isolated-positive-pairing} gives
$\int_{B_1^+}(-H_k)P>0$. Reflection gives the same
positive pairing between the lower residual and its
signed profile. Strong convergence and convergence of
the shears preserve positivity for every sufficiently
small $r$. For direction $e_1$, minimizing the quadratic
value error in $A\ge0$ thus gives $A>0$ and a value
strictly below the error at $A=0$. A global best pure
fit exists as in Definition \ref{DefClassN}, and none
can have zero amplitude. The norm of its unit-amplitude
profile is bounded below uniformly in direction for
small $r$; comparison with $A=0$ bounds its amplitude
by $C\|v_{r,0}\|_2$. In successive limits $r\searrow0$
and $k\to\infty$, these positive amplitudes can therefore
tend to zero.

Finally, the nonzero homogeneous polynomial pair of
degree $k$ in \eqref{ASWT30high} cannot equal a pair of
degree $3/2$. If its transverse derivative vanished
for some horizontal unit vector, a nonzero
horizontal vector $a$ perpendicular to that direction
would satisfy $a\cdot\nabla'H_k\equiv0$. Restriction
to $t=0$ would give
\[
 k a_1x_1^{k-1}+\kappa k a_2x_2^{k-1}\equiv0,
\]
forcing $a_1=a_2=0$. This is impossible. All these
derivative statements concern the signed fields
separately. Their limiting transverse directions are
tangent to the interface plane and introduce no
normal jump term.
\end{proof}

\begin{remark}\label{rem:planar-isolated-contact}
In dimension two take $H_k(x,t)=\operatorname{Re}(x+it)^k$
with even $k\ge2$ and omit $\kappa h_2$ throughout the
construction. The phase boundaries again meet only at zero, the same divergence inequality proves minimality among all signed
competitors,
and its positive actual minimum and signed residuals
have the limits \eqref{ASWT30high} with $L(H_k)$.
The planar calculation \eqref{ASWT28mode} gives,
equivalently,
\[
 \frac{\|H_k\|_{L^2(B_1)}^2}{L(H_k)^2}
   =\frac{\pi(2k+1)}{4\beta k^2(2k+2)}\longrightarrow0.
\]
The transverse projection is identically zero because
there is no horizontal direction perpendicular to the profile direction. The positive-pairing argument above
still gives a positive best pure amplitude. Thus the
absolute tests do not force the degree-$3/2$ limiting
profile even in the plane. An isolated point is a
zero-dimensional manifold, so in dimension two this
example concerns the profile conclusion, whereas the
three-dimensional construction also excludes the
asserted manifold equality under absolute tests alone.
\end{remark}

%% file: figures/12_isolated_contact.tex
\begin{figure}[htbp]
\centering
\begin{tikzpicture}[asw,x=1.05cm,y=1.05cm]
\begin{scope}
\fill[aswGray!14] plot[domain=-1:1,samples=35] (\x,{sqrt(2)*\x*\x})
     -- plot[domain=1:-1,samples=35] (\x,{-sqrt(2)*\x*\x}) -- cycle;
\draw[axisline] (-1.30,0)--(1.47,0) node[right] {$x_1$};
\draw[axisline] (0,-1.47)--(0,1.58) node[above] {$t$};
\draw[plusline] plot[domain=-1:1,samples=35] (\x,{sqrt(2)*\x*\x});
\draw[minusline] plot[domain=-1:1,samples=35] (\x,{-sqrt(2)*\x*\x});
\fill[aswInk] (0,0) circle (1.7pt);
\node[anchor=west,text=aswBlue] at (.98,1.34) {$f^+$};
\node[anchor=west,text=aswRed] at (.98,-1.34) {$f^-$};
\node at (0,-1.98) {Section $x_2=0$};
\end{scope}
\begin{scope}[xshift=6cm]
\draw[axisline] (-1.30,0)--(1.47,0) node[right] {$x_1$};
\draw[axisline] (0,-1.47)--(0,1.58) node[above] {$x_2$};
\foreach \a in {.32,.60,.91}{
  \draw[aswGray,semithick] (0,0) ellipse [x radius=\a,y radius={1.414214*\a}];
}
\fill[aswInk] (0,0) circle (1.7pt);
\node at (0,-1.98) {Level curves of $f^+-f^-$};
\end{scope}
\end{tikzpicture}
\caption{Isolated contact in Proposition~\ref{prop:isolated-contact}, for $k=2$
and $\kappa=1/2$. In the vertical section the sheets are
$t=\pm x_1^2/\beta$. In the horizontal plane their gap is
$2(x_1^2+x_2^2/2)/\beta$. Its positive levels are ellipses and its
zero level consists of the point at the origin.}
\label{fig:isolated-contact}
\end{figure}
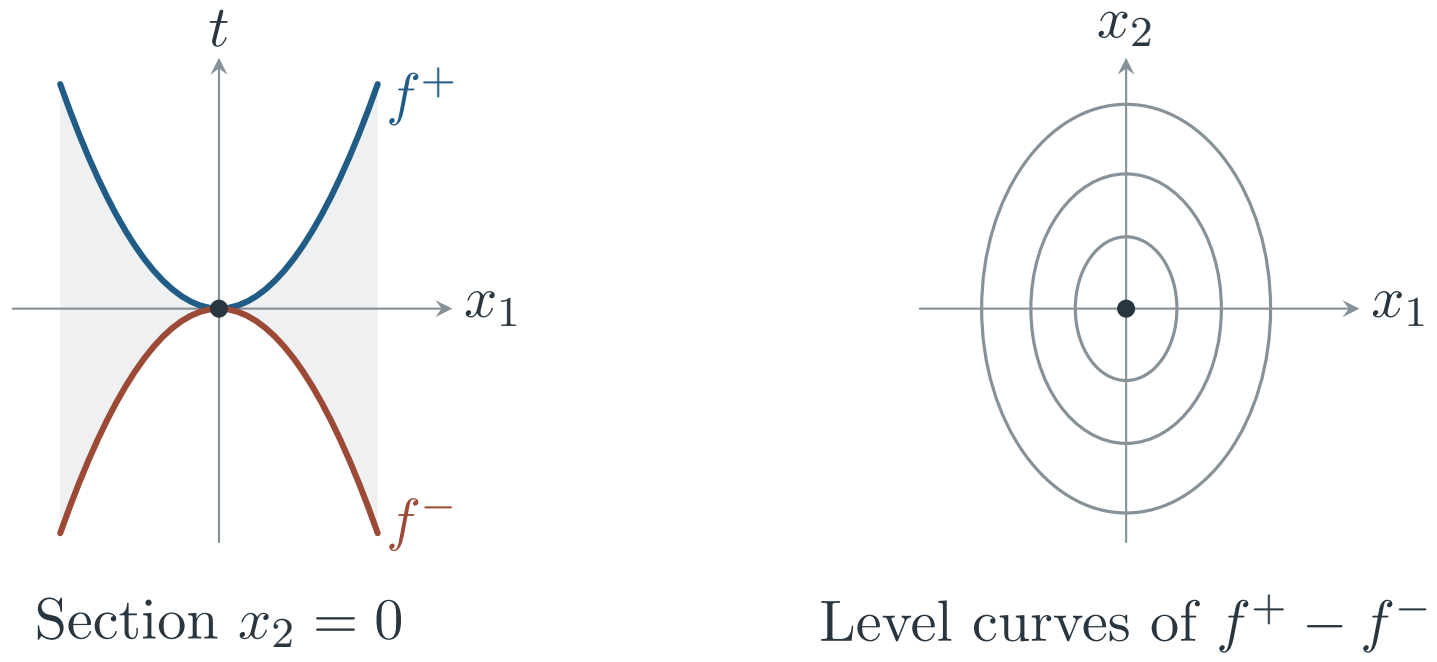

%% file: sections/11_fit_limits.tex
\subsection{Tolerances, optimal normals and displaced centers}

We use Proposition~\ref{prop:model-realization} to examine two
changes in the normalization. First we divide by an upper bound
for the weighted error. We then keep the exact minimum and move
the center away from the branch point.

\begin{example}[An upper tolerance and the actual minimum]
\label{ex:tolerance-and-minimum}
Use the planar construction with equal weights and a pure profile of
Proposition~\ref{prop:model-realization}, recentered at its branch
points and expressed in the coordinates obtained by rotating $e_n$ through the smallest angle to
each minimizing normal. Write
$\varepsilon$ for the construction parameter and $d=2\varepsilon$.
The critical weighted error is at most $d$ for small $\varepsilon$,
the signed value error with divisor $d$ and amplitude $1/(2K)$ tends
to zero, and the transverse test is zero. However,
\[
 \delta_{1,0}/d\longrightarrow\tfrac12,
 \qquad A_{\rm best}\longrightarrow1/K
\]
when the best profile is computed with the true divisor
$\delta_{1,0}$. These limits follow from
Remark~\ref{rem:realized-common-tilt}; convergence of every best
profile follows from the parameter compactness argument in
Proposition~\ref{prop:collar-sharpness} with $b=0$.
Thus an admissible upper tolerance need not approach the actual
minimum, and changing the divisor changes the fitted amplitude.
For an exact critical contacting plane through the observation
center the numerator of the residual vanishes in each phase
in the minimizing coordinates. Thus the actual minimum is zero. Every positive number
is an admissible tolerance and a sufficiently
small positive trial amplitude has arbitrarily small absolute value
error. Positivity of the tolerance alone does not supply positivity
of the minimum.
\end{example}

\begin{example}[The first-order common tilt]
\label{ex:unequal-weight-normal}
For unequal weights use the construction with a pure profile in its original vertical
frame. Let $L_1$ exceed the limit of its vertical weighted error
divided by $\varepsilon$, and set $d\coloneqq L_1\varepsilon$. The value
error with this divisor and amplitude $1/(KL_1)$ tends to zero;
in dimension two the transverse test again vanishes. The exact
moment computation in Remark~\ref{rem:realized-common-tilt} gives
\[
 \frac{|\nu_{1,z_\varepsilon}-e_n|}{d}
       \longrightarrow\frac{|\mu|}{KL_1}>0.
\]
The last inequality uses the characterization of $\mu$ in
\eqref{ASWT28constants}. Hence the minimizing normal before accounting for the common linear term can
change at first order in the tolerance even when the value error tends to zero. Subtracting the common tangential tilt accounts
for this term.
\end{example}

\begin{example}[The cost of a displaced center]
\label{ex:displaced-center}
Use the planar construction with equal weights and a pure profile at a branch point in
the coordinates obtained by rotating to the minimizing normal, and displace the observation center by $h e_1$,
where $0<|h|<1/4$. For each fixed $0<r\le1$, put $t\coloneqq h/r$ and
define on the two half-disks
\[
 M_t^\pm(y)=\pm c_\pm P(y_1+t,\pm y_n),\qquad
 k(t)^2=\sum_{\sigma=\pm}\beta_\sigma
       \int_{B_1^\sigma}|y_n|\,|\nabla M_t^\sigma|^2.
\]
Then $k(t)>0$, $k(0)=K$ and $k$ is continuous. The minimum and
normalized signed residual at the displaced center obey
\begin{equation}\label{ASWT29translate}
 \frac{\delta_{r,h e_1}}{\varepsilon}
      \longrightarrow \sqrt r\,k(t)/K,
 \qquad v_{r,h e_1}\longrightarrow M_t/k(t)
\end{equation}
in the unit value norm, with strong $L^2$ convergence of the gradients on the two phases. Here the
coordinates already have their origin at the chosen branch point.
All the rescaled balls lie within the larger realization domain.

Indeed homogeneity gives $\sqrt r\,M_t/K$ before normalization.
Strong gradient convergence on the larger ball is preserved under
translation by inserting the fixed limit and using its $L^2$
translation continuity. The graph heights converge uniformly, so
the weights tend to $\beta_\pm|y_n|$. Reflection cancels the
tangential moment for the shifted pair as well. The new normal
therefore differs from the original one by $o(\varepsilon)$.
In the new minimizing coordinates its plane correction after division
tends to zero. The normal
moment formula and its energy minimum prove both limits in
\eqref{ASWT29translate}. Positivity of $k(t)$ follows because the
shifted profile has a nonzero gradient on an interior open set.

Let $b(t)$ be the distance in the unaveraged pair $L^2$ norm on
the half-disks from $M_t/k(t)$ to the centered profile family
\[
 \{(c_+aP(\eta y_1,y_n),-c_-aP(\eta y_1,-y_n)):
                           a\ge0,\ \eta\in\{-1,1\}\}.
\]
For $t\ne0$
this distance is positive. Equality with a nonzero centered profile
on an open half-disk would give equality of the traces and their
edges. If $|t|<1$, those edges have different positions; if
$|t|\ge1$, the shifted trace has no interior edge while the
centered nonzero profile has one. The zero profile is excluded
by the interior values. An affine common field cannot change this
conclusion, since it disappears from the reflected difference.
Attainment follows by compactness of the two directions and
boundedness of any minimizing amplitude, whose unit-model norm is
fixed and positive. The corresponding physical best errors converge:
their amplitudes are bounded on an inner half-ball, and the pairings
and model norms converge uniformly on bounded parameter sets by
the vanishing graph heights and bounded residuals.

For small $t$, the minimizing orientation is $e_1$ and its amplitude
is positive. The opposite ray has positive distance at $t=0$,
whereas the projection coefficient on the $e_1$ ray is positive
and varies continuously. Translation is differentiable in this
$L^2$ norm because $P$ has bounded continuous first derivatives
on the relevant compact sets. On the minimizing ray one has
$b(t)=\operatorname{dist}(M_t,\mathbb R_+M_0)/k(t)$.
Using $M_t=M_0+t\partial_1M_0+o_{L^2}(|t|)$ and $k(t)\to K$,
the orthogonal projection removes the component parallel to $M_0$.
It follows that
\begin{equation}\label{ASWT29sharp}
 b(t)=\frac{\operatorname{dist}(\partial_1M_0,\R M_0)}{K}
                  |t|+o(|t|).
\end{equation}
The coefficient is positive, since $\partial_1M_0$ and $M_0$
have different nonzero homogeneities. Consequently the ratio of
the best value errors at radii $s$ and $1$ about the same displaced
center tends to $1/s$ as first $\varepsilon\searrow0$, then
$h\to0$, for each fixed $0<s<1$. This pair norm is the norm in
the value estimate \eqref{DefOfXIrz}. A diagonal choice can also ensure
$\delta_{1,h e_1}=o(|h|)$ and an $o(|h|)$ error in both limiting
value fits. Thus the failure of improvement at these prescribed
centers persists when the true minimum is used. At the actual
branch center the construction with a pure profile instead has
$\delta_{s,0}/\delta_{1,0}\to\sqrt s$.
\end{example}

%% file: sections/appendix_independent_estimates.tex
\appendix
\section{Independent measure and geometric estimates}
\label{sec:independent}

We first derive the representation \eqref{RadonDer} from bounds on the measures $\Delta u^\pm$.
Using rectifiability and planar blow-ups,
Corollary~\ref{ASWfluxdensity} gives the lower bound on the density
in the formula
\[
 \Delta u^\pm=q_\pm\HH^{n-1}\lfloor\Gamma_u^\pm,
 \qquad q_\pm\ge\beta_\pm\quad
      \HH^{n-1}\text{-almost everywhere on }\Gamma_u^\pm .
\]

This lower bound already requires more than inner stationarity.
Indeed, for $\lambda_\pm=\lambda$ and $0<a<\sqrt2\lambda$, the
function $u=ax_n$ is stationary under domain variations since both
the gradient and the bulk potential are constant almost everywhere.
Yet $q_+=q_-=a<\sqrt2\lambda$ on the plane.

Proposition~\ref{ASWlocalvalues} uses the measure bounds to
estimate local values and traces. Subsection~\ref{subsec:onephase-estimates}
treats nonnegative one-phase minimizers.
Proposition~\ref{ASWrefittedcenter} changes the center and fits
the gradients and translations on a smaller ball. For these new fits,
the Alt--Caffarelli--Friedman comparison controls the translations.
The resulting height bound allows us to apply
Proposition~\ref{ASWT18uniform} to obtain \eqref{ASWT18actualenergy}. Corollary~\ref{cor:refitted-limiting-system}
then applies Theorem~\ref{thm:original-limiting-alternatives} to
the new data. The slice and cube estimates in
Subsection~\ref{subsec:physical-cubes} give a separate bound
\eqref{eq:slab-energy-bound}, which need not be uniform after
division by $d^2$.

\subsection{Phase measures and perimeter}

The measure estimates and the representation below are the
counterparts of Alt--Caffarelli \cite[Theorem~4.3]{AC} and
Alt--Caffarelli--Friedman \cite[Theorems~7.2 and~7.3]{ACF}.
We give the argument for the two positive weights in
\eqref{eq:energy}. Each measure is taken on the boundary of its
own phase, since the two boundaries can be disjoint.

\begin{lemma}\label{ASWphasemeasures}

For a minimizer define the positive Radon measures
\[
 \mu_\pm=\Delta u^\pm,\qquad \mu=\mu_++\mu_-.
\]
On each compact interior region, with an interior Lipschitz bound
$L$ on a larger region, there are $c,C>0$ such that
\begin{equation}\label{ASWphasebounds}
 c r^{n-1}\le\mu_\pm(B_r(x))\le C r^{n-1}
 \quad\hbox{if }x\in\Gamma_u^\pm,
\end{equation}
for balls whose doubles stay in the larger region. Constants depend
on $n,L,\lambda_\pm$ and the distance of the smaller region from the boundary of the larger one.
The upper bound holds also for centers off the corresponding boundary.
Each $\mu_\pm$ is supported exactly on $\Gamma_u^\pm$ locally;
$\mu$ is supported on $\Gamma_u$. The signed measure $\Delta u=\mu_+-\mu_-$ can have cancellation on the free boundary.
\end{lemma}
\begin{proof} Subharmonicity gives positivity, and harmonicity in
the phases and in their complements away from the boundary gives
the support inclusion. A cutoff $\eta=1$ on $B_r$, supported in
$B_{2r}$, with $|\nabla\eta|\le C/r$, gives
\[
 \mu_\pm(B_r)\le\int\eta\,d\mu_\pm
 =-\int\nabla u^\pm\cdot\nabla\eta\le C_n Lr^{n-1}.
\]
If the lower bound fails for fixed $L,\lambda_\pm$, rescaling gives
\[
 \begin{gathered}
 w_j\ge0\text{ in }B_2,\qquad w_j(0)=0,\qquad
 \operatorname{Lip}(w_j)\le L,\\
 \sup_{B_{1/2}}w_j\ge c_n\lambda_\pm/2,\qquad
 \Delta w_j(B_1)\longrightarrow0.
 \end{gathered}
\]
A uniformly convergent subsequence satisfies
\[
 w\ge0,\qquad w(0)=0,\qquad \Delta w=0\text{ in }B_1,
 \qquad \sup_{B_{1/2}}w\ge c_n\lambda_\pm/2>0,
\]
contrary to the strong minimum principle.
This proves the lower bound and hence equality of supports.
For the admissible affine minimizer $u=a x_n$ with equal weights
and $a\ge\sqrt2\lambda$, one has
$\Delta u=0$, but $\mu=2a\mathcal H^{n-1}\lfloor\{x_n=0\}$.
\end{proof}

\begin{corollary}\label{previousstep3FinPer}
The phases have locally finite perimeter in $B_1$, and
$\Omega_u^\pm\cap B_{1/2}$ have finite perimeter as subsets of
$\mathbb R^n$. Locally in $B_1$, each $\mu_\pm$ is mutually
absolutely continuous with
$\mathcal H^{n-1}\lfloor\Gamma_u^\pm$. In particular
$\mathcal H^{n-1}(\Gamma_u\cap K)<\infty$ for every compact
$K\subset B_1$.
\end{corollary}
\begin{proof} Fix nested compact interior regions. The upper
bound in \eqref{ASWphasebounds}, applied to arbitrary small-ball
covers, gives $\mu_\pm(E)\le C\mathcal H^{n-1}(E)$ for Borel
$E$ in the smaller region. For the reverse inequality on
$\Gamma_u^\pm$, take an open neighborhood $U$ of $E$, and cover
$E$ by arbitrarily small balls centered on that boundary and
contained in $U$. Using the covering theorem \cite[Theorem~2.1]{MattilaGMT}, select
disjoint balls whose fivefold dilates cover $E$. The lower bound gives
\[
 \mathcal H^{n-1}_\delta(E)
 \le C\sum_i r_i^{n-1}
 \le C\sum_i\mu_\pm(B_{r_i})\le C\mu_\pm(U).
\]
Let the maximum radius tend to zero and take the infimum over open
$U\supset E$.
Thus, on the corresponding phase boundary,
\begin{equation}\label{eq:boundary-measure-comparison}
 c\mathcal H^{n-1}\lfloor\Gamma_u^\pm
 \le\mu_\pm\le C\mathcal H^{n-1}\lfloor\Gamma_u^\pm.
\end{equation}
For the perimeter assertion, a maximal disjoint packing by
radius-$\varepsilon$ balls centered on a compact boundary piece
has cardinality $N_\varepsilon$ satisfying
\[
 N_\varepsilon\varepsilon^{n-1}\le C,\qquad
 |\{\operatorname{dist}(\cdot,\Gamma_u^\pm)<\varepsilon\}
       \cap K|\le C N_\varepsilon\varepsilon^n\le C\varepsilon.
\]
Here we bound the sum of the masses of the disjoint balls by the mass of
a fixed larger compact set. For a
smooth nonnegative mollifier $\rho_\varepsilon$, the gradient of
$\chi_{\Omega_u^\pm}*\rho_\varepsilon$ is supported in this
neighborhood, and hence
\[
 \int_K|\nabla(\chi_{\Omega_u^\pm}*\rho_\varepsilon)|
 \le \frac C\varepsilon
 |\{\operatorname{dist}(\cdot,\Gamma_u^\pm)<\varepsilon\}\cap K|
 \le C.
\]
Pass to the $L^1$ limit in the distributional variation inequality.
For $\Omega_u^\pm\cap B_{1/2}$ the additional neighborhood of
$\partial B_{1/2}$ also has volume $O(\varepsilon)$.

By the Radon--Nikodym theorem, \eqref{eq:boundary-measure-comparison}
gives
\begin{equation}\label{RadonDer}
 \mu_\pm=q_\pm\mathcal H^{n-1}\lfloor\Gamma_u^\pm,
 \qquad 0<c\le q_\pm\le C\quad\mathcal H^{n-1}\hbox{-a.e. locally}.
\end{equation}
The lower bound for $q_\pm$ applies only on $\Gamma_u^\pm$. For a negative one-plane,
for example, $\mu_+=0$ on the entire nonempty free boundary.\end{proof}

\begin{lemma}\label{previousstep3Ahlfors}
The free boundary of every minimizer is locally Ahlfors regular.
The same holds for each nonempty phase boundary. More precisely, on any
fixed compact interior region there is $C_0$ such that
\begin{equation}\label{AhlforsDef}
 C_0^{-1}r^{n-1}
 \le\mathcal H^{n-1}(\Gamma_u\cap B_r(x^0))
 \le C_0r^{n-1},\qquad x^0\in\Gamma_u,
\end{equation}
for balls whose doubles lie in a fixed larger interior region.
The constant depends on $n$, on the Lipschitz bound in the larger region
and on $\lambda_\pm$. We retain this dependence also when $u\in
F(\delta,1,0)$.
\end{lemma}
\begin{proof} For a phase boundary, combine
\eqref{ASWphasebounds} with \eqref{eq:boundary-measure-comparison}, on a
slightly larger ball for the upper estimate. For the union, add
the two upper estimates and use whichever phase boundary contains
the center for the lower estimate. Thus, by rescaling,
\begin{equation}\label{eq:boundary-measure-scaling}
 \mathcal H^{n-1}(\Gamma_{u_{r,x^0}}\cap B_1)
 =r^{1-n}\mathcal H^{n-1}(\Gamma_u\cap B_r(x^0))\le C_0.
\end{equation}
\end{proof}

For the density of the phases we use the harmonic replacement
argument of Alt--Caffarelli--Friedman \cite[Theorem~7.1]{ACF}
at one-phase points. At two-phase points, nondegeneracy gives
the two volume bounds directly. We then apply the structure
theorems for sets of finite perimeter
\cite[Theorems~3.59 and~3.61]{Ambrosio}.

\begin{lemma}\label{previousstep3Rectifiable}
For every minimizer, $\Gamma_u$ is locally countably
$(n-1)$-rectifiable. Moreover, for each phase, its topological
boundary agrees with its reduced boundary up to a locally
$\mathcal H^{n-1}$-null set.
\end{lemma}
\begin{proof} Fix $x\in\Gamma_u^+$ and an interior Lipschitz
bound $L$. Nondegeneracy in $B_{r/2}(x)$ gives a point with
$u^+\ge c\lambda_+r$. The Lipschitz bound gives a ball of radius
$\kappa r$ in $\Omega^+\cap B_r(x)$, where
$\kappa>0$ depends on $n,\lambda_+/L$. Hence the positive phase
has a strictly positive lower volume fraction. At a two-phase
point the same argument for $u^-$ gives a positive lower fraction
for its complement.

At any other point of $\Gamma_u^+$, the negative phase is absent
in a sufficiently small ball. Let $h$ be the nonnegative harmonic
replacement of $u$ on $B_r(x)$. Subharmonicity gives $h\ge u$.
Nondegeneracy on $B_{r/4}(x)$ and Poisson kernel comparison give
\[
 \begin{gathered}
 h(y)\ge u(y)\ge c_n\lambda_+r
       \quad(y\in B_{r/4}(x)\text{ suitably chosen}),\\
 \inf_{B_{r/2}(x)}h\ge c_n'\lambda_+r.
 \end{gathered}
\]
Choose $0<\tau\le\min\{1/2,c_n'\lambda_+/(2L)\}$. Then
\[
 \begin{gathered}
 h-u\ge c_n'\lambda_+r-L\tau r\ge c_n'\lambda_+r/2
       \quad\text{on }B_{\tau r}(x),\\
 \int_{B_r}|h-u|^2\ge c_n\lambda_+^2\tau^n r^{n+2}.
 \end{gathered}
\]
Poincar\'e's inequality, $h-u\in W^{1,2}_0(B_r)$, minimality
and harmonic orthogonality yield
\[
 c r^n\le\int_{B_r}|\nabla(h-u)|^2
 \le2\lambda_+^2|\{u=0\}\cap B_r|.
\]
Here $h>0$ in $B_r$, so the potential increase is exactly
$\lambda_+^2|\{u=0\}\cap B_r|$. Thus the complement has positive
lower volume fraction. Apply the same calculation with
$(w,\lambda)=(-u,\lambda_-)$ at $\Gamma_u^-$.

Thus each topological phase boundary is contained in the essential
boundary. By Corollary \ref{previousstep3FinPer} the phase
has locally finite perimeter. The structure theorems of De Giorgi and Federer cited above state
that the reduced boundary is countably rectifiable, its
characteristic-function rescalings converge locally in $L^1$ to
a half-space, and the essential boundary outside it is
$\mathcal H^{n-1}$-null. This applies to both phases.
Conversely each reduced boundary lies in the corresponding topological boundary, since a point in the interior of the phase or of its complement cannot have half-space indicator blow-up. Taking the union of the two phase boundaries gives the assertion for
$\Gamma_u$.\end{proof}

\begin{lemma}\label{lem:dyadic-phase-layer}
Put $h\coloneqq 2^{-l}$ and
\[
 T_h^+=\{x\in\Omega_u^+\cap B_{1/2}:
                h/10<\operatorname{dist}(x,\Gamma_u^+)<10h\}.
\]
For all sufficiently small $h$, $|T_h^+|\le Ch$.
If $\Gamma_u^+\cap B_{1/4}\ne\emptyset$, also $|T_h^+|\ge ch$
for all sufficiently small $h$. Constants and the maximum allowed
$h$ depend on the fixed interior regions, weights and Lipschitz
bound. 
\end{lemma}
\begin{proof} The boundary packing used in the perimeter proof
covers its $10h$-neighborhood in $B_{1/2}$ by at most
$Ch^{1-n}$ balls of radius $Ch$, proving the upper estimate.
For the lower estimate fix $z\in\Gamma_u^+\cap B_{1/4}$ and
a small fixed ball $B_\rho(z)\subset B_{3/8}$. Choose a fixed
large $R$ depending on $L/\lambda_+$, and a maximal collection
of disjoint balls $B_{3Rh}(z_i)$ with
$z_i\in\Gamma_u^+\cap B_\rho(z)$. Their fixed enlargements cover
this boundary patch, and Ahlfors regularity gives
\[
 0<c\le\mathcal H^{n-1}(\Gamma_u^+\cap B_\rho(z))
       \le C N h^{n-1},\qquad N\ge c h^{1-n}.
\]
Nondegeneracy on $B_{Rh/2}(z_i)$ supplies $y_i$ with
$u(y_i)\ge c\lambda_+Rh$. Choose $R$ so large that
\[
 \operatorname{dist}(y_i,\Gamma_u^+)\ge u(y_i)/L
       \ge(c\lambda_+R/L)h\ge2h.
\]
On the segment from $z_i$ to $y_i$, use the component in the
positive phase ending at $y_i$. The distance to $\Gamma_u^+$ rises from zero to at least $2h$, so it has a point
$p_i$ with distance $h$. Then $B_{h/4}(p_i)$ lies in the positive
phase and has distance between $3h/4$ and $5h/4$ from its boundary.
For small $h$ these balls are inside $B_{1/2}$ and are disjoint,
being contained in the disjoint $B_{3Rh}(z_i)$. They lie in
$T_h^+$, so $|T_h^+|\ge cNh^n\ge ch$.\end{proof}

\subsection{Planar tangents and phase flux}
\begin{lemma}\label{BlowUpofBlowUps}
Let $\mu=\Delta u^++\Delta u^-$. For $\mu$-almost every
$a\in\Gamma_u$, every $v\in\Blo(u,a)$ is a homogeneous element
of $\TP$. Consequently, for every $x\in\Gamma_v$ and every $r>0$,
\[
 v(x+r\,\cdot)/r=v\in\Blo(u,a).
\]
\end{lemma}
\begin{proof} By \eqref{eq:boundary-measure-comparison} and
Lemma \ref{previousstep3Rectifiable}, outside a $\mu$-null set
$a$ lies on the reduced boundary of each phase whose topological
boundary contains $a$. Fix such $a$ and any blow-up $v$. The compactness lemma
identifies its phase sets with the $L^1_{\rm loc}$ limits of the
rescaled phase sets. At a reduced-boundary point, those limits
are the half-spaces of the preceding structure theorem.
In particular the characteristic function of at least one phase
of $v$ is that of a half-space. Continuity gives vanishing outside that half-space. Inside it, we still
have to identify the function.
Nondegeneracy prevents that phase from disappearing. Lemma \ref{WeissMonFormula} makes $v$ degree-one homogeneous. The half-space classification proved in Lemma \ref{previousstep3BUPisTP} makes the
corresponding phase linear. Any other phase lies in the opposite
half-space and is either zero or linear by the same classification.
Minimality and Lemma \ref{structureofTP} give $v\in \TP$.
Such a homogeneous profile has one planar free boundary through
the origin; translation by a point of that plane leaves it
unchanged, and $v(r\,\cdot)/r=v$. This proves the assertion for every element of $\Blo(u,a)$.\end{proof}

\begin{corollary}\label{BlowUpisEAinTP}
For $\mu$-almost every $a\in\Gamma_u$, with
$\mu=\Delta u^++\Delta u^-$, every convergent blow-up sequence
has a limit in $\TP$. In particular there exists a sequence with
\begin{equation}\label{BlowupToTP}
 u_{r_j,a}\longrightarrow v\in \TP.
\end{equation}
\end{corollary}
\begin{proof} Compactness gives at least one blow-up, and the
preceding lemma applies to every such limit.\end{proof}

To identify the density with a slope we pass to the limit in the
rescaled measure, as in Alt--Caffarelli--Friedman
\cite[Theorem~7.4 and Remark~7.1]{ACF}. Here the classification of
the planar minimizers gives a separate lower bound for each phase.

\begin{corollary}\label{ASWfluxdensity}
For $\HH^{n-1}$-almost every $a\in\Gamma_u^\pm$ the density
in \eqref{RadonDer} satisfies $q_\pm(a)\ge\sqrt2\lambda_\pm$ and
\[
 \lim_{r\searrow0}\frac{\mu_\pm(B_r(a))}{\omega_{n-1}r^{n-1}}
 =q_\pm(a),\qquad\omega_{n-1}=|B_1^{n-1}|.
\]
\end{corollary}
\begin{proof} By Lemma~\ref{previousstep3Rectifiable}, the $(n-1)$-dimensional density
of $\Gamma_u^\pm$ is one almost everywhere. At Lebesgue points of
$q_\pm$, differentiation of \eqref{RadonDer} gives the asserted full
limit. Along a blow-up sequence $r=r_j$ with limit $v$, set
$\mu_{\pm,a,r}(E)\coloneqq r^{1-n}\mu_\pm(a+rE)$. Then
\[
 \int\varphi\,d\mu_{\pm,a,r}
 =\int u_{r,a}^\pm\Delta\varphi
 \longrightarrow\int v^\pm\Delta\varphi
 \qquad(\varphi\in C_c^\infty).
\]
Positivity, \eqref{ASWphasebounds} and uniform approximation extend
this convergence to $C_c$ tests. Lemma \ref{BlowUpofBlowUps} and
nondegeneracy give a planar limit retaining the phase $\pm$; hence
\[
 \begin{gathered}
 \Delta v^\pm=a_\pm\HH^{n-1}\lfloor\Gamma_v^\pm,\qquad
 \Delta v^\pm(\partial B_1)=0,\\
 q_\pm(a)\omega_{n-1}
 =\lim_j\mu_{\pm,a,r_j}(B_1)
 =a_\pm\omega_{n-1}.
 \end{gathered}
\]
Lemma \ref{structureofTP} now gives
$q_\pm(a)=a_\pm\ge\sqrt2\lambda_\pm$.\end{proof}
\input{sections/appendix_values}
\input{sections/appendix_one_phase}
\input{sections/appendix_refits}

\input{sections/appendix_cubes}

%% file: sections/appendix_values.tex
\subsection{Local weighted values and traces}

The weighted Poincar\'e estimate in the proof uses the method of
averaging over balls along interior paths. For this method on John
domains see Drelichman and Dur\'an
\cite[Lemma~2.1 and proof of Theorem~3.1]{DD}.
Here the paths start in a smaller ball and may leave that ball.
We construct them in each phase and use the distance to its free
boundary to estimate the weight $u^\pm$.

\begin{proposition}\label{ASWlocalvalues}
Fix $A<\infty$ and positive weights. Set $R\coloneqq 1/64$ and
$\rho=R/16$. There is $\delta_0>0$, depending only on
$n,A,\lambda_\pm$, with the following property. Let $u$ minimize
on $B_2$, with $\|u\|_{L^2(B_2)}\le A$ and $0\in\Gamma''_u$.
Choose $(a_+,a_-)\in\mathcal S_\lambda$ and a unit vector $e$ such that
\[
 M(u,a_\pm e,1,0)\le\delta,\qquad 0<\delta\le\delta_0.
\]
For each sign put $D_\pm\coloneqq \Omega_u^\pm\cap B_{2\rho}$ and
\[
 g_\pm=u-a_\pm e\cdot x,\qquad
 b_\pm=\frac1{|D_\pm|}\int_{D_\pm}g_\pm,
 \qquad V_\pm=\frac{g_\pm-b_\pm}{\delta}
       \quad\hbox{in }\Omega_u^\pm.
\]
Both $D_+$ and $D_-$ have positive measure and $a_\pm>0$. The
corresponding translations are $c_\pm=-b_\pm/a_\pm$.
They minimize the unweighted squared error on $D_\pm$.
With the gradient threshold $\beta_\pm/2=\lambda_\pm/\sqrt2$,
one has
\begin{equation}\label{ASWlocalbulkbound}
 \int_{D_\pm}|V_\pm|^2\,dx
 \le C_n\frac{R}{\beta_\pm}.
\end{equation}
Moreover
\begin{equation}\label{ASWlocaltracebound}
 \int_{\Gamma_u^\pm\cap B_\rho}
       \left|\frac{-a_\pm e\cdot x-b_\pm}{\delta}\right|^2
       d\mathcal H^{n-1}(x)
 \le C(n,A,\lambda_\pm).
\end{equation}
The two traces on the common boundary need not agree. The
translations minimize on the displayed smaller domain; the two resulting
affine pieces need not form an admissible planar profile.
\end{proposition}
\begin{proof} The interior Lipschitz estimate and Proposition
\ref{ASWgradientnearcontact}, after decreasing $\delta_0$, give
\[
 L=L(n,A,\lambda_\pm),\qquad
 |\nabla u|\le L\text{ in }B_{1/2},\qquad
 |\nabla u|\ge\beta_\pm/2\text{ in }\Omega_u^\pm\cap B_{1/4}.
\]
The bounds in Lemma \ref{ASWanchoredcontract}
exclude $a_\pm=0$ for this small excess. The definition of a
two-phase point ensures $|D_\pm|>0$. Fix a sign $\sigma$ and write
$\Omega\coloneqq \Omega_u^\pm$, $\Gamma=\Gamma_u^\pm$, $w=u^\pm$,
and $m=\beta_\pm/2$. At nearby points of $\Gamma$ we need only this phase to be present.

\medskip
\noindent\textbf{1. Phase separation and interior paths.}
Fix a sufficiently small number $\epsilon>0$, depending only on
$n$. Decrease $\delta_0$ using Proposition \ref{ASWalldeltascales}.
At every $z\in\Gamma\cap B_{1/4}$ and $s\le4R$, the planar profile given by that proposition has a boundary plane for
phase $\sigma$ through $z$, with inward unit normal
$e_{z,s}$, and slope at least $\sqrt2\lambda_\sigma$. We can
arrange the following facts simultaneously:
\begin{equation}\label{ASWcapgeometry}
\begin{split}
 &\Gamma\cap B_s(z)\subset
       \{|(y-z)\cdot e_{z,s}|\le\epsilon s\},\\
 &\operatorname{dist}(q,\Gamma)\le\epsilon s
       \quad(q\in B_s(z),\ (q-z)\cdot e_{z,s}=0),\\
 &B_s(z)\cap\{(y-z)\cdot e_{z,s}>\epsilon s\}\subset\Omega,\\
 &B_s(z)\cap\{(y-z)\cdot e_{z,s}<-\epsilon s\}\subset\Omega^c.
\end{split}
\end{equation}
Call the two sets on the left of the last two inclusions the upper and
lower caps, respectively. By the first inclusion each cap is disjoint
from $\Gamma$. The upper cap contains $z+(s/2)e_{z,s}$, where the uniform
value comparison makes $w>0$. In $B_{s/8}(z-(s/2)e_{z,s})$ the $\sigma$-phase of the profile vanishes. Choose $\delta_0$ so that
\[
 \sup_{B_{s/8}(z-(s/2)e_{z,s})}w
 \le s\eta_A(\delta_0)\le\varepsilon_n\lambda_\sigma s/8.
\]
By \eqref{ASWclearing} $w$ vanishes somewhere in the lower cap.
Each cap is connected and disjoint from $\Gamma$, proving the two
inclusions also when the profile has a second phase or a gap between the phases.

Normals at adjacent dyadic scales have consistent orientation:
\begin{equation}\label{ASWnormalcomparison}
 |e_{z,s}-e_{z,2s}|\le C_n\epsilon\qquad(2s\le4R).
\end{equation}
Indeed, for an orthonormal basis $\tau_i$ of the first plane,
$q_i=z+(s/2)\tau_i$ is within $\epsilon s$ of a point of $\Gamma$.
That point lies in $B_{2s}(z)$ and within $2\epsilon s$ of the
second plane. Hence $|\tau_i\cdot e_{z,2s}|\le6\epsilon$.
The two normals are close up to sign. The wrong sign would place
$z+(s/2)e_{z,s}$ in the lower cap for scale $2s$, although it is
in the upper cap for scale $s$. This is impossible. In dimension
one only this sign argument is needed.

Put $e_0\coloneqq e_{0,4R}$. The global comparison at this scale places
$\Gamma\cap B_{4R}$ in the slab $|y\cdot e_0|\le4\epsilon R$.
For $z\in\Gamma\cap B_{R/4}$ and $R/2\le s\le R$, the same argument with a tangent basis, using this slab and the second
estimate of \eqref{ASWcapgeometry} at $z$, gives $|e_{z,s}-e_0|\le C_n\epsilon$.
To fix its sign use the upper-cap point $z+(s/2)e_{z,s}$ and
the global lower cap. In this calculation $|z\cdot e_0|\le
4\epsilon R$ and $s\ge R/2$, so all errors are $C_n\epsilon$.
Choose $\epsilon$ so small that
\[
 e_{z,s}\cdot e_0
 =1-\tfrac12|e_{z,s}-e_0|^2\ge99/100
       \qquad(R/2\le s\le R).
\]

For $x\in\Omega\cap B_{2\rho}$ let
$d=\operatorname{dist}(x,\Gamma)>0$ and choose a nearest point $z$.
Since $0\in\Gamma$,
\[
 \begin{gathered}
 d\le|x|\le2\rho=R/8,\qquad |z|\le|x|+d\le R/4,\\
 s_k=2^k(8d),\qquad R/2\le s_N\le R.
 \end{gathered}
\]
The bound $d\le |x|$ ensures that a nearest point exists in the
interior. Take the first $N$ for which $s_N\ge R/2$.
Join $x$ successively to
\[
 A_k=z+(s_k/2)e_{z,s_k}\quad(0\le k\le N),
 \qquad Y=Re_0,
\]
by straight segments. Projection onto the plane at $(z,s_0)$ and
the second estimate in \eqref{ASWcapgeometry} give
\[
 d\le |(x-z)\cdot e_{z,s_0}|+\epsilon s_0,\qquad
 (x-z)\cdot e_{z,s_0}\ge d-8\epsilon d\ge d/2.
\]
The lower cap fixes the sign. The segment $[x,A_0]$ lies in
$\overline B_{s_0/2}(z)$ at height at least $d/2$. Its distance
from the slab is at least $d/2-8\epsilon d\ge d/4$, and its
distance from the exterior of $B_{s_0}(z)$ is at least $4d$. Thus
\[
 \mathcal H^1([x,A_0])\le5d,\qquad
 \operatorname{dist}([x,A_0],\Gamma)\ge d/4.
\]

By \eqref{ASWnormalcomparison}, the endpoints of $[A_k,A_{k+1}]$
have height at least $2s_k/5$ at scale $2s_k$ and lie in
$\overline B_{s_k}(z)$. On $[A_N,Y]\subset\overline B_R$ the
global height is at least $R/5$. Hence
\[
 \begin{aligned}
 \mathcal H^1([A_k,A_{k+1}])&\le3s_k/2,&
 \operatorname{dist}([A_k,A_{k+1}],\Gamma)&\ge s_k/4,\\
 \mathcal H^1([A_N,Y])&<2R,&
 \operatorname{dist}([A_N,Y],\Gamma)&\ge R/8.
 \end{aligned}
\]
Exterior boundary points are no closer than the corresponding
comparison spheres. The cap inclusions keep every segment in the phase.

Parametrize the resulting path by arclength as $\gamma_x:[0,T_x]
\longrightarrow\Omega$, starting at $x$. The geometric sum of
the segment lengths gives
\begin{equation}\label{ASWJohnpaths}
 7R/8\le T_x\le6R,\qquad \gamma_x(T_x)=Y,\qquad
 \operatorname{dist}(\gamma_x(t),\Gamma)\ge c_n t.
\end{equation}
For the last inequality, on the first segment $t\le5d$; on a
dyadic segment the preceding lengths are at most $C s_k$; and
on the final segment $t\le6R$. Thus the preceding distance estimates give a single constant $c_n>0$. Choose
\[
 0<\kappa<\min\{c_n/4,1/48\},\qquad
 B(\gamma_x(t),\kappa t)\subset\Omega\cap B_{2R}.
\]
The ball $B_0=B(Y,R/8)$ also lies in this phase and has
distance at least $R/2$ from $\Gamma$, by the global slab.
The construction uses only the phase $\Omega$.

\medskip
\noindent\textbf{2. A direct weighted Poincar\'e estimate.}
For $y\in\Omega\cap B_{2R}$ put $d_y\coloneqq \operatorname{dist}(y,\Gamma)$.
Since $0\in\Gamma$, $d_y\le2R$. The nonnegative harmonic
function $w$ on $B_{d_y/2}(y)$ satisfies the centered Poisson
kernel estimate
\[
 |\nabla w(y)|\le \frac{2n}{d_y}w(y).
\]
Indeed the derivative of its centered Poisson kernel has magnitude
$n/(d_y/2)$ times that kernel; integrate its nonnegative boundary
data. The ball is inside $B_{1/4}$. The gradient lower bound and
the Lipschitz upper bound consequently give
\begin{equation}\label{ASWdistanceweight}
 \frac{m}{2n}d_y\le w(y)\le Ld_y.
\end{equation}

We prove, for every Lipschitz function $f$ on the ambient ball,
\begin{equation}\label{ASWweightedpathPoincare}
 \int_{\Omega\cap B_{2\rho}}|f-f_{B_0}|^2
 \le C_n\frac{R}{m}
       \int_{\Omega\cap B_{2R}}w|\nabla f|^2,
 \qquad f_{B_0}=\frac1{|B_0|}\int_{B_0}f.
\end{equation}
Subtract $f_{B_0}$, so it is zero, and denote the energy on the
right by $E$. Along each path define the expanding-ball average
\[
 F_x(t)=\frac1{|B_1|}\int_{B_1}
             f(\gamma_x(t)+\kappa t z)\,dz.
\]
It tends to $f(x)$ as $t\searrow0$. Differentiation for almost
every $t$, using $|\gamma_x'|=1$, and then
\eqref{ASWJohnpaths}--\eqref{ASWdistanceweight}, gives
\[
 |F_x'(t)|\le C_n t^{-n}
       \int_{B(\gamma_x(t),\kappa t)}|\nabla f|
 \le\frac{C_n}{\sqrt m}t^{-n-1/2}
       \int_{B(\gamma_x(t),\kappa t)}\sqrt w\,|\nabla f|.
\]
Every point $y$ in this ball satisfies $|y-x|\le2t$.
Integrate in $t$ and interchange the nonnegative integrals to get
\[
 |f(x)-F_x(T_x)|
 \le\frac{C_n}{\sqrt m}
       \int_{\Omega\cap B_{2R}}
       \frac{\sqrt{w(y)}|\nabla f(y)|}
            {|x-y|^{n-1/2}}\,dy.
\]
Since $T_x\le6R$, put $K(y)\coloneqq |y|^{1/2-n}\chi_{B_{12R}}(y)$
and $h=\sqrt w\,|\nabla f|\chi_{\Omega\cap B_{2R}}$. Then
\[
 \|K\|_1=C_n\int_0^{12R}r^{-1/2}\,dr\le C_n\sqrt R,
 \qquad \|h\|_2^2=E,
\]
and Cauchy--Schwarz against $|K(y)|dy$, followed by Fubini, gives
\[
 \|K*h\|_2^2
 \le\|K\|_1\int\!\int |K(y)|\,|h(x-y)|^2\,dy\,dx
 =\|K\|_1^2\|h\|_2^2.
\]
Thus $H=(C_n/\sqrt m)K*h$ satisfies
$\|H\|_2^2\le C_nRE/m$. The pointwise bound
$|f(x)|\le H(x)+|F_x(T_x)|$ requires no measurable choice of paths.

The terminal ball is centered at $Y$, is contained in $B_0$, and
has radius between $7\kappa R/8$ and $6\kappa R$. On $B_0$,
\eqref{ASWdistanceweight} gives $w\ge c_n mR$. The ordinary
ball Poincar\'e inequality therefore gives
\[
 \int_{B_0}f^2\le C_nR^2\int_{B_0}|\nabla f|^2
       \le C_n(R/m)E,
 \qquad |F_x(T_x)|^2\le C_n R^{1-n}E/m.
\]
Integrating $|f|^2\le2H^2+2|F_x(T_x)|^2$ over
$\Omega\cap B_{2\rho}$ proves \eqref{ASWweightedpathPoincare}.

Apply the inequality to $g_\sigma$ and minimize over constants on
$D_\sigma$:
\[
 \int_{D_\sigma}|g_\sigma-b_\sigma|^2
 \le\int_{D_\sigma}|g_\sigma-(g_\sigma)_{B_0}|^2
 \le C_n\frac Rm\int_{\Omega\cap B_{2R}}w|\nabla g_\sigma|^2
 \le C_n\frac Rm\delta^2.
\]
Division by $\delta^2$ proves \eqref{ASWlocalbulkbound} on the
stated fitting domain.

\noindent\textbf{3. Trace by the phase measure.}
Let $\mu_\sigma=\Delta w$. Lemma \ref{ASWphasemeasures} and
\eqref{eq:boundary-measure-comparison} give, on the compact region used here,
\[
 \mathcal H^{n-1}\lfloor\Gamma\le C_\mu\mu_\sigma,
 \qquad C_\mu=C(n,L,\lambda_\pm).
\]
It is important here to use $\mu_\sigma$, since cancellation can occur
in $\Delta u$. Set
$f\coloneqq (u-a_\sigma e\cdot x-b_\sigma)/\delta$ on the ambient ball;
its restriction is $V_\sigma$ and it is harmonic in $\Omega$.
For $0\le\phi\in C_c^2(B_{2\rho})$ the exact identity is
\begin{equation}\label{ASWweaktraceidentity}
 \int\phi f^2\,d\mu_\sigma
 =2\int_\Omega\phi w|\nabla f|^2
  +\int_\Omega wf^2\Delta\phi
  +4\int_\Omega wf\nabla f\cdot\nabla\phi.
\end{equation}
In the definition of $\Delta w$, the compactly supported Lipschitz test
$\phi f^2$ is allowed by smooth mollification: convergence is
uniform and strong in $W^{1,2}$, while $\mu_\sigma$ is locally
finite. Thus
\[
 \int\phi f^2\,d\mu_\sigma
 =-\int f^2\nabla w\cdot\nabla\phi
  -2\int\phi f\nabla w\cdot\nabla f.
\]
Test phase harmonicity with $(w-\varepsilon)^+\phi f$, whose support
is compact in the phase. For fixed $\delta>0$, boundedness of
$f,\nabla f,\nabla w$ and $\nabla w=0$ a.e. on $\{w=0\}$ give
\[
 (w-\varepsilon)^+\phi f\longrightarrow w\phi f
                \quad\text{strongly in }W^{1,2}.
\]
Thus
\[
 \int_\Omega\phi f\nabla w\cdot\nabla f
 =-\int_\Omega\phi w|\nabla f|^2
  -\int_\Omega wf\nabla f\cdot\nabla\phi.
\]
Integration by parts on the ambient ball gives
\[
 -\int f^2\nabla w\cdot\nabla\phi
 =\int wf^2\Delta\phi+2\int wf\nabla f\cdot\nabla\phi.
\]
Combining these identities proves \eqref{ASWweaktraceidentity}.

Choose $\phi=1$ on $B_\rho$, with $0\le\phi\le1$,
$|\nabla\phi|\le C_n/\rho$ and $|\Delta\phi|\le C_n/\rho^2$.
The normalized energy $E_f=\int_{\Omega\cap B_{2\rho}}
w|\nabla f|^2$ is at most one by \eqref{eq:broken-error-identity}.
Since $w(0)=0$ and $w\le L|x|$,
\[
 W_f\coloneqq \int_{\Omega\cap B_{2\rho}}wf^2
 \le2L\rho\int_{D_\sigma}f^2
 \le C_n L\rho R/m.
\]
Consequently \eqref{ASWweaktraceidentity} and Cauchy--Schwarz imply
\[
 \int\phi f^2\,d\mu_\sigma
 \le2E_f+C_n\rho^{-2}W_f
            +C_n\rho^{-1}(E_fW_f)^{1/2}
 \le C_n(1+L/m),
\]
where $R/\rho=16$ is fixed. Multiply by $C_\mu$ and restrict
to $B_\rho$. Continuity of the ambient expression gives its trace
$(-a_\sigma e\cdot x-b_\sigma)/\delta$ on $\Gamma$ and proves
\eqref{ASWlocaltracebound}.\end{proof}

\begin{remark}[Independent translations and scaling]\label{rem:local-value-offsets}
Minimizing over the two translations independently need not give $c_-\le
c_+$.
For $n\ge2$ and equal weights, put $\beta\coloneqq \sqrt2\lambda$ and
$u(x)=\beta e_0\cdot x$. This is a minimizer. Choose $a_+=a_-=\beta$ and a direction $e$ with
$e\cdot e_0=\cos\theta<1$. Then
\[
 M^2=\beta^3|e-e_0|^2\int_{B_1}|e_0\cdot x|\,dx\longrightarrow0\quad(\theta\to0).
\]
Writing $h>0$ for the average of $e_0\cdot x$ on
$B_{2\rho}\cap\{e_0\cdot x>0\}$, symmetry gives
$c_+=-h(1-\cos\theta)$ and $c_-=h(1-\cos\theta)$.
Thus $c_->c_+$ despite the specified two-phase point. The constrained
fit is instead governed by Lemma~\ref{ASWoffsetcontract}.

Under spatial rescaling by $r$, the integrals of the squared value error in the bulk and on the boundary
and of the weighted squared gradient error scale
respectively as $r^{n+2}$, $r^{n+1}$, and $r^{n+1}$.
Consequently the factor in \eqref{ASWweightedpathPoincare} in the original
coordinates is $rR/m$.
Amplitude normalization changes the weights as in
\eqref{eq:amplitude-rescaling}. The constants are uniform for
the fixed positive weights and fixed bound $A$; they require
no division by a gap or by the difference of the weights.
At a nearby point of $\Gamma_u^\sigma$ the opposite phase can be absent.
\end{remark}

%% file: sections/appendix_one_phase.tex
\subsection{The nonnegative one-phase estimates}
\label{subsec:onephase-estimates}
In this subsection $u\ge0$, $\beta=\sqrt2\lambda_+$, and all
weights are fixed and positive. The corresponding statements for a
nonpositive minimizer follow by replacing $u$ by $-u$, interchanging
the weights, and replacing $e$ by $-e$.

\begin{lemma}\label{ControlOfaplusaOnePhase}
For $(a_+,a_-)\in\mathcal S_\lambda$ we have
\begin{equation}\label{a+BOUNDEDFROMbelowAtOnePhase}
 a_+=0\quad\hbox{or}\quad a_+\ge\beta.
\end{equation}
If $u\ge0$ minimizes in $B_1$, $0\in\Gamma_u^+$,
$\|u\|_{L^2(B_1)}\le A$, and $M(u,a_\pm e,1,0)$ for a unit vector $e$ is
sufficiently small depending on $n,A,\lambda_\pm$, then
$a_+>0$ and hence $a_+\ge\beta$.
\end{lemma}
\begin{proof} By \eqref{eq:canonical-slope-set}, the possible values of $a_+$ are $0$, $\beta$, or
$\sqrt{\beta^2+t^2}$, $t\ge0$. Since $0\in\Gamma_u^+$, the positive phase meets every ball centered at
zero.
Lemma \ref{ASWinterioranchor}, with $\theta=1/2$ and
$\eta=3/4$, excludes $a_+=0$ when $\delta<\sqrt{e_*}$.
The choice of translation plays no role.\end{proof}

\begin{remark}[Outward normal derivative]\label{rem:onephase-outward-normal}
At a smooth one-phase boundary point where the classical phase
gradient exists, let $\nu$ be the outward unit normal to $\{u>0\}$.
The zero boundary value, positivity and the exact boundary slope
\eqref{eq:one-phase-gradient-limsup} give $\nabla u=-\beta\nu$.
Consequently, for $a\ge0$, $|e|=1$ and
$F=u-ae\cdot x-b$,
\[
 \partial_\nu F=-\beta-ae\cdot\nu\le a-\beta.
\]
For $F/\delta$, with $\delta>0$, divide the entire identity and
bound by $\delta$. This statement assumes the indicated classical
trace and does not assert its existence at an arbitrary boundary point.
\end{remark}

We deduce the following graph and derivative estimates from
De Silva's flatness theorem and its improvement step
\cite[Theorem~1.1 and (4.2)]{DeSilva}. We give the details to
specify the size of the ball on which the derivative stays positive.

\begin{lemma}\label{ASWonephaseflatinput}

There is a sufficiently small dimensional $\epsilon_*>0$
with the following property. If $u\ge0$ minimizes in $B_1$,
$0\in\Gamma_u^+$, and
\begin{equation}\label{ASWonephasetrapping}
 (e\cdot x-\epsilon)^+\le u(x)/\beta
       \le(e\cdot x+\epsilon)^+
 \quad(x\in B_{99/100}),\qquad 0<\epsilon\le\epsilon_*,
\end{equation}
then, after rotation to $e=e_n$, the phase in $B_{19/20}$
is the region above a graph $x_n=\varphi(x')$.
Here $\varphi(0)=0$, $\|\nabla\varphi\|_\infty\le1/100$,
and
\begin{equation}\label{ASWonephasegradientlower}
 \partial_eu\ge\beta/2\quad\hbox{in }
             B_{19/20}\cap\{u>0\}.
\end{equation}
The graph is $C^{1,\alpha_0}$ locally, for some dimensional
$\alpha_0>0$.
\end{lemma}
\begin{proof} Assume first that $n\ge2$.
We check the viscosity boundary condition for $u/\beta$.
A nonnegative minimizer is
a minimizer among nonnegative competitors. Conversely, replacing
a signed competitor by its positive part preserves its trace
and cannot increase the energy. After dividing $u$ by $\beta$,
the nonnegative energy is the positive constant $\beta^2/2$
times $\int(|\nabla(u/\beta)|^2+\chi_{\{u>0\}})$.
Harmonicity verifies the interior equation. At a boundary point
take a nondegenerate $C^2$ boundary test $\psi$, with
$\psi(z)=0$ and $\nabla\psi(z)\ne0$.
If $\psi^+$ touches $u/\beta$ from below, its positive side
contains an interior tangent ball for $u$. The tangent-ball
classification and the touching inequality, divided by the
blow-up radius, give $|\nabla\psi(z)|\le1$.
If it touches from above, its negative side contains a tangent
zero ball; the same classification gives
$|\nabla\psi(z)|\ge1$. Thus the required free-boundary
viscosity conditions hold, including at points not previously
known to have a normal. The coefficients are exactly the identity,
the right hand side is zero, and the prescribed boundary slope
is exactly one, so all coefficient-smallness conditions vanish.

Fix a small universal
$s\in(0,1)$ as in De Silva's improvement of flatness. On a unit ball,
flatness $\eta$ improves on $B_s$ to flatness $\eta/2$ after
rescaling by $s$. To compare the old direction $e$ and the new
one $\nu$, take $\eta<s/8$. On $B_{s/4}(se/2)$ the old lower
bound is positive, so both trappings imply
$|x\cdot(e-\nu)|\le\eta+s\eta/2$. Taking differences across
this ball gives $|e-\nu|\le C\eta/s$.
Iteration gives convergent directions $\nu_z$ and, for
$0<r\le r_*=1/1000$,
\begin{equation}\label{ASWonephasefirstorder}
 \begin{gathered}
 ((x-z)\cdot\nu_z-E_r)^+\le u(x)/\beta
            \le((x-z)\cdot\nu_z+E_r)^+,\qquad x\in B_r(z),\\
 E_r=C\eta r(r/r_*)^{\alpha_0},\qquad |\nu_z-e|\le C\eta,
 \end{gathered}
\end{equation}
where $\alpha_0=\log(1/2)/\log s>0$, decreased if necessary.
Indeed, for the successive directions $\nu_{z,k}$ and trapping
errors $\varepsilon_k$,
\[
 \begin{gathered}
 r_k=r_*s^k,\qquad \varepsilon_k\le\eta2^{-k}r_k,\qquad
 2^{-k}\le(r_k/r_*)^{\alpha_0},\\
 |\nu_{z,k}-\nu_z|\le\sum_{j\ge k}C\eta2^{-j}
       \le C\eta2^{-k}.
 \end{gathered}
\]
Intermediate radii cost a fixed factor $1/s$. By
\eqref{ASWonephasetrapping}, $|z\cdot e|\le\epsilon$ on
$\Gamma_u^+\cap B_{97/100}$. Choose $\epsilon_*$ so that
\[
 \eta=2\epsilon/r_*\le2\epsilon_*/r_*
\]
is admissible for the rescaling on $B_{r_*}(z)$ and all ensuing
$C\eta$ are small. The local graphs follow from \cite[Theorem 1.1]{DeSilva}. Their limiting
normals are the directions just constructed, so their slopes
are at most $1/100$ after decreasing $\epsilon_*$.
For $|x'|\le19/20$ the segment $|x_n|\le 2\epsilon$ lies in
$B_{97/100}$, with its lower end in the interior of the zero
set and its upper end in the positive phase. Hence it meets
the boundary. If $z$ and $z+he$ were two boundary points on
this fiber in $B_{97/100}$, with $h>0$, then
$2h\le4\epsilon\le r_*$. By \eqref{ASWonephasefirstorder} at
$z$ with $r=2h$,
\[
 u(z+he)/\beta\ge h\nu_z\cdot e-E_{2h}
       \ge h(1-C\eta)>0,
\]
after decreasing $\epsilon_*$. This proves uniqueness and joins
the local graphs, including over the rim of $B_{19/20}$.
The signs above and below follow from the same trapping.

We now derive the gradient estimate. For $x\in B_{19/20}\cap\{u>0\}$,
put $d\coloneqq \operatorname{dist}(x,\Gamma_u^+)$. If $d<r_*/16$,
choose a nearest point $z$. Trapping on $B_{4d}(z)$ and the segment from $x$ to its zero cap give
\[
 (x-z)\cdot\nu_z\ge d-C\eta d(d/r_*)^{\alpha_0}.
\]
Thus the limiting linear function is positive on $B_{d/2}(x)$,
where its difference from $u/\beta$ is harmonic with norm at most
$C\eta d(d/r_*)^{\alpha_0}$. Differentiating Poisson's formula gives
\[
 |\nabla u(x)/\beta-\nu_z|
       \le C\eta(d/r_*)^{\alpha_0}.
\]
If $d\ge r_*/16$, then $e\cdot x>r_*/64$. Otherwise one
reaches the zero cap on moving by $r_*/32$ along $-e$,
contrary to the distance bound. Thus $B_{r_*/64}(x)$ lies in
both positive phases. On it
$|u/\beta-e\cdot x|\le\epsilon$, so the same interior
estimate bounds the gradient error by $C\epsilon/r_*$.
Together with $|\nu_z-e|\le C\eta$ these estimates prove
\eqref{ASWonephasegradientlower}. In dimension one, harmonicity
on positive intervals and trapping leave a single positive
interval in the indicated interior region; its boundary slope
is $\beta$ by the tangent classification. This gives all the
assertions directly.\end{proof}

\begin{lemma}\label{ASWonephaseanchoredflat}
Fix $A<\infty$ and positive weights. For every prescribed
$\epsilon>0$, sufficiently small $M(u,a_\pm e,1,0)$ with $(a_+,a_-)\in\mathcal
S_\lambda$ and $|e|=1$ for a nonnegative minimizer in $B_1$, with $0\in\Gamma_u^+$ and
$\|u\|_{L^2(B_1)}\le A$, implies
the trapping inequalities in \eqref{ASWonephasetrapping}
in the given direction $e$.
\end{lemma}
\begin{proof} It suffices to prove the trapping inequalities for
$0<\epsilon\le\epsilon_*$. Suppose first that a sequence of such excesses
tends to zero. Lemma \ref{ASWinterioranchor} gives
$\beta\le a_j\le C(n,A,\lambda_\pm)$.
By Lemma \ref{ASWcompactness}, pass to
\[
 \begin{gathered}
 a_j\to a\ge\beta,\qquad e_j\to e,\\
 u_j\to u\quad\text{locally uniformly and strongly in }W^{1,2}_{\rm loc}.
 \end{gathered}
\]
The weighted excess and nondegeneracy at $u_j(0)=0$ give
\[
 \nabla u=ae\text{ on }\{u>0\},\qquad 0\in\Gamma_u^+.
\]
On each positive component in $B_{199/200}$, $u$ is affine.
The component is the entire intersection of this ball with
its affine positive half-space, by the relative open-and-closed
argument used above. All such caps have the same direction
and are nested, so distinct positive components are impossible.
The boundary at zero fixes the intercept to zero.
The tangent-ball classification now gives $a=\beta$.
Consequently, along every such subsequence,
\[
 u_j-\beta(e_j\cdot x)^+\longrightarrow0
       \quad\text{uniformly on }B_{99/100}
\]
and on a slightly larger compact ball.

On the zero side of the limiting plane, we need exact vanishing in
addition to uniform convergence. Write $w\coloneqq u_j/\beta$ and let its
uniform distance from $(e_j\cdot x)^+$ be $\tau$ on that
larger ball. The nondegeneracy estimate
\eqref{ASWclearing} implies $w=0$ for
$e_j\cdot x<-C\tau$ in $B_{99/100}$: apply it on a ball
of radius a fixed multiple of $\tau$ lying wholly in the half-space where the profile vanishes, where $w\le\tau$.
Here the multiple is chosen so that the hypothesis of \eqref{ASWclearing} holds. On the remaining negative strip,
\[
 -C\tau\le e_j\cdot x\le0
 \quad\Longrightarrow\quad
 w\le\tau\le(e_j\cdot x+(C+1)\tau)^+.
\]
On the positive side uniform convergence gives the same upper
bound and the lower bound $(e_j\cdot x-\tau)^+$. Thus
\[
 (e_j\cdot x-(C+1)\tau)^+\le w
 \le(e_j\cdot x+(C+1)\tau)^+,\qquad(C+1)\tau\longrightarrow0.
\]
A contrary sequence for fixed $\epsilon$ is therefore impossible.
The threshold depends on $n,A,\lambda_\pm,\epsilon$, without an
asserted rate.\end{proof}

The next proof uses the path argument of
Proposition~\ref{ASWlocalvalues}. In the one-phase case the
graph description allows us to use straight segments.

\begin{lemma}\label{FirstOnePhaseVersionLem}

Fix $A<\infty$ and positive weights. There is $\delta_0>0$, depending on
$n,A,\lambda_\pm$, such that the following holds.
Let $u\ge0$ minimize in $B_1$, $0\in\Gamma_u^+$,
$\|u\|_{L^2(B_1)}\le A$, and choose $(a_+,a_-)\in\mathcal S_\lambda$ and $|e|=1$ with $M(u,a_\pm
e,1,0)$ at most
$\delta<\delta_0$. Put $a\coloneqq a_+$. Then
\begin{equation}\label{eq:one-phase-directional-bound}
 (\partial_eu-a)\chi_{\{u>0\}}
             \le C_n\delta/\sqrt\beta\quad\hbox{in }B_{1/2}.
\end{equation}
The estimate uses the prescribed $a$ and $e$ and is independent of the
translation. The exact boundary assertion
\eqref{eq:one-phase-gradient-limsup} holds without the norm bound, the condition $0\in\Gamma_u^+$ and the smallness
assumption of this lemma.
\end{lemma}
\begin{proof} Decrease $\delta_0$ so that the preceding
lemmas give $a\ge\beta$, a graph with slope at most $1/100$
and \eqref{ASWonephasegradientlower}. Set $f\coloneqq u-ae\cdot x$.
Its weighted energy on the positive phase is at most $\delta^2$.
We choose the additive constant on the domain used below.

Rotate to $e=e_n$, put $Y\coloneqq (7/8)e_n$ and
$B_0=B_{1/100}(Y)$. Trapping gives $u\ge c\beta$ on $B_0$.
For $x\in B_{3/4}\cap\{u>0\}$ join $x$ to $Y$ by its
straight segment $\gamma_x$, parametrized by arclength
$0\le t\le T_x$. Then $1/8\le T_x\le13/8$.
Writing $\ell=1/100$ and $\theta=t/T_x$, the graph inequality
gives
\[
 \gamma_x(t)_n-\varphi(\gamma_x(t)')
 \ge(1-\theta)(x_n-\varphi(x'))
       +\theta(7/8-2\ell|x'|)\ge3\theta/4.
\]
The segment lies in $\overline B_{7/8}$, so boundaries outside the
graph region have a fixed positive distance. Its distance to
the actual phase boundary is therefore at least $ct$.
Choose a sufficiently small dimensional $\kappa>0$.
All balls $B(\gamma_x(t),\kappa t)$ lie in the positive
phase and in $B_{9/10}$, have boundary distance at least $ct$,
and their terminal balls are contained in $B_0$ with radii
between $\kappa/8$ and $13\kappa/8$.

For a positive $y\in B_{9/10}$, apply the centered Poisson
gradient estimate on the ball of radius
$\min(\operatorname{dist}(y,\Gamma_u^+)/2,1/100)$.
Using \eqref{ASWonephasegradientlower} yields
\[
 u(y)\ge c_n\beta
        \min(\operatorname{dist}(y,\Gamma_u^+),1/100).
\]
Consequently $u\ge c_n\beta t$ on each expanding ball
just constructed, since $t\le13/8$.
Subtract $b=f_{B_0}$ and define its expanding-ball average
\[
 A_x(t)=\frac1{|B_1|}\int_{B_1}
                 (f-b)(\gamma_x(t)+\kappa t z)\,dz.
\]
Differentiation almost everywhere, followed by the lower weight
bound, gives
\[
 |A_x'(t)|\le C_n\beta^{-1/2}t^{-n-1/2}
       \int_{B(\gamma_x(t),\kappa t)}\sqrt u\,|\nabla f|.
\]
Points in this ball satisfy $|x-y|\le2t$. Integrating in $t$
and interchanging nonnegative integrals gives
\[
 |f(x)-b-A_x(T_x)|\le C_n\beta^{-1/2}
   \int_{B_1\cap\{u>0\}}
        \frac{\sqrt{u(y)}|\nabla f(y)|}{|x-y|^{n-1/2}}\,dy.
\]
For $K(y)=|y|^{1/2-n}\chi_{B_4}(y)$, the convolution estimate in
\eqref{ASWweightedpathPoincare} gives
\[
 \|K*(\sqrt u\,|\nabla f|\chi_{B_1\cap\{u>0\}})\|_2^2
 \le\|K\|_1^2\int_{B_1\cap\{u>0\}}u|\nabla f|^2
 \le C_n\delta^2.
\]
Ball Poincar\'e, $u\ge c\beta$ on $B_0$ and the lower bound for
the terminal radii yield
\[
 \int_{B_0}|f-b|^2\le C_n\delta^2/\beta,\qquad
 |A_x(T_x)|^2\le C_n\delta^2/\beta.
\]
Integration over $x\in B_{3/4}\cap\{u>0\}$ proves
\begin{equation}\label{ASWonephasevaluebound}
 \|u-ae\cdot x-b\|_{L^2(B_{3/4}\cap\{u>0\})}
                  \le C_n\delta/\sqrt\beta.
\end{equation}
The globally defined residual $F=u-ae\cdot x-b$ is Lipschitz
near $\overline B_{3/4}$ and harmonic on the positive phase.
Proposition \ref{ASWonephaseboundary} and $a\ge\beta$ give
\begin{equation}\label{ControlOfxnDerOnGammaOnePhase}
 \limsup_{\{u>0\}\ni x\to z}\partial_eF(x)
       \le\beta-a\le0\qquad(z\in\Gamma_u^+\cap B_{3/4}).
\end{equation}
Apply Lemma \ref{ASWsubharmonicextension} with $k=0$ and
the value norm \eqref{ASWonephasevaluebound}. It gives
\eqref{eq:one-phase-directional-bound}, completing the quantitative proof.\end{proof}

\begin{lemma}[Boundary selection by an annular barrier]\label{lem:annular-boundary-selection}
Let $n\ge2$, $|e|=1$, and $D=\Omega\cap B_{1/2}$, where
$\Omega$ is open. Suppose that for some $\eta<1/128$,
\[
 B_{1/2}\cap\{e\cdot x>\eta\}\subset\Omega,\qquad
 B_{1/2}\cap\{e\cdot x<-\eta\}\subset\Omega^c.
\]
Let $h$ be harmonic in $D$, with $h\le C_0E$ there, where
$E>0$, and $|h(e/4)|\le C_1E$. There is
$K=K(n,C_0,C_1)$ and $z\in\partial\Omega\cap B_{1/8}$ such that
\[
 \limsup_{D\ni x\to z}h(x)>-KE.
\]
\end{lemma}
\begin{proof}
Put $b\coloneqq -e/32$, $r_0=1/64$, $R_0=1/16$, and define
\[
 w(x)\coloneqq 
 \begin{cases}
 \displaystyle\frac{|x-b|^{2-n}-R_0^{2-n}}
 {r_0^{2-n}-R_0^{2-n}},&r_0<|x-b|<R_0,\ n>2,\\[4pt]
 \displaystyle\frac{\log(R_0/|x-b|)}{\log(R_0/r_0)},
      &r_0<|x-b|<R_0,\ n=2,\\[4pt]
 0,&|x-b|\ge R_0.
 \end{cases}
\]
The inner ball has height at most $-1/64$ and is disjoint from $D$.
On $D$, $0\le w\le1$; it is harmonic in the annulus and subharmonic
across the outer sphere, where its radial derivative jumps from
negative to zero. Moreover
\[
 \operatorname{supp}w\subset\overline B_{3/32},\qquad w(e/64)>0.
\]

Put $q\coloneqq e/64$, $p=e/4$, and take $K>\max\{0,-C_0\}$.
If every asserted boundary upper limit were at most $-KE$, then
\[
 H=\frac{C_0E-h}{(C_0+K)E}\ge0,\qquad \Delta H=0\text{ in }D.
\]
On the phase boundary meeting $\operatorname{supp}w$ its lower
limit is at least one; elsewhere $H\ge0=w$. Thus $w-H$ has
nonpositive boundary upper limits, and the maximum principle gives
$H\ge w$ on the bounded domain $D$.

The segment from $q$ to $p$ has a fixed tubular neighborhood
inside $\{e\cdot x>1/128\}\cap B_{1/2}\subset D$.
A finite chain of balls of radius $1/512$, with doubled balls
inside that neighborhood, and the positive Poisson kernel give
\[
 0<c_nw(q)\le c_nH(q)\le H(p)
       \le\frac{C_0+C_1}{C_0+K}.
\]
Choose $K=K(n,C_0,C_1)$ so large that the last quotient is smaller
than $c_nw(q)$, a contradiction.
\end{proof}

\begin{corollary}\label{ASWonephaseupperrate}

Under exactly the hypotheses of Lemma
\ref{FirstOnePhaseVersionLem}, with $\beta=\sqrt2\lambda_+$,
the given slope satisfies
\[
 0\le a_+-\beta\le C_n\delta/\sqrt\beta.
\]
No condition on a translation obtained from the value fit is required.
\end{corollary}
\begin{proof} It suffices to treat $\delta>0$. At zero error apply
the same estimate to the same gradients with positive tolerances
decreasing to zero. First suppose $n\ge2$ and set $E\coloneqq \delta/\sqrt\beta$.
Lemma~\ref{ControlOfaplusaOnePhase} gives $a_+\ge\beta$.
The trapping in Lemma \ref{ASWonephaseanchoredflat}, with a
fixed height $1/256$, gives $u>0$ above $1/256$
and $u=0$ below $-1/256$ in $B_{1/2}$.
The exact residual $F=u-a_+e\cdot x-b$ constructed in
\eqref{ASWonephasevaluebound} has $L^2$ norm at most $C_nE$
on the positive phase of $B_{3/4}$.
Thus $|\partial_eF(e/4)|\le C_nE$ by the interior Poisson
estimate on $B_{1/32}(e/4)$, and \eqref{eq:one-phase-directional-bound} gives
$\partial_eF\le C_nE$ on that phase in $B_{1/2}$.
Apply Lemma~\ref{lem:annular-boundary-selection} to
$\Omega=\{u>0\}$, $h=\partial_eF$, and this $E$.
It gives a boundary point at which Proposition
\ref{ASWonephaseboundary} yields
\[
 a_+-KE<\limsup\partial_eu\le\beta,\qquad
 0\le a_+-\beta<KE.
\]
In dimension one orient the coordinate so that $e=1$.
By trapping and $0\in\Gamma_u^+$, the positive interval starts at zero
and extends to the right. Its affine function has slope $\beta$ and cannot vanish
again before $1$. Thus
\[
 \delta^2\ge\int_0^1 u|u'-a_+|^2
          =\beta(\beta-a_+)^2/2.
\]
\end{proof}

For the remaining assertions take $u$ and the admissible gradients
with $a=a_+$ and direction $e$ as in Lemma~\ref{FirstOnePhaseVersionLem}.
Assume $0<\delta<\delta_0$ and put $E\coloneqq \delta/\sqrt\beta$.
All smallness thresholds retain the dependence on the fixed
norm bound and weights stated there.

\begin{lemma}\label{ASWonephasebuffer}
Let $D_* = \{u>0\}\cap B_{7/8}$ and choose the least-squares translation on $D_*$ by setting
\[
 \widehat c=-\frac1{a|D_*|}\int_{D_*}(u-ae\cdot x),
 \qquad \widehat F=u-a(e\cdot x-\widehat c).
\]
For sufficiently small excess,
\begin{equation}\label{ASWonephasebufferbound}
 \begin{gathered}
 |D_*|\ge c_n>0,\qquad
 \|\widehat F\|_{L^2(D_*)}\le C_nE,\\
 \partial_eu-a\le C_nE\quad\hbox{in }\{u>0\}\cap B_{13/16}.
 \end{gathered}
\end{equation}
\end{lemma}
\begin{proof} Use the graph and gradient lower bound in
Lemma \ref{ASWonephaseflatinput}, justified by Lemma
\ref{ASWonephaseanchoredflat}. In coordinates $e=e_n$, its
graph $t=\varphi(x')$ has $\varphi(0)=0$ and slope at most
$\ell=1/100$ in $B_{19/20}$. Fix sufficiently small trapping
height, so the cap containing $B_{1/32}(e/2)$ is positive;
this ball proves the asserted lower bound for $|D_*|$.

Set $Y\coloneqq (15/16)e$, $B_0=B_{1/200}(Y)$,
$f=u-ae\cdot x$, and $b_*=f_{B_0}$.
For $x\in D_*$ let $\gamma_x(t)$ be the line segment from
$x$ to $Y$, parametrized by arclength, $0\le t\le T_x$.
Then $1/16\le T_x\le29/16$. Writing $\theta=t/T_x$, the
graph inequality gives
\[
 \gamma_x(t)_n-\varphi(\gamma_x(t)')
 \ge(1-\theta)(x_n-\varphi(x'))
       +\theta(15/16-2\ell|x'|)\ge9\theta/10.
\]
The segments lie in $\overline B_{15/16}$, strictly inside the graph
region. Their distance to the phase boundary is at least
$c_nt$: the Lipschitz graph bounds the distance inside that
region, and its exterior has distance at least
$19/20-15/16=1/80$, which also bounds a fixed multiple of
$t\le29/16$ from below. Choose a fixed small $\kappa>0$.
Then $B(\gamma_x(t),\kappa t)$ lies in the positive phase
and in $B_{19/20}$, has phase-boundary distance at least
$c_nt$, and its terminal ball is contained in $B_0$ with
radius between $\kappa/16$ and $29\kappa/16$.

For $y$ in these balls set $d_y\coloneqq \operatorname{dist}(y,\Gamma_u^+)$.
The gradient estimate for positive harmonic functions on the ball
of radius $\min(d_y/2,1/1000)$ about $y$ and $\partial_eu\ge\beta/2$ give
\[
 u(y)\ge c_n\beta\min(d_y,1/1000).
\]
All balls in this use lie in $B_{19/20}$ after decreasing
$\kappa$; the segments and their balls have a fixed margin
there. On the expanding balls this implies $u\ge c_n\beta t$.
In particular $u\ge c_n\beta$ on $B_0$ by trapping.
Define
\[
 A_x(t)\coloneqq \frac1{|B_1|}\int_{B_1}
           (f-b_*)(\gamma_x(t)+\kappa t z)\,dz.
\]
Differentiation almost everywhere and the lower weight give
\[
 |A_x'(t)|\le C_n\beta^{-1/2}t^{-n-1/2}
       \int_{B(\gamma_x(t),\kappa t)}\sqrt u\,|\nabla f|.
\]
Since $|x-y|\le2t$ in this ball, integration in $t$, followed
by the interchange of nonnegative integrals, gives
\[
 |f(x)-b_*-A_x(T_x)|
 \le C_n\beta^{-1/2}\int_{B_1\cap\{u>0\}}
       \frac{\sqrt{u(y)}|\nabla f(y)|}{|x-y|^{n-1/2}}\,dy.
\]
As above, the integrable kernel cut off at radius four bounds the
$L^2$ norm of the right side by $C_nE$. Ball Poincar\'e on $B_0$,
where $u\ge c_n\beta$, and the terminal-radius bound give
\[
 \|f-b_*\|_{L^2(B_0)}\le C_nE,\qquad
 \sup_{x\in D_*}|A_x(T_x)|\le C_nE,
\]
and hence
\[
 \|\widehat F\|_{L^2(D_*)}
 =\min_{b\in\mathbb R}\|f-b\|_{L^2(D_*)}
 \le\|f-b_*\|_{L^2(D_*)}\le C_nE.
\]
The mean formula and $|D_*|\ge c_n$ also give
\[
 |a\widehat c+b_*|\le C_nE.
\]
At every phase-boundary point in $B_{7/8}$, Proposition
\ref{ASWonephaseboundary} gives
\[
 \limsup\partial_e\widehat F\le\beta-a\le0.
\]
Apply Lemma \ref{ASWinteriorradius} with $R=7/8$,
$r=13/16$, $k=0$ and the just-proved value bound.
This gives the last assertion of
\eqref{ASWonephasebufferbound}. Constants are dimensional after $\beta^{-1/2}$; the threshold
retains its stated dependence. The same paths apply to the interval with endpoint zero and slope $\beta$ for $n=1$.\end{proof}

\begin{lemma}\label{OnePhaseBounds}
Under the hypotheses of Lemma~\ref{ASWonephasebuffer}, with the
translation $\widehat c$ just defined,
\begin{equation}\label{OneSidedFlat}
 \Gamma_u^+\cap B_{3/4}
       \subset\{e\cdot x\le\widehat c+C_n\delta/(a\sqrt\beta)\},
\end{equation}
and
\begin{equation}\label{ASWonephaselowerresidual}
 \widehat v\coloneqq \frac{u-a(e\cdot x-\widehat c)}\delta
                   \chi_{\{u>0\}}\ge-C_n/\sqrt\beta
                                      \quad\hbox{in }B_{3/4}.
\end{equation}
Also $a\widehat c\ge-C_n\delta/\sqrt\beta$.
If additionally $\widehat c\le0$, these conclusions imply
\[
 \begin{gathered}
 \Gamma_u^+\cap B_{3/4}\subset
       \{e\cdot x\le C_n\delta/\beta^{3/2}\},\\
 \frac{u-ae\cdot x}{\delta}\chi_{\{u>0\}}
       \ge-C_n/\sqrt\beta\quad\hbox{in }B_{3/4}.
 \end{gathered}
\]
The additional condition concerns this specified local fit.
\end{lemma}
\begin{proof} At $p=x'+e/4$, $|x'|\le3/4$, a fixed
ball of radius $1/128$ is positive and contained in $B_{7/8}$.
The harmonic mean-value estimate and
\eqref{ASWonephasebufferbound} give
$|\widehat F(p)|\le C_nE$.
For a positive point $x=x'+te\in B_{3/4}$ with $t\le1/4$,
the graph description puts the entire segment from $x$ to
$p$ in the positive phase. It lies in $B_{13/16}$ and has
length at most one. By \eqref{ASWonephasebufferbound},
\[
 \begin{aligned}
 \widehat F(x)
 &=\widehat F(p)-\int_t^{1/4}\partial_e\widehat F(x'+se)\,ds\\
 &\ge-C_nE-C_nE(1/4-t)\ge-C_nE.
 \end{aligned}
\]
For $t>1/4$, a fixed positive ball about $x$ lies in $B_{7/8}$;
the same harmonic value estimate gives the stronger
$|\widehat F(x)|\le C_nE$.
This proves \eqref{ASWonephaselowerresidual}, with its assigned
zero value off the phase.

The continuous phase trace gives
\[
 -a(e\cdot z-\widehat c)\ge-C_nE
 \quad(z\in\Gamma_u^+\cap B_{3/4}),\qquad
 e\cdot z\le\widehat c+C_nE/a.
\]
This is \eqref{OneSidedFlat}; at $z=0$ it gives
$a\widehat c\ge-C_nE$.
If $\widehat c\le0$, the height estimate and $a\ge\beta$
give the displayed unshifted bound. On the positive phase,
$u-ae\cdot x=\widehat F-a\widehat c\ge\widehat F$,
giving the unshifted lower residual estimate as well.
No assertion of two-sided trapping follows from this one-sided
argument.\end{proof}

\begin{lemma}[One-phase estimates on a larger ball]\label{lem:onephase-energy-buffer}
For the preceding data and the translation $\widehat c$ from
Lemma~\ref{ASWonephasebuffer}, set
$\widehat v\coloneqq (u-a(e\cdot x-\widehat c))/\delta$ on $\{u>0\}$.
Then
\begin{equation}\label{ASWonephaseenergybuffer}
 \widehat v\ge-C_n/\sqrt\beta
       \quad\hbox{on }\{u>0\}\cap B_{13/16},\qquad
 \|\widehat v\|_{L^2(\{u>0\}\cap B_{7/8})}
       \le C_n/\sqrt\beta.
\end{equation}
\end{lemma}
\begin{proof}
For the one-phase data put $E\coloneqq \delta/\sqrt\beta$ and
$\widehat F=u-a(e\cdot x-\widehat c)$.
Lemma \ref{ASWonephasebuffer} supplies its $L^2$ norm $C_nE$
on $\{u>0\}\cap B_{7/8}$, and the general boundary slope
theorem gives $\limsup\partial_e\widehat F\le\beta-a\le0$
at each phase boundary point there. Lemma
\ref{ASWinteriorradius} gives
$\partial_e\widehat F\le C_nE$ on the positive phase of
$B_{111/128}$.
For $|x'|\le13/16$, the pole $p=x'+(3/16)e$ has a fixed
positive ball of radius $1/512$ inside $B_{7/8}$, by the
established trapping. Thus $|\widehat F(p)|\le C_nE$.
The graph description in Lemma \ref{ASWonephaseflatinput}
places every positive point $x=x'+te\in B_{13/16}$ with
$t\le3/16$ in the same positive vertical interval as $p$.
The segment lies in $B_{111/128}$ and has length at most one.
Consequently
\[
 \begin{aligned}
 \widehat F(x)
 &=\widehat F(p)-\int_t^{3/16}\partial_e\widehat F(x'+se)\,ds\\
 &\ge-C_nE-C_nE(3/16-t)\ge-C_nE.
 \end{aligned}
\]
If $t>3/16$, a fixed positive ball about $x$ lies in $B_{7/8}$,
and harmonic mean value gives $|\widehat F(x)|\le C_nE$.
Divide by $\delta>0$ for the lower bound in
\eqref{ASWonephaseenergybuffer}; the norm bound is on the same
fitting domain. For $n=1$ the affine solutions on intervals with endpoint zero give the
same calculation.\end{proof}
\begin{corollary}\label{W12ControlForVinOnePhase}

Assume the hypotheses of Lemma \ref{FirstOnePhaseVersionLem}, with $a=a_+$, direction $e$,
$0<\delta<\delta_0$, $u\ge0$ and $\beta=\sqrt2\lambda_+$.
For every constant $c\in\mathbb R$, set
$v_c\coloneqq (u-a(e\cdot x-c))/\delta$ on $\Omega_u^+$.
Then
\begin{equation}\label{eq:one-phase-residual-gradient}
 \|\nabla v_c\|_{L^2(\Omega_u^+\cap B_{3/4})}
       \le C_n/\sqrt\beta.
\end{equation}
In particular this holds for $c=0$ and for the original
$B_1$ value fit under these hypotheses.
The smallness threshold may depend on the fixed norm bound
$A$ and the fixed positive weights, as in that earlier lemma.
For the specified local fit $\widehat c$ from Lemma
\ref{ASWonephasebuffer}, the full phasewise norm also satisfies
$\|v_{\widehat c}\|_{W^{1,2}(\Omega_u^+\cap B_{3/4})}
\le C_n/\sqrt\beta$.
\end{corollary}
\begin{proof} The upper fitted-slope estimate already proved
on this precise class is
\begin{equation}\label{eq:one-phase-slope-excess}
 0\le a-\beta\le C_n\delta/\sqrt\beta.
\end{equation}
It uses no condition on the fitted translation. Lemma
\ref{lem:onephase-energy-buffer} gives
$v_{\widehat c}\ge-C_n/\sqrt\beta$ on
$\Omega_u^+\cap B_{13/16}$ and its $L^2$ norm at most
$C_n/\sqrt\beta$ on the larger fitting domain.
Apply Lemma \ref{ASWphaseCaccioppoli} with
$d=\delta$, $w=u$, $q=e$, $b=-a\widehat c$,
$r=3/4$, $R=13/16$ and $K=C_n/\sqrt\beta$.
It proves the claimed gradient bound for $v_{\widehat c}$;
its $L^2$ bound supplies the stated full phasewise norm.
On the actual phase, for every constant $c$,
\[
 v_c-v_{\widehat c}=a(c-\widehat c)/\delta,
 \qquad \nabla v_c=\nabla v_{\widehat c}.
\]
Thus \eqref{eq:one-phase-residual-gradient} is independent of translations, while
the value and height bounds retain their specified fit. Equivalently,
\[
 \|\nabla u-ae\|_{L^2(\Omega_u^+\cap B_{3/4})}
 \le C_n\delta/\sqrt\beta.
\]
For a nonpositive minimizer the same proof is applied to
$w=-u$, with its positive critical slope $\sqrt2\lambda_-$,
direction $-e$, translation $-c$ and residual $-v_c$. The phasewise gradient
norm is unchanged.\end{proof}

\begin{remark}[Scales, translations, and zero error]\label{rem:onephase-estimate-scales}
On a ball centered on $\Gamma_u^+$, denoted by $B_R(z)$ the rescaled parameters are
\[
 \delta_R^2=R^{-n-1}\int_{B_R(z)\cap\{u>0\}}
             u|\nabla u-ae|^2,\qquad
 A_R=R^{-n/2-1}\|u\|_{L^2(B_R(z))}.
\]
Thus the derivative bound on $B_{R/2}(z)$ is
$C_n\delta_R/\sqrt\beta$. Division of amplitudes by $t>0$
sends $(\beta,a,\delta)$ to
$(\beta/t,a/t,\delta/t^{3/2})$, and divides both sides by $t$.
Translations of the affine reference affect only its constant.
The normalized gradient is independent of every translation, while
the value and height estimates use the stated local fit.
The undivided estimates also hold at zero excess by the classification at a free boundary point; normalized quotients require a positive
tolerance. Quantitative constants are dimensional after the displayed
weight factors. The smallness thresholds need not be uniform as
the norm bound diverges or the active weight tends to zero.
\end{remark}

%% file: sections/appendix_refits.tex
\subsection{Choosing a new center and minimizing again}
\label{subsec:actual-refits}
The first results use the hypotheses of Proposition~\ref{ASWlocalvalues}:
$u$ minimizes on $B_2$, $\|u\|_{L^2(B_2)}\le A$,
$0\in\Gamma_u''$, and the given slopes $(a_+,a_-)\in\mathcal S_\lambda$ and unit vector $e$
satisfy
\[M(u,a_\pm e,1,0)\le\delta.\]
Both weights are fixed and positive.
Put $\rho\coloneqq 1/1024$. All thresholds below depend only on
$n,A,\lambda_\pm$, and constants have those dependencies unless
fewer are indicated.

\begin{remark}[Choice of the center]\label{ASWpsidefinition}
We first seek a zero $x^0$ of $u$ at which both truncated
affine functions are small. More precisely, for the translations
from Proposition~\ref{ASWlocalvalues} we require
\[
 \max\{a_+(e\cdot x^0-c_+)^+,
             a_-(e\cdot x^0-c_-)^-\}\le C_0\delta.
\]
This estimate will control the term at the center in Green's
formula. The translations need not be ordered.
\end{remark}

\begin{lemma}\label{ASWsamewitnessamplitudes}

For every $\varepsilon>0$, if $\delta$ is sufficiently small, then
\begin{equation}\label{ASWsamewitnessclose}
 \|u-P\|_{L^\infty(B_1)}\le\varepsilon,
 \qquad P=a_+(e\cdot x)^+-a_-(e\cdot x)^-.
\end{equation}
Here $P$ uses the prescribed slopes and direction.
Put $\mathfrak b_n\coloneqq (|B_1|/(2(n+2)))^{1/2}$. After a further fixed decrease
of the threshold,
\begin{equation}\label{ASWamplitudecomparison}
 \tfrac12 \mathfrak b_n a_\pm r^{n/2+1}
 \le\|u^\pm\|_{L^2(B_r)}
 \le\tfrac32 \mathfrak b_n a_\pm r^{n/2+1}
 \qquad(2\rho\le r\le1).
\end{equation}
In particular each $a_\pm$ is comparable to
$U_2\coloneqq\|u\|_{L^2(B_1)}$, with comparison constants depending only
on $n$ and the ratio of the fixed weights. These constants need
not depend on $A$, although the smallness threshold does.
No bound on a fitted translation is assumed in this assertion.
\end{lemma}
\begin{proof} If \eqref{ASWsamewitnessclose} failed for a fixed
$\varepsilon$, choose a sequence with excess tending to zero.
The parameter bounds at a two-phase point and Corollary \ref{ASWanchoredlimit}
give a subsequence and a contacting plane $P_0$ with
\[
 \begin{gathered}
 a_{\sigma,j}\to a_{\sigma,0}>0,\qquad e_j\to e_0,\\
 \|u_j-P_0\|_{L^\infty(B_1)}
       +\|P_j-P_0\|_{L^\infty(B_1)}\longrightarrow0.
 \end{gathered}
\]
Thus $\|u_j-P_j\|_\infty\to0$, a contradiction. This gives a
qualitative modulus only.

The positive-part and negative-part maps are one-Lipschitz, so
\[
 \big|\|u^\pm\|_{L^2(B_r)}
       -\mathfrak b_n a_\pm r^{n/2+1}\big|
 \le |B_1|^{1/2}r^{n/2}\varepsilon.
\]
Choose $\varepsilon\le \mathfrak b_n\rho\min(\beta_+,\beta_-)/|B_1|^{1/2}$,
where $\beta_\pm=\sqrt2\lambda_\pm$. Since
$a_\pm\ge\beta_\pm$ and $r\ge2\rho$, this proves
\eqref{ASWamplitudecomparison} for both signs.
The common excess of the squared slopes in \eqref{eq:canonical-slope-set} gives
\[
 \frac{\max(a_+,a_-)}{\min(a_+,a_-)}
 \le\kappa_\lambda\coloneqq 
 \frac{\max(\lambda_+,\lambda_-)}{\min(\lambda_+,\lambda_-)}.
\]
Since both slopes are positive,
\[
 U_2^2=\|u^+\|_2^2+\|u^-\|_2^2
 \asymp_n a_+^2+a_-^2
 \asymp_{n,\kappa_\lambda}a_\pm^2.
\]\end{proof}

\begin{lemma}\label{ASWfiberselection}

Let $u$ be continuous on a neighborhood of
$\overline Q\times[-h,h]$, in coordinates $x=x'+te$,
where $Q\subset e^\perp$ is an open ball and $|e|=1$.
Suppose $u(x'+he)>0$ and $u(x'-he)<0$ for every
$x'\in\overline Q$. Define
\[
 \begin{aligned}
 z(x')&\coloneqq \max\{t\in[-h,h]:u(x'+te)\le0\},\\
 y(x')&\coloneqq \min\{t\in[-h,h]:u(x'+te)\ge0\}.
 \end{aligned}
\]
These two extreme heights exist, lie strictly between the endpoints and satisfy
$y\le z$. Their graphs belong respectively to $\Gamma_u^+$
and $\Gamma_u^-$. They are Borel sets. For each nonnegative
continuous function $F$ on the cylinder,
\begin{equation}\label{ASWfiberprojection}
 \int_Q F(x'+z(x')e)\,dx'
 \le\int_{\Gamma_u^+\cap(\overline Q\times[-h,h])}
           F\,d\mathcal H^{n-1},
\end{equation}
and the corresponding inequality holds for $y$ and $\Gamma_u^-$.
Here $dx'$ is Lebesgue measure on $e^\perp$, and
$\mathcal H^{n-1}$ is normalized to agree with that measure on
the subspace; in dimension one it is counting measure on the singleton.

Suppose $a_\pm>0$, and write
\[
 E_+\coloneqq \int_Q |a_+(z-c_+)|^2\,dx',\qquad
 E_-\coloneqq \int_Q |a_-(y-c_-)|^2\,dx'.
\]
Then
\begin{equation}\label{ASWfiberorder}
 (c_--c_+)^+
 \le |Q|^{-1/2}
       \left(\frac{\sqrt{E_+}}{a_+}
                    +\frac{\sqrt{E_-}}{a_-}\right).
\end{equation}
There is also a point $x^0=x'+z(x')e$ such that $u(x^0)=0$ and
\begin{equation}\label{ASWfibercenter}
 \max\{a_+(e\cdot x^0-c_+)^+,
             a_-(e\cdot x^0-c_-)^-\}
 \le\left(\frac{2(E_++E_-)}{|Q|}\right)^{1/2}.
\end{equation}
If $E_++E_-=0$, the right side is zero and one chooses a point
where both fiber errors vanish.
\end{lemma}
\begin{proof} The level sets are nonempty and compact. By continuity and the endpoint
signs,
\[
 \begin{gathered}
 -h<y\le z<h,\qquad u(x'+ze)=u(x'+ye)=0,\\
 u>0\text{ above }z,\qquad u<0\text{ below }y.
 \end{gathered}
\]
Indeed $y>z$ would give both strict signs at a level between them.
The selected points thus lie on the respective phase boundaries.

For $x'_j\to x'$, compactness and continuity make every subsequential
limit of $z(x'_j)$ an admissible level at $x'$. Hence
\[
 \limsup_jz(x'_j)\le z(x'),\qquad
 \liminf_jy(x'_j)\ge y(x')
\]
by the reversed argument for $y$. Both height functions and both graphs are Borel measurable. For any Borel subset $E$ of
one of these graphs, orthogonal projection $\pi$ is one-Lipschitz.
Projecting arbitrary Hausdorff covers gives
$\mathcal H^{n-1}(\pi E)\le\mathcal H^{n-1}(E)$, since no
diameter increases. Apply this to the graph subsets where
$F>t$. Their projections are Borel, because the selected heights
are Borel functions and $F$ is continuous. Writing $G_z=\{x'+z(x')e:x'\in Q\}$, the layer-cake formula gives
\[
 \begin{aligned}
 \int_Q F(x'+z(x')e)\,dx'
 &=\int_0^\infty\mathcal H^{n-1}(\pi(G_z\cap\{F>t\}))\,dt\\
 &\le\int_0^\infty\mathcal H^{n-1}(G_z\cap\{F>t\})\,dt\\
 &=\int_{G_z}F\,d\mathcal H^{n-1}.
 \end{aligned}
\]
This proves \eqref{ASWfiberprojection} without assuming differentiability of the height functions.

For every fiber, if $D=c_--c_+>0$, then
\[
 D=(c_--y)+(y-z)+(z-c_+)
       \le |y-c_-|+|z-c_+|.
\]
Integration and Cauchy--Schwarz give
\[
 D|Q|\le\int_Q(|y-c_-|+|z-c_+|)
 \le|Q|^{1/2}\left(\frac{\sqrt{E_-}}{a_-}
                         +\frac{\sqrt{E_+}}{a_+}\right).
\]
This proves \eqref{ASWfiberorder}; for $D\le0$ it is immediate. There is a fiber where the sum of
the two squared errors is at most twice its average. At its
upper selected point,
\[
 \begin{aligned}
 a_+(z-c_+)^+&\le |a_+(z-c_+)|,\\
 a_-(z-c_-)^-&\le a_-(y-c_-)^-\le |a_-(y-c_-)|,
 \end{aligned}
\]
because $z\ge y$. This proves \eqref{ASWfibercenter}.
The case of zero average follows by choosing a fiber outside the
null set where either error is nonzero.\end{proof}

\begin{proposition}\label{ASWlocaloffsetcenter}

Under the hypotheses of Proposition \ref{ASWlocalvalues}, decrease
the threshold as necessary and use its locally minimizing translations
$c_\pm$ on $D_\pm=\Omega_u^\pm\cap B_{2\rho}$. Then
\begin{equation}\label{ASWlocaloffsetorder}
 (c_--c_+)^+
 \le C\delta\left(\frac1{a_+}+\frac1{a_-}\right)
 \le\frac{C\delta}{\|u\|_{L^2(B_1)}}.
\end{equation}
There exists $x^0\in\Gamma_u^+\cap B_{\rho/8}$ with
\begin{equation}\label{ASWlocalapproximable}
 \max\{a_+(e\cdot x^0-c_+)^+,
             a_-(e\cdot x^0-c_-)^-\}\le C\delta.
\end{equation}
The point need not be a two-phase point. The two affine traces
used to choose it are kept distinct.
\end{proposition}
\begin{proof} In \eqref{ASWsamewitnessclose} choose
$\varepsilon\le\rho\min\{\beta_+,\beta_-\}/128$. Put
$h\coloneqq \rho/16$ and $Q=\{x'\in e^\perp:|x'|<h\}$.
The cylinder $\overline Q\times[-h,h]$ lies in $B_\rho$.
Its top and bottom have strict opposite signs, because the
corresponding values of $P$ have magnitude at least
$h\min\{\beta_+,\beta_-\}>\varepsilon$. Every zero in this cylinder
has $|e\cdot x|\le\varepsilon/\min\{\beta_+,\beta_-\}\le\rho/128$.
In particular its selected points lie in $B_{\rho/8}$.
Apply Lemma \ref{ASWfiberselection}.

On the selected graphs,
\[
 V_+=-a_+(z-c_+)/\delta,\qquad V_-=-a_-(y-c_-)/\delta.
\]
Thus \eqref{ASWlocaltracebound} and \eqref{ASWfiberprojection} give
\[
 E_++E_-\le\delta^2\sum_{\sigma=\pm}
       \int_{\Gamma_u^\sigma\cap B_\rho}|V_\sigma|^2
                                      \,d\mathcal H^{n-1}
 \le C\delta^2.
\] Since the positive measure $|Q|$ is a
fixed dimensional constant here, \eqref{ASWfiberorder} gives the
first inequality in \eqref{ASWlocaloffsetorder}. Lemma
\ref{ASWsamewitnessamplitudes} and the bound for $a_+/a_-$ from \eqref{eq:common-excess} give
the second. Equation \eqref{ASWfibercenter} proves
\eqref{ASWlocalapproximable}. This last selection does not need
the amplitude comparison or the estimate for the difference of the two translations.\end{proof}

For $r=7/8$, set $w_r(y)\coloneqq u(x^0+ry)/r$,
$c_\sigma^r=(c_\sigma-e\cdot x^0)/r$ and
$\delta_r=r^{-(n+1)/2}\delta$. Since $B_r(x^0)\subset B_1$,
restriction and scaling give
\begin{equation}\label{ASWseveneighths}
 \begin{split}
 M(w_r,a_\pm e,1,0)&\le\delta_r,\qquad w_r(0)=0,\\
 \max\{a_+(-c_+^r)^+,a_-(-c_-^r)^-\}
 &\le C\delta/r=C r^{(n-1)/2}\delta_r.
 \end{split}
\end{equation}
Here we have kept the same gradients and rescaled the translations. Next
we minimize the errors again on a smaller ball and estimate how much the
parameters change.

\begin{proposition}\label{ASWrefittedcenter}

Let $x^0$ be as in Proposition \ref{ASWlocaloffsetcenter} and put
\[
 s\coloneqq \rho/2,\qquad w(y)\coloneqq u(x^0+sy)/s,\qquad
 d\coloneqq s^{-(n+1)/2}\delta.
\]
For sufficiently small $\delta$, choose $(\widetilde a_+,\widetilde
a_-)\in\mathcal S_\lambda$ and a unit vector $\widetilde e$ minimizing
$M(w,\widetilde a_\pm\widetilde e,1,0)$. One may instead minimize with the original
direction $e$ prescribed. For either choice let
$\widetilde c_\pm$ minimize the independent unweighted value
error on $D_\pm^w=\Omega_w^\pm\cap B_1$. Both new slopes
are positive. Define
\[
 \widetilde V_\pm(y)\coloneqq 
 \frac{w(y)-\widetilde a_\pm
                (\widetilde e\cdot y-\widetilde c_\pm)}d
       \quad\hbox{in }\Omega_w^\pm.
\]
Then
\begin{equation}\label{ASWrefitbounds}
\begin{split}
 &M(w,\widetilde a_\pm\widetilde e,1,0)\le d,
   \qquad w(0)=0,\qquad \|w\|_{L^2(B_2)}\le C,\\
 &\int_{D_\pm^w}|\widetilde V_\pm|^2\le C,\qquad
   \int_{\Gamma_w^\pm\cap B_{3/4}}
           |\widetilde V_\pm|^2\,d\mathcal H^{n-1}\le C,\\
 &\max\{\widetilde a_+(-\widetilde c_+)^+,
              \widetilde a_-(-\widetilde c_-)^-\}\le Cd,\\
 &(\widetilde c_--\widetilde c_+)^+
       \le Cd\left(\frac1{\widetilde a_+}
                         +\frac1{\widetilde a_-}\right).
\end{split}
\end{equation}
Moreover $\widetilde a_\pm\asymp\|w^\pm\|_{L^2(B_1)}$
with dimensional comparison constants, and each is comparable
to $\|w\|_{L^2(B_1)}$ with constants also depending on the weight
ratio. The phase traces in the second line are the continuous
affine traces. The original two-phase point now has coordinates $-x^0/s\in B_{1/4}$.
The new origin need only be on the positive phase boundary. All
estimates concern the minimizers of the two errors for $w$.
\end{proposition}
\begin{proof} All the balls used in the original coordinates lie in $B_{2\rho}$.
In particular,
\[
 B_{3s/4}(x^0)\subset B_\rho,\qquad B_s(x^0)\subset B_{2\rho}.
\]
Minimality is preserved under this
spatial transformation. Since $u(x^0)=0$ and the old Lipschitz
bound is $L$, one has $|w(y)|\le L|y|$ on $B_2$, giving the
norm bound. The change of variables maps $-x^0/s$ to the original two-phase point.

Write $\nu_\pm\coloneqq a_\pm e$ and put
\[
 \ell_\pm(y)\coloneqq a_\pm(e\cdot y-c_\pm^s),\qquad
 c_\pm^s\coloneqq (c_\pm-e\cdot x^0)/s,\qquad
 F_\pm\coloneqq w-\ell_\pm.
\]
The exact spatial scaling and restriction of the old energy give
\[
 M(w,\nu_\pm,1,0)\le d.
\]
The bounds of Proposition~\ref{ASWlocalvalues}, restricted to the
physical balls above and then rescaled, give
\begin{equation}\label{ASWoldfittransport}
 \begin{split}
 \int_{D_\sigma^w}|F_\sigma|^2
     &\le C s^{-n-2}\delta^2=(C/s)d^2,\\
 \int_{\Gamma_w^\sigma\cap B_{3/4}}|F_\sigma|^2
                 \,d\mathcal H^{n-1}
     &\le C s^{-n-1}\delta^2=Cd^2,\\
 \max\{\ell_+(0)^+,\ell_-(0)^-\}
     &\le C\delta/s=C s^{(n-1)/2}d.
 \end{split}
\end{equation}
The rescaling factor $s^{-1}$ has not been dropped; $s=1/2048$ is a
fixed constant and is absorbed only after this identity.

Comparison with the original profile also controls the phase masses on
the new unit ball. Let $b=e\cdot x^0/s$. Our selection gives
$|b|\le1/64$, after the previous choice of $\varepsilon$.
The function $w$ is within $\varepsilon/s\le\min\{\beta_+,\beta_-\}/64$
of the translated contacting plane
\[
 P_s(y)=a_+(e\cdot y+b)^+-a_-(e\cdot y+b)^-.
\]
On $B_{1/8}(e/2)$ it follows that $w\ge a_+/4$, and on
$B_{1/8}(-e/2)$ that $w\le-a_-/4$. Thus, with dimensional
$c_n>0$,
\begin{equation}\label{ASWrefitmass}
 |D_\pm^w|\ge c_n,\qquad
 m_\pm^w\coloneqq \int_{B_1}w^\pm\ge c_n a_\pm.
\end{equation}
The two balls and the comparison with $P_s$ give, for each sign,
\[
 \tfrac14|B_{1/8}|^{1/2}a_\sigma
 \le\|w^\sigma\|_{L^2(B_1)}
 \le |B_1|^{1/2}\sup_{B_1}w^\sigma
 \le2|B_1|^{1/2}a_\sigma.
\]

Lemma \ref{ASWfitcontract} gives a minimum of the weighted error. It is at most $d$, since the
original gradients are admissible for both choices of the class. For
$\widetilde\nu_\sigma=\widetilde a_\sigma\widetilde e$,
the weighted triangle inequality on the actual phase gives
\begin{equation}\label{ASWfitvectordifference}
 m_\sigma^w|\widetilde\nu_\sigma-\nu_\sigma|^2
 \le2\int_{D_\sigma^w}w^\sigma|\nabla w-\nu_\sigma|^2
   +2\int_{D_\sigma^w}w^\sigma
                          |\nabla w-\widetilde\nu_\sigma|^2
 \le4d^2.
\end{equation}
Choose $d$ so small, using $a_\sigma\ge\beta_\sigma>0$, that
\[
 |\widetilde\nu_\sigma-\nu_\sigma|
 \le\frac{2d}{\sqrt{c_n a_\sigma}}\le\frac{a_\sigma}{2},
 \qquad
 \frac{a_\sigma}{2}\le\widetilde a_\sigma
                         \le\frac{3a_\sigma}{2}.
\] The comparison with the phase and total norms
now follows from \eqref{ASWrefitmass} and the bound for $a_+/a_-$ from \eqref{eq:common-excess}. Normalizing these nonzero vectors gives
\[
 |\widetilde e-e|
 \le\frac{2|\widetilde\nu_\sigma-\nu_\sigma|}{a_\sigma}
 \le Cd,
\]
with a constant uniform for the fixed positive weights.

It remains to control the new value fits. Write
$\ell_\sigma=\nu_\sigma\cdot y+k_\sigma$ and let
\[
 \widetilde b_\sigma=
 \frac1{|D_\sigma^w|}\int_{D_\sigma^w}
            (w-\widetilde\nu_\sigma\cdot y),\qquad
 \widetilde c_\sigma=-\widetilde b_\sigma/\widetilde a_\sigma.
\]
These are exactly the minimizing independent value fits. Since
$w=F_\sigma+\nu_\sigma\cdot y+k_\sigma$ on the phase,
\[
 |\widetilde b_\sigma-k_\sigma|
 \le |D_\sigma^w|^{-1/2}\|F_\sigma\|_{L^2(D_\sigma^w)}
       +|\widetilde\nu_\sigma-\nu_\sigma|\le Cd.
\]
Thus, by \eqref{ASWoldfittransport} and \eqref{ASWrefitmass}, the
new affine function
$\widetilde\ell_\sigma=
\widetilde\nu_\sigma\cdot y+\widetilde b_\sigma$ satisfies
\begin{equation}\label{ASWaffinefittransfer}
 \sup_{B_1}|\widetilde\ell_\sigma-\ell_\sigma|\le Cd.
\end{equation}
Together with the first line of \eqref{ASWoldfittransport},
\[
 \|w-\widetilde\ell_\sigma\|_{L^2(D_\sigma^w)}
 \le\|F_\sigma\|_{L^2(D_\sigma^w)}
       +|D_\sigma^w|^{1/2}
                      \|\widetilde\ell_\sigma-\ell_\sigma\|_\infty
 \le Cd.
\]
The earlier local phase-measure estimates \eqref{ASWphasebounds}
and \eqref{eq:boundary-measure-comparison} give
\[
 \mathcal H^{n-1}(\Gamma_w^\sigma\cap B_{3/4})\le C.
\]
Here $w$ minimizes on $B_2$ with the same weights and Lipschitz bound.
This area bound, \eqref{ASWaffinefittransfer} and
\eqref{ASWoldfittransport} give the new trace bound. The one-Lipschitz
maps $t\mapsto t^\pm$ and the third line of
\eqref{ASWoldfittransport} give the third line of \eqref{ASWrefitbounds}.

For the last line of \eqref{ASWrefitbounds}, require
$|\widetilde e-e|\le1/64$. On the cylinder with base
$\{|y'|<1/8\}\subset\widetilde e^\perp$ and heights $\pm1/4$,
\[
 |b|\le1/64,\qquad |(e-\widetilde e)\cdot y|<1/64,\qquad
 \tfrac14-\tfrac2{64}>\frac{\varepsilon}{s\beta_{\min}}.
\]
Thus $P_s$ and the uniform error give opposite strict signs at its
ends. The cylinder lies in $B_{3/4}$. Lemma
\ref{ASWfiberselection}, applied with the new direction, new
translations and the just-proved trace bounds, gives the desired
inequality. No second change of center is made.\end{proof}

\begin{remark}[Comparison of the original means]\label{rem:original-local-means}
For the original bounded function and the same vectors, the
independent means on $B_1$ and on $B_{2\rho}$ differ by $O(\delta)$.
Indeed Proposition~\ref{ASWT22contact}, with $\theta=R=1/2$,
gives the whole-ball translation bound and bounds
$|u/a_\pm-e\cdot x|$ by $C\delta$ on each phase in $B_{2\rho}$.
Averaging on that smaller phase bounds its mean by the same order.
This argument compares these two domains with unchanged
vectors; it does not identify their minimizers or compare new
directions. The preceding construction does not use this consequence.
\end{remark}

\subsection{ACF comparison for the refitted data}
\label{subsec:refitted-acf}
In what follows we write $u,d,e,a_\pm,c_\pm$ for $w,d,\widetilde
e,\widetilde a_\pm,\widetilde c_\pm$ in
Proposition~\ref{ASWrefittedcenter}. The gradient fit and the
independent value fits use this same $B_1$. Put
\[
 U_2\coloneqq \|u\|_{L^2(B_1)},\qquad
 V_\sigma\coloneqq \frac{u-a_\sigma(e\cdot x-c_\sigma)}d
       \quad\hbox{on }\Omega_u^\sigma.
\]
We have $a_\sigma\asymp U_2\ge c>0$ and may require $d\le U_2$.
The original two-phase point is now at $z_*\in B_{1/4}$.
Constants depend on $n,A,\lambda_\pm$. We may decrease the threshold for $\delta$ in
Proposition~\ref{ASWrefittedcenter} without changing these bounds. For $n\ge2$ write
\[
 \Psi_\sigma(u,r,z)\coloneqq r^{-2}\int_{B_r(z)}
       |x-z|^{2-n}|\nabla u^\sigma|^2,
\]
\[
 \Psi(u,r,z)=\Psi_+(u,r,z)\Psi_-(u,r,z).
\]
When the center is omitted, the ball is centered at the origin. The product is the functional of
Lemma~\ref{ACF} applied to the positive and negative parts.

\begin{lemma}\label{ASWtracebuffer}

For these same parameters we also have
\begin{equation}\label{ASWbufferbounds}
 \int_{\Gamma_u^\pm\cap B_{3/2}}|V_\pm|^2
                 \,d\mathcal H^{n-1}\le C,
 \qquad |c_\pm|\le1/16.
\end{equation}
After rotation to $e=e_n$, throughout $B_{3/2}$ one has
\begin{equation}\label{ASWbuffercaps}
 x_n\ge1/8\ \Longrightarrow\ u(x)>0,
 \qquad x_n\le-1/8\ \Longrightarrow\ u(x)<0.
\end{equation}
The function is Lipschitz on $B_2$ with the inherited bound.
Neither a new fit nor a new change of center is made here.
\end{lemma}
\begin{proof} Use the notation of Proposition
\ref{ASWrefittedcenter} temporarily, with original function $u_0$,
original tolerance $\delta$, scale $s=\rho/2$, selected zero $x^0$,
and $u(y)=u_0(x^0+sy)/s$. The ball on which we need the trace estimate satisfies
\[
 B_{3s/2}(x^0)\subset B_{7\rho/8}\subset B_\rho,
 \qquad |x^0|<\rho/8.
\]
Thus the old squared trace integral on $B_{3/2}$ is at most
$Cs^{-n-1}\delta^2=Cd^2$, as in \eqref{ASWoldfittransport}.
The vector and intercept changes in \eqref{ASWaffinefittransfer}
bound the affine change on this ball by $Cd$. Since $u$ minimizes
on $B_2$ with the inherited Lipschitz bound on a neighborhood of
$\overline B_{3/2}$, \eqref{ASWphasebounds} and
\eqref{eq:boundary-measure-comparison} bound its phase-boundary area there.
The trace estimate follows for the same fitted translations.

Decrease the original threshold so that the error $\varepsilon$ in
\eqref{ASWsamewitnessclose} tends to zero. Where the signs of $u$ and the original profile agree, the original
affine residual is at most $\varepsilon$; where their signs differ,
$|P|\le\varepsilon$ and the slope ratio is at most $\kappa_\lambda$.
Thus its absolute value is at most $(1+\kappa_\lambda)\varepsilon$.
Averaging and using $|e_0\cdot x^0|\le\varepsilon/\beta_{\min}$
make the transported translations tend to zero. The intercept change
$Cd$ and the new slope lower bound $\beta_{\min}$ then give
$|c_\sigma|\le1/16$.

In the old direction $e_0$, the rescaled function is within
$\varepsilon/s$ of the contact plane with height
$e_0\cdot y+b$, where $|b|\le\varepsilon/(s\beta_{\min})$.
Moreover $|e-e_0|\le Cd$ by \eqref{ASWfitvectordifference}.
Choose the threshold so that
\[
 \tfrac32Cd+|b|<1/32,\qquad
 \varepsilon/s<\beta_{\min}/32.
\]
For $|y|\le3/2$ and $e\cdot y\ge1/8$,
\[
 e_0\cdot y+b\ge1/8-1/32=3/32,\qquad
 u(y)\ge3\beta_{\min}/32-\varepsilon/s>0.
\]
The reversed inequalities give $u(y)<0$ when $e\cdot y\le-1/8$. This proves both cap assertions.
All physical balls lie in the original region with a Lipschitz
bound, proving the last claim.\end{proof}

\begin{lemma}\label{ASWmismatchmoment}

Use coordinates adapted to a chosen sign:
\[
 \eta_+=1,\quad\eta_-=-1,\quad
 t_\sigma=\eta_\sigma e\cdot x,\quad
 k_\sigma=\eta_\sigma c_\sigma,\quad
 H_\sigma=\{t_\sigma>k_\sigma\}.
\]
The symmetric difference between the phase and its reference half-space
satisfies
\begin{equation}\label{ASWunsignedmoment}
 a_\sigma^2\int_{B_1\cap(\Omega_u^\sigma\triangle H_\sigma)}
 \bigl((t_\sigma-k_\sigma)^2
           +|k_\sigma|\,|t_\sigma-k_\sigma|\bigr)\,dx
 \le Cd^2.
\end{equation}
The weight in this integral vanishes on the reference plane, so the
estimate allows a larger discrepancy near that plane.
\end{lemma}
\begin{proof} Fix the sign and abbreviate $t=t_\sigma$, $k=k_\sigma$
and $a=a_\sigma$. Take the compact cylinder with base
$\overline Q=\{|x'|\le1\}$ in $e^\perp$ and levels
$[-1/4,1/4]$ in direction $\eta_\sigma e$. It lies in $B_{3/2}$.
At its top the chosen phase is present, and at its bottom the
opposite phase is present. Thus each fiber meets the chosen
phase boundary, strictly between these levels. Its intersection
with that boundary is a nonempty compact set. Let $l(x')$ and
$h(x')$ be its minimum and maximum heights.

Below $l$ the chosen phase is absent, and above $h$ it is present.
Indeed a connected interval disjoint from the boundary cannot
change its membership in the open phase, and the two endpoint
memberships are known. Consequently the mismatch on this fiber
is contained in
\begin{equation}\label{ASWcorrectfiberinterval}
 [\min\{l,k\},\max\{h,k\}].
\end{equation}
This includes the reference height even when $l=h$.
Outside the cylinder, points in $B_1$ with $|t|>1/4$ have no
mismatch, by \eqref{ASWbuffercaps} and $|k|\le1/16$.

The maximum of this closed boundary section is upper
semicontinuous and the minimum lower semicontinuous: along
converging base points, extract converging selected heights and
use the closedness of the phase boundary. Thus the two extreme heights are Borel functions. The Hausdorff-cover and layer-cake proof of
\eqref{ASWfiberprojection} applies to each graph separately.
On that boundary, $a^2(t-k)^2=d^2|V_\sigma|^2$. Hence
\[
 a^2\int_Q\bigl((h-k)^2+(l-k)^2\bigr)\,dx'\le Cd^2
\]
by \eqref{ASWbufferbounds}. Finally, integrating from
$\min\{l,k\}$ to $\max\{h,k\}$ gives the exact bound
\[
\begin{aligned}
 &\int_{\min\{l,k\}}^{\max\{h,k\}}
          \bigl((t-k)^2+|k||t-k|\bigr)\,dt\\
 &\quad=\frac{(h-k)_+^3+(k-l)_+^3}{3}
       +\frac{|k|}{2}\bigl((h-k)_+^2+(k-l)_+^2\bigr).
\end{aligned}
\]
All endpoint distances are bounded by $1/4+1/16$; thus the
right side is at most $C((h-k)^2+(l-k)^2)$. Integrating in
$x'$ proves \eqref{ASWunsignedmoment}. No inclusion between
the phase and the reference half-space was assumed.\end{proof}

\begin{proposition}\label{ASWlocalACF}

Let $n\ge2$ and keep the parameters of
Proposition~\ref{ASWrefittedcenter}. Set
\[
 h_+\coloneqq a_+(e\cdot x-c_+)^+,
 \qquad h_-\coloneqq a_-(e\cdot x-c_-)^-,\qquad p\coloneqq h_+-h_-.
\]
For a nonnegative function $f$ write
$\mathcal E(f,r)\coloneqq r^{-2}\int_{B_r}|x|^{2-n}|\nabla f|^2$.
There is one $r_0\in(7/8,1)$ such that both signs satisfy
\begin{equation}\label{ASWcommonradius}
 \bigl|\Psi_\pm(u,r_0)-\mathcal E(h_\pm,r_0)\bigr|
 \le C\bigl(d a_\pm+d\sqrt{U_2}+d^2\bigr)\le CdU_2.
\end{equation}
Moreover, at that same radius,
\begin{equation}\label{ASWouterphase}
 \begin{aligned}
 \Psi_\pm(u,r_0)\le\Psi_\pm(p,1)+CdU_2,
 &\qquad
 \Psi_\pm(u,r_0)\le A_n a_\pm^2+CdU_2,
 \\
 & A_n=\frac{|\mathbb S^{n-1}|}{4}.
 \end{aligned}
\end{equation}
The function $p$ need not minimize the Bernoulli energy. Its
positive and negative parts need not equal $h_+$ and $h_-$ if
their supports overlap. No ACF monotonicity is applied to $p$.
\end{proposition}
\begin{proof}
The radial identity \eqref{ASWweakGreenACF} applies to each
nonnegative phase part and to each affine cap. It retains the
term $-\kappa_n f(0)^2$, where
$\kappa_n=(n-2)|\mathbb S^{n-1}|/2$; in dimension two it is zero.
Its almost-everywhere radial formulation requires no boundary normal.

We next choose one radius for all estimates. Let
$v_\sigma=\eta_\sigma V_\sigma$ on the chosen phase, with
the notation of Lemma \ref{ASWmismatchmoment}. There
\[
 f=u^\sigma=a_\sigma(t_\sigma-k_\sigma)+d v_\sigma,
 \qquad \nabla f=a_\sigma\eta_\sigma e+d\nabla v_\sigma.
\]
The bulk value bounds and the definition of excess give
\[
 \sum_{\sigma=\pm}\int_{B_1\cap\Omega_u^\sigma}v_\sigma^2\le C,
 \qquad
 \sum_{\sigma=\pm}\int_{B_1\cap\Omega_u^\sigma}
                 u^\sigma|\nabla v_\sigma|^2\le1.
\]
Also $U_2^{-1}\int_{B_1}|u|\le|B_1|^{1/2}$. Normalize the mass
by $U_2$ and the mismatch moment by $d^2$, and sum over both signs.
Polar coordinates bound the radial integral of this nonnegative sum
on $(7/8,1)$. A set of positive measure of radii therefore satisfies
\begin{equation}\label{ASWgoodradius}
 \begin{split}
 &\int_{\partial B_r\cap\Omega_u^\sigma}v_\sigma^2\le C,
 \qquad \int_{\partial B_r}|u|\le CU_2,\\
 &\int_{\partial B_r\cap\Omega_u^\sigma}
                  u^\sigma|\nabla v_\sigma|^2\le C,\\
 &a_\sigma^2\int_{\partial B_r\cap(\Omega_u^\sigma\triangle H_\sigma)}
       \bigl((t_\sigma-k_\sigma)^2
            +|k_\sigma||t_\sigma-k_\sigma|\bigr)\le Cd^2.
 \end{split}
\end{equation}
For example, take radii where the normalized sum is no more
than twice its average. Choose $r_0$ in that set outside the
null set where \eqref{ASWweakGreenACF} or the radial traces fail.

Fix a sign and write $a,t,k,v$ for its data. Expanding the
outer integral for $f=u^\sigma$ at $r=r_0$ gives $I_1+I_2+I_3$,
where all the following surface integrals are over
$\partial B_r\cap\Omega_u^\sigma$:
\begin{align*}
 I_1&=\int\frac{a^2}{r^{n-1}}
              \left(\frac n2(t-k)^2+k(t-k)\right),\\
 I_2&=\frac d{r^{n-1}}\int
       \left(a[t+(n-2)(t-k)]v+\frac{n-2}{2}d v^2\right),\\
 I_3&=\frac d{r^{n-2}}\int f\partial_r v.
\end{align*}
Here $f(0)=0$. For $h=a(t-k)^+$ the same $I_1$ integrand
is integrated over $\partial B_r\cap H_\sigma$, and one
subtracts $\kappa_n h(0)^2$. The difference of the two
$I_1$ terms is the integral of
$\chi_{\Omega_u^\sigma}-\chi_{H_\sigma}$ times that integrand.
Its absolute value is at most $Cd^2$ by the last line of
\eqref{ASWgoodradius}.

The other two terms satisfy
\[
\begin{aligned}
 |I_2|&\le C(da+d^2),\\
 |I_3|&\le Cd
       \left(\int_{\partial B_r}f\right)^{1/2}
       \left(\int_{\partial B_r\cap\Omega_u^\sigma}
                              f|\nabla v|^2\right)^{1/2}
       \le Cd\sqrt{U_2}.
\end{aligned}
\]
The first estimate uses $|t|\le1$, $|k|\le1/16$, bounded
sphere area and the first line of \eqref{ASWgoodradius}.
The third line of \eqref{ASWrefitbounds} gives $h(0)\le Cd$, so the center
term is at most $Cd^2$. Division by $r^2$, with $r>7/8$,
proves the first inequality of \eqref{ASWcommonradius}.
The second follows from $a\asymp U_2$, $U_2\ge c>0$ and $d\le U_2$.
It remains to compare the planar energies with the desired
outer and contact values. Define
\[
 F_n(q)\coloneqq \int_{B_1\cap\{x_n>q\}}|x|^{2-n}\,dx.
\]
This is nonincreasing, $F_n(0)=A_n$, and it is Lipschitz for
$|q|\le1$. Indeed its slice integral is bounded by
\[
 \int_{|x'|<1}(|x'|^2+q^2)^{(2-n)/2}\,dx'
 \le |\mathbb S^{n-2}|,
\]
using polar coordinates in $\mathbb R^{n-1}$; for $n=2$
the integrand is $1$ and the same bound is $2$.
Since $\mathcal E(h,r)=a^2F_n(k/r)$,
\[
 \begin{cases}
 \mathcal E(h,r)\le a^2F_n(k)=\mathcal E(h,1),&k\ge0,\\
 \mathcal E(h,r)-\mathcal E(h,1)\le Ca^2|k|\le Cad,&k<0,
 \end{cases}
 \qquad ak^-=h(0)\le Cd.
\]
Moreover $\mathcal E(h,r)\le A_na^2+Cad$ in both cases. This proves the second bound in
\eqref{ASWouterphase}, and its first bound with
$\mathcal E(h_\sigma,1)$ in place of $\Psi_\sigma(p,1)$.

If $c_-\le c_+$, the two reference supports are disjoint and
$p^\sigma=h_\sigma$. If $D=c_--c_+>0$, the difference of
their phase energies is confined to the slab
$c_+<e\cdot x<c_-$. All relevant gradients are bounded by
$a_++a_-$. The slice bound for $F_n$ and the overlap bound in \eqref{ASWrefitbounds} give
\[
 |\Psi_\sigma(p,1)-\mathcal E(h_\sigma,1)|
 \le C(a_++a_-)^2D\le CdU_2.
\]
Here $a_\pm\asymp U_2$ and $D\le Cd/U_2$ are used explicitly.
This proves \eqref{ASWouterphase} with the same fitted translations.\end{proof}

\begin{corollary}\label{ASWfixedACF}

For the same fits and $n\ge2$, let $E=CdU_2$ with a sufficiently
large constant. For every $0<r<7/8$,
\begin{equation}\label{ASWfixedouterproduct}
 \Psi(u,r)\le
    [\Psi_+(p,1)+E][\Psi_-(p,1)+E].
\end{equation}
There is also the fixed contact-plane estimate
\begin{equation}\label{ASWcontactproduct}
 \Psi(u,r)\le A_n^2a_+^2a_-^2
                  +CdU_2(a_+^2+a_-^2).
\end{equation}
The reference on the right does not change with $r$.
\end{corollary}
\begin{proof} The phase parts $u^\pm$ are continuous,
nonnegative, subharmonic, vanish at zero and have disjoint
positivity sets. Their Lipschitz bound makes their weighted
energies finite, since $\int_{B_r}|x|^{2-n}dx=|\mathbb S^{n-1}|r^2/2$.
Thus Lemma~\ref{ACF} applies.
For the single radius $r_0$ from Proposition \ref{ASWlocalACF},
\[
 \Psi(u,r)\le\Psi(u,r_0)
       =\Psi_+(u,r_0)\Psi_-(u,r_0),\qquad r<7/8<r_0.
\]
Use the first phase bounds to obtain \eqref{ASWfixedouterproduct}.
Use the second phase bounds to obtain, before any absorption,
\[
 \Psi(u,r)\le A_n^2a_+^2a_-^2
                  +A_nE(a_+^2+a_-^2)+E^2.
\]
The final term satisfies
\[
 E^2=C^2d^2U_2^2\le C^2dU_2^3
       \le CdU_2(a_+^2+a_-^2),
\]
since $d\le U_2$ and $a_+^2+a_-^2\ge cU_2^2$. This proves
\eqref{ASWcontactproduct}.
We used monotonicity only for $u$, not for the comparison
profile or either individual phase energy.\end{proof}

\begin{corollary}\label{ASWACFslopes}

The slopes selected by Proposition~\ref{ASWrefittedcenter} satisfy
$a_\pm\ge\beta_\pm=\sqrt2\lambda_\pm$.
If in addition the current origin belongs to $\Gamma''_u$,
every contacting blow-up at that origin, with slopes $b_\pm$,
satisfies
\begin{equation}\label{ASWslopeproduct}
 b_+^2b_-^2\le a_+^2a_-^2+CdU_2(a_+^2+a_-^2),
 \qquad b_\pm\le a_\pm+Cd.
\end{equation}
This statement concerns blow-up slopes at the specified center,
not pointwise or nontangential gradient limits at arbitrary
boundary points.
\end{corollary}
\begin{proof} Both fitted slopes are positive by Proposition
\ref{ASWrefittedcenter}; the part of $\mathcal S_\lambda$ with both slopes positive in
\eqref{eq:canonical-slope-set} gives the exact lower bounds immediately.
For $n=1$, the two affine intervals meeting the original
contact extend to the outer endpoints, since neither can have
two interior zeros. The selected zero is that contact. The
original direction agrees with the positive interval by
\eqref{ASWsamewitnessclose}, and the exact slopes belong to $\mathcal S_\lambda$.
They give zero gradient error even for the prescribed direction.
As both phases have positive mass, every minimizing fit therefore
has $a_\pm=b_\pm$ and the independent translations vanish.

Assume now $n\ge2$.
Lemma \ref{blowupistwoplane}, using only the earlier compactness,
nondegeneracy and ACF rigidity, gives,
along a subsequence at a two-phase center, a limit
$q=b_+(x\cdot f)^+-b_-(x\cdot f)^-$ with a unit vector $f$.
No alignment with $e$ and no uniqueness of this subsequence
are assumed. Uniform Lipschitz bounds and strong $W^{1,2}$
convergence imply convergence of the weighted phase energies:
away from zero the kernel is bounded; on $B_\epsilon$ each
weighted gradient integral is at most $CL^2\epsilon^2$.
First pass to the limit outside this ball, then let
$\epsilon\searrow0$. The ACF density is therefore
$A_n^2b_+^2b_-^2$. Equation \eqref{ASWcontactproduct} gives
the first inequality of \eqref{ASWslopeproduct}, with the
fixed dimensional factor $A_n^{-2}$ absorbed into $C$.

Both pairs satisfy the same jump condition
\[
 a_+^2-a_-^2=b_+^2-b_-^2
           =\beta_+^2-\beta_-^2=2(\lambda_+^2-\lambda_-^2).
\]
If $b_+\le a_+$, also $b_-\le a_-$ and the second assertion
is immediate. Otherwise the product difference factors as
\[
 b_+^2b_-^2-a_+^2a_-^2
 =(b_+-a_+)(b_++a_+)(b_+^2+a_-^2).
\]
Thus
\[
 b_+-a_+
 \le\frac{CdU_2}{b_++a_+}
             \frac{a_+^2+a_-^2}{b_+^2+a_-^2}
 \le\frac{CdU_2}{b_++a_+}\le Cd.
\]
For the other sign use the exact factorization
\[
 b_+^2b_-^2-a_+^2a_-^2
 =(b_--a_-)(b_-+a_-)(b_-^2+a_+^2).
\]
Again the ratio is at most one and $a_-\asymp U_2$, giving
$b_--a_-\le Cd$. No division by a difference of weights or
by a supercriticality parameter occurs.\end{proof}

\begin{lemma}\label{ASWcapproduct}

Let $n\ge2$, and define
\[
 F_n(t)\coloneqq \int_{B_1\cap\{x_n>t\}}|x|^{2-n}\,dx,
 \quad A_n\coloneqq \frac{|\mathbb S^{n-1}|}{4},
 \quad \kappa_n\coloneqq \frac{(n-2)|\mathbb S^{n-1}|}{2},
\]
\[
 G_n(t)=F_n(t)+\kappa_n(t^-)^2.
\]
There is a radius $q_n\in(0,1/4)$ such that $G_n$ is positive, decreasing
and Lipschitz on $[-q_n,q_n]$, and
\begin{equation}\label{ASWoppositecaps}
 G_n(t)G_n(-t)\le A_n^2\qquad(|t|\le q_n).
\end{equation}
Consequently, for $|t_\pm|\le q_n/2$,
\begin{equation}\label{ASWoverlapcaps}
 G_n(t_+)G_n(t_-)\le A_n^2+C_n(t_++t_-)^-.
\end{equation}
\end{lemma}
\begin{proof} The slice bound in Proposition \ref{ASWlocalACF}
shows that $F_n$ is decreasing and Lipschitz. The added term is
also decreasing. Positivity near zero follows from $G_n(0)=A_n>0$.
By reflection, $F_n(-t)=2A_n-F_n(t)$ for $|t|<1$.
For $t\ge0$ put $H_n(t)\coloneqq A_n-F_n(t)$. Then
\begin{equation}\label{ASWcapidentity}
 G_n(t)G_n(-t)-A_n^2
 =-H_n(t)^2+\kappa_n t^2\bigl(A_n-H_n(t)\bigr).
\end{equation}
For $n=2$, $\kappa_n=0$, so the desired sign follows immediately.
For $n\ge3$, slicing and dominated convergence give
\[
 \lim_{t\searrow0}\frac{H_n(t)}t=|\mathbb S^{n-2}|\eqqcolon S_n.
\]
Indeed the slice integrand is dominated by $|x'|^{2-n}$ on
the unit disk in $\mathbb R^{n-1}$, whose integral is $S_n$;
the slice disk tends to that disk.
The strict inequality $S_n^2>\kappa_n A_n$ can be checked
without an asymptotic formula. Write $z\coloneqq (n-2)/2>0$ and let
$\Gamma_{\rm E}$ denote Euler's gamma function. Cauchy--Schwarz
in its defining integral gives
\[
 \Gamma_{\rm E}(z+1/2)^2
 \le\Gamma_{\rm E}(z)\Gamma_{\rm E}(z+1).
\]
The sphere-area formula and
$\Gamma_{\rm E}(z+1)=z\Gamma_{\rm E}(z)$ therefore yield
\[
 \frac{S_n^2}{|\mathbb S^{n-1}|^2}
 =\frac{\Gamma_{\rm E}(n/2)^2}
        {\pi\Gamma_{\rm E}((n-1)/2)^2}
 \ge\frac{n-2}{2\pi}>\frac{n-2}{8}
 =\frac{\kappa_n A_n}{|\mathbb S^{n-1}|^2}.
\]
Choose $q_n>0$ so small that
\[
 \inf_{0<t\le q_n}\frac{H_n(t)^2}{t^2}\ge\kappa_nA_n.
\]
Equation \eqref{ASWcapidentity}, and then symmetry, prove
\eqref{ASWoppositecaps}. If $t_++t_-\ge0$, monotonicity gives
$G_n(t_-)\le G_n(-t_+)$ and proves \eqref{ASWoverlapcaps}
without its error term. Otherwise compare $G_n(t_-)$ with
$G_n(-t_+)$ by its Lipschitz bound. All arguments between those
two numbers lie in $[-q_n,q_n]$, and $G_n(t_+)$ is bounded there.
This proves the remaining case.\end{proof}

\begin{proposition}\label{ASWallcenterACF}

Assume $n\ge2$ and decrease the original excess threshold further.
Write
\[
 \Psi_\pm(u,r,z)\coloneqq r^{-2}\int_{B_r(z)}
          |x-z|^{2-n}|\nabla u^\pm|^2,
\]
\[
 \Psi(u,r,z)=\Psi_+(u,r,z)\Psi_-(u,r,z).
\]
Then for every $z\in B_{7/8}$ with $u(z)=0$ and every
$0<r<1/32$,
\begin{equation}\label{ASWallcenterproduct}
 \Psi(u,r,z)\le A_n^2a_+^2a_-^2
                     +CdU_2(a_+^2+a_-^2).
\end{equation}
No new optimal fit, approximation condition at $z$, or minimizing
property of the combined comparison profile is required.
\end{proposition}
\begin{proof} We first bound the heights of the zeros and of the two planes. The proof of Lemma \ref{ASWtracebuffer} gives, for
every fixed $\eta>0$, after decreasing the original threshold,
\begin{equation}\label{ASWsmallheights}
 |c_\sigma|\le\eta,
 \qquad |e\cdot z|\le\eta
       \quad(z\in B_1,\ u(z)=0).
\end{equation}
At a zero, the old contact plane gives
\[
 |e\cdot z|\le |b|+|e-e_0|
                         +\varepsilon/(s\beta_{\min})\longrightarrow0.
\]
Together with the translation estimate in that proof, this gives
\eqref{ASWsmallheights} qualitatively. Choose $\eta\le q_n/128$.

We also need a slightly stronger version of the already proved
fiber moment. Put $s_\sigma\coloneqq \eta_\sigma(e\cdot x-c_\sigma)$,
where $\eta_+=1$, $\eta_-=-1$, and let
$H_\sigma=\{s_\sigma>0\}$. The same compact sections and the projection argument in Lemma \ref{ASWmismatchmoment} give
\begin{equation}\label{ASWfirstmomentmismatch}
 a_\sigma^2\int_{B_1\cap(\Omega_u^\sigma\triangle H_\sigma)}
                (s_\sigma^2+|s_\sigma|)\,dx\le Cd^2.
\end{equation}
On the enclosing fiber interval,
\[
 \int_{\min\{l,k\}}^{\max\{h,k\}}|t-k|\,dt
       =\tfrac12\big((h-k)_+^2+(k-l)_+^2\big).
\]
The squared term has the sum-of-cubes bound from that lemma.
Bounded endpoint distances and the trace/projection estimate prove
\eqref{ASWfirstmomentmismatch}; outside the cylinder there is no
mismatch. Here again the weight vanishes on the reference plane.

Fix the zero $z$. Its spheres with $1/32<R<1/16$ lie inside
$B_1$. For a sign set
\[
 t\coloneqq \eta_\sigma e\cdot(x-z),\quad
 k\coloneqq \eta_\sigma(c_\sigma-e\cdot z),\quad
 f\coloneqq u^\sigma,
 \quad v\coloneqq \eta_\sigma V_\sigma,
 \quad a\coloneqq a_\sigma.
\]
Thus $s_\sigma=t-k$ and $f=a(t-k)+dv$ on the actual phase.
Apply coarea to the sum over both signs of $v^2$ and
$u^\sigma|\nabla v|^2$ on the actual phases, $|u|/U_2$ on the whole
sphere, and the mismatch integrand in \eqref{ASWfirstmomentmismatch}
divided by $d^2$. The bulk and excess bounds and that moment estimate
bound its radial integral. Choose one $R_z\in(1/32,1/16)$ for all
four bounds and both signs, outside the null sets of invalid traces
or weak Green identities.

Apply \eqref{ASWweakGreenACF} about $z$; its solution-center
term is zero since $u(z)=0$. The expansion is $I_1+I_2+I_3$
with $r$ replaced by $R_z$ and with the $t,k,v$ just specified.
In $I_1$ the integrand is
$a^2R_z^{1-n}[n(t-k)^2/2+k(t-k)]$.
The signed phase/reference difference has absolute value at most
$Cd^2$, by \eqref{ASWfirstmomentmismatch} and $|k|\le2\eta$.
The selected sphere bounds and Cauchy--Schwarz give
\[
 |I_2|\le C(da+d^2),\qquad |I_3|\le Cd\sqrt{U_2}.
\]
All powers of $R_z$ are bounded using $R_z\ge1/32$.
For the affine truncation $h=a(t-k)^+$, its outer Green term is
\[
 \int_{B_{R_z}(z)}|x-z|^{2-n}|\nabla h|^2
       +\kappa_n h(z)^2
 =R_z^2a^2 G_n(k/R_z).
\]
We must retain $\kappa_n h(z)^2$, since we have so far proved the bound in
Remark~\ref{ASWpsidefinition} only at the chosen center. Dividing by $R_z^2$ consequently gives
\begin{equation}\label{ASWdisplacedphase}
 \bigl|\Psi_\sigma(u,R_z,z)-a_\sigma^2G_n(q_\sigma)\bigr|
       \le CdU_2,
 \qquad q_\sigma=\frac{\eta_\sigma(c_\sigma-e\cdot z)}{R_z}.
\end{equation}
Here $a_\sigma\asymp U_2$, $U_2\ge c>0$ and $d\le U_2$ justify
the error absorption, exactly as in \eqref{ASWcommonradius}.

Our height choice gives $|q_\sigma|\le q_n/2$ and
$q_++q_-=(c_+-c_-)/R_z$.
By \eqref{ASWoverlapcaps} and the refitted overlap estimate,
\[
 G_n(q_+)G_n(q_-)\le A_n^2+C(c_--c_+)^+
                          \le A_n^2+Cd/U_2.
\]
Multiply the two upper bounds in \eqref{ASWdisplacedphase}.
Since $G_n$ is bounded and nonnegative here,
\[
 \begin{aligned}
 \Psi(u,R_z,z)
 &\le A_n^2a_+^2a_-^2
       +C\frac dU_2 a_+^2a_-^2
       +CdU_2(a_+^2+a_-^2)+Cd^2U_2^2\\
 &\le A_n^2a_+^2a_-^2+CdU_2(a_+^2+a_-^2),
 \end{aligned}
\]
where $a_\pm\asymp U_2$ and $d\le U_2$. This proves
\eqref{ASWallcenterproduct} at $R_z$.
The continuous nonnegative subharmonic phase parts vanish at $z$,
have disjoint positivity sets and finite weighted energies by the
Lipschitz bound. Lemma~\ref{ACF} therefore extends the estimate to
every $r<1/32<R_z$.\end{proof}

We return to the blow-up argument for the boundary gradient of
Alt and Caffarelli \cite[Section~6]{AC}, used above in
Proposition~\ref{ASWonephaseboundary}. In the presence of the
other phase, the additional estimate we need is the bound for
the monotonicity functional at moving centers proved in
Proposition~\ref{ASWallcenterACF}.

\begin{proposition}\label{ASWallboundarygradient}

Under the preceding local hypotheses, for either sign and every
$z\in\Gamma_u^\pm\cap B_{7/8}$,
\begin{equation}\label{ASWfullgradientlimsup}
 \limsup_{\Omega_u^\pm\ni x\to z}|\nabla u(x)|
                  \le a_\pm+Cd.
\end{equation}
The limit superior is taken along arbitrary sequences in the indicated
phase. No normal or nontangential
trace is asserted to exist.
\end{proposition}
\begin{proof} For $n=1$, every phase interval is affine and cannot have two interior
zero endpoints. The two intervals meeting at the original two-phase point therefore
extend to the outer endpoints. The selected center is that point;
its exact slopes and zero translations give both bounds with zero error.
Assume henceforth $n\ge2$.
Fix $u,z,\sigma$, and let $M$ be the limsup on the left.
It is finite by local Lipschitz continuity. If $M\le a_\pm$
there is nothing to prove. Otherwise choose $x_j\to z$ in
the selected phase with $|\nabla u(x_j)|\to M$, and set
\[
 d_j\coloneqq \operatorname{dist}(x_j,\Gamma_u^\pm),\quad
 y_j\in\Gamma_u^\pm,\quad |x_j-y_j|=d_j,
 \qquad q_j\coloneqq (y_j-x_j)/d_j.
\]
Nearest points exist in an interior compact set for large $j$,
because $d_j\le|x_j-z|\to0$. Put
\[
 v_j(y)\coloneqq u(x_j+d_jy)/d_j.
\]
These are minimizers on expanding balls. The bound
$|u(x_j)|\le Ld_j$ gives $|v_j(y)|\le L(1+|y|)$.
Lemma \ref{ASWcompactness} and diagonal extraction give a global
Lipschitz minimizer $v$ with
\[
 \begin{gathered}
 v_j\to v\quad\text{locally uniformly and strongly in }W^{1,2}_{\rm loc},\\
 q_j\to q,\qquad |q|=1,\qquad v(q)=0.
 \end{gathered}
\]
The ball $B_1(0)$ lies in the selected phase of each $v_j$.
Their selected phase parts are positive harmonic functions
there. Local uniform convergence and the interior Poisson formula
make $v^\pm$ nonnegative and harmonic on $B_1$, with
$|\nabla v^\pm(0)|=M>0$. It is therefore not identically
zero; the strong minimum principle gives $v^\pm>0$ on $B_1$.
In particular $|\nabla v(0)|=M$.
For $y\in\Omega_v^\pm$, phase persistence, the interior estimate
and $x_j+d_jy\to z$ give
\[
 |\nabla v(y)|=\lim_j|\nabla u(x_j+d_jy)|\le M.
\]
On its connected component $D$ containing $B_1$,
\[
 \Delta|\nabla v|^2=2|D^2v|^2\ge0.
\]
The maximum $M^2$ is attained at the interior point zero.
The strong maximum principle and the displayed identity make
$v$ affine on $D$. Write $v^\pm=M(\nu\cdot y-c)$ there,
with $|\nu|=1$. This component is the entire half-space
$H=\{\nu\cdot y>c\}$: it is nonempty, relatively open and
relatively closed in that connected half-space, since an interior
boundary point would have a strictly positive affine value,
contrary to continuity and the definition of a phase component.
It contains $B_1$ and has $q$ on its boundary. Thus $B_1$
is an interior tangent ball at $q$.

Apply Lemma \ref{previousstep3BUPisTP} to the global minimizer
$v$ at $q$. Its contacting or one-phase tangent has selected
slope exactly $M$, since that phase is already affine on $H$.
In the one-phase case the slope is
$\beta_\pm=\sqrt2\lambda_\pm\le a_\pm$.
In the two-phase case denote the two slopes by $b_\pm$;
then $b_\pm=M$ and
\[
 b_+^2-b_-^2=a_+^2-a_-^2
                 =2(\lambda_+^2-\lambda_-^2).
\]
For every fixed $R>0$, \eqref{ASWallcenterproduct} gives
\[
 \Psi(v_j,R,q_j)=\Psi(u,d_jR,y_j)
       \le A_n^2a_+^2a_-^2+CdU_2(a_+^2+a_-^2)
\]
for large $j$. The centers $y_j$ are zeros in $B_{7/8}$ and
$d_jR<1/32$, as required. For the moving centers $q_j$, kernels converge uniformly away from
$B_\epsilon(q)$, strong phase-gradient convergence applies, and the
moving sphere changes a set of vanishing volume. The remaining
weighted integral is at most $CL^2\epsilon^2$, uniformly also at
nearby centers. Let $j\to\infty$, then $\epsilon\searrow0$, to
obtain the same bound for $\Psi(v,R,q)$.
Taking $R\searrow0$ and using the tangent plane yields
\[
 b_+^2b_-^2\le a_+^2a_-^2+CdU_2(a_+^2+a_-^2).
\]
The two exact factorizations in the proof of
\eqref{ASWslopeproduct} now give $b_\tau\le a_\tau+Cd$
for both signs. The denominators satisfy $a_\tau\asymp U_2>0$, so
$M\le a_\pm+Cd$. Uniformity of the ACF estimate in $z$ proves
\eqref{ASWfullgradientlimsup}, including a disappearing opposite
phase in the distance limit.\end{proof}

\begin{corollary}\label{ASWT07gradient}

For the parameters of Proposition~\ref{ASWrefittedcenter} and
sufficiently small $\delta$,
\begin{equation}\label{ASWlocalderivativeupper}
 (\partial_eu-a_\pm)\chi_{\Omega_u^\pm}\le Cd
                    \quad\hbox{in }B_{1/2},
\end{equation}
and \eqref{ASWfullgradientlimsup} holds at every
$z\in\Gamma_u^\pm\cap B_{3/4}$.
\end{corollary}
\begin{proof} For each sign use
$F=u-a_\pm(e\cdot x-c_\pm)$, defined on the entire ball,
and $D=\Omega_u^\pm\cap B_{3/4}$.
The refitted bulk bound gives $\|F\|_{L^2(D)}\le Cd$.
The preceding boundary-gradient proposition implies
$\limsup_{D\ni x\to z}\partial_eF(x)\le Cd$ at every
interior boundary point of $D$. Lemma~\ref{ASWsubharmonicextension}
therefore gives \eqref{ASWlocalderivativeupper} for this sign.
Its proof applies to both signs with this same positive affine
gradient $a_\pm e$; it does not change the sign of the negative
phase's affine residual. Dimension one also follows directly
from the exact contacting profile through the original two-phase point.\end{proof}

\begin{lemma}\label{ASWboundaryselection}

For the preceding data there is $K<\infty$ and a point
$z\in\Gamma_u^+\cap B_{1/8}$ such that
\begin{equation}\label{ASWselectedlimsup}
 \limsup_{\Omega_u^+\ni x\to z}\partial_eu(x)>a_+-Kd.
\end{equation}
\end{lemma}
\begin{proof}
For $n\ge2$, the proof of Lemma~\ref{ASWtracebuffer} gives,
for any fixed small $\eta>0$, strict positive and negative caps
above $\eta$ and below $-\eta$ in $B_{1/2}$ after decreasing
the threshold. Fix $\eta<1/128$. For
$F=u-a_+(e\cdot x-c_+)$ the bulk bound is
$\|F\|_{L^2(\Omega_u^+\cap B_1)}\le Cd$.
The ball $B_{1/32}(e/4)$ is positive, so differentiating its
Poisson formula gives $|\partial_eF(e/4)|\le C_1d$.
Corollary~\ref{ASWT07gradient} gives
$\partial_eF\le C_0d$ in $\Omega_u^+\cap B_{1/2}$.
Lemma~\ref{lem:annular-boundary-selection}, with
$h=\partial_eF$ and $E=d$, proves the assertion.
For $n=1$, the two affine intervals meeting the original contact
extend to the ends of the domain. The selected zero is that contact
and the fitted slopes are exact; thus $h=0$ and any $K>0$ works.
\end{proof}

\begin{lemma}\label{ASWlimsupACFlower}

Let $n\ge2$, let $u$ be a locally Lipschitz minimizer near
$z\in\Gamma_u^+$, and put
$M\coloneqq \limsup_{\Omega_u^+\ni x\to z}|\nabla u(x)|$.
If $M>\beta_+$, then $z\in\Gamma_u''$ and, for every
ball $B_r(z)$ compactly contained in the minimizing domain,
\begin{equation}\label{ASWconcentrationlower}
 \Psi(u,r,z)\ge
 A_n^2 M^2\bigl(M^2-2(\lambda_+^2-\lambda_-^2)\bigr),
 \qquad A_n=|\mathbb S^{n-1}|/4.
\end{equation}
No existence of a classical boundary gradient, a preferred
normal, or a full blow-up limit at $z$ is asserted.
\end{lemma}
\begin{proof} If $z\notin\Gamma_u^-$, continuity and
$z\in\Gamma_u^+$ give a neighborhood on which $u\ge0$.
Proposition \ref{ASWonephaseboundary}, applied on that neighborhood, gives $M=\beta_+$, a contradiction.
Its neighborhood can depend on $u,z$; no uniform separation
from the negative phase is used.

Repeat the distance rescaling in the proof of Proposition
\ref{ASWallboundarygradient}:
\[
 \begin{gathered}
 x_j\to z,\qquad |\nabla u(x_j)|\to M,\qquad
 \rho_j=\operatorname{dist}(x_j,\Gamma_u^+),\\
 |x_j-y_j|=\rho_j,\qquad y_j\in\Gamma_u^+,\qquad
 q_j=(y_j-x_j)/\rho_j\to q,\quad |q|=1,\\
 v_j(y)=u(x_j+\rho_jy)/\rho_j,\qquad |v_j(y)|\le L(1+|y|).
 \end{gathered}
\]
Lemma \ref{ASWcompactness} gives a global minimizer $v$ and local
uniform and strong $W^{1,2}$ convergence. Phase persistence, interior harmonic estimates and the strong
minimum principle give
\[
 v(q)=0,\qquad v>0\text{ on }B_1,\qquad
 |\nabla v(0)|=M,\qquad |\nabla v|\le M\text{ on }\Omega_v^+.
\]
The strong maximum principle applied to
$\Delta|\nabla v|^2=2|D^2v|^2$ makes $v=M(\nu\cdot y-c)$ on the
component containing $B_1$. That component is relatively open and
closed in $\{\nu\cdot y>c\}$: an interior boundary point would have
positive affine value. Hence it is the entire half-space, and $B_1$
is an interior tangent ball at $q$. Lemma \ref{previousstep3BUPisTP} gives a
planar tangent at $q$ with positive slope $M$. Its one-phase
case would require $M=\beta_+$, so its two slopes satisfy
\[
 b_+=M,\qquad b_-^2=M^2-2(\lambda_+^2-\lambda_-^2),
 \qquad b_\sigma\ge\beta_\sigma.
\]

Fix $r$ in the statement and $T>0$. For large $j$, the
balls $B_r(y_j)$ remain in the domain and $\rho_jT<r$.
ACF monotonicity at the zero $y_j$ gives
\[
 \Psi(u,r,y_j)\ge\Psi(u,\rho_jT,y_j)
                 =\Psi(v_j,T,q_j).
\]
The moving-center passage in Proposition \ref{ASWallboundarygradient}
applies: outside $B_\varepsilon$ use uniform kernel and strong
gradient convergence, with vanishing-volume changes of spheres;
inside use the uniform bound $CL^2\varepsilon^2$. First let $j\to\infty$, then $\varepsilon\searrow0$, and finally
$T\searrow0$. The planar tangent gives
\[
 \Psi(u,r,z)\ge\Psi(v,T,q)
 \longrightarrow A_n^2b_+^2b_-^2
 =A_n^2M^2\bigl(M^2-2(\lambda_+^2-\lambda_-^2)\bigr).
\]
This proves \eqref{ASWconcentrationlower}. We apply monotonicity to the continuous nonnegative subharmonic phase
parts of minimizers, with disjoint positivity sets and zero
values at the center, as in Lemma~\ref{ACF}.\end{proof}

\begin{lemma}\label{ASWgapdeficit}

For $n\ge2$ and the functions $G_n$ of Lemma \ref{ASWcapproduct}, decrease
$q_n>0$ if necessary. There are dimensional $c_n,C_n>0$ such
that, for $|t_\pm|\le q_n/2$,
\begin{equation}\label{ASWstrictcapprod}
 G_n(t_+)G_n(t_-)\le A_n^2
       -c_n(t_++t_-)^++C_n(t_++t_-)^-.
\end{equation}
For the fixed fitting data, at every zero $z\in B_{1/4}$
there is $R_z\in(1/32,1/16)$ such that, if $g=c_+-c_-$,
\begin{equation}\label{ASWgapACFupper}
 \Psi(u,R_z,z)\le A_n^2a_+^2a_-^2
       -c_n a_+^2a_-^2g^+
       +CdU_2(a_+^2+a_-^2).
\end{equation}
\end{lemma}
\begin{proof} Slicing gives
$-F_n'(t)\to S_n=|\mathbb S^{n-2}|>0$ as $t\to0$;
this follows by the same dominated convergence used in
Lemma \ref{ASWcapproduct}, and also holds for $n=2$.
For $t<0$, the extra derivative of $\kappa_n(t^-)^2$
is $2\kappa_n t\le0$. Thus, on a smaller interval,
$-G_n'\ge S_n/2$ and $G_n\ge A_n/2$.
If $h=t_++t_-\ge0$, integrate this derivative between
$-t_+$ and $t_-$ to obtain
\[
 G_n(t_+)G_n(t_-)
 \le G_n(t_+)G_n(-t_+)-\tfrac14 A_nS_n h
 \le A_n^2-\tfrac14 A_nS_n h.
\]
For $h<0$, the Lipschitz estimate between the same endpoints
gives $G_n(t_+)G_n(t_-)\le A_n^2+C_n|h|$.
This proves \eqref{ASWstrictcapprod} with no individual
linear cap approximation.

Choose the common good radius in the proof of Proposition
\ref{ASWallcenterACF}. Its exact two-sided comparison is
\eqref{ASWdisplacedphase}, with
\[
 q_+=(c_+-e\cdot z)/R_z,\qquad
 q_-=(e\cdot z-c_-)/R_z.
\]
The qualitative small heights ensure $|q_\sigma|\le q_n/2$;
their sum is $g/R_z$. The common coarea radius and weak Green
expansion used there give
\[
 \begin{gathered}
 C(da_\sigma+d^2+d\sqrt{U_2})\le CdU_2,\qquad u(z)=0,\\
 R_z^{-2}\kappa_n h_\sigma(z)^2
       =\kappa_n a_\sigma^2(q_\sigma^-)^2.
 \end{gathered}
\]
The last term remains in $G_n$. These estimates use the earlier
bulk residual, weighted excess and first mismatch moment, obtained
from the trace squares on compact fibers.

Multiply the two comparisons, retaining their quadratic error:
\[
 \Psi(u,R_z,z)\le a_+^2a_-^2G_n(q_+)G_n(q_-)
       +CdU_2(a_+^2+a_-^2)+Cd^2U_2^2.
\]
Use \eqref{ASWstrictcapprod}, $R_z\in(1/32,1/16)$, and
the earlier overlap estimate $g^-\le Cd/U_2$.
The errors satisfy
\[
 Cd\,a_+^2a_-^2/U_2+Cd^2U_2^2
       \le CdU_2(a_+^2+a_-^2),
\]
using $d\le U_2$ and $a_\sigma\asymp U_2$. The negative gap term can only
be strengthened by the lower bound for $1/R_z$; decreasing
its dimensional coefficient proves \eqref{ASWgapACFupper}.\end{proof}

\begin{lemma}\label{CpmDiffCor}

For the fixed refitted data there is
$C_*>0$ such that, if
\begin{equation}\label{AplusIsLargerThanLambda1}
 a_+\ge\beta_++C_*d,
\end{equation}
then
\begin{equation}\label{eq:interior-contact-assumption}
 \Gamma_u''\cap B_{1/8}\ne\emptyset.
\end{equation}
For all these data, including critical slopes, one has
\begin{equation}\label{EstOnCpmDiff2}
 |c_+-c_-|\le Cd/U_2.
\end{equation}
No estimate divides by the opening or by a difference of
weights. Constants depend on the fixed positive weights and
$A$; no uniformity as a weight vanishes or $A$ diverges is claimed.
\end{lemma}
\begin{proof} In dimension one the two-plane profile through the original two-phase point already gives contact at zero and $c_+=c_-=0$.
For $n\ge2$ choose $K$ from Lemma \ref{ASWboundaryselection}
and $C_*=K+1$. If $a_+\ge\beta_++C_*d$, its selected point
satisfies
\[
 M=\limsup_{\Omega_u^+\ni x\to z}|\nabla u(x)|
       >a_+-Kd\ge\beta_++d.
\]
Lemma \ref{ASWlimsupACFlower} proves that $z$ is two-phase,
establishing \eqref{eq:interior-contact-assumption}.

We next obtain a product lower bound at a suitable zero in
$B_{1/4}$. In the preceding case use this same $z$.
Write $X\coloneqq a_+^2$, $Y=a_-^2$, $t=M^2-X$.
The jump condition reads
$X-Y=2(\lambda_+^2-\lambda_-^2)$.
Decrease the threshold so that
\[
 Kd<a_+/2,\qquad t\ge-2Kda_+\ge-CdU_2.
\]
Then
\[
 (X+t)(Y+t)=XY+t(X+Y)+t^2
 \ge
 \begin{cases}
 XY,&t\ge0,\\
 XY-|t|(X+Y),&t<0.
 \end{cases}
\]
Consequently \eqref{ASWconcentrationlower} implies, for every
permitted $r$,
\begin{equation}\label{ASWgapACFlower}
 \Psi(u,r,z)\ge A_n^2a_+^2a_-^2
                      -CdU_2(a_+^2+a_-^2).
\end{equation}
If $a_+<\beta_++C_*d$, use the original two-phase point
$z_*\in\Gamma_u''\cap B_{1/4}$. The common excess of the squared slopes gives
\[
 \tau=a_+^2-\beta_+^2=a_-^2-\beta_-^2\ge0,
 \qquad \tau\le C_*d(a_++\beta_+)\le CdU_2.
\]
Every subsequential contacting tangent there has
$b_\sigma\ge\beta_\sigma$ by Lemma \ref{blowupistwoplane}.
Weighted strong convergence and ACF monotonicity imply
$\Psi(u,r,z_*)\ge A_n^2\beta_+^2\beta_-^2$.
The exact expansion
\[
 a_+^2a_-^2-\beta_+^2\beta_-^2
     =\tau(a_+^2+a_-^2)-\tau^2
     \le CdU_2(a_+^2+a_-^2)
\]
proves \eqref{ASWgapACFlower} at $z=z_*$ also in this case.
At the zero just selected, compare \eqref{ASWgapACFlower}
at $r=R_z$ with \eqref{ASWgapACFupper}. Cancellation gives
\[
 c_n a_+^2a_-^2g^+\le CdU_2(a_+^2+a_-^2),
 \qquad g=c_+-c_-.
\]
Since $a_\sigma\asymp U_2>0$,
\[
 g^+\le CdU_2\frac{a_+^2+a_-^2}{c_na_+^2a_-^2}\le Cd/U_2,
 \qquad g^-\le Cd/U_2
\]
by the independently established overlap bound. This proves
\eqref{EstOnCpmDiff2}.\end{proof}

\begin{corollary}\label{ASWcontactoffsetcor}
For the same local data, in particular whenever
$\Gamma_u''\cap B_{1/8}\ne\emptyset$,
\begin{equation}\label{EstOnCpmDiff}
 |c_+-c_-|\le Cd/U_2.
\end{equation}
\end{corollary}
\begin{proof} The preceding lemma already proves this for
all the stated data, using the original two-phase point in $B_{1/4}$ when the slopes are
close to critical. \end{proof}

\begin{corollary}\label{ASWadmissiblegapclosed}

For the gradients of Proposition~\ref{ASWrefittedcenter}, minimizing the
value error over translations that give a profile in $\TP$ changes each
affine function by
at most $Cd$. It retains all bulk, trace and center bounds in
\eqref{ASWrefitbounds}, with larger constants. For supercritical
slopes its translations are both
\[
 \overline c=\frac{Q_+c_++Q_-c_-}{Q_++Q_-},
 \qquad Q_\pm=a_\pm^2|\Omega_u^\pm\cap B_1|.
\]
\end{corollary}
\begin{proof} Both $Q_\sigma$ are positive. Exact quadratic
completion in the independent value errors shows that imposing
one common translation adds
\[
 \frac{Q_+Q_-}{Q_++Q_-}(c_+-c_-)^2\le Cd^2,
\]
because $Q_\sigma\le C U_2^2$ and \eqref{EstOnCpmDiff2} holds.
Moreover $\overline c$ lies between $c_-$ and $c_+$, and hence
$a_\sigma|\overline c-c_\sigma|\le Cd$.
The bulk volume and the earlier uniform phase-boundary area
bound therefore retain the residual norms after this change.
The truncated values at zero change by at most $Cd$, since
the positive- and negative-part maps are one-Lipschitz.
The slopes and their gradient minimization are unchanged.
For critical slopes, ordered translations are already admissible;
if their order is reversed, the same weighted common translation minimizes
the constrained quadratic and the same estimates apply.
These are elements of $\TP$ by Lemma
\ref{structureofTP}, not competitors substituted into $u$.
Their value error is the affine error on the actual phases,
not an asserted identity with the global truncated-profile
distance.\end{proof}

\subsection{Trapping between parallel planes and estimates on larger balls}
The boundary estimate of Proposition~\ref{ASWallboundarygradient}
holds throughout $B_{7/8}$. Apply Lemma~\ref{ASWinteriorradius}
with outer radius $7/8$, inner radius $13/16$, and
$F=u-a_\sigma(e\cdot x-c_\sigma)$. Its bulk value norm is
at most $Cd$ and its boundary derivative upper limits are at
most $Cd$. Thus
\begin{equation}\label{eq:refit-directional-bound}
 \partial_eu\le a_\sigma+Cd
       \quad\hbox{in }\Omega_u^\sigma\cap B_{13/16}.
\end{equation}

\begin{lemma}\label{MinDiam}
For these fixed local data and sufficiently small original
excess, there is $C_*>0$ such that, writing
\[
 H=c_++C_*d/a_+,\qquad L=c_--C_*d/a_-,
\]
one has
\begin{equation}\label{FBFlatFromPos}
 u(x)>0\quad(x\in B_{3/4},\ e\cdot x>H),
\end{equation}
\begin{equation}\label{FBFlatFromNeg}
 u(x)<0\quad(x\in B_{3/4},\ e\cdot x<L).
\end{equation}
In particular,
\begin{equation}\label{ASWorientedflatness}
 \begin{gathered}
 \{u=0\}\cap B_{3/4}\subset\{L\le e\cdot x\le H\},
 \qquad H-L\le Cd/U_2,\\
 |e\cdot x|\le Cd/U_2\quad(u(x)=0,\ x\in B_{3/4}).
 \end{gathered}
\end{equation}
Thus $\operatorname{md}(\Gamma_u\cap B_{3/4})\le Cd/U_2$.
The enclosing planes have the fitted direction $e$; their
orientation is not inferred from minimal diameter.
\end{lemma}
\begin{proof} In dimension one the minimizer is the two-plane profile through the original two-phase
point, with zero translations,
and the assertions follow directly. Let $n\ge2$ and use
coordinates $x=x'+te$, $x'\in e^\perp$.
The qualitative comparison in Lemma \ref{ASWtracebuffer}
puts the upper cap $t\ge1/8$ in $\{u>0\}$ and the lower
cap $t\le-1/8$ in $\{u<0\}$ throughout $B_{3/2}$.
For every $|x'|\le3/4$, the balls of radius $1/128$ centered
at $p_\pm=x'\pm e/4$ lie in their respective phases and
in $B_1$. The harmonic mean-value estimate and the bulk estimate for the residual therefore give
\begin{equation}\label{uCloseToTwoPlaneonxn14}
 |u(p_\pm)-a_\pm(e\cdot p_\pm-c_\pm)|\le C_0d
                      .
\end{equation}
Every segment between heights $-1/4$ and $1/4$ on these
fibers lies in $\overline B_{\sqrt{10}/4}\subset B_{13/16}$,
since $10/16<169/256$.

Fix a fiber. Let $z$ be its largest zero in $[-1/4,1/4]$.
It exists by the opposite endpoint signs, and $u>0$ on
$(z,1/4]$. Integrate \eqref{eq:refit-directional-bound} only on
this positive interval. For $z<t\le1/4$ this gives
\[
 u(x'+te)\ge a_+(t-c_+)-C_0d-Cd(1/4-t).
\]
Letting $t\searrow z$ and using continuity yields
$z\le c_++C_*d/a_+=H$, after a fixed increase of $C_*$.
Therefore every height in $(H,1/4]$ belongs to that same
positive interval; this conclusion does not integrate across
a zero. Heights above $1/4$ already lie in the positive cap.
For small enough excess the qualitative smallness of $c_+$
and $d/a_+$ gives $|H|<1/8$, so the positive interval covers all the required heights. This proves \eqref{FBFlatFromPos}.

For the other sign, let $y$ be the smallest zero on this
fiber. Then $u<0$ on $[-1/4,y)$.
Integrating the negative-phase inequality in
\eqref{eq:refit-directional-bound} upwards from $p_-$ gives
\[
 u(x'+te)\le a_-(t-c_-)+C_0d+Cd(t+1/4),
                         \qquad -1/4\le t<y.
\]
Taking $t\uparrow y$ gives $y\ge c_--C_*d/a_-=L$.
Every height below $L$ down to $-1/4$ lies in this negative
interval, and the lower cap covers the remaining heights.
Again $|L|<1/8$ for small excess. This proves
\eqref{FBFlatFromNeg}. There may be additional phase intervals between
$y$ and $z$ but all of them lie in the resulting slab.

Both phase inequalities apply to every point of $B_{3/4}$,
so all zeros there lie between $L$ and $H$.
Lemma~\ref{CpmDiffCor} gives $|c_+-c_-|\le Cd/U_2$, while
$a_\pm\asymp U_2$. Hence
\[
 H-L=c_+-c_-+C_*d(1/a_++1/a_-)\le Cd/U_2.
\]
Since $u(0)=0$, one has $L\le0\le H$. It follows that
$|L|,|H|\le H-L$, proving the last assertion of
\eqref{ASWorientedflatness}. No graph property was used.\end{proof}

\begin{corollary}\label{ASWallzeroapprox}

For the fixed data of Lemma \ref{MinDiam},
\[
 |c_\pm|\le Cd/U_2,\qquad
 |a_\pm(e\cdot z-c_\pm)|\le Cd
       \quad(z\in B_{3/4},\ u(z)=0).
\]
In particular, the bound in Remark~\ref{ASWpsidefinition}, with $d$ in place
of $\delta$, now holds at every such zero.
\end{corollary}
\begin{proof} The original refitted center bounds give
$c_+\ge-Cd/a_+$ and $c_-\le Cd/a_-$.
Together with $|c_+-c_-|\le Cd/U_2$ and $a_\sigma\asymp U_2$,
\[
 c_+\le c_-+|c_+-c_-|\le Cd/U_2,\qquad
 c_-\ge c_+-|c_+-c_-|\ge-Cd/U_2.
\]
Thus $|c_\sigma|\le Cd/U_2$, and \eqref{ASWorientedflatness} gives
\[
 |a_\sigma(e\cdot z-c_\sigma)|
 \le a_\sigma(|e\cdot z|+|c_\sigma|)\le Cd.
\]
Taking the corresponding positive and negative parts gives the last
assertion.\end{proof}

\begin{corollary}\label{LinftyVest}

For the same local data define
\[
 v\coloneqq \frac{u-a_+(e\cdot x-c_+)}d\chi_{\Omega_u^+}
       +\frac{u-a_-(e\cdot x-c_-)}d\chi_{\Omega_u^-}.
\]
Then
\begin{equation}\label{LinftyForv}
 \|v\|_{L^\infty(B_{1/2})}\le C.
\end{equation}
No sign assumption on either translation is needed.
\end{corollary}
\begin{proof} Corollary \ref{ASWallzeroapprox} gives
$|a_\pm(e\cdot z-c_\pm)|\le C_0d$ at every zero
in $B_{3/4}$. Set $F_\pm\coloneqq u-a_\pm(e\cdot x-c_\pm)$,
which is Lipschitz on the full ball and harmonic in its
actual phase, and put
\[
 h_\pm\coloneqq (|F_\pm|-C_0d)^+
       \quad\hbox{in }\Omega_u^\pm\cap B_{3/4},
 \qquad h_\pm\coloneqq 0\quad\hbox{elsewhere in }B_{3/4}.
\]
The phase-boundary trace bound makes $h_\pm$ continuous.
It is subharmonic inside the phase, by convexity applied to
the harmonic function $F_\pm$.
On any compact interior ball, the harmonic extension $H$ of
$h_\pm$ from the sphere is nonnegative. The maximum principle
gives $h_\pm\le H$ on each phase component: the sphere values
agree and the phase-boundary value of $h_\pm$ is zero. It also
holds off the phase. Thus the continuous extension is subharmonic
on the full ball; no Sobolev extension of $v$ is used.

For $x\in B_{1/2}$ apply the submean inequality in
$B_{1/8}(x)$. The refitted bulk residual gives
\[
 h_\pm(x)\le C_n\|h_\pm\|_{L^2(B_{3/4})}
       \le C_n\|F_\pm\|_{L^2(\Omega_u^\pm\cap B_1)}
       \le Cd.
\]
Thus $|F_\pm|\le Cd$ on each phase in $B_{1/2}$;
the defined value of $v$ on the zero set is zero.
This proves \eqref{LinftyForv}.\end{proof}

\begin{remark}[Minimizing the $L^1$ error]\label{rem:refitted-Lone-offsets}
For every independent $L^1$ minimizing translation $c_{\pm,1}$
on $D_\pm=\Omega_u^\pm\cap B_1$, Lemma~\ref{ASWLoneoffset}
and the positive phase masses give
\[
 a_\pm|c_{\pm,1}-c_\pm|\le Cd,\qquad
 |c_{\pm,1}-c_\pm|\le Cd/U_2.
\]
The affine references change uniformly by $Cd$. Consequently
the bulk and trace bounds, center estimates, oriented trapping,
and bounded residuals persist with enlarged constants.
The gradient optimum remains the same, while the independent
value optimum is now in $L^1$.

If admissible translations are required, start with the admissible
trial supplied by Corollary~\ref{ASWadmissiblegapclosed} and
minimize the sum of the $L^1$ errors on its closed feasible set.
Continuity and coercivity give attainment because both slopes
and phase masses are positive. For every such minimizer,
\[
 a_\pm|D_\pm|
 |c_{\pm,1}-c_{\pm,\mathrm{trial}}|
 \le\|F_{\pm,1}\|_1+\|F_{\pm,\mathrm{trial}}\|_1\le Cd.
\]
This again gives the same uniform affine change and preserves
all listed bounds.

On a measurable subset of $B_{1/2}$ keep the positive slopes
and direction fixed. By Corollaries~\ref{ASWallzeroapprox}
and~\ref{LinftyVest}, on each observed phase
\[
 |e\cdot x-u(x)/a_\pm|\le |c_\pm|+Cd/a_\pm
                                  \le C_*d/U_2.
\]
Project both translations onto $I=[-C_*d/U_2,C_*d/U_2]$. Projection
preserves order and equality and cannot increase either error.
For a translation outside $I$ it strictly decreases that error if
the corresponding phase has positive measure. Thus a minimum
exists by compactness, and when both phases have positive measure
every minimizing pair lies in $I^2$, even with either constraint.
For independent fits the same argument applies separately to
each observed phase of positive measure. If a phase has zero
measure, choose a projected minimizing pair to retain the bounds.
Its unobserved translation need not be controlled for arbitrary choices.
The resulting affine changes are $O(d)$ independently of the
observed volumes. For a separate intercept fit on a set of
positive measure in $B_r(z)$ with a changed gradient $\nu'$,
\eqref{ASWLoneslopechange} retains the additional term
$2r|\nu'-a_\pm e|$.
\end{remark}

\begin{lemma}\label{lem:refitted-energy-buffer}

For the exact data of Proposition~\ref{ASWrefittedcenter},
\begin{equation}\label{VBoundedFromBelow}
 |V_\pm|\le C\quad\hbox{on }\Omega_u^\pm\cap B_{13/16},
 \qquad
 V_\pm=\frac{u-a_\pm(e\cdot x-c_\pm)}d.
\end{equation}
The constants depend only on $n,A,\lambda_\pm$.
\end{lemma}
\begin{proof} First use the two-phase data and coordinates
$e=e_n$. The boundary estimate in Proposition
\ref{ASWallboundarygradient} holds throughout $B_{7/8}$,
and the bulk residual has $L^2$ norm at most $Cd$ on its
actual phase in $B_1$. Lemma \ref{ASWinteriorradius}, now with
$R=7/8$ and $r=111/128$, therefore gives
\[
 \partial_eu\le a_\sigma+Cd
       \quad\hbox{in }\Omega_u^\sigma\cap B_{111/128}.
\]
For $|x'|\le27/32$, use the poles
$p_\pm=x'\pm(3/16)e$. Balls of radius $1/512$ about them
lie in $B_1$ and the appropriate caps of
\eqref{ASWbuffercaps}. Harmonic mean value and the bulk norm
give $|u(p_\sigma)-a_\sigma(e\cdot p_\sigma-c_\sigma)|\le C_0d$.
The intervening cylinder has radius
\[
 \sqrt{(27/32)^2+(3/16)^2}=\sqrt{765}/32<111/128;
\]
the squared comparison is $12240<12321$ after multiplication
by $128^2$.

On a fixed fiber let $z$ be the largest zero between the two
poles. The function is positive on $(z,3/16]$, and integration
only there gives
\[
 u(x'+te)\ge a_+(t-c_+)-C_0d-Cd(3/16-t).
\]
Continuity at $z$ implies $z\le c_++C_*d/a_+$.
Let $y$ be the smallest zero between the poles. The function
is negative on $[-3/16,y)$, where upward integration gives
\[
 u(x'+te)\le a_-(t-c_-)+C_0d+Cd(t+3/16).
\]
Continuity implies $y\ge c_--C_*d/a_-$.
Above the largest zero and below the smallest zero the signs
are therefore fixed; the qualitative caps cover heights outside
the pole interval. For small excess both thresholds lie in
$(-1/8,1/8)$. This proves oriented trapping on $B_{27/32}$.
The already proved two-sided gap and the center zero imply
$|e\cdot z|\le Cd/U_2$ for every zero in that ball.
Corollary \ref{ASWallzeroapprox} already gives
$|c_\sigma|\le Cd/U_2$, so both affine traces there are at most
$Cd$ in absolute value.

For each sign put $F_\pm\coloneqq u-a_\pm(e\cdot x-c_\pm)$
and extend $(|F_\pm|-C_0d)^+$ by zero off its phase in
$B_{27/32}$, with $C_0$ large enough for these trace bounds.
As in Corollary \ref{LinftyVest}, the zero phase-boundary value and
the maximum principle make the continuous extension subharmonic.
Since $13/16+1/64<27/32$, submean on $B_{1/64}(x)$ gives
for $x\in B_{13/16}$,
\[
 \chi_{\Omega_u^\pm}(x)(|F_\pm(x)|-C_0d)^+
 \le C\|F_\pm\|_{L^2(\Omega_u^\pm\cap B_1)}\le Cd.
\]
On $\Omega_u^\pm\cap B_{13/16}$ this gives $|F_\pm|\le Cd$.
Division by $d>0$ proves \eqref{VBoundedFromBelow} with the same fits.

\end{proof}

\begin{proposition}\label{prop:near-critical-refit}

Use the parameters $u,d,a_\pm,e,c_\pm$ of Proposition~\ref{ASWrefittedcenter}, with fixed original norm bound $A$ and fixed
positive weights. Write $\beta_\pm\coloneqq \sqrt2\lambda_\pm$.
If, for some $K\ge0$,
\begin{equation}\label{apmCloseToLambdapm}
 |a_\pm-\beta_\pm|\le Kd,
\end{equation}
then the same phasewise residuals satisfy
\begin{equation}\label{W12forVwithVVararg}
 \|\nabla V_+\|_{L^2(\Omega_u^+\cap B_{3/4})}\le C(1+K),
\end{equation}
\begin{equation}\label{W12forVwithVVarargNeg}
 \|\nabla V_-\|_{L^2(\Omega_u^-\cap B_{3/4})}\le C(1+K).
\end{equation}
Here $C=C(n,A,\lambda_\pm)$. The fitting ball, slopes,
direction and translations have not been changed. 
\end{proposition}
\begin{proof} Take $r=3/4$ and $R=13/16$ in Lemma
\ref{ASWphaseCaccioppoli}. On the positive phase choose
$w=u^+$, $q=e$, $a=a_+$, $b=-a_+c_+$ and $f=V_+$.
Lemma \ref{lem:refitted-energy-buffer} gives its lower bound $-C$,
and the refitted bulk norm gives $\|V_+\|_{L^2(\Omega_u^+\cap B_R)}\le C$.
The hypothesis \eqref{apmCloseToLambdapm} supplies exactly
$|a-\beta|\le Kd$. The lemma therefore gives \eqref{W12forVwithVVararg}.

For the negative phase set $w\coloneqq u^-$, $q=-e$, $a=a_-$ and
$b=a_-c_-$. On that phase
\[
 f=\frac{-u+a_-e\cdot x-a_-c_-}{d}=-V_-.
\]
Its lower bound is the upper bound for $V_-$ from
\eqref{VBoundedFromBelow}; its bulk norm is unchanged.
The selected coefficient is now $\lambda_-$ and its critical
slope is $\beta_-$. Lemma \ref{ASWphaseCaccioppoli} yields
\eqref{W12forVwithVVarargNeg}, since
$|\nabla(-V_-)|=|\nabla V_-|$.
The corresponding admissible variation adds
$\min\{u^-,t\phi^2(-V_-+C)^+\}$ to $u$.
\end{proof}

\begin{lemma}\label{ASWbulkbuffer}
There are fixed radii $6/7<R_1<R_2<7/8$ and constants
$C_0,M,G>0$ such that, for sufficiently small original excess,
\begin{equation}\label{ASWbulkbufferbounds}
 \begin{gathered}
 b=C_0d/U_2<1/64,\\
 \{x\in B_{R_2}:e\cdot x>b\}\subset\Omega_u^+,\\
 \{x\in B_{R_2}:e\cdot x<-b\}\subset\Omega_u^-,\\
 |V_\pm|\le M,\qquad \partial_eV_\pm\le G
       \quad\hbox{on }\Omega_u^\pm\cap B_{R_1},\\
 \qquad V_\pm=\frac{u-a_\pm(e\cdot x-c_\pm)}d.
 \end{gathered}
\end{equation}
The constants are independent of $d$, of the presence of
small openings inside the slab, and of a near-critical slope
assumption.
\end{lemma}
\begin{proof} Fix, once and for all,
\[
 6/7<R_1<R_2<\sqrt3/2,
 \qquad 1/8<q<\sqrt{(7/8)^2-R_2^2},
\]
and then choose
$\sqrt{R_2^2+q^2}<R_3<7/8$.
These choices are possible because $(6/7)^2<3/4$ and
$(7/8)^2-(1/8)^2=3/4$.
They are fixed numerical choices, so their positive gaps
enter only the fixed constants below.

Put $F_\sigma\coloneqq u-a_\sigma(e\cdot x-c_\sigma)$.
The bulk estimate is $\|F_\sigma\|_{L^2(\Omega_u^\sigma
\cap B_1)}\le Cd$, and Proposition \ref{ASWallboundarygradient}
gives the boundary upper limit throughout $B_{7/8}$.
Lemma \ref{ASWinteriorradius}, applied with outer radius
$7/8$ and inner radius $R_3$, gives
\[
 \partial_eu\le a_\sigma+Cd
       \quad\hbox{on }\Omega_u^\sigma\cap B_{R_3}.
\]
In coordinates $x=x'+te$, for every $|x'|\le R_2$ the
poles $p_\pm=x'\pm qe$ have fixed-radius balls in $B_1$
and in their respective caps from \eqref{ASWbuffercaps}.
Choose their fixed radius to satisfy
\[
 0<r_{\rm pole}<\tfrac12\min\{q-1/8,\,
                                    1-\sqrt{R_2^2+q^2}\}.
\]
Harmonic mean value and the bulk bound give
$|F_\sigma(p_\sigma)|\le Cd$.
All the vertical segments between these poles lie in $B_{R_3}$.

On each fiber let $z$ be the largest zero in $[-q,q]$.
The upper endpoint is positive and the lower endpoint negative,
so this zero exists and $u>0$ between $z$ and $q$.
Integration only on that interval yields
\[
 u(x'+te)\ge a_+(t-c_+)-Cd-Cd(q-t),\qquad z<t\le q.
\]
Continuity gives $z\le c_++Cd/a_+$.
For the smallest zero $y$, integration upwards in its
negative interval gives
\[
 u(x'+te)\le a_-(t-c_-)+Cd+Cd(t+q),\qquad -q\le t<y,
\]
and hence $y\ge c_--Cd/a_-$.
The already proved bounds on the absolute values of the translations
$|c_\sigma|\le Cd/U_2$ and $a_\sigma\asymp U_2$ put both
thresholds in $[-C_0d/U_2,C_0d/U_2]$ after enlarging $C_0$.
Choose the excess small enough that $b=C_0d/U_2<1/64$.
The upper and lower caps cover heights outside
the pole interval. Thus the asserted strict phase inclusions
hold on $B_{R_2}$. Extra phase intervals within the slab
have not been excluded.

Every zero in $B_{R_2}$ now has $|e\cdot x|\le b$.
Together with the bounds on the absolute values of the translations this gives
$|F_\sigma|\le Cd$ on the phase boundary there.
Extend $(|F_\sigma|-C_*d)^+$ by zero off its phase,
where $C_*$ is large enough for that trace bound.
The maximum-principle argument in Corollary \ref{LinftyVest} gives
a continuous subharmonic extension. With $\ell=(R_2-R_1)/2$,
submean on $B_\ell(x)$ and the bulk estimate give, for $x\in B_{R_1}$,
\[
 \chi_{\Omega_u^\sigma}(x)(|F_\sigma(x)|-C_*d)^+
 \le C\ell^{-n/2}
          \|F_\sigma\|_{L^2(\Omega_u^\sigma\cap B_1)}
 \le Cd.
\]
Thus on $\Omega_u^\sigma\cap B_{R_1}$ we have $|V_\sigma|=|F_\sigma|/d\le M$
and, since $R_1<R_3$, $\partial_eV_\sigma=(\partial_eu-a_\sigma)/d\le G$.
For $n=1$ the same fibers, or the classification on intervals with a free-boundary endpoint, give exact affine phases.\end{proof}

\begin{corollary}\label{ASWT17actualstrip}

Use the parameters of Proposition
\ref{ASWrefittedcenter}, with the same $u,d,e,c_\pm$ and
fits, and suppose $\lambda_+=\lambda_-=\lambda>0$.
For sufficiently small original excess, with the threshold
decreased to that of Lemma \ref{ASWbulkbuffer} if needed,
one has $a_+=a_-=a\ge\beta$ and, with $s=a^2-\beta^2$,
\begin{equation}\label{ASWT17actualenergy}
 \sum_{\sigma=\pm}\int_{B_{3/4}\cap\Omega_u^\sigma}
                           |\nabla u-ae|^2
                      \le C\bigl(d^2+(s/a)d\bigr).
\end{equation}
If $a-\beta\le K_{\mathrm{nc}}d$ for a fixed $K_{\mathrm{nc}}\ge0$, including $a=\beta$,
then the phasewise residuals with their original translations satisfy
\begin{equation}\label{ASWT17uniformstrip}
 \sum_{\sigma=\pm}\int_{B_{3/4}\cap\Omega_u^\sigma}
                              |\nabla V_\sigma|^2\le C_{K_{\mathrm{nc}}}.
\end{equation}
In particular the same bound holds on the strip
$B_{3/4}\cap\{|e\cdot x|\le2C_0d/U_2\}$.
The constants depend on $n,A,\lambda_\pm$ and, in the second estimate,
on $K_{\mathrm{nc}}$.
\end{corollary}
\begin{proof}
The two positive slopes satisfy
$a_+^2-a_-^2=2(\lambda_+^2-\lambda_-^2)=0$, so they coincide.
Let $R_1>6/7$ be the fixed value-bound radius in Lemma
\ref{ASWbulkbuffer}. On either actual phase in $B_{R_1}$,
that lemma and the earlier bound on the absolute value of each translation give
\[
 |u-ae\cdot x|
 \le|u-a(e\cdot x-c_\sigma)|+a|c_\sigma|\le C d.
\]
Indeed $a\asymp U_2$ and $|c_\sigma|\le Cd/U_2$.
On the zero set the phase inclusions of the same lemma imply
$|e\cdot x|\le C_0d/U_2$, whence $|ae\cdot x|\le Cd$.
Thus $|u-p|\le\epsilon=C_*d$ throughout $B_{R_1}$ for
$p=ae\cdot x$, after fixing one sufficiently large $C_*$.
This full-ball value estimate uses only the earlier value, geometry
and translation bounds.

Apply Proposition \ref{ASWT17affinecaccioppoli} with
$R=R_1$, $z=0$, $c=0$ and $\theta=(3/4)/R_1$.
The radii and $C_*$ are fixed, yielding
\eqref{ASWT17actualenergy}. Since
$s/a=(a-\beta)(a+\beta)/a\le2K_{\mathrm{nc}}d$ in the stated subregime,
division by $d^2$ proves \eqref{ASWT17uniformstrip}.
On each phase $\nabla V_\pm=(\nabla u-ae)/d$ for the same
translations. Restriction gives the strip assertion.\end{proof}

\begin{corollary}\label{ASWT18actual}

Use the parameters of Proposition
\ref{ASWrefittedcenter}, with the same $u,d,e,a_\pm,c_\pm$
and the same fitting ball. For sufficiently small original
excess, and any fixed positive weights, let
$s=a_\pm^2-2\lambda_\pm^2\ge0$. Then
\begin{equation}\label{ASWT18actualenergy}
 \begin{gathered}
 \sum_{\sigma=\pm}\int_{B_{3/4}\cap\Omega_u^\sigma}
                  |\nabla u-a_\sigma e|^2
                +s|Z_u\cap B_{3/4}|\le Cd^2,\\
 \sum_{\sigma=\pm}\int_{B_{3/4}\cap\Omega_u^\sigma}
                         |\nabla V_\sigma|^2\le C.
 \end{gathered}
\end{equation}
The same gradient bound holds on the central strip by
restriction. Constants have the established bounded-class
and fixed-positive-weight dependence and are independent of
$s$ approaching zero and of the presence or size of openings.
\end{corollary}
\begin{proof}
By Proposition~\ref{ASWrefittedcenter} both fitted slopes are positive
and $(a_+,a_-)\in\mathcal S_\lambda$. Put $T(t)\coloneqq a_+t^+-a_-t^-$, $A_*=\max_{\sigma=\pm} a_\sigma$,
and $U_2\coloneqq\|u\|_{L^2(B_1)}$; the earlier estimates
give $a_\sigma\asymp U_2\ge c>0$ and
$|c_\sigma|\le Cd/U_2$. On each actual phase, Lemma
\ref{ASWbulkbuffer} gives, on its fixed ball $B_{R_1}$ with
$R_1>6/7$,
\[
 |T^{-1}(u)-e\cdot x|
 =|u/a_\sigma-e\cdot x|
 \le |u-a_\sigma(e\cdot x-c_\sigma)|/a_\sigma
                         +|c_\sigma|\le Cd/U_2.
\]
On the zero set the strict caps of that lemma give
$|e\cdot x|\le C_0d/U_2$, which is the same bound since
$T^{-1}(0)=0$. Thus the height hypothesis holds on the
whole ball with $\epsilon=C_*d/U_2$.
Here the function $T$ accounts for the two different slopes.

Fix $R=6/7<R_1$. By Proposition~\ref{ASWrefittedcenter}
the current $u$ is a Lipschitz minimizer near $\overline B_R$.
Since $U_2\ge c>0$, we may decrease the original threshold so that
$0<\epsilon=C_*d/U_2\le R/64$. Proposition~\ref{ASWT18uniform}
then applies with
\[
 \begin{gathered}
 7R/8=3/4,\qquad
 C_n A_*^2\epsilon^2 R^{n-2}
     \le C U_2^2(C_*d/U_2)^2\le Cd^2.
 \end{gathered}
\] This proves the first line of
\eqref{ASWT18actualenergy}. On its own phase
$\nabla V_\sigma=(\nabla u-a_\sigma e)/d$; divide by the
unchanged $d^2$ and discard the nonnegative volume term.
The translations, fitted slopes, direction, fitting domain and
tolerance have not been changed.\end{proof}

\begin{corollary}\label{ASWT17aactual}
For equal weights the same slopes and translations satisfy
\begin{equation}\label{ASWT17aactualenergy}
 \sum_{\sigma=\pm}\int_{B_{3/4}\cap\Omega_u^\sigma}
                    |\nabla u-ae|^2\le Cd^2,\qquad
 \sum_{\sigma=\pm}\int_{B_{3/4}\cap\Omega_u^\sigma}
                    |\nabla V_\sigma|^2\le C.
\end{equation}
\end{corollary}
\begin{proof}
Equal positive weights make $a_+=a_-=a$. Discard the nonnegative
zero-volume term in \eqref{ASWT18actualenergy}. This gives both
assertions, also on the central strip by restriction, with no
condition on the common excess parameter.
\end{proof}

In the fitted coordinates $e=e_n$, the stress estimate
\eqref{eq:stress-remainder-bound} from \eqref{domainvarinomegap}, together with
\eqref{ASWT18actualenergy}, gives
\begin{equation}\label{ASWT19smallflux}
 \left|\sum_{\sigma=\pm} a_\sigma\int_{\Omega_u^\sigma}
              \nabla V_\sigma\cdot\nabla\eta\right|
 \le Cd\|\nabla\eta\|_\infty,
 \qquad \eta\in C_c^1(B_{3/4}).
\end{equation}
Indeed the squared phase-gradient integral is bounded and
$s|Z_u\cap B_{3/4}|\le Cd^2$. No bound for $s/d$ is required.
At $s=0$ the zero-volume term vanishes exactly.

\subsection{Limits in the two phases, traces at moving zeros and critical slopes}

\begin{proposition}\label{ASWT19compactness}

Fix the bounded class and positive weights of Proposition
\ref{ASWrefittedcenter}. Let $u_j,d_j,a_{\pm,j},c_{\pm,j}$
be a sequence obtained by that proposition, with $d_j>0$ tending to
zero, each expressed in its fitted coordinates $e=e_n$.
Keep the gradients and independent translations chosen on $B_1$. Put $\rho\coloneqq 3/4$, let $R_1>6/7$ be
as in Lemma \ref{ASWbulkbuffer}, and define
\[
 \begin{gathered}
 V_{\sigma,j}\coloneqq \frac{u_j-a_{\sigma,j}(x_n-c_{\sigma,j})}{d_j}
                 \quad\hbox{on }\Omega_j^\sigma,\\
 v_j\coloneqq \sum_{\sigma=\pm}V_{\sigma,j}\chi_{\Omega_j^\sigma},
 \qquad
 g_{\sigma,j}\coloneqq \chi_{\Omega_j^\sigma}\nabla V_{\sigma,j}.
 \end{gathered}
\]
Here $v_j=0$ on $Z_j=\{u_j=0\}$; $g_{\pm,j}$ is a
measurable phasewise gradient field, not the distributional
gradient of the zero extension.
There is a single subsequence such that
$a_{\pm,j}\to a_{\pm,0}\ge\sqrt2\lambda_\pm>0$
and there are harmonic functions $w^\pm$ on $B_{R_1}^\pm$
with
\[
 w^\pm\in W^{1,2}(B_\rho^\pm)\cap L^\infty(B_{R_1}^\pm).
\]
Define $w\coloneqq w^+\chi_{\{x_n>0\}}+w^-\chi_{\{x_n<0\}}$ and
$g_\sigma=\chi_{\{\sigma x_n>0\}}\nabla w^\sigma$. Then
\begin{equation}\label{ASWT19convergence}
 \begin{gathered}
 v_j\longrightarrow w\quad\hbox{strongly in }L^p(B_\rho)
                                  \quad(1\le p<\infty),\\
 g_{\pm,j}\longrightarrow g_\pm
                  \quad\hbox{strongly in }L^q(B_\rho)
                                  \quad(1\le q<2),\\
 g_{\pm,j}\rightharpoonup g_\pm
                         \quad\hbox{weakly in }L^2(B_\rho).
 \end{gathered}
\end{equation}
The values and their derivatives converge locally uniformly
on each open half-ball $B_{R_1}^\pm$. Moreover
\begin{equation}\label{ASWT19weakflux}
 \sum_{\sigma=\pm}a_{\sigma,0}
            \int_{B_\rho^\sigma}\nabla w^\sigma\cdot\nabla\eta=0
                    \qquad(\eta\in C_c^1(B_\rho)).
\end{equation}
We first prove the identity on $B_\rho$.
Corollary~\ref{cor:refitted-limiting-system} extends it to every ball
compactly contained in $B_1$.
\end{proposition}
\begin{proof}
The refitted amplitude estimates, with the fixed class bound,
give bounded $a_{\sigma,j}$ and a common positive lower bound.
Extract a convergent subsequence of both slopes. The relation \eqref{eq:common-excess} passes to the limit. Write
$s_j\coloneqq a_{\sigma,j}^2-2\lambda_\sigma^2\ge0$ and
$U_{2,j}\coloneqq\|u_j\|_{L^2(B_1)}$. The earlier local results give,
with constants independent of $j$,
\begin{equation}\label{ASWT19inputs}
 \begin{gathered}
 U_{2,j}\ge c>0,\qquad b_j=C_0d_j/U_{2,j}\longrightarrow0,\\
 \{x\in B_{R_1}:x_n>b_j\}\subset\Omega_j^+,
 \quad\{x\in B_{R_1}:x_n<-b_j\}\subset\Omega_j^-,\\
 |V_{\sigma,j}|\le M\quad\hbox{on }B_{R_1}\cap\Omega_j^\sigma,\\
 \sum_{\sigma=\pm}\int_{B_\rho}|g_{\sigma,j}|^2\le C,
                    \qquad s_j|Z_j\cap B_\rho|\le Cd_j^2.
 \end{gathered}
\end{equation}
The first three lines are Lemma \ref{ASWbulkbuffer}; the last is
Corollary \ref{ASWT18actual}. In particular the value bound holds
on the larger ball $B_{R_1}$.

Fix $K\Subset B_{R_1}^\sigma$ and let $r>0$ be one third of
its distance to the boundary of this half-ball. For $j\ge j(K)$
we have $b_j<r$, so the $r$-neighborhood of $K$ lies in
$B_{R_1}\cap\Omega_j^\sigma$ by \eqref{ASWT19inputs}.
There $V_{\sigma,j}$ is harmonic and bounded by $M$.
Convolution with a smooth radial mean-value kernel supported
in $B_{r/2}$ gives
\[
 \sup_{j\ge j(K)}\|D^\alpha V_{\sigma,j}\|_{L^\infty(K)}
       \le C_{K,\alpha}M.
\]
Finite nets, equicontinuity and one diagonal subsequence on
countable compact exhaustions of both half-balls yield
\[
 V_{\sigma,j}\longrightarrow w^\sigma
       \quad\text{in }C^\infty_{\rm loc}(B_{R_1}^\sigma),
 \qquad \Delta w^\sigma=0,\quad |w^\sigma|\le M.
\]

At each point outside $\Pi$, the sign of $u_j$ eventually agrees with
that of $x_n$. Dominated convergence gives
\[
 \begin{gathered}
 v_j\to w\text{ a.e.},\qquad |v_j-w|^p\le(2M)^p,\\
 \int_{B_\rho}|v_j-w|^p\longrightarrow0
       \quad(1\le p<\infty).
 \end{gathered}
\]
This proves the first line of \eqref{ASWT19convergence} for the same
subsequence, without a Sobolev assertion about the zero extensions.

The local smooth convergence also gives
$g_{\sigma,j}\to g_\sigma$ almost everywhere off $\Pi$.
Fatou's inequality and \eqref{ASWT19inputs} show
$\sum_{\sigma=\pm}\|g_\sigma\|_2^2\le C$. Since the smooth
interior derivatives of $w^\sigma$ are now square integrable,
and $w^\sigma$ is bounded, this proves
$w^\sigma\in W^{1,2}(B_\rho^\sigma)$.
For $S_h=B_\rho\cap\{|x_n|<h\}$ and $1\le q<2$,
H\"older's inequality gives
\[
 \int_{S_h}|g_{\sigma,j}-g_\sigma|^q
 \le |S_h|^{1-q/2}
       \left(\int_{S_h}|g_{\sigma,j}-g_\sigma|^2\right)^{q/2}
 \le C_q h^{1-q/2}.
\]
The closed set $\overline B_\rho\cap\{|x_n|\ge h\}$
is a compact subset of the larger open half-balls. On this
set the gradient convergence is uniform for large $j$.
Consequently
\[
 \limsup_{j\to\infty}\int_{B_\rho}|g_{\sigma,j}-g_\sigma|^q
       \le C_qh^{1-q/2}\longrightarrow0
       \qquad(h\searrow0).
\]
For $0<q<1$, the integral convergence follows as well from
strong $L^1$ and the finite-measure inequality
$\int|f|^q\le |B_\rho|^{1-q}(\int|f|)^q$.
At $q=2$ the exponent of $h$ is zero, so this gives no strong
$L^2$ gradient convergence.

For $\Phi\in L^2$, let $\Phi_N$ be its bounded truncations. Then
\[
 \left|\int_{B_\rho}(g_{\sigma,j}-g_\sigma)\cdot\Phi\right|
 \le\|\Phi_N\|_\infty\|g_{\sigma,j}-g_\sigma\|_1
       +C\|\Phi-\Phi_N\|_2.
\]
First let $j\to\infty$, then $N\to\infty$. This proves weak
$L^2$ convergence on the same phase domains.

Finally \eqref{ASWT19smallflux} gives
\[
 \left|\sum_{\sigma=\pm} a_{\sigma,j}
             \int_{B_\rho}g_{\sigma,j}\cdot\nabla\eta\right|
                       \le Cd_j\|\nabla\eta\|_\infty.
\]
Pass to the limit by strong $L^1$ convergence of each field
and convergence of the two slopes. The right side tends to
zero, proving \eqref{ASWT19weakflux}.\end{proof}

The precise boundary meaning of \eqref{ASWT19weakflux} is
as follows. For $\varphi\in C_c^\infty(B_\rho\cap\Pi)$ choose
$\eta\in C_c^\infty(B_\rho)$ with trace $\varphi$ and set
\[
 \langle N_\sigma,\varphi\rangle
       \coloneqq \int_{B_\rho^\sigma}\nabla w^\sigma\cdot\nabla\eta.
\]
For two extensions, their difference has zero flat trace and support
away from the spherical boundary. Extend it by zero across the plane,
translate into the half-space and mollify at a smaller scale. This
gives $W^{1,2}$ approximation by compactly supported smooth half-ball
tests; harmonicity and Cauchy--Schwarz make the gradient pairing zero.
Thus the definition is independent of the extension. A fixed smooth
lifting on each compact flat disk makes $N_\sigma$ a distribution.
With the outward normals $\nu_+=-e_n$, $\nu_-=e_n$,
define $\partial_n w^+\coloneqq -N_+$ and $\partial_n w^-=N_-$.
Equation \eqref{ASWT19weakflux} is exactly
\begin{equation}\label{ASWT19conormal}
 a_{-,0}\langle\partial_n w^-,\varphi\rangle
       =a_{+,0}\langle\partial_n w^+,\varphi\rangle
          \qquad(\varphi\in C_c^\infty(B_\rho\cap\Pi)).
\end{equation}
The pairing also applies to $C_c^1$ flat tests: approximate
a compactly supported $C^1$ lifting in $C^1$ by smooth
liftings and use the square-integrable gradients.
No equality of the two value traces, classical normal
derivative, or separate zero Neumann condition is asserted.

For the following sequence statements put $\rho\coloneqq 3/4$ and
$s_j=a_{\sigma,j}^2-\beta_\sigma^2\ge0$.
The fixed class gives $0<m_*\le a_{\sigma,j}\le M_*<\infty$.
We keep the translations obtained by separate minimization on $B_1$
until we explicitly change them.

\begin{lemma}\label{MayChoosecpmSame}

Use the bounded local data and subsequence of Proposition
\ref{ASWT19compactness}. After a further subsequence,
\[
 k_\pm=\lim_j a_{\pm,j}c_{\pm,j}/d_j
\]
exist and are finite. On the actual phases set
\[
 U_{\pm,j}\coloneqq \frac{u_j-a_{\pm,j}x_n}{d_j},
 \qquad W^\pm\coloneqq w^\pm-k_\pm.
\]
The value and phase-gradient convergence, harmonicity, separate
$W^{1,2}(B_\rho^\pm)$ membership and common weak flux of
that proposition hold for $U_{\pm,j}$ and $W^\pm$.
The constants are bounded in terms of the same fixed data.
In particular common zero translations are allowed, although they need
not be the minimizing value fits and the value limits may change.

More generally, if $q_j/d_j\to q\in\mathbb R$, replacing both
translations by $q_j$ gives the phase limits
$W^\pm+a_{\pm,0}q$. If coordinates are then translated
by $x=y+q_je_n$, the new translations are zero and the same limits
hold on every fixed $B_r$, $r<\rho$. The physical domain and
any specified free boundary point are translated with the coordinates;
the new origin is not asserted to be a free-boundary point.
For sequences with $\|u_j\|_2\to\infty$ as in
Proposition~\ref{ASWT20cclosure}, setting the translations to zero also
preserves the zero limits.
\end{lemma}
\begin{proof}
We first bound the normalized translations. On the vertical line through zero,
the strict caps in Lemma \ref{ASWbulkbuffer} put an uppermost
zero $z_{+,j}$ and a lowermost zero $z_{-,j}$ in $[-b_j,b_j]$,
where $b_j=C_0d_j/\|u_j\|_2=O(d_j)$.
The positive phase reaches $z_{+,j}$ from above and the negative
phase reaches $z_{-,j}$ from below. Continuity and the bound
$|V_{\sigma,j}|\le M$ up to these phase closures imply
\[
 |a_{\sigma,j}(z_{\sigma,j}-c_{\sigma,j})|\le Md_j,
 \qquad
 |a_{\sigma,j}c_{\sigma,j}|
            \le M_*b_j+Md_j\le Cd_j.
\]
This estimate uses the two outermost zeros on the central vertical line.
The original two-phase point may lie elsewhere
in $B_{1/4}$.

Extract limits of the two bounded scalar sequences. Exactly on
each phase,
\begin{equation}\label{ASWT21offsetidentity}
 U_{\sigma,j}=V_{\sigma,j}
                   -a_{\sigma,j}c_{\sigma,j}/d_j,
 \qquad \nabla U_{\sigma,j}=\nabla V_{\sigma,j}.
\end{equation}
The strict caps imply that the phase indicators tend almost
everywhere to those of the corresponding half-balls. Boundedness
of the constants, finite volume and the convergence already proved
in \eqref{ASWT19convergence} give the asserted strong value and
phase-gradient limits. The weak $L^2$ gradient conclusion is
unchanged. Subtracting constants preserves harmonicity and each
weak conormal pairing. This proves the assertion for zero translation.
For common translations $q_j$, add $a_{\sigma,j}q_j/d_j$ instead.
On the common disk $\Pi\cap B_\rho$, write
$\gamma_\sigma\coloneqq \operatorname{Tr}W^\sigma$. For a common shift,
\[
 a_{-,0}(\gamma_++a_{+,0}q)-a_{+,0}(\gamma_-+a_{-,0}q)
       =a_{-,0}\gamma_+-a_{+,0}\gamma_-.
\]
Independent shifts need not cancel.

For the coordinate assertion, the translated residual is exactly
\begin{equation}\label{BeforeTheShift}
 \frac{u_j(y+q_je_n)-a_{\sigma,j}y_n}{d_j}
       =U_{\sigma,j}(y+q_je_n)+a_{\sigma,j}q_j/d_j
\end{equation}
on the translated phase. Since $q_j=O(d_j)\to0$, a fixed
$B_r$ lies in the translated $B_\rho$ for large $j$.
Choose $r<r'<\rho$. For each zero-extended value field $f_j$
with limit $f$,
\[
 \begin{aligned}
 &\|f_j(\cdot+q_je_n)-f\|_{L^p(B_r)}\\
 &\quad\le\|f_j-f\|_{L^p(B_{r'})}
       +\|f(\cdot+q_je_n)-f\|_{L^p(B_r)}\longrightarrow0.
 \end{aligned}
\]
Continuity of translations follows by smooth $L^p$ approximation.
The same estimate applies to phase-gradient fields for $1\le q<2$.
For weak $L^2$, translate smooth test fields and use their density
and the uniform gradient bound.
No refit on a new unit ball is inferred from this coordinate change.
Finally, the divergent case follows from
$|a_{\sigma,j}c_{\sigma,j}|/d_j\le C/\sqrt{A_j}\to0$;
the phase gradients do not change at all.\end{proof}

\begin{lemma}\label{lem:refitted-trace-order}

Use the bounded sequence with zero translation $U_{\pm,j}$ and limits
$W^\pm$ in Lemma \ref{MayChoosecpmSame}.
For every $0<r<\rho$, choose $h_0>0$ with
$\overline{B'_r}\times[-2h_0,2h_0]\Subset B_\rho$.
For large $j$, let $z_j^+(x')$ and $z_j^-(x')$ be respectively
the largest and smallest zeros of $t\mapsto u_j(x',t)$ in
$[-h_0,h_0]$, and put $H_j\coloneqq 2b_j$.
Then $|z_j^\pm|\le b_j$, $z_j^-\le z_j^+$, and, writing
$\gamma_\pm=\operatorname{Tr}W^\pm$,
\begin{equation}\label{ASWT21movingtrace}
 \begin{gathered}
 U_{+,j}(\cdot,H_j)\to\gamma_+,
 \qquad U_{-,j}(\cdot,-H_j)\to\gamma_-
                     \quad\hbox{in }L^2(B'_r),\\
 \frac{z_j^+}{d_j}\to-\frac{\gamma_+}{a_{+,0}},
 \qquad
 \frac{z_j^-}{d_j}\to-\frac{\gamma_-}{a_{-,0}}
                     \quad\hbox{in }L^2(B'_r).
 \end{gathered}
\end{equation}
Consequently
\begin{equation}\label{eq:refitted-trace-order}
 a_{-,0}\gamma_+-a_{+,0}\gamma_-\le0
                   \quad\mathcal H^{n-1}\hbox{-a.e. on }B'_\rho.
\end{equation}
These are traces of the values at the outermost zero crossings;
no convergence of normal derivatives is asserted.
\end{lemma}
\begin{proof}
The strict caps give opposite signs at $\pm h_0$ and no zeros
outside $[-b_j,b_j]$. Continuity gives a nonempty compact zero
set on each fiber. Its maximum and minimum are measurable:
on every compact horizontal subdisk the zero set is closed in
the product with $[-h_0,h_0]$; the projections defining
$\{z_j^+\ge t\}$ and $\{z_j^-\le t\}$ are closed.
Above $z_j^+$ the fiber is positive and below $z_j^-$ it is
negative. We make no claim about the intervening intervals.

Estimate \eqref{ASWT18actualenergy} gives
\[
 \sum_{\sigma=\pm}\int_{B_\rho\cap\Omega_j^\sigma}
                  |\nabla U_{\sigma,j}|^2\le C.
\]
For $H_j<h<h_0$, the fundamental theorem of calculus and
Cauchy--Schwarz on the upper positive intervals give
\[
 \|U_{+,j}(\cdot,H_j)-U_{+,j}(\cdot,h)\|_{L^2(B'_r)}^2
 \le h\int_{B'_r\times(H_j,h)}|\partial_nU_{+,j}|^2
 \le Ch.
\]
On the lower negative intervals, integration from $-h$ to
$-H_j$ gives the identical bound for
$U_{-,j}(\cdot,-H_j)-U_{-,j}(\cdot,-h)$.
The choice of the horizontal radius keeps all these cylinders inside $B_\rho$.

For each fixed $h>0$ the two fixed-height values converge
uniformly on $\overline{B'_r}$ to $W^+(\cdot,h)$ and
$W^-(\cdot,-h)$. Each limit belongs separately to $H^1$.
For $0<k<h<h_0$,
\[
 \begin{aligned}
 &\|W^\sigma(\cdot,\sigma h)-W^\sigma(\cdot,\sigma k)\|_{L^2(B'_r)}^2\\
 &\quad\le(h-k)\int_{B'_r\times(k,h)}
             |\partial_nW^\sigma(x',\sigma t)|^2\,dx'\,dt
 \le C(h-k).
 \end{aligned}
\]
The slices are Cauchy in $L^2$, with limits $\gamma_\pm$ and
error at most $C\sqrt h$. Absolute continuity on almost every vertical
line identifies these limits with the one-sided Sobolev traces:
the line derivative is integrable up to zero by Cauchy--Schwarz,
so the pointwise one-sided limit exists almost everywhere.
The triangle inequality now gives
\[
 \limsup_j\|U_{\sigma,j}(\cdot,\sigma H_j)
                       -\gamma_\sigma\|_{L^2(B'_r)}
                   \le C\sqrt h.
\]
Letting $h\searrow0$ proves the first line of
\eqref{ASWT21movingtrace}, without exchanging the two limits.

At a zero crossing the continuous phase trace is exactly
$U_{\sigma,j}(x',z_j^\sigma)=-a_{\sigma,j}z_j^\sigma/d_j$.
Since $H_j+b_j=3b_j$, the same one-dimensional calculation
over the actual phase interval gives
\begin{equation}\label{eq:upper-zero-trace-approximation}
 \int_{B'_r}\left|U_{+,j}(x',H_j)
                   +a_{+,j}\frac{z_j^+(x')}{d_j}\right|^2dx'
 \le 3b_j\int_{B_\rho\cap\Omega_j^+}
                                      |\nabla U_{+,j}|^2
 \le Cd_j.
\end{equation}
On the lower interval the integration direction is reversed,
but its squared norm has the same bound:
\begin{equation}\label{eq:lower-zero-trace-approximation}
 \int_{B'_r}\left|U_{-,j}(x',-H_j)
                   +a_{-,j}\frac{z_j^-(x')}{d_j}\right|^2dx'
                                                       \le Cd_j.
\end{equation}
Divide by the slopes, using their fixed positive lower bound and
convergence, to obtain the second line of \eqref{ASWT21movingtrace}. In particular,
\begin{equation}\label{eq:normalized-gap-limit}
 g_j\coloneqq \frac{z_j^+-z_j^-}{d_j}\longrightarrow
 g\coloneqq \frac{\gamma_-}{a_{-,0}}-\frac{\gamma_+}{a_{+,0}}
                         \quad\hbox{in }L^2(B'_r),
 \qquad g\ge0\quad\hbox{a.e.}
\end{equation}
Nonnegativity follows either from an almost-everywhere
subsequence or from $\|g^-\|_2\le\|g-g_j\|_2$.
Exhausting $B'_\rho$ by countably many such disks proves
\eqref{eq:refitted-trace-order}. In dimension one, $B'_r$ is a single point
with $\mathcal H^0$ measure one, and these calculations are
the corresponding interval estimates.\end{proof}

\begin{lemma}\label{ASWT21zerovolume}

In the preceding notation, set
\[
 \mathcal C_r\coloneqq B'_r\times(-h_0,h_0),\qquad
 \mathcal G_j\coloneqq \{(x',t):x'\in B'_r,\ z_j^-(x')<t<z_j^+(x')\}.
\]
Then
\begin{equation}\label{ASWT21intermediatephase}
 |\mathcal G_j\setminus Z_j|
 \le m_*^{-2}\sum_{\sigma=\pm}\int_{\mathcal G_j\cap\Omega_j^\sigma}
                         |\nabla u_j-a_{\sigma,j}e_n|^2
 \le Cd_j^2.
\end{equation}
If $\ell_j(x')$ is the length of the zero set on that fiber,
then
\begin{equation}\label{ASWT21zerotrace}
 \ell_j/d_j\longrightarrow g\quad\hbox{in }L^1(B'_r),
 \qquad
 |Z_j\cap\mathcal C_r|/d_j\longrightarrow\int_{B'_r}g.
\end{equation}
\end{lemma}
\begin{proof}
On almost every fiber $u_j$ is absolutely continuous, has zero
values at both ends of $(z_j^-,z_j^+)$, and its weak vertical
derivative agrees with its line derivative. Apply the chain rule
to its positive and negative parts on this interval. Both have
zero endpoint values. Therefore, for either sign,
\[
 \int_{(z_j^-,z_j^+)\cap\{\sigma u_j>0\}}\partial_nu_j\,dt=0.
\]
This remains true for arbitrarily many intervening components;
no monotonicity of the phase fibers is required. Expanding the
square and integrating over $x'$ gives the exact identity
\[
 \int_{\mathcal G_j\cap\Omega_j^\pm}
                  |\partial_nu_j-a_{\pm,j}|^2
 =\int_{\mathcal G_j\cap\Omega_j^\pm}|\partial_nu_j|^2
                  +a_{\pm,j}^2|\mathcal G_j\cap\Omega_j^\pm|.
\]
This proves \eqref{ASWT21intermediatephase} using the full
gradient bound in \eqref{ASWT18actualenergy}.
All zeros of the cylinder lie between the outermost zeros;
the endpoint graphs have zero $n$-dimensional volume by Fubini.
Consequently
\[
 0\le g_j-\ell_j/d_j,\qquad
 \int_{B'_r}(g_j-\ell_j/d_j)
                   =|\mathcal G_j\setminus Z_j|/d_j\le Cd_j.
\]
Combine this with the $L^2$, hence $L^1$, convergence in
\eqref{eq:normalized-gap-limit}. This proves both conclusions.\end{proof}

\begin{lemma}\label{MayChooseApmToLambdapm}

Use the bounded local sequence with common zero translations in
Lemma \ref{MayChoosecpmSame}. Suppose that for some
$\epsilon,m>0$,
\[
 \mathcal A_\epsilon
 =\{x'\in B'_\rho:
       a_{-,0}\gamma_+(x')-a_{+,0}\gamma_-(x')<-\epsilon\},
 \qquad \mathcal H^{n-1}(\mathcal A_\epsilon)=m.
\]
Then, for all sufficiently large $j$,
\begin{equation}\label{eq:refitted-excess-rate}
 0\le s_j\le\frac{C}{\epsilon m}d_j,
 \qquad
 0\le a_{\pm,j}-\beta_\pm
                         \le\frac{C}{\epsilon m}d_j,
 \qquad \beta_\pm=\sqrt2\lambda_\pm.
\end{equation}
Here $C$ depends only on the fixed bounded class and positive
weights. The index from which the estimate holds may also depend
on the sequence, $\epsilon,m$ and an interior disk chosen below.
No uniform estimate as the separation or its measure vanishes
is asserted. After a further subsequence there are
$\kappa\ge0$ and $\mu_\pm=\kappa/(2\beta_\pm)$ such that
\begin{equation}\label{ASWT21affinecoefficients}
 s_j/d_j\to\kappa,\qquad
 (a_{\pm,j}-\beta_\pm)/d_j\to\mu_\pm.
\end{equation}
The critical-slope residuals
\[
 \widetilde U_{\pm,j}
             =\frac{u_j-\beta_\pm x_n}{d_j}
                       \quad\hbox{on }\Omega_j^\pm
\]
have phase limits
\begin{equation}\label{ASWT21affinereset}
 \widetilde W^\pm=W^\pm+\mu_\pm x_n.
\end{equation}
They satisfy the same local value and phase-gradient convergence
as in \eqref{ASWT19convergence}, harmonicity and common weak
flux, now with coefficients $\beta_\pm$. Their value traces
are unchanged. Their individual vertical derivative traces are
shifted by $\mu_\pm$.
For bounded data with a two-phase point see
\eqref{ASWT22control} and the stronger rate
\eqref{eq:separated-slope-rate} under its gap condition.
\end{lemma}
\begin{proof}
By continuity of measure under increasing disks, choose $r<\rho$
with
\[
 \mathcal H^{n-1}(\mathcal A_\epsilon\cap B'_r)\ge m/2,\qquad
 g>\frac{\epsilon}{a_{+,0}a_{-,0}}\ge\frac{\epsilon}{M_*^2}
       \quad\text{on }\mathcal A_\epsilon\cap B'_r.
\]
Then
\[
 G_r\coloneqq \int_{B'_r}g
 \ge\frac{\epsilon}{M_*^2}
          \mathcal H^{n-1}(\mathcal A_\epsilon\cap B'_r)
 \ge\frac{\epsilon m}{2M_*^2}>0.
\]
Lemma \ref{ASWT21zerovolume} gives, for large $j$,
\[
 |Z_j\cap\mathcal C_r|\ge\tfrac12G_rd_j.
\]
The zero-volume term in the independently proved estimate
\eqref{ASWT18actualenergy} now yields
\[
 s_j\,\tfrac12G_rd_j\le s_j|Z_j\cap B_\rho|\le Cd_j^2.
\]
Hence
\[
 0\le s_j\le\frac{2C}{G_r}d_j
               \le\frac{C}{\epsilon m}d_j,\qquad
 a_{\sigma,j}-\beta_\sigma
                      =s_j/(a_{\sigma,j}+\beta_\sigma).
\]
Since $\beta_\sigma>0$, this proves the slope bound and
$a_{\sigma,j}\to\beta_\sigma$.
Extract a convergent subsequence of the bounded $s_j/d_j$;
the same identity gives \eqref{ASWT21affinecoefficients}.
This proves the asserted $O(d_j)$ estimate.

On each actual phase one has the exact algebraic equality
\[
 \widetilde U_{\sigma,j}
    =U_{\sigma,j}
       +\frac{a_{\sigma,j}-\beta_\sigma}{d_j}x_n.
\]
The phase indicators converge to the half-ball indicators and
the scalar coefficients converge. Boundedness and finite volume
give strong $L^p$ convergence of the added value fields for every
finite $p$, and strong $L^2$ convergence of their phase-gradient
fields. Adding these limits to those already proved gives
\eqref{ASWT21affinereset} and all stated modes of convergence.
The linear functions are harmonic and vanish on $\Pi$.

For $\eta\in C_c^1(B_\rho)$, the additional terms in the
common-flux identity are
\[
 \beta_+\mu_+\int_{B_\rho^+}\partial_n\eta
 +\beta_-\mu_-\int_{B_\rho^-}\partial_n\eta
 =(-\beta_+\mu_++\beta_-\mu_-)
                                  \int_{B'_\rho}\eta=0,
\]
since $\beta_+\mu_+=\beta_-\mu_-=\kappa/2$.
This is the reason the common flux survives the slope change.
The two individual derivatives instead satisfy
$\partial_n\widetilde W^\sigma=\partial_nW^\sigma+\mu_\sigma$
as weak traces. Their unilateral signs and vanishing on a
separated set require separate proofs.

The denominator remains $d_j$; the new slopes and zero translations need
not minimize the old objectives. The triangle inequality gives only
\[
 M(u_j,\beta_\pm e_n,1,0)
 \le d_j+\max_{\sigma=\pm}|a_{\sigma,j}-\beta_\sigma|
                         \left(\int_{B_1}|u_j|\right)^{1/2}
 \le C_{\epsilon,m}d_j,
\]
so the unchanged upper bound $d_j$ in the original fitting class
is not inferred. The convergence was proved directly.
If a common $q_j=O(d_j)$ is retained, the added function is
$((a_{\sigma,j}-\beta_\sigma)/d_j)(x_n-q_j)$;
its extra constant tends to zero, giving the same affine
correction.\end{proof}

\begin{corollary}[The limiting system after changing the center]
\label{cor:refitted-limiting-system}
For a sequence constructed as in Proposition~\ref{ASWrefittedcenter} with $d_j\searrow0$,
rotate each fitted direction to $e_n$ and pass to a common
subsequence in these coordinates. Then the bounded-contact conclusion of
Theorem~\ref{thm:original-limiting-alternatives} holds on every
compact subball of the current $B_1$, with the unchanged
admissible gradients, independent phase means and tolerances.
Write $\beta_\pm\coloneqq \sqrt2\lambda_\pm$ and
\[
 s_j=a_{+,j}^2-\beta_+^2=a_{-,j}^2-\beta_-^2\ge0;
\]
this amplitude parameter is distinct from the fixed spatial scale
of the refitting construction. In particular the limits for zero translation
satisfy $G\ge0$, where
\[
 G=\frac{\operatorname{Tr}W^-}{a_{-,0}}
       -\frac{\operatorname{Tr}W^+}{a_{+,0}}.
\]
If $s_j/d_j\to\kappa<\infty$, the slopes tend to
$\beta_\pm$ and the pair relative to the critical slopes,
$Y^\pm=W^\pm+\kappa x_n/(2\beta_\pm)$, has common
nonnegative locally bounded pressure
\[
 \beta_+\partial_nY^+=\beta_-\partial_nY^-=P,\qquad PG=0.
\]
If $s_j/d_j\to\infty$, then $G=0$ and $W$ satisfies the
linear transmission problem with its original limiting slopes.
The reflected harmonic and scalar variational formulations,
including equality-patch transmission, are those of
Theorem~\ref{thm:bounded-common-plane-system}.
\end{corollary}
\begin{proof}
The selected center $x^0$ in Proposition~\ref{ASWlocaloffsetcenter}
lies on $\Gamma^+_{u_0}$, so after the specified rescaling the
current origin lies on $\Gamma^+_u$. The construction preserves
minimality on $B_2$ and bounds its $L^2(B_2)$ norm uniformly.
It gives two positive admissible slopes and weighted error at
most $d_j$ on the current $B_1$. Each $c_{\sigma,j}$ is exactly
the independent phase mean on that ball. Finally, the original
two-phase point becomes $z_{*,j}=-x_j^0/s\in B_{1/4}$.
Thus every hypothesis of the bounded-contact alternative of
Theorem~\ref{thm:original-limiting-alternatives} is satisfied,
with the fixed interior-contact parameter $\theta=1/4$.
We apply the theorem on the very ball on which these parameters
were chosen. In particular \eqref{ASWT22control} holds for every
$R<1$. When $\kappa<\infty$ the one-sided tests in that theorem
give $P\ge0$ and its complementarity argument gives $PG=0$.
When the quotient tends to infinity the transmission conclusion
applies instead. Equality of the two fluxes alone would not
determine their sign.
\end{proof}

%% file: sections/appendix_cubes.tex
\subsection{Estimates on horizontal slices and a covering of the strip by cubes}
\label{subsec:physical-cubes}
We give a second estimate for the gradient error in the strip
containing the free boundary. First we bound the error on two
horizontal slices lying strictly inside the phases. We then
estimate the integral on each cube in terms of the integrals on
the two slices and sum over a covering of the strip. The resulting
bound \eqref{eq:slab-energy-bound} records what the slice estimates
alone yield. The uniform bound \eqref{ASWT18actualenergy} was
proved separately.

Throughout the applications we use the parameters of
Proposition~\ref{ASWrefittedcenter} and the radii of
Lemma~\ref{ASWbulkbuffer}. Both weights are positive. We keep
$U_2=\|u\|_{L^2(B_1)}$ bounded and write $d>0$ for the tolerance in
\eqref{ASWrefitbounds}. Constants may depend on $n,A,\lambda_\pm$
and on the indicated interior radii. The residuals $V_\sigma$ always
refer to the same slopes, direction and translations, even when
we subsequently minimize the error on an individual cube.

\begin{lemma}\label{ASWseparatecapflux}

Let $e$ be a unit vector, $0\le b<H<R<1$, and let $V_+$
and $V_-$ be harmonic respectively on
$B_R\cap\{e\cdot x>b\}$ and $B_R\cap\{e\cdot x<-b\}$.
Suppose $|V_\pm|\le M$ and $\partial_eV_\pm\le G$
on these sets, where $M,G\ge0$.
For $0<r<R$ one has
\[
 \left(\sum_{\sigma=\pm}
   \int_{B_r\cap\{\sigma e\cdot x>H\}}
             |\nabla V_\sigma|^2\right)^{1/2}
 \le C_n\left(\sqrt{MG}+\frac{M}{R-r}\right),
\]
and
\[
 \sum_{\sigma=\pm}
 \int_{B_r\cap\{e\cdot x=\sigma H\}}
             |\partial_eV_\sigma|\,d\mathcal H^{n-1}
 \le C_n\left(G+\frac{M}{(R-r)^2}\right).
\]
The traces here are interior harmonic traces on flat slices;
no free-boundary regularity is being assumed.
\end{lemma}
\begin{proof} Write
$D_\sigma\coloneqq B_R\cap\{\sigma e\cdot x>H\}$,
$S_\sigma=B_R\cap\{e\cdot x=\sigma H\}$ and
$\gamma_\sigma=\partial_eV_\sigma|_{S_\sigma}$.
The outward normal on $S_\sigma$ is $-\sigma e$.
Choose $0\le\phi\le1$ smooth, compactly supported in $B_R$,
equal to one on $B_r$, with $|\nabla\phi|\le C_n/(R-r)$.
Since $H>b$, the flat slices in $\operatorname{supp}\phi$ lie inside
the respective harmonic regions. The cutoff removes the spherical
boundary and its edge, so integration by parts is legitimate.

Set
\[
 \begin{gathered}
 E_\sigma\coloneqq \int_{D_\sigma}\phi^2|\nabla V_\sigma|^2,
 \quad Q_\sigma\coloneqq \int_{D_\sigma}|\nabla\phi|^2,
 \quad A_\sigma\coloneqq \int_{S_\sigma}\phi^2,\\
 P_\sigma\coloneqq \int_{S_\sigma}\phi^2(\gamma_\sigma)^+,
 \qquad N_\sigma\coloneqq \int_{S_\sigma}\phi^2(\gamma_\sigma)^-.
 \end{gathered}
\]
We take surface integrals with respect to $d\mathcal H^{n-1}$.
In particular,
\begin{equation}\label{gamma+fromabove}
 P_\sigma\le G A_\sigma.
\end{equation}
Testing harmonicity separately in each cap gives the signed
flux identity
\begin{equation}\label{eq:cap-flux-cutoff}
 -\sigma\int_{S_\sigma}\phi^2\gamma_\sigma
     =2\int_{D_\sigma}\phi\nabla\phi\cdot\nabla V_\sigma.
\end{equation}
Taking absolute values only after this separate identity yields
\begin{equation}\label{eq:cap-flux-cauchy}
 \left|\int_{S_\sigma}\phi^2\gamma_\sigma\right|
       \le2\sqrt{E_\sigma Q_\sigma}.
\end{equation}
Since $N_\sigma=P_\sigma-\int_{S_\sigma}\phi^2\gamma_\sigma$,
\begin{equation}\label{2ndforconclusionvjinw12}
 N_\sigma\le GA_\sigma+2\sqrt{E_\sigma Q_\sigma}.
\end{equation}
Adding $P_\sigma$ proves
\begin{equation}\label{2ndforconclusionvjinw124}
 \int_{S_\sigma}\phi^2|\gamma_\sigma|
       \le2GA_\sigma+2\sqrt{E_\sigma Q_\sigma}.
\end{equation}
The energy identity on the same cap is
\begin{equation}\label{1stforconclusionvjinw12}
 E_\sigma=-\sigma\int_{S_\sigma}\phi^2V_\sigma\gamma_\sigma
       -2\int_{D_\sigma}\phi V_\sigma
                             \nabla\phi\cdot\nabla V_\sigma.
\end{equation}
Use $|V_\sigma|\le M$ and \eqref{2ndforconclusionvjinw124}.
Writing $E=E_++E_-$, $Q=Q_++Q_-$ and $A=A_++A_-$,
and applying Cauchy--Schwarz to the sum over signs, gives
\begin{equation}\label{eq:cap-energy-inequality}
 E\le2MGA+4M\sqrt{EQ}.
\end{equation}
The elementary inequality
$4M\sqrt{EQ}\le E/2+8M^2Q$ gives
\begin{equation}\label{eq:cap-energy-absorption}
 E\le4MGA+16M^2Q.
\end{equation}
Here $A\le C_n$ and $Q\le C_n/(R-r)^2$, which proves the
gradient bound. Summing \eqref{2ndforconclusionvjinw124} and
using \eqref{eq:cap-energy-absorption} gives
\[
 \sum_{\sigma=\pm}\int_{S_\sigma}\phi^2|\gamma_\sigma|
 \le2GA+2\sqrt{EQ}
 \le4GA+10MQ.
\]
This proves the slice bound, since $\phi=1$ on $B_r$.
Each cap is treated separately. For $n=1$ the same integrations by
parts use counting measure on the slices.\end{proof}

\begin{lemma}\label{L2bulk}

Retain the fixed data of Lemma \ref{ASWbulkbuffer} and set
$h\coloneqq 2C_0d/U_2$. By decreasing the original excess threshold,
assume $h<1/32$. For every $H\in[h,1/16]$,
\begin{equation}\label{eq:outer-cap-gradient-control}
 \left(\sum_{\sigma=\pm}
 \int_{B_{6/7}\cap\{\sigma e\cdot x>H\}}
                     |\nabla V_\sigma|^2\right)^{1/2}\le C,
\end{equation}
and
\begin{equation}\label{ASWbulksliceLone}
 \sum_{\sigma=\pm}
 \int_{B_{6/7}\cap\{e\cdot x=\sigma H\}}
              |\partial_eV_\sigma|\,d\mathcal H^{n-1}\le C.
\end{equation}
All the domains of integration lie in the indicated phases.
The constant $C=C(n,A,\lambda_\pm)$ is independent of $d$
and $H$. This includes the slices at $H=h$ and $H=2h$.

\end{lemma}
\begin{proof} The upper and lower caps in
Lemma \ref{ASWbulkbuffer} are contained in the actual positive
and negative phases throughout $B_{R_1}$, with separating
height $b=C_0d/U_2$. Their respective signed residuals are
harmonic, bounded in absolute value by $M$, and have
$\partial_eV_\sigma\le G$ on exactly those regions.
Apply Lemma \ref{ASWseparatecapflux} with $R=R_1$ and
$r=6/7$. The radius gap is a fixed positive number and
$H\ge2b>b$, so all its hypotheses hold with the same fits.
It proves both estimates.\end{proof}

\begin{lemma}\label{lem:interior-phase-gradient-bound}

Under the hypotheses of Lemma \ref{L2bulk},
\begin{equation}\label{GoodLinftyEst+}
 \|\nabla u\|_{L^\infty(\Omega_u^+\cap B_{3/4})}
       \le a_++Cd,
\end{equation}
and
\begin{equation}\label{GoodLinftyEst-}
 \|\nabla u\|_{L^\infty(\Omega_u^-\cap B_{3/4})}
       \le a_-+Cd,
\end{equation}
where $C=C(n,A,\lambda_\pm)$. These statements use the same
fitted amplitudes, direction and tolerance as the earlier local
estimates. They include critical and supercritical amplitudes.

\end{lemma}
\begin{proof} In dimension one the minimizer is the two-plane profile through the
two-phase point, so both assertions hold with
zero error. Let $n\ge2$, and keep $h=2C_0d/U_2$ from Lemma
\ref{L2bulk}.
Coarea in the fixed annulus $13/16<|x|<6/7$ and
\eqref{eq:outer-cap-gradient-control} give a common radius
$\rho\in(13/16,6/7)$ such that
\begin{equation}\label{COF}
 \sum_{\sigma=\pm}
 \int_{\partial B_\rho\cap\{\sigma e\cdot x>h\}}
                         |\nabla V_\sigma|^2\le C.
\end{equation}
Indeed, for the sum $F(t)$ of the two surface integrals,
\[
 \int_{13/16}^{6/7}F(t)\,dt\le C,\qquad
 F(\rho)\le\frac{2C}{6/7-13/16}
\]
on a set of positive measure. Choose one such $\rho$ for both signs.

On the exterior cap
$E_\sigma=\partial B_\rho\cap\{\sigma e\cdot x>h\}$,
the phase inclusion gives
$\nabla u=a_\sigma e+d\nabla V_\sigma$. Pointwise there,
\[
 \bigl||\nabla u|^2-a_\sigma^2\bigr|
 \le2a_\sigma d|\nabla V_\sigma|
                   +d^2|\nabla V_\sigma|^2.
\]
Consequently, by Cauchy--Schwarz, \eqref{COF},
$a_\sigma\le CU_2$ and $d\le U_2$,
\begin{equation}\label{L1OfL2}
 \int_{E_\sigma}\bigl||\nabla u|^2-a_\sigma^2\bigr|
       \,d\mathcal H^{n-1}
 \le C(a_\sigma d+d^2)\le CU_2d.
\end{equation}
On
$T_\sigma=\partial B_\rho\cap\Omega_u^\sigma
\cap\{|e\cdot x|\le h\}$, Proposition \ref{LipProp}, on
the fixed interior ball, and $a_\sigma\le CU_2$ give
$\bigl||\nabla u|^2-a_\sigma^2\bigr|\le CU_2^2$.
The spherical strip containing $T_\sigma$ has surface measure at most $C_nh$, uniformly for
$\rho\in(13/16,6/7)$ and $h<1/32$.
For all $n\ge2$ its height sections give
\[
 \mathcal H^{n-1}(\partial B_\rho\cap\{|e\cdot x|\le h\})
 =\int_{-h}^h|\mathbb S^{n-2}|\rho
                    (\rho^2-t^2)^{(n-3)/2}\,dt\le C_nh.
\]
It follows that
\begin{equation}\label{eq:slice-gradient-square-error}
 \int_{T_\sigma}\bigl||\nabla u|^2-a_\sigma^2\bigr|
       \,d\mathcal H^{n-1}
 \le CU_2^2h\le CU_2d.
\end{equation}
By the strict phase inclusions, $E_\sigma$ and $T_\sigma$ cover
the selected phase on the sphere up to null height sections. Thus, for
$w_\sigma=|\nabla u|^2-a_\sigma^2$ inside that phase,
\[
 \int_{\partial B_\rho\cap\Omega_u^\sigma}|w_\sigma|
                      \,d\mathcal H^{n-1}\le CU_2d.
\]

Inside the phase, harmonicity of $u$ gives
$\Delta w_\pm=2|D^2u|^2\ge0$.
At every phase-boundary point in $B_{7/8}$, Proposition
\ref{ASWallboundarygradient} gives
\[
 \limsup w_\pm
    \le(a_\pm+Cd)^2-a_\pm^2\le C_*U_2d,
\]
using again $a_\pm\le CU_2$ and $d\le U_2$.
Choose $C_*$ uniformly for both signs, and define
$q_\pm\coloneqq (w_\pm-C_*U_2d)^+$ inside the phase and zero
on its complement in $B_{7/8}$.
The boundary upper limit makes this extension continuous. On any
compact ball its nonnegative harmonic extension from the sphere
dominates $q_\pm$ on each phase component by the maximum
principle, and dominates zero off the phase. Thus $q_\pm$ is
subharmonic on the full ball.

Let $P_\sigma$ be its harmonic extension from
$\partial B_\rho$. Its nonnegative Poisson representation and
the fixed gap $\rho-3/4>1/16$ give
\[
 \begin{split}
 q_\sigma(x)\le P_\sigma(x)
 &=\frac{\rho^2-|x|^2}{|\mathbb S^{n-1}|\rho}
       \int_{\partial B_\rho}
       \frac{q_\sigma(y)}{|x-y|^n}\,d\mathcal H^{n-1}(y)\\
 &\le C_n\int_{\partial B_\rho}q_\sigma
       \,d\mathcal H^{n-1}\le CU_2d,
       \qquad x\in B_{3/4}.
 \end{split}
\]
The last integral is bounded by the preceding absolute
$w_\sigma$ integral. Hence
\begin{equation}\label{eq:phase-gradient-defect-bound}
 w_\sigma\le CU_2d\quad\hbox{on }\Omega_u^\sigma\cap B_{3/4}.
\end{equation}
Consequently, on each actual phase in $B_{3/4}$,
\[
 (|\nabla u|-a_\sigma)^+
 =\frac{w_\sigma^+}{|\nabla u|+a_\sigma}
 \le\frac{CU_2d}{cU_2}\le Cd.
\]
The proof uses only the upper limits of the gradient at the boundary.\end{proof}

\begin{lemma}\label{ASWfitgradientupper}

Let $(a_+,a_-)\in\mathcal S_\lambda$ with $a_+,a_->0$,
and let $\epsilon\ge0$. On a bounded measurable set $Q$ suppose
\[
 \begin{gathered}
 0<\int_Q(u^++u^-)<\infty,\\
 |\nabla u|\le a_\pm+\epsilon
       \quad\hbox{almost everywhere on }Q\cap\Omega_u^\pm.
 \end{gathered}
\]
For any minimum $(b_+f,b_-f)$ of
\[
 \sum_{\sigma=\pm}\int_{Q\cap\Omega_u^\sigma}
                    u^\sigma|\nabla u-b_\sigma f|^2
\]
over $\mathcal S_\lambda$ and unit directions $f$, or with $f$ prescribed,
one has
\begin{equation}\label{ASWfitgradientupperbound}
 b_+\le a_++\epsilon,\qquad
 b_-\le a_-+\frac{a_+}{a_-}\epsilon.
\end{equation}
The same holds if phase compatibility
\eqref{ASWphasecompatible} is imposed. No uniqueness,
unconstrained stationarity or positive mass of each individual
phase is required. The assertion is not made when the total
mass is zero.
\end{lemma}
\begin{proof} The moments are finite. For $b_+,b_->0$, positivity of the total mass and the reverse triangle
inequality make the objective coercive,
as in Lemma \ref{ASWfitcontract}. The direction sphere is compact,
the two one-phase slope pairs are fixed, and the feasible set is closed and
nonempty, also with phase compatibility. Thus the minimum exists.

The isolated one-phase pairs already obey the conclusions,
since $a_\pm\ge\beta_\pm$.
For $b_+,b_->0$ put
$D\coloneqq \beta_+^2-\beta_-^2=a_+^2-a_-^2\ge0$.
If $b_+>a_++\epsilon$, replace it by
$B_+=a_++\epsilon$ and put
$B_-\coloneqq \sqrt{B_+^2-D}$, retaining the very same direction $f$.
Both $B_+$ and $B_-$ are positive and $(B_+,B_-)\in\mathcal S_\lambda$.
The replacement thus preserves phase compatibility whenever required. One has $b_\pm>B_\pm$
for both signs. Moreover $B_+\ge a_++\epsilon$ and
\[
 B_-^2-(a_-+\epsilon)^2=2\epsilon(a_+-a_-)\ge0,
\]
so $B_-\ge a_-+\epsilon$.
For almost every point of the corresponding phase,
\[
 \begin{split}
 |\nabla u-b_\pm f|^2-|\nabla u-B_\pm f|^2
 &=(b_\pm-B_\pm)
       (b_\pm+B_\pm-2f\cdot\nabla u)\\
 &\ge(b_\pm-B_\pm)^2>0.
 \end{split}
\]
Integration strictly lowers the objective because the total weighted
mass is positive, contradicting minimality.
If $b_+\le a_+$ then $b_-\le a_-$.
Otherwise the first inequality and the relation \eqref{eq:common-excess} give
\[
 b_-\le\sqrt{a_-^2+2a_+\epsilon+\epsilon^2}
       \le a_-+\frac{a_+}{a_-}\epsilon,
\]
where the last inequality follows by squaring and using
$a_+\ge a_->0$. This proves the second inequality.
The proof permits either phase to be absent; it uses
no differentiation of the fitting objective at a critical slope.\end{proof}

\begin{lemma}\label{ASWinteriorslicemean}

Let $S$ be a measurable subset of an affine hyperplane in
$\mathbb R^n$, let $\ell>0$, and let $W$ be harmonic in an
open set $O$ containing $\bigcup_{x\in S}\overline B_\ell(x)$.
If $D\subset O$ is measurable and contains every open ball
$B_\ell(x)$ with $x\in S$, then
\begin{equation}\label{ASWinteriorslicemeanbound}
 \int_S |\nabla W|^2\,d\mathcal H^{n-1}
 \le \frac{\omega_{n-1}}{\omega_n\ell}
                       \int_D|\nabla W|^2\,dx,
\end{equation}
where $\omega_m$ denotes the volume of the unit ball in
$\mathbb R^m$ and $\omega_0=1$.
\end{lemma}
\begin{proof} Each component $g=\partial_iW$ is harmonic
on the indicated balls. Its spherical means satisfy
\[
 \begin{gathered}
 \frac{d}{dr}\left(\frac1{|\partial B_r|}
                         \int_{\partial B_r(x)}g\right)
 =\frac1{|\partial B_r|}\int_{B_r(x)}\Delta g=0,\\
 \lim_{r\searrow0}\frac1{|\partial B_r|}
                         \int_{\partial B_r(x)}g=g(x).
 \end{gathered}
\]
Radial integration gives $g(x)=|B_\ell|^{-1}\int_{B_\ell(x)}g$.
Cauchy--Schwarz, summed over $i$, gives
\[
 |\nabla W(x)|^2\le
       \frac1{\omega_n\ell^n}\int_{B_\ell(x)}|\nabla W(y)|^2\,dy.
\]
By Tonelli's theorem the integral of the right side over $S$
is at most
\[
 \frac1{\omega_n\ell^n}\int_D |\nabla W(y)|^2
           \mathcal H^{n-1}(S\cap B_\ell(y))\,dy.
\]
The intersection of a radius-$\ell$ ball with any hyperplane
has measure at most $\omega_{n-1}\ell^{n-1}$. This proves
\eqref{ASWinteriorslicemeanbound}. For $n=1$, the hyperplane
is a point with counting measure; the same ball-average
calculation applies to the constant derivative of an affine
harmonic function.\end{proof}

We now obtain an estimate on each interior slice from the mean
value inequality in Lemma~\ref{ASWinteriorslicemean}. This
avoids any assumption about traces of the gradient on the
free boundary.

\begin{lemma}\label{KenigLem}

Retain exactly the data, fits and constants of Lemma
\ref{ASWbulkbuffer}, and put $h\coloneqq 2b=2C_0d/U_2<1/32$.
Write $x=x'+te$, with $x'\in e^\perp$, and set
\[
 D'\coloneqq \{x'\in e^\perp:|x'|<3/4\},\qquad
 S_{\sigma,H}\coloneqq \{x'+\sigma He:x'\in D'\}.
\]
For every $h\le H\le1/16$, these slices belong to their
corresponding phases and
\begin{equation}\label{ASWfullslicebound}
 \sum_{\sigma=\pm}\int_{D'}
 |\nabla V_\sigma(x'+\sigma He)|^2\,dx'
       \le \frac C H\le C\frac{U_2}{d}.
\end{equation}
Here $dx'=d\mathcal H^{n-1}$, including counting measure
when $n=1$. In particular both the vertical derivative and
the tangential gradient $\nabla_{e^\perp}$ have $L^2$ norm
at most $C\sqrt{U_2/d}$ on the flat sections
$B_{3/4}\cap\{e\cdot x=\pm2h\}$.
Constants depend only on $n$, the fixed original bound $A$
and the fixed positive weights. 
\end{lemma}
\begin{proof} Set $\ell\coloneqq H/4$ and $H_0=3H/4$.
For $x=x'+\sigma He\in S_{\sigma,H}$ and
$y\in B_\ell(x)$,
\[
 |y|<3/4+H+\ell\le53/64<6/7,
 \qquad \sigma e\cdot y>H_0\ge3b/2>b.
\]
The closed averaging balls lie strictly inside the harmonic
phase region $B_{R_1}\cap\{\sigma e\cdot y>b\}$.
Apply the energy estimate in Lemma \ref{ASWseparatecapflux}
with cutoff radii $R_1$ and $6/7$ and lower height $H_0$.
Its condition is $H_0>b$, which was just checked; it does
not require $H_0\ge h$. The bounds $|V_\sigma|\le M$
and $\partial_eV_\sigma\le G$ from Lemma \ref{ASWbulkbuffer}
therefore give
\[
 \sum_{\sigma=\pm}\int_{B_{6/7}\cap\{\sigma e\cdot y>H_0\}}
                    |\nabla V_\sigma|^2\,dy\le C.
\]
Lemma \ref{ASWinteriorslicemean}, separately for the two
signs, now gives $C/\ell=4C/H$ in
\eqref{ASWfullslicebound}. Since $H\ge2C_0d/U_2$, this is
at most $CU_2/d$. Finally
$|\partial_eV_\sigma|^2+|\nabla_{e^\perp}V_\sigma|^2
=|\nabla V_\sigma|^2$ and the flat sections
are subsets of $S_{\sigma,2h}$. This proves both asserted
component bounds. \end{proof}

\paragraph{Gradient errors on the two slices.}
For $x'\in D'$ and $h\le H\le1/16$, put $P_e\coloneqq I-e\otimes e$ and
\begin{equation}\label{eq:upper-slice-errors}
 \tau_H^+(x')=P_e\nabla u(x'+He),\qquad
 \gamma_H^+(x')=\partial_eu(x'+He)-a_+.
\end{equation}
\begin{equation}\label{eq:lower-slice-errors}
 \tau_H^-(x')=P_e\nabla u(x'-He),\qquad
 \gamma_H^-(x')=\partial_eu(x'-He)-a_-.
\end{equation}
Both reference gradients are $+a_\sigma e$. Define
\begin{equation}\label{eq:combined-slice-errors}
 \begin{gathered}
 \tau_H\coloneqq |\tau_H^+|+|\tau_H^-|,\qquad
 \gamma_H\coloneqq |\gamma_H^+|+|\gamma_H^-|,\\
 \tau\coloneqq \tau_{2h},\qquad \gamma\coloneqq \gamma_{2h}.
 \end{gathered}
\end{equation}
Since $\gamma_H^\sigma=d\partial_eV_\sigma$ and
$\tau_H^\sigma=d\nabla_{e^\perp}V_\sigma$ on their respective
signed slices, Lemma~\ref{KenigLem} gives
\begin{equation}\label{ASWphysicalsliceLtwo}
 \|\gamma_H\|_{L^2(D')}^2+\|\tau_H\|_{L^2(D')}^2
       \le C\frac{d^2}{H}\le CU_2d.
\end{equation}
The slices lie in $B_{6/7}$, so \eqref{ASWbulksliceLone} gives
\begin{equation}\label{eq:normal-slice-integral}
 \|\gamma_H\|_{L^1(D')}\le Cd.
\end{equation}
The fixed-interior Lipschitz
bound and $a_\sigma\le CU_2$ give
\begin{equation}\label{eq:slice-error-bounds}
 \|\gamma_H\|_{L^\infty(D')}+\|\tau_H\|_{L^\infty(D')}\le CU_2,
 \qquad \|\tau_H\|_{L^1(D')}\le C\sqrt{U_2d}.
\end{equation}
All surface norms use $d\mathcal H^{n-1}$, with counting measure
when $n=1$. To cover the strip we use the half-width $h$, the slice height $H$ and
the half-side $r$ given by
\begin{equation}\label{ASWthreeheights}
 h=2C_0d/U_2,\qquad H=2h,\qquad r=3h,\qquad H/r=2/3.
\end{equation}
We decrease the tolerance to ensure $2h\le1/16$.

\paragraph{Reduction to a covering of the strip.}
For every measurable $E\subset B_{3/4}$, Lemma~\ref{L2bulk}
and restriction of its nonnegative integrands give
\begin{equation}\label{eq:outer-gradient-integral}
 \sum_{\sigma=\pm}\int_{E\cap\{\sigma e\cdot x>h\}}
                  |\nabla V_\sigma|^2\le C.
\end{equation}
The remaining positive-phase set is
$S=E\cap\Omega_u^+\cap\{|e\cdot x|\le h\}$.
For any finite measurable cover $S\subset\bigcup_jQ^j$ and
any vectors $\nu_+^j$, the pointwise squared triangle
inequality gives
\begin{equation}\label{TwoIntegralsToEstimate}
 \int_S|\nabla V_+|^2
 \le\frac{2}{d^2}\sum_j\left(
 \int_{Q^j\cap S}|\nabla u-\nu_+^j|^2
 +|Q^j\cap S|\,|\nu_+^j-a_+e|^2\right).
\end{equation}
Repeated coverage increases the nonnegative right side.
The same statement holds for the negative phase. In the
application below we choose the cubes by Lemma~\ref{ASWT16grid}.

\paragraph{Rescaling a cube to unit size.}
Rotate so that $e=e_n$. Write $Q_t\coloneqq (-t,t)^n$ and
$Q'_t=(-t,t)^{n-1}$. Choose $y\in e^\perp$ such that
$y+r\overline Q_1\subset B_{3/4}$, and put
\[
 v(z)\coloneqq u(y+rz)/r,\qquad E_\sigma\coloneqq Q_1\cap\{\sigma v>0\},
 \qquad g_\sigma\coloneqq v^\sigma.
\]
Every zero on the vertical line through $y$ in this cube has absolute
height at most $b=C_0d/U_2=r/6$. The fixed-interior Lipschitz estimate,
Lemma~\ref{lem:interior-phase-gradient-bound}, and Proposition~\ref{ASWgradientnearcontact}
give
\begin{equation}\label{ASWT14localdata}
 \begin{gathered}
 0\le g_\sigma\le CU_2,\qquad m_\sigma=\lambda_\sigma/\sqrt2,\\
 m_\sigma\le|\nabla g_\sigma|=|\nabla v|
                      \le a_\sigma+Cd\le CU_2\quad\hbox{on }E_\sigma.
 \end{gathered}
\end{equation}
Indeed the inverse transformation of Proposition~\ref{ASWrefittedcenter}
sends the cube into the original $B_{2\rho}\subset B_{1/4}$,
where that gradient lower bound holds. Spatial rescaling leaves
gradients and weights unchanged. Both caps
$\{\sigma z_n>1/6\}\cap Q_1$ lie in the corresponding phases.

Let $\beta_\sigma=\sqrt2\lambda_\sigma$, and for now choose two admissible gradients with positive slopes
\[
 \begin{gathered}
 q_\sigma=\sqrt{\beta_\sigma^2+s},\quad s\ge0,\qquad
 \nu_\sigma=q_\sigma f,\quad |f|=1,\\
 L=|\nu_+-a_+e|+d>0.
 \end{gathered}
\]
For arbitrary finite intercepts in the original coordinates $B_\sigma$, set
\begin{equation}\label{ASWT14normalization}
 \begin{gathered}
 W_\sigma(z)\coloneqq 
 \frac{u(y+rz)-\nu_\sigma\cdot(y+rz)-B_\sigma}{rL},\\
 \nabla_zW_\sigma=\frac{\nabla u(y+rz)-\nu_\sigma}{L}.
 \end{gathered}
\end{equation}
All derivatives are phasewise. The intercepts do not affect them.
For the $L^1$ error one may take $B_\sigma$ to be any median of
$u(x)-\nu_\sigma\cdot x$ over the specified part of phase $\sigma$.

\begin{lemma}\label{ASWT14upper}

For these data, with $D_f=f\cdot\nabla$ and $D_e=e\cdot\nabla$,
\[
 D_fW_\pm\le C,\qquad D_eW_\pm\le C
                       \quad\hbox{on }E_\pm.
\]
The constant is uniform in $d,y,r,s$ under the hypotheses above.
No minimizing property of the specified positive pair is needed here.
\end{lemma}
\begin{proof}
Set $\kappa\coloneqq \max(\beta_+,\beta_-)/\min(\beta_+,\beta_-)$. For any admissible slopes with both entries positive, the ratio of the
two slopes lies between
$\kappa^{-1}$ and $\kappa$. As a function of $q_+$, the slope $q_-$ has derivative $q_+/q_-\le\kappa$.
Consequently
\[
 |q_--a_-|\le\kappa|q_+-a_+|.
\]
The identity
\[
 |q_\sigma f-a_\sigma e|^2
 =(q_\sigma-a_\sigma)^2+q_\sigma a_\sigma|f-e|^2
\]
then proves
$|\nu_--a_-e|\le\kappa|\nu_+-a_+e|$.
For $\sigma=+$ or $-$, use the signed $v$ and its reference
$+q_\sigma f$, also in the negative phase. Thus
\[
 \begin{split}
 L D_fW_\sigma
  &=f\cdot\nabla v-q_\sigma
    \le a_\sigma+Cd-q_\sigma\le CL,\\
 L D_eW_\sigma
  &=e\cdot\nabla v-e\cdot\nu_\sigma
    \le Cd+e\cdot(a_\sigma e-\nu_\sigma)\le CL.
 \end{split}
\]
This proves both directions and both signs for the specified positive
pair. For gradients minimizing the weighted error on the same cube,
Lemma \ref{ASWfitgradientupper} also gives
\[
 q_+\le a_++Cd,\qquad \nu_+\cdot e\le a_++Cd.
\]\end{proof}

\begin{lemma}\label{ASWT14deweight}

Let $g\ge0$ be Lipschitz on $Q_1$, harmonic on $E=\{g>0\}\cap Q_1$,
with $g\le M_0$, $m\le|\nabla g|\le M$ on $E$, where $m>0$.
Let $F\ge0$ be harmonic on $E$ and bounded for each instance under
consideration; its bound need not be uniform in a sequence.
For $0<\theta<1$,
\begin{equation}\label{ASWT14deweightbound}
 \int_{E\cap Q_\theta}F
 \le \frac{C_n}{m^2}
   \left(\frac{M}{1-\theta}+\frac{M_0}{(1-\theta)^2}\right)
                 \int_E gF.
\end{equation}
No boundary comparison, connectedness or smoothness of the level sets
is assumed.
\end{lemma}
\begin{proof}
Choose $0\le\phi\le1$, equal to one on $Q_\theta$, compactly supported
in $Q_1$, with $|\nabla\phi|\le C_n/(1-\theta)$ and
$|\Delta\phi|\le C_n/(1-\theta)^2$. Such a cutoff is obtained by
taking a product of one-dimensional smooth cutoffs on the coordinate
intervals; differentiation gives these bounds.
For $\epsilon>0$, approximate $(t-\epsilon)_+^2$ by smooth scalar
cutoffs with uniformly convergent first derivatives and uniformly
bounded second derivatives tending to $2\chi_{\{t>\epsilon\}}$
off $t=\epsilon$. After composition with $g$ and multiplication
by $\phi$, the supports stay in
$\{g>\epsilon/2\}\cap\operatorname{supp}\phi$. The level
$\{g=\epsilon\}$ is null by $|\nabla g|\ge m$, the implicit function
theorem and a countable chart cover; $g$ is smooth with bounded
derivatives on the test support. Testing $\Delta F=0$ and passing
to the limit gives
\begin{equation}\label{ASWT14squareidentity}
 0=\int_{\{g>\epsilon\}}F\left[
 2\phi|\nabla g|^2+4(g-\epsilon)\nabla g\cdot\nabla\phi
                  +(g-\epsilon)^2\Delta\phi\right].
\end{equation}
The cutoff and its first derivative vanish on $\{g=\epsilon\}$,
so there is no level-surface term. For each fixed instance, boundedness
of $F$ permits $\epsilon\searrow0$ by dominated convergence.
Using $F\ge0$, $|\nabla g|\ge m$, and $g^2\le M_0g$ gives
\[
 2m^2\int_E\phi F
 \le \left(4M\|\nabla\phi\|_\infty
                     +M_0\|\Delta\phi\|_\infty\right)\int_EgF.
\]
This is \eqref{ASWT14deweightbound}. The passage $\epsilon\searrow0$ precedes any sequence in $d$.
For $n=1$ the same proof is interval integration.\end{proof}

\begin{proposition}\label{ASWT14fitdefect}

Use the cube and parameters of \eqref{ASWT14localdata}.
Suppose the selected gradients with $q_+,q_->0$ minimize the weighted
gradient error on that same cube, either with
free direction or with its direction $f$ prescribed. Write
\[
 \begin{split}
 J(s,f)&\coloneqq \sum_{\sigma=\pm}\int_{E_\sigma}g_\sigma
                |\nabla v-\sqrt{\beta_\sigma^2+s}\,f|^2,\\
 I_\sigma&\coloneqq \int_{E_\sigma}g_\sigma
                       (f\cdot\nabla v-q_\sigma),\qquad
 \mathcal D_Q\coloneqq -\sum_{\sigma=\pm} I_\sigma/q_\sigma.
 \end{split}
\]
Then $\mathcal D_Q=0$ if $s>0$ and $\mathcal D_Q\ge0$ if $s=0$.
For every fixed $0<\theta<1$, both $\xi=f,e$ satisfy
\begin{equation}\label{ASWT14defectLone}
 \sum_{\sigma=\pm}\|D_\xi W_\sigma\|_{L^1(E_\sigma\cap Q_\theta)}
 \le C_\theta\left[1+\frac{U_2^2}{m^2}
                       \left(1+\frac{\mathcal D_Q}{L}\right)\right],
 \qquad m=\min_{\sigma=\pm} m_\sigma.
\end{equation}
In particular the bound is uniform for $s>0$, even as $s$ decreases
to zero, on the stated bounded class. At $s=0$ this formula retains the nonnegative defect explicitly.
\end{proposition}
\begin{proof}
All masses and moments are finite by \eqref{ASWT14localdata}.
Keep $f$ fixed and differentiate only the admissible amplitude
parameter $s$. Since $dq_\sigma/ds=1/(2q_\sigma)$, direct expansion
of the squares gives
\begin{equation}\label{ASWT14KKT}
 \partial_sJ(s,f)=\sum_{\sigma=\pm}\int_{E_\sigma}g_\sigma
       \left(1-\frac{f\cdot\nabla v}{q_\sigma}\right)
       =\mathcal D_Q.
\end{equation}
The admissible increments give
\[
 s>0\Longrightarrow\partial_sJ=0,\qquad
 s=0\Longrightarrow\partial_s^+J\ge0.
\]
Only the amplitude is varied.

Let $A_\sigma=\int_{E_\sigma}g_\sigma$. Comparison with
$(a_+f,a_-f)$ gives
\[
 J(s,f)\le\sum_{\sigma=\pm}\int_{E_\sigma}g_\sigma
                         |\nabla v-a_\sigma f|^2
       \le CU_2^2\sum_{\sigma=\pm} A_\sigma.
\]
Using $q_\sigma^2\le
2|\nabla v-q_\sigma f|^2+2|\nabla v|^2$,
\[
 \sum_{\sigma=\pm} A_\sigma q_\sigma^2
 \le2J+2\sum_{\sigma=\pm}\int_{E_\sigma}g_\sigma|\nabla v|^2
 \le CU_2^2\sum_{\sigma=\pm} A_\sigma.
\]
Since $\sum_{\sigma=\pm} A_\sigma>0$ and the ratios $q_+/q_-$ and $q_-/q_+$ lie in
$[\kappa^{-1},\kappa]$,
\[
 (\max_{\sigma=\pm} q_\sigma)^2\sum_{\sigma=\pm} A_\sigma
       \le\kappa^2\sum_{\sigma=\pm} A_\sigma q_\sigma^2
       \le CU_2^2\sum_{\sigma=\pm} A_\sigma.
\]

Choose a fixed $G\ge1$ larger than the upper bound in
Lemma \ref{ASWT14upper} and set $F_\sigma\coloneqq G-D_fW_\sigma$.
Each $F_\sigma$ is nonnegative and harmonic on its phase.
For each fixed $L>0$ it is bounded by the Lipschitz bound for $v$
and the finite $q_\sigma$, even though that bound may depend on $L$.
The exact weighted moment is
\begin{equation}\label{ASWT14weightedmoment}
 \sum_{\sigma=\pm}\frac1{q_\sigma}\int_{E_\sigma}g_\sigma F_\sigma
    =G\sum_{\sigma=\pm}\frac{A_\sigma}{q_\sigma}
                         +\frac{\mathcal D_Q}{L}.
\end{equation}
All summands on the left are nonnegative. Multiplication by
$\max\{q_+,q_-\}$, the bounds on the ratios of the slopes, $A_\sigma\le CU_2$
and $\max\{q_+,q_-\}\le CU_2$ yield
\[
 \sum_{\sigma=\pm}\int_{E_\sigma}g_\sigma F_\sigma
          \le CU_2\left(1+\mathcal D_Q/L\right).
\]
Apply Lemma \ref{ASWT14deweight} separately to the two signs,
with $M_0,M\le CU_2$ and $m_\sigma\ge m$.
Thus
\[
 \begin{aligned}
 \sum_{\sigma=\pm}\int_{Q_\theta\cap E_\sigma}|D_fW_\sigma|
 &\le G|Q_\theta|+\sum_{\sigma=\pm}\int_{Q_\theta\cap E_\sigma}F_\sigma\\
 &\le C_\theta\left[1+\frac{U_2^2}{m^2}
                      \left(1+\frac{\mathcal D_Q}{L}\right)\right].
 \end{aligned}
\]
This proves the $f$ estimate.

Finally, the triangle inequality and the reverse triangle inequality
give $a_+|e-f|\le2|a_+e-q_+f|\le2L$. Since $a_+\ge cU_2$ and
$|\nabla v|+q_\sigma\le CU_2$,
\[
 |D_eW_\sigma-D_fW_\sigma|
 \le |e-f|\frac{|\nabla v|+q_\sigma}{L}\le C.
\]
Integrating over the bounded cube proves the $e$ estimate. The
argument treats the signed negative phase without changing its
reference gradient to $-q_-f$.\end{proof}

\begin{remark}\label{rem:critical-cube-defect}
At a critical fitted amplitude the defect in
\eqref{ASWT14defectLone} is nonnegative. It need not vanish.
For the contacting critical plane
$u=\beta_+(e\cdot x)^+-\beta_-(e\cdot x)^-$, prescribe $f$ with
$e\cdot f=\cos\vartheta\in(1/2,1)$. On a cube meeting both phases,
\[
 \partial_sJ(s,f)=\sum_{\sigma=\pm} A_\sigma
        (1-\beta_\sigma\cos\vartheta/q_\sigma)>0.
\]
Among pairs with two positive slopes, the minimum is therefore attained
at $s=0$. Each one-phase pair increases the error squared by
$A_{\rm omitted}\beta_{\rm omitted}^2(2\cos\vartheta-1)>0$.
Consequently the minimum for this prescribed direction has
$\mathcal D_Q=(A_++A_-)(1-\cos\vartheta)>0$.
Here $L\ge\beta_+|e-f|$, so its defect is bounded by $CL$.
In general \eqref{ASWT14defectLone} retains the explicit defect;
the estimate below for cubes inside $B_{3/4}$ uses integrals over two
horizontal slices.
\end{remark}

\paragraph{Surface coordinates.}
For $y\in e^\perp$, $r>0$, $H=2r/3$, a measurable $E'$, and
$1\le p<\infty$, change of variables gives exactly
\begin{equation}\label{ASWslicetransport}
 \|f_H(y+r\,\cdot)\|_{L^p(E')}
       =r^{-(n-1)/p}\|f_H\|_{L^p(y+rE')}.
\end{equation}
The factor is one when $p=\infty$. This follows by
$dx'=r^{n-1}dz'$ in the $p$th power integral; it also holds
with counting measure when $n=1$. Differentiation of
\eqref{ASWT14normalization} at the two signed heights gives
\begin{equation}\label{ASWrescaledslicederivative}
 \begin{split}
 \partial_eW_\sigma(z'+\sigma(2/3)e)
 &=\frac{\gamma_H^\sigma(y+rz')+a_\sigma-\nu_\sigma\cdot e}{L},\\
 \nabla_{e^\perp}W_\sigma(z'+\sigma(2/3)e)
 &=\frac{\tau_H^\sigma(y+rz')-P_e\nu_\sigma}{L}.
 \end{split}
\end{equation}

\paragraph{Weighted fitting moments.}
For a fixed bounded measurable set $D$ and Lipschitz $v$, define
\begin{equation}\label{eq:cube-moments-and-objective}
 A_\sigma\coloneqq \int_Dv^\sigma,\qquad
 P_\sigma\coloneqq \int_Dv^\sigma\nabla v,\qquad
 J(\nu_+,\nu_-)\coloneqq \sum_{\sigma=\pm}\int_D
                    v^\sigma|\nabla v-\nu_\sigma|^2.
\end{equation}
The domain and weights remain fixed in these parameter variations.
The negative-phase signed gradient is $\nabla v$.

\begin{lemma}\label{ASWT15KKT}

Suppose $J$ is minimized over admissible gradients with the direction
free, and that both minimizing slopes are positive. Write
\begin{equation}\label{eq:canonical-cube-parameters}
 \nu_\pm=q_\pm f,\quad |f|=1,\quad
 q_\pm=\sqrt{\beta_\pm^2+s},\quad s\ge0,
 \qquad \beta_\pm=\sqrt2\lambda_\pm.
\end{equation}
Set $\Delta_\beta\coloneqq \beta_+^2-\beta_-^2$, $P_f=I-f\otimes f$ and
\begin{equation}\label{ASWT15Jacobian}
 B=\frac{q_-}{q_+}P_f+\frac{q_+}{q_-}f\otimes f
   =\frac{q_-}{q_+}I+
             \frac{\Delta_\beta}{q_+q_-}f\otimes f.
\end{equation}
Write $R_\pm\coloneqq P_\pm-A_\pm\nu_\pm$ and
$\mathcal D_D=-f\cdot R_+/q_+-f\cdot R_-/q_-$.
Then the exact vector condition is
\begin{equation}\label{eq:cube-optimality-system}
 R_++BR_-=-q_+\mathcal D_D f,\qquad
 \begin{cases}
 \mathcal D_D=0,&s>0,\\
 \mathcal D_D\ge0,&s=0.
 \end{cases}
\end{equation}
In particular $P_f(R_++BR_-)=0$ in both cases. The matrix $B$
is symmetric positive definite, including for equal weights and
for either sign of $\Delta_\beta$.
\end{lemma}
\begin{proof}
Parametrize by $p=\nu_+$ with $|p|\ge\beta_+$, and put
$F(p)\coloneqq \sqrt{|p|^2-\Delta_\beta}\,p/|p|$.
This map is smooth on a neighborhood of every point of the
constraint set, since its minus amplitude is at least $\beta_->0$.
For $a=|p|$, $b=\sqrt{a^2-\Delta_\beta}$, differentiation gives
\[
 \frac{d}{da}(b/a)=\frac{\Delta_\beta}{a^2b},\qquad
 DF(p)h=\frac ba h+
          \frac{\Delta_\beta}{a^3b}(p\cdot h)p.
\]
At $p=q_+f$ this is \eqref{ASWT15Jacobian}. Its tangential and radial eigenvalues are $q_-/q_+>0$ and
$q_+/q_->0$, with $\Delta_\beta=2(\lambda_+^2-\lambda_-^2)$.
Expanding the squares and differentiating the finite integrals yields
\[
 \left.\frac{d}{dt}J(p+th,F(p+th))\right|_{t=0}
                         =-2(R_++BR_-)\cdot h.
\]
For $|p|>\beta_+$ both signs of every increment are admissible.
For $|p|=\beta_+$ sphere curves give both tangential signs, while
$p+tf$ permits $t\ge0$ radially.
Consequently
\[
 \begin{gathered}
 P_f(R_++BR_-)=0,\\
 f\cdot(R_++BR_-)
 =f\cdot R_++\frac{q_+}{q_-}f\cdot R_-
 =-q_+\mathcal D_D\le0,
 \end{gathered}
\]
because $Bf=(q_+/q_-)f$. This proves the formula and its sign.
At a critical fit, any admissible gradients $(a_+e,a_-e)$ with positive
slopes satisfy $a_+\ge q_+=\beta_+$.
For $L>0$ put $\ell_+\coloneqq (a_+e-\nu_+)/L$. Exact expansion gives
\[
 0\le a_+^2-q_+^2
   =2q_+L f\cdot\ell_++L^2|\ell_+|^2,
 \qquad
 f\cdot\ell_+\ge-\frac{L|\ell_+|^2}{2\beta_+}.
\]
Thus a bounded normalized discrepancy has nonnegative limiting
radial component as $L\searrow0$. This feasibility fact does
not set the critical multiplier to zero.
For a prescribed direction
only the radial assertion is available; angular stationarity must
not be added. If an isolated one-phase comparison is selected,
this parametrization does not apply.\end{proof}

\begin{lemma}\label{ASWT15momentstability}

Let $A_+>0$. Suppose both minimizing slopes are positive and let
$(a_+e,a_-e)$ be any admissible gradients with positive slopes. Put $b\coloneqq |\nu_+-a_+e|$,
$S_\pm=P_\pm-A_\pm a_\pm e$, and
$\kappa=\max(\beta_+,\beta_-)/\min(\beta_+,\beta_-)$.
Then
\begin{equation}\label{ASWT15momentbound}
 b\le \frac{2}{A_+}(|S_+|+\kappa|S_-|).
\end{equation}
This holds at critical and supercritical fits. It does not by itself
bound these moments by the horizontal slice data.
\end{lemma}
\begin{proof}
The estimate for the difference of the two gradients proved in Lemma \ref{ASWT14upper}
gives $|\nu_--a_-e|\le\kappa b$. With
$h_\sigma=\nu_\sigma-a_\sigma e$, comparison of the minimizing
objective with that at $(a_+e,a_-e)$ gives exactly
\[
 0\ge J(\nu)-J(ae)
       =\sum_{\sigma=\pm} A_\sigma|h_\sigma|^2
                          -2\sum_{\sigma=\pm} S_\sigma\cdot h_\sigma.
\]
If $b=0$ the assertion holds. Otherwise,
\[
 A_+b^2\le2\sum_{\sigma=\pm} S_\sigma\cdot h_\sigma
       \le2b(|S_+|+\kappa|S_-|),
\]
and division by $A_+b$ proves \eqref{ASWT15momentbound}. This argument uses only minimality.
Also, directly from the definition of the defect,
\begin{equation}\label{ASWT15defectmoment}
 \mathcal D_D\le\sum_{\sigma=\pm}\frac1{q_\sigma}
        \bigl(|S_\sigma|+A_\sigma|\nu_\sigma-a_\sigma e|\bigr).
\end{equation}
For reference the exact boundary identity on a Lipschitz cube is
\[
 P_\sigma=\frac{\sigma}{2}\int_{\partial D}g_\sigma^2\eta\,dS.
\]
Indeed $\nabla(g_\sigma^2)=2\sigma g_\sigma\nabla v$ almost
everywhere, and the divergence formula applied componentwise to
the Lipschitz function $g_\sigma^2$ proves the identity. Its lateral
faces and its value traces cannot be replaced by derivative data
on the two horizontal interior planes without another estimate.\end{proof}

\paragraph{Sequences of cubes inside the ball.}
For a sequence of the preceding parameters, write
\begin{equation}\label{rkkappadeltak}
 h_k\coloneqq 2C_0d_k/U_{2,k},\quad r_k\coloneqq 3h_k,\quad H_k\coloneqq 2h_k,
 \qquad v_k(z)\coloneqq u_k(y_k+r_kz)/r_k.
\end{equation}
The fitting domain is always $D=Q_{2/3}$, with ambient
cube $Q_1$ and horizontal patches $Q'_{5/6}$ at heights $\pm2/3$.
We minimize on $D$ itself, since restricting the domain can change the
minimizing gradients.

\begin{lemma}\label{ASWT15cubeplanes}

For a sequence as in Proposition \ref{ASWrefittedcenter},
let $d_k\searrow0$, $y_k\in e^\perp$,
$r_k=6C_0d_k/U_{2,k}$, and $y_k+r_k\overline Q_1\subset B_{3/4}$.
Then $v_k(z)=u_k(y_k+r_kz)/r_k$ converges along a subsequence to a profile in $\TP$ on $Q_1$. Both limiting phases are present
on the respective caps $\{\sigma z_n>1/6\}\cap Q_1$.
The convergence is locally uniform and strong in $W^{1,2}$.

\end{lemma}
\begin{proof}
Lemma \ref{ASWbulkbuffer} places all zeros on the vertical fiber
through $y_k$ between heights $-b_k^*$ and $b_k^*$, where
$b_k^*=C_0d_k/U_{2,k}=r_k/6$, and supplies opposite signs above
and below this interval. Let $t_k$ be its largest zero in that
interval. Then $z_k=y_k+t_ke$ belongs to $\Gamma_{u_k}^+$:
continuity gives a zero at $t_k$, and the segment immediately
above its largest zero is positive. Thus $|z_k-y_k|\le r_k/6$.

Write the fixed refitting transformation, allowing its rotation, as
$T_k(x)=x_k^0+s_0O_kx$, with $s_0=1/2048$ and
$u_k(x)=\widehat u_k(T_k(x))/s_0$. Its original tolerance is
$\delta_k=s_0^{(n+1)/2}d_k\to0$. The original minimizers
$\widehat u_k$ have the fixed norm bound and specified two-phase point
required by Proposition \ref{ASWalldeltascales}. The points
$\widehat z_k=T_k(z_k)$ lie in the original $B_{2\rho}$,
hence in $B_{1/2}$. Put $K\coloneqq 4\sqrt n$ and
$R_k=Ks_0r_k$. Since $U_{2,k}\ge c>0$, one has $r_k\to0$ and
$R_k<1/8$ for large $k$. Apply that proposition at
$\widehat z_k$ and radius $R_k$, rotating coordinates by $O_k$.
It gives a planar profile $p_k$ with bounded slopes through the chosen point of the positive phase boundary with error at most $\eta_A(\delta_k)$
on $B_2$ in both uniform values and gradient $L^2$.

In the present coordinates the comparison is
\[
 \widetilde p_k(z)=Kp_k((z-(t_k/r_k)e)/K).
\]
The argument of $p_k$ stays in $B_2$ on a fixed neighborhood
of $\overline Q_1$. On that fixed neighborhood $\mathcal O\supset\overline Q_1$,
\[
 \begin{gathered}
 \|v_k-\widetilde p_k\|_{L^\infty(\mathcal O)}
       \le K\eta_A(\delta_k)\longrightarrow0,\\
 \|\nabla v_k-\nabla\widetilde p_k\|_{L^2(\mathcal O)}
       \le K^{n/2}\eta_A(\delta_k)\longrightarrow0.
 \end{gathered}
\]
The selected interface translations are bounded by $1/6$, directions are
compact and slopes bounded. Along a subsequence the profiles converge locally to an element of
$\TP$. At this stage the opposite plane could move to infinity. Their gradients converge
off the null limiting hyperplanes and hence strongly in $L^2$ by
dominated convergence.
The signs on the two caps exclude this possibility. On each small ball
compactly inside the positive cap, $u_k(y_k+r_k\,\cdot)$ is
strictly positive. If the limiting positive part vanished on
such a ball, uniform convergence and the nondegeneracy estimate
\eqref{ASWclearing}, applied to the rescaled minimizers, would
make that part identically zero on a smaller ball for large $k$,
a contradiction. The negative cap is treated by applying the same estimate to the negative part. A planar interface cannot
cross an open cap without introducing an open region on which the corresponding phase vanishes. Both limiting caps are therefore strictly in their own
phases. This gives planar compactness with both phases, with no error rate
relative to the later normalization $L_k$.\end{proof}

\begin{lemma}\label{ASWT15capcompactness}

Use the sequence of parameters and cubes just defined,
with $d_k>0$.
Suppose the admissible gradients minimizing $J$ on $D$ satisfy $b_k/d_k\to\infty$, where
$b_k=|\nu_{+,k}-a_{+,k}e|$, and
\begin{equation}\label{ASWT15smalltraces}
 \sum_{\sigma=\pm}\bigl(
 \|\tau_{H_k}^\sigma(y_k+r_k\,\cdot)\|_{L^1(Q'_{5/6})}
 +\|\gamma_{H_k}^\sigma(y_k+r_k\,\cdot)\|_{L^1(Q'_{5/6})}
                  \bigr)=o(b_k).
\end{equation}
Then, after subsequences, both minimizing slopes are positive,
$b_k\to0$, $\nu_{\pm,k}\to a_{\pm,0}e$ and the planar limit
has signed gradients $a_{\pm,0}e$. Put $L_k\coloneqq b_k+d_k$ and
\begin{equation}\label{eq:normalized-cube-residual}
 W_{\pm,k}(z)=
 \frac{u_k(y_k+r_kz)-\nu_{\pm,k}\cdot(y_k+r_kz)-B_{\pm,k}}
      {r_kL_k},
 \qquad Z_{\pm,k}=\nabla W_{\pm,k}.
\end{equation}
The intercepts $B_{\pm,k}$ may be arbitrary and finite.
There are vectors $\ell_\pm$ such that
\begin{equation}\label{ASWT15interiorlimit}
 Z_{\sigma,k}\longrightarrow\ell_\sigma
 \quad\hbox{locally uniformly in }
                 Q_{5/6}\cap\{\sigma v_0>0\},
 \qquad |\ell_+|=1,
\end{equation}
and
\[
 \ell_\pm=\lim_k
       \frac{a_{\pm,k}e-\nu_{\pm,k}}{L_k},
 \qquad \ell_-=B_0\ell_+,
 \qquad
 B_0=\frac{a_{-,0}}{a_{+,0}}P_e+
                 \frac{a_{+,0}}{a_{-,0}}e\otimes e.
\]
The convergence asserted here is local in the limiting phases;
Corollary~\ref{ASWT15aNCclosed} gives the weighted moment conclusion.
\end{lemma}
\begin{proof}
First bound the fits on $D$. With $A_\sigma=\int_D v_k^\sigma$,
comparison with the gradients $a_\pm e$ chosen on the ball and the gradient bound give
\[
 \sum_{\sigma=\pm} A_\sigma|\nu_{\sigma,k}|^2
 \le 2J(\nu_{+,k},\nu_{-,k})+2\int_D |v_k||\nabla v_k|^2
 \le C\sum_{\sigma=\pm} A_\sigma .
\]
The caps give positive total mass. When both slopes are positive their ratio is bounded. If one vanishes
the other is fixed.
Thus $b_k$ is bounded, so $b_k/d_k\to\infty$ forces $d_k\to0$.
Pass to a decreasing subsequence and apply Lemma~\ref{ASWT15cubeplanes}.
Now \eqref{ASWT15smalltraces} gives unscaled trace convergence to zero.
On neighborhoods of the two
cap slices the planar limit has a fixed strict sign. Uniform
convergence and the Poisson formula give convergence of all
interior derivatives there. It follows that its two signed gradients
are the limits of $a_{\sigma,k}e$.

The masses and first and quadratic gradient moments converge on $D$:
use derivative convergence on the compact set
$\overline D\cap\{|v_0|\ge\epsilon\}$, and on its complement use
\[
 g_{\sigma,k}\le2\epsilon,\qquad
 \int_{D\cap\{|v_0|\le\epsilon\}}
       g_{\sigma,k}(1+|\nabla v_k|+|\nabla v_k|^2)\le C\epsilon.
\]
First let $k\to\infty$, then $\epsilon\searrow0$. Expanding the
objectives gives uniform convergence on bounded parameter sets,
without division by $L_k$. Comparison with
$(a_{+,k}e,a_{-,k}e)$ gives limiting minimum zero. Positive mass
in each cap forces every limiting zero-cost pair to be exactly
$(a_{+,0}e,a_{-,0}e)$. One-phase pairs have strictly positive cost
on the omitted positive-mass phase and are excluded for large $k$.
Thus $b_k\to0$. The estimate comparing the two gradient differences in
Lemma~\ref{ASWT14upper} gives, after extraction,
\[
 \frac{a_{\sigma,k}e-\nu_{\sigma,k}}{L_k}\longrightarrow\ell_\sigma,
 \qquad
 |\ell_+|=\lim_k\frac{b_k}{b_k+d_k}=1.
\]

The exact slice derivatives are
\begin{equation}\label{wjequations}
 \begin{split}
 \partial_eW_{\sigma,k}(z'+\sigma(2/3)e)
   &=\frac{\gamma_{H_k}^\sigma(y_k+r_kz')}{L_k}
          +\frac{a_{\sigma,k}-\nu_{\sigma,k}\cdot e}{L_k},\\
 \nabla'W_{\sigma,k}(z'+\sigma(2/3)e)
   &=\frac{\tau_{H_k}^\sigma(y_k+r_kz')}{L_k}
                         -\frac{P_e\nu_{\sigma,k}}{L_k}.
 \end{split}
\end{equation}
Both errors tend to zero in $L^1$ on the stated slice patch.
The same normalization $L_k$ and both fitted vector components
appear in the two identities.

By Lemma \ref{ASWT14upper},
$F_{\sigma,k}=G-\partial_eW_{\sigma,k}\ge0$ is harmonic on its phase,
and \eqref{wjequations} bounds its integral on a fixed horizontal patch.
Choose compact interior boxes reaching that patch and containing
the compact sets to be estimated. For large $k$ they lie in the
corresponding phase. The Poisson kernel
\[
 P_R(x,\zeta)=\frac{R^2-|x|^2}
                    {|\mathbb S^{n-1}|R|x-\zeta|^n}
\]
has bounded ratios for $|x|\le R/2$, $|\zeta|=R$. Thus a slice
average bounds $F_{\sigma,k}$ at an interior pole, and a finite
Harnack chain bounds it on each box. All balls stay a fixed distance
from the limiting plane and the ambient cube boundary. Hence
$\partial_eW_{\sigma,k}$ is uniformly bounded there.

Subtract each phase's mean on a fixed horizontal cube in its cap
patch. Integrating coordinate segments and averaging endpoints gives
the $L^1$ Poincar\'e bound by the tangential derivatives in
\eqref{wjequations}. Vertical integration then bounds the $L^1$
norm on each fixed box.
For a ball $B_R$ inside such a box, coarea chooses a radius in
$(R/2,3R/4)$ whose boundary $L^1$ norm is at most
$4R^{-1}\|W\|_{L^1(B_R)}$. Differentiating its Poisson kernel
then gives
\[
 \sup_{B_{R/4}}|\nabla^jW|
       \le C_{n,j}R^{-n-j}\|W\|_{L^1(B_R)}.
\]
Diagonal extraction on a countable exhaustion gives smooth local
harmonic limits modulo these constants. For $n=1$ the affine phase
functions are controlled directly by their slice derivatives.

Subtract the affine limit with gradient $\ell_\sigma$ and its value
on the horizontal patch. The resulting harmonic function satisfies
\[
 h=\partial_eh=0,\qquad
 \partial_e^{j+2}h=-\Delta'\partial_e^jh
\]
there, so every derivative vanishes. The convergent interior Poisson
expansion gives $h=0$ near the patch; overlapping balls propagate
this identity through the connected limiting half-phase. This
proves the constant-gradient limit on all required compact subsets
of $D$, without connectedness of the approximating phases.

Finally use the smooth map $F$ from Lemma~\ref{ASWT15KKT}.
Both $a_{-,k}e=F(a_{+,k}e)$ and
$\nu_{-,k}=F(\nu_{+,k})$. Their arguments tend to the same nonzero vector, and Taylor's formula
gives
\[
 \frac{a_{-,k}e-\nu_{-,k}}{L_k}
 =DF(a_{+,0}e)\frac{a_{+,k}e-\nu_{+,k}}{L_k}+o(1)
 \longrightarrow B_0\ell_+.
\]
Thus $\ell_-=B_0\ell_+$.\end{proof}

For the part of a phase lying below a reference plane we will
need a weak type estimate for the Poisson extension. We use the
selection argument of the covering theorem
\cite[Theorem~2.1]{MattilaGMT}, keeping track also of the height
of each cylinder above a selected ball.

\begin{lemma}\label{ASWT15aweakPoisson}

Let $n\ge2$, $f\ge0$ belong to $L^1(\mathbb R^{n-1})$, and let
\[
 P_t f(x')=c_n\int_{\mathbb R^{n-1}}
       \frac{t f(y')}{(|x'-y'|^2+t^2)^{n/2}}\,dy',\qquad t>0,
\]
where $c_n$ makes the kernel have integral one. For every $\alpha>0$,
\begin{equation}\label{ASWT15aweakbound}
 \bigl|\{(x',t):t>0,\ P_t f(x')/t>\alpha\}\bigr|
             \le \frac{C_n}{\alpha}\|f\|_{L^1}.
\end{equation}
Here the measure on the left is $n$-dimensional volume, not
$(n-1)$-dimensional measure on a fixed slice.
\end{lemma}
\begin{proof}
Put $\mu\coloneqq f\,dx'$. Splitting into $|x'-y'|<t$ and the successive
annuli of radii $2^jt$ gives
\[
 P_t f(x')/t\le C_n\sum_{j=0}^\infty
       \frac{\mu(B'_{2^jt}(x'))}{(2^jt)^n}.
\]
For fixed $j$ and $\beta>0$, consider the balls $B'_r(x')$ with
$\mu(B'_r(x'))>\beta r^n$. Their radii are bounded by
$(\mu(\mathbb R^{n-1})/\beta)^{1/n}$.
Choose disjoint $B'_{r_i}(x_i')$ successively with radius greater
than half the remaining supremum, discarding intersecting balls.
A ball discarded by $B'_{r_i}(x_i')$ has radius at most $2r_i$
and center in $B'_{3r_i}(x_i')$. No positive-radius ball remains:
for every $r_*>0$, disjointness and
$\mu(B'_{r_i})>\beta r_*^n$ bound the number of selected balls
with $r_i\ge r_*$ by $\mu(\mathbb R^{n-1})/(\beta r_*^n)$. Thus the set
\[
 \left\{(x',t):
  \mu(B'_{2^jt}(x'))>\beta(2^jt)^n\right\}
\]
is covered by the cylinders
$B'_{3r_i}(x_i')\times(0,2^{1-j}r_i)$.
Their total volume is at most
\[
 C_n2^{-j}\sum_i r_i^n
       \le C_n2^{-j}\beta^{-1}\sum_i\mu(B'_{r_i}(x_i'))
       \le C_n2^{-j}\beta^{-1}\|f\|_{L^1}.
\]
The greedy selection can first be made on radius classes and
then exhausted; the same bounds hold for the countable union.
Choose $c>0$ with $c\sum_{j\ge0}2^{-j/2}<1/C_n$. Then
\[
 \{P_tf/t>\alpha\}
 \subset\bigcup_{j\ge0}
 \left\{\frac{\mu(B'_{2^jt}(x'))}{(2^jt)^n}
                        >c\alpha2^{-j/2}\right\},
\]
so the cylinder estimate gives
\[
 |\{P_tf/t>\alpha\}|
 \le\frac{C_n}{c\alpha}\|f\|_1
                 \sum_{j\ge0}2^{-j/2}
 \le\frac{C_n}{\alpha}\|f\|_1.
\]
This proves \eqref{ASWT15aweakbound}.\end{proof}

\begin{lemma}\label{ASWT15acaptrace}

Let $n\ge2$. We use the following two estimates on smaller disks and cylinders.

\textup{(i)} If $h\ge0$ is harmonic in an upper half-ball of
radius $R$, continuous on its flat base, then the integral of
its base trace on a sufficiently small concentric disk is
bounded by $C h(p)$, where $p$ is a fixed point above that
disk. Constants depend on $n,R$ and the chosen disk, not on $h$.

\textup{(ii)} Let $0<s<R$, $T>0$ be fixed, and write
$\mathcal C\coloneqq Q'_R\times(0,T)$, with $t$ measuring distance
\emph{below} a horizontal plane. Let $g\in C(\overline{\mathcal C})$
be subharmonic in $\mathcal C$, with $0\le g\le M\eta$,
$g(\cdot,T)=0$ and $\{g>0\}\cap\mathcal C\subset\{0<t<\eta\}$.
For each $x=(x',t)\in\mathcal C$ with $x'\in Q'_s$, $g(x)>0$
and $B_{t/2}(x)\Subset\mathcal C$, suppose
\[
 \sup_{B_{t/2}(x)}g\ge c_*t/2,
\]
with fixed $c_*>0$. For sufficiently small $\eta$, depending
only on the displayed fixed data,
\begin{equation}\label{ASWT15asubplanevolume}
 |\{g>0\}\cap(Q'_s\times(0,T))|
       \le C\int_{Q'_R}g(x',0)\,dx'.
\end{equation}
For the minimizers here the supremum hypothesis follows by
contraposition from \eqref{ASWclearing}, with
$c_*=\varepsilon_n\lambda_\pm$.
\end{lemma}
\begin{proof}
For (i), put the base at $t=0$, choose $r\ll R$, and take a
continuous cutoff $0\le\chi\le1$ supported in $B'_r$, equal
to one on $B'_{r/2}$. Let $f=\chi h(\cdot,0)$, extended by
zero. The Poisson formula above is harmonic for $t>0$; direct
differentiation verifies harmonicity and its unit-mass kernels
converge to continuous boundary data. On the hemisphere of
radius $R$ one has
\[
 P_t f(x')\le c_n t(R-r)^{-n}\|f\|_{L^1}.
\]
Consequently
$w=P_t f-c_n t(R-r)^{-n}\|f\|_{L^1}$ is nonpositive on that
hemisphere and has base trace $f\le h$. The maximum principle
gives $h\ge w$. At $p=(0,r)$,
\[
 P_r f(0)\ge c_n2^{-n/2}r^{1-n}\|f\|_{L^1}.
\]
Choose $r/R$ so small that
\[
 c_nr(R-r)^{-n}\le\tfrac12c_n2^{-n/2}r^{1-n}.
\]
Then $h(p)\ge c_n2^{-1-n/2}r^{1-n}\|f\|_1$, and hence
$\int_{B'_{r/2}}h(x',0)\le Ch(p)$.
A finite cover gives the corresponding bound on every compact subset of
the flat base, using half-balls whose curved boundaries lie in the
domain of harmonicity.

For (ii), extend $f=g(\cdot,0)|_{Q'_R}$ by zero and put
\[
 H(x',t)\coloneqq P_t\boldsymbol1_{\mathbb R^{n-1}\setminus Q'_R}(x').
\]
On each vertical side of $\mathcal C$, $H\ge1/2$: the exterior
contains the half-space beyond that side, and symmetry gives
Poisson mass $1/2$ to this half-space. The bottom data of $g$
are zero. On the top consider the combined Poisson data,
$g(\cdot,0)$ in $Q'_R$ and $2M\eta$ outside. Near each
$y'\in\overline{Q'_R}$ these are at least
$g(y',0)-\varepsilon$ by continuity and the exterior bound.
As $(x',t)\to(y',0)$, the Poisson mass outside any fixed
neighborhood of $y'$ tends to zero, by integration of the kernel.
Thus the lower limit of the extension dominates $g(y',0)$,
including at the edges. The subharmonic maximum principle gives
\begin{equation}\label{ASWT15asidebarrier}
 g(x',t)\le P_t f(x')+2M\eta H(x',t)
                           \quad\hbox{in }\mathcal C.
\end{equation}
For $|x'|_\infty\le s+(R-s)/2$,
\[
 H(x',t)\le C_nt\int_{(R-s)/2}^\infty\rho^{-2}\,d\rho
                 \le C_{n,R-s}t.
\]
For $x=(x',t)\in\{g>0\}$ with $x'\in Q'_s$, one has
$t<\eta$. For $\eta<\min\{R-s,2T/3\}$, $B_{t/2}(x)$ is
compactly contained in the cylinder. The supremum hypothesis and \eqref{ASWT15asidebarrier}
give
\[
 c_*t/2\le\sup_{B_{t/2}(x)}g
                  \le C_nP_t f(x')+C M\eta t.
\]
The Poisson kernels at points of this ball have uniformly
bounded ratios to the kernel at its center, which proves
the second inequality. Choose $\eta$ independently of any later normalization so that
\[
 CM\eta\le c_*/4,\qquad
 \frac{P_tf(x')}{t}\ge\frac{c_*}{4C_n}.
\]
Lemma \ref{ASWT15aweakPoisson} with $\alpha=c_*/(8C_n)$ now gives
\eqref{ASWT15asubplanevolume}.\end{proof}

\begin{lemma}\label{ASWT15apositivegradient}

Let $D=Q_{2/3}$, let $g\ge0$ be uniformly bounded and Lipschitz
on $Q_{4/5}$, and write $E\coloneqq \{g>0\}$. Suppose $h\ge0$ is
harmonic on $E\cap Q_{4/5}$. If the zero set of $g$ in this
larger cube is nonempty, then
\begin{equation}\label{ASWT15apositivegradientbound}
 \int_{D\cap E}g|\nabla h|\le C\int_{D\cap E}h.
\end{equation}
The constant depends only on dimension, the fixed cube gap,
and the bounds for $g$. No trace of $h$ at the free boundary,
graph property, or optimal fit on a larger cube is required.
\end{lemma}
\begin{proof}
For $x\in D\cap E$ let $\delta(x)$ be its distance to the
zero set in $\overline Q_{4/5}$, and put
$r(x)\coloneqq \min\{\delta(x)/8,r_0\}$, with a fixed sufficiently
small $r_0$, for example $r_0=1/1000$.
Lipschitz continuity extends $g$ continuously to the closed
outer cube. By the choice of $r_0$, $B_{4r(x)}(x)$ is in the
harmonic region and in the larger cube. Lipschitz continuity at a nearest zero and the uniform bound give
\[
 g(x)\le
 \begin{cases}
 M\delta(x)=8Mr(x),&r(x)=\delta(x)/8,\\
 (\|g\|_\infty/r_0)r(x),&r(x)=r_0.
 \end{cases}
\]

Differentiating the ball Poisson formula and using its bounded
kernel ratios for a nonnegative harmonic function yields
\[
 |\nabla h(x)|\le C r(x)^{-1}h(y)
                            \quad(y\in B_{r(x)}(x)).
\]
The intersection $D\cap B_{r(x)}(x)$ has volume at least
$c_n r(x)^n$, including when $x$ approaches a face or corner.
Averaging only over this intersection gives
\[
 g(x)|\nabla h(x)|\le C r(x)^{-n}
              \int_{D\cap B_{r(x)}(x)}h(y)\,dy.
\]
Since distance to a closed set is $1$-Lipschitz,
\[
 \begin{aligned}
 |x-y|<r(x)&\quad\Longrightarrow\quad
 |r(y)-r(x)|\le|x-y|/8<r(x)/8\\
 &\quad\Longrightarrow\quad
 \tfrac78r(x)<r(y)<\tfrac98r(x).
 \end{aligned}
\]
In particular $x\in B_{(8/7)r(y)}(y)$. Tonelli's theorem consequently gives
\[
 \int_{\{x\in D:\ |x-y|<r(x)\}}r(x)^{-n}\,dx\le C_n.
\]
Integrating the preceding gradient bound proves
\eqref{ASWT15apositivegradientbound}. Positivity of $h$ on
the larger phase justifies the Harnack comparison across an
artificial cube face; the integral on the right is still taken on the smaller cube.\end{proof}

\begin{proposition}\label{ASWT15atraceresidual}

Use the parameters and cubes of Lemma
\ref{ASWT15cubeplanes}, with $d>0$, $r=6C_0d/U_2$ and
$v(z)=u(y+rz)/r$. Rotate so that $e=e_n$, put
$D\coloneqq Q_{2/3}$ and $g_\pm=v^\pm$, and define
\begin{equation}\label{ASWT15acaperror}
 \begin{split}
 T(v)\coloneqq d+\sum_{\sigma=\pm}\int_{Q'_{5/6}}
   \big(&|P_e\nabla v(z'+\sigma(2/3)e)|\\
        &+|\partial_ev(z'+\sigma(2/3)e)-a_\sigma|\big)\,dz'.
 \end{split}
\end{equation}
Then a constant depending only on the fixed bounded local class
and the positive weights satisfies
\begin{equation}\label{ASWT15atraceresidualbound}
 \begin{split}
 \sum_{\sigma=\pm}\bigg(&\int_{D\cap\{\sigma v>0\}}
                         |\partial_ev-a_\sigma|\\
                  &+\int_D g_\sigma|\nabla v-a_\sigma e|
                  \bigg)\le C T(v).
 \end{split}
\end{equation}
The weight $g_\sigma$ allows us to estimate the full gradient. Without
the weight we estimate its vertical component.
No minimizing pair on $D$ is needed for this proposition.
\end{proposition}
\begin{proof}
In dimension one a nonzero phase component with two interior
endpoints would be affine and zero at both endpoints, a contradiction.
The two caps therefore belong to the only positive and negative
intervals; each has the constant signed derivative measured on its
cap. The uniform bounds for $g_\sigma$ and the interval lengths
give \eqref{ASWT15atraceresidualbound} directly, with counting
measure for the data at the two heights. Suppose henceforth that $n\ge2$.

If the assertion fails, choose a sequence with left side $N_k$ such that
\[
 kT(v_k)<N_k\le C,\qquad
 0<d_k\le T(v_k)\le C/k\longrightarrow0.
\] Lemma \ref{ASWT15cubeplanes} supplies a planar limit
$v_0$ after extraction. The unscaled errors on the horizontal patches tend to zero.
Uniform convergence and interior harmonic estimates on the two
caps identify the signed limiting gradients as $a_{\sigma,0}e$.
Thus
\[
 v_0=a_{+,0}(z_n-c_{+,0})^+
       -a_{-,0}(z_n-c_{-,0})^-,\qquad
 -1/6\le c_{-,0}\le c_{+,0}\le1/6.
\]
Gradients converge on compact subsets of the nonzero phases;
by \eqref{ASWclearing}, each phase eventually vanishes on compact
subsets of the interior of the limiting zero strip. The remaining neighborhoods of the two boundary planes
have vanishing volume, with uniformly bounded unnormalized gradients.
Thus $N_k\to0$. Put $\epsilon_k\coloneqq N_k$.
Then
\begin{equation}\label{ASWT15afailuredata}
 \epsilon_k\searrow0\ \hbox{after extraction},\qquad
 d_k/\epsilon_k\to0,\qquad
 \frac{T(v_k)-d_k}{\epsilon_k}\to0.
\end{equation}

On each phase normalize by $\epsilon_k$, rather than the fitted-vector
discrepancy:
\[
 w_{\pm,k}=(v_k-a_{\pm,k}z_n-C_{\pm,k})/\epsilon_k,
\]
where $C_{\pm,k}$ makes its mean on a fixed horizontal patch zero.
For large $k$,
\[
 \partial_ew_{\pm,k}\le Cd_k/\epsilon_k\le1,\qquad
 1-\partial_ew_{\pm,k}\ge0,
 \qquad \Delta(1-\partial_ew_{\pm,k})=0.
\]
Its integral on the horizontal patch is bounded by \eqref{ASWT15afailuredata}. Apply the compactness argument in the proof of
Lemma \ref{ASWT15capcompactness}: Poisson kernel ratios and finite
interior chains bound $1-\partial_ew_{\pm,k}$ on boxes reaching
the patch; horizontal $L^1$ Poincar\'e and vertical integration bound the
mean-zero values there. Coarea and differentiated Poisson kernels give
\[
 \sup_{B_{R/4}}|\nabla^jw_{\sigma,k}|
       \le C_{n,j}R^{-n-j}\|w_{\sigma,k}\|_{L^1(B_R)}.
\]
These balls lie in the actual phase for large $k$. Subsequence limits
are smooth and harmonic. Their gradients on the horizontal patches vanish by
\eqref{ASWT15afailuredata}; after subtracting the constant value on the patch,
$\partial_e^{j+2}w=-\Delta'\partial_e^jw$ makes all derivatives zero
there. The interior Poisson expansion and overlapping balls give
zero throughout the connected limiting half-phase. Thus
\begin{equation}\label{ASWT15avanishinginterior}
 \frac{\nabla v_k-a_{\sigma,k}e}{\epsilon_k}\longrightarrow0
 \quad\hbox{locally uniformly in }
                   Q_{5/6}\cap\{\sigma v_0>0\}.
\end{equation}

We now treat the positive phase. Write $g_k\coloneqq v_k^+$,
$a_k=a_{+,k}$, and choose a fixed $C_*$ so that
$|\nabla v_k|\le a_k+C_*d_k$ in this phase. Set
\begin{equation}\label{ASWT15aauxplane}
 \begin{gathered}
 \widetilde a_k\coloneqq a_k+C_*d_k,\qquad H_0\coloneqq 4/5,\\
 c_k\coloneqq H_0-\frac{\min_{\overline Q'_{4/5}}g_k(x',H_0)}
                         {\widetilde a_k},\\
 h_k\coloneqq g_k-\widetilde a_k(z_n-c_k).
 \end{gathered}
\end{equation}
The zero extension $g_k$ is Lipschitz and has
$\partial_eg_k\le\widetilde a_k$ almost everywhere, including
off its phase. Integration down each whole vertical line gives
\begin{equation}\label{ASWT15apositiveaux}
 \begin{gathered}
 h_k\ge0\quad\hbox{on }Q'_{4/5}\times(-4/5,H_0),\\
 \{z_n>c_k\}\subset\{g_k>0\}
          \quad\hbox{in that cylinder}.
 \end{gathered}
\end{equation}
No connectedness of a vertical phase section was assumed in this
integration. Also $c_k\to c_{+,0}$.
By \eqref{ASWT15avanishinginterior},
\[
 \operatorname{osc}_{Q'_{4/5}\times\{H_0\}}g_k=o(\epsilon_k),
 \qquad \widetilde a_k-a_k=C_*d_k=o(\epsilon_k).
\]
Hence $h_k=o(\epsilon_k)$ on $Q'_{4/5}\times\{H_0\}$. At fixed positive
distance above $c_k$, within a compact inner horizontal patch,
\[
 h_k(x',t)=h_k(x',H_0)
       +\int_t^{H_0}(\widetilde a_k-\partial_eg_k)(x',s)\,ds
       =o(\epsilon_k).
\]
The segment stays a fixed distance inside the limiting positive phase. The auxiliary plane with slope $\widetilde a_k$ and height $c_k$ is used
only in this comparison.

Apply part (i) of Lemma \ref{ASWT15acaptrace} to $h_k$ on upper
half-balls based at $z_n=c_k$. It is nonnegative and harmonic
above that plane by \eqref{ASWT15apositiveaux}. Fixed small
half-balls cover $\overline Q'_{3/4}$, with their closures in
the larger cylinder; their fixed-height poles have value
$o(\epsilon_k)$ as just proved. Since the flat trace of $h_k$
is $g_k$, this gives
\begin{equation}\label{ASWT15asmallplanetrace}
 \int_{Q'_{3/4}}g_k(x',c_k)\,dx'=o(\epsilon_k).
\end{equation}

On compact sets strictly below $c_{+,0}$, uniform convergence and
\eqref{ASWclearing} on a finite covering by balls whose doubles stay in that region give $g_k=0$
for large $k$. A diagonal choice of decreasing distances, followed
by the Lipschitz bound at nearby zeros, gives $\eta_k\to0$ with
\[
 0\le g_k\le C\eta_k,\qquad
 \{g_k>0\}\subset\{c_k-\eta_k<z_n<c_k\}
\]
below the auxiliary plane in
$Q'_{3/4}\times(c_k-1/3,c_k)$. In particular its bottom is zero
for large $k$. Apply part (ii) of Lemma \ref{ASWT15acaptrace}, with
$R=3/4$, $s=2/3$, $T=1/3$, and the reflected vertical coordinate
$t=c_k-z_n$. The cylinder closure lies in $Q_1$. The Lipschitz
positive part is continuous there with its actual trace at $c_k$,
and is subharmonic in the interior. At a point where $g_k>0$, the contrapositive of \eqref{ASWclearing} on
the indicated interior ball gives the required growth. Equations
\eqref{ASWT15asmallplanetrace} and
\eqref{ASWT15asubplanevolume} yield
\begin{equation}\label{ASWT15asmallbelowvolume}
 |D\cap\{g_k>0\}\cap\{z_n<c_k\}|=o(\epsilon_k).
\end{equation}
There are no positive points further below that lower cylinder
inside $D$, by the same nondegeneracy estimate. The only absorption
in the side-boundary estimate requires $\eta_k$ sufficiently
small; it does not require $\eta_k=o(\epsilon_k)$.

Put $H\coloneqq 2/3$, $E_k=D\cap\{g_k>0\}$ and
$F_k=(\widetilde a_k-\partial_eg_k)/\epsilon_k\ge0$ on $E_k$.
The bottom slice of $D$ has $g_k=0$. Absolute continuity on
almost every vertical line, together with
$\nabla g_k=0$ almost everywhere on $\{g_k=0\}$, gives exactly
\begin{equation}\label{ASWT15averticalmass}
 \begin{split}
 \epsilon_k\int_{E_k}F_k
  &=\widetilde a_k|E_k|-\int_{Q'_H}g_k(x',H)\,dx'\\
  &=\widetilde a_k|E_k\cap\{z_n<c_k\}|
                       -\int_{Q'_H}h_k(x',H)\,dx'.
 \end{split}
\end{equation}
The entire part above $c_k$ is positive, which justifies the
second equality, even if extra intervals occur below it.
Since the last integral is nonnegative, \eqref{ASWT15asmallbelowvolume}
gives
\[
 0\le\int_{E_k}F_k
 \le\frac{\widetilde a_k}{\epsilon_k}
              |E_k\cap\{z_n<c_k\}|=o(1),
\]
and hence
\begin{equation}\label{ASWT15asmallnormal}
 \epsilon_k^{-1}\int_{E_k}|\partial_ev_k-a_k|\longrightarrow0.
\end{equation}

To control all gradient directions, define on $D$
\[
 q_k=\frac{g_k-\widetilde a_k(z_n-c_k)^+}{\epsilon_k}\ge0.
\]
At its top slice $q_k=h_k/\epsilon_k=o(1)$ uniformly, and
\[
 \partial_eq_k=-F_k\boldsymbol1_{E_k}
       +\frac{\widetilde a_k}{\epsilon_k}
                   \boldsymbol1_{E_k\cap\{z_n<c_k\}}
                     \quad\hbox{almost everywhere}.
\]
Thus
\[
 \|\partial_eq_k\|_{L^1(D)}
 \le\int_{E_k}F_k+
       \frac{\widetilde a_k}{\epsilon_k}
                    |E_k\cap\{z_n<c_k\}|\longrightarrow0,
\]
and integration on the full vertical lines gives
\[
 \int_{Q'_H}\sup_{-H<t<H}q_k(x',t)\,dx'
 \le\int_{Q'_H}q_k(x',H)\,dx'
       +\|\partial_eq_k\|_{L^1(D)}\longrightarrow0.
\]
On $E_k$,
$h_k/\epsilon_k=q_k+
 \widetilde a_k(c_k-z_n)^+/\epsilon_k$.
Consequently, by \eqref{ASWT15asmallbelowvolume},
\[
 0\le\int_{E_k}\frac{h_k}{\epsilon_k}
 \le\int_Dq_k+
       \frac C{\epsilon_k}|E_k\cap\{z_n<c_k\}|
 \longrightarrow0.
\]
The function $h_k$ is nonnegative and harmonic on the positive
phase in the larger cube. Lemma \ref{ASWT15apositivegradient}
now gives
\[
 \epsilon_k^{-1}\int_D g_k
                 |\nabla v_k-\widetilde a_ke|\longrightarrow0.
\]
Replacing the auxiliary slope by $a_k$ costs at most
$C d_k/\epsilon_k\to0$.

For the negative phase apply every preceding construction to
$\widehat g_k(x',s)=v_k^-(x',-s)$.
Its derivative in $s$ is the signed derivative $\partial_ev_k$
on the negative phase, its upper cap is the old lower cap,
and its zero lower cap is the old upper cap. Its reference
amplitude is $a_{-,k}$, and we apply \eqref{ASWclearing} with $\lambda_-$.
It is nonnegative, subharmonic, harmonic where positive and
has the same bounds required in the two lemmas. The resulting
normal integral is $|\partial_ev_k-a_{-,k}|$; the reflected
full-gradient norm is $|\nabla v_k-a_{-,k}e|$.
Thus both terms defining $N_k$, divided by $\epsilon_k$, tend
to zero for both signs. This contradicts
$N_k/\epsilon_k=1$ and proves the proposition.\end{proof}

\begin{corollary}\label{ASWT15alocalfit}

Under Proposition \ref{ASWT15atraceresidual}, let
$(\nu_+,\nu_-)$ minimize the same weighted gradient error on $D$ over all admissible
gradients, including its isolated one-phase pairs. Then
\begin{equation}\label{ASWT15alocalfitbound}
 \max_{\sigma=\pm}|\nu_\sigma-a_\sigma e|\le C T(v).
\end{equation}
In particular, with the weighted moments defined above,
\begin{equation}\label{ASWT15missingtrace}
 \frac{|S_+|+\kappa|S_-|}{A_+}\le C T(v).
\end{equation}
The same estimate with $L^p$ norms on the horizontal patches holds for every fixed
$p\ge1$, including the endpoint $p=1$.
\end{corollary}
\begin{proof}
Fix $x_\sigma=\sigma e/2$ and $\rho=1/48$, so
$B_{2\rho}(x_\sigma)\Subset D\cap\{\sigma z_n>1/6\}$. The contrapositive of \eqref{ASWclearing} gives
\[
 \sup_{B_\rho(x_\sigma)}g_\sigma>
                         \varepsilon_n\lambda_\sigma\rho.
\]
The uniform Lipschitz bound supplies a fixed-radius subball of
$B_{2\rho}(x_\sigma)$ with $g_\sigma\ge c>0$. Thus
\[
 0<c\le A_\sigma=\int_Dg_\sigma\le C.
\]

Put $S_\sigma\coloneqq \int_Dg_\sigma(\nabla v-a_\sigma e)$ and
$b_\sigma=\nu_\sigma-a_\sigma e$. The global pair
$(a_+e,a_-e)$ is an admissible comparison on this same fitting
domain. Expansion of the minimizing inequality gives
\[
 X^2\coloneqq \sum_{\sigma=\pm} A_\sigma|b_\sigma|^2
      \le2\sum_{\sigma=\pm} S_\sigma\cdot b_\sigma
      \le2X\left(\sum_{\sigma=\pm}|S_\sigma|^2/A_\sigma\right)^{1/2}.
\]
For $X>0$, divide by $X$ and use the mass bounds and
\eqref{ASWT15atraceresidualbound}:
\[
 \max_{\sigma=\pm}|b_\sigma|
 \le C X\le C\sum_{\sigma=\pm}|S_\sigma|
 \le C T(v).
\]
For $X=0$ this is immediate. The comparison uses no stationarity
at the minimum.
The argument therefore also covers isolated candidates; when
$T(v)$ is sufficiently small, their zero coordinate is excluded
by $a_\sigma\ge\sqrt2\lambda_\sigma>0$ and the displayed estimate.
The weighted term in \eqref{ASWT15atraceresidualbound} bounds
$|S_+|+\kappa|S_-|$, and $A_+\ge c$ proves
\eqref{ASWT15missingtrace}. Finally H\"older's inequality on
the fixed patch gives
$\|f\|_{L^1(Q'_{5/6})}\le
 |Q'_{5/6}|^{1-1/p}\|f\|_{L^p(Q'_{5/6})}$.
Thus the estimate for $p=1$ implies all the others.\end{proof}

\begin{lemma}\label{ASWT15momentlimit}

Under the hypotheses and conclusions of Lemma
\ref{ASWT15capcompactness}, suppose
\begin{equation}\label{ASWT15NC}
 \lim_{\epsilon\searrow0}\limsup_{k\to\infty}
 \sum_{\sigma=\pm}\int_{D\cap\{|v_0|\le\epsilon\}}
                   g_{\sigma,k}|Z_{\sigma,k}|=0.
\end{equation}
Then
\begin{equation}\label{StrongInUkPlusAll}
 g_{\pm,k}Z_{\pm,k}\longrightarrow
       v_0^\pm\ell_\pm\quad\hbox{strongly in }L^1(D)
                         .
\end{equation}

\end{lemma}
\begin{proof}
On $\overline D\cap\{|v_0|>\epsilon\}$, use a slightly smaller
positive threshold and compact containment in $Q_1$. The preceding
interior convergence and uniform convergence of $v_k$ make the
products converge uniformly on each corresponding sign region.
The wrong-sign weight is zero for large $k$ there. Therefore
\[
 \begin{aligned}
 \limsup_k\sum_{\sigma=\pm}
       \|g_{\sigma,k}Z_{\sigma,k}-v_0^\sigma\ell_\sigma\|_{L^1(D)}
 &\le\limsup_k\sum_{\sigma=\pm}
       \int_{D\cap\{|v_0|\le\epsilon\}}g_{\sigma,k}|Z_{\sigma,k}|\\
 &\quad+\epsilon|D|(|\ell_+|+|\ell_-|).
 \end{aligned}
\]
Let $\epsilon\searrow0$ and use \eqref{ASWT15NC}. This proves
\eqref{StrongInUkPlusAll}.
For the associated vector moments, put
\[
 \begin{gathered}
 A_{\sigma,0}\coloneqq \int_Dv_0^\sigma>0,\qquad
 E_{\sigma,k}\coloneqq \int_Dg_{\sigma,k}Z_{\sigma,k},\\
 B_0\coloneqq \frac{a_{-,0}}{a_{+,0}}P_e+
             \frac{a_{+,0}}{a_{-,0}}e\otimes e.
 \end{gathered}
\]
The fitted matrices $B_k$ in \eqref{ASWT15Jacobian} converge
to $B_0$. The full-vector passage and $\ell_-=B_0\ell_+$
therefore give $E_{+,k}+B_kE_{-,k}\to M_0$, where
\begin{equation}\label{OrthInLim}
 M_0=(A_{+,0}I+A_{-,0}B_0^2)\ell_+.
\end{equation}
Both phase masses are positive by the cap condition. The matrix
in parentheses is positive definite because $B_0$ is symmetric
positive definite.
\end{proof}

\begin{corollary}\label{ASWT15aNCclosed}\label{ASWT15conditionalcontradiction}

Under the contradiction hypotheses of Lemma~\ref{ASWT15capcompactness},
\eqref{ASWT15NC} and the full-vector convergence
\eqref{StrongInUkPlusAll} hold. Consequently no such failure
sequence exists.
\end{corollary}
\begin{proof}
Write $b_k\coloneqq |\nu_{+,k}-a_{+,k}e|$, $L_k=b_k+d_k$.
The assumptions $b_k/d_k\to\infty$ and \eqref{ASWT15smalltraces} give $T(v_k)=o(L_k)$.
Consequently \eqref{ASWT15atraceresidualbound} gives
\[
 \sum_{\sigma=\pm}\int_Dg_{\sigma,k}
       \left|\frac{\nabla v_k-a_{\sigma,k}e}{L_k}\right|
                          \longrightarrow0.
\]
Set $\ell_{\sigma,k}\coloneqq (a_{\sigma,k}e-\nu_{\sigma,k})/L_k$.
These vectors are bounded and converge to $\ell_\sigma$
along the selected subsequence. The exact identity
\[
 g_{\sigma,k}Z_{\sigma,k}
 =g_{\sigma,k}\frac{\nabla v_k-a_{\sigma,k}e}{L_k}
                         +g_{\sigma,k}\ell_{\sigma,k}
\]
and uniform convergence $g_{\sigma,k}\to v_0^\sigma$ prove
strong $L^1(D)$ convergence of the full vectors.
On $\{|v_0|\le\epsilon\}$ the second term has integral at
most $C|D|(\epsilon+o(1))$, while the first has total norm
tending to zero. Taking the upper limit in $k$ and then
$\epsilon\searrow0$ proves \eqref{ASWT15NC}.
This does not divide by an angle between directions.
Finally Corollary~\ref{ASWT15alocalfit} applies to these actual
minima on $D$ and gives $b_k\le CT(v_k)$. Division by $L_k$
yields
\[
 \frac{b_k}{L_k}\le C\frac{T(v_k)}{L_k}\longrightarrow0,
\]
whereas $b_k/d_k\to\infty$ implies $b_k/L_k\to1$.
This contradiction proves that no such failure sequence exists.
\end{proof}

Returning to the cube of scale $r$ centered at $y$, we obtain
\[
 T(v)=d+r^{-(n-1)}\sum_{\sigma=\pm}
 \int_{y+rQ'_{5/6}}(|\tau_H^\sigma|+|\gamma_H^\sigma|)
       \,d\mathcal H^{n-1},\qquad H=2r/3.
\]
The unweighted normal integral in
\eqref{ASWT15atraceresidualbound} acquires factor $r^n$ on the
physical cube; the weighted full-gradient integral acquires
factor $r^{n+1}$. The comparison planes in
\eqref{ASWT15aauxplane} are auxiliary barriers and leave the minimizing parameters unchanged.

\begin{lemma}\label{MonformulaEst}

Let $D$ be a bounded measurable set, $E_\sigma=D\cap\{\sigma v>0\}$,
$p=\nabla v$, and $|p|\le A_\pm=a_\pm+\epsilon_\pm$
on $E_\pm$, where $a_\pm,\epsilon_\pm\ge0$.
Fix unit vectors $e,f$, vectors $\nu_\pm=q_\pm f$
with $q_\pm\ge0$, and $L>0$. For any finite intercepts,
let $\nabla W_\pm=(p-\nu_\pm)/L$ on $E_\pm$ and
write $D_fW_\pm\coloneqq f\cdot\nabla W_\pm$. Put
\begin{equation}\label{eq:cube-directional-integral}
 M_D\coloneqq \sum_{\sigma=\pm}
           \|D_fW_\sigma\|_{L^1(E_\sigma)}.
\end{equation}
Then
\begin{equation}\label{eq:cube-residual-energy}
 \begin{split}
 \sum_{\sigma=\pm}\int_{E_\sigma}|\nabla W_\sigma|^2
 \le{}&\frac{2}{L^2}\sum_{\sigma=\pm}
 A_\sigma(\epsilon_\sigma+|a_\sigma-q_\sigma|)|E_\sigma|\\
 &+\frac{2}{L}\sum_{\sigma=\pm} q_\sigma
                       \|D_fW_\sigma\|_{L^1(E_\sigma)}.
 \end{split}
\end{equation}
In particular, if $A_\pm,q_\pm\le KU_2$ and
$\epsilon_\pm+|a_\pm-q_\pm|\le KL$, then
\[
 \sum_{\sigma=\pm}\int_{E_\sigma}|\nabla W_\sigma|^2
                 \le C_K\frac{U_2}{L}(|D|+M_D).
\]
All hypotheses and norms refer to the same $D$.
\end{lemma}
\begin{proof}
For each sign the identity $p=\nu_\pm+L\nabla W_\pm$
gives
\[
 L^2|\nabla W_\pm|^2
       =|p|^2-q_\pm^2-2Lq_\pm D_fW_\pm.
\]
The potentially signed difference of squares is bounded by
\[
 A_\pm^2-q_\pm^2
 \le (A_\pm^2-q_\pm^2)^+
 \le 2A_\pm(A_\pm-q_\pm)^+
 \le 2A_\pm(\epsilon_\pm+|a_\pm-q_\pm|).
\]
Integrate, bound the last signed integral by its absolute
integral, divide by $L^2$, and add the two signs. This proves
\eqref{eq:cube-residual-energy}. The stated size assumptions prove its last
consequence. There is no integration by parts and no omitted
boundary term. The argument includes $q_\pm=0$ and an
empty phase; its cross term then vanishes. It does not define
$D_{\nu_+}$ when $\nu_+=0$, or infer an unweighted mean-zero
condition from a weighted minimum.\end{proof}

\begin{proposition}\label{ASWT16actualenergy}

Use the refitted slopes and translations on the cubes of
Proposition~\ref{ASWT15atraceresidual}, under the same boundedness
assumptions. In particular, $d>0$, $d\le U_2$,
$r=6C_0d/U_2$, $y\in e^\perp$,
$y+r\overline Q_1\subset B_{3/4}$, $v(z)=u(y+rz)/r$,
and $D=Q_{2/3}$. Let $(\nu_+,\nu_-)$ minimize $J$ on $D$ over all admissible gradients, including the two
one-phase choices.
For all sufficiently small original tolerances, every such
minimizer has two positive slopes. With
$b=\max_{\sigma=\pm}|\nu_\sigma-a_\sigma e|$ and $T=T(v)$
as in \eqref{ASWT15acaperror}, one has
\begin{equation}\label{ASWT16rawenergy}
 \begin{split}
 G&\coloneqq \sum_{\sigma=\pm}\int_{D\cap\{\sigma v>0\}}
                     |\nabla v-a_\sigma e|^2\le CU_2T,\\
 F&\coloneqq \sum_{\sigma=\pm}\int_{D\cap\{\sigma v>0\}}
                     |\nabla v-\nu_\sigma|^2\le CU_2T.
 \end{split}
\end{equation}
The constants and smallness threshold depend on the fixed
bounded class and positive weights. They are uniform as an
opening appears or disappears and at critical amplitudes.
\end{proposition}
\begin{proof}
The cap mass argument in Corollary \ref{ASWT15alocalfit}
gives $\int_Dv^\sigma\ge c>0$. Its comparison inequality
gives $b\le CT$, while the gradient and reference-slope
bounds on the ambient cube give $T\le CU_2$. Thus all fitted
vectors stay in a compact set. Suppose there is a sequence of such cubes with tolerances tending to
zero and one minimizing slope equal to zero on each cube. Lemma \ref{ASWT15cubeplanes} supplies,
after subsequences, a planar limit $v_0\in\TP$, locally
uniformly and strongly in $W^{1,2}(Q_1)$. Both limiting
phases contain their caps and have positive mass on $D$.
The isolated minimizing pairs have a convergent subsequence.

For bounded pairs the objective
$\sum_{\sigma=\pm}\int_Dv^\sigma|\nabla v-\nu_\sigma|^2$
converges uniformly with respect to the pair: expand the
square, use uniform convergence of the weights on $\overline D$,
strong gradient $L^2$ convergence there, and uniform boundedness
of the gradients. The two gradients of $v_0$ are admissible and give zero limiting error. Comparison with that fixed pair forces the limit
of the isolated minima also to have zero objective. On the
phase whose fitted vector is zero its contribution is instead
$|\nabla v_0|^2\int_Dv_0^\sigma>0$. This proves that both minimizing slopes are positive once the tolerance
is sufficiently small. No identification of
the limiting direction with $e$ or smallness of $T/d$ was used.

\par For the energy estimates, 
Lemma \ref{lem:interior-phase-gradient-bound} gives
$|\nabla v|\le a_\sigma+Cd$ on each actual phase. Hence
\[
 \begin{split}
 |\nabla v-a_\sigma e|^2
 &=|\nabla v|^2-a_\sigma^2
                -2a_\sigma(\partial_ev-a_\sigma)\\
 &\le 2Ca_\sigma d+C^2d^2
                +2a_\sigma|\partial_ev-a_\sigma|.
 \end{split}
\]
Using \eqref{ASWT15atraceresidualbound}, $a_\sigma\le CU_2$,
$d\le U_2$ and $T\ge d$,
\[
 \begin{gathered}
 G\le CU_2d+CU_2T\le CU_2T,\qquad b^2\le C T^2\le CU_2T,\\
 F\le2G+2|D|b^2\le CU_2T.
 \end{gathered}
\] This energy proof
itself also works for isolated candidates; branch selection
is needed only to retain the original one-component
normalization below. The negative-phase calculation uses
$\nabla v$ and $+a_-e$, not the gradient of $v^-$.\end{proof}

\begin{corollary}\label{cor:physical-cube-energy}

Let $D_y=y+rQ_{2/3}$ and $A_y=y+rQ'_{5/6}$ for the preceding
data. Put $H\coloneqq 2r/3$ and $f_H=\gamma_H+\tau_H$ on the
horizontal domain $D'$ of Lemma \ref{KenigLem}. Then
\begin{equation}\label{ASWT16physicalenergy}
 \begin{gathered}
 T_y=d+r^{-(n-1)}\int_{A_y}f_H,\\
 \sum_{\sigma=\pm}\int_{D_y\cap\Omega_u^\sigma}
       |\nabla u-\nu_\sigma|^2\le CU_2 r^n T_y.
 \end{gathered}
\end{equation}
The same bound holds with $\nu_\pm$ replaced by $a_\pm e$.
For positive fits let $L=|\nu_+-a_+e|+d$ and
\[
 W_\pm(z)=
 \frac{u(y+rz)-\nu_\pm\cdot(y+rz)-B_\pm}{rL}.
\]
Then the proved unconditional bound is
\begin{equation}\label{ASWT16normalizedenergy}
 \sum_{\sigma=\pm}\int_{D\cap\{\sigma v>0\}}|\nabla W_\sigma|^2
                          \le CU_2\,\frac{T_y}{L^2}.
\end{equation}
If the separate same-domain bound $M_D\le M$ holds, Lemma
\ref{MonformulaEst} instead gives the conditional estimate
\begin{equation}\label{ASWT16conditionalphysical}
 \sum_{\sigma=\pm}\int_{D_y\cap\Omega_u^\sigma}
       |\nabla u-\nu_\sigma|^2\le CU_2 r^n L(1+M).
\end{equation}
\end{corollary}
\begin{proof}
The change of variables gives
\[
 \begin{gathered}
 \nabla_zv=\nabla_xu,\qquad
 \nabla_zW_\sigma=(\nabla_xu-\nu_\sigma)/L,\\
 dx=r^n\,dz,\qquad dx'=r^{n-1}\,dz',
 \end{gathered}
\]
and
\[
 \sum_{\sigma=\pm}\int_{D_y\cap\Omega_u^\sigma}
              u^\sigma|\nabla u-\nu_\sigma|^2
 =r^{n+1}\sum_{\sigma=\pm}\int_{D\cap\{\sigma v>0\}}
              v^\sigma|\nabla v-\nu_\sigma|^2.
\]
Thus physical and rescaled minima correspond on these exact domains. Equations \eqref{ASWT16rawenergy}
therefore give the two unconditional assertions. Both global
and local positive pairs have amplitudes
$q_\sigma=\sqrt{\beta_\sigma^2+t}$ and
$a_\sigma=\sqrt{\beta_\sigma^2+s}$, $s,t\ge0$.
Put $\kappa\coloneqq \max\{1,\beta_+/\beta_-,\beta_-/\beta_+\}$.
The map $q_+\mapsto q_-=
\sqrt{q_+^2+\beta_-^2-\beta_+^2}$ has derivative
$q_+/q_-\le\kappa$ throughout its admissible interval,
and $q_-\le\kappa q_+$. Hence, with $b_+=|q_+f-a_+e|$,
\[
 |q_--a_-|\le\kappa b_+,\qquad
 q_-|f-e|\le\kappa\bigl(b_++|q_+-a_+|\bigr)
                     \le2\kappa b_+.
\]
The triangle inequality yields
$|\nu_--a_-e|\le3\kappa b_+$. Together with
$\epsilon_\sigma=Cd$ and $q_\sigma,a_\sigma\le CU_2$, this
verifies the size assumptions of Lemma \ref{MonformulaEst} and
proves the conditional assertion. Arbitrary finite intercepts
cancel from every derivative; these estimates hold for every choice of affine constants.\end{proof}

\begin{lemma}\label{ASWT16grid}

Fix $0<\rho<3/4$ and the preceding bounded data. For
sufficiently small $d>0$ there is a family of centers
$y_j\in e^\perp$ such that
\begin{equation}\label{ASWT16cover}
 S_\rho\coloneqq B_\rho\cap\{|e\cdot x|\le h\}
       \subset\bigcup_{j=1}^N D_j,
 \qquad D_j=y_j+rQ_{2/3},
\end{equation}
with $y_j+r\overline Q_1\subset B_{3/4}$,
$A_j=y_j+rQ'_{5/6}\subset D'=B'_{3/4}$,
$N\le C_{n,\rho}r^{-(n-1)}$, and dimensionally bounded
overlap of both the cubes and their horizontal patches.
The rotations of the cubes use the common normal $e$.
Figure~\ref{fig:cube-cover} shows a section through neighboring centers.
\end{lemma}
\input{figures/11_cube_cover}
\begin{proof}
Rotate $e$ to $e_n$. Select the centers in
$r\mathbb Z^{n-1}\times\{0\}$ whose closed horizontal
cells $y+r[-1/2,1/2]^{n-1}$ meet $\overline B'_\rho$.
Choose
\[
 0<r<\frac{3/4-\rho}{2\sqrt n}.
\]
For every selected center and every $x\in y+r\overline Q_1$,
\[
 |y|\le\rho+\tfrac12\sqrt{n-1}\,r,\qquad
 |x|\le|y|+\sqrt n\,r\le\rho+2\sqrt n\,r<3/4.
\] The patch is contained in the
horizontal section of this outer cube, hence in $D'$.
A point of $S_\rho$ has a nearest horizontal grid center
within coordinate distance $r/2$, and $|x_n|\le h=r/3$.
It therefore lies strictly in the corresponding $D_j$.
The horizontal grid cells have disjoint interiors and lie in
$B'_{\rho+\sqrt{n-1}r}$; hence
\[
 Nr^{n-1}\le|B'_{\rho+\sqrt{n-1}r}|\le C_{n,\rho}.
\]
In each coordinate an interval of length at most $2r$
contains at most three grid centers; therefore the outer
cubes, inner cubes and patches all have overlap bounded by
$3^n$. Boundary coincidences have no effect on these bounds.
For $n=1$ there is one center and the horizontal measure is
counting measure, so the same assertions hold with $N=1$.
These inclusions concern the outer cube. We minimize the error
separately on $D_j$.\end{proof}

For each $j$ choose admissible gradients $\nu_\pm^j$ minimizing the
weighted error on $D_j$.
Existence follows from continuity of the objective and
coercivity in each fitted vector, since both phase masses
are positive by the cap argument; the set of admissible gradients is closed. Define
\[
 b_j\coloneqq \max_{\sigma=\pm}|\nu_\sigma^j-a_\sigma e|,\qquad
 T_j\coloneqq d+r^{-(n-1)}\int_{A_j}f_H,\qquad f_H\coloneqq \gamma_H+\tau_H.
\]
All fields here are at the same signed heights $\pm H$,
where $H=2h=2r/3$. Corollary \ref{ASWT15alocalfit} applies
to every such choice of minimizing gradients and yields $b_j\le CT_j$.

The preceding slice estimates give
\[
 \|f_H\|_{L^2(D')}^2\le CU_2d,\qquad
 \|f_H\|_{L^1(D')}\le C(d+\sqrt{U_2d}).
\]
For each patch, Cauchy's inequality and
$|A_j|=(5r/3)^{n-1}$ give
\[
 b_j^2\le C d^2+C r^{-(n-1)}\int_{A_j}f_H^2.
\]
The overlap bound and then $N\le Cr^{-(n-1)}$ imply
\begin{equation}\label{eq:sum-of-squared-fit-errors}
 \begin{split}
 \sum_j r^n b_j^2
 &\le C N r^n d^2+C r\|f_H\|_{L^2(D')}^2\\
 &\le C r d^2+C U_2rd\le C d^2.
 \end{split}
\end{equation}
Here $r=6C_0d/U_2$ and $d\le U_2$. Division by $d^2$ controls the
second term in \eqref{TwoIntegralsToEstimate} for both phases.

Directly summing $b_j\le CT_j$ gives
\begin{equation}\label{eq:sum-of-fit-errors}
 r^{n-1}\sum_jb_j
 \le C N r^{n-1}d+C\|f_H\|_{L^1(D')}
 \le C(d+\sqrt{U_2d}).
\end{equation}
Alternatively, the precise Cauchy estimate is
\[
 \left(\sum_jb_j\right)^2\le N\sum_jb_j^2
       \le C r^{-2(n-1)}(d^2+U_2d).
\]
Let
$F_j=\sum_{\sigma=\pm}\int_{D_j\cap\Omega_u^\sigma}
                       |\nabla u-\nu_\sigma^j|^2$.
Corollary \ref{cor:physical-cube-energy} gives on this cover
\begin{equation}\label{eq:cube-cover-energy}
 \sum_jF_j\le CU_2\sum_jr^n T_j
       \le CU_2\bigl(Nr^nd+r\|f_H\|_{L^1(D')}\bigr).
\end{equation}
Consequently
\begin{equation}\label{eq:summed-cube-energy}
 \sum_jF_j\le CU_2 r(d+\sqrt{U_2d})
                    \le C\bigl(d^2+d\sqrt{U_2d}\bigr).
\end{equation}
Combining \eqref{eq:sum-of-squared-fit-errors} with the squared triangle inequality
on the cover, and summing both phases, proves
\begin{equation}\label{eq:slab-energy-bound}
 \begin{split}
 \sum_{\sigma=\pm}\int_{S_\rho\cap\Omega_u^\sigma}
                       |\nabla u-a_\sigma e|^2
      &\le C\bigl(d^2+d\sqrt{U_2d}\bigr),\\
 \sum_{\sigma=\pm}\int_{S_\rho\cap\Omega_u^\sigma}
                       |\nabla V_\sigma|^2
      &\le C\bigl(1+\sqrt{U_2/d}\bigr).
 \end{split}
\end{equation}
One may also apply the reference-gradient version of
\eqref{ASWT16physicalenergy} directly and obtain the same
first line. All energies are unweighted; the earlier weighted
objective is used only to select and bound the fitted vectors.
The constants may depend on $\rho$ and the fixed bounded
class, and are independent of $d$ and the number of cubes.
The second bound need not be uniform as $d\searrow0$.
The uniform estimate for the refitted data in
\eqref{ASWT18actualenergy} follows separately from
Proposition~\ref{ASWT18uniform}.

%% file: figures/11_cube_cover.tex
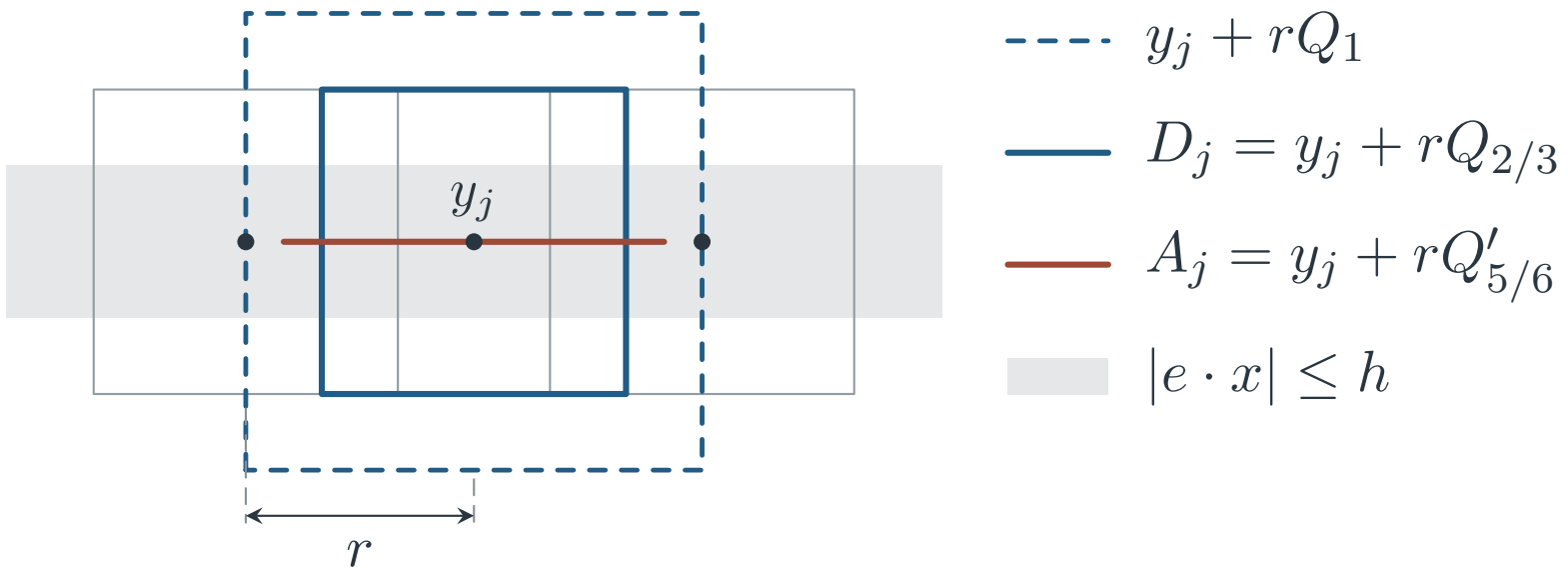
\begin{figure}[htbp]
\centering
\begin{tikzpicture}[asw,x=1.51cm,y=1.51cm]
\fill[aswGray!22] (-2.05,-.333333) rectangle (2.05,.333333);
\foreach \c in {-1,1}{
 \draw[aswGray!90,thin] ({\c-2/3},-.666667) rectangle ({\c+2/3},.666667);}
\draw[aswBlue,dashed,line width=.9pt] (-1,-1) rectangle (1,1);
\draw[plusline] (-.666667,-.666667) rectangle (.666667,.666667);
\draw[minusline] (-.833333,0)--(.833333,0);
\foreach \c in {-1,0,1}{\fill[aswInk] (\c,0) circle (1.6pt);}
\draw[guide] (-1,-.73)--(-1,-1.23) (0,-1.04)--(0,-1.23);
\draw[<->,aswInk] (-1,-1.20)--(0,-1.20);
\node[below] at (-.5,-1.26) {$r$};
\node[note,anchor=south] at (0,.04) {$y_j$};
\begin{scope}[shift={(2.34,.88)}]
\draw[aswBlue,dashed,line width=.9pt] (0,0)--(.44,0);
\node[anchor=west] at (.55,0) {$y_j+rQ_1$};
\draw[plusline] (0,-.49)--(.44,-.49);
\node[anchor=west] at (.55,-.49) {$D_j=y_j+rQ_{2/3}$};
\draw[minusline] (0,-.98)--(.44,-.98);
\node[anchor=west] at (.55,-.98) {$A_j=y_j+rQ'_{5/6}$};
\fill[aswGray!22] (0,-1.55) rectangle (.44,-1.39);
\node[anchor=west] at (.55,-1.47) {$|e\cdot x|\le h$};
\end{scope}
\end{tikzpicture}
\caption{The covering in Lemma~\ref{ASWT16grid}, in a section through three consecutive grid centers. The centers are $r$ apart and the inner cubes have side $4r/3$, so neighboring inner cubes overlap. The highlighted inner cube contains the strip above its grid cell because $h=r/3<2r/3$. Its horizontal patch $A_j$ extends beyond the inner cube and lies inside the outer cube.}
\label{fig:cube-cover}
\end{figure}

%% file: sections/symbol_index.tex
\section*{Index of Symbols}
\label{sec:symbol-index}
\noindent The index lists the principal notation by topic. The linked page numbers refer to definitions or to passages explaining the notation. Symbols used in more than one sense are distinguished by context; local integration variables and generic constants are not indexed.
\begingroup
\small
\setlength{\tabcolsep}{4pt}
\renewcommand{\arraystretch}{1.18}
\begin{longtable}{@{}p{0.25\textwidth}p{0.59\textwidth}p{0.11\textwidth}@{}}
\textbf{Symbol} & \textbf{Meaning} & \textbf{Page} \\ \hline
\endfirsthead
\textbf{Symbol} & \textbf{Meaning} & \textbf{Page} \\ \hline
\endhead
\endfoot
\multicolumn{3}{@{}l}{\textbf{Basic notation and free-boundary geometry}} \\*
$B_r(z),\ B_r$ & Open ball of radius $r$ centered at $z$; $B_r=B_r(0)$. & \pageref{sec:setup} \\
$B_r^\pm,\ B'_r$ & Upper and lower half-balls, and their equatorial disk. & \pageref{subsec:planar-approximation} \\
$D$ & Ambient open domain (also a local integration region). & \pageref{eq:energy} \\
$e_n,\ x',\ x_n$ & Vertical unit vector, horizontal coordinates and vertical coordinate. & \pageref{subsec:planar-approximation} \\
$\Pi$ & Horizontal hyperplane $\{x_n=0\}$. & \pageref{sec:setup} \\
$\R^n,\ \mathbb S^{n-1}$ & Euclidean space and its unit sphere. & \pageref{sec:setup} \\
$\lvert E\rvert,\ \HH^k$ & $\HH^k$ denotes $k$-dimensional Hausdorff measure; $\lvert E\rvert$ denotes Lebesgue measure. & \pageref{sec:setup} \\
$\omega_n$ & Volume of the unit ball. & \pageref{sec:setup} \\
$u^\pm$ & Nonnegative positive and negative parts of $u$. & \pageref{eq:phase-sets} \\
$\Omega_u^\pm$ & Open positive and negative phases of $u$. & \pageref{eq:phase-sets} \\
$Z_u$ & Zero set of $u$. & \pageref{eq:phase-sets} \\
$\Gamma_u^\pm,\ \Gamma_u$ & Individual phase boundaries and their union. & \pageref{eq:boundary-strata} \\
$\Gamma_u'$ & One-phase part of the free boundary. & \pageref{eq:boundary-strata} \\
$\Gamma_u''$ & Two-phase part, where the phase boundaries meet. & \pageref{eq:boundary-strata} \\
$\Gamma_u^*$ & Branch set, consisting of the two-phase points approached by one-phase
points. & \pageref{eq:boundary-strata} \\
$\operatorname{md}(E)$ & Minimal width of a set; zero for the empty set. & \pageref{def:minimal-width} \\
$\operatorname{Blo}(u,z)$ & Family of tangent limits at a free-boundary point. & \pageref{blowupistwoplane} \\
$\sigma\in\{+,-\},\ f^\pm,\ f^\sigma$ & Phase index, the pair $(f^+,f^-)$, and its component with index $\sigma$. & \pageref{subsec:planar-approximation} \\
\multicolumn{3}{@{}l}{\textbf{Energy, planar comparisons and fitting}} \\*
$J_D(u)$ & Two-phase energy, with Dirichlet term normalized by $1/2$. & \pageref{eq:energy} \\
$V(t)$ & Bulk potential $\lambda_+^2\chi_{\{t>0\}}+\lambda_-^2\chi_{\{t<0\}}$. & \pageref{sec:setup} \\
$\lambda_\pm$ & Bernoulli weights of the two phases. & \pageref{eq:energy} \\
$\beta_\pm$ & Critical slopes $\sqrt2\lambda_\pm$. & \pageref{eq:critical-slopes} \\
$\mathcal S_\lambda$ & Admissible slope pairs, including one-phase pairs. & \pageref{eq:canonical-slope-set} \\
$a_\pm,\ e$ & Slopes and common unit direction of the planar profile. & \pageref{eq:planar-profile} \\
$S,\ t=\sqrt S$ & Common value of $a_\pm^2-\beta_\pm^2$ for two positive slopes and its
square root. & \pageref{eq:common-excess} \\
$p,\ \mathrm{TP}$ & Planar minimizer and the family of such profiles. & \pageref{eq:planar-profile} \\
$c_\pm$ & Translations of the planar interfaces. & \pageref{eq:planar-profile} \\
$p_\pm,\ \nu_\pm$ & Constant vectors approximating $\nabla u$. For admissible gradients,
$p_\pm=a_\pm e$ with $(a_+,a_-)\in\mathcal S_\lambda$. & \pageref{eq:weighted-error}, \pageref{def:comparison-class} \\
$M(u,p_\pm,r,z)$ & Scale-invariant weighted gradient error on $B_r(z)$. & \pageref{eq:weighted-error} \\
$\delta_{r,z}$ & Minimum weighted gradient error with critical slopes and a common unit direction. & \pageref{eq:critical-minimum} \\
$F(d,\nu_\pm,r,z)$ & Minimizers with error at most $d$ for the given admissible gradients. & \pageref{def:comparison-class} \\
$F(d,r,z),\ F(d)$ & Union over admissible gradients, with $F(d)=F(d,1,0)$. & \pageref{def:comparison-class} \\
$d$ & Bound on the weighted error for the specified gradients. & \pageref{def:comparison-class} \\
$u_{z,r,Q},\ u_{r,z}$ & Spatial rescaling in orthogonal frame $Q$; identity frame in $u_{r,z}$. & \pageref{eq:spatial-rescaling} \\
$m_\pm,E_\pm,B_\pm$ & Integrals of $1$, $|\nabla u|^2$ and $\nabla u$ with weight $u^\pm$. & \pageref{ASWfitcontract} \\
$m,\ E$ & Sums $m_++m_-$ and $E_++E_-$ over both phases. & \pageref{ASWfitcontract} \\
$d_\pm,\ w_\pm$ & Independent affine-fit translation and its quadratic weight $a_\pm^2\lvert D_\pm\rvert$. & \pageref{eq:independent-offset} \\
$\Psi(r,h_1,h_2)$ & Alt--Caffarelli--Friedman monotonicity quantity. & \pageref{ACF} \\
$W(u,r,z)$ & Weiss monotonicity quantity for the original minimizer. & \pageref{WeissMonFormula} \\
\multicolumn{3}{@{}l}{\textbf{Variational estimates and compactness}} \\*
$v^\pm$ & Signed phasewise affine residual divided by the specified error scale; superscripts label domains. & \pageref{eq:phasewise-residual} \\
$T(t),\ w=T^{-1}(u)$ & Piecewise-linear slope map and continuous height. & \pageref{eq:height-map} \\
$A_*$ & Larger of the two admissible slopes in the height estimates. & \pageref{eq:height-map} \\
$E(f;D),\ \mathcal F(f;D)$ & Unweighted phase gradient error and that error plus $S$ times zero-phase volume. & \pageref{ASWT18calibration}, \pageref{ASWT18heightclamp} \\
$\mathcal C,\ h_\pm$ & Cylinder and upper and lower barriers for the height. & \pageref{ASWT18heightclamp} \\
$\widehat w$ & Truncated height $\max(h_-,\min(w,h_+))$. & \pageref{ASWT18heightclamp} \\
$D_\pm,\ D_0$ & Sets where $w>h_+$ or $w<h_-$, respectively, and their union. & \pageref{ASWT18heightclamp} \\
$\epsilon$ & Height closeness tolerance in the quadratic strip estimate (distinct from the relative branch error). & \pageref{ASWT18heighthypothesis} \\
$F_\pm,\ H$ & Height errors on the cylinder faces and their vertical interpolation in the strip construction. & \pageref{eq:height-cap-derivatives}, \pageref{ASWT18capbounds} \\
$F^{\rm val}_\pm,\ H^{\rm val},\ h^{\rm val}_\pm$ & Errors in the values of $u$ on the cylinder faces, interpolant of the face values, and barriers in \eqref{eq:cylinder-face-values}. & \pageref{eq:cylinder-face-values} \\
$U_2,\ U_{2,j},\ A_j$ & Unnormalized $L^2(B_1)$ norm of $u$ or $u_j$, and maximal fitted slope of the $j$th pair. & \pageref{eq:original-divergent-data} \\
$d_j,\ S_j$ & Error bound used for normalization and common excess
$a_{\pm,j}^2-\beta_\pm^2$ along a sequence. & \pageref{eq:original-divergent-data}, \pageref{ASWT20sloperatios} \\
$\Omega_j^\pm,\ Z_j$ & Phase and zero sets of the sequence $u_j$. & \pageref{eq:original-divergent-data} \\
$\pi,\ P$ & Nonnegative pressure in bounded critical limiting system (not the homogeneous model). & \pageref{w+derivativeisNonNeg} \\
$g,\ G$ & Difference of the normalized lower and upper traces on the common plane. & \pageref{eq:original-trace-gap} \\
$V_{\sigma,j}$ & Signed residual on the original phase, with the specified translations and divisor. & \pageref{thm:original-limiting-alternatives} \\
$Y^\pm,\ W^\pm$ & Limits relative to the critical slopes and the given slopes,
respectively, when $\kappa<\infty$. & \pageref{ASWT22reset} \\
$\kappa,\ \mu_\pm$ & Finite limit $\lim S_j/d_j$ and the slope correction $\kappa/(2\beta_\pm)$. & \pageref{ASWT22reset} \\
\multicolumn{3}{@{}l}{\textbf{Linearized problem and profiles}} \\*
$T$ & Thin trace on $B'_R$ in the scalar and pair problems (distinct from the height map). & \pageref{ASWT23scalar} \\
$X_R^\pm$ & Half-ball Sobolev space with zero trace on the open spherical boundary. & \pageref{ASWT23scalar} \\
$d_\pm v$ & Weak vertical derivative on the thin trace space. & \pageref{eq:linearized-vertical-derivative} \\
$\widetilde L^p,\ [h]_r$ & Averaged $L^p$ and scalar averaged $L^2$ norms. & \pageref{Ltildespace} \\
$[w]_r,\ \mathbf w$ & Averaged pair norm and pair in reflected coordinates. & \pageref{Ltildespace}, \pageref{ASWT23objective} \\
$w^\pm$ & Solution pair of the ordered thin-trace Dirichlet problem. & \pageref{twophasethin} \\
$\mathcal R$ & Reflection from the lower to the upper half-ball, defined in \eqref{eq:half-ball-reflection}. & \pageref{eq:half-ball-reflection} \\
$D_\lambda$ & Sum of squared Bernoulli weights. & \pageref{ASWT23inverse} \\
$H,\ N$ & Weighted difference and weighted sum of the reflected pair; scalar obstacle field and even harmonic field. & \pageref{Thinagain} \\
$P(s,t),\ Q(s,t)$ & Homogeneous profiles $-\operatorname{Re}(s+it)^{3/2}$ and $\operatorname{Re}(s+it)^{1/2}$. & \pageref{2dsolutiondef} \\
$p_k^\xi$ & Oriented homogeneous profile of degree $k$ with parameter $\xi$. & \pageref{2dsolutiondef} \\
$\xi=A\eta$ & Tangential profile vector, amplitude $A$ and horizontal unit direction $\eta$ (also denoted $\nu$ in scalar fitting). & \pageref{2dsolutiondef}, \pageref{hatPDef} \\
$c_\pm$ & Model coefficients $\lambda_\mp/D_\lambda$ (distinct from planar translations). & \pageref{ASWT23model} \\
$m^\pm_{A,\eta},\ m^\pm_\xi$ & Opening profile on the two half-balls, with $\xi=A\eta$. & \pageref{hatPDef} \\
$M(L,\xi)$ & Reflected model with scalar profile $p_{3/2}^\xi$ and tangential affine harmonic part $L$. & \pageref{ASWT23model} \\
$L_N$ & Tangential affine Taylor polynomial of the even harmonic component at zero. & \pageref{eq:linearized-common-affine} \\
$\Gamma(u)$ & Relative boundary of the scalar noncontact set $\{Tu<0\}$. & \pageref{ASWT24anchor} \\
$\mathcal W_v(r)$ & Degree-$3/2$ Weiss defect of a scalar half-ball field. & \pageref{ASWT24cross} \\
$m(a,\nu,h)$ & Shifted scalar model with amplitude $a$, direction $\nu$ and translation $h$. & \pageref{TauShift} \\
$h$ & Scalar shift; for physical model centered at $b$ in coordinates centered at $z$, $h=\nu\cdot(z-b)$. & \pageref{TauShift} \\
\multicolumn{3}{@{}l}{\textbf{Physical charts, branch fitting and iteration}} \\*
$f^\pm$ & Ordered graphs of the individual phase boundaries. & \pageref{subsec:branch-statement}, \pageref{ApproxByTwoPhaseThinProp} \\
$F_\pm,\ G_\pm$ & Vertical flattening map and its inverse for the actual phase boundary. & \pageref{eq:vertical-chart-maps} \\
$V^\pm$ & Signed residual pulled back to a flat half-ball by $G_\pm$. & \pageref{eq:vertical-chart-maps} \\
$q$ & Tangential vector specifying the common affine tilt in the pair. & \pageref{eq:relative-opening} \\
$\gamma,\ \mathscr E=\gamma+\delta$ & Model approximation tolerance and combined error in the branch iteration. & \pageref{AssumptionInPropo3} \\
$\epsilon=(\gamma+\delta)/A$ & Error relative to the opening amplitude. & \pageref{ASWT30entry} \\
$O,\ \nu_{r,z}$ & Orthogonal frame with last column a minimizing critical direction. & \pageref{DefClassN} \\
$U,\ X$ & Unit-scale minimizer $u(X)/r$ and physical point $X=z+rOx$ in branch fitting. & \pageref{DefClassN} \\
$V_{\rm ph},\ v$ & Physical and unit signed residuals extended by zero as phasewise fields. & \pageref{DefClassN} \\
$\hat p_{3/2}^\xi$ & Opening profile evaluated on actual phases using vertical flattening. & \pageref{hatPDef} \\
$B_\eta$ & Orthogonal projection onto $e_n^\perp\cap\eta^\perp$. & \pageref{hatPDef} \\
$N(\delta,\gamma,r,z)$ & Class defined by absolute bounds for the errors in the branch set
approximation. & \pageref{DefClassN} \\
$\mathcal N_*(\delta,\gamma,r,z)$ & Parameters $(O,A\eta,q)$ and estimates for one step of the iteration. & \pageref{ASWT28input} \\
$\lVert\cdot\rVert_{\rm br}$ & Square root of the sum of the squared $H^1$ norms on the two phases in
$B_1$. & \pageref{EstOfE} \\
$\pi$ & Projection onto the horizontal space. & \pageref{ASWT28constants} \\
$W_0,\ \mu,\ K$ & Weighted moments determining the minimizing common tilt and the strictly positive normalized model cost. & \pageref{ASWT28constants} \\
$n_*,\ \delta_*$ & Minimizing direction and minimum error on the smaller ball. & \pageref{RotOfNu} \\
$N,\ T$ & Corrected unit normal and normalized projection of $O\eta$ onto $N^\perp$. & \pageref{ASWT29axes} \\
$\mathcal A$ & Vector opening coefficient in physical lengths, $dAT/\sqrt R$. & \pageref{ASWT29axes} \\
$\mathcal C_R,\ \mathcal C(p)$ & Scalar opening coefficient $\delta_RA_R/\sqrt R$ and its positive limit at a branch point. & \pageref{eq:limit-conormal-rate} \\
$a,\ O_1,\ s$ & Center, frame and radius of the smaller ball in the improvement step. & \pageref{ASWT28center} \\
$\delta_j,\ \gamma_j$ & Iterated exact critical minima and model-error bounds. & \pageref{ASWT28rec} \\
$Y,\ D_Y$ & Initial plane $\Pi\cap\eta^\perp$ and its disk for the branch graph. & \pageref{ASWT30graph} \\
$a(y),\ b(y),\ p(y)$ & Horizontal and vertical graph deviations and branch point $y+a(y)\eta+b(y)e_n$. & \pageref{ASWT30graph} \\
$\nu(p),\ \tau(p)$ & Common upward normal and unit conormal pointing toward separation; basis of the branch normal space. & \pageref{OscOfNuThm}, \pageref{OscOfXiThm} \\
\multicolumn{3}{@{}l}{\textbf{Measures and auxiliary comparisons}} \\*
$\mu_\pm,\ \mu$ & Positive phase Laplacian measures and their sum. & \pageref{ASWphasemeasures} \\
$q_\pm$ & Phase flux densities with respect to Hausdorff measure on phase boundaries (appendix notation). & \pageref{RadonDer} \\
$\HH^{n-1}\lfloor\Gamma_u^\pm$ & Restriction of Hausdorff measure to the phase boundary. & \pageref{RadonDer} \\
$x^0$ & Zero selected so that both truncated affine functions are small. & \pageref{ASWpsidefinition} \\
\end{longtable}
\endgroup

%% file: ASW_C50.bib
@preamble{"\providecommand{\noopsort}[1]{}"}

@article{DSV2025,
  author  = {De Philippis, Guido and Spolaor, Luca and
             Velichkov, Bozhidar},
  title   = {{(Quasi-)conformal} methods in two-dimensional
             free boundary problems},
  journal = {J. Eur. Math. Soc.},
  volume  = {27},
  year    = {2025},
  pages   = {3369--3406},
  doi     = {10.4171/JEMS/1435}
}

@misc{FSV2024,
  author        = {Ferreri, Lorenzo and Spolaor, Luca and
                   Velichkov, Bozhidar},
  title         = {On the fine structure of the solutions to
                   nonlinear thin two-membrane problems in {2D}},
  year          = {2024},
  eprint        = {2405.05799},
  archivePrefix = {arXiv},
  primaryClass  = {math.AP},
  note          = {arXiv:2405.05799}
}

@misc{FSV2026,
  author        = {Ferreri, Lorenzo and Spolaor, Luca and
                   Velichkov, Bozhidar},
  title         = {Fine structure of the two-phase {Bernoulli}
                   free boundaries in {2D}},
  year          = {2026},
  eprint        = {2604.23843},
  archivePrefix = {arXiv},
  primaryClass  = {math.AP},
  note          = {arXiv:2604.23843}
}

@article{Almgren,
  author = {Almgren, Jr., F. J.},
  title = {Existence and regularity almost everywhere of solutions to elliptic variational problems among surfaces of varying topological type and singularity structure},
  journal = {Ann. of Math. (2)},
  volume = {87},
  pages = {321--391},
  year = {1968}
}

@article{AC,
  author = {Alt, H. W. and Caffarelli, L. A.},
  title = {Existence and regularity for a minimum problem with free boundary},
  journal = {J. Reine Angew. Math.},
  volume = {325},
  pages = {105--144},
  year = {1981}
}

@article{ACF,
  author = {Alt, Hans Wilhelm and Caffarelli, Luis A. and Friedman, Avner},
  title = {Variational problems with two phases and their free boundaries},
  journal = {Trans. Amer. Math. Soc.},
  volume = {282},
  number = {2},
  pages = {431--461},
  year = {1984}
}

@book{Ambrosio,
  author = {Ambrosio, Luigi and Fusco, Nicola and Pallara, Diego},
  title = {Functions of bounded variation and free discontinuity problems},
  series = {Oxford Mathematical Monographs},
  publisher = {The Clarendon Press, Oxford University Press},
  address = {New York},
  year = {2000}
}

@article{Signorini,
  author = {Andersson, John},
  title = {Optimal regularity for the {Signorini} problem and its free boundary},
  journal = {Invent. Math.},
  volume = {204},
  number = {1},
  pages = {1--82},
  year = {2016},
  note = {Preprint arXiv:1310.2511}
}

@article{crelle,
  author = {Andersson, John and Weiss, Georg S.},
  title = {A parabolic free boundary problem with {Bernoulli} type condition on the free boundary},
  journal = {J. Reine Angew. Math.},
  volume = {627},
  pages = {213--235},
  year = {2009},
  note = {Preprint arXiv:math/0608746}
}

@article{AtC,
  author = {Athanasopoulos, I. and Caffarelli, L. A.},
  title = {Optimal regularity of lower dimensional obstacle problems},
  journal = {Zap. Nauchn. Sem. S.-Peterburg. Otdel. Mat. Inst. Steklov. (POMI)},
  volume = {310},
  pages = {49--66},
  year = {2004}
}

@article{ACS,
  author = {Athanasopoulos, I. and Caffarelli, L. A. and Salsa, S.},
  title = {The structure of the free boundary for lower dimensional obstacle problems},
  journal = {Amer. J. Math.},
  volume = {130},
  number = {2},
  pages = {485--498},
  year = {2008}
}

@article{C1,
  author = {Caffarelli, Luis A.},
  title = {A {Harnack} inequality approach to the regularity of free boundaries. {I}. {Lipschitz} free boundaries are {$C^{1,\alpha}$}},
  journal = {Rev. Mat. Iberoamericana},
  volume = {3},
  number = {2},
  pages = {139--162},
  year = {1987}
}

@article{C3,
  author = {Caffarelli, Luis A.},
  title = {A {Harnack} inequality approach to the regularity of free boundaries. {III}. {Existence} theory, compactness, and dependence on {$X$}},
  journal = {Ann. Scuola Norm. Sup. Pisa Cl. Sci. (4)},
  volume = {15},
  number = {4},
  pages = {583--602},
  year = {{\noopsort{1989z}}1988},
  note = {(1989)}
}

@article{C2,
  author = {Caffarelli, Luis A.},
  title = {A {Harnack} inequality approach to the regularity of free boundaries. {II}. {Flat} free boundaries are {Lipschitz}},
  journal = {Comm. Pure Appl. Math.},
  volume = {42},
  number = {1},
  pages = {55--78},
  year = {1989}
}

@article{CKS,
  author = {Caffarelli, Luis A. and Karp, Lavi and Shahgholian, Henrik},
  title = {Regularity of a free boundary with application to the {Pompeiu} problem},
  journal = {Ann. of Math. (2)},
  volume = {151},
  number = {1},
  pages = {269--292},
  year = {2000}
}

@article{DeSilva,
  author = {De Silva, D.},
  title = {Free boundary regularity for a problem with right hand side},
  journal = {Interfaces Free Bound.},
  volume = {13},
  number = {2},
  pages = {223--238},
  year = {2011}
}

@article{DSFS,
  author = {De Silva, D. and Ferrari, F. and Salsa, S.},
  title = {Two-phase problems with distributed sources: regularity of the free boundary},
  journal = {Anal. PDE},
  volume = {7},
  number = {2},
  pages = {267--310},
  year = {2014},
  doi = {10.2140/apde.2014.7.267}
}

@article{Evans,
  author = {Evans, Lawrence C.},
  title = {Quasiconvexity and partial regularity in the calculus of variations},
  journal = {Arch. Rational Mech. Anal.},
  volume = {95},
  number = {3},
  pages = {227--252},
  year = {1986}
}

@book{PSU,
  author = {Petrosyan, Arshak and Shahgholian, Henrik and Uraltseva, Nina},
  title = {Regularity of free boundaries in obstacle-type problems},
  series = {Graduate Studies in Mathematics},
  volume = {136},
  publisher = {American Mathematical Society},
  address = {Providence, RI},
  year = {2012}
}

@inproceedings{Simon,
  author = {Simon, Leon},
  title = {Theorems on the regularity and singularity of minimal surfaces and harmonic maps},
  booktitle = {Geometry and global analysis (Sendai, 1993)},
  pages = {111--145},
  publisher = {Tohoku Univ.},
  year = {1993}
}

@article{WeissCPDE1998,
  author = {Weiss, Georg S.},
  title = {Partial regularity for weak solutions of an elliptic free boundary problem},
  journal = {Comm. Partial Differential Equations},
  volume = {23},
  number = {3-4},
  pages = {439--455},
  year = {1998}
}

@article{MTV2018,
  author = {Mazzoleni, Dario and Terracini, Susanna and Velichkov, Bozhidar},
  title = {Regularity of the free boundary for the vectorial {Bernoulli} problem},
  journal = {Anal. PDE},
  volume = {13},
  number = {3},
  pages = {741--764},
  year = {2020},
  doi = {10.2140/apde.2020.13.741},
  eprint = {1804.09243v1},
  archivePrefix = {arXiv},
  url = {https://arxiv.org/abs/1804.09243v1},
  note = {preprint arXiv:1804.09243v1 (24 April 2018)}
}

@incollection{WeissSurvey,
  author = {Weiss, Georg S.},
  title = {{Bernoulli} type free boundary problems and water waves},
  booktitle = {Geometric Measure Theory and Free Boundary Problems},
  editor = {Focardi, Matteo and Spadaro, Emanuele},
  series = {Lecture Notes in Mathematics},
  volume = {2284},
  pages = {89--136},
  publisher = {Springer},
  address = {Cham},
  year = {2021},
  note = {First online 5 December 2020},
  doi = {10.1007/978-3-030-65799-4_4}
}

@article{DSV2021,
  author = {De Philippis, Guido and Spolaor, Luca and Velichkov, Bozhidar},
  title = {Regularity of the free boundary for the two-phase {Bernoulli} problem},
  journal = {Invent. Math.},
  volume = {225},
  number = {2},
  pages = {347--394},
  year = {2021},
  doi = {10.1007/s00222-021-01031-7},
  eprint = {1911.02165v1},
  archivePrefix = {arXiv},
  url = {https://arxiv.org/abs/1911.02165v1},
  note = {preprint arXiv:1911.02165v1 (6 November 2019)}
}

@incollection{Shahgh-Cime,
  author = {Shahgholian, Henrik},
  title = {Recent trends in free boundary regularity},
  booktitle = {Geometry of {PDEs} and Related Problems},
  editor = {Bianchini, Chiara and Henrot, Antoine and Magnanini, Rolando},
  series = {Lecture Notes in Mathematics},
  volume = {2220},
  pages = {147--196},
  publisher = {Springer},
  address = {Cham},
  year = {2018},
  doi = {10.1007/978-3-319-95186-7_5}
}

@unpublished{TerraciniBranching,
  author = {Terracini, Susanna},
  title  = {The branching set in the two-phase {Bernoulli} problem},
  note   = {Private communication, December 2026}
}

@book{GT,
  author = {Gilbarg, David and Trudinger, Neil S.},
  title = {Elliptic Partial Differential Equations of Second Order},
  series = {Classics in Mathematics},
  publisher = {Springer},
  address = {Berlin},
  year = {2001},
  note = {Reprint of the 1998 edition}
}

@book{Velichkov,
  author = {Velichkov, Bozhidar},
  title = {Regularity of the One-Phase Free Boundaries},
  series = {Lecture Notes of the Unione Matematica Italiana},
  volume = {28},
  publisher = {Springer},
  address = {Cham},
  year = {2023},
  doi = {10.1007/978-3-031-13238-4}
}

@book{Giusti,
  author = {Giusti, Enrico},
  title = {Direct Methods in the Calculus of Variations},
  publisher = {World Scientific},
  address = {River Edge, NJ},
  year = {2003}
}

@article{GP,
  author = {Garofalo, Nicola and Petrosyan, Arshak},
  title = {Some new monotonicity formulas and the singular set in the lower dimensional obstacle problem},
  journal = {Invent. Math.},
  volume = {177},
  year = {2009},
  pages = {415--461},
  doi = {10.1007/s00222-009-0188-4}
}

@article{DESGT,
  author = {David, Guy and Engelstein, Max and {Smit Vega Garcia}, Mariana and Toro, Tatiana},
  title = {Branch points for (almost-)minimizers of two-phase free boundary problems},
  journal = {Forum Math. Sigma},
  volume = {11},
  year = {2023},
  pages = {e1},
  doi = {10.1017/fms.2022.105}
}

@incollection{CJK,
  author = {Caffarelli, Luis A. and Jerison, David and Kenig, Carlos E.},
  title = {Global energy minimizers for free boundary problems and full regularity in three dimensions},
  booktitle = {Noncompact Problems at the Intersection of Geometry, Analysis, and Topology},
  series = {Contemp. Math.},
  volume = {350},
  publisher = {Amer. Math. Soc.},
  address = {Providence, RI},
  year = {2004},
  pages = {83--97},
  doi = {10.1090/conm/350/06339}
}

@article{Hopf,
  author = {Hopf, Heinz},
  title = {{\"U}ber die {Drehung} der {Tangenten} und {Sehnen} ebener {Kurven}},
  journal = {Compositio Math.},
  volume = {2},
  year = {1935},
  pages = {50--62}
}

@book{EvansPDE,
  author = {Evans, Lawrence C.},
  title = {Partial Differential Equations},
  edition = {second},
  series = {Graduate Studies in Mathematics},
  volume = {19},
  year = {2010},
  publisher = {Amer. Math. Soc.},
  address = {Providence, RI}
}

@article{CEFN,
  author = {Cabr{\'e}, Xavier and Erneta, I{\~n}igo U. and Felipe-Navarro, Juan-Carlos},
  title = {A {Weierstrass} extremal field theory for the fractional {Laplacian}},
  journal = {Adv. Calc. Var.},
  volume = {17},
  number = {4},
  year = {2024},
  pages = {1067--1093},
  doi = {10.1515/acv-2022-0099}
}

@article{DD,
  author = {Drelichman, Irene and Dur{\'a}n, Ricardo G.},
  title = {Improved {P}oincar{\'e} inequalities with weights},
  journal = {J. Math. Anal. Appl.},
  volume = {347},
  year = {2008},
  pages = {286--293},
  doi = {10.1016/j.jmaa.2008.06.005}
}

@book{MattilaGMT,
  author = {Mattila, Pertti},
  title = {Geometry of Sets and Measures in {E}uclidean Spaces. {F}ractals and Rectifiability},
  series = {Cambridge Studies in Advanced Mathematics},
  volume = {44},
  publisher = {Cambridge University Press},
  year = {1995}
}

@article{JS,
  author = {Jerison, David and Savin, Ovidiu},
  title = {Some remarks on stability of cones for the one-phase free boundary problem},
  journal = {Geom. Funct. Anal.},
  volume = {25},
  year = {2015},
  pages = {1240--1257},
  doi = {10.1007/s00039-015-0335-6}
}

@book{Munkres,
  author = {Munkres, James R.},
  title = {Topology},
  edition = {Second},
  publisher = {Prentice Hall},
  address = {Upper Saddle River, NJ},
  year = {2000}
}
